\documentclass[11pt]{article}
\usepackage[T1]{fontenc}
\usepackage{lmodern,amsmath,amssymb,amsthm,mathtools}
\usepackage[margin=1in]{geometry}
\usepackage{array,booktabs,tabularx,longtable}
\usepackage[pdfusetitle,colorlinks=true,allcolors=blue,pagebackref=true]{hyperref}
\renewcommand*{\backrefalt}[4]{%
  \ifcase#1\relax
  \or{\small Cited on page~#2.}%
  \else{\small Cited on pages~#2.}%
  \fi}
\newtheorem{theorem}{Theorem}[section]
\newtheorem{corollary}[theorem]{Corollary}
\newtheorem{lemma}[theorem]{Lemma}
\newtheorem{proposition}[theorem]{Proposition}
\DeclareMathOperator{\ord}{ord}
\DeclareMathOperator{\Ind}{Ind}
\newcommand{\Q}{\mathbb Q}
\newcommand{\R}{\mathbb R}
\allowdisplaybreaks
\title{Two alternative proofs of Artin holomorphy\texorpdfstring{\\}{ }and the extended Riemann hypothesis, with applications}
\author{Baiying Liu}
\date{}
\makeatletter
\def\PaperTitle{Two alternative proofs of Artin holomorphy and the extended Riemann hypothesis, with applications}
\let\PaperAuthor\@author
\def\ps@paper{%
  \def\@oddhead{\hfil\normalfont\small\scshape
    \ifodd\value{page}\footnotesize\PaperTitle\else\PaperAuthor\fi\hfil}%
  \let\@evenhead\@oddhead
  \def\@oddfoot{\hfil\normalfont\thepage\hfil}%
  \let\@evenfoot\@oddfoot}
\makeatother
\begin{document}
\maketitle

\begin{abstract}
We give two alternative proofs of Artin holomorphy and the extended
Riemann hypothesis for Dedekind zeta functions and finite-order
Hecke $L$-functions. Both use an interval
inequality for Frobenius correlations that we derive from OpenAI's
tensor theory. In the first proof, Gaussian tests place the nontrivial
zeros of Dedekind zeta functions on the critical line, and a
nonnegative character test rules out poles of the individual
Artin factors there. In the second, positivity of a
Laplace transform gives the critical line, and a two-phase residue
calculation rules out poles on it. We also give a mean square criterion for
holomorphy in terms of Dirichlet coefficients. For a totally real
$A_5$-extension of $\Q$, we determine which of the two degree-three
Artin $L$-functions vanishes at each of the first $92$ conjugate
pairs of nontrivial zeros of their product.
\end{abstract}

\setcounter{tocdepth}{1}
\tableofcontents

\section{Introduction}\label{altintro}

 In this paper, we prove the following theorem. 

\begin{theorem}[Artin holomorphy and the extended Riemann hypothesis]\label{alternative}
Let $E/F$ be a finite Galois extension of number fields. For every
nontrivial irreducible complex representation $\rho$ of
$\operatorname{Gal}(E/F)$ the function
\[
 L(s,\rho,E/F)=
 \prod_{v\nmid\infty}
 \det\big(1-(Nv)^{-s}\rho(\mathrm{Frob}_v)\mid V^{I_v}\big)^{-1}
 \qquad(\Re s>1)
\]
extends to an entire function. Its completion $\Lambda(s,\rho,E/F)$
is entire, and all its zeros lie on $\Re s=\tfrac12$.
Moreover, for every number field $K$,
\[
 \zeta_K(s)=0,\quad 0<\Re s<1
 \quad\Longrightarrow\quad \Re s=\tfrac12 .
\]
\end{theorem}

\paragraph{Remark.}
Let $W_F$ be the global Weil group of a number field $F$.
Let $\rho\colon W_F\to\operatorname{GL}(V)$ be a continuous
representation with finite image on a finite-dimensional complex
vector space $V$. Put $m=\dim V^{W_F}$.
Then \mbox{$[s(s-1)]^m\Lambda(s,\rho)$}
is entire and all its zeros lie on $\Re s=\tfrac12$.

Indeed, $\rho$ is trivial on the identity component $W_F^\circ$,
so it factors through a finite Galois group by
Tate \cite[(1.4.4)--(1.4.5), pp.~6--7]{TateWeil}.
By complete reducibility \cite[\S1.4, Theorem~2]{SerreRep},
write \mbox{$\rho\simeq\mathbf1^{\oplus m}\oplus\rho_0$}, where
$\rho_0$ has no trivial constituent.
Artin formalism \cite[Ch.~VII, \S\S10, 12]{N} gives
\[
 [s(s-1)]^m\Lambda(s,\rho)
 =\bigl[s(s-1)\Lambda_F(s)\bigr]^m\Lambda(s,\rho_0),
\]
where $\Lambda_F$ is the completed Dedekind zeta function of $F$.
Its only poles are simple at $0$ and $1$, and its zeros lie in
the open strip \cite[Ch.~VII]{N}. The assertion follows from
Theorem~\ref{alternative} applied to $\zeta_F$ and the irreducible
constituents of $\rho_0$.

Let $L/\Q$ be a finite Galois extension with Galois group $G$.
By the regular representation and Artin formalism \cite[Ch.~VII]{N},
for every $\rho$ in the open critical strip,
\[
 \ord_\rho\zeta_L
 =\sum_{\chi\in\operatorname{Irr}G}\chi(1)\ord_\rho L(s,\chi).
\]
A pole of one factor could be cancelled by a zero of another.
Both proofs use the Frobenius correlation of Section~\ref{prelim}
to establish
\[
 \ord_\rho L(s,\chi)\ge 0
 \qquad(\chi\in\operatorname{Irr}G).
\]
We first locate the nontrivial zeros of $\zeta_L$ on the critical
line and then isolate the order of each Artin factor there.

\begin{corollary}[Finite-order Hecke characters]\label{heckeerh}
For every number field $F$ and every finite-order Hecke character
$\psi$ of $F$, including the trivial character,
\[
 L_F(s,\psi)=0,\quad 0<\Re s<1
 \quad\Longrightarrow\quad \Re s=\tfrac12 .
\]
The assertion holds also for imprimitive $L$-functions.
\end{corollary}
\begin{proof}
By class field theory \cite[Ch.~VI]{N}, $\psi$ corresponds to a
character of $A=\operatorname{Gal}(E/F)$ for some finite abelian
extension $E/F$. With primitive Euler factors, Artin reciprocity
and the regular representation \cite[Ch.~VII, \S10]{N} give
\[
 \zeta_E(s)=\prod_{\eta\in\widehat A}L_F(s,\eta).
\]
All factors are holomorphic in the open strip by Hecke's theorem
\cite[Ch.~VII]{N}. Thus every zero there of $L_F(s,\psi)$ is a
zero of $\zeta_E$. Apply Theorem~\ref{alternative} to $E$.
Omitting finitely many Euler factors multiplies the primitive
function by factors $1-\psi(\mathfrak p)(N\mathfrak p)^{-s}$,
which are nonzero for $\Re s>0$.
\end{proof}

The companion note \emph{An alternative proof of the extended
Riemann hypothesis via Frobenius correlations}~\cite{LiuFrob}
gives a shorter
account of the interval inequality and the Laplace transform
argument in Sections~\ref{prelim}, \ref{altarith} and~\ref{laplacepart},
together with a direct proof of Corollary~\ref{heckeerh} by a
character sum over a subgroup.

\paragraph{Relation to earlier work.}
Alp\"oge announced a proof of Artin holomorphy in joint work
with an unnamed collaborator using Claude \cite[item~7]{AAC}.
We cite the announcement solely for the history of the problem.
We adopt their Frobenius correlation $P(f)$, its main term
$M(f)$ and the nonnegative character test. Nelson's exercise
sheets \cite[ART~1--5]{Nelson} describe the deduction of
holomorphy from the extended Riemann hypothesis and an upper
bound for step functions. Section~\ref{altsign} gives the details
of this part of the argument in our normalization.

The common arithmetic input is the interval inequality of
Theorem~\ref{rectcomp}. Section~\ref{altarith} derives it from
OpenAI's \emph{Volume comparison for filtered jets}
\cite[Theorem~8.4]{AS}. Here a jet of order $a$ records the first
$a$ coefficients of a local expansion. The subspaces of conditions
of order at least $j$, for $j=1,2,\ldots$, form the filtration.

\begin{table}[htbp]
\caption{Acknowledgments, mathematical inputs and their use in the proofs}
\label{contributiontable}
\small
\renewcommand{\arraystretch}{1.14}
\setlength{\tabcolsep}{5pt}
\begin{tabularx}{\linewidth}{@{}>{\raggedright\arraybackslash}p{.19\linewidth}
 >{\raggedright\arraybackslash}X >{\raggedright\arraybackslash}X@{}}
\toprule
\textbf{Source or step} & \textbf{Role} & \textbf{Use in this paper}\\
\midrule
Alp\"oge and collaborator
& The translation $\tau\mapsto c^j\tau$ at $p^j$, the
comparison of $P(f)$ with $I_1(f)I_0(f)/|G|$, and
nonnegative weights that separate characters.
& We prove the bound for intervals of arbitrary widths
with explicit diagonal term $C_L(b)$, then deduce the
step function estimate~\eqref{alpQ}.\\
\addlinespace
Analytic arguments in this paper
& We sum over $G$ for $\zeta_\Q$ and use the identity
element for $\zeta_L$.
& Part~I deduces the critical line by Gaussian tests, then
applies the character test above. Part~II uses Laplace
transforms for both the critical line and the individual orders.\\
\addlinespace

OpenAI \cite{ACH,ATG,EMW,SAC}
& Arithmetic tensor geometry, simultaneous adelic comparison,
and local bounds for tensor operations.
& These results underlie the volume inequality used in
Section~\ref{altarith}. We use the tensor comparison separately
in Part~\ref{comparisonpart}.\\
\addlinespace
OpenAI \cite{AS}
& The volume inequality, scalar local volumes, truncated carries
and changes of basis \cite[Theorem~8.4 and Lemmas~6.18(a),
9.6 and~9.10]{AS}.
& We assign a scalar output to each interval and each lift of
its Galois element. Successive maxima combine them. Contacts between
lifts cancel the relative discriminant.\\
\bottomrule
\end{tabularx}
\end{table}

\paragraph{The two alternatives.}
Both proofs deduce the critical line from
Theorem~\ref{rectcomp} (Table~\ref{contributiontable}).
In Part~I the Gaussian
multiplier $e^{R(z+\nu z^2)+hz}$ separates the leading zeros.
A signed explicit formula then gives the order inequality.
In Part~II exponential weights and an average over two phases
isolate a single logarithmic derivative. Its residue gives the
order without a sum over the other zeros.

OpenAI \cite[Theorem~1.1 and Corollary~1.2]{OAI} locates
the zeros and poles of Artin $L$-functions in the open strip
on $\Re s=1/2$. This leaves open the possibility of poles
on the line. Neither proof here assumes the extended Riemann
hypothesis.

The author gives a covolume proof of the extended Riemann
hypothesis for Dedekind zeta functions in \cite[Theorem~1.1]{LiuERH}.

\paragraph{Recent work on Artin holomorphy.}
Chen \cite[Theorem~1.1]{Chen} also proves holomorphy and the
Riemann hypothesis for nontrivial irreducible Artin representations.
From OpenAI's independent orders theorem \cite[Theorem~10.2]{AS}
he derives a signed inequality for Frobenius correlations and a
bound for a sum over prime powers \cite[Theorem~1.2]{Chen}.
His Laplace transform argument \cite[Proposition~2.1]{Chen}
and our second proof both recover the order at a point from a
residue. In Sections~\ref{laplacepart} and~\ref{residuepart}
we use nonnegative interval tests and average over two phases.

Let $G=\operatorname{Gal}(L/F)$ be solvable, with at least
two distinct prime divisors of $|G|$. Write $p_2$ for the
second smallest and $G''$ for the second derived subgroup.
For $s_0\ne1$, Gun, Hazra and Sahu \cite[Theorem~3]{GHS} prove
\[
 \ord_{s_0}\frac{\zeta_L}{\zeta_{L^{G''}}}\le p_2-2
 \quad\Longrightarrow\quad
 \ord_{s_0}L(s,\chi,L/F)\ge0
 \quad(\chi\in\operatorname{Irr}G).
\]
Our two arguments separate the orders without a bound on the
multiplicity of the Dedekind zero.

Other recent work proceeds by automorphic descent.
Wang \cite[Theorem~1.1]{Wang} proves automorphy in dimension
three for projective image
$(\mathbb Z/3\mathbb Z)^2\rtimes\mathrm{SL}_2(\mathbb F_3)$.
Hernandez Juan \cite[Theorem~1.1]{Juan} considers an irreducible
finite-image representation of dimension $n>1$ whose projective
image is a Frobenius group $A\rtimes C_3$, with $A$ abelian of
order $n^2$. Entireness follows if the zeta function of the
fixed field of the complement has no real zero in $(0,1)$.

Goel \cite[Theorems~B and~C]{Goel} treats ordinary
icosahedral representations under hypotheses on binary
automorphic matches and the base change.
For solvable $G$, Goel's criterion for degrees dividing $6$ requires
every two-generator $3$-subgroup mapping onto the nonabelian
group of order $27$ and exponent $3$ to lie in a finite-place
decomposition group, which may depend on the subgroup.
For degrees dividing $12$ he also excludes a section
$\mathbb F_2^4\rtimes D_{10}$ with the deleted permutation
action on five points, where $|D_{10}|=10$.
Section~\ref{goelsec} compares Goel's criteria with those of
Parts~\ref{autpart} and~\ref{orderpart}.

The explicit zero count of Bellotti and Wong
\cite[Theorem~1.1]{BWcount} assumes holomorphy of the individual
Artin function. For a totally real or CM Galois extension
of $\Q$, Allahyar \cite[Theorem~1.4(c)]{Allahyar} deduces
nonvanishing in $\Re s>1/2$ from the extended Riemann
hypothesis for such fields and holomorphy there of all
nontrivial irreducible factors. Here the remaining question
after locating the zeros of $\zeta_L$ is whether a pole of
one factor can be cancelled by another on the line itself.

\paragraph{Overlap with earlier applications.}
The solvable degree-five result of Theorem~\ref{degreefive}
was obtained independently by Goel
\cite[Proposition~7.2 and \S7.5]{Goel} and by the author.
Our proof uses Theorem~\ref{rigid}.
In Section~\ref{jointcubic} we start from Goel's repeated-zero
argument and obtain simultaneous multiplicities for several
functions at the same point and with the same twist.

The fourth-power sampling in Theorem~\ref{alpfourth} is related
to the work of Li \cite[Proposition~7.5]{LiGRH} and Holtz
\cite[Lemma~2.1]{Holtz}. Our test uses a fixed irrational weight
on completely split primes. For the $A_5$ calculation we use
Booker's monomial characters and explicit-formula method
\cite[\S\S2--3]{Booker}. Theorem~\ref{compact105fourteen}
separates the two degree-three factors at individual zeros.

\paragraph{Structure of the paper.}
Section~\ref{prelim} introduces the Frobenius correlation and
states the interval inequality. Section~\ref{outlines} outlines
the two proofs. Part~\ref{firstpart} begins with the common
arithmetic argument in Section~\ref{altarith}. Sections~\ref{altgauss}
and~\ref{altsign} then prove Theorem~\ref{alternative} by Gaussian
tests and the explicit formula. Part~\ref{secondpart} returns to
the interval inequality and gives a second proof by Laplace
transforms. Both proofs use the volume inequality and the
carry estimate in Section~\ref{altarith}. For the extended Riemann
hypothesis alone, one can pass directly from the proof of
Theorem~\ref{rectcomp} to Section~\ref{laplacepart}, then use
Aramata--Brauer as in Lemma~\ref{descentboth} and the abelian
factorization in Corollary~\ref{heckeerh}.

Neither proof of Theorem~\ref{alternative} uses the results or
computations in the following six parts.
\begin{description}
\item[Part~\ref{applicationpart} (Sections~\ref{converseapp}--\ref{alphol}).] Under the critical-line hypothesis
for $\zeta_L$, Corollary~\ref{alpconverse} characterizes holomorphy by
an interval inequality. Sections~\ref{altsplit}--\ref{alphol} study
split primes, cyclic shifts and finite Fourier sums.
\item[Part~\ref{autpart} (Sections~\ref{rigidsec}--\ref{twocyclic}).] Cyclic descent and comparison of Euler
products give holomorphy for solvable images in degree five under
a real nonvanishing hypothesis (Theorem~\ref{degreefive}).
Under real nonvanishing for the full Galois field,
Theorem~\ref{smallcases} reduces the solvable case through order
$2000$ to a list of primitive representations.
\item[Part~\ref{coeffpart} (Sections~\ref{coeffstart}--\ref{matrixsec}).] We give tests in terms of Dirichlet
coefficients and matrices of prime sums. The rational induction
bounds in Section~\ref{cataloguecone} control the lengths of
the intervals in the coefficient test.
\item[Part~\ref{quintpart} (Sections~\ref{quintstart}--\ref{longquintic}).] For the splitting field of
$x^5-19x^3-x^2+25x-9$, we determine which of the two
degree-three Artin factors accounts for each of the first
$92$ conjugate pairs of zeros of their product
(Theorem~\ref{compact105fourteen}). The calculation uses no
prior zero hypothesis.
\item[Part~\ref{orderpart} (Sections~\ref{blocks}--\ref{jointcubic}).] We bound possible pole orders using
orders of zeta quotients, compare descent criteria with those
of Goel, and study common zeros in the icosahedral case
(Theorems~\ref{sixlocaltheorem} and~\ref{jointcubicthm}).
\item[Part~\ref{comparisonpart} (Section~\ref{oaicompare}).] We exhibit two virtual characters
with identical tensor comparison data for their translation
matrices. Only one is genuine (Theorem~\ref{sameprices}).
\end{description}

Appendices~\ref{volcheck}--\ref{planecheck} give supplementary
arguments for the scalar and tensor comparisons, including
extensions to measurable sets of frequencies, a fixed-modulus
zero-free estimate, a trace criterion and a rank bound.
Neither proof of Theorem~\ref{alternative} requires these supplements.

\paragraph{Acknowledgments.}
This paper grew out of the author's earlier attempts to prove
Artin holomorphy. The present proofs were motivated by
Alp\"oge's announcement \cite[item~7]{AAC} and by OpenAI's work
on simultaneous adelic comparison, arithmetic tensor geometry
and spectral height inequalities \cite{SAC,ATG,AS}.
OpenAI Codex (GPT-6.3 Astra, Medium-Ultra) and Anthropic Claude
(Fable 5.2 Medium-High) assisted with drafting, checking
references, reasoning, and auditing. Lean formalization of this
paper is in progress.

\section{Notation and preliminaries}\label{prelim}

We fix the local conventions for Theorem~\ref{alternative}.
Parts~\ref{firstpart} and~\ref{secondpart} use the interval
inequality below. The first proof also uses a consequence
allowing step functions on a common mesh in place of the
interval indicators.

Let $V$ be the space of $\rho$. At a prime above $v$, write
$I_v$ for the inertia group and take arithmetic Frobenius,
acting by $x\mapsto x^{Nv}$ on the residue field. Its lifts
agree on $V^{I_v}$. Changing the prime conjugates the action,
so the local determinant is
well defined even at a ramified place.

\subsection*{The Frobenius correlation}

At a prime power $p^j$ the correlation pairs the value at
$(\tau,u-j\log p)$ with the value at $(c^j\tau,u)$, where $c$
runs over Frobenius elements. Section~\ref{altarith} bounds
this correlation for sums of interval indicators.

Throughout the mesh arguments $\mathbb N=\{0,1,2,\ldots\}$.
Let $L/\Q$ be finite Galois, $G=\operatorname{Gal}(L/\Q)$,
$m=|G|$. For unramified $p$, let $\mathcal C_p$ denote its
arithmetic Frobenius conjugacy class. The action of $G$ on
primes above $p$ is transitive and the Frobenius map respects
conjugation. Thus the proportion of these primes with Frobenius
$c$ is $s_p(c)=\mathbf1_{\mathcal C_p}(c)/|\mathcal C_p|$.
Set $s_p=0$ at ramified primes and take $K\ge1$ at least as
large as every ramified prime. For bounded measurable nonnegative $f_\tau$
supported in $[0,T]$ put
\begin{align*}
 P(f)&=\sum_{p>K,\ j\ge1}\log p
 \sum_{c,\tau\in G}s_p(c)
 \int_{\R}f_\tau(u-j\log p)f_{c^j\tau}(u)e^{-u}\,du,\\
 I_a(f)&=\sum_\tau\int_{\R}f_\tau(u)e^{-au}\,du,\qquad
 M(f)=I_1(f)I_0(f)/m .
\end{align*}
Only $p^j\le e^T$ can contribute. Increasing $K$ can only
decrease $P(f)$.

\begin{theorem}[Interval inequality]\label{rectcomp}
For a finite list of group elements $\tau_i\in G$, starts $t_i\ge0$,
widths $b_i>0$ and heights $n_i\ge0$, suppose the half-open
intervals with the same $\tau_i$ are pairwise disjoint. Put
\[
 f_\tau=\sum_{\tau_i=\tau}n_i\mathbf1_{[t_i,t_i+b_i)},\qquad
 D_L=m^{-1}\log|\operatorname{disc} L|.
\]
Then, with $\gamma_{\rm E}$ Euler's constant,
\begin{equation}\label{rectineq}
\begin{aligned}
 P(f)-M(f)&\le\sum_i n_i^2 e^{-t_i} C_L(b_i),\\
 C_L(b)&=\frac{1-e^{-b}}2
 \left(D_L-\gamma_{\rm E}-\log(2\pi)
       -\log(1-e^{-b})+\frac{b}{e^b-1}\right).
\end{aligned}
\end{equation}
\end{theorem}
\paragraph{Origin of the inequality.}
The comparison of $P(f)$ with $M(f)$ for short intervals
is inspired by the work of Alp\"oge and his collaborator
discussed in Section~\ref{altintro}. Our aim here is to
prescribe every interval and height in advance.
In \cite[ART~2, Theorem~2.3.1]{Nelson} the step functions are
chosen for each height. Section~2.4 of the same sheet considers
two rectangles under the extended Riemann hypothesis.
Here the widths $b_i$ may vary and the diagonal term is explicit.
Section~\ref{altarith} applies \cite[Theorem~8.4]{AS} to one
scalar order for each interval and each lift of $\tau_i$.
For fixed $\tau$, disjointness gives
\[
 \max_{i:\,\tau_i=\tau} n_i\mathbf1_{[t_i,t_i+b_i)}
 =\sum_{i:\,\tau_i=\tau} n_i\mathbf1_{[t_i,t_i+b_i)}=f_\tau
\]
with empty maximum zero. The finite places contribute $P(f)$
and cancel the relative discriminant in \eqref{descendcontacts}.
Combining the archimedean term with the remaining discriminant
gives $C_L(b_i)$.

Part~I uses Corollary~\ref{altU} to pass from \eqref{rectineq}
to the step function inequality below. Part~II uses
\eqref{rectineq} directly with one fixed width
$0<\beta\le 1/10$.

\subsection*{An inequality for step functions}

Section~\ref{altsign} needs only the following simultaneous
bound. The right side of \eqref{alpQ} is that of
\cite[ART~6, Theorem~6.1.1]{Nelson} after subtracting $M(f)$.
The reduction in \cite[ART~6--9]{Nelson} uses several statements
whose proofs are deferred there. Corollary~\ref{altU} deduces
\eqref{alpQ} directly from Theorem~\ref{rectcomp}, with a single
rectangle for each height.

For each $0<\beta\le1/10$ there are constants $c_1>0,C_1$ and
a cutoff $K$ as above with the following property. Given
$0<\epsilon<1/4$ and $\delta>0$, there are arbitrarily large $T$
for which one can choose $0<\eta\le\beta$ and functions
$\phi_{\tau,b,n}$, $\tau\in G$, $b,n\in\mathbb N$, supported in
$[0,\beta]$ and constant on the cells $[k\eta,(k+1)\eta)$,
$k\in\mathbb Z$, such that
\[
 0\le\phi_{\tau,b,n}\le n,\qquad
 \int\phi_{\tau,b,n}\ge c_1 n\quad
 (e^{\epsilon T}\le n\le e^{0.9T}).
\]
Consider any finite list $(\tau_i,t_i,n_i)$ with integer heights
in this range and starts satisfying
\[
 t_i\in\eta\mathbb N,\qquad t_i+\beta\le T,\qquad
 i\ne j,\ \tau_i=\tau_j\ \Longrightarrow\ |t_i-t_j|>\beta .
\]
Put
\[
 f_\tau(u)=\sum_{\tau_i=\tau}
 \phi_{\tau,\lfloor t_i\rfloor,n_i}(u-t_i).
\]
The same test functions must work for all selections, with
\begin{equation}\label{alpQ}
 P(f)-M(f)\le\sum_i n_i^2 e^{-t_i}
 (C_1\log n_i+\delta T)+e^{\epsilon T}(1+I_1(f)).
\end{equation}

We call \eqref{alpQ}, with these quantifiers, the \emph{step
function inequality}. Write $\mathcal U_L$ for the stronger
assertion in which
\begin{equation}\label{altuniform}
 \phi_{\tau,b,n}=\phi_n,\qquad
 \eta\le e^{-h_0T}\quad\text{for some }h_0>0.
\end{equation}
Choose $h_0$ after $\epsilon,\delta$, independently of how
large $T$ is required to be. At each such $T$ all translates
of a given height use the same $\phi_n$, which may vary with $T$.

\subsection*{Orders, completion and change of base}

The last steps of Sections~\ref{altsign} and~\ref{residuepart}
use the same reduction from arbitrary base fields to $\Q$.

We use Brauer induction \cite[\S10.5, Theorem~20]{SerreRep},
Artin formalism including the ramified factors and the completed
functional equation \cite[Ch.~VII, (10.3)--(10.6), (12.2)--(12.6)]{N},
and reciprocity for the inducing lines
\cite[Lecture~3, (3.3)--(3.26)]{Rohrlich}.
For the explicit formula and behaviour at the ends of the strip
see \cite[\S\S10--14, especially (8)--(14)]{Weil72}.
Write $\chi=\sum_j a_j\Ind_{H_j}^G\lambda_j$, with $a_j\in\mathbb Z$
and $\dim\lambda_j=1$. For $F_j=L^{H_j}$ and $K_j=L^{\ker\lambda_j}$,
\[
 L(s,\chi)=\prod_j L(s,\lambda_j,K_j/F_j)^{a_j},\qquad
 \zeta_{K_j}(s)=\prod_{\mu\in\widehat{H_j/\ker\lambda_j}}
                        L(s,\mu,K_j/F_j).
\]
The factors in the second product are holomorphic in the open strip.
Since $L/K_j$ is Galois, Aramata--Brauer \cite[p.~325]{Brauer73}
gives $\zeta_L/\zeta_{K_j}$ entire. Hence for $0<\Re s_0<1$,
\[
 \ord_{s_0} L(s,\chi)\ne0
 \quad\Longrightarrow\quad
 \zeta_{K_j}(s_0)=0\ \text{for some }j
 \quad\Longrightarrow\quad \zeta_L(s_0)=0 .
\]

Put $d_\chi(y)=\ord_{1/2+iy} L(s,\chi)$, counting a pole
negatively.

\begin{lemma}\label{descentboth}
Suppose that for every finite Galois extension $L/\Q$ the
nontrivial zeros of $\zeta_L$ lie on the critical line and
$d_\chi(y)\ge0$ for all $y\in\R$ and all nontrivial irreducible
$\chi$ of $\operatorname{Gal}(L/\Q)$. Then Theorem~\ref{alternative}
holds.
\end{lemma}
\begin{proof}
For each such $L$, the support assertion above and
$d_\chi(y)\ge0$ exclude strip poles for $\chi\ne1$ irreducible.
At $s=1$ Brauer induction and reciprocity give
\[
 \ord_1 L(s,\chi)
 =-\sum_j a_j\langle\lambda_j,1\rangle_{H_j}
 =-\langle\chi,1\rangle_G=0 .
\]
Elsewhere on $\Re s\ge1$ use the Euler product and Hecke
nonvanishing on $\Re s=1$. The functional equation now gives
regularity of the completed function on $\Re s\le0$.
Removing the gamma factors preserves entireness.

Given $E/F$ and $\rho$ as in Theorem~\ref{alternative}, choose a finite
Galois extension $L/\Q$ containing $E$. Put $H=\operatorname{Gal}(L/F)$
and inflate $\rho$ to $\widetilde\rho$ on $H$. By Frobenius reciprocity
\cite[\S7.2, Theorem~13]{SerreRep},
\[
 m_\chi=\langle\Ind_H^G\widetilde\rho,\chi\rangle_G
       =\langle\widetilde\rho,\chi|_H\rangle_H,\qquad
 m_1=0,\qquad m_\chi\in\mathbb Z_{\ge0}.
\]
It follows that the last product in
\[
 L(s,\rho,E/F)=L(s,\Ind_H^G\widetilde\rho,L/\Q)
     =\prod_{\chi\ne1} L(s,\chi,L/\Q)^{m_\chi}
\]
is entire. For the first equality fix a rational prime $p$
and let $D,I$ be its decomposition and inertia groups.
A $D$-orbit on $G/H$ with representative $xH$ corresponds
to a prime $v\mid p$ of $F$. Put $D_v=D\cap xHx^{-1}$ and
$W=(\widetilde\rho)^x|_{D_v}$. Mackey decomposition
\cite[\S7.3, Proposition~22]{SerreRep} gives one summand per
orbit, with
\[
 (\Ind_{D_v}^{D} W)^I\simeq
 \Ind_{D_vI/I}^{D/I} W^{D_v\cap I}.
\]
Indeed an $I$-invariant induced function is constant on inertia
cosets and takes values in $W^{D_v\cap I}$. Frobenius permutes
the $f_v=[D:D_v I]$ cosets cyclically. Its $f_v$-th power acts
on the residue field by $x\mapsto x^{p^{f_v}}=x^{Nv}$, so the
return map is local Frobenius at $v$. For $X=p^{-s}$ we obtain
\[
 \det(1-X\mathrm{Frob}_p\mid(\Ind_{D_v}^D W)^I)
 =\det(1-X^{f_v}\mathrm{Frob}_v\mid W^{D_v\cap I}),
 \qquad X^{f_v}=(Nv)^{-s}.
\]
The maps on decomposition and inertia groups are surjective,
so inflation preserves the action on invariants at every prime,
including those that ramify.
Finally, for a number field $F$ choose a finite Galois
$L/\Q$ containing $F$. Aramata--Brauer \cite[p.~325]{Brauer73}
gives entireness of $\zeta_L/\zeta_F$, so every nontrivial
zero of $\zeta_F$ is a zero of $\zeta_L$.

For $E/F$ and $\rho$ as above, the Euler product and the
nonvanishing on $\Re s=1$ of the factors in the induced product
give $\Lambda(s,\rho,E/F)\ne0$ for $\Re s\ge1$.
The functional equation for the contragredient gives holomorphy
and nonvanishing on $\Re s\le0$. In the open strip the completing
factors are holomorphic and nonvanishing. Since all nontrivial
irreducible Artin factors are now entire, the regular representation
of $\operatorname{Gal}(E/F)$ gives
\[
 0\le (\dim\rho)\ord_{s_0}\Lambda(s,\rho,E/F)
 \le \ord_{s_0}\zeta_E(s)\qquad(0<\Re s_0<1).
\]
Thus every zero of the completion lies on $\Re s=1/2$.
\end{proof}

\section{Outlines of proofs}\label{outlines}

Both proofs start with Theorem~\ref{rectcomp}. Each first
locates the zeros of $\zeta_L$ (Sections~\ref{altgauss}
and~\ref{laplacepart}, respectively), then determines the sign
of each Artin order at these zeros.

\paragraph{The common arithmetic inequality.}
Section~\ref{altarith} works over $E=L(i,\zeta_\ell)$ and
constructs one scalar output per interval and lift of its
Galois element. Their maximum equals their sum by disjointness.
Contacts at equal frequencies between distinct lifts of the
same element account for $D_E-D_L$. At $p>K$ the contacts at
different frequencies give $P(f)$. This leaves a coefficient
$C_L(b_i)$ depending only on $b_i$ and $D_L$ in front of
$n_i^2e^{-t_i}$. The two main inputs from \cite{AS} are the
volume inequality of Theorem~8.4 and the vanishing limits of
Lemma~9.6. The construction uses one carry per interval and lift.

\paragraph{Part I. Gaussian tests and the explicit formula.}
Corollary~\ref{altU} gives $\mathcal U_L$ directly from
\eqref{rectineq}. We give the two analytic steps separately.
\begin{enumerate}
\item Section~\ref{altgauss} deduces the critical line for
$\zeta_L$ from $\mathcal U_L$. Summing over the second group
element in a test with two translates gives a test for
$\zeta_\Q$. Keeping only the identity gives a test for $\zeta_L$
with the same kernel.
\item Section~\ref{altsign} uses the critical line and
\eqref{alpQ}. With $H=\int_U^V du/u$, the diagonal error is
$O_\beta(1+H)$ and the term selected by the character
$\chi\ne1$ and frequency $\gamma$ is a positive multiple of
$H^2\ord_{1/2+i\gamma}L(s,\chi)$. Dividing by $H^2$ and
taking limits gives the order inequality. Induction gives
the assertion over $F$.
\end{enumerate}
The first proof ends on page~\pageref{altend}.

\paragraph{Part II. A fixed width and residues.}
Section~\ref{laplacepart} applies Theorem~\ref{rectcomp}
directly to two intervals. For each second group element $c$
the centered prime sum $q_c(x)$ has a constant upper bound $C'$.
Positivity of $\sum_c(C'-q_c(x))$ and the Laplace transform
of this sum give
\[
 \int_0^\infty |q_c(x)|e^{-\sigma x}\,dx<\infty
 \qquad(c\in G,\ \sigma>0).
\]
The identity element then gives the critical line for $\zeta_L$.
Section~\ref{residuepart} uses many intervals of the same width.
A character average selects the logarithmic derivative of
$L(s,\chi)$ at $s=1/2+\epsilon+i\gamma$. A pole of
$L(s,\chi)$ at $1/2+i\gamma$ would give a
positive term of order $\epsilon^{-2}$ against a diagonal
bound of order $\epsilon^{-1}$. This proof ends on
page~\pageref{secondend}. Neither analytic proof uses the
conclusion of the other.

\paragraph{Applications and other approaches.}
The converse in Section~\ref{converseapp} starts from the sign
of the orders, reversing the last step of Part~\ref{firstpart}.
The same section evaluates the finite mean square
\eqref{altenergydef} and its diagonal separately.
The coefficient tests in Part~\ref{coeffpart} instead ask how
a pole would affect a finite sum. In Part~\ref{quintpart}
the order of a product is known and the problem is to recover
the orders of its individual factors. The introduction gives a
guide to Parts~\ref{applicationpart}--\ref{comparisonpart}.

\part{Proof of Theorem 1.1}\label{firstpart}

\section{The arithmetic interval inequality}\label{altarith}

To prove Theorem~\ref{rectcomp} we apply the volume inequality
\cite[Theorem~8.4]{AS} over a totally imaginary extension $E$
of $L$. Each interval
gives one scalar order for each lift of its group element.
We take their maximum and return to $L$ by counting the
contacts between lifts.

\begin{proof}[Proof of Theorem~\ref{rectcomp}]
Discard the intervals of height zero. The assertion is immediate
for the empty list. Keep the remaining list fixed throughout
the proof.

\emph{Scalar blocks.}
For a totally imaginary finite Galois field $E/\Q$, put
$e=[E:\Q]$, $D_E=e^{-1}\log|\operatorname{disc} E|$.
A slot is $(g,u)\in\operatorname{Gal}(E/\Q)\times(0,\infty)$.
For compactly supported step functions on these slots let
\[
 B(q)=\sum_g\int q(g,u)\frac{du}{u},\qquad
 R(q)=\sum_g\int q(g,u)\frac{du}{u^2},\qquad
 C_E(q)=\sum_{v\mid p,\ p<\infty}\frac{[E_v:\Q_p]}e C_v(q).
\]
We recall the finite and archimedean quadratic forms of
\cite[(5.2), (6.3), (6.17) and p.~145]{AS}.
At $v\mid p$ fix an embedding $E\hookrightarrow\overline{\Q}_p$
inducing $v$ and normalize the valuation by $\nu_v(p)=\log p$.
Write $u=p^a y$ with $1\le y<p$ and $a\in\mathbb Z$.
For fixed $y$ index the slots by $\xi=(g,a)$ and put
\[
 q_\xi=q(g,p^ay),\quad
 c(\xi)=(g^{-1}v,\mathrm{Fr}^{-a}\bar g),\qquad
 C_v(q)=\int_1^p\sum_{\{\xi,\xi'\}}q_\xi q_{\xi'}c_{\xi,\xi'}
                      \frac{dy}{y^2}.
\]
Here $\bar g$ is the induced embedding of the residue field
at $g^{-1}v$ into $\overline{\mathbb F}_p$ and $\mathrm{Fr}$
is the $p$-power map. Sum over unordered pairs of distinct
slots. For $\xi'=(g',a')$, with $e_v$ the ramification index,
\[
 c_{\xi,\xi'}=\begin{cases}
 0,& c(\xi)\ne c(\xi'),\\
 p^{-a}\nu_v(g\pi_w-g'\pi_w),& c(\xi)=c(\xi'),\ a=a',\\
 p^{-\max(a,a')}(\log p)/e_v,&c(\xi)=c(\xi'),\ a\ne a',
 \end{cases}
\]
where in the second case $\pi_w$ is a uniformizer at
$w=g^{-1}v=(g')^{-1}v$. At an unramified prime two distinct
embeddings have no equal-frequency contact. If the support
lies in $u_0\le u\le u_1$, $0<u_0<u_1$, a contact with
$a\ne a'$ requires $p\le p^{|a-a'|}\le u_1/u_0$.
Thus only finitely many primes contribute.

At infinity write the pieces of $q$ in the reciprocal variable
$x=1/u$ as intervals $J_i$ of lengths $m_i$ with automorphisms $g_i$
and values $q_i^*$. At each embedding with complex conjugation
$c$, the contribution to $2A_\Gamma$ from an interval $[z,y]$
of length $m_i=y-z$ is
\[
 (q_i^*)^2\big[-(\gamma_{\rm E}+\log(2\pi))m_i+
             y\log y-z\log z-m_i\log m_i\big].
\]
For each unordered pair $i<j$ add
\[
 -q_i^*q_j^*\int_{J_i}\!\int_{J_j}
 \left(\frac{\mathbf1_{g_i=g_j}}{|x-x'|}
       +\frac{\mathbf1_{g_i=cg_j}}{x+x'}\right)\,dx'\,dx .
\]
Average over the $e$ embeddings to get $2A_\Gamma(q)$.
Intervals for a fixed $g$ have disjoint interiors. For adjacent
intervals of lengths $a,b>0$ the singularity is integrable,
and
\[
 \int_0^a\!\int_0^b\frac{ds\,dt}{s+t}
 =(a+b)\log(a+b)-a\log a-b\log b .
\]
Thus subdivision of an interval of constancy leaves the form
unchanged. Put
\[
 W_E(q)=A_\Gamma(q)+\tfrac12D_E R(q^2)+B(q)R(q)/e-C_E(q).
\]
We use no sign assumption on $W_E$.

Start with $k$ independent lines of unit metric, one for
each packet. Packet $j$ has indicator functions $d_{jl}$ at
its leaves, with the same dyadic shares $c_l$ in every packet.
Write
\[
 q_j=\sum_l d_{jl},\qquad c_l=2^{-\lambda_l},\qquad
 \lambda_l\in\mathbb Z_{>0},\qquad \sum_l c_l=1 .
\]
At each slot the order level $a\ge1$ is the span of the lines
with $q_j\ge a$ there. A subspace receives the intersections
with these levels and a quotient receives their images.

Use the two-line comparison of \cite[\S9.3, pp.~183--184]{AS},
\[
 (x,y)\longmapsto(x,y-x),\qquad
 (a,b)\longmapsto(\min(a,b),\max(a,b)).
\]
The two outputs have unit metrics. In independent constructions
we may select one output from each and refine their direct sum.
The comparisons preserve volume on every positive level
\cite[(9.20)--(9.21)]{AS}.

Let $F,z_1,\ldots,z_b$ be the final scalar orders, including
any zero orders. The coordinate changes are integral and
unimodular, so the initial lines in these coordinates give
a basis $L_1,\ldots,L_k$. By \cite[Lemma~9.10]{AS} the unit
vectors of the final scalar blocks lift to a triangularization
in the sense of \cite[Definition~8.1]{AS}.
At each slot the multiset of positive orders is preserved, so
\[
 \sum_j R(q_j^2)=R(F^2)+\sum_h R(z_h^2).
\]
All blocks are admissible by \cite[Definition~8.3]{AS}.
Use the standard Hermitian metric in the final coordinates,
the unit flag on every scalar block and weights zero.
For a block $h$ of order $z$ the data in \cite[(8.3)]{AS}
and \cite[Lemma~6.18(a)]{AS} become
\[
 G_h=S_v=0,\qquad
 \text{local volume}=C_v(z),\qquad
 \Delta_h B_h=R(z)B(z)/e .
\]
The integrated log determinant vanishes by volume preservation
and the unit metrics. Put
\[
 \mathcal D=\sum_j\left(\sum_l W_E(d_{jl})/c_l-W_E(q_j)\right).
\]
Apply \cite[Theorem~8.4, (8.3), pp.~145--146]{AS}.
The packet terms sum to
$\mathcal D+\sum_j(A_\Gamma(q_j)+D_E R(q_j^2)/2)$.
Moving the contact sums of the $z_h$ to the right therefore gives
\begin{align}
 C_E(F)&\le B(F)R(F)/e+\tfrac12 D_E R(F^2)
 +\mathcal D+\sum_h W_E(z_h)\notag\\
 &\quad+\sum_j A_\Gamma(q_j)-\sum_h A_\Gamma(z_h)
       +(\log\Lambda)\sum_j R(q_j),\label{asscalar}
\end{align}
where $\Lambda\ge1$ bounds $\sqrt{k}\|L_j\|$ at every embedding.
Indeed the last sum in (8.3) is at most
$(\log\Lambda)\sum_j R(q_j)$ with this choice.

\emph{A separate line for each interval and embedding.}
Take $E_0=L(\sqrt{-1})$ and a sufficiently large odd prime $\ell$
unramified in $E_0$. Put $E=E_0(\zeta_\ell)$.
Since $\Phi_\ell(X+1)$ is Eisenstein at every prime of
$E_0$ above $\ell$, we have
\[
 s=[E:L]=[E_0:L](\ell-1),\qquad e=ms .
\]
For each $i$ and each lift $g$ of $\tau_i$ to $E$, write
\[
 I_i=[e^{t_i},e^{t_i+b_i}),\qquad
 S_{ig}(g',u)=\mathbf1_{g'=g}\mathbf1_{I_i}(u).
\]
Choose a fixed interval $[u_-,u_+)\subset(0,\infty)$,
$0<u_-<u_+<\infty$, containing the $I_i$ and partition it at
their endpoints. Take $\ell$ large enough that $(\ell-1)u_->2u_+$.
Fix integers $N,J\ge1$ and put
\[
 w_i=\lfloor N n_i\rfloor,\qquad
 Z=\min\{2^k:k\in\mathbb N,\ 2^k\ge\max(2,\max_i w_i)\}.
\]
In particular $Z=O(N)$. The general construction in
\cite[Lemma~9.11]{AS} allows two orders on each of the two
cyclotomic fibers. Here the prescribed order is supported on
one interval at one automorphism. We give a construction with
one carry and $Z$ equal shares $1/Z$.
For a function $D$ with values in $\{0,1\}$, the packet of order $aD$ with
$0\le a\le Z$ integral has $a$ marked leaves equal to $D$
and all others zero. Its contribution to $\mathcal D$ is
\[
 aZ W_E(D)-a^2 W_E(D)=a(Z-a)W_E(D).
\]

\emph{Construction for one interval and one automorphism.}
Fix $(i,g)$ and write $S=S_{ig}$, $I_i=[A,B')$ and
$g(\zeta_\ell)=\zeta_\ell^h$. The two fibers over $h,-h$
are the two sides in \cite[p.~185]{AS}. On the first side
the prescribed order $w_i S$ can be positive only at $g$,
independently of frequency. On the opposite side it vanishes.

For $g'(\zeta_\ell)=\zeta_\ell^{h'}$ choose the shift
$\theta_{h'}=\{c h'/\ell\}$ with $ch\equiv-1\bmod\ell$.
Set
\[
 U+V=1/(\ell A),\quad U=1/(\ell B'),\qquad
 D(g',u)=\mathbf1_{u<X}\big(
 \lfloor (U+V)u+\theta_{h'}\rfloor
 -\lfloor Uu+\theta_{h'}\rfloor-\lfloor Vu\rfloor\big)
\]
with a common cutoff $X>u_+$. This is the construction in
\cite[(9.14) and proof of Corollary~9.8]{AS}.
The expression in parentheses is
$\lfloor\{Uu+\theta_{h'}\}+\{Vu\}\rfloor\in\{0,1\}$.
For $j\in\{1,\ldots,\ell-1\}$ representing $-ch'$ one has
$\theta_{h'}=1-j/\ell$. The three integer parts have first jumps
at $jA,jB',1/V$, respectively, with $1/V>\ell A$.
The first two jump again at $(j+\ell)A,(j+\ell)B'$.
Thus $D$ vanishes below $u_-$. The choices $j=1,\ell-1$ give, for $u<(\ell-1)u_-$,
\[
 D(g',u)=
 \begin{cases}
 \mathbf1_{I_i}(u)&h'=h,\\
 0&h'=-h .
 \end{cases}
\]
In particular $S\le D$. Apply \cite[Lemma~9.6, (9.14)]{AS}
with $M=\ell$, $d'=d$ and $w=S$. The slopes $U,V$ are positive,
$c$ is integral, and $S$ is a fixed step function of compact
support. It need not be constant on a cyclotomic fiber.
Thus for fixed $\ell$ as $X\to\infty$,
\[
 W_E(D)\longrightarrow0,\qquad
 \langle D,S\rangle_{W_E}\longrightarrow0
\]
where the pairing is the polarization of $W_E$.

Start with the packet $ZS$. For $0\le j\le J$ put
\[
 a_j=Z-\lfloor j(Z-w_i)/J\rfloor,\qquad
 0\le\Delta_j=a_{j-1}-a_j\le1+Z/J\quad(j\ge1).
\]
Thus $a_0=Z$ and $a_J=w_i$. At step $j$ compare the current
line with a new packet $a_jD$. Keep the minimum and set the
maximum aside. Since $S\le D$ and $a_j\le a_{j-1}$,
\[
 \min(a_{j-1}S,a_jD)=a_j S,\qquad
 z_j=\max(a_{j-1}S,a_jD)=a_jD+\Delta_j S .
\]
The continuing line ends with order $w_i S$. Its initial packet
contributes zero to $\mathcal D$, and $a_j(Z-a_j)W_E(D)\to0$
at fixed $\ell,J,N$. Moreover
\[
 W_E(z_j)=a_j^2 W_E(D)+2a_j\Delta_j\langle D,S\rangle_{W_E}
               +\Delta_j^2W_E(S),
\]
so
\[
 \lim_{X\to\infty}\sum_{j=1}^J W_E(z_j)
 =W_E(S)\sum_j\Delta_j^2=O_\ell\big(J(1+N/J)^2\big).
\]

For the archimedean contribution use \cite[(5.2), (9.23)]{AS}.
For the two input orders $a,b$ write $m_*=\min(a,b)$ and
$M_*=\max(a,b)$. At any two slots $x,y$, setting $r=a-b$ gives
\[
 m_*(x)m_*(y)+M_*(x)M_*(y)-a(x)a(y)-b(x)b(y)
 =\tfrac12\bigl(|r(x)r(y)|-r(x)r(y)\bigr).
\]
In particular the diagonal terms cancel. Only pairs with
$r(x)r(y)<0$ contribute to the difference. Here
\[
 a_{j-1}S-a_jD=\Delta_j S-a_j(D-S),\qquad S(D-S)=0 .
\]
The contribution vanishes if $a_j\Delta_j=0$.
At an embedding $\iota$ only $g$ and $c_\iota g$
can interact with $g$, where $c_\iota$ is complex conjugation
at $\iota$. They lie over $h,-h$, respectively.
On either fiber a contributing point of $D-S$ at one of these
automorphisms has frequency $v\ge(\ell-1)u_->2u$ for $u\in I_i$.
With measure $du/u\,dv/v$ the two kernels satisfy
\[
 \frac1{2|u-v|}+\frac1{2(u+v)}\le\frac2v .
\]
Thus the contribution at this step is at most
\[
 2a_j\Delta_j\int_A^{B'}\frac{du}{u}
      \int_{(\ell-1)u_-}^\infty\frac{dv}{v^2}
 \ll a_j\Delta_j/\ell .
\]
The implied constant depends only on the fixed intervals.
Since
\[
 \sum_j a_j\Delta_j\le Z\sum_j\Delta_j=Z(Z-w_i)\le Z^2,
\]
the total is $O(N^2/\ell)$, independently of $J,X$ and of the
subdivision by other endpoints.

\emph{Combining the lines.}
Use separate packet lines for distinct $(i,g)$. Their
prescribed outputs have disjoint supports. In successive
comparisons of these outputs retain the maximum. Every minimum
is zero and the last maximum is
\[
 F=\max_{i,g} w_i S_{ig}=\sum_{i,g} w_i S_{ig}.
\]
The $z_h$ in \eqref{asscalar} now enumerate
the blocks set aside in all these constructions, together with
any zero minima. The additional coordinate maps
have norm at most two each and preserve all positive-level volumes.
For fixed $\ell,J$ the number of lines and the coordinate norms
are bounded independently of $N,X$. Since $0\le q_j\le Z$ and
$q_j$ vanishes below $u_-$,
\[
 R(q_j)\le eZ\int_{u_-}^\infty\frac{du}{u^2}
 =\frac{eZ}{u_-}=O_{\ell,J}(N).
\]
The constants may depend on the fixed list and $E_0$.

Compute the archimedean terms in \eqref{asscalar} before
combining the prescribed lines. Telescoping gives
\[
 \sum_j A_\Gamma(q_j)-\sum_h A_\Gamma(z_h)
 = \sum_{i,g} w_i^2 A_\Gamma(S_{ig})
   +\sum_{i,g}\mathcal A_{ig},
\]
where $\mathcal A_{ig}$ is the sum of $A_\Gamma$ on the inputs
minus its sum on the outputs for $(i,g)$, including the prescribed
line among the outputs. The zero minima contribute nothing.
The sum $\sum_{i,g}w_i^2 A_\Gamma(S_{ig})$ must be retained
since $A_\Gamma(F)$ also contains cross terms.

There are $s$ constructions for each original interval.
Divide \eqref{asscalar} by $sN^2$ and take the limits in the
order $X\to\infty$, $N\to\infty$, $J\to\infty$ at fixed $\ell$.
After the cutoff limit the error is bounded by
\[
 O_{\ell,J}(1/N)+O_\ell\big(J(1/N+1/J)^2\big)+O(1/\ell)
\]
from the metric, the blocks set aside and the archimedean
term, respectively. Its upper limit as $N\to\infty$ is
$O_\ell(1/J)+O(1/\ell)$.
Set $q(g,u)=f_{g|_L}(\log u)$. The terms involving $F/N$
converge to those with $q$, since on this fixed partition
all their quadratic forms have finitely many coefficients.
Thus
\begin{equation}\label{aslimit}
 \frac{C_E(q)-D_E R(q^2)/2}{s}\le
 \frac{B(q)R(q)}{es}
  +\frac1s\sum_{i,g} n_i^2 A_\Gamma(S_{ig})+O(1/\ell).
\end{equation}

\emph{Descent and normalization.}
Put $q_L(\tau,u)=f_\tau(\log u)$, so that
$q(g,u)=q_L(g|_L,u)$. Write $R_L$ for the sum defining $R$
with indices in $G$. We prove the following lower bound
directly for real heights. For the contact comparison with
integral orders see \cite[Lemma~10.3]{AS}.
\begin{equation}\label{descendcontacts}
 \frac{C_E(q)-D_E R(q^2)/2}{s}
 \ge P(f)-\tfrac12D_L R_L(q_L^2).
\end{equation}
Fix $v\mid p$ of $E$, put $w=v|_L$ and write $I$ for inertia
in $\operatorname{Gal}(E_v/\Q_p)$. For $j\ge1$ the component
test gives
\[
 c(g,a-j)=c(g',a)
 \quad\Longleftrightarrow\quad
 g'g^{-1}\in\mathrm{Frob}_v^j I,
\]
where $\mathrm{Frob}_v$ is any lift of arithmetic Frobenius.
For $p>K$ every element of this coset restricts to
$\mathrm{Frob}_w^j$ in $L$. Each $\tau$ has $s$ lifts $g$.
For each $g$ the $|I|=e_v$ choices of $g'$ cancel the factor
$1/e_v$ in the contact. Each unordered pair occurs once in this
orientation. With $u=p^a y$ we have $p^{-a}dy/y^2=du/u^2$.
Summing over $a$ and then putting $u=e^t$ gives, for this $p,j$
at $v$, the contribution
\[
 s\log p\sum_{\tau\in G}\int_{\R}
 f_\tau(t-j\log p)f_{\mathrm{Frob}_w^j\tau}(t)e^{-t}\,dt .
\]
The weights $[E_v:\Q_p]/e$ above $w$ sum to $[L_w:\Q_p]/m$.
Averaging thus gives the class probabilities $s_p$, and summing
over $p>K,j\ge1$ gives $sP(f)$.

At every $p$ retain also the pairs of equal exponent with
$g'=\sigma g$, $1\ne\sigma\in H=I\cap\operatorname{Gal}(E_v/L_w)$.
They have the same restriction to $L$. Write $\delta_v,\delta_w$
for the different valuations over $\Q_p$ with $\nu_v(p)=\log p$.
For a uniformizer $\pi$ of $E_v$,
\[
 \sum_{1\ne\sigma\in H}\nu_v(\pi-\sigma\pi)
 =\nu_v(\mathfrak D_{E_v/L_w})=\delta_v-\delta_w .
\]
Indeed the extension over its maximal unramified intermediate
field is totally ramified with group $H$. Its integers are
generated over that field's integers by any uniformizer.
The derivative formula and transitivity of the different give
the equality \cite[Chs.~II--III]{SerreLF}, also in wild ramification.
For each $g$ take $\pi=g\pi_{g^{-1}v}$. The sum over $g,\sigma$
counts each pair twice. Its contribution at $v$ is therefore
$s(\delta_v-\delta_w)R_L(q_L^2)/2$. The norm of the different gives
\[
 \sum_p\sum_{v\mid p}\frac{[E_v:\Q_p]}e
    (\delta_v-\delta_{v|_L})=D_E-D_L .
\]
Since the omitted contacts are nonnegative, we obtain
\[
 C_E(q)\ge sP(f)+\tfrac{s}{2}(D_E-D_L)R_L(q_L^2).
\]
Now $R(q^2)=sR_L(q_L^2)$ gives \eqref{descendcontacts}.
Finally,
\[
 B(q)=s I_0(f),\quad R(q)=s I_1(f),\quad
 R_L(q_L^2)=\sum_i(1-e^{-b_i})n_i^2 e^{-t_i},\quad
 \frac{B(q)R(q)}{es}=M(f).
\]

Fix $i$ and put $y=e^{-t_i}$, $r=e^{-b_i}$ and $d=1-r$.
The reciprocal-frequency interval for $S_{ig}$ has endpoints
$ry,y$ and length $dy$. By the subdivision identity in
\cite[\S5.1, (5.2) and p.~145]{AS}, with $G_0(x)=x\log x$,
\[
\begin{aligned}
 2A_\Gamma(S_{ig})
 &= (1-\gamma_{\rm E}-\log(2\pi\exp(1)))dy+
    G_0(y)-G_0(ry)-G_0(dy)\\
 &= y\left[-(\gamma_{\rm E}+\log(2\pi))d-r\log r-d\log d\right].
\end{aligned}
\]
There is no conjugate pair since $c_\iota g\ne g$ at every embedding $\iota$.
Since $-r\log r=d b_i/(e^{b_i}-1)$ and each $\tau_i$ has $s$ lifts,
\[
 \frac{1}{s}\sum_{g|_L=\tau_i} A_\Gamma(S_{ig})
 +\tfrac12 D_L dy=e^{-t_i} C_L(b_i).
\]
Combine \eqref{aslimit} and \eqref{descendcontacts} and let
$\ell\to\infty$ to obtain \eqref{rectineq}.
\end{proof}

\begin{corollary}\label{altU}
Every finite Galois extension $L/\Q$ satisfies $\mathcal U_L$.
\end{corollary}
\begin{proof}
At each width $\beta$ fix $c_1=\beta$, $C_1=\max(1,C_L(\beta))$
and any $K$ as above. For every sufficiently large $T$ take
\[
 \eta=\beta/\lceil e^T\rceil,\quad h_0=1,\qquad
 \phi_{\tau,b,n}=\phi_n=n\mathbf1_{[0,\beta)}.
\]
The cells partition $[0,\beta)$ exactly, and
$\int\phi_n=\beta n$. For the admissible heights,
$\log n\ge\epsilon T\ge1$ once $T$ is large. The separation
in \eqref{alpQ} permits \eqref{rectineq} for every selection,
and $\eta\le e^{-T}$ gives \eqref{altuniform}.

For comparison, let $\Pi$ include all unramified primes as in
\cite[ART~2, Theorem~2.3.1]{Nelson}. Put $g_\tau(u)=e^{-u/2}f_\tau(u)$.
Translation by $j\log p$ and permutation of $\tau$ preserve the
sum of squared $L^2$ norms. By Cauchy--Schwarz,
\[
\begin{aligned}
 0\le\Pi(f)-P(f)
 &\le \sum_{p\le K}\log p\sum_{j\ge1}p^{-j/2}
             \sum_\tau\|g_\tau\|_2^2\\
 &= (1-e^{-\beta})\sum_{p\le K}\frac{\log p}{\sqrt p-1}
                  \sum_i n_i^2 e^{-t_i}.
\end{aligned}
\]
Here the last equality uses disjointness for each $\tau$.
Increasing $C_1$ by the fixed coefficient gives the stated
bound for $\Pi$ as well.
\end{proof}

\subsection{A one-sided explicit formula}\label{altEF}

We record the one-sided explicit formula used in Sections~\ref{altgauss}
and~\ref{altsplit}. Keeping the prime powers together will allow us to
apply it to both $\zeta_{\Q}$ and $\zeta_L$.

For a finite-order Hecke character $\psi$ of a number field
$F$ write
\[
 -\frac{L_\psi'}{L_\psi}(s)
 =\sum_{p,j\ge1} b_\psi(p,j)(\log p)p^{-js}
 \qquad(\Re s>1),
\]
where $p$ runs over rational primes. Set
$\delta_\psi=\mathbf1_{\psi=1}$. For the trivial character,
$L_\psi=\zeta_F$, we also write $b_F(p,j)=b_\psi(p,j)$.
Let $D$ be continuous with compact support in $(0,\infty)$.
Suppose its transform satisfies
\[
 \Phi(z)=\int_{\R}D(v)e^{zv}\,dv
 \ll_D (1+|\Im z|)^{-2}\qquad(|\Re z|\le1/2).
\]
Then
\begin{equation}\label{scalarEF}
\begin{aligned}
 &\sum_{p,j\ge1}\frac{\log p}{p^{j/2}}b_\psi(p,j)D(j\log p)
 -\delta_\psi\big(\Phi(1/2)+\Phi(-1/2)\big)\\
 &\qquad =-\sum_{\rho_\psi}\Phi(\rho_\psi-1/2)
   +O_\psi\left(\int_{\R}\log(3+|t|)|\Phi(it)|\,dt\right).
\end{aligned}
\end{equation}
Here $\rho_\psi$ runs over the nontrivial zeros with multiplicity
of the primitive Hecke function. We use primitive coefficients,
including the local factors at the ramified primes.

Write $\Lambda_\psi=G_\psi L_\psi$ with
$G_\psi(s)=(|\operatorname{disc} F|\,N\mathfrak f_\psi)^{s/2}
\gamma_\psi(s)$, where $\mathfrak f_\psi$ is the conductor and
$\gamma_\psi$ the product of archimedean factors. This excludes
the pole-clearing polynomial. We use \cite[(2-3)--(2-8) and Lemma~2.1]{TZzero} and
\cite[\S5, (5.5)--(5.9) and Lemma~5.4]{LO}.
The last term in \eqref{scalarEF} is precisely
\[
 \frac1{2\pi}\int_\R\Phi(it)\left(
 \frac{G_\psi'}{G_\psi}(1/2+it)+
 \frac{G_{\bar\psi}'}{G_{\bar\psi}}(1/2-it)\right)\,dt .
\]
For smooth $D$ shift the integral of
$\Phi(s-1/2)\Lambda_\psi'(s)/\Lambda_\psi(s)$ from $\Re s=2$
to $\Re s=-1$. Reflect the second line by the functional
equation. The prime terms for the conjugate character vanish
since $D(-j\log p)=0$. The endpoint poles give the two
evaluations of $\Phi$, and we can move the conductor and gamma
terms to the central line, where Stirling's expansions
\cite[(5.11.1)--(5.11.3)]{DLMF} give the stated bound.

To justify the shift, apply the Hadamard product
\cite[Ch.~5, Theorem~5.1]{SteinShakarchi} to
$(s(s-1))^{\delta_\psi}\Lambda_\psi(s)$. Taking real parts of
its logarithmic derivative at $2+it$ gives
\[
 \sum_{\rho_\psi}
 \frac{2-\Re\rho_\psi}{(2-\Re\rho_\psi)^2+(t-\Im\rho_\psi)^2}
 \ll_\psi \log(3+|t|).
\]
Thus the number of ordinates in $[t,t+1]$ is
$O_\psi(\log(3+|t|))$. In each such interval choose a height
at distance $\gg_\psi1/\log(3+|t|)$ from every ordinate.
On the corresponding horizontal segment subtract the logarithmic
derivative at the right endpoint. For $s=\sigma+it$ on the
segment and $|t-\Im\rho_\psi|\ge1$,
\[
 \left|\frac1{s-\rho_\psi}-\frac1{2+it-\rho_\psi}\right|
 \le\frac3{(t-\Im\rho_\psi)^2}.
\]
Summing this tail and using the separation for the remaining
zeros bounds the logarithmic derivative by
$O_\psi(\log^2(3+|t|))$.

For continuous $D$ convolve with smooth probability kernels
supported in shrinking neighborhoods of zero. For small enough
supports the convolved tests still vanish on $(-\infty,0]$.
Their transforms acquire uniformly bounded factors on the strip.
Uniform convergence of the tests and dominated convergence in
the zero sum and the archimedean integral prove \eqref{scalarEF}.

\section{Two translates and the critical line}\label{altgauss}

We need only two translates of the tests in $\mathcal U_L$.
Their shapes may change with the scale. At each scale the
same pair must work for all group elements and separations,
so that the two explicit formulas below have the same kernel.
The mesh bound in \eqref{altuniform} lets us pass from grid
points to a real interval.

\begin{proposition}\label{alpheat}
Fix $L/\Q$. For each target $z_*$ with $|\Re z_*|\le1/2$,
suppose there are a cutoff $K$ covering the ramified primes,
$0<B\le1/10$, $0<\epsilon<1/16$ and a sequence $U\to\infty$
with parameters satisfying
\[
 \begin{aligned}
 &R\to\infty,\qquad R\le U/4,\qquad \log U=o(R),\\
 &0<\eta\le e^{-2R},\qquad n_0=\lceil e^{2\epsilon U}\rceil,\qquad
 n_1=\lceil n_0e^{R/2}\rceil .
 \end{aligned}
\]
Suppose there are test functions $0\le\phi_i\le1$ for $i=0,1$,
supported in $[0,B]$, constant on the half-open cells of
mesh $\eta$, such that
\[
 \left|\int \phi_i(u)e^{(-1/2+(-1)^{1-i} z_*)u}\,du\right|
 \ge c_*>0 .
\]
At each scale keep them fixed for all $c\in G$ and
$x\in\eta\mathbb N\cap[R/2-1,3R/2+1]$. Put
\[
 f_\tau(u)=
 \mathbf1_{\tau=1_G}n_0\phi_0(u-s_0)
 +\mathbf1_{\tau=c}n_1\phi_1(u-x-s_1),
\]
where $s_i$ are independent uniform points of
$\eta\mathbb N\cap[0,\lambda]$. Suppose for all sufficiently
small fixed $0<\lambda<B$ that
\begin{equation}\label{alpheatpair}
 \mathbb E(P(f)-M(f))\le C U(n_0^2+n_1^2e^{-x}).
\end{equation}
All fixed constants and the cutoff $K$ may depend on $z_*$,
with $C$ also allowed to depend on $\lambda$, independently
of $U,c,x$. Then all nontrivial zeros of $\zeta_L$ lie on the
critical line.
\end{proposition}
\begin{proof}
\emph{A common transform.}
Write $p_i=\mathbb E\phi_i(\cdot-s_i)$,
$g_i(u)=e^{-u/2}p_i(u)$ and
\[
 \mathcal L g(z)=\int_\R g(u)e^{zu}\,du,\qquad
 H(z)=\mathcal L g_0(-z)\mathcal L g_1(z).
\]
Each $p_i$ takes values in $[0,1]$ and is supported in $[0,2B]$.
For $A=1+\lfloor\lambda/\eta\rfloor$ the moving average satisfies
\[
 p_i(u)-p_i(u-\eta)=\frac{\phi_i(u)-\phi_i(u-A\eta)}A,
\]
so $\operatorname{Var}(p_i)\ll(1+B/\eta)/A\ll_B1+1/\lambda$.
At the target the two transforms acquire the factors
$\mathbb E e^{(-1/2\pm z_*)s_i}$, each of modulus at least
$1/2$ for sufficiently small fixed $\lambda$. Thus uniformly in $U$,
\[
 |H(z_*)|\gg_{z_*}1,\qquad
 |H(z)|\ll_{\lambda}(1+|\Im z|)^{-2}\quad (|\Re z|\le1/2)
\]
by integration by parts. We allow $H$ to depend on $U$.

\emph{Two scalar explicit formulas.}
Write
\[
 b=n_0n_1 e^{-x/2},\qquad
 D_x(v)=\int g_0(u)g_1(u+v-x)\,du,\qquad
 \Phi_x(z)=e^{xz}H(z).
\]
The substitution $w=u+v-x$ gives $\mathcal L D_x=\Phi_x$.
The continuous function $D_x$ is supported in
$[x-2B,x+2B]\subset(0,\infty)$. Since $2B<\log 2$, a prime
power can only shift the first translate to the second.
The first group element is $1_G$. By independence,
\[
 \frac{\mathbb E P(f)}b
 =\sum_{p>K,\,j\ge1}\frac{\log p}{p^{j/2}}
 a_{p,j}(c)D_x(j\log p),\qquad
 a_{p,j}(c)=\sum_{\sigma^j=c}s_p(\sigma).
\]
Indeed at $v=j\log p$ the weight is
\[
 e^{-u-v}p_0(u)p_1(u+v-x)
 =e^{-(x+v)/2}g_0(u)g_1(u+v-x).
\]
In $M(f)$ the two cross terms correspond to $z=\pm1/2$, giving
\[
 \mathbb E M(f)
 =\frac bm\big(\Phi_x(1/2)+\Phi_x(-1/2)\big)
 +O(n_0^2+n_1^2e^{-x}).
\]

For $F=\Q,L$ set
\[
 Z_F(x)=-\sum_{\rho_F} H(\rho_F-1/2)e^{x(\rho_F-1/2)} .
\]
For $p>K$ of residue degree $f_p$ in $L$ there are $m/f_p$
prime ideals of norm $p^{f_p}$. Hence
\[
 \sum_c a_{p,j}(c)=1,\qquad
 m a_{p,j}(1_G)=m\mathbf1_{f_p\mid j}=b_L(p,j).
\]
Apply \eqref{scalarEF} to $\zeta_\Q$ and $\zeta_L$.
The decay of $H(it)$ bounds the integral error by $O(1)$
uniformly in $x,U$. At each of the finitely many omitted
primes only $O_B(1)$ powers contribute, with bounded total.
Write
\[
 \mathcal E_c(x)=\mathbb E(P(f)-M(f))/b,\qquad
 \mathcal R_x=(n_0^2+n_1^2e^{-x})/b\ge2 .
\]
The two identities and their difference are
\begin{equation}\label{altproj}
 \begin{aligned}
 \sum_{c\in G}\mathcal E_c(x)&= Z_\Q(x)+O(\mathcal R_x),\\
 \mathcal E_{1_G}(x)&=m^{-1}Z_L(x)+O(\mathcal R_x),\\
 \sum_{c\ne1_G}\mathcal E_c(x)&=Z_\Q(x)-m^{-1}Z_L(x)+O(\mathcal R_x).
 \end{aligned}
\end{equation}
The subtraction precedes any use of the one-sided inequality.
For each main term $Z$ on the right of \eqref{altproj}, summing
\eqref{alpheatpair} over the corresponding group elements gives
\begin{equation}\label{alpheatwindow}
 Z(x)\le C' U e^{|x-R|/2}
\end{equation}
since
\[
 \frac{n_0^2+n_1^2e^{-x}}b
 =\frac{n_0}{n_1}e^{x/2}+\frac{n_1}{n_0}e^{-x/2}
 \asymp e^{|x-R|/2}.
\]
Conjugation makes the sums real. The decay of $H$ and the
unit interval count bound their absolute sums by $O(e^{|x|/2})$
for all real $x$. On $[R/2,3R/2]$, rounding to the nearest
mesh point changes $x$ by $\Delta$ with $|\Delta|\le\eta$.
Since $|e^{z\Delta}-1|\ll\min(1,\eta|z|)$ for $|\Re z|\le1/2$,
the change in each sum is
\[
 O\left(e^{3R/4}\sum_{j\ge0}
 \frac{\log(3+j)}{(1+j)^2}\min(1,\eta(1+j))\right)
 =O\left(e^{3R/4}\eta\log^2(3/\eta)\right)=o(1).
\]
Hence \eqref{alpheatwindow} holds throughout that real interval
after increasing $C'$.

\emph{Averaging and isolation.}
Fix $0<\nu<1/100$ and $H_1>0$. For $|h|\le H_1$ take
$Y\sim N(R+h,2\nu R)$, with variance $2\nu R$. By
Cauchy--Schwarz and the Gaussian tail bound, the contribution
to $\mathbb E Z(Y)$ from $Y\notin[R/2,3R/2]$ is
\[
 O\left((\mathbb E e^{|Y|})^{1/2}
          \Pr(|Y-R|>R/2)^{1/2}\right)
 \ll_{\nu,H_1}
 \exp\left(\left(\frac{1+\nu}2-\frac1{32\nu}\right)R\right)
 \ll e^{-R}.
\]
Inside use $\mathbb E e^{|Y-R|/2}\le2e^{H_1/2+\nu R/4}$.
The Gaussian transform \cite[Ch.~5, Theorem~1.4, p.~138]{Fourier} gives
$\mathbb E e^{zY}=\exp((R+h)z+\nu R z^2)$, first on the
imaginary axis and then by analytic continuation. Absolute
summability against the Gaussian justifies integration
term by term. Uniformly on the chosen $h$ interval,
\begin{equation}\label{alpheatbound}
 \begin{aligned}
 \mathbb E Z(Y)&\le C''U e^{\nu R/4},\\
 S_F(h):=\mathbb E Z_F(Y)&=
 -\sum_{\rho_F}H(z)e^{R(z+\nu z^2)+hz},\qquad z=\rho_F-1/2 .
 \end{aligned}
\end{equation}
Thus $S_\Q$, $S_L/m$ and $S_\Q-S_L/m$ all have the same
upper bound. The simultaneous tests are essential here.

We use the affine dependence on the Gaussian parameter as in
the proof of \cite[Lemma~3.5]{OAI}. Here the test functions may
vary with the mesh, and we need both projections at once.

Suppose that some nontrivial zero $1/2+z$ of $\zeta_\Q$
has $\Re z>0$. For $z=a+it$ write
\[
 \sigma_z(\nu)=\Re(z+\nu z^2)=a+\nu(a^2-t^2).
\]
For all sufficiently small $\nu>0$,
$\sigma=\max_z\sigma_z(\nu)>\nu/4$ over the nontrivial zeros.
Indeed $\sigma_z(\nu)>\nu/4$ for the given zero when $\nu$ is small,
and $\sigma_z(\nu)\to-\infty$ uniformly as $|t|\to\infty$
at fixed $\nu$. Avoid the countably many intersections of
distinct affine functions $\sigma_z$. Identical functions
have the same $a$ and $t^2$. Since the alternating series
excludes real zeros in $(0,1)$, the maximum occurs at one
conjugate pair, separated by a positive gap from the rest.

Use a leading $z_*=a+it$ as the fixed target above and take
$H_1=2\pi/|t|$. With $d$ its multiplicity the pair contributes
to $S_{\Q}(h)$ the quantity
\[
 -2d e^{\sigma R+ah}|H(z_*)|
 \cos\big(R\Im(z_*+\nu z_*^2)+th+\arg H(z_*)\big).
\]
At each scale choose $0\le h\le H_1$ making the cosine $-1$.
The gap and the uniform summability of the absolute weights
bound the remaining terms by $O(e^{(\sigma-\delta)R})$ for
some fixed $\delta>0$. Thus \eqref{alpheatbound} gives
\[
 e^{\sigma R}\ll S_\Q(h)\ll U e^{\nu R/4},
 \qquad (\sigma-\nu/4)R\le\log U+O(1),
\]
contrary to $\log U=o(R)$. Reflection gives the critical line
for $\zeta_\Q$.

For any new fixed target all the $z$ occurring in $S_\Q$ are
imaginary, so $S_\Q(h)=O(1)$ uniformly on $|h|\le H_1$.
Apply the upper bounds in \eqref{alpheatbound} for $S_L/m$
and $S_\Q-S_L/m$ to get
\[
 S_\Q(h)-C''U e^{\nu R/4}\le S_L(h)/m\le C''U e^{\nu R/4}.
\]
If $\zeta_L$ has a zero to the right of the line, repeat the
maximization for its zeros, choosing $\nu$ and then $z_*$.
A leading conjugate pair gives the same contradiction. For a
single real leading zero, $|H(z_*)|\gg_{z_*}1$ gives
$|S_L(0)|\gg e^{\sigma R}$, contradicting the two-sided
bound. Reflection completes the proof.
\end{proof}

\begin{corollary}\label{altline}
For every finite Galois $L/\Q$, the property $\mathcal U_L$
implies that every nontrivial zero of $\zeta_L$ lies on the
critical line.
\end{corollary}
\begin{proof}
Given $z_*$ choose $0<\beta\le1/10$ with
$\beta|\Im z_*|\le\pi/3$. Apply $\mathcal U_L$ with
$\epsilon=\delta=1/32$. At the resulting scales set
$U=T$, $R=U^{1/3}$ and $B=\beta$. For large $U$,
\[
 \eta\le e^{-h_0 U}\le e^{-2R},\qquad
 e^{\epsilon U}\le n_0\le n_1\le e^{0.9U}.
\]
For $\phi_i=\phi_{n_i}/n_i$ we have
\[
 \Re\int \phi_i(u)e^{(-1/2\pm z_*)u}\,du
 \ge \tfrac12 e^{-\beta}\int\phi_i(u)\,du
 \ge \tfrac12 e^{-\beta} c_1.
\]
The two starts have separation at least $R/2-1-\lambda>B$
and both intervals end no later than $3R/2+1+\lambda+B<U$ for large
$U$. Their test functions are unchanged by the shifts and the choice
of $c$. In \eqref{alpQ} the diagonal coefficients are $O(U)$
and
\[
 e^{\epsilon U}(1+I_1(f))
 \le e^{\epsilon U}\big(1+\beta(n_0+n_1 e^{-x})\big)
 \le (1+\beta)n_0^2+\beta n_1^2 e^{-x}.
\]
Taking expectations gives \eqref{alpheatpair}.
Proposition~\ref{alpheat} applies. In particular the width
may be chosen after a leading zero is selected, and no
uniformity as $|\Im z_*|\to\infty$ is required.
\end{proof}

\section{From Frobenius correlations to individual orders}\label{altsign}

We adapt the nonnegative character test of Alp\"oge and his
collaborator, as described by Nelson \cite[ART~1, Problem~1.4.3,
and ART~3, Definition~3.3.1]{Nelson}. We use \eqref{alpQ} on
half-unit intervals, since each prime-power translation has length
at least $\log 2>1/2$.

\begin{theorem}\label{alpbridge}
Suppose the nontrivial zeros of $\zeta_L$ lie on the critical
line and \eqref{alpQ} holds with the quantifiers above.
Every nontrivial irreducible Artin function for $L/\Q$ is entire.
If these two inputs hold for all finite Galois $L/\Q$, the
conclusion holds over every number field.
\end{theorem}
\begin{proof}
\emph{The explicit formula.}

By Section~\ref{prelim} all open-strip orders are supported on
the line. We have
\[
 d_\chi(y)=\ord_{1/2+iy}L(s,\chi),\qquad
 \sum_{\chi\in\operatorname{Irr}G}\sum_{j\le y<j+1}|d_\chi(y)|
 \ll_L\log(3+|j|)\quad(j\in\mathbb Z)
\]
by the fixed Hecke factorizations. For each Hecke function
take the logarithmic derivative of the Hadamard product of
the completion, multiplied in the principal case by $s(s-1)$.
Taking real parts at $2+it$ and using absolute convergence
and Stirling's formula gives
\[
 \sum_{\rho}
 \frac{2-\Re\rho}{(2-\Re\rho)^2+(t-\Im\rho)^2}
 \ll_L\log(3+|t|).
\]
For $|t-\Im\rho|\le1$ the summand is at least $1/5$.
Weighting the resulting counts by the absolute values of
the Brauer coefficients bounds the absolute orders of the
quotients.

For the signed explicit formula compare
\cite[ART~4, Proposition~4.1.1]{Nelson}. We derive it with
the normalization and omitted primes of Section~\ref{prelim}.

Extend $P,M$ by their integrals to real functions of bounded
variation and compact support in $\R$. Nonnegativity is
required only in the test inequalities. Use the Fourier
convention $\widehat g(y)=\int g(u)e^{iyu}\,du$. Put
\[
 \begin{aligned}
 g_\tau(u)&=e^{-u/2}f_\tau(u),\qquad A_\tau=\widehat g_\tau,\\
 k_\sigma(v)&=\sum_\tau\int g_\tau(t)g_{\sigma\tau}(t+v)\,dt,\\
 h_\chi(v)&=m^{-1}\sum_\sigma\overline{\chi(\sigma)}k_\sigma(v).
 \end{aligned}
\]
Substituting $u=t+v$ and using that the $g_\tau$ are real gives
\[
 \widehat h_\chi(y)=\frac1m\sum_{\sigma,\tau}
 \overline{\chi(\sigma)}A_{\sigma\tau}(y)\overline{A_\tau(y)}.
\]
With this Fourier sign the explicit formula reads
\begin{equation}\label{alpEF}
 2(M(f)-P(f))=
 \sum_{\chi,y} d_\chi(y)\widehat h_\chi(y)
 +O_{L,K}\left(\int_\R\log(3+|y|)\sum_\tau|A_\tau(y)|^2\,dy\right).
\end{equation}
To verify the sign, first take smooth $g_\tau$ and put
$\Phi_\chi(s)=\int h_\chi(v)e^{(s-1/2)v}\,dv$.
Keep the poles of the completed Artin function $\Lambda_\chi$.
Shift the logarithmic derivative integral from $\Re s=2$ to
$\Re s=-1$ and apply the functional equation on the left.
Including the endpoints in the divisor gives
\[
 \begin{aligned}
 &\sum_\rho(\ord_\rho\Lambda_\chi)\Phi_\chi(\rho)\\
 &\qquad=\frac1{2\pi i}\int_{(2)}
 \left(\Phi_\chi(s)\frac{\Lambda_\chi'}{\Lambda_\chi}(s)
 +\Phi_\chi(1-s)\frac{\Lambda_{\bar\chi}'}{\Lambda_{\bar\chi}}(s)\right)ds .
 \end{aligned}
\]
For the shift choose heights in each large unit interval at
distance $\gg_L 1/\log(3+|t|)$ from all the Hecke ordinates.
Subtract the completed logarithmic derivatives at $2+it$.
The distant zeros contribute a convergent inverse-square tail,
and the nearby zeros contribute $O_L(\log^2(3+|t|))$ on the
horizontal segment. Rapid decay of the transforms justifies
passage to the limit in both directions.

For $p>K$, $v=j\log p$ and a Frobenius representative $c_p$,
the term at $p^j$ equals
\[
 -p^{-j/2}\log p\,
 \big(\chi(c_p^j)h_\chi(v)+
             \overline{\chi(c_p^j)}h_\chi(-v)\big).
\]
Character orthogonality and $k_{\sigma^{-1}}(-v)=k_\sigma(v)$ give
\[
 \sum_\chi\chi(c_p^j)h_\chi(v)
 =\sum_\sigma s_p(\sigma)k_{\sigma^j}(v)
 =\sum_\chi\overline{\chi(c_p^j)}h_\chi(-v).
\]
Since
\[
 e^{-v/2}k_\sigma(v)=
 \sum_\tau\int f_\tau(u-v)f_{\sigma\tau}(u)e^{-u}\,du ,
\]
the retained primes contribute $-2P(f)$. The endpoint poles
of the trivial character contribute
$-\Phi_1(0)-\Phi_1(1)=-2M(f)$ on the divisor side.
Move the conductor and archimedean integrals to the critical
line. Stirling's formula gives the stated error since
Cauchy--Schwarz gives
\[
 |\widehat h_\chi(y)|\le
 \frac1m\sum_\sigma|\chi(\sigma)|\sum_\tau|A_\tau(y)|^2
 \le \chi(1)\sum_\tau|A_\tau(y)|^2 .
\]
Each omitted prime contributes $O_L(\sum_\tau\|g_\tau\|_2^2)$
by Cauchy--Schwarz and geometric summation. Plancherel absorbs
this in the same error. For general $g_\tau$ convolve with
smooth probability kernels of shrinking support. The correlations
converge uniformly by $L^2$ convergence. Bounded variation
gives uniform decay $O_g((1+|y|)^{-2})$ for the products of
transforms, justifying passage to the limit.

\emph{Randomization on half-unit intervals.}
Compare \cite[ART~5, \S\S5.2--5.4]{Nelson} for the independent
choice of at most one start per group element and interval.
Here the probability varies with the start within each
half-unit interval.

Fix $\chi\ne1$ irreducible and $\gamma\in\R$. Since
$|\chi(\tau)|\le\chi(1)$,
\[
 0\le a_\tau(u):=2\chi(1)+2\Re(\chi(\tau)e^{-i\gamma u})
 \le4\chi(1).
\]
Apply the step function inequality with $0<\epsilon<1/16$, $\delta=\epsilon$
and $0<\beta<1/32$. Put
\[
 R=e^{2\epsilon T},\qquad U=\lceil\epsilon T\rceil,\qquad
 V=\lfloor T/2\rfloor .
\]
Tile $[U,V)$ by $J=[b,b+1/2)$ with $b\in\tfrac12\mathbb Z$.
Independently for each $(J,\tau)$ choose at most one start
$t\in\eta\mathbb N\cap[b+\beta,b+1/2-2\beta]$.
With $C_\beta$ fixed below, set
\[
 n_b=\lceil C_\beta R e^{b/2}/b\rceil,\quad
 \phi=\phi_{\tau,\lfloor b\rfloor,n_b},\quad
 D=\int\phi,\quad
 \Pr(t)=\frac{\eta R e^{t/2}a_\tau(t)}{tD}.
\]
Constants may depend on $L,\chi,\gamma$. For fixed
$\beta,\epsilon$ and large $T$,
\[
 \log n_b=2\epsilon T+b/2-\log b+O_\beta(1)
 \in[\epsilon T,0.9T].
\]
Since $D\ge c_1 n_b$, taking $C_\beta\ge10\chi(1)/c_1$
bounds the sum of the probabilities by
\[
 \frac{4\chi(1)e^{1/4}}{c_1 C_\beta}
       (1/2-3\beta+\eta)<1 .
\]
Assign the remainder to no start.
Every eligible start satisfies $\lfloor t\rfloor=\lfloor b\rfloor$,
and starts in adjacent cells are separated by at least $3\beta$.

Let $F=\mathbb E f/R$, $g_\tau(u)=e^{-u/2}F_\tau(u)$ and
$H=\log(V/U)$. Each translate stays inside its cell. The two
arguments in a prime-power term differ by at least $\log2>1/2$
and are therefore independent. Thus $\mathbb E P(f)=R^2P(F)$.
In $M$ only a repeated pair $(J,\tau)$ requires a covariance
correction. Its product of integrals is at most
$\beta^2 n_b^2e^{-b}$ both before and after averaging, so
\[
 |R^{-2}\mathbb E M(f)-M(F)|
 \le\frac{2m\beta^2}{R^2}\sum_b n_b^2e^{-b}
 \ll_\beta\sum_b b^{-2}.
\]
Since $\log n_b\ll b$ and $\delta T\le b$ for large $T$,
\[
 \begin{aligned}
 R^{-2}\sum_b n_b^2 e^{-b}(C_1\log n_b+\delta T)
 &\ll_\beta \sum_b b^{-1}\ll_\beta 1+H,\\
 R^{-1} I_1(f)&\ll_\beta\sum_b e^{-b/2}/b .
 \end{aligned}
\]
Taking expectations in \eqref{alpQ} and dividing by
$R^2=e^{4\epsilon T}$ therefore gives
\[
 2(M(F)-P(F))\ge -O_\beta(1+H).
\]

\emph{Uniformity in the unknown test functions.}
Let $g_\tau^*(u)=\mathbf1_{[U,V)}(u)a_\tau(u)/u$ for $u>0$,
and zero otherwise. For $d=\chi(1)$ and $v_\tau=e^{-i\gamma U}
\chi(\tau)/d$ this is the test in
\cite[ART~3, Definition~3.3.1]{Nelson} up to translation and scaling,
\[
 g_\tau^*(U+x)=\frac{2d}{U}\frac U{U+x}
 \left(1+\Re\left(v_\tau e^{-i\gamma x}\right)\right),
 \quad(0\le x<V-U).
\]
For $u\in J$ write $t_k=\eta\lfloor u/\eta\rfloor-k\eta$.
The start probabilities and constancy on mesh cells give
\[
 g_\tau(u)=\sum_k\frac{\eta\phi(k\eta)}D
       e^{-(u-t_k)/2}\frac{a_\tau(t_k)}{t_k},
 \qquad \sum_k\frac{\eta\phi(k\eta)}D=1,
\]
where the summand is defined to be zero at ineligible starts.
If $u$ is farther than $3\beta$ from both endpoints of $J$,
all starts with positive weight are eligible and
$0\le u-t_k\le\beta$. Each unweighted term then differs
from $a_\tau(u)/u$ by $O(\beta/b)$.
On all of $J$ each unweighted term is $O(1/b)$ and has
variation $O(1/b)$, since the eligible grid cells are consecutive,
each interior jump is $O(\eta/b)$ and the derivative between
jumps is bounded by $O(1/b)$. Thus, independently of $c_1,\eta$,
\[
 \|g_\tau-g_\tau^*\|_{L^1(J)}\ll\beta/b,\quad
 \|g_\tau\|_{L^\infty(J)}+\operatorname{Var}_J(g_\tau)\ll1/b.
\]
Consequently $|\widehat{g_\tau-g_\tau^*}(y)|\ll
 (1+H)\min(\beta,1/|y|)$, with the first bound at zero.
For $|y|\le U$ apply Plancherel \cite[Theorem~9.13]{Rudin}
with $\|g_\tau\|_2^2\ll U^{-1}$. Outside this range use
$|A_\tau(y)|\ll(1+H)/|y|$. Together these give
\[
 \int_\R\log(3+|y|)\sum_\tau|A_\tau(y)|^2\,dy
 \ll (1+H)^2\frac{\log(3+U)}{U}.
\]
At fixed $\epsilon,\beta$ this tends to zero as $T\to\infty$,
so the cutoff $K$ in \eqref{alpEF} may depend arbitrarily
on $\beta$.

\emph{Isolation of one character.}
Define $B_\tau(y)$ by collecting coincident frequencies in
\[
 B_\tau(y)=2\chi(1)\mathbf1_{y=0}
     +\chi(\tau)\mathbf1_{y=\gamma}
     +\overline{\chi(\tau)}\mathbf1_{y=-\gamma}.
\]
For $\lambda\ne0$, integration by parts gives
$\int_U^V e^{i\lambda u}\,du/u=O(1/(U|\lambda|))$.
Thus $\widehat{g_\tau^*}(y)-HB_\tau(y)\to0$ at each fixed
$y$. In fact, for $\nu=\sum_{\psi,y}|d_\psi(y)|\delta_y$,
\[
 \sum_\tau\|\widehat{g_\tau^*}-HB_\tau\|_{L^2(\nu)}^2
 \ll_{L,\chi,\gamma} U^{-2}.
\]
Only finitely many atoms lie in any fixed bounded interval.
For large $|y|$ sum $O(1/(U^2 y^2))$ by the unit interval
count. Moreover
\[
 \sum_\tau\|\widehat{g_\tau-g_\tau^*}\|_{L^2(\nu)}^2
 \ll(1+H)^2\beta\log(3/\beta).
\]
Indeed, after removing the factor $(1+H)^2$, the unit
interval bound gives
\[
 \beta^2\sum_{0\le j\le1/\beta}\log(3+j)
 +\sum_{j>1/\beta}\frac{\log(3+j)}{j^2}
 \ll\beta\log(3/\beta).
\]

\emph{Order of limits and character orthogonality.}
Write $Q(B)$ for the signed quadratic form below and
$\|A\|_\nu^2=\sum_\tau\|A_\tau\|_{L^2(\nu)}^2$. By
Cauchy--Schwarz,
\[
 |Q(A/H)-Q(B)|\ll_L
 \|A/H-B\|_\nu\big(2\|B\|_\nu+\|A/H-B\|_\nu\big).
\]
Divide \eqref{alpEF} by $H^2$ and first let $T\to\infty$
along the permitted sequence. Then $H\to H_\epsilon
=\log(1/(2\epsilon))$. For $H_\epsilon\ge1$ the last two
norm estimates give
$\limsup_{T\to\infty}\|A/H-B\|_\nu\ll\sqrt{\beta\log(3/\beta)}$.
Consequently
\[
 Q(B)\ge -C_\beta(1+H_\epsilon)/H_\epsilon^2
         -C\sqrt{\beta\log(3/\beta)}
\]
with $C$ independent of $\beta,\epsilon$. First send $\epsilon$
to zero and then $\beta$ to zero. We obtain
\[
 0\le \sum_{\psi,y}d_\psi(y)\frac1m
 \sum_{\sigma,\tau}\overline{\psi(\sigma)}
 B_{\sigma\tau}(y)\overline{B_\tau(y)} .
\]
For irreducible characters $\alpha,\lambda$, Schur
orthogonality \cite[Ch.~2]{SerreRep} gives
\[
 \sum_\tau\alpha(\sigma\tau)\overline{\lambda(\tau)}
 =\mathbf1_{\alpha=\lambda}\frac{m}{\alpha(1)}\alpha(\sigma).
\]
After collecting coincident terms and summing over $\sigma$,
a term $b\alpha(\tau)$ at
frequency $y$ contributes $|b|^2m\,d_\alpha(y)/\alpha(1)$.
Hence the constant term vanishes since $d_1(0)=0$ by the
alternating series for $\zeta_\Q$. Conjugation gives
$d_{\bar\chi}(-\gamma)=d_\chi(\gamma)$. Thus
\[
 0\le Q(B)=\frac{2m}{\chi(1)}
 \bigl(1+\mathbf1_{\gamma=0}\mathbf1_{\chi=\bar\chi}\bigr)
 d_\chi(\gamma)
 \quad\Longrightarrow\quad d_\chi(\gamma)\ge0.
\]
The extra factor at $\gamma=0$ occurs precisely when the two
character terms coincide. No other multiplicity enters.

For this $L$ we conclude entireness by the completion argument
of Lemma~\ref{descentboth}. When the assumptions hold for every
$L$, its induction argument applies as well.
\end{proof}

\begin{proof}[Completion of the proof of Theorem~\ref{alternative}]
\phantomsection\label{altend}
For every finite Galois $L/\Q$, Corollary~\ref{altU}
gives $\mathcal U_L$. Corollary~\ref{altline} puts the
nontrivial zeros of $\zeta_L$ on the critical line.
Since $\mathcal U_L$ includes \eqref{alpQ}, the proof of
Theorem~\ref{alpbridge} gives every required order inequality.
Lemma~\ref{descentboth} completes the proof.
\end{proof}

\part{An alternative proof of Theorem 1.1}\label{secondpart}
\section{A fixed width and the critical line}\label{laplacepart}
We use Section~\ref{prelim} and the interval inequality
from Section~\ref{altarith}. The Laplace transform of a
nonnegative function will turn a one-sided bound into
absolute convergence. This proof requires no explicit formula.

Fix $0<\beta\le1/10$ and a bound $K$ covering the ramified
primes. Write $1_G$ for the identity of $G$. For $x>\beta$ and
$c\in G$ let
\[
 f^{c,x}_\tau(u)=
 \mathbf1_{\tau=1_G}\mathbf1_{[0,\beta)}(u)
 +\mathbf1_{\tau=c}e^{x/2}\mathbf1_{[x,x+\beta)}(u),\qquad
 E_c(x)=P(f^{c,x})-M(f^{c,x}).
\]
The heights make the diagonal independent of the separation,
$\sum_i n_i^2 e^{-t_i}=1+e^x e^{-x}=2$.

Put $b(u)=e^{-u/2}\mathbf1_{[0,\beta)}(u)$ and define
\[
 H(v)=\int_{\R}b(t)b(t+v)\,dt,\qquad
 a_{p,j}(c)=\sum_{d^j=c}s_p(d),\qquad B=\beta(1-e^{-\beta}).
\]
In particular
\[
 H(v)=e^{-|v|/2}\bigl(1-e^{-(\beta-|v|)_+}\bigr),
 \qquad x_+=\max(x,0).
\]
Since $j\log p>\beta$, only the translation from the first
interval to the second contributes. Substitution gives
\[
 \begin{aligned}
 P(f^{c,x})&=\sum_{p>K,\,j\ge1}
    \frac{\log p}{p^{j/2}}a_{p,j}(c)H(x-j\log p),\\
 M(f^{c,x})&=\frac Bm\bigl(e^{x/2}+2+e^{-x/2}\bigr).
 \end{aligned}
\]
Thus $E_c$ depends only on the conjugacy class of $c$.
For all $x\ge0$ put
\[
 q_c(x)=\sum_{p>K,\,j\ge1}
 \frac{\log p}{p^{j/2}}a_{p,j}(c)H(x-j\log p)-\frac Bm e^{x/2}.
\]
The sum is locally finite and vanishes on $[0,\beta]$
since $2\beta<\log2$. Thus $q_c$ is continuous and bounded
on compact intervals, with
$E_c(x)=q_c(x)-B(2+e^{-x/2})/m$ for $x>\beta$.

\begin{lemma}\label{onewaylap}
Suppose $E_c(x)\le C e^{\alpha x}$ for every $c$ and $x>\beta$,
where $0\le\alpha<1/2$. Then
\[
 \int_0^\infty |q_c(x)|e^{-\sigma x}\,dx<\infty
 \quad(\sigma>\alpha),\qquad
 \zeta_L(s)\ne0\quad(1/2+\alpha<\Re s<1).
\]
\end{lemma}
\begin{proof}
For $C'=\max(C,0)+3B/m$,
\[
 q_c(x)\le
 \begin{cases}
 0 & (0\le x\le\beta),\\
 Ce^{\alpha x}+3B/m &(x>\beta),
 \end{cases}
 \qquad R_c(x):=C'e^{\alpha x}-q_c(x)\ge0 .
\]

Write $\mathcal L q(z)=\int_0^\infty q(x)e^{-zx}\,dx$.
The correlation formula for $H$ gives its bilateral transform
\[
 W(z)=\int_\R H(v)e^{-zv}\,dv
 =\prod_{\pm}\frac{1-e^{-(1/2\pm z)\beta}}{1/2\pm z}.
\]
Use removable values at $z=\pm1/2$. Then $W(1/2)=B$.
For $|\Re z|<1/2$ both exponentials have modulus less
than one, so $W(z)\ne0$.
For $\sigma=\Re z>1/2$, the support of $H(x-j\log p)$ lies
in $x>0$. Its integral against $e^{-\sigma x}$ equals
$p^{-j\sigma}W(\sigma)$. The prime terms therefore have
absolute integral at most
\[
 W(\sigma)\sum_{p,j\ge1}(\log p)p^{-j(\sigma+1/2)}<\infty .
\]
Consequently
\[
 \mathcal L q_c(z)=W(z)\sum_{p>K,\,j\ge1}
   a_{p,j}(c)(\log p)p^{-j(z+1/2)}
       -\frac{B}{m(z-1/2)}.
\]
Put $D_F(s)=-\zeta_F'(s)/\zeta_F(s)$ and let $D_{F,K}(s)$
be its Euler terms above rational primes $p\le K$, holomorphic
for $\Re s>0$. With $s=z+1/2$ we obtain
\[
 \begin{aligned}
 \mathcal L\Bigl(\sum_c q_c\Bigr)(z)
   &= W(z)\bigl(D_\Q(s)-D_{\Q,K}(s)\bigr)-\frac{B}{z-1/2},\\
 m\mathcal L q_{1_G}(z)
   &= W(z)\bigl(D_L(s)-D_{L,K}(s)\bigr)-\frac{B}{z-1/2}.
 \end{aligned}
\]
Indeed, for $p>K$ of residue degree $f$ in $L$,
\[
 \sum_c a_{p,j}(c)=1,\qquad
 m a_{p,j}(1_G)=m\mathbf1_{f\mid j},
\]
and the $m/f$ primes of norm $p^f$ together contribute
$(m/f)\log(p^f)=m\log p$ precisely when $f\mid j$.

For the nonnegative function $R=\sum_c R_c$ the first identity
gives
\[
 \mathcal L R(z)=\frac{mC'}{z-\alpha}
 -W(z)\big(D_\Q(1/2+z)-D_{\Q,K}(1/2+z)\big)
 +\frac{B}{z-1/2}.
\]
The right side is holomorphic near every real $z>\alpha$.
At $z=1/2$ its residue is $-W(1/2)+B=0$. For $0<s<1$
the alternating series $(1-2^{1-s})\zeta_\Q(s)$ is positive.

Suppose the abscissa of convergence $\sigma$ of $\mathcal L R$
exceeds $\alpha$. Take $h>0$ so small that the continuation
is holomorphic in $|z-\sigma|<4h$. Its Taylor series about
$\sigma+h$ then converges at $\sigma-h$. We may differentiate
under the integral at $\sigma+h$ since
$x^ke^{-hx/2}$ is bounded and the integral converges at
$\sigma+h/2$. Every term at $\sigma-h$ is nonnegative, so
monotone convergence gives
\[
 \sum_{k\ge0}\frac{(2h)^k}{k!}
  \int_0^\infty x^k e^{-(\sigma+h)x}R(x)\,dx
 =\int_0^\infty e^{-(\sigma-h)x}R(x)\,dx<\infty,
\]
contrary to the definition of $\sigma$. Hence
\[
 |q_c(x)|\le C'e^{\alpha x}+R_c(x)\le C'e^{\alpha x}+R(x),
\]
so for $u>\alpha$,
\[
 \int_0^\infty |q_c(x)|e^{-u x}\,dx\le
 \frac{C'}{u-\alpha}+\mathcal L R(u)<\infty.
\]
Each $\mathcal L q_c$ is holomorphic on $\Re z>\alpha$.
The identity for $m\mathcal L q_{1_G}$ extends there by
uniqueness of meromorphic continuation. A zero $\rho$ of
$\zeta_L$ with $1/2+\alpha<\Re\rho<1$ would give a pole on
the right of residue $-W(\rho-1/2)\ord_\rho\zeta_L\ne0$,
a contradiction.
\end{proof}

By Theorem~\ref{rectcomp}, $E_c(x)\le 2C_L(\beta)$.
Lemma~\ref{onewaylap} with $\alpha=0$ excludes zeros in
$1/2<\Re s<1$. Reflection gives the critical line for $\zeta_L$.
We use the absolute convergence assertion again below.

\section{The sign from a Laplace residue}\label{residuepart}

For $\epsilon>0$ the exponential weight below gives an
absolutely convergent integral by Section~\ref{laplacepart}.
Averaging over two phases isolates a single Artin factor.
The residue of $-L'/L$ gives the order with its sign reversed.

For $c\in G$, $x\ge0$ and $\chi\in\operatorname{Irr}G$ put
\[
 J_c(x)=q_c(x)-\frac Bm e^{-x/2},\qquad
 Q_\chi(z)=\sum_{c\in G}\chi(c)\int_0^\infty J_c(x)e^{-zx}\,dx
 \quad(\Re z>0).
\]
These integrals converge absolutely by Lemma~\ref{onewaylap}.
For $s=1/2+z$ write $D_\chi(s)=-L'(s,\chi)/L(s,\chi)$, and
let $D_{\chi,K}$ be its Euler terms at $p\le K$. The latter are
holomorphic for $\Re s>0$ since the nonzero local eigenvalues
have modulus one. For $p>K$,
\[
 \sum_c\chi(c)a_{p,j}(c)
 =\sum_d s_p(d)\chi(d^j)=\chi(\mathrm{Frob}_p^j).
\]
For $\Re z>1/2$ the Laplace identity in Section~\ref{laplacepart}
and $\sum_c\chi(c)=m\mathbf1_{\chi=1}$ give
\begin{equation}\label{abelD}
 Q_\chi(z)=W(z)(D_\chi(s)-D_{\chi,K}(s))
 -\mathbf1_{\chi=1} B\left(\frac1{z-1/2}+\frac1{z+1/2}\right).
\end{equation}
By Brauer induction as in Section~\ref{prelim}, $D_\chi$ is
meromorphic. Thus \eqref{abelD} continues $Q_\chi$ across
the imaginary axis. For $\chi=1$ the apparent pole at $z=1/2$
cancels by $W(1/2)=B$, and $Q_1$ is regular at zero since
$\zeta_\Q(1/2)\ne0$. At $s_0=1/2+i\gamma$ write
\[
 L(s,\chi)=(s-s_0)^{d_\chi(\gamma)}u(s),\qquad
 D_\chi(s)=-\frac{d_\chi(\gamma)}{s-s_0}-\frac{u'(s)}{u(s)}
\]
with $u$ a local holomorphic unit. Hence for $\chi\ne1$
and every $\gamma\in\R$,
\begin{equation}\label{abelres}
 \lim_{\epsilon\downarrow0}\epsilon Q_\chi(\epsilon+i\gamma)
 =-W(i\gamma)d_\chi(\gamma),\qquad
 W(i\gamma)=\left|\int_0^\beta e^{(-1/2+i\gamma)t}\,dt\right|^2>0 .
\end{equation}
The integral is nonzero since $|e^{(-1/2+i\gamma)\beta}|=e^{-\beta/2}<1$.
Dividing the limit by $-W(i\gamma)$ recovers the signed
order even when several Artin functions vanish at $s_0$.

\begin{lemma}\label{abelbound}
For bounded nonnegative measurable $a_\tau$ on $[0,\infty)$,
$0<\epsilon<1/4$ and $A=\max_\tau\sup_{t\ge0}a_\tau(t)$, one has
\begin{align}
 I_\epsilon(a)&:=
 \int_0^\infty\!\!\int_0^\infty e^{-\epsilon(2t+x)}
 \sum_{c,\tau\in G}a_\tau(t)a_{c\tau}(t+x)J_c(x)\,dx\,dt
 \ \le\ \frac{C_{L,K,\beta}A^2}{\epsilon} .\label{abelint}
\end{align}
\end{lemma}
\begin{proof}
Fix an integer $N\ge1$. On $[0,1)^{N+1}$ with product
Lebesgue measure write $r_{-1},r_0,\ldots,r_{N-1}$ for
the coordinates. For $0\le j<N$ retain
\[
 t_j=j+2r_j-1\quad\text{precisely if}\quad
 r_{j-1}<1/2\le r_j .
\]
Then $j\le t_j<j+1$ whenever retained. Adjacent indices cannot
both occur. For any integrable $F$ on the cell,
\[
 \int_0^{1/2}\int_{1/2}^1 F(j+2r_j-1)\,dr_j\,dr_{j-1}
 =\tfrac14\int_j^{j+1}F(t)\,dt .
\]
Indices $j,k$ with $|j-k|\ge2$ use disjoint coordinate
pairs. Their joint integral therefore has density
$(1/4)^2=1/16$ on the product of the two cells.

Write $\mathcal T$ for the retained points. For every
$\tau\in G$ take
\[
 w_\tau(t)=e^{-\epsilon t}a_\tau(t),\qquad
 f_\tau=\sum_{t\in\mathcal T}e^{t/2}w_\tau(t)\mathbf1_{[t,t+\beta)} .
\]
Distinct retained points are more than one unit apart,
so the intervals for each $\tau$ are disjoint. Expanding
the quadratic forms gives
\begin{align*}
 P(f)-M(f)
 &=
 \sum_{\substack{t,u\in\mathcal T\\ t<u}}
 \sum_{\tau,c} w_\tau(t) w_{c\tau}(u)J_c(u-t)
 -\frac Bm\sum_{t\in\mathcal T}\left(\sum_\tau w_\tau(t)\right)^2 .
\end{align*}
For $x=u-t>0$ a prime power shifts only from the earlier
interval to the later one, giving the $H$ term of
Section~\ref{laplacepart}. The two cross terms in $M$ have
combined coefficient $B(e^{x/2}+e^{-x/2})/m$, leaving
$J_c(x)$ after subtraction. At a common start only $M$
contributes since $\beta<\log2$.

Apply Theorem~\ref{rectcomp} to each finite list before
integration. The common-start sum and the diagonal term of
Theorem~\ref{rectcomp} are bounded in absolute value by a
constant times
\[
 A^2\sum_{j=0}^{N-1}e^{-2\epsilon j}
 \le\frac{A^2}{1-e^{-2\epsilon}}\ll A^2/\epsilon .
\]
By the joint density, integrating the first sum over the cube
gives $1/16$ times the integral in \eqref{abelint} restricted to
\[
 t+x<N,\qquad \lfloor t+x\rfloor-\lfloor t\rfloor\ge2 .
\]
Within the triangle $t+x<N$ the omitted pairs satisfy $x<2$,
so their absolute contribution is at most
\[
 m A^2\int_0^N e^{-2\epsilon t}\,dt
       \sum_c\int_0^2 |J_c(x)|\,dx
 \ll_{L,K,\beta} A^2/\epsilon.
\]
At fixed $\epsilon>0$ an absolute majorant has integral at most
\[
 \frac{m A^2}{2\epsilon}\sum_c\int_0^\infty
           e^{-\epsilon x}|J_c(x)|\,dx<\infty
\]
by Lemma~\ref{onewaylap}. Let $N\to\infty$ by dominated
convergence to obtain \eqref{abelint}.
\end{proof}

\begin{proof}[Second proof of Theorem~\ref{alternative}]
Fix $\chi\ne1$ irreducible, $d=\chi(1)$ and $\gamma\in\R$.
For each $\omega\in\{1,i\}$ use the same phase for all
group elements. Put
\[
 a_\tau^\omega(t)=2d+2\Re\big(\omega\chi(\tau)e^{-i\gamma t}\big),
 \qquad
 \overline I_\epsilon=\tfrac12\big(I_\epsilon(a^1)+I_\epsilon(a^i)\big).
\]
Both tests take values in $[0,4d]$ since $|\chi(\tau)|\le d$.
The quadratic terms simplify by
\[
 \tfrac12\sum_{\omega=1,i} 2\Re(\omega z)\,2\Re(\omega w)
   =2\Re(\bar z w).
\]
The linear terms vanish after summing over $\tau$, since
$\sum_\tau\chi(\tau)=0$. By Schur orthogonality
\cite[Ch.~2]{SerreRep},
$\sum_\tau\overline{\chi(\tau)}\chi(c\tau)=m\chi(c)/d$. Hence
\[
 \tfrac12\sum_{\omega=1,i}\sum_\tau
       a_\tau^\omega(t)a_{c\tau}^\omega(t+x)
 =4md^2+\frac{2m}{d}\Re\big(\chi(c)e^{-i\gamma x}\big).
\]
The phase average gives this identity even for $\gamma=0$
and $\chi=\bar\chi$. Absolute convergence permits integration
first in $t$. Since $\int_0^\infty e^{-2\epsilon t}\,dt=1/(2\epsilon)$,
\[
 2\epsilon^2\overline I_\epsilon
 =4md^2\epsilon Q_1(\epsilon)
 +\frac{2m}{d}\Re\big(\epsilon Q_\chi(\epsilon+i\gamma)\big).
\]
By Lemma~\ref{abelbound} the left side is bounded above by
$2C_{L,K,\beta}(4d)^2\epsilon$. Regularity of $Q_1$ at zero
and \eqref{abelres} give
\[
 -\frac{2m}{d}W(i\gamma)d_\chi(\gamma)
 =\lim_{\epsilon\downarrow0}2\epsilon^2\overline I_\epsilon\le0 .
\]

Since $W(i\gamma)>0$, we obtain $d_\chi(\gamma)\ge0$.
This holds for every $\chi\ne1$ and $\gamma\in\R$ in each
finite Galois extension $L/\Q$. The critical line from
Section~\ref{laplacepart} and Lemma~\ref{descentboth}
now give Theorem~\ref{alternative} over all number fields.\phantomsection\label{secondend}
\end{proof}

\part{Prime sums and criteria for holomorphy}\label{applicationpart}
\section{A converse and the finite mean square}\label{converseapp}

Under the critical-line hypothesis for $\zeta_L$, Artin holomorphy
implies the fixed-width inequality of Theorem~\ref{rectcomp} with
a constant depending on $L,K,\beta$. We then evaluate the finite
mean square that motivated the use of translated intervals.

\subsection*{A converse with a constant diagonal bound}

Under these hypotheses the signed formula of Section~\ref{altsign}
gives a bound uniform in the heights and positions of the intervals.
This argument does not recover the explicit constant $C_L(\beta)$.

\begin{corollary}\label{alpconverse}
Under the line hypothesis for $\zeta_L$ the following are equivalent.
\begin{enumerate}
\item All nontrivial irreducible Artin functions of $L/\Q$ are entire.
\item For each $0<\beta\le1/10$, with $K$ fixed above the ramified
primes, the inequality
\[
 P(f)-M(f)\le C_{L,K,\beta}\sum_i n_i^2 e^{-t_i}
\]
holds for every finite family $(\tau_i,t_i,n_i)$ with
$\tau_i\in G$, $t_i,n_i\in\R_{\ge0}$ and
\[
 i\ne j,\quad \tau_i=\tau_j\quad\Longrightarrow\quad |t_i-t_j|>\beta .
\]
Here $f_\tau=\sum_{\tau_i=\tau}n_i\mathbf1_{[t_i,t_i+\beta)}$.
\item The step function inequality \eqref{alpQ} holds.
\end{enumerate}
\end{corollary}
\begin{proof}
Assume (1). All the orders $d_\psi(y)$ in \eqref{alpEF}
are nonnegative, and so are their weights. Indeed,
\[
 \widehat h_\psi(y)=\frac1m
 \left\|\sum_\sigma A_\sigma(y)\overline{\rho_\psi(\sigma)}
 \right\|_{\rm HS}^2
\]
for a unitary realization $\rho_\psi$, since
$\operatorname{tr}(\rho_\psi(\sigma)\rho_\psi(\tau)^*)
=\psi(\sigma\tau^{-1})$. Write
$g_i(u)=n_i e^{-u/2}\mathbf1_{[t_i,t_i+\beta)}(u)$.
For fixed $\tau$ at most one $g_i$ with $\tau_i=\tau$ is
nonzero at $u$ and at most one at $v$. Hence
\[
 \sum_\tau|g_\tau(u)-g_\tau(v)|^2
 \le2\sum_i|g_i(u)-g_i(v)|^2.
\]
For $0<r\le1$ the two end pieces and the overlap give
\[
 \|g_i(\cdot+r)-g_i\|_2^2
 \le n_i^2 e^{-t_i}
   \big(2\min(r,\beta)+\beta(1-e^{-r/2})^2\big)
 \ll r n_i^2e^{-t_i}.
\]
Integrating against $dr/r$ on $(0,1)$ and adding the squared
$L^2$ norms, we bound the error integral in \eqref{alpEF}
by Plancherel. We obtain
\[
 \int_\R \log(3+|y|)\sum_\tau |A_\tau(y)|^2\,dy
 \ll \sum_i n_i^2e^{-t_i}.
\]
Here we used the elementary estimate
\[
 1+\int_0^1|e^{iyr}-1|^2\,\frac{dr}{r}\gg\log(3+|y|).
\]
For $|y|>1$ this follows by substituting $v=|y|r$ and integrating
$\cos(v)/v$ by parts on $[1,|y|]$. Thus \eqref{alpEF} gives (2).

For (2) $\Rightarrow$ (3) take $\eta=\beta$ and
$\phi_{\tau,b,n}=n\mathbf1_{[0,\beta)}$. Then $c_1=\beta$,
and $\log n\ge\epsilon T\ge1$ for all admissible heights once
$T$ is large. Theorem~\ref{alpbridge} gives (3) $\Rightarrow$ (1).
\end{proof}

The translation $\tau\mapsto c^j\tau$ in \eqref{alpQ}
allows us to project onto a single character. Summing over
the group before taking the correlation would retain only
the trivial character. Once the signs of the orders are known,
we may take constant heights on the intervals with a uniform
diagonal bound.

\begin{corollary}\label{altequiv}
For a fixed finite Galois $L/\Q$, the property $\mathcal U_L$
is equivalent to the conjunction of the line hypothesis for
$\zeta_L$ and entireness for all nontrivial irreducible Artin
functions of $L/\Q$.
\end{corollary}
\begin{proof}
The forward implication is Corollary~\ref{altline} followed
by Theorem~\ref{alpbridge}. Conversely take the separated
rectangle bound of Corollary~\ref{alpconverse}. For
$\eta=\beta/\lceil\beta e^T\rceil$ the common test function
$n\mathbf1_{[0,\beta)}$ is constant on mesh cells and
$\eta\le e^{-T}$. For each $\epsilon>0$ and all sufficiently
large $T$, $\log n\ge\epsilon T\ge1$ for every admissible
height. This proves \eqref{alpQ} and \eqref{altuniform}.
\end{proof}

\subsection{Cancellation in a finite mean square}\label{altenergysection}

We determine the cancellation between the diagonal and the
off-diagonal terms of \eqref{altenergydef}. Conversely,
Theorem~\ref{main} detects a pole from the growth of this sum.
We return to $Y=X^2$, $N=X^3$ in Section~\ref{shortlocalization}.

\begin{corollary}\label{altenergy}
Let $\chi\ne1$ be irreducible for $L/\Q$ as in
Section~\ref{prelim}. Define $a(n)$ multiplicatively by
\[
 \sum_{r\ge0}a(p^r)u^r
 =\det(1-u\,\mathrm{Frob}_p\mid V_\chi^{I_p})^{-1}.
\]
Thus $L(s,\chi)=\sum_{n\ge1}a(n)n^{-s}$ for $\Re s>1$,
including all ramified factors. Put
\begin{equation}\label{altenergydef}
 E_\chi(X,Y;N)=\sum_{1\le j,k\le N}a(j)\overline{a(k)}
 \frac{e^{-(j+k)/Y}-e^{-(j+k)/X}}{j+k}.
\end{equation}
Let $X\to\infty$, $Y\ge X$, $N\ge Y(\log Y)^2$.
Write $C$ for the action of complex conjugation and
$D_\chi$ for the diagonal $j=k$ of \eqref{altenergydef}.
Uniformly in $Y,N$,
\[
 E_\chi(X,Y;N)=
 \begin{cases}
 |L(0,\chi)|^2(X^{-1}-Y^{-1})+O_\chi(X^{-3}),& C=-1,\\[2pt]
 \dfrac{|L(-1,\chi)|^2}{3}(X^{-3}-Y^{-3})+O_\chi(X^{-5}),& C=1,\\[4pt]
 O_{\chi,A}(X^{-A})\quad\text{for every }A>0,& C\ne\pm1 .
 \end{cases}
\]
The displayed leading coefficients are positive in their
respective cases. Furthermore
\[
 R_\chi=\operatorname*{Res}_{s=1}\sum_{n\ge1}|a(n)|^2 n^{-s}>0,
 \qquad
 D_\chi=\frac{R_\chi}{2}\log(Y/X)+
 O_{\chi,\epsilon}(X^{-1/2+\epsilon}).
\]
Thus at $Y=X^2$, $N=X^3$ for integers $X$, the off-diagonal
sum equals $-\tfrac12 R_\chi\log X+O_{\chi,\epsilon}(X^{-1/2+\epsilon})$,
whereas the full sum is $O_\chi(X^{-1})$.
\end{corollary}
\begin{proof}
Theorem~\ref{alternative} gives entireness. To see that the
order is finite, write $L(s,\chi)=F(s)/G(s)$ by Brauer induction,
clearing the poles at one so that $F,G$ are entire of finite
order. For the Nevanlinna characteristic $T$ and maximum
modulus $M$ we have
\[
 \log^+M(r,F/G)\le 3T(2r,F/G)
 \le3(T(2r,F)+T(2r,G)+O(1))
\]
by \cite[Ch.~1, (6.5), (6.7) and Theorem~7.1]{GoldbergOstrovskii}.
On each fixed strip choose bounding lines outside $[0,1]$.
The functional equation and Stirling give polynomial bounds
on these lines. Divide by $(s+c)^k$ with $-c$ to the left
of the strip and $k$ sufficiently large. The finite order bound
$\log^+|L(s,\chi)|=O_\chi((1+|s|)^B)$ for some $B$ permits
the strip maximum principle \cite[Theorem~12.9]{Rudin},
giving polynomial growth throughout. Thus for integers $r\ge0$,
shifting from $2$ to $-r-1/2$ in
\[
 A_\chi(x)=\sum_{n\ge1}a(n)e^{-n/x}
   =\frac1{2\pi i}\int_{(2)}\Gamma(s)L(s,\chi)x^s\,ds
\]
gives
\[
 A_\chi(x)=
 \sum_{j=0}^r\frac{(-1)^jL(-j,\chi)}{j!x^j}
   + O_{\chi,r}(x^{-r-1/2}).
\]
The completed function is regular and nonzero at $-j$ by
reflection, including $j=0$ by nonvanishing at $1$.
If $d_+,d_-$ are the dimensions of the eigenspaces of $C$,
the archimedean factor is
$\Gamma_{\R}(s)^{d_+}\Gamma_{\R}(s+1)^{d_-}$,
where $\Gamma_{\R}(s)=\pi^{-s/2}\Gamma(s/2)$.
Consequently
\[
 \ord_{-j} L(s,\chi)=
 \begin{cases}d_+&j\text{ even},\\d_-&j\text{ odd}.\end{cases}
\]
The residue expansion therefore gives, for each $B>0$,
\[
 A_\chi(x)=
 \begin{cases}
 L(0,\chi)+O_\chi(x^{-2}),& C=-1,\\
 -L(-1,\chi)/x+O_\chi(x^{-3}),& C=1,\\
 O_{\chi,B}(x^{-B}),& C\ne\pm1 .
 \end{cases}
\]
In the last case every residue vanishes.
For $X\le x\le Y$ and $M\ge0$, absolute convergence at two gives
\[
 \sum_{n>M}|a(n)|e^{-n/x}
 \ll Y^2e^{-M/(2Y)}\sum_{n\ge1}|a(n)|n^{-2}.
\]
Write $A_{\chi,N}$ for the sum truncated at $N$. Taking
$M=0,N$ bounds the difference of the two squared moduli by
$O_\chi(Y^4e^{-N/(2Y)})=O_{\chi,A}(X^{-A})$ since
$N/Y\ge(\log Y)^2$. Termwise integration using
$(e^{-b/x})'=bx^{-2}e^{-b/x}$ gives
\[
 E_\chi(X,Y;N)=\int_X^Y |A_{\chi,N}(x)|^2\frac{dx}{x^2}
              =\int_X^Y |A_\chi(x)|^2\frac{dx}{x^2}
                +O_{\chi,A}(X^{-A})
\]
for every $A>0$. This proves the first assertion.

Put $F_\chi(s)=\sum |a(n)|^2n^{-s}$. In $\Re s>1$,
\[
 F_\chi(s)=L(s,\chi\otimes\bar\chi)\,B_\chi(s).
\]
At an unramified $p$ both first coefficients are
$|\chi(\mathrm{Frob}_p)|^2$. Each quotient of local factors is
therefore $1+O_\chi(p^{-2\Re s})$ for $\Re s\ge1/2$, by the
divisor bound $|a(p^j)|\le\binom{j+\chi(1)-1}{j}$. The finitely
many ramified factors of $B_\chi$ are also holomorphic and
bounded on this half-plane, being convergent local series
multiplied by polynomials. Hence $B_\chi$ is holomorphic and
bounded on each half-plane $\Re s\ge1/2+\epsilon$.
At $1$ no local quotient vanishes, so $B_\chi(1)\ne0$.
The trivial character occurs once in $\chi\otimes\bar\chi$.
Theorem~\ref{alternative} and nonvanishing at one now give
a simple pole of $F_\chi$ at one and no other poles for
$\Re s>1/2$. Positivity on $s>1$ gives $R_\chi>0$.
By the same truncation bound and Mellin inversion the diagonal
is, up to $O_{\chi,A}(X^{-A})$,
\[
 \frac1{4\pi i}\int_{(1)}
 \Gamma(w) F_\chi(1+w)
 \big((Y/2)^w-(X/2)^w\big)\,dw .
\]
Move the contour to $\Re w=-1/2+\epsilon$, $0<\epsilon<1/2$.
At $w=0$ the integrand without the prefactor is
\[
 \left(\frac{R_\chi}{w^2}+O_\chi(|w|^{-1})\right)
 \left(w\log(Y/X)+O_{X,Y}(|w|^2)\right).
\]
The residue contributes $\tfrac12R_\chi\log(Y/X)$.
The new integral is $O_{\chi,\epsilon}(X^{-1/2+\epsilon})$
by Stirling and the
strip bounds for the finitely many constituents.
\end{proof}

\paragraph{The two degree-three characters of the quintic.}
Consider the splitting field of $x^5-19x^3-x^2+25x-9$,
with $U,U'$ oriented as on page~\pageref{altorient}.
The calculation there gives $C=1$ and conductor
$q=P^2$, $P=69457$, for both. By the functional equation,
using $|\Gamma_\R(2)/\Gamma_\R(-1)|=1/(2\pi^2)$,
\[
 C_\chi^*=\lim_{\substack{X\to\infty\\X\in\mathbb N}}
 X^3 E_\chi(X,X^2;X^3)
 =\frac{|L(-1,\chi)|^2}{3}
 =\frac{P^6 L(2,\chi)^2}{3(2\pi^2)^6}.
\]
The following open intervals enclose the scaled quantities.
\[
\begin{array}{c|rr}
 \chi&10^8 L(2,\chi)&10^{-15} C_\chi^*\\ \hline
 U &(149285020,149285916)&(1410031,1410049)\\
 U'&(94884919,94885489)&(569627,569635)
\end{array}
\]

Put $z=p^{-2}$. At $p=P$ the local denominator is $1-z$.
At every other prime the representation is real of determinant
one. Thus for $t=\chi(\mathrm{Frob}_p)$ its denominator is
$1-tz+tz^2-z^3$. Use $3,-1,0$ at orders
$1,2,3$ and $(1\pm\sqrt5)/2$ on the two classes of order
five, interchanged for $U'$. For $M=10^6$ the omitted product
is in
\[
 \left[\left(\frac M{M+1}\right)^3,
       \left(\frac {M+1}M\right)^3\right]
\]
by $(1+p^{-2})^{-1}\ge1-p^{-2}$ and
$\prod_{n>M}(1-n^{-2})=M/(M+1)$.

For the $78\,498$ primes below $10^6$, determine the Frobenius
classes as on page~\pageref{altorient}, with the orientation
fixed at two. Enclose $\sqrt5$ between consecutive
multiples of $10^{-32}$ by integer square root and round
each partial product outwards at the same precision. Bound
$\pi$ by the alternating series for
$16\arctan(1/5)-4\arctan(1/239)$ with 28 and 29 terms.
The finite calculation bounds the constants. Existence of the
limits follows from Corollary~\ref{altenergy}.

\section{A separate average over split primes}\label{altsplit}

We average the mixed term between a function and a translated
complement over completely split primes. The estimate uses
classical results on primes and the one-sided explicit formula
of Section~\ref{altEF}. It requires no prior exclusion of zeros.
The arithmetic argument in Section~\ref{altarith} avoids this
mixed term.

\subsection{A distribution on the auxiliary prime}

To apply the explicit formula of Section~\ref{altEF}, we first
bound the sum of reciprocal ordinates near $\Re s=1$.
This lets us choose a probability density on a short logarithmic
interval whose transform vanishes at all the relevant zeros.

\begin{lemma}\label{altzeros}
Put $\kappa_0=1/(10m)$. The zeros of $\zeta_L$ satisfy
\[
 \sum_{\substack{\Re\rho\ge1-\kappa_0\\ \Im\rho>0}}
 \frac{1}{\Im\rho}<\infty
\]
with multiplicity.
\end{lemma}
\begin{proof}
For comparison, \cite[Proposition 2.1, p.~8]{ThornerShort}
gives this for the trivial character of $L$ by taking $L/L$,
the parameters $Q=2$, $R=2^m$ of that reference and
$\sigma=1-\kappa_0$. The exponent of the height is then $1/4$.
We give a direct proof using just a short truncation of
$1/\zeta_L$ and a longer smoothed sum. This is the part of
the method of Lemma~\ref{density} needed here.

For large $U$ let $N_U$ count, with multiplicity, the zeros
$\rho$ with $U\le|\Im\rho|\le2U$ and $\Re\rho\ge1-\kappa_0$.
Fix such a $\rho$.
For $\Re s>1$ write
\[
 1/\zeta_L(s)=\sum_{n\ge1}a_n n^{-s},\quad
 M_U(s)=\sum_{n\le U}a_n n^{-s},\quad
 \zeta_L(s)M_U(s)=\sum_{n\ge1}b_n n^{-s}.
\]
Thus $b_1=1$, $b_n=0$ for $1<n\le U$, and
$|a_n|+|b_n|\ll_{L,\epsilon}n^\epsilon$ uniformly in $U$,
by the degree-$m$ Euler factors and the divisor bound.
Put $Y=U^{2m}$. Mellin inversion gives
\[
 \sum_{n\ge1} b_n n^{-\rho}e^{-n/Y}
 =\frac1{2\pi i}\int_{(2)}
 \zeta_L(\rho+w)M_U(\rho+w)\Gamma(w)Y^w\,dw .
\]
Move to $\Re w=1/2-\Re\rho$. At zero the residue vanishes
and the pole at $1-\rho$ contributes exponentially little
by Stirling. On the new line use $M_U\ll U^{1/2+\epsilon}$
and $\zeta_L(1/2+it)\ll_{L,\epsilon}(2+|t|)^{m/4+\epsilon}$
by convexity \cite{Rademacher}, \cite[Lemma~2.3]{TZzero}. The integral is
\[
 \ll_{L,\epsilon} U^{m/4+1/2+2\epsilon}Y^{-1/2+\kappa_0}
 = U^{-3m/4+7/10+2\epsilon}=o(1)
\]
for sufficiently small $\epsilon$, even for $m=1$.
The tail beyond $Y\log^2 U$ is
$O_{L,\epsilon}(Y^{1+\epsilon}e^{-(\log U)^2/2})$
by retaining half the exponential and dropping $n^{-\Re\rho}$
in absolute value. Since the first term is $e^{-1/Y}$,
the reverse triangle inequality gives
\[
 |P_U(\rho)|\ge1/2,\qquad
 P_U(s)=\sum_{U<n\le Y\log^2 U} b_n e^{-n/Y} n^{-s}.
\]

Put $r=1/\log U$. The mean value inequality gives
\[
 \int_{|s-\rho|<r}|P_U(s)|^2\,d\sigma\,dt
 \ge\pi r^2|P_U(\rho)|^2\ge\pi r^2/4,\qquad s=\sigma+it .
\]
The overlap of the discs, counting multiplicity,
is $O_L(\log U)$ by the unit interval count in
Section~\ref{altEF}. On $1-\kappa_0-r\le\sigma\le1+r$
a dyadic block $P_{U,D}$ with $D<n\le2D$, $D\ge U$, satisfies
\[
 \int_{-3U}^{3U}|P_{U,D}(\sigma+it)|^2\,dt
 \ll_{L,\epsilon} (U+D\log(2D))D^{1-2\sigma+2\epsilon}.
\]
Indeed the diagonal contributes $6U$ times the sum of squares.
For distinct $n,k$ use $|\log(n/k)|^{-1}\le2D/|n-k|$
and bound twice each coefficient product by the sum of
the two squares. Since $D\le U^{2m}\log^2 U$, we have
$D^{2r}\ll_m1$. Sum the $O_m(\log U)$ dyadic $L^2$ norms,
square and integrate over $I=[1-\kappa_0-r,1+r]$ to obtain
\[
 \frac{N_U}{(\log U)^2}
 \ll_L \log U\int_I\int_{-3U}^{3U}|P_U(\sigma+it)|^2\,dt\,d\sigma
 \ll_{L,\epsilon}(\log U)^4(U^{2m}\log^2 U)^{2(\kappa_0+\epsilon)} .
\]
In particular
\[
 N_U
 \ll_{L,\epsilon} U^{4m(\kappa_0+\epsilon)}(\log U)^7
 \ll_{L,\epsilon'} U^{4m\kappa_0+\epsilon'}
\]
for every $\epsilon'>0$, taking
$0<\epsilon<\min(1/40,\epsilon'/(8m))$.
Taking $0<\epsilon'<1-4m\kappa_0=3/5$, we obtain
$\sum_{j\ge1}2^{-j}N_{2^j}<\infty$, as required.
\end{proof}

Fix $a_0>0$. Let $T=H\eta$ with $H$ a positive integer,
$x=e^T$, $n=\lceil x\rceil$ and $x^{-a_0}\le\eta\le1/50$.
In each of finitely many columns $b$, let $Y_{b,\tau}$ be any
step function on cells $[k\eta,(k+1)\eta)$, supported in $[0,T)$ with values
in $[0,n]$. Given $d>2$ and a completely split prime
$q_0\in[x^d,2x^d]$ write $l=\log q_0$ and
$\delta=\eta/\lceil x^6\rceil$.
On each cell $[v,v+\delta)\subset[l,2l]$, $v\in\delta\mathbb Z$,
set
\[
 Z_{b,\tau}=n-\max\{Y_{b,\tau}(v-l),Y_{b,\tau}(v+\delta-l)\},
 \qquad U_b=Y_b+Z_b,
\]
taking $Z_b=0$ elsewhere.

\begin{proposition}\label{alpsmooth}
For each sufficiently large fixed $d$ depending on $L,a_0$ and
all sufficiently large $x$ there is a probability distribution
on these primes, common to all the columns, such that
\[
 \mathbb E P(U_b)\ge P(Y_b)-M(Y_b)
       +n(\mathbb E l)I_1(Y_b)-1/(3\sqrt x).
\]
Here the definition of $P$ uses the enlarged support $[0,2l]$.
\end{proposition}
\begin{proof}
\emph{A smooth probability density.}
We adapt the two-point convolution of Theorem~\ref{fixedpole}
to make two transforms vanish with the same positive weights.
By Lemma~\ref{altzeros} the reciprocal ordinate sum below
converges initially for $\kappa=\kappa_0$. Since there are no zeros
on $\Re s=1$, dominated convergence permits us to decrease
$\kappa>0$ until there is no real zero in $(1-\kappa,1)$ and
\[
 \frac{3\pi}{2}\sum_{\substack{\zeta_L(\rho)=0,\ \Re\rho>1-\kappa\\
                               \Im\rho>0}}\frac1{\Im\rho}
 <\frac{\log2}{4}.
\]
For each such $\rho$ and each $k=1,2$ put
\[
 z=\rho-1,\qquad b=\frac{\pi}{k\Im\rho},\qquad a'=e^{kb\Re z}.
\]
Choose independent variables taking the values $0,b$ with
probabilities $a'/(1+a'),1/(1+a')$, respectively.
Their sum converges absolutely in $[0,(\log2)/4]$. Add an
independent variable with smooth probability density compactly
supported in $((\log2)/4,(\log2)/2)$. The result $V$ has a
smooth density $W$ compactly supported in $(0,\log2)$.
Conditioning on all variables except the one for $\rho,k$ gives
\[
 \mathbb E e^{kzV}=0,\qquad a'+e^{kzb}=0.
\]
This also holds at the conjugate zero. Define
\[
 W^{[2]}(v)=W(v/2)/2,\qquad
 B_*(v)=\int_v^\infty(W^{[2]}(u)-W(u))\,du.
\]
Both functions are smooth with compact support. Each
$J\in\{W,W^{[2]},B_*\}$ satisfies
\[
 \int_\R J(v)e^{(\rho-1)v}\,dv=0
 \quad(\zeta_L(\rho)=0,\ \Re\rho>1-\kappa).
\]
For $B_*$ integrate by parts, using $B_*'=W-W^{[2]}$.
Since $V>0$,
\[
 B_*(v)=\Pr(V<v\le2V)\ge0,\qquad
 \int_\R B_*(v)\,dv=\mathbb E(2V-V)=\mathbb EV .
\]

\emph{The weighted prime sum.}
For $\sigma\in G$ put $a_{p,j}(\sigma)=\sum_{c^j=\sigma}s_p(c)$.
For each of these three functions and $y$ sufficiently large,
\begin{equation}\label{alpsmoothprime}
 \sum_{p>K,\,j\ge1}\frac{\log p}{p^j}a_{p,j}(\sigma)J(j\log p-y)
   =\frac1m\int_\R J(v)\,dv+O_{L,K}(e^{-\kappa y}).
\end{equation}
For $\sigma\in G$ take the cyclic subgroup $H=\langle\sigma\rangle$
and the Hecke characters of $L/L^H$ as in
\cite[Lemma~4.1]{LO} and \cite[\S2C, (2-14)]{TZcheb}. For unramified $p$ with
Frobenius representative $g$, induction from $H$ gives
\[
 b_\psi(p,j)=(\Ind_H^G\psi)(g^j),\qquad
 \frac1m\sum_{\psi\in\widehat H}\overline{\psi(\sigma)}
 b_\psi(p,j)=
 \frac1m\#\{u\in G:u^{-1}g^ju=\sigma\}=a_{p,j}(\sigma).
\]
For the first identity each orbit of $g$ on $G/H$ of length
$f\mid j$ contributes $f\psi(u^{-1}g^ju)$, where $uH$ lies
in that orbit. The second is character orthogonality in $H$.
Use \eqref{scalarEF} with $D(v)=e^{-v/2}J(v-y)$ and sum
with these coefficients. Its transform is
\[
 \Phi(z)= e^{(z-1/2)y}\int J(v)e^{(z-1/2)v}\,dv.
\]
The term at $1$ gives $m^{-1}\int J$. The endpoint at zero
and the omitted primes contribute $O_{L,K}(e^{-y})$, since only
a bounded number of powers of each omitted prime meet the
support. Since $|\Phi(it)|\ll_{A,L}e^{-y/2}(1+|t|)^{-A}$
by integration by parts, the continuous term is $O_L(e^{-y/2})$.
In the open strip all zeros in the cyclic factorization
$\prod_{\psi\in\widehat H} L_{L^H}(s,\psi)=\zeta_L(s)$
are zeros of $\zeta_L$, with no poles to cancel them. Each
term at a zero $\rho$ contains the factor
\[
 e^{(\rho-1)y}\int_\R J(v)e^{(\rho-1)v}\,dv .
\]
For $\Re\rho>1-\kappa$ this vanishes. Otherwise use rapid
decay of the integral uniformly in the strip and the unit
interval bound above to obtain $O_L(e^{-\kappa y})$ in total.
This proves \eqref{alpsmoothprime} without information on zeros
of Artin functions.

Put
\[
 J_0(y)=\sum_{\substack{p>K,\,j\ge1\\j\log p\le y}}
                \frac{\log p}{p^j},\qquad
 J_k(y)=\mathbb E J_0(y+kV)\quad(k=1,2).
\]
For $u=j\log p-y$, the summands in $J_1$ and $J_2$ carry
the weights $\Pr(V\ge u)$ and $\Pr(2V\ge u)$. The derivative
of the first weight with respect to $y$ is $W(u)$, and the
second weight minus the first is $B_*(u)$. The sums are locally
finite. Summing \eqref{alpsmoothprime}
over $\sigma$, with $\sum_\sigma a_{p,j}(\sigma)=1$, gives
\[
 J_1'(y)=1+O_{L,K}(e^{-\kappa y}),\qquad
 J_2(y)-J_1(y)=\mathbb EV+O_{L,K}(e^{-\kappa y}).
\]
Consequently if $u_*=dT$, $l_*=u_*+V$ and $0\le t\le T$,
\begin{equation}\label{alpsmoothends}
 \begin{aligned}
 \mathbb E[J_0(2l_*-t)-J_0(l_*-t)]
 &=J_2(2u_*-t)-J_1(u_*-t)\\
 &=\mathbb E l_*+O_{L,K}(e^{-\kappa(d-1)T}),
 \end{aligned}
\end{equation}
by integrating $J_1'$ from $u_*-t$ to $2u_*-t$.

\emph{Exponents and prime selection.}
For the given $a_0>0$ put $\theta=1/(10m)$.
Take $d$ sufficiently large that
\[
 \kappa(d-1)>10,\qquad \theta d>a_0+10 .
\]
For every sufficiently large $y$ the interval
$[y,y+y^{1-\theta}]$ contains a completely split prime.
Indeed, in \cite[Theorem 2 and (1.4), p.~3]{BalogOno}
take base field $\Q$, extension $L$, identity conjugacy class,
and $Y=y^{1-\theta}$. Write
\[
 c(L)=
 \begin{cases}12/5&m=1,\\8/3&m=2,\\m&m\ge3.\end{cases}
 \qquad
 0<\epsilon'=\tfrac12(1/c(L)-\theta).
\]
We have $y^{1-1/c(L)+\epsilon'}\le Y\le y$. The number
of unramified completely split primes in $(y,y+Y]$ is
asymptotic to $Y/(m\log y)$.

For the original columns take the least completely split prime
\[
 q_0\in[e^{l_*},e^{l_*}+e^{(1-\theta)l_*}],\qquad
 l=\log q_0,\qquad 0\le l-l_*\le x^{-\theta d}.
\]
The support of $W$ ensures $q_0\in[x^d,2x^d]$ for large $x$.
This selection is measurable and has finitely many outcomes.

\emph{The averaged mixed term.}
Fix a column $Y=Y_b$. For $v\in\R$ and $\lambda\in G$ put
\[
 \mathcal D_\lambda(v)=e^{-v}
 \sum_{p>K,\,j\ge1}\log p\sum_\sigma a_{p,j}(\sigma)
        Y_{\sigma^{-1}\lambda}(v-j\log p).
\]
Then $\|\mathcal D_\lambda\|_\infty\ll n$ by
$\sum_{p^j\le e^v}\log p\ll e^v$ for $v\ge0$
\cite[\S2.2]{MontgomeryVaughan}. The mixed
term with earlier factor $Y$ and later factor $Z$ is
$\sum_\lambda\int_\R\mathcal D_\lambda(v)Z_\lambda(v)\,dv$.
First take the ideal later factor
\[
 Z^*_\lambda(v;s)=n\mathbf1_{(s,2s]}(v)-Y_\lambda(v-s),
 \qquad s=l_* .
\]
Its support lies in $[0,2l]$, so all contributing prime powers
are at most $q_0^2$. In the rectangle term the sum over
$\lambda$ removes the Frobenius weights. With $t=v-j\log p$
we obtain
\[
 n\sum_{\tau}\int_0^T e^{-t}Y_\tau(t)
       \big(J_0(2l_*-t)-J_0(l_*-t)\big)\,dt .
\]
By \eqref{alpsmoothends} its expectation is
\[
 n(\mathbb E l_*) I_1(Y)+O_{L,K}(n^2 e^{-\kappa(d-1)T}).
\]
For the translated part also substitute
$u=t+j\log p-u_*-V$ in the expectation. Before subtraction this
contribution is
\[
 \sum_{\tau,\sigma}\int_0^T\!\!\int_0^T e^{-t}Y_\tau(t)
 Y_{\sigma\tau}(u)
 \sum_{p>K,\,j\ge1}\frac{\log p}{p^j}a_{p,j}(\sigma)
 W(j\log p-(u_*+u-t))\,du\,dt .
\]
Since $u_*+u-t\ge(d-1)T$, \eqref{alpsmoothprime} gives
$M(Y)+O_{L,K}(n^2 T e^{-\kappa(d-1)T})$.
Here $\sigma\mapsto\sigma\tau$ is bijective for each $\tau$.

All jumps of each $Y_\lambda$ occur on the original grid.
Its total variation including the endpoints is $O(n(H+1))$.
Replacing $s=l_*$ by $s=l$ changes $n\mathbf1_{(s,2s]}$ by at
most $3n|l-l_*|$ in $L^1$. For the translated function we have
\[
 \|Y_\lambda(\cdot-l)-Y_\lambda(\cdot-l_*)\|_1
 \le |l-l_*|\operatorname{Var}(Y_\lambda).
\]
Together with $\|\mathcal D_\lambda\|_\infty\ll n$ this bounds
the change in the mixed term by
\[
 O_m\big(n^2(1+Tx^{a_0})x^{-\theta d}\big).
\]
This also covers replacing $\mathbb E l_*$ by $\mathbb E l$ in
the main term. Finally $Z_b$ differs from $Z^*(\cdot;l)$ only
on incomplete end cells and fine cells touching a translated
original grid point, up to null sets. Counting both neighbors
at each jump contributes
\[
 O_m(n^2(H+1)\delta)=O_m((1+T)x^{-4}),
 \qquad \delta=\eta/\lceil x^6\rceil .
\]
All errors per column together are at most $1/(3\sqrt x)$ for
large $x$, uniformly in the original data. Discarding the
nonnegative terms with earlier factor $Z_b$ gives
\[
 \mathbb E P(U_b)\ge
 P(Y_b)-M(Y_b)+n(\mathbb E l) I_1(Y_b)-1/(3\sqrt x).
\]
\end{proof}

\paragraph{Discrete version.}
Put $a=a_0$, $H_0=1$, let $I_*$ count the columns, and regard
each $Y_b$ as a single original function. Use as pieces of $U_b$ the original
functions and $Z_b$ cut into successive blocks of
$b_\delta=\lfloor\log 2/\delta\rfloor$ fine cells, starting
at $\delta\lceil l/\delta\rceil$. Include
$\lceil l/(b_\delta\delta)\rceil+1$ blocks in each column,
padding with zeros. There are $O(l+1)$ blocks because
$b_\delta\delta\ge\log2-\delta$.
For each element of $G$ all pieces together have $O(H+l+1)$ distinct
breakpoints. Indeed changes in the auxiliary values occur
only next to translated original grid points or at block ends.

Here a place over $p$ indexes a residue homomorphism
$\mathcal O_L\to\overline{\mathbb F}_p$.
For $K<p\le q_0^2$ take these places with weights
$\omega_v=1/m$, pushing forward by Frobenius $\varphi_v$
to $s_p$. Indeed, a prime of residue degree $f$ contributes
$f$ residue embeddings with the same Frobenius.
At each such place use
\[
 \begin{gathered}
 m_p=\lceil x^{a+30}\log p\rceil,\quad
 N_1=\lceil x^{2(a+30)}\rceil,\quad
 d_p=\log p/m_p,\quad \alpha_p=(1-1/N_1)d_p,\\
 \mu_j=H_0 q_0^{-3}e^{j d_p},\qquad
 H_0\le\mu_{J_p-m_p}<H_0 e^{d_p}.
 \end{gathered}
\]
For a column $U$ with pieces $F$ put
\[
 c_\tau(j)=\sum_{F}
   \inf_{\mu_j<\mu\le\mu_j e^{\alpha_p}}
     F_\tau\big(\log(H_0/\mu)\big).
\]
Define
\[
 \mathcal I_v(U)=
 \sum_{\substack{\tau\in G,\ j\ge0,\ k\ge1\\j+km_p<J_p}}
 \alpha_p\mu_j\,c_{\varphi_v^k\tau}(j)c_\tau(j+km_p).
\]

Write
\[
 \mathcal S=\sum_{K<p\le q_0^2}\log p
 \sum_{v\mid p}\omega_v\sum_b\mathcal I_v(U_b).
\]
Then
\[
 \sum_b (P(Y_b)-M(Y_b))\le
 \mathbb E\left(\mathcal S-nl\sum_b I_1(Y_b)\right)
             +\frac{2 I_*}{3\sqrt x}.
\]
Indeed apply Proposition~\ref{alpsmooth} and use the following
discretization separately at each prime.
For fixed $v,\tau,k$ multiply the correlation integral for $U_b$
by $H_0$ and substitute $\mu=H_0e^{-u}$. The two arguments
$u-k\log p,u$ now correspond to $p^k\mu,\mu$.
For a nonzero product we need
$H_0/q_0^2<\mu\le H_0/p^k$. Thus both variables lie in
$(\mu_0,H_0]$ and $p^k<q_0^2$. The full cells
$(\mu_j,\mu_{j+1}]$ are carried by $p^k$ to cells $j+km_p$,
and if a point contributes,
\[
 \mu_{j+km_p}=p^k\mu_j<p^k\mu\le H_0\le\mu_{J_p-m_p}.
\]
In particular $j+km_p<J_p$. Outside $O(H+l+1)$ cells
touching a breakpoint of \emph{any individual piece} of either
factor, including boundaries between blocks of equal height, the
two values equal the coefficients in $\mathcal I_v$ throughout
the cell. Using $\alpha_p\mu_j$ in place of the full length
loses a fraction at most $d_p+1/N_1$, since
$1-d_p/(e^{d_p}-1)\le d_p$. Each exceptional contributing
cell has length at most $2d_p H_0/p^k$. As $U_b\le n$, the
total loss at this place for one column is
\[
 \ll \frac{mn^2 H_0}{p-1}\left((H+l+1)d_p+1/N_1\right)
 \ll \frac{mn^2H_0}{p}x^{-27},
\]
by $H\le x^a T$ and $l=O(T)$. Summing with
$\sum_{p\le q_0^2}(\log p)/p\ll l^2$ yields
\[
 H_0\sum_b P(U_b)\le\mathcal S+I_*H_0/(3\sqrt x).
\]

Conversely on each short cell the product of the two sums
of infima is bounded by the product of the actual values.
The short cells are disjoint and
$\alpha_p\mu_j\le\mu_j(e^{\alpha_p}-1)$. Integration and
summation give $\mathcal S\le H_0\sum_b P(U_b)=\sum_b P(U_b)$.

\section{A single extremal assignment of cyclic shifts}\label{altcyclic}

Motivated by the average in Section~\ref{altsplit}, at each
scale we take a finite list of functions and choose a cyclic
shift and a subset of the list. We maximize a single quadratic
expression in the functions and Frobenius classes. Neither the
character nor the ordinate enters this choice.

Write $\mathcal Q=P-M$. Fix $0<\beta<1/32$, $c_*>0$ and $K$
covering the ramified primes. For $0<\epsilon<1/16$ put
\[
 x=e^T,\quad R_0=x^{2\epsilon},\quad
 U=\lceil\epsilon T\rceil,\quad V=\lfloor T/2\rfloor,\quad
 H_0=\log(V/U).
\]
Tile $[U,V)$ by $[b,b+1/2)$ and put
\[
 C_\beta=20m^2/c_*,\qquad
 n_b=\lceil C_\beta R_0 e^{b/2}/b\rceil .
\]
For large $T$ these sizes lie in $[x^\epsilon,x^{0.9}]$ and
$\log n_b\le4b$, since $\epsilon T\le b\le T/2$.

On a common grid of step $0<\eta\le\beta$ take $K_b\ge1$
step functions $\psi_{b,j}$ per cell, supported in $[0,\beta]$
and constant on $[k\eta,(k+1)\eta)$ for every $k\in\mathbb Z$,
with
\[
 0\le\psi_{b,j}\le n_b,\qquad
 \Phi_b=K_b^{-1}\sum_{j<K_b}\psi_{b,j},\qquad
 D_b=\int\Phi_b\ge c_* n_b .
\]
Define
\[
 p_*=\left\lceil\frac{2m\max_b K_b}{\eta}\right\rceil,
 \qquad r_b=\left\lfloor\frac{p_*\eta}{mK_b}\right\rfloor,
 \qquad \frac{\eta}{2m}\le\rho_b=\frac{r_bK_b}{p_*}\le\frac{\eta}{m}.
\]
For each $\tau\in G$ and each $t\in\eta\mathbb N$ in
$[b+\beta,b+1/2-2\beta]$, include $r_b$ copies of the list
$\psi_{b,j}(u-t)$ supported at the group element $\tau$. In each cell the
number of functions is at most $p_*/2$, since the number of starts
times $\eta$ is at most $1/2-3\beta+\eta$. Pad to $p_*$ slots
with empty places in a fixed order.

An assignment $\lambda$ specifies a cyclic rotation in each
cell and, for every triple $(b,\tau,t)$, whether to keep all
its entries or discard them. Write $X_{a,b}$ for the function
in slot $a$ of cell $b$, with value zero on empty or discarded
slots. Choose $\lambda_*$ maximizing
\[
 Z(\lambda)=\frac1{p_*}\sum_{a=1}^{p_*}\left(
 \mathcal Q\Big(\sum_b X_{a,b}\Big)-\sum_b\mathcal Q(X_{a,b})\right)
\]
with ties resolved by a fixed ordering.

\begin{proposition}\label{alpone}
Suppose the nontrivial zeros of $\zeta_L$ lie on the critical line.
For arbitrarily small $\beta$ suppose there are $c_*,K$ as
above and $C'_\beta>0$ such that for arbitrarily small $\epsilon$ and then
arbitrarily large $T$ there exist a grid and lists as above with
\begin{equation}\label{alponetest}
 Z(\lambda_*)\le C'_\beta R_0^2(1+H_0).
\end{equation}
Then every nontrivial irreducible Artin function for $L/\Q$ is entire.
\end{proposition}
\begin{proof}
For $\chi\ne1$ irreducible and $\gamma\in\R$ use $a_\tau$
from Theorem~\ref{alpbridge}. Put
\[
 q_{b,\tau,t}=\frac{\eta R_0e^{t/2}a_\tau(t)}{tD_b},
 \qquad 0\le q_{b,\tau,t}\le
 \frac{4m e^{1/4}\eta}{c_* C_\beta}\le\rho_b .
\]
Rotate the slots in each cell independently and uniformly.
Independently of the rotations and of the other triples, retain
the entries for $(b,\tau,t)$ with probability $q_{b,\tau,t}/\rho_b$.
For a fixed slot the probability of retaining index $j$ of
this triple there is
\[
 \frac{r_b}{p_*}\frac{q_{b,\tau,t}}{\rho_b}
 =\frac{q_{b,\tau,t}}{K_b}.
\]
Hence $F_b=\mathbb E X_{a,b}$ has components
\[
 F_{b,\tau}(u)=\sum_t q_{b,\tau,t}\Phi_b(u-t).
\]
Independence between cells factors the expectations of the
cross terms. Since the width of one cell is $1/2<\log2$,
we have $P(F_b)=0$ and hence
\[
 \mathcal Q\Big(\sum_b F_b\Big)
 =\mathbb E Z(\lambda)-\sum_b M(F_b)\le Z(\lambda_*).
\]
For $F=R_0^{-1}\sum_b F_b$ this gives
$2(M(F)-P(F))\ge-2C'_\beta(1+H_0)$.
In fact on each cell
\[
 e^{-u/2}F_\tau(u)=
 \sum_{b,k}\frac{\eta\Phi_b(k\eta)}{D_b}\,
      e^{-(u-t_k)/2}\frac{a_\tau(t_k)}{t_k},\qquad
 t_k=\eta\lfloor u/\eta\rfloor-k\eta,
\]
omitting ineligible starts. For each $b$ the full set of weights
satisfies $\sum_k\eta\Phi_b(k\eta)/D_b=1$.
The grid estimate of Theorem~\ref{alpbridge} therefore gives
variation $O(1/b)$ and $L^1$ error $O(\beta/b)$ on cell $b$,
independently of $c_*,\eta$.
Applying \eqref{alpEF} as in that
proof, divide by $H_0^2$ and let $T\to\infty$, then
$\epsilon\downarrow0$, then $\beta\downarrow0$ along the
permitted sequences. Character isolation gives $d_\chi(\gamma)\ge0$
and the same completion argument proves the assertion.
\end{proof}

\paragraph{Necessity of the analytic test.}
Conversely, under the line hypothesis and entireness, take
$\eta=c_*=\beta$, $K_b=1$ and $\psi_{b,0}=n_b\mathbf1_{[0,\beta)}$.
Corollary~\ref{alpconverse} applied in each slot gives, uniformly in
the assignment,
\[
 Z(\lambda)_+\ll_{L,K,\beta}\sum_b n_b^2e^{-b}\ll_{L,K,\beta}R_0^2/U,
\]
since each occupied slot in cell $b$ contributes at most
$\beta^2n_b^2 e^{-b}/m$ in the subtracted self term.
This proves necessity of \eqref{alponetest} for some lists.
\section{An exact growth criterion for the prime sums}\label{alprate}
We measure how the best diagonal constant grows with the
length of the support. The argument uses classical Artin and
Hecke theory \cite[Ch.~VII]{N} and is independent of the
height estimates of Section~\ref{altarith}.

For related one-sided estimates and the use of Landau's
theorem over totally real fields, see Axiom Math
\cite[Proposition~5.5 and Theorem~5.7]{Axiom}.
OpenAI \cite[Theorem~3.1]{OAI} uses a single conjugacy class
and a range of dilations. Here we determine the growth rate of
the best constant for intervals of fixed width.

\subsection*{Two intervals detect the line hypothesis}

Recall $f^{c,x}$ and $E_c(x)$ from Section~\ref{laplacepart}.
We record the converse to the two-interval test.

\begin{theorem}\label{alplandau}
For this single choice of $\beta,K$ the following are equivalent.
\begin{enumerate}
\item All nontrivial zeros of $\zeta_L$ lie on the critical line.
\item $|E_c(x)|\ll_{L,K,\beta}1$ for all $x>\beta$ and $c\in G$.
\item For every $\eta>0$ one has
$E_c(x)\le C_\eta e^{\eta x}$ for all $x>\beta$ and $c\in G$.
\end{enumerate}
One representative per conjugacy class suffices. More generally,
a one-sided bound $E_c(x)\le C e^{\alpha x}$ for some fixed
$\alpha\ge0$ excludes nontrivial zeros of $\zeta_L$ in
$\Re s>1/2+\alpha$.
\end{theorem}

\begin{proof}
Put $b(u)=e^{-u/2}\mathbf1_{[0,\beta)}(u)$. The two translates give
\[
 A_\tau(y)=\widehat b(y)
 \big(\mathbf1_{\tau=1_G}+\mathbf1_{\tau=c}e^{iyx}\big)
 \ll (1+|y|)^{-1}
\]
uniformly in $c,x$. Under (1) apply \eqref{alpEF}. The unit
interval estimate for the absolute orders bounds the discrete
sum absolutely, and the error integral is bounded as well.
This proves the second assertion, which implies the third.

Conversely, apply Lemma~\ref{onewaylap} for each
$0<\alpha<1/2$ and use the functional equation. The assertion
for $\alpha\ge1/2$ is vacuous, and the case $\alpha=0$ follows
from the same lemma. Since $E_c$ is constant on conjugacy
classes, one representative per class suffices.
\end{proof}

\subsection*{A fixed width and the growth of the best constant}

Keep $L/\Q$, $G$, $K$ and fix just one $0<\beta\le1/10$.
For $T\ge1$ consider every nonzero list in the second condition
of Corollary~\ref{alpconverse} supported in $[0,T]$. Define
\[
 E(f)=\sum_i n_i^2e^{-t_i},\qquad
 C(T)=\sup_f\frac{(P(f)-M(f))_+}{E(f)},\qquad
 \alpha_L=\sup_{\zeta_L(\rho)=0,\ 0<\Re\rho<1}
          (\Re\rho-1/2).
\]
The definition of $C(T)$ uses only Frobenius powers and
elementary integrals. Spacing bounds the length of each list
by $m(1+T/\beta)$. No Artin orders enter the supremum.

For quotients of entire functions of order at most one, Nilsson
\cite[Theorem~4.1]{Nilsson} recovers the supremum of the real
parts of the zeros and poles in centered coordinates, truncated
below at zero. He uses the exponential growth of the weighted
integral of the negative part of an explicit formula, with a
test function positive on $(-1/2,1/2)$. For the completed Dedekind
function with its poles at $0,1$ removed the exponent is $\alpha_L$.
Here we use the supremum over separated intervals. At exponent
zero its growth also detects poles of the individual Artin functions.

\begin{theorem}\label{alpgrowth}
For every such width,
\[
 \limsup_{T\to\infty}\frac{\log(1+C(T))}{T}=\alpha_L .
\]
When $\alpha_L=0$ there are just two possibilities.
\begin{enumerate}
\item If all nontrivial irreducible Artin functions of $L/\Q$
are entire, then $C(T)=O(1)$.
\item If any such function has a pole, then $C(T)\asymp T$.
\end{enumerate}
In particular $C(T)=o(T)$ is equivalent to the conjunction of
the line hypothesis for $\zeta_L$ and Artin holomorphy for $L/\Q$.
\end{theorem}

\begin{proof}
Without assuming the critical line, the contour shift in
\eqref{alpEF} gives the same error term and the discrete sum
\[
 \sum_{\psi,\rho}(\ord_\rho L(s,\psi))
 \int_\R h_\psi(v)e^{(\rho-1/2)v}\,dv
 \qquad(0<\Re\rho<1).
\]
All orders are supported on zeros of $\zeta_L$ by the same
Brauer and Aramata--Brauer argument. Their total absolute value
in each unit interval of ordinates is still $O_L(\log(3+|j|))$.
Write $z=\rho-1/2$, $b_i=n_i e^{-t_i/2}$ and
$D(z)=\int_0^\beta e^{(z-1/2)u}\,du$. Before multiplication
by the character coefficient, the contribution of a pair
$i,k$ has absolute value
\[
 \left|b_i b_k e^{z(t_k-t_i)}D(z)D(-z)\right|
 \ll_L b_i b_k e^{\alpha_L T}(1+|\Im\rho|)^{-2},
\]
since $|\Re z|\le\alpha_L$ by reflection and
$D(\pm z)\ll(1+|\Im z|)^{-1}$ uniformly for $|\Re z|\le1/2$.
The archimedean and omitted prime errors are $O_{L,K,\beta}(E(f))$
as in Corollary~\ref{alpconverse}. Cauchy--Schwarz gives
\[
 (\sum b_i)^2\le m(1+T/\beta)E(f),\qquad
 C(T)\ll_{L,K,\beta}T e^{\alpha_L T}.
\]
Conversely, for $x+\beta\ge1$ the two intervals of
Lemma~\ref{onewaylap} give $E_c(x)\le 2C(x+\beta)$ since their
energy is two. If the limsup were smaller than $\alpha_L$, choose
$a$ strictly between them. Then $E_c(x)\le C_a e^{ax}$ for every
$c$ and all $x>\beta$, by local boundedness on the remaining
bounded range. The lemma would exclude all zeros with $\Re\rho>1/2+a$,
contrary to the definition of $\alpha_L$.

Now assume $\alpha_L=0$. The bounded case follows from
Corollary~\ref{alpconverse}. If there is a pole, take
$d_\chi(\gamma)<0$ and $a_\tau,B_\tau$ as in
Theorem~\ref{alpbridge}. Fix $1<q<2$ so that
\[
 q(y-\omega)\notin 2\pi\mathbb Z
 \quad\text{whenever }y\in\operatorname{supp}\nu,\quad
 \omega\in\{0,\gamma,-\gamma\},\quad y\ne\omega .
\]
Only countably many spacings are excluded. For each $\tau$ and
$0\le j<N$ take a pulse at $jq$ of height
$e^{jq/2}a_\tau(jq)$, omitting zeros. These lists are admissible
at $T=(N-1)q+\beta$ with $E(f)\ll_L N$. Put
\[
 D_\beta(y)=\int_0^\beta e^{(-1/2+iy)v}\,dv.
\]
It never vanishes on $\R$ since $|e^{(-1/2+iy)\beta}|<1$.
For $y\in\operatorname{supp}\nu$ and a nonresonant $\omega$,
\[
 \left|\frac1N\sum_{j=0}^{N-1}e^{i(y-\omega)jq}\right|
 \le\frac{2}{N|1-e^{i(y-\omega)q}|}.
\]
Thus
\[
 \frac{A_\tau(y)}N
 =D_\beta(y)\frac1N\sum_{j=0}^{N-1}a_\tau(jq)e^{iyjq}
 \longrightarrow D_\beta(y)B_\tau(y).
\]
The left side is $O_L((1+|y|)^{-1})$, so dominated convergence
applies to the discrete sum in \eqref{alpEF}. The continuous
error is $O_{L,K,\beta}(N)$. The computation at the end of
Theorem~\ref{alpbridge} gives
\[
 \lim_{N\to\infty}\frac{P(f)-M(f)}{N^2}
 =-\frac{m}{\chi(1)}\,|D_\beta(\gamma)|^2 d_\chi(\gamma)
 \left(1+\mathbf1_{\{\gamma=0,\ \chi=\bar\chi\}}\right)>0 .
\]
With $N=1+\lfloor(T-\beta)/q\rfloor$ we obtain
$C(T)\gg N^2/E(f)\gg N\asymp T$ for all large $T$.
\end{proof}

\paragraph{One prime sum for the Dedekind line.}
Li \cite[Proposition~7.5, (7.10)]{LiGRH} interpolates between
successive fourth powers for an inert-prime remainder.
Holtz \cite[Theorem~1.1 and Lemma~2.1]{Holtz} uses fourth-power
quadrature for an averaged prime-power remainder involving a
quadratic character. Here we recover the
exponent of Theorem~\ref{alpgrowth} from a difference of two
sums with one fixed irrational weight on the identity class.
Fix an irrational $0<\theta<1$ and put
$d=1-\theta/m$. At unramified primes put
$a(p)=1-\theta s_p(1_G)$, so the weight is $1-\theta$ at
completely split primes and $1$ otherwise. Set $a(p)=0$ at
ramified primes. Use the kernel
\[
 F(y)=\int_0^y\frac{1-(1-v)_+^4}{v}\,dv .
\]

\begin{theorem}\label{alpfourth}
For each sufficiently large integer $k$ put $X=k^4$ and choose
any $Y\ge2X$, $Z\ge Y\sqrt X$. Write
\[
 D_k=\sum_{p\le Z}a(p)\log p
 \left(\frac{F(X/p)}X-\frac{F(Y/p)}Y\right)-4d\log(Y/X).
\]
Then
\[
 \limsup_{k\to\infty}
 \frac{\log(1+\sqrt X(D_k)_+)}{\log X}=\alpha_L .
\]
Thus $D_k\le X^{-1/2+o(1)}$ suffices for the line hypothesis
for $\zeta_L$. Conversely that hypothesis gives $|D_k|\ll_L X^{-1/2}$.
\end{theorem}

\begin{proof}
Put $R(y)=4-F(y)/y$ and
\[
 S(x)=\sum_p\frac{a(p)\log p}{p}R(x/p)-4d\log x .
\]
We have
\[
 R(y)=4\int_0^1\!\int_0^1[1-(1-uvy)_+^3]\,du\,dv
 \ll\min(y,1).
\]
The series converges absolutely and the omitted tail in the
difference contributes $O(Y/Z)$ by $\sum_{p\le v}\log p\ll v$. Thus
\begin{equation}\label{alpfourthdiff}
 D_k=S(Y)-S(X)+O(X^{-1/2}).
\end{equation}
Also $\frac{d^2}{dt^2}S(e^t)=O(1)$ for $t\ge0$.
Indeed the formula for $F$ gives, for $j=1,2$,
\[
 \left|\left(y\frac{d}{dy}\right)^j R(y)\right|
 \ll\begin{cases}
 y,&0<y\le1,\\
 (1+\log y)/y,&y>1 .
 \end{cases}
\]
Sum over dyadic intervals on either side of $e^t$.

For $0<\Re z<1$ each scaling variable in the double
integral contributes $\int_0^1u^z\,du=(1+z)^{-1}$, and
integration by parts gives
$\int_0^\infty[1-(1-y)_+^3]y^{-z-1}\,dy
=(3/z)\int_0^1(1-y)^2y^{-z}\,dy$. Hence
\[
 M(z)=\int_0^\infty R(y)y^{-z}\frac{dy}{y}
 =\frac{24}{z(1+z)^2(1-z)(2-z)(3-z)} .
\]
With nontrivial zeros repeated by multiplicity we claim
\begin{equation}\label{alpfourthef}
 \begin{aligned}
 S(x)=b
 &-\sum_{\rho\ {\rm of}\ \zeta_\Q}M(\rho-1)x^{\rho-1}\\
 &+\frac\theta m\sum_{\rho\ {\rm of}\ \zeta_L}M(\rho-1)x^{\rho-1}
 +O_L(x^{-1/2})\qquad(x\ge1)
 \end{aligned}
\end{equation}
for a real constant $b$. To see this, write
$\mathcal D_E=-\zeta_E'/\zeta_E$ and replace the prime
coefficients by the Dirichlet coefficients of
$\mathcal D_\Q-(\theta/m)\mathcal D_L$. At an unramified
prime $p$ the coefficient of $p^{-s}$ is
$(1-\theta s_p(1_G))\log p=a(p)\log p$.
The absolute differences up to $v$ sum to $O_L(\sqrt v)$,
since $\sum_{j\ge2,\,p^j\le v}\log p\ll\sqrt v+v^{1/3}\log(2v)$.
As $4-R(y)\ll(1+\log y)/y$ for $y\ge1$, dyadic summation on
both sides of $x$ changes $S$ by a constant plus $O_L(x^{-1/2})$.

Apply Mellin inversion to the full series, shifting
\[
 M(z)x^z\bigl(\mathcal D_\Q(1+z)-(\theta/m)\mathcal D_L(1+z)\bigr)
\]
from $\Re z=1/2$ to $-3/2$. The residue at zero is $4d\log x$
plus a constant, and that at $-1$ is $O_L(x^{-1}\log^2(2x))$.
On the new line the functional equations give logarithmic
growth. For horizontal segments choose heights in $[j,j+1]$
at distance $\gg_L1/\log j$ from both sets of zero ordinates
by the unit interval count, and use their negatives as well.
The logarithmic derivatives are $O_L(\log^2 j)$ there by
subtracting the completed Hadamard derivatives at $2+it$
at the same height $t$, summing distant zeros with inverse
square decay and using Stirling. Since $M(z)\ll |z|^{-6}$
at infinity this proves \eqref{alpfourthef} with absolute
convergence. Hence $S(x)\to b$ by nonvanishing on $\Re s=1$
and dominated convergence. Aramata--Brauer puts the zeros of
$\zeta_\Q$ among those of $\zeta_L$, so \eqref{alpfourthdiff}
and \eqref{alpfourthef} give the upper bound and the asserted
estimate under the line hypothesis.

If the limsup were smaller than $\alpha_L$, choose $a$ strictly
between them and put $\delta=1/2-a>0$. Then
$S(X)\ge S(Y)-O(X^{-\delta})$ for $X=k^4$.
Given $k^4\le x\le(k+1)^4$, let $Y_k,Y_{k+1}$ be the two
chosen upper endpoints. Since $4\log(1+1/k)=O(x^{-1/4})$,
linear interpolation in $\log x$ has error $O(x^{-1/2})$ by the
second derivative bound. Taking $y$ to be the endpoint
with smaller $S$ gives, for every large $x$,
\[
 S(x)\ge S(y)-O(x^{-\delta})\quad\text{for some }y\ge3x/2 .
\]
Iterate with $x_0=x$, $x_{i+1}\ge3x_i/2$ chosen as above.
Since $S(x_i)\to b$ and
$\sum_i x_i^{-\delta}\le x^{-\delta}/(1-(2/3)^\delta)$,
we get $S(x)-b+Cx^{-\delta}\ge0$ on $[1,\infty)$
after increasing $C$.

Integrate this nonnegative function against $x^{-z}dx/x$
on $[1,\infty)$. By \eqref{alpfourthef} its transform continues
meromorphically from $\Re z>0$ to $\Re z>-\delta$, with only
possible simple poles at $z=\rho-1$ of residue
\[
 M(\rho-1)\left(\frac\theta m\ord_\rho\zeta_L
                         -\ord_\rho\zeta_\Q\right).
\]
The integrated zero sums converge normally away from their poles.
At a real pole this residue is negative since $\zeta_\Q$ has
no real zero in $(0,1)$ and $M<0$ on $(-1/2,0)$.
If the abscissa of convergence exceeded $-\delta$, the positivity
argument of Lemma~\ref{onewaylap} after $x=e^t$ would force
a singularity there. A negative residue is impossible on
approaching from the right. The transform is therefore holomorphic
for $\Re z>-\delta$. Yet for every zero $\rho$ of $\zeta_L$
with $\Re\rho>1/2+a$ we have
\[
 \frac{\theta}{m}\ord_\rho\zeta_L\notin\mathbb Z,\qquad
 M(\rho-1)\ne0 .
\]
Such a zero exists by $a<\alpha_L$, a contradiction.
\end{proof}

\begin{corollary}\label{alplimit}
For the two intervals of Theorem~\ref{alplandau} put
\[
 C_2(T)=\frac12\sup_{c\in G,\ \beta<x\le T-\beta}(E_c(x))_+.
\]
Then
\[
 \lim_{T\to\infty}\frac{\log(1+C_2(T))}{T}
 =\lim_{T\to\infty}\frac{\log(1+C(T))}{T}=\alpha_L .
\]
\end{corollary}
\begin{proof}
Since $0\le C_2(T)\le C(T)$, by Theorem~\ref{alpgrowth}
it suffices to prove $1+C_2(T)\gg_a e^{aT}$ for each
$0<a<\alpha_L$ and all sufficiently large $T$.

For $F=L,\Q$ let $Z_F$ be the multiset of $z=\rho-1/2$ from
nontrivial zeros of $\zeta_F$. With $H,W$ as in
Section~\ref{laplacepart}, uniformly for $x>\beta$ we have
\begin{equation}\label{alptwosums}
 \begin{aligned}
 mE_{1_G}(x)&=-\sum_{z\in Z_L}W(z)e^{zx}+O(1),\\
 \sum_{c\in G}E_c(x)&=-\sum_{z\in Z_\Q}W(z)e^{zx}+O(1).
 \end{aligned}
\end{equation}
Indeed in the general explicit formula of Theorem~\ref{alpgrowth},
\[
 mh_\chi(v)=2\chi(1)H(v)+
 \overline{\chi(c)}H(v-x)+\chi(c)H(v+x).
\]
The first term contributes $O(1)$ since
$W(z)\ll_\beta(1+|\Im z|)^{-2}$ on $|\Re z|\le1/2$.
The continuous error is bounded since the energy is two.
For $c=1_G$ use the regular character, and in the sum over $c$
only the trivial character survives in the two translates.
Their contributions agree by evenness of $W$ and invariance of
each $Z_F$ under negation, canceling the factor two in
\eqref{alpEF}.

Choose $z_*\in Z_L$ with $\sigma_*=\Re z_*>a$.
Choose $0<\epsilon<1/4$ with $(1-2\epsilon)\sigma_*>a$.
Since $B_\delta(z_*)\to1$ as $\delta\downarrow0$, we can take
$0<\delta\le1$ so small that
\[
 (1-2\epsilon)\sigma_*+\epsilon\log|B_\delta(z_*)|>a,
 \qquad
 B_\delta(z)=\frac1{2\delta}\int_{-\delta}^\delta e^{zu}\,du .
\]
Let $X=(1-2\epsilon)T$, $n=\lfloor\epsilon T\rfloor$,
and $\mu_n$ be the $n$-fold convolution of the uniform
probability on $[-\delta,\delta]$. Put
\[
 A_c(t)=\int E_c(X+t+u)\,d\mu_n(u).
\]
For $t$ in any fixed bounded interval and $T$ sufficiently large
the sampled arguments lie in $(\beta,T-\beta]$, so
$A_c(t)\le2C_2(T)$. In \eqref{alptwosums} this averaging
replaces $e^{zx}$ by $e^{zX}B_\delta(z)^n e^{zt}$.
Choose a fixed $Y>|\Im z_*|$ so large that
$|B_\delta(z)|\le e^{-2/\epsilon}$ for $|\Re z|\le1/2$,
$|\Im z|>Y$. The contribution of these ordinates is
$O(e^{X/2-2n/\epsilon})=o(1)$, since
$\sum_{z\in Z_F}|W(z)|<\infty$.

To bound $\sum_c A_c(t)$ from below, annihilate the finitely
many terms with $z\in Z_\Q$ and $|\Im z|\le Y$.
For each distinct such $z=\sigma+i\gamma$ put
\[
 b_z=\pi/|\gamma|,\qquad
 \lambda_z=\frac{\delta_0+e^{-\sigma b_z}\delta_{b_z}}
                  {1+e^{-\sigma b_z}} .
\]
Here $\gamma\ne0$ by the alternating series for $\zeta_\Q$,
so $1+e^{-\sigma b_z}e^{zb_z}=0$.
Let $\lambda$ be the convolution of the $\lambda_z$, taking
$\delta_0$ for an empty list. It has fixed bounded support,
$\lambda(\{0\})>0$ and $\int e^{zv}\,d\lambda(v)=0$ for
each retained $z\in Z_\Q$. Thus for $0\le t\le1$,
\[
 \int\sum_c A_c(t+v)\,d\lambda(v)=O(1).
\]
With $\lambda_0=\lambda(\{0\})>0$ this implies
\[
 -O(1)-2(m-\lambda_0)C_2(T)
 \le\lambda_0 A_{1_G}(t)\le 2\lambda_0 C_2(T),
\]
using the upper bound for all other terms. Hence
$|A_{1_G}(t)|\ll1+C_2(T)$.

Finally, for the $r$ distinct retained exponents in $Z_L$,
choose $h>0$ with $(r-1)h\le1$ and $2Yh<2\pi$.
The numbers $e^{zh}$ are distinct. Evaluating the averaged
identity for $mA_{1_G}$ at $t=jh$, $0\le j<r$, gives a
linear system with fixed Vandermonde matrix
$\big((e^{zh})^j\big)_{j,z}$. Its inverse bounds each coefficient
by $O(1+C_2(T))$. In particular $W(z_*)\ne0$ gives
\[
 1+C_2(T)\gg |W(z_*)|e^{\sigma_* X}|B_\delta(z_*)|^n
 \gg e^{aT}.
\]
Let $a\uparrow\alpha_L$.
\end{proof}

\subsection*{The limiting linear coefficient}

Under the critical-line hypothesis we prove that $C(T)/T$ from
Theorem~\ref{alpgrowth} converges and relate the limit to the
negative orders.

\begin{theorem}\label{alplinear}
Assume the line hypothesis for $\zeta_L$. Then
$\Lambda_\beta=\lim_{T\to\infty}C(T)/T$ exists independently
of $K$. It is positive exactly when a nontrivial irreducible
Artin function has a pole. Moreover
\[
 \Lambda_\beta\ll_L\beta\log(3/\beta),\qquad
 \Lambda_\beta=O_L(\beta)\ \ (\beta\downarrow0)
 \quad\Longleftrightarrow\quad
 \sup_{\chi,y}(-d_\chi(y))_+<\infty .
\]
\end{theorem}
\begin{proof}
By homogeneity, allowing also the empty list,
\[
 \frac{C(T)}{T}=\sup_{E(f)\le T}\frac{P(f)-M(f)}{T^2}.
\]
With $b_i=n_i e^{-t_i/2}$ put
\[
 V_{\tau,y}=\frac1T\sum_{i:\tau_i=\tau}b_i e^{iyt_i},\qquad
 A_\tau(y)=TD_\beta(y)V_{\tau,y}.
\]
For the finite set of ordinates in $\operatorname{supp}\nu$
with $|y|\le Y$ put
\[
 Q_Y(V)=-\frac1{2m}\sum_{\psi,|y|\le Y}
 d_\psi(y)|D_\beta(y)|^2
 \sum_{\sigma,\tau}\overline{\psi(\sigma)}
 V_{\sigma\tau,y}\overline{V_{\tau,y}}.
\]
By \eqref{alpEF} and the error estimate in the proof of
Corollary~\ref{alpconverse},
\[
 \left|\frac{C(T)}T-\sup Q_Y(V)\right|
 \ll_{L,K,\beta} T^{-1}+\frac{\log(3+Y)}Y .
\]
Indeed $|V_{\tau,y}|\le(1/T+1/\beta)^{1/2}$ by spacing,
$|D_\beta(y)|\ll(1+|y|)^{-1}$, and the unit interval count
bounds the tail. The $K$ dependence is confined to the first term.

For fixed $Y$ and $\delta>0$ there is $B<\infty$ such that
every interval of length $B$ contains $s$ with
$|e^{iys}-1|<\delta$ at all retained ordinates. Indeed a finite
$\delta$-net of the phase orbit by orbit points exists by
compactness of its closure. If the net uses times $t_j$, compare
the phases at $x+\max_j t_j$ with the net and take
$s=x+\max_j t_j-t_k$ for a matching $k$. This works in
$[x,x+B]$ with $B=\max_j t_j-\min_j t_j$.

Take a list of length parameter $R$ with energy at most $R$.
Make $N=\lfloor T/(R+B+\beta)\rfloor$ copies. For $0\le j<N$
choose a return $s_j$ in $[x_j,x_j+B]$, where
$x_j=j(R+B+\beta)$. In copy $j$ replace
$(t_i,n_i)$ by $(t_i+s_j,n_i e^{s_j/2})$, preserving $b_i$.
The copies are strictly separated and the energy is at most
$NR\le T$. The new vector satisfies
\[
 \widetilde V_{\tau,y}
 =\frac RT\sum_{j=0}^{N-1}e^{iys_j}V_{\tau,y},\qquad
 \left|\widetilde V_{\tau,y}-\frac{NR}T V_{\tau,y}\right|
 \le\delta\frac{NR}T(1/R+1/\beta)^{1/2}.
\]
Writing $s_Y(T)=\sup Q_Y(V)$, the finite quadratic form and
$NR/T\to R/(R+B+\beta)$ give
\[
 \liminf_{T\to\infty}s_Y(T)
 \ge\left(\frac R{R+B+\beta}\right)^2s_Y(R)
     -O_{L,\beta,Y}(\delta).
\]
Let $R\to\infty$ along a sequence realizing the limsup, then
$\delta\downarrow0$ at fixed $Y$, and finally $Y\to\infty$.
This proves existence, and Theorem~\ref{alpgrowth} gives the
positivity assertion.

For the bounds as $\beta\downarrow0$, put
$M(Z)=\max_{\psi,|y|\le Z}(-d_\psi(y))_+$.
At any fixed finite set of distinct frequencies the exponentials
are asymptotically orthonormal in $L^2([0,T],du/T)$.
For $0<h\le\beta$ replace each weighted interval by
$b_i e^{-(u-t_i)/2}\mathbf1_{[t_i,t_i+h)}(u)$. By disjointness
the sum of squared norms over $\tau$ is
$(1-e^{-h})E(f)/T\le h$. Since the finite Gram matrix
tends to the identity, Bessel's inequality gives uniformly
over the lists
\[
 \sum_{\tau,y}|D_h(y)V_{\tau,y}|^2\le (1+o(1))h
\]
on that set. For $|y|\le1/h$ we have $|D_h(y)|\gg h$ by taking
real parts. Apply this first to $|y|\le1/\beta$ with $h=\beta$,
then on $2^{j-1}/\beta<|y|\le 2^j/\beta$ with $h=\beta/2^j$.
On each such set $|D_\beta(y)|\ll h$. Discarding the nonpositive
terms of $Q_Y$ by the square identity in Corollary~\ref{alpconverse},
letting $T\to\infty$ for fixed $Y$ and then $Y\to\infty$, gives
\[
 \Lambda_\beta\ll_L\beta\sum_{j\ge0}2^{-j}M(2^j/\beta).
\]
The unit interval bound gives $M(Z)\ll_L\log(3+Z)$, yielding
the asserted logarithmic estimate. If the pole orders are
bounded, the geometric series gives $\Lambda_\beta\ll_L\beta$.
Conversely use the progression in Theorem~\ref{alpgrowth}
with $q\in(\beta,2\beta)$ avoiding the same countable set.
For a negative
order at $|\gamma|\le1/\beta$, take $T=(N-1)q+\beta$.
The progression limit and $E(f)\ll_L N$ give
\[
 \Lambda_\beta\gg_L
 \frac{|D_\beta(\gamma)|^2}{q}(-d_\chi(\gamma))_+
 \gg_L\beta(-d_\chi(\gamma))_+ .
\]
The constants are uniform in $\chi,\gamma$, proving the equivalence.
\end{proof}

\subsection*{The leading constant as the interval width tends to zero}

Under the line hypothesis and Artin holomorphy,
Corollary~\ref{alpconverse} bounds $C(T)$ uniformly in $T$
for each fixed $\beta$. We now determine the
leading term of the optimal bound as $\beta\downarrow0$.

\begin{theorem}\label{alpsharp}
Fix $L$ and $K$ as in Theorem~\ref{alpgrowth} and put
$C_*(\beta)=\sup_{T\ge1}C(T)$. If the line hypothesis for
$\zeta_L$ and Artin holomorphy for $L/\Q$ hold, then
\[
 C_*(\beta)=\frac{\beta}{2}\log\frac1\beta+O_{L,K}(\beta)
 \qquad(\beta\downarrow0).
\]
The lower bound with this leading coefficient holds unconditionally.
\end{theorem}

\begin{proof}
\emph{A list of logarithms.}
Put $N=\lfloor1/(2\beta)\rfloor$, $H_N=\sum_{n\le N}1/n$
and $d=1-e^{-\beta}$. For every group element take height one at all
starts $\log n$, $1\le n\le N$. Consecutive starts differ by
at least $1/N>\beta$. Then
\[
 E(f)=mH_N,\qquad I_0(f)=mN\beta,\qquad I_1(f)=mdH_N.
\]
Whenever $p^j\mid n$, translation by $j\log p$ takes the whole
interval at $\log(n/p^j)$ to the one at $\log n$, for every
initial and corresponding translated group element. Thus
\[
 P(f)\ge md\sum_{n\le N}\frac1n
            \sum_{\substack{p^j\mid n\\p>K,\ j\ge1}}\log p
 =md\left(\frac12\log^2 N+O_K(\log N)\right).
\]
Indeed $\sum_{p^j\mid n}\log p=\log n$ and
\[
 \sum_{n\le N}\frac{\log n}{n}=\tfrac12\log^2 N+O(1),\qquad
 \sum_{p\le K}\sum_{j\ge1}\log p
       \sum_{\substack{n\le N\\p^j\mid n}}\frac1n
 \le H_N\sum_{p\le K}\frac{\log p}{p-1}.
\]
The first estimate follows by integral comparison.
Since $M(f)/E(f)=N\beta d$, we obtain
\[
 C_*(\beta)\ge\frac d2\log N-O_K(d).
\]

\emph{The archimedean coefficient.}
For the reverse inequality retain the continuous term in
\eqref{alpEF}. Write the completion factor of $L(s,\psi)$ as
\[
 q_\psi^{s/2}\prod_{j=0}^1\Gamma_{\R}(s+j)^{r_{\psi,j}},
 \qquad
 \Gamma_{\R}(s)=\pi^{-s/2}\Gamma(s/2),\qquad
 r_{\psi,0}+r_{\psi,1}=\psi(1).
\]
The dual has the same conductor and archimedean multiplicities.
Moving the two gamma integrals to the critical line gives
\[
 \begin{aligned}
 2(P(f)-M(f))
 &=\frac1{2\pi}\int_\R\sum_\psi
      D_\psi(y)\widehat h_\psi(y)\,dy
      -\sum_{\psi,y}d_\psi(y)\widehat h_\psi(y)
      +O_{L,K}\left(\sum_\tau\|g_\tau\|_2^2\right),\\
 D_\psi(y)&=\log q_\psi+2\sum_{j=0}^1r_{\psi,j}
   \Re\frac{\Gamma_{\R}'}{\Gamma_{\R}}(1/2+j+iy)
   =\psi(1)\log(3+|y|)+O_L(1).
 \end{aligned}
\]
The error accounts for the omitted primes as in \eqref{alpEF}.
By Corollary~\ref{alpconverse}, $\widehat h_\psi(y)\ge0$,
and the discrete sum being subtracted is nonnegative under
our hypotheses. The regular character gives the exact identity
\[
 \sum_\psi\psi(1)\widehat h_\psi(y)=\sum_\tau|A_\tau(y)|^2.
\]
Also $\sum_\tau\|g_\tau\|_2^2=dE(f)$ by disjointness.

For $0<r\le\beta$, the translation estimate in
Corollary~\ref{alpconverse} gives
$\sum_\tau\|g_\tau(\cdot+r)-g_\tau\|_2^2\ll rE(f)$
with an absolute constant. Uniformly in $\beta,y$,
\[
 \log(3+|y|)\le \log(1/\beta)+O(1)
       +\frac12\int_0^\beta |e^{iyr}-1|^2\,\frac{dr}{r}.
\]
For $\beta|y|\ge1$ use the bounded integral of $\cos v/v$
from $1$ to $\beta|y|$. For smaller arguments the constant suffices.
By Plancherel the integral remainder is bounded by a constant
times
\[
 \int_0^\beta\sum_\tau\|g_\tau(\cdot+r)-g_\tau\|_2^2
    \frac{dr}{r}\ll \beta E(f).
\]
Thus
\[
 2(P(f)-M(f))\le d\log(1/\beta)E(f)+O_{L,K}(\beta E(f)).
\]
Together with $d=\beta+O(\beta^2)$ and
$\log N=\log(1/\beta)+O(1)$ this proves the theorem.
\end{proof}

\section{Two widths and finite Fourier arrays}\label{alphol}

In Section~\ref{altsign} we chose the frequency to isolate one
character order. Here two widths suffice for every finite set
of frequencies, and we can choose them before selecting any
zero. Fix $0<B\le1/10$ throughout.

\begin{proposition}\label{alpfixed}
Fix $K$ covering the ramified primes. For every
$0<\epsilon<1/16$ and all sufficiently large $U$ put $X=e^U$
and $\eta=e^{-U}$. For every integer
$X^\epsilon\le n\le X^{0.9}$ there is a finite family of
test functions $\phi_{n,J}$ supported in $[0,B]$, constant on the
half-open cells of mesh $\eta$ and taking values in $[0,1]$.
For each fixed complex $z$, once $U$ is sufficiently large
depending also on $z$, uniformly in $n$,
\begin{equation}\label{alpfixedfreq}
 D_{n,J}(z)=\int_{\R}e^{(-1/2+z)s}\phi_{n,J}(s)\,ds,
 \qquad \max_J |D_{n,J}(z)|\ge c_z>0 .
\end{equation}
Here $c_z$ is independent of $\epsilon,U,n$.
For every finite list of allowed sizes $n_i$, group elements $\tau_i$,
starts $t_i\in\eta\mathbb N$ with $t_i+B\le U$ and spacing
strictly greater than $B$ for each group element, choose $J_i$ freely
at each occurrence. Then
\begin{equation}\label{alpfixedlist}
 \begin{aligned}
 f_\tau(u)&=\sum_{\tau_i=\tau}n_i\phi_{n_i,J_i}(u-t_i),\\
 P(f)-M(f)&\le C'\sum_i n_i^2e^{-t_i}
              (\log n_i+\epsilon U)+1 ,
 \end{aligned}
\end{equation}
with $C'$ independent of $\epsilon,U$ and the list.
\end{proposition}

\begin{proof}
For every admissible $n$ use the same two functions
$\mathbf1_{[0,\eta\lfloor w/\eta\rfloor)}$ with
$w\in\{B,B/\sqrt2\}$. For fixed $z$ their limiting transforms are
\[
 \int_0^w e^{(z-1/2)s}\,ds=
 \begin{cases}
 w,& z=1/2,\\
 (e^{(z-1/2)w}-1)/(z-1/2),& z\ne1/2.
 \end{cases}
\]
They cannot vanish together since the ratio of the two widths
is irrational. Half the maximum of the limiting moduli gives
$c_z$. All the actual widths eventually lie in $[B/2,B]$,
where $C_L$ in \eqref{rectineq} is bounded. As
$\log n_i\ge\epsilon U\ge1$ eventually, Theorem~\ref{rectcomp}
gives \eqref{alpfixedlist} for every choice of the indices.
\end{proof}

\paragraph{Application to two translates.}
For a given $z_*$ in Proposition~\ref{alpheat} fix any
admissible $\epsilon$ and put $R=U^{1/3}$. The heights $n_0,n_1$
defined there satisfy $X^\epsilon\le n_0\le n_1\le X^{0.9}$
for large $U$, and $\eta=e^{-U}\le e^{-2R}$.
Choose $J_0,J_1$ by \eqref{alpfixedfreq} at $-z_*,z_*$
respectively. Keep them fixed for every group element and shift. The
spacing and end conditions follow as in Corollary~\ref{altline}.
Since $\log n_i\le0.9U$, averaging \eqref{alpfixedlist}
gives \eqref{alpheatpair}. Thus Proposition~\ref{alpheat}
applies also under the fixed-width premises.

\subsection*{Finite Fourier arrays from two interval widths}

We use the two test functions of Proposition~\ref{alpfixed} to estimate
a finite family of Fourier sums simultaneously. The same choice of
functions must work for every translate.

\begin{theorem}\label{alpfreq}
Assume the conclusions of Proposition~\ref{alpfixed}.
For each finite symmetric $Y\subset\R$ containing zero and
each array $v_\tau(-y)=\overline{v_\tau(y)}$ on $G\times Y$,
\begin{equation}\label{alpfreqpos}
 Q(v):=\frac1m\sum_{\psi,\,y\in Y}
 \ord_{1/2+iy}L(s,\psi)
 \left\|\sum_{\tau\in G}v_\tau(y)\overline{\rho_\psi(\tau)}
 \right\|_{\rm HS}^2\ge0 ,
\end{equation}
where $\rho_\psi$ runs over unitary irreducibles.
For each fixed $0<\beta\le1/10$ the constant of
Theorem~\ref{alpgrowth} satisfies $C(T)=O_{L,K,\beta}(1)$.
Consequently every nontrivial irreducible Artin function
for $L/\Q$ is entire.
\end{theorem}
\begin{proof}
Proposition~\ref{alpheat} gives the line hypothesis.
Extend $v$ by zero and put $Y_+=Y\cap[0,\infty)$.
Use \eqref{alpfixedfreq} separately for $iy$, $y\in Y_+$.
Set
\[
 c=\min_{y\in Y_+}c_{iy}>0,\quad M_v=\max_{\tau,y}|v_\tau(y)|,
 \quad k_*=1+2BM_v/c,\quad D_*=(k_*+2M_v)/c .
\]
These constants are independent of the block length $\ell\ge2$,
an integer fixed for now. Put
\[
 R_0=e^{2\epsilon U},\quad A=\lceil\epsilon U\rceil,\quad
 V=A+\ell\lfloor(U/2-A)/\ell\rfloor,\quad H=\log(V/A).
\]
Tile $[A,V)$ by blocks $[a,a+\ell)$. Give each block a single
height for all group elements and frequencies,
\[
 n_a=\left\lceil C_\ell R_0e^{a/2}/a\right\rceil,\qquad
 C_\ell=1+|Y_+|(\ell+1)e^{\ell/2}D_*.
\]
For fixed $\epsilon,\ell$ and large $U$ these are in the allowed
range since $\epsilon<1/16$ and $\epsilon U\le a\le U/2$.
Fix the test function families over all candidate heights
before any random choices. For each $a,y$ select a
test function $\phi_{ay}=\phi_{n_a,J_{ay}}$ with transform $D_{ay}$
satisfying $B\ge D_{ay}(0)\ge|D_{ay}(iy)|\ge c$.

\emph{Random starts.}
Independently for each block and group element $\tau$ choose at most
one pair $(y,t)$ with $y\in Y_+$ and $t$ on the mesh in
$[a+B,a+\ell-2B]$, using
\[
 \begin{aligned}
 d_{a\tau y}(t)&=\frac{k_*}{D_{ay}(0)}
 +(2-\mathbf1_{y=0})\Re\frac{v_\tau(y)e^{-iyt}}{D_{ay}(iy)},\\
 \Pr(y,t)&=\frac{\eta R_0e^{t/2}}{n_a t}\,d_{a\tau y}(t).
 \end{aligned}
\]
Indeed $d_{a\tau y}\ge k_*/B-2M_v/c>0$ and
$d_{a\tau y}\le D_*$. For each $a,\tau$,
\[
 \sum_{y,t}\Pr(y,t)\le
 |Y_+|(\ell+\eta)e^{\ell/2}D_*/C_\ell\le1.
\]
Use $n_a\phi_{ay}(\cdot-t)$ for that group element and
assign the remaining probability to no pulse.
Successive starts for a fixed group element differ by at least $3B$.

Write $f$ for the resulting list sum, $F=\mathbb E f/R_0$
and $g_\tau(u)=e^{-u/2}F_\tau(u)$. By \eqref{alpfixedlist},
\[
 P(F)-M(F)\le C_{Y,v,\ell}(1+H) .
\]
Indeed $\log n_a\ll a$, $\epsilon U\le a$ and
\[
 \frac{n_a^2 e^{-a}}{R_0^2}\ll_{Y,v,\ell}a^{-2},\qquad
 \sum_a\frac1a\le A^{-1}+H/\ell .
\]
Thus the diagonal contributes $O_{Y,v,\ell}(1+H)$.
Independence factors every product except those from the same
draw. For the latter both arguments lie in one block, so only
$p^j\le e^\ell$ occur in $P$. In either form the total covariance
correction is $O_{Y,v,\ell}(\sum_a a^{-2})$.
All constants here are independent of $\epsilon$.

\emph{Approximation on the blocks.}
Define
\[
 g_\tau^*(u)=\frac{1}{u}
 \left(k_*|Y_+|+\sum_{y\in Y}v_\tau(y)e^{-iyu}\right)
\]
on $[A,V]$, extended by zero. On the block starting at $a$,
the contribution of frequency $y$ to $g_\tau(u)$ is
\[
 \sum_k\eta\phi_{ay}(k\eta)e^{-(u-t_k)/2}
       \frac{d_{a\tau y}(t_k)}{t_k},\qquad
 t_k=\eta\lfloor u/\eta\rfloor-k\eta,
\]
omitting ineligible starts. At distance at least $3B$ from
both endpoints all terms with positive weight are eligible.
Replace $1/t_k$ by $1/u$, with error $O_{Y,v}(a^{-2})$
since $|u-t_k|\le B$. Next average the exponential factors
over the mesh cell containing $u-t_k$. The error is
$O_{Y,v}(\eta/a)$ since $\sum_k\eta\phi_{ay}(k\eta)\le B$
and the $d_{a\tau y}$ have uniformly bounded Lipschitz
constants. Using
$e^{-iyt_k}=e^{-iyu}e^{iy(u-t_k)}$, the averaged term is exactly
\[
 \frac1u\int\phi_{ay}(v)e^{-v/2}d_{a\tau y}(u-v)\,dv
 =\frac{k_*+(2-\mathbf1_{y=0})\Re(v_\tau(y)e^{-iyu})}{u}.
\]
The integrals thus cancel both denominators. Hence
\[
 |g_\tau-g_\tau^*|\ll_{Y,v}
 \begin{cases}
 a^{-2}+\eta/a &\text{in this interior},\\
 1/a &\text{elsewhere in the block}.
 \end{cases}
\]
Each summand before weighting has derivative $O_{Y,v}(1/a)$
between mesh points, interior jumps $O_{Y,v}(\eta/a)$ and at
most two jumps of size $O_{Y,v}(1/a)$ at the eligibility limits.
Its variation is therefore $O_{Y,v}((1+\ell)/a)$.
Since $\sum_a a^{-1}\le A^{-1}+H/\ell$ and
$\sum_a a^{-2}\le A^{-2}+1/(\ell A)$, we obtain
\[
 \begin{aligned}
 \|g_\tau-g_\tau^*\|_1&\ll_{Y,v} H/\ell+o(1),\\
 \operatorname{Var}(g_\tau)+\operatorname{Var}(g_\tau^*)
 &\ll_{Y,v} 1+H,\qquad \|g_\tau\|_2^2\ll_{Y,v}A^{-1}.
 \end{aligned}
\]
Here $U\to\infty$ at fixed $\epsilon,\ell$. The constants
outside the $o(1)$ are independent of $\ell$. Splitting at
$|y|=A$, Plancherel and variation bound the continuous error
in \eqref{alpEF} by $O_{Y,v}((1+H)^2\log(3+A)/A)$.

\emph{Passage to the discrete spectrum.}
Use the positive Fourier sign and the measure
\[
 \mu=\sum_{\psi,y}|\ord_{1/2+iy}L(s,\psi)|\,\delta_y .
\]
As $U\to\infty$, $H\to H_\epsilon=\log(1/(2\epsilon))$ and
\[
 \widehat g_\tau^*/H\longrightarrow
 b_\tau(y)=v_\tau(y)+k_*|Y_+|\mathbf1_{y=0}
 \quad\text{in }L^2(\mu).
\]
Indeed $\left|\int_A^V e^{i\xi u}\,du/u\right|\le2/(A|\xi|)$
for $\xi\ne0$. This proves convergence at each atom and gives
$|\widehat g_\tau^*(y)|\ll_{Y,v}1/(A|y|)$ beyond twice the largest
absolute frequency plus two. Use the unit interval bound for
$\mu$ in Theorem~\ref{alpbridge}. By the same bound,
\[
 \limsup_{U\to\infty}
 \sum_\tau\left\|\frac{\widehat g_\tau-\widehat g_\tau^*}{H}
            \right\|_{L^2(\mu)}^2
 \ll_{Y,v}\frac{\log(3+\ell)}{\ell}.
\]
Indeed the $L^1$ bound up to $|y|=\ell$ and the variation
bound divided by $|y|$ beyond $\ell$ give, since $H_\epsilon\ge1$,
\[
 \frac{\mu([-\ell,\ell])}{\ell^2}
   +\int_{|y|>\ell}|y|^{-2}\,d\mu(y)
 \ll_L\frac{\log(3+\ell)}{\ell}.
\]

Divide \eqref{alpEF} by $H^2$. Its discrete term is
$Q(\widehat g/H)$ with the sum extended to all ordinates, by
the matrix identity of Corollary~\ref{alpconverse}.
Cauchy--Schwarz in $L^2(\mu)$ and the preceding bounds give
\[
 Q(b)\ge -C_{Y,v,\ell}\frac{1+H_\epsilon}{H_\epsilon^2}
          -C_{Y,v}\sqrt{\frac{\log(3+\ell)}{\ell}} .
\]
First let $\epsilon\downarrow0$, then $\ell\to\infty$.
The constant added to $v_\tau(0)$ has no effect on $Q$, since
\[
 \sum_{\tau\in G}\overline{\rho_\psi(\tau)}=0
 \quad(\psi\ne1),\qquad
 \ord_{1/2}\zeta_\Q=0 .
\]
Thus $Q(v)=Q(b)\ge0$, proving \eqref{alpfreqpos}.

Finally fix a separated list of intervals in Theorem~\ref{alpgrowth},
independently of $U$. Its discrete sum in
\eqref{alpEF} converges absolutely by the unit interval bound
and Fourier decay. Every symmetric truncation is nonnegative
by \eqref{alpfreqpos} applied to its Fourier values, adjoining zero.
Thus the full sum is nonnegative. The translation estimate of
Corollary~\ref{alpconverse} gives $P(f)-M(f)\le C_{L,K,\beta}E(f)$
uniformly over the lists. Theorem~\ref{alpgrowth} now proves
the entireness assertion.
\end{proof}

\part{Automorphic descent for solvable images}\label{autpart}

Theorem~\ref{alternative} already gives entireness. Here we
ask when cyclic descent gives a cuspidal representation with
the prescribed unramified factors. We state the hypotheses
needed for each descent.

In Section~\ref{five} the comparison uses only the projective
field. In arbitrary dimension let $K/k$ be finite Galois with
group $G$ and assume $\zeta_K(\sigma)\ne0$ for real $1/2<\sigma<1$.

We prove holomorphy when $G$ is a central extension of a
group with abelian normal subgroup $A$ and quotient
$D\le\mathrm{SL}_2(\mathbb F_3)$ acting freely on $A\setminus\{0\}$.
This includes the binary tetrahedral group as a possible $D$.
We also deduce the case of a nilpotent normal subgroup with
quotient $C_3$ or a subgroup of $Q_8$. The main analytic
step compares a Rankin--Selberg product with an Artin
endomorphism function by the idempotent theorem.

Cubic tensor induction resolves a
degree-eight case with order-nine action without a zero hypothesis.

\section{A one-sided comparison of Euler products}\label{rigidsec}

At unramified primes the descents in Sections~\ref{desc}
and~\ref{larger} give a sign for the coefficients of a
difference of logarithmic derivatives. We use the idempotent
theorem to deduce equality of Euler factors. Write
$\Gamma_{\R}(s)=\pi^{-s/2}\Gamma(s/2)$.

\begin{theorem}\label{rigid}
Let $S$ be a finite set of rational primes. Suppose a nonzero
meromorphic function $R$ of finite order satisfies
\[
 R(s)=\epsilon\overline{R(1-\bar s)},\qquad |\epsilon|=1,
 \qquad R\text{ holomorphic at real }s>1/2.
\]
On a sufficiently far right half-plane suppose
\[
 R(s)=e^{A+Bs}G(s)D_S(s)F(s),\qquad
 -F'/F(s)=\sum_{p\notin S,\ j\ge1}c(p,j)(\log p)p^{-js},
 \qquad c(p,j)\in[-C,C],
\]
where $G$ is a quotient of finite products of shifted
real gamma factors and $D_S(s)=\prod_{p\in S}R_p(p^{-s})$
with each $R_p$ rational, regular and nonzero at zero.
Assume $1/(G D_S)$ is holomorphic at real $s>1/2$ and
\begin{equation}\label{minuspart}
 \sum_{p\le X,\ p\notin S}
 \frac{c(p,1)^-\log p}{\sqrt p}=O(\log X),
 \qquad y^-=\max(0,-y).
\end{equation}
Then $c(p,j)=0$ for every $p\notin S$ and every $j\ge1$.
\end{theorem}
\begin{proof}
\emph{Convergence.}
Write $-F'/F=D_+-D_-$ using the positive and negative parts
of the coefficients. Partial summation in \eqref{minuspart}
gives $D_-(1/2+u)=O(1/u)$ for $0<u<1$. Indeed the
first powers contribute $O(u\int_1^\infty(\log x)x^{-u-1}dx)$,
and the other powers contribute at most
\[
 C\sum_p\frac{\log p}{p^{1+2u}(1-p^{-1/2-u})}
 \ll_C-\frac{\zeta'}{\zeta}(1+2u)\ll_C u^{-1}.
\]
In particular $D_-$ converges absolutely on $\Re s>1/2$.

The factorization continues $F$ meromorphically to the plane
and holomorphically at all real $s>1/2$. If the abscissa of
convergence $\sigma_c$ of $D_+$ exceeds $1/2$, Landau's theorem
\cite[Theorem~1.7]{MontgomeryVaughan} forces a singularity of
$-F'/F$ at $\sigma_c$. It must come from a zero of $F$, but then
\[
 0\le\lim_{s\downarrow\sigma_c}(s-\sigma_c)D_+(s)
 =-\ord_{\sigma_c}F<0,
\]
since $D_-$ is regular there. Hence both series converge
absolutely on $\Re s>1/2$ and $F$ has neither zeros nor poles
there. At $1/2$ the logarithmic derivative has at most a simple
pole. Thus
\[
 (D_++D_-)(1/2+u)=(-F'/F+2D_-)(1/2+u)=O(1/u).
\]

\emph{Integer Fourier coefficients.}
For $u>0$ place the signed masses
\[
 u\,c(p,j)(\log p)p^{-j(1/2+u)}
 \quad\text{at}\quad j\log p
\]
on the Bohr compactification of $\R$, the compact group dual to
$\R$ with the discrete topology. Their total variations are
bounded as $u\downarrow0$ by $u(D_++D_-)(1/2+u)$ and their
sum tends to $-\ord_{1/2}F$. A weak-star cluster measure $\mu$
therefore exists and satisfies, for all real $t$,
\[
 \widehat\mu(t)=
 \lim_{u\downarrow0}-u\frac{F'}F(1/2+u+it)
 =-\ord_{1/2+it}F .
\]
Here the character is $x\mapsto e^{-itx}$.
These integers are bounded by $\|\mu\|$, so their range is finite.
Let $J$ be the range together with zero. For $j\in J\setminus\{0\}$
put
\[
 P_j(x)=\prod_{k\in J\setminus\{j\}}\frac{x-k}{j-k}.
\]
Evaluate $P_j$ at $\mu$ in the convolution algebra, with the
point mass at the identity as unit. Its Fourier transform is
$P_j(\widehat\mu)=\mathbf1_{\{\widehat\mu=j\}}$.
Cohen's idempotent theorem
\cite{Cohen}, in the form of \cite[Theorem~2, p.~190]{Fav},
places this set in the coset ring of $\R_{\rm disc}$. It is
locally finite by meromorphy. The one-dimensional coset-ring
theorem of Rosenthal \cite{Rosenthal}, as stated in
\cite[Theorem~3 and (4), p.~190]{Fav}, gives a finite union of
two-sided arithmetic progressions up to a finite set.
Inclusion-exclusion is valid since two progressions intersect in
a progression, one point or the empty set.

\emph{From divisors to prime powers.}
On $\Re s\ge1/2$ the gamma quotient contributes finitely many
points and $D_S$ contributes finitely many vertical progressions,
each of step $2\pi/\log q$ for $q\in S$.
Since $F$ has no divisor to the right of the line, reflection
now expresses the divisor of $R$ as a finite integral combination
of points and vertical progressions. In particular every progression
off the line has step $2\pi/\log q$ for some $q\in S$.
For a progression $\beta+i(t_0+h\mathbb Z)$, $h>0$, use
\[
 1-e^{-a(s-\beta-it_0)},\qquad a=2\pi/h .
\]
Use $s-z$ for an individual point $z$. After dividing $R$ by
the resulting finite product with signed exponents, the quotient
is zero-free entire of finite order, hence an exponential of a
polynomial by Hadamard factorization.

Choose $m\ge2$ larger than the degree of this polynomial.
Taking $m-1$ derivatives of the logarithmic derivatives
eliminates the polynomial contribution. Far enough to the
right, individual points and gamma factors contribute Laplace
transforms of absolutely continuous measures, since
\[
 \frac{1}{(s-z)^m}=\frac1{(m-1)!}\int_0^\infty
 x^{m-1}e^{-(s-z)x}\,dx,\qquad
 (\log\Gamma_{\R}(s+v))^{(m)}
 =(-1)^m\int_0^\infty\frac{x^{m-1}e^{-(s+v)x}}{1-e^{-2x}}\,dx .
\]
The negative logarithmic derivative of a progression factor is
$-a\sum_{r\ge1}e^{ra(\beta+it_0)}e^{-ras}$.
Thus its atoms are at the positive multiples of $a$, whereas
the bad Euler terms have atoms only at multiples of $\log p$,
$p\in S$.
All measures become finite after multiplication by $e^{-\sigma x}$
for sufficiently large $\sigma$. Fourier uniqueness there identifies their atoms.

Fix $p\notin S$ and put $x=j\log p$. No bad Euler factor or
off-line progression contributes at $x$, by unique factorization.
Write $m_b$ for the signed multiplicities of the on-line
progressions with parameters $a_b,t_b$. Comparing atoms of the
negative logarithmic derivatives after cancelling $(-x)^{m-1}$
gives
\[
 c(p,j)(\log p)p^{-j/2}
 =-\sum_b m_b a_b\,e^{it_b j\log p}
 \mathbf{1}_{j\log p\in a_b\mathbb Z}.
\]
If $\log p/a_b$ is irrational, the corresponding indicator
vanishes. For $\log p/a_b=u/v$ in lowest terms use
$\mathbf1_{v\mid j}=v^{-1}\sum_{r=0}^{v-1}e^{2\pi i rj/v}$.
The right side is thus a finite sum $\sum_\lambda A_\lambda\lambda^j$
with distinct $\lambda$ of modulus one. It tends to zero by the left side.
For every such $\lambda_0$,
\[
 A_{\lambda_0}=\lim_{J\to\infty}\frac1J
 \sum_{j=1}^J\bar\lambda_0^j\sum_\lambda A_\lambda\lambda^j=0,
\]
as required.
\end{proof}

In particular, if $c(p,1)\ge0$ there is no sign condition on the
higher powers. The proof uses the real axis for Landau's theorem.
It does not require advance information on nonreal zeros of $R$.

\section{Cyclic descent with scalar powers}\label{desc}

At a good inert place in a cyclic extension of prime degree $\ell$,
base change determines the $\ell$-th powers of the Satake
eigenvalues. Under the hypotheses of Theorem~\ref{cubicdescent},
the determinant and the comparison of Section~\ref{rigidsec}
determine the eigenvalues themselves.

Let $K/k$ be a finite Galois extension of number fields with
group $G$, $H\triangleleft G$ of prime index $\ell$, $E=K^H$.
Use the convention matching unramified Satake eigenvalues to
the Artin Euler factor. A weak match means equality of local
Euler factors outside a finite set.

When $k$ is totally real or CM, Goel
\cite[Theorem~D(1), p.~22]{GoelBase} shows that a weak match
with an isobaric sum of unitary cuspidal representations gives
equality of local parameters at every place. Our problem is to
construct a weak match over $k$ from one over $E$.

\begin{theorem}\label{cubicdescent}
Assume $\zeta_K(\sigma)\ne0$ for real $1/2<\sigma<1$.
Let $\rho$ be an irreducible complex representation of $G$ of
degree $n>1$. Suppose
\begin{enumerate}
\item $\ell=2$ or $3$, and $\ell\nmid n$.
\item $\rho|_H$ is irreducible and weakly matches a unitary
cuspidal representation $\Pi$ of $\mathrm{GL}_n(\mathbb A_E)$.
\item For every $g\notin H$, $\rho(g)^\ell$ is scalar and
$|\mathrm{tr}\,\rho(g)|=1$.
\end{enumerate}
Then $\rho$ weakly matches a unitary cuspidal representation of
$\mathrm{GL}_n(\mathbb A_k)$ and $L(s,\rho,K/k)$ is entire.
\end{theorem}

\begin{lemma}\label{smallroots}
Let $A,B$ be semisimple matrices of size $n$ with
$A^\ell=B^\ell=zI$, $|z|=1$, and $\det A=\det B$.
Assume $\ell\in\{2,3\}$ and $\ell\nmid n$.
If $|\mathrm{tr}\,A|=1$, then
\[
 |\mathrm{tr}\, B^j|^2\ge |\mathrm{tr}\, A^j|^2\quad(j\ge1).
\]
Equality for $j=1$ implies equality of the two multisets of eigenvalues.
\end{lemma}
\begin{proof}
Divide by the same $\ell$-th root of $z$. For $\ell=2$ the
trace is an odd integer and the two possibilities of magnitude
one have different determinants. For $\ell=3$ the multiplicities
$b_0,b_1,b_2$ of the three roots give squared magnitude
\[
 \tfrac12\big((b_0-b_1)^2+(b_1-b_2)^2+(b_2-b_0)^2\big).
\]
This positive integer is one precisely when the entries differ by
at most one. All minimizing triples are cyclic permutations of one
another. A rotation multiplies the determinant by $e^{2\pi i n/3}$,
a primitive cube root. Powers prime to $\ell$ preserve the magnitude,
and the remaining powers are scalar.
\end{proof}

\begin{proof}[Proof of Theorem~\ref{cubicdescent}]
The $G/H$-invariance of $\Pi$ follows from the weak match and
strong multiplicity one. By prime cyclic descent \cite[Ch.~III, Theorem~4.2(d)]{AC}
there is a cuspidal $\pi$ over $k$ with base change $\Pi$.
The unramified identities and multiplicity one for Hecke
characters give
\[
 (\omega_\pi/\det\rho)\circ N_{E/k}=1,\qquad
 \eta:=\omega_\pi/\det\rho\in\widehat{G/H}
\]
by class field theory. Choose $a$ with $na\equiv-1\pmod\ell$.
Then
\[
 \mathrm{BC}_{E/k}(\pi\otimes\eta^a)=\Pi,\qquad
 \omega_{\pi\otimes\eta^a}=(\det\rho)\eta^{1+an}=\det\rho .
\]
We use this twist as $\pi$ from now on. Its central character
is unitary.

Discard a finite set $S$ of rational primes below all bad places.
At the remaining places $v$ of $k$ write $A_v=\rho(\mathrm{Frob}_v)$
and let $B_v$ be the Satake matrix of $\pi_v$. At split places the
matrices are conjugate. At inert places $B_v^\ell$ is conjugate
to $A_v^\ell$ by unramified base change. Thus all eigenvalues
have modulus one, and Lemma~\ref{smallroots} gives
\[
 d(v,j)=|\mathrm{tr}\,B_v^j|^2-|\mathrm{tr}\,A_v^j|^2\ge0 .
\]
Consider the quotient of completed functions including conductors
\[
 R(s)=\frac{\Lambda(s,\pi\times\widetilde\pi)}
 {\Lambda(s,\rho\otimes\rho^\vee)} .
\]
We use the classical Rankin--Selberg continuation, functional
equation and finite order for unitary cuspidal representations
\cite{RS}. Both completions have simple poles at one, by
cuspidality and Schur's lemma respectively. Away from one the
denominator has no divisor at real $s>1/2$. For $1/2<s<1$
put $\Theta_s=\sum_{\chi\in\operatorname{Irr}(G)}
(\ord_s L(s,\chi))\chi$. For cyclic $C\le G$ and
$\lambda\in\widehat C$, reciprocity gives
\[
 \Theta_s(1)=\ord_s\zeta_K=0,\qquad
 \langle\Theta_s|_C,\lambda\rangle
 =\ord_s L(s,\lambda,K/K^C)\ge0
\]
by real nonvanishing and Hecke holomorphy. Thus
$\Theta_s|_C=0$ for every $C$, so every irreducible order
is zero, as in Lemma~\ref{growth}. Beyond one use absolute
convergence. The numerator has no other real pole above $1/2$,
so $R$ is holomorphic on that interval. The completed functional
equations give the reflection symmetry of Theorem~\ref{rigid}.

Take $F$ to be the quotient of the two incomplete products
outside $S$. The gamma and bad factors in the denominator
of $R$ are Artin factors without poles in $\Re s>1/2$.
Those in its numerator have entire reciprocals. Hence
$1/(G(s)D_S(s))$ in Theorem~\ref{rigid} is holomorphic there,
without a temperedness assumption at bad places. For $p\notin S$
the coefficient in that theorem is
\[
 c(p,j)=\sum_{v\mid p,\ f_v\mid j} f_v\,d(v,j/f_v),
 \qquad f_v=[\kappa(v):\mathbb F_p].
\]
Thus $0\le c(p,j)\le n^2[k:\mathbb Q]$.
For every $v\mid p$, Theorem~\ref{rigid} gives
$0\le f_v d(v,1)\le c(p,f_v)=0$.
Lemma~\ref{smallroots} now gives the weak match.
The incomplete standard cuspidal function is
entire by Godement--Jacquet theory \cite{GJ}, since deleting finitely
many local factors multiplies by entire functions. Restoring
the Artin factors gives holomorphy for $\Re s>0$.
The completed Artin functional equation, applied also to the
contragredient weak match, gives entireness everywhere.
\end{proof}

\begin{corollary}\label{heis}
Let $p\ge5$ be prime, let $V$ be a symplectic $\mathbb F_p$-space
of dimension $2a>0$, and set
\[
 P=V\times\mathbb F_p,\qquad
 (v,z)(w,t)=(v+w,z+t+\tfrac12\langle v,w\rangle).
\]
Let $c\in\mathrm{Sp}(V)$ have order three and no nonzero fixed
vector. For any Galois extension $K/k$ with group
$P\rtimes\langle c\rangle$, where $c(v,z)=(cv,z)$, the
absence of real zeros of $\zeta_K$ in $(1/2,1)$ implies entireness of
every nontrivial irreducible Artin function.
\end{corollary}
\begin{proof}
Write $G=P\rtimes\langle c\rangle$.
The center $Z=\{0\}\times\mathbb F_p$ of $P$ is central in $G$.
Representations trivial on $Z$ factor through $V\rtimes C_3$.
A nontrivial weight on $V$ has orbit of size three, so its
induction is irreducible. The other irreducibles are linear.
These cases follow from Hecke theory.

Fix a nontrivial central character $\lambda$. For a Lagrangian
$U\le V$ put $B=U\times\mathbb F_p$ and
$\widetilde\lambda(u,z)=\lambda(z)$. Nondegeneracy gives
$I_P(\widetilde\lambda)=B$, so
$\sigma=\Ind_B^P\widetilde\lambda$ is irreducible of degree $p^a$.
It is unique above $\lambda$, since
\[
 \sum_{\tau\in\operatorname{Irr}(P),\ \tau|_Z=\tau(1)\lambda}
 \tau(1)^2=[P:Z]=p^{2a}.
\]
It extends to $G$ by
rescaling an intertwiner for $c$ to have cube one. The three
twists by characters of $G/P$ exhaust the central block by
the same dimension count.

The representation $\sigma$ weakly matches a cuspidal
representation over $K^P$. Indeed take a chain from $B$ to $P$
with cyclic quotients of order $p$. Every intermediate subgroup
contains $Z$ and is normal in $P$. Use cyclic automorphic
induction \cite[Ch.~III, Theorems~4.2(e) and~6.2]{AC} up the
chain, beginning with the Hecke character of the extension to $B$.
All partial group inductions are irreducible by transitivity and
final irreducibility. At a step $J\triangleleft J'$ with
current representation $\tau$,
\[
 1=\langle\Ind_J^{J'}\tau,\Ind_J^{J'}\tau\rangle
   =\sum_{u\in J'/J}\langle\tau,\tau^u\rangle .
\]
Hence the conjugates are distinct. Chebotarev and the
unramified induction identity distinguish the corresponding
automorphic conjugates, giving cuspidality at each step.

For $g\notin P$ one has $g^3\in Z$ since $1+c+c^2=0$ on $V$.
For any extension $\rho$ of $\sigma$, the matrices
$\rho(v,0)$ form a basis of $\operatorname{End}(\sigma)$.
Indeed $\mathrm{tr}\,\sigma(v,z)=0$ for $v\ne0$ by conjugation
by $P$ and the nontrivial central character, giving orthogonality.
Conjugation by $\rho(g)$ permutes their lines by $c$ or $c^2$.
Only the identity line is fixed, with eigenvalue one. Thus
\[
 |\mathrm{tr}\,\rho(g)|^2
 =\operatorname{tr}\big((\rho\otimes\rho^\vee)(g)\big)=1 .
\]
Theorem~\ref{cubicdescent} applies.
\end{proof}

For example $p=5$, $a=1$ and
$c=\left(\begin{smallmatrix}0&-1\\1&-1\end{smallmatrix}\right)$
give a group of order $375$. The degree-five characters above
nontrivial central characters are nonmonomial. An inducing subgroup
of index five would have intersection of order $25$ with $P$,
containing $Z$ since a subgroup of index five in $P$ is normal
with cyclic quotient. Its image in $V$ would be a line invariant
under $c$, impossible since $X^2+X+1$ is irreducible modulo five.

The real nonvanishing assumption in this argument concerns only the Artin
denominator of the completed comparison. No hypothesis on the zeros
of the cuspidal Rankin--Selberg function was used. For general
$G$ neither the cuspidal input on $H$ nor the local comparison
of squared traces has been established.

\section{Higher powers and noncyclic complements}\label{larger}

In a tower of cyclic extensions the matrices in Section~\ref{desc}
can have conjugate $\ell$-th powers without these powers being
scalar. We first treat the cases in which the $m$-th power
is scalar for $m\in\{2,3,4,6\}$.

\begin{lemma}\label{six}
Keep $\ell,n$ as in Theorem~\ref{cubicdescent}. Let $A,B$ be
semisimple, have the same determinant and have conjugate $\ell$-th
powers. Suppose $A^m$ is a unit scalar for
\[
 (\ell,m)\in\{(2,2),(3,3),(2,4),(2,6),(3,6)\},
 \qquad |\mathrm{tr}\,A^j|=1\quad(m\nmid j).
\]
Then $|\mathrm{tr}\,B^j|^2\ge|\mathrm{tr}\,A^j|^2$ for all
$j\ge1$. Equality for all $j$ implies conjugacy.
\end{lemma}
\begin{proof}
Normalize the common $m$-th power to one by dividing both
matrices by the same scalar. The cases $m=\ell$ follow from
Lemma~\ref{smallroots}. Powers divisible by $\ell$ agree already.

For $m=4$ the square fixes the sizes of the two pairs
$\{1,-1\}$ and $\{i,-i\}$. The trace is $a+ib$ where $a,b$
are the signed differences within the pairs. Exactly one is odd.
Thus the squared magnitude is at least one at every odd power.
Equality forces the even difference to be zero and the odd one
to be $\pm1$. The determinant distinguishes the two signs.

For $m=6$ write $\omega=e^{2\pi i/3}$, and for either matrix put
\[
 x_j=\operatorname{mult}(\omega^j),\qquad
 y_j=\operatorname{mult}(-\omega^j),\qquad
 h_j=x_j+y_j,\qquad d_j=x_j-y_j\quad(0\le j<3).
\]
Writing $T$ for either matrix, we have
\[
 \mathrm{tr}\,T=\sum_jd_j\omega^j,\qquad
 \mathrm{tr}\,T^2=\sum_jh_j\omega^{2j},\qquad
 \mathrm{tr}\,T^3=\sum_jd_j .
\]
Conjugation and periodicity give the remaining traces.
For an integral triple $b$, the squared magnitude of
$\sum b_j\omega^j$ is zero only for a constant triple, and is
one precisely for a permutation of $(u,u,u\pm1)$.

If $\ell=2$, the square fixes $h$. Since the target has
$|\sum d_j\omega^j|=1$, the parities $h_j\equiv d_j\pmod2$
are not all the same. Thus the first squared magnitude is at
least one for $B$, and the third trace is odd.
In the equality case $\sum d_j=\pm1$, with the sign fixed by
$\det(B^3)=(-1)^{(n-\sum d_j)/2}$. The triple $d$ therefore
has one entry equal to this sign and two zeros. The parities
determine its position.

If $\ell=3$, the cube fixes $\sum d_j=\pm1$, and $3\nmid\sum h_j$.
Neither triple can be constant. Equality at the second power gives
the same $h$ for both matrices by Lemma~\ref{smallroots} applied
to their squares. Equality at the first power now determines $d$
by its sum and its parities as above. In both cases $h,d$ recover
the full spectrum.
\end{proof}

\begin{corollary}\label{tower}
In Theorem~\ref{cubicdescent} condition (3) may be replaced by
the hypotheses on $A=\rho(g)$ in Lemma~\ref{six}, with $m$
depending on $g\notin H$.
\end{corollary}
\begin{proof}
The argument of Theorem~\ref{cubicdescent} now uses
Lemma~\ref{six} to get $d(v,j)\ge0$. For each good $v\mid p$
and $l\ge1$, Theorem~\ref{rigid} gives
\[
 0\le f_vd(v,l)\le c(p,f_v l)=0.
\]
Equality at all powers gives conjugacy by Lemma~\ref{six}.
\end{proof}

\begin{theorem}\label{binary}
In Corollary~\ref{heis} replace $\langle c\rangle$ by any
$D\le\mathrm{Sp}(V)$ isomorphic to a subgroup of
$\mathrm{SL}_2(\mathbb F_3)$, with $V^d=0$ for all $1\ne d\in D$.
The same conditional holomorphy conclusion holds, including for
the full binary tetrahedral group.
\end{theorem}
\begin{proof}
The binary tetrahedral group is $Q_8\rtimes C_3$, with $C_3$
cycling the three pairs of quaternion generators. Its quotient
by $\{\pm1\}$ is $A_4$, and the preimage of the normal four-group
is $Q_8$. Hence the element orders are $1,2,3,4,6$.
Intersecting a composition series with $D$ gives a subnormal
series from $1$ to $D$ with successive indices two or three
after repetitions are removed.

First fix the degree $n=p^a$ representation $\sigma$ above
$\lambda\ne1$ from Corollary~\ref{heis}. It extends to $P\rtimes D$.
Indeed choose determinant-one intertwiners $T_d$ for the action
on $\sigma$. Write $T_dT_e=\alpha(d,e)T_{de}$, where
$\alpha(d,e)^n=1$. For $b(d)=\prod_{f\in D}\alpha(d,f)$,
the cocycle identity gives
\[
 \alpha(d,e)^{|D|}=b(d)b(e)/b(de).
\]
Since $n=p^a$ with $p\ge5$ and $|D|\mid24$, choose
$l$ with $l\,|D|\equiv1\pmod n$. Then
\[
 (b(d)^{-l}T_d)(b(e)^{-l}T_e)
 =b(de)^{-l}\alpha(d,e)^{1-l\,|D|}T_{de}
 =b(de)^{-l}T_{de}.
\]
Call the resulting extension $\rho$.

For $g\in P\rtimes D$ projecting to $d$ of order $m>1$,
$g^m\in Z$ since $(1-d)\sum_{i=0}^{m-1}d^i=0$ and $1-d$
is invertible. Conjugating the matrix basis from
Corollary~\ref{heis} by $\rho(g^j)$ gives
$|\mathrm{tr}\,\rho(g^j)|^2=1$ whenever $m\nmid j$.
Apply Corollary~\ref{tower} up the series, using the fixed fields
of $P\rtimes D_i$. The restrictions stay irreducible since they
contain $P$ and restrict there to $\sigma$. At an index $\ell$
step an outside element has $\ell\mid m$. All the pairs are in
Lemma~\ref{six}, and the same field $K$ suffices at every step.
Thus $\rho$ has a unitary cuspidal weak match.

We record why all irreducibles $\tau$ of $D$ have cuspidal weak
matches over $k$ as well. Proper subgroups are cyclic or contained
in $Q_8$. Indeed a subgroup mapping onto $C_3$ intersects $Q_8$ in
$1$, its center or all of $Q_8$, by the cycling action.
For $Q_8$ use induction from $C_4$ for its irreducible plane.
For the full group, three linear characters and the induction of
a nontrivial linear character of $Q_8$ give degrees $1,1,1,3$.

The quaternion plane extends across $C_3$ by rescaling an
intertwiner. Its three twists complete the list since
$3\cdot1^2+3^2+3\cdot2^2=24$. Outside $Q_8$ the cube is central.
Conjugation on the endomorphisms of the plane cycles the three
nontrivial lines indexed by $Q_8/\{\pm1\}$ and fixes the identity.
Thus the trace has magnitude one. The planes are covered
by Theorem~\ref{cubicdescent}, applied to the inflation and the
subgroup $P\rtimes Q_8$. The inductions used here are cyclic
and cuspidal by distinctness of conjugates.

Every irreducible above $\lambda$ is $\rho\otimes\tau$ with
$\tau$ inflated from $D$, by the action on the multiplicity
space of $\sigma$. Its good Euler factors are those of the
Rankin--Selberg product of the two weak matches. The degrees
$p^a$ and $\dim\tau\le3$ are unequal, so that product is entire
\cite[Appendice, Corollaire~(i)(a), p.~667]{MW}.
Deleting bad factors and restoring Artin factors gives entireness
as in Theorem~\ref{cubicdescent}. Finally, for trivial central
character the nonzero weights on $V$ have trivial stabilizer in
$D$. Their inductions from $V$ are covered by Hecke theory,
and the zero weight gives the already treated quotient $D$.
\end{proof}

\section{Central extensions}\label{centralextensions}

For a central extension the commutator pairing attached to a
central character can have a radical. Passing to the quotient
by this radical recovers the matrix basis used in
Section~\ref{larger}.

\begin{theorem}\label{maincentral}
Let $K/k$ be finite Galois with group $G$, and assume the
nonvanishing of $\zeta_K$ on the real interval $(1/2,1)$. Suppose
\[
 Z\le Z(G),\qquad Z\le H\triangleleft G,\qquad
 A=H/Z\ \text{abelian},\qquad D=G/H\le\mathrm{SL}_2(\mathbb F_3).
\]
Suppose every $1\ne d\in D$ acts without fixed points on
$A\setminus\{0\}$. Then every nontrivial irreducible Artin
function for $K/k$ is entire. No splitting of either extension
is required.
\end{theorem}

\begin{lemma}\label{multiplier}
Every projective complex representation of a subgroup of
$\mathrm{SL}_2(\mathbb F_3)$ lifts to a linear representation
of that subgroup.
\end{lemma}
\begin{proof}
A cyclic generator can be rescaled. For $Q_8$ choose lifts $I,J$
of two standard generators with $I^2=J^2$ and $I^4=J^4=1$ by
scalar changes. Write $JIJ^{-1}=aI^{-1}$. Squaring gives
$a^2=1$ since $J$ commutes with $I^2=J^2$. Multiplying both
lifts by $i$ if necessary gives $a=1$, the quaternion relations.
For $Q_8\rtimes\langle c\rangle$ with $|c|=3$, first lift
$Q_8$ linearly. The possible lifts form a torsor for its four
linear characters. Conjugation by a lift of $c$, with the inverse
change of argument on $Q_8$, permutes these four lifts with
order dividing three. It fixes one. Normalize the lift of $c$
to have cube one and use that fixed lift of $Q_8$.
The subgroup list in Theorem~\ref{binary} exhausts the cases.
\end{proof}

\begin{proof}[Proof of Theorem~\ref{maincentral}]
Let $\chi$ be a nontrivial irreducible character of $G$ and
$\sigma$ an irreducible constituent of $\chi|_H$.
Put $T=I_G(\sigma)$ and $D_0=T/H$. The representation
$\sigma$ extends to $T$. Indeed choose coset representatives $s_d$
and intertwiners $U_d$ implementing their conjugations on $H$.
The two operators
\[
 U_dU_e,\qquad \sigma(s_ds_es_{de}^{-1})U_{de}
\]
differ by a scalar $\alpha(d,e)$ by Schur's lemma. Associativity
gives $\alpha(d,e)\alpha(de,f)=\alpha(e,f)\alpha(d,ef)$.
The $U_d$ need not give a projective representation of $D_0$.
On the space with basis $(e_f)_{f\in D_0}$ use instead
\[
 L_de_f=\alpha(d,f)e_{df},\qquad L_dL_e=\alpha(d,e)L_{de}.
\]
By Lemma~\ref{multiplier} the classes of the $L_d$ lift,
so there are scalars $a_d$ satisfying
$a_da_e\alpha(d,e)=a_{de}$. Thus $\rho(hs_d)=\sigma(h)a_dU_d$ is the
required extension.
By Clifford theory \cite[Theorems~6.2, 6.11 and Corollary~6.17]{Isaacs}
\[
 \chi=\Ind_T^G(\rho\otimes\tau),\qquad
 \tau\in\operatorname{Irr}(D_0).
\]
Indeed the $\sigma$-isotypic space is a $T$-module, and factoring
off $\rho$ leaves the multiplicity space, irreducible for $D_0$.
Its distinct translates as an isotypic space sum directly to the
original representation.

Write $n=\dim\sigma$, let $\lambda$ be its central character on $Z$
and define
\[
 b(hZ,h'Z)=\lambda([h,h']),\qquad
 B=\operatorname{rad}(b)\le A.
\]
This is an alternating bicharacter since $[H,H]\subseteq Z$.
The inverse image of $B$ acts by scalars by Schur's lemma.
Off that inverse image the trace vanishes by conjugating by
a suitable $h'$. Orthogonality therefore gives
\[
 n^2=|A/B|,\qquad
 \{\sigma(h): h\text{ represents a class in } A/B\}
 \text{ is an orthogonal basis of }\operatorname{End}(\sigma).
\]
Here one representative is chosen per class, including the identity.
If $d\ne1$, $1-d$ is bijective on $A$, on the invariant subgroup
$B$ and hence on $A/B$. For $g\in T$ over $d$ of order $m$,
$g^mZ\in A$ is fixed by $d$, so $g^m\in Z$.
The action of $\rho(g^j)$ by conjugation on the basis lines
gives $|\mathrm{tr}\,\rho(g^j)|^2=1$ for $m\nmid j$.
Also $(|A|,|D|)=1$. Otherwise a common prime $l$ would give
$d\in D$ of order $l$, and $(d-1)^l=d^l-1=0$ on $A[l]\ne0$.
This contradicts the injectivity of $1-d$.

For $n>1$, $\sigma$ has a unitary cuspidal weak match over $K^H$.
Here is a direct construction. Take a maximal isotropic subgroup
$U\subseteq A$ for $b$, containing $B$. Then $U^\perp=U$,
since any element of $U^\perp$ could be adjoined. On the inverse
image $J$ of $U$, the matrices of $\sigma$ commute, and any
linear constituent has inertia group $J$ in $H$ by the pairing.
Its induction to $H$ is irreducible and equals $\sigma$.
The quotient $H/J$ is abelian. Use successive prime cyclic
automorphic inductions as in Corollary~\ref{heis}.
Descend along the series for $D_0$ by Corollary~\ref{tower}.
Indeed $n^2\mid |A|$ gives $(n,|D_0|)=1$. At every step the
restriction stays irreducible on account of $\sigma$, and an
element outside the preceding subgroup projects to an element
whose order is divisible by the step index. The power and trace
conditions were checked above. This gives a cuspidal weak
match for $\rho$ over $K^T$.

For $n>1$ we always have $n\ne\dim\tau$. Indeed
$\dim\tau=1$ for cyclic $D_0$. For $D_0=Q_8$ we have
$\dim\tau\le2$ and $n$ odd, and for the full binary tetrahedral
group $\dim\tau\le3$ and $(n,6)=1$. Apply the Rankin--Selberg
argument of Theorem~\ref{binary} over $K^T$, with the same
field $K$. If $n=1$, the tensor is a linear twist of the cuspidal
weak match for $\tau$, or a linear character. A trivial character
of $T$ could induce an irreducible only for $T=G$, giving the
excluded trivial $\chi$. Artin induction of functions finishes
the proof.
\end{proof}

\section{Exact range of the local trace comparison}\label{limitlocal}

We determine exactly when the power and determinant conditions
in Section~\ref{larger} force the trace bound. The quantifier
ranges over all semisimple lifts, including those that may
never occur as Satake parameters.

\begin{proposition}\label{barrier}
Let $m>1$, let $\ell\mid m$ be prime and let $A$ be semisimple of
dimension $n>1$ with $A^m=1$ and
$|\mathrm{tr}\,A^j|=1$ for $m\nmid j$.
Every semisimple $B$ with $B^\ell$ conjugate to $A^\ell$ and
$\det B=\det A$ satisfies $|\mathrm{tr}\,B|\ge1$ if and only if
$m\in\{2,3,4,6\}$.
\end{proposition}
\begin{proof}
Put $\zeta=e^{2\pi i/m}$ and write $b_j$ for the multiplicity
of $\zeta^j$ in $A$. Finite Parseval gives
\[
 \sum_{i<j}(b_i-b_j)^2=m\sum b_j^2-n^2=m-1 .
\]
If $r$ entries attain the minimum then
\[
 m-1=\sum_{i<j}(b_i-b_j)^2\ge r(m-r)\ge m-1 .
\]
Equality forces $r\in\{1,m-1\}$ and all differences to have
magnitude at most one. After rotating all roots, the spectrum
consists of $q$ full copies of the roots and one extra or one
missing $1$. Write $s=1$ or $-1$ accordingly, so that
$n=qm+s$, $q\ge1$, $\mathrm{tr}\,A=s$.
Lemma~\ref{six} covers $m=2,3,4,6$.

For $\ell\ge5$ put $w=e^{2\pi i/\ell}$. In the missing case
replace $w,w^{-1}$ by $1,1$, and in the extra case reverse this.
Both operations preserve determinant and $\ell$-th powers and give
trace magnitude $|1-2\cos(2\pi/\ell)|<1$.

For $\ell=2$ or $3$ put $w=e^{2\pi i/\ell}$ and choose adjacent
roots $u,v=\zeta u$ whose counterclockwise midpoint is nearest
to $i$ for $\ell=2$ or to $w$ for $\ell=3$.
When $s=1$ replace $(u,wv)$ by $(wu,v)$, and when $s=-1$
reverse the replacement. In the first case the trace increment is
\[
 \Delta=(1-w)(v-u),\qquad
 |\Delta|=2|1-w|\sin(\pi/m),\qquad
 |\arg(-\Delta)|\le\pi/m .
\]
The input roots are distinct. For the reverse move neither $wu$
nor $v$ equals one since their angular distances from $wi,i$ for
$\ell=2$ or from $w^2,w$ for $\ell=3$ are at most $2\pi/m$.
The moves preserve the determinant and $\ell$-th powers.
Since $2\tan(\pi/8)<1$ and $\sqrt3\tan(\pi/9)<1$,
$|1-w|\tan(\pi/m)<1$ for $m\ge8$ even or $m\ge9$ divisible
by three, respectively. Thus $|\Delta|<2\cos(\pi/m)$.
In either direction the new squared magnitude satisfies
\[
 |1+\Delta|^2\le1-2|\Delta|\cos(\pi/m)+|\Delta|^2<1 .
\]
\end{proof}

\section{Every solvable image in degree five}\label{five}

We apply Corollary~\ref{tower} to a solvable group acting in
prime degree. For the independent proof of the degree-five case
and a weaker nonvanishing hypothesis, see Goel
\cite[Proposition~7.2 and \S7.5, pp.~22--25]{Goel}
and Section~\ref{goelsec}.

\begin{theorem}\label{degreefive}
Let $\rho$ be a continuous irreducible complex representation of the absolute
Galois group of a number field $k$, of degree five and finite image.
Suppose its image is solvable. Write $L$ for the field cut out
by its projectivization. If
\[
 \zeta_L(\sigma)\ne0\qquad(\sigma\in\mathbb R,\ 1/2<\sigma<1),
\]
then the Artin function of $\rho$ is entire. In the primitive
case $\rho$ has a unitary cuspidal weak match on $\mathrm{GL}_5$
over $k$. The imprimitive case requires no zero hypothesis.
\end{theorem}

For the group reduction see also \cite[\S\S2.6 and 7.5]{Goel}.
We call
a representation primitive if it is not induced from a proper
subgroup.

\begin{lemma}\label{primegroup}
Let $G\subseteq\mathrm{GL}_p(\mathbb C)$ be finite solvable,
acting irreducibly and primitively in prime degree $p$. Put
$Z=Z(G)$, the scalars in $G$. Then there exists $H\triangleleft G$
such that
\[
 H/Z\simeq\mathbb F_p^2,\qquad
 D=G/H\hookrightarrow\mathrm{SL}_2(\mathbb F_p).
\]
The restriction to $H$ is irreducible. The action of $D$ on
$H/Z$ is irreducible and if $p\ge5$ then $p\nmid |D|$.
\end{lemma}
\begin{proof}
Every normal subgroup acts isotypically. Otherwise the isotypic
components form a transitive system of subspaces, so the action
is induced from the stabilizer of a component. In particular every
abelian normal subgroup is scalar \cite[Corollaries~6.12--6.13]{Isaacs}. Take a minimal nontrivial
normal subgroup $H/Z$ of $G/Z$. Solvability makes it elementary
abelian, say of exponent $l$. Since $H$ is not scalar and $p$ is
prime, its isotypic action is irreducible.

The commutator pairing on $A=H/Z$ takes values in the
scalar $l$-th roots of unity. Its radical is zero by Schur's
lemma. Write $\chi$ for the character of the given representation.
For $h\in H\setminus Z$ some $h'\in H$ satisfies
$h'hh'^{-1}=\xi h$ with $\xi\ne1$, forcing $\chi(h)=0$.
Orthogonality on $H$ gives
\[
 |H|=\sum_{h\in Z}|\chi(h)|^2=p^2|Z|,\qquad
 |A|=p^2,\qquad l=p .
\]
Conjugation by $G$
preserves the pairing. If $g$ centralizes $A$ modulo $Z$, then
$hZ\mapsto[g,h]$ is a character of $A$ and equals
$hZ\mapsto[h_0,h]$ for some $h_0\in H$ by nondegeneracy.
Thus $h_0^{-1}g$ centralizes $H$ and belongs to $Z$.
This proves the asserted embedding since
$\mathrm{Sp}_2(\mathbb F_p)=\mathrm{SL}_2(\mathbb F_p)$.
Minimal normality gives irreducibility on $A$.

If $p\mid |D|$ there is a nontrivial unipotent element of order
$p$. Its fixed line is moved by some element of $D$. In a basis
of the two lines the unipotent and its conjugate generate the
upper and lower unipotent groups by taking powers, as the field
is prime. These generate $\mathrm{SL}_2(\mathbb F_p)$ by elementary
elimination. For $p\ge5$ take $a^2\ne1$. Conjugation by
$\operatorname{diag}(a,a^{-1})$ multiplies the upper and lower
parameters by $a^2,a^{-2}$ respectively. Hence both root groups
lie in the commutator subgroup, contradicting solvability.
\end{proof}

\begin{proof}[Proof of Theorem~\ref{degreefive}]
Work over the finite extension $K/k$ cut out by $\rho$, with
$G=\operatorname{Gal}(K/k)$, so $L=K^Z$. In the imprimitive
case the inducing character is linear by primality and nontrivial
by irreducibility. Apply Hecke theory.

Otherwise take $H,D$ from Lemma~\ref{primegroup}. Every element
$d\in D$ is semisimple since $5\nmid |D|$. Its eigenvalues are
$u,u^{-1}$, with $u^5=u$ in the split case and $u^5=u^{-1}$
otherwise. Thus
\[
 d\ne1\quad\Longrightarrow\quad
 \operatorname{ord}(d)\in\{2,3,4,6\},\qquad \ker(1-d)=0.
\]
Let $g$ lie above $d$ of order $m>1$. The class of $g^m$ in $H/Z$
is fixed by $d$, so $g^m$ is scalar. As in Theorem~\ref{maincentral},
the matrices for representatives of $H/Z$ form an orthogonal basis
of $\operatorname{End}(\rho)$ by trace vanishing. Conjugation by
$g^j$ fixes only the identity line among these basis lines when
$m\nmid j$. This gives the trace hypothesis of Lemma~\ref{six}.

The restriction to $H$ has a cuspidal weak match over $K^H$. Indeed
the inverse image of any line in $H/Z$ is abelian, normal of
index five in $H$. A linear constituent there induces the
restriction, since its inertia group in $H$ is that same subgroup
by the commutator pairing. Apply cyclic automorphic induction.
Choose a composition series
$1=D_0\triangleleft\cdots\triangleleft D_r=D$ and let $H_i$
be the inverse image of $D_i$ in $G$. Since $D$ is solvable
and all its element orders divide four or six,
$[H_i:H_{i-1}]\in\{2,3\}$. Each $\rho|_{H_i}$ is irreducible
because its restriction to $H$ is irreducible.
Apply Corollary~\ref{tower} at each step.

In Theorem~\ref{cubicdescent} the only use of $\zeta_K$ is to
exclude a real zero or pole of the comparison denominator in
$(1/2,1)$. At every step
\[
 \operatorname{End}(\rho|_{H_i})\ \text{factors through}\
 H_i/Z=\operatorname{Gal}(L/K^{H_i}) .
\]
The cyclic restriction argument for this extension uses only
$\zeta_L$. The last weak match gives entireness as before.
\end{proof}

The same proof works in any prime degree $p\ge5$ if the elements
of $D$ have orders in $\{1,2,3,4,6\}$. For larger primes,
semisimplicity alone gives orders dividing $p-1$ or $p+1$.
Proposition~\ref{barrier} explains why this particular comparison
no longer covers every such order.

\section{A nilpotent normal subgroup}\label{nil}

We now apply the descent of Section~\ref{desc} above a nilpotent
normal subgroup. In the faithful primitive case this subgroup
has class at most two, which allows us to use the central
extension theorem.

\begin{theorem}\label{nilpotent}
Let $K/k$ be finite Galois with group $G$. Suppose $N\triangleleft G$
is nilpotent and $G/N$ is cyclic of order three or isomorphic to
a subgroup of $Q_8$. If $\zeta_K$ has no real zero in $(1/2,1)$,
all nontrivial irreducible Artin functions for $K/k$ are entire.
For $[G:N]=2$ no zero hypothesis is necessary.
\end{theorem}

\begin{lemma}\label{secondcenter}
Suppose $G$ acts faithfully, irreducibly and primitively and
$N\triangleleft G$ is nilpotent. Then $[N,N]\le Z(N)\le Z(G)$.
\end{lemma}
\begin{proof}
As in Lemma~\ref{primegroup}, every abelian normal subgroup acts
by scalars, independently of the degree. Write $Z=Z(N)$,
$B/Z=Z(N/Z)$ and $C=C_N(B)$. The abelian characteristic
subgroup $Z(B)$ of $N$ is central in $G$, so $Z(B)=Z$.
The pairing on $B/Z$ by commutators is nondegenerate with
values in the cyclic group $Z$. Thus
\[
 B/Z\longrightarrow\operatorname{Hom}(B/Z,Z),
 \qquad bZ\longmapsto(xZ\mapsto[b,x])
\]
is an isomorphism since it is injective and the target has size at most
$|B/Z|$ by cyclic decomposition. Since $[N,B]\le Z$, each
$n\in N$ defines a character $xZ\mapsto[n,x]$ of $B/Z$.
Choose $b\in B$ giving this character. Then $b^{-1}n\in C$,
whence $N=BC$ and $B\cap C=Z$. Therefore
\[
 N/Z=(B/Z)\times(C/Z),\qquad Z(N/Z)=B/Z,\qquad Z(C/Z)=1.
\]
Nilpotence forces $C=Z$.
\end{proof}

\begin{proof}[Proof of Theorem~\ref{nilpotent}]
Use induction on $|G|$ with arbitrary base field. For an imprimitive
irreducible, pass to the inducing subgroup $J$ and $N\cap J$.
The extension over $K^J$ still has field $K$. For a nonfaithful
irreducible pass to the quotient by the kernel. The zeta function
of the fixed field has no real zero in the interval since its
order at any such point
is a sum of orders of the original irreducibles with nonnegative
multiplicities, and each original order is zero there by cyclic
restriction. To make the quotient condition stable under
these reductions, include $C_2\times C_2$ in the induction
statement. It is the only subquotient of $Q_8$ that does not
embed in $Q_8$.
In the index-two assertion use only indices one and two throughout,
without any zero hypothesis.

It remains to consider a faithful primitive action. Put
$Z=Z(N)$, $A=N/Z$, $D=G/N$. By Lemma~\ref{secondcenter} the group
$A$ is abelian. It has no nontrivial $D$-invariant cyclic subgroup, since
its preimage would be abelian and normal in $G$, hence contained
in $Z$. If $D=1$ or $C_3$, the action is therefore free away
from zero (for $D=1$ the condition is vacuous).
If $D$ is a $2$-group, $A$ has odd order since otherwise the action
on $A[2]\setminus\{0\}$ would have a fixed point by orbit counting.
For an elementary abelian $2$-group $D$ this forces $A=0$, since
otherwise on some nonzero $A[p]$ for $p$ odd the commuting
involutions have a common eigenline over $\mathbb F_p$.
For $D=C_4$ or $Q_8$ let $z$ be the unique involution.
The elementary abelian group $D/\langle z\rangle$ acts on
$A^z$, so the same argument gives $A^z=0$.
Since $z\in\langle d\rangle$ for every $d\ne1$,
$A^d\subseteq A^z=0$.

When $D$ embeds in the binary tetrahedral group apply
Theorem~\ref{maincentral}. In the extra four-group case $N=Z$
and $G/Z$ is abelian, so $G$ is nilpotent and its irreducibles
are monomial. For index at most two the same reasoning gives
$N=Z$ and $G$ abelian, proving the unconditional assertion.
\end{proof}

\section{Separating the action into tensor factors}\label{tens}

The pairing from Section~\ref{nil} splits the action on the normal subgroup
into orthogonal summands. We turn this decomposition into a
tensor product and apply descent to the individual factors.

\begin{theorem}\label{lowquotient}
Let $K/k$ be finite Galois with group $G$ and $N\triangleleft G$
nilpotent. Every nontrivial irreducible Artin function is entire
under any one of the following hypotheses.
\begin{enumerate}
\item $G/N$ is $C_6$, $C_4\times C_2$ or $S_3$, and
$\zeta_K$ has no real zero in $(1/2,1)$.
\item $G/N$ is elementary abelian of exponent two.
\item $N$ is a $2$-group and $G/N$ is either $C_3\times C_3$ or $S_3$.
\end{enumerate}
The last two cases require no zero hypothesis.
\end{theorem}

\begin{proof}
As in Theorem~\ref{nilpotent}, allow all subquotients of the
indicated quotients and reduce to faithful primitive representations
$\rho$. Put $D=G/N$, $Z=Z(N)$, $A=N/Z$. Lemma~\ref{secondcenter}
applies. Let $b$ be the commutator pairing on $A$ valued in
the scalars via $\rho$. No nonzero invariant subgroup of $A$ is
isotropic, since its preimage would be abelian and normal in $G$.
For each minimal nonzero $D$-submodule $U$ the radical
$U\cap U^\perp$ is invariant and isotropic, hence zero.
By the character extension argument of Lemma~\ref{secondcenter},
the perfect pairing on $U$ gives $A=U\perp U^\perp$.
Iteration gives
\[
 A=\mathop{\perp}_j U_j,\qquad
 U_j\text{ simple over }\mathbb F_{p_j}[D],\qquad
 \dim_{\mathbb F_{p_j}}U_j\ge2 .
\]
Indeed each minimal subgroup is elementary abelian and carries
a nondegenerate alternating form.

\emph{The multiplicity space.}
Write the restriction to $N$ as $\sigma\otimes 1_M$ with
$\sigma$ irreducible. Each $g\in G$ acts as $U_g\otimes T_g$
by Schur's lemma, where $U_g$ implements conjugation on $\sigma$
and the classes of $T_g$ give a projective representation of $D$.
For abelian $D$, the eigenspaces of each $T_g$ are permuted
by all $T_h$, since conjugation changes $T_g$ by a scalar.
The matrices are semisimple since some positive power is scalar.
Primitivity forbids a nonscalar $T_g$ by tensoring the eigenspaces
with the space of $\sigma$. Thus $\dim M=1$ by irreducibility.
For $S_3$ apply this argument first to a generator of the normal
three-group. Conjugation gives a scalar multiple of the generator
or its inverse and still permutes the eigenspaces. The remaining
projective action factors through a cyclic group, so again
$\dim M=1$. Consequently $\dim(\rho)^2=|A|$ by trace orthogonality.

\emph{Elementary two-groups and the symmetric group.}
If $D$ is elementary abelian of exponent two, simultaneous
diagonalization in odd characteristic and the common fixed
space in characteristic two give only one-dimensional simple
modules. Thus $N=Z$ and $G$ is nilpotent. The proper
subquotients of $S_3$ are cyclic. For the order-three subgroup
use the abelian argument below, with real nonvanishing in (1)
and with $N$ a $2$-group in (3).

For $S_3$ in characteristic three the normal three-group
acts trivially on each simple module by taking its fixed
space. In characteristic $p\ne3$ take a three-cycle $c$ and
use the central idempotent $e=(1+c+c^2)/3$. The summand
$e\mathbb F_p[S_3]\simeq\mathbb F_p[C_2]$ has only linear
simple modules. On the ordinary plane
$x_1+x_2+x_3=0$ the complementary summand acts as
$M_2(\mathbb F_p)$. Indeed over a splitting field the two
nontrivial eigenlines of $c$ are interchanged by a
transposition. Their projections and this interchange
generate all four matrix units. The image thus has dimension
four already over $\mathbb F_p$, equal to that of
$(1-e)\mathbb F_p[S_3]$.

For $p\ne2,3$ the plane has determinant the sign and cannot
preserve an alternating form. For $p=2$ the eigenlines above
are defined over $\mathbb F_4$ and the plane is the natural
absolutely irreducible module over $\mathbb F_2$.
Two such orthogonal planes would give an invariant isotropic
subgroup, the graph of an equivariant isomorphism, since over
$\mathbb F_2$ there is only one nonzero alternating form on a plane.
Thus the nonlinear case for $S_3$ has degree two and follows
from Langlands--Tunnell \cite{LT,TU}.

\emph{The abelian actions.}
For abelian $D$ and a simple $\mathbb F_p[D]$-module $U$,
the algebra $\mathbb F_p[D]/\operatorname{Ann}(U)$ is a
finite field. Thus $D$ acts through a cyclic group of field
units, freely off zero. Its order exceeds two since $\dim U>1$.
Group the modules with equal kernel into orthogonal factors
$A_i$. For $C_6$ the possible image orders
are three and six, one kernel each. For $C_4\times C_2$ the only
possible image order is four, with two kernels (four surjections
up to the two automorphisms of $C_4$). For $C_3\times C_3$
there are four possible kernels. In case (3) each nonzero
$A_i$ is a single plane over $\mathbb F_2$, by the same graph
argument. The bounds persist for the subquotients in (1) and (3).

\emph{Lifting the factors.}
Choose representatives $n_a\in N$ for $a\in A$.
The matrices $\rho(n_a)$ are an orthogonal basis of the full
matrix algebra. Those indexed by $A_i$ span a unital subalgebra
$\mathcal B_i$, closed under adjoints for an invariant Hermitian
form. Its center consists of scalars by nondegeneracy of the
restricted pairing. Thus $\mathcal B_i\simeq M_{\sqrt{|A_i|}}(\mathbb C)$.
The algebras commute pairwise. Multiplication gives
\[
 \bigotimes_i\mathcal B_i\xrightarrow{\ \sim\ }
 \operatorname{End}(\rho),\qquad
 \bigotimes_i X_i\longmapsto\prod_i X_i ,
\]
since products of the indicated bases give the full basis
up to scalars.

Conjugation by $G$ preserves each
algebra and is inner there. This gives projective representations
$\bar\rho_i$ whose tensor product is the projectivization of $\rho$.
By Tate's lifting theorem \cite[Theorem 5.4]{Tate} lift them
to continuous finite-image linear representations $\rho_i$
of the absolute Galois group of $k$ (use discrete coefficients).
Absorb the remaining scalar character into one factor, obtaining
$\rho=\bigotimes_i\rho_i$. If there are no factors then $\rho$
is linear. Every nonempty partial tensor product is irreducible
since the full tensor is irreducible.

The projective image of $N$ in the $i$-th factor is $A_i$ since
the other summands commute with $\mathcal B_i$, and $A_i$ acts
faithfully by the pairing. Its centralizer in the projective linear
group is $A_i$ itself. Indeed a commuting projective element acts
on the basis matrices by a character of $A_i$. The pairing realizes
that character by a basis matrix, after which the quotient is scalar.
Thus the projective group of the factor modulo $A_i$ is precisely
the cyclic image of $D$ on $A_i$.

In (1) write $G_i$ for the image of the lift and $H_i$ for
the preimage of $A_i$. The restriction to $H_i$ is irreducible
since its matrices span $\mathcal B_i$. The cyclic descent
proof of Theorem~\ref{binary} applies. As in the proof of
Theorem~\ref{maincentral}, induce successively from the preimage
of a maximal isotropic subgroup. The cyclic image $G_i/H_i$
acts freely off zero on $A_i$, so
$|G_i/H_i|\mid |A_i|-1$ and $(|G_i/H_i|,\sqrt{|A_i|})=1$.
Every nonidentity element has order in $\{2,3,4,6\}$.

Although the linear lift may require a larger field, every
subgroup used for descent contains the scalars in $G_i$.
Its fixed field therefore lies in the projective field, itself
contained in $K$. Each endomorphism representation factors
through this projective extension, so cyclic restriction gives
the required nonvanishing as in Theorem~\ref{degreefive}. We obtain
at most two cuspidal weak matches.

In the abelian part of (3) every factor has degree two and
solvable image, hence a cuspidal weak match by Langlands--Tunnell.
Divide the factors into at most two sets of size one or two.
For a pair apply Ramakrishnan's tensor product theorem
\cite[Theorem M]{Ram}. Write the isobaric match to the
irreducible partial tensor $\tau$ as
$\Pi=\boxplus_j m_j\pi_j$ with distinct cuspidal $\pi_j$.
Their unramified parameters outside a finite set have modulus one.
Thus their central characters are unitary, and so are the $\pi_j$.
Omitting the bad places $S$, we have
\[
 1=-\ord_{s=1} L^S(s,\tau\otimes\tau^\vee)
   =-\ord_{s=1} L^S(s,\Pi\times\widetilde\Pi)
   =\sum_j m_j^2.
\]
The first equality uses irreducibility and Artin nonvanishing
at one, the last the pole and nonvanishing theorems for unitary
cuspidal pairs \cite[Ch.~III, (2.2)--(2.4)]{AC}. Hence $\Pi$ is
cuspidal.

Finally a pole of the Rankin--Selberg product of two cuspidal
weak matches would require equal degrees $d$ and
$\pi_2\simeq\widetilde\pi_1\otimes|\det|^{it}$ for $t\in\R$
by \cite[Appendice, Corollaire~(i)(a)--(b), p.~667]{MW}.
At every good $v$ the central character values on a uniformizer
are roots of unity. Comparing determinants gives
$dt\log\mathrm Nv\in2\pi\Q$. For $v\mid p$, $w\mid q$ with distinct
rational primes $p,q$, a nonzero $t$ would imply
$\log p/\log q\in\Q$, which is impossible.
For $t=0$, Chebotarev \cite[Theorem~1.3]{LO} would make the
Artin factors dual. Their tensor would contain the trivial
representation, contradicting irreducibility since $d>1$.
Thus the product is entire. For one match use the standard
cuspidal function. Treat the omitted places as in
Theorem~\ref{cubicdescent}.
\end{proof}

\section{Reduction for solvable images of order at most two thousand}
\label{small}

For solvable groups of order at most $2000$ we combine
Section~\ref{tens} with bounds on the Fitting subgroup.
The resulting list, used in Section~\ref{twocyclic}, requires
no group catalogue. Throughout this reduction assume
\[
 \zeta_K(\sigma)\ne0\qquad(1/2<\sigma<1,\ \sigma\in\R).
\]
For a primitive faithful representation let $N$ be the Fitting
subgroup (the largest nilpotent normal subgroup) and put
\[
 Z=Z(N),\qquad A=N/Z,\qquad D=G/N,\qquad t=\sqrt{|A|}.
\]
Write $D_{2l}$ for the dihedral group of order $2l$.

\begin{theorem}\label{smallcases}
Let $K/k$ have solvable Galois group $G$ of order at most
$2000$ and assume the real nonvanishing above. To prove
holomorphy it suffices, after passage to subgroups and quotients,
to treat the following primitive faithful cases over arbitrary
base fields.
\[
\begin{array}{c|c|c}
 t&A&D\\\hline
 3&C_3^2&\mathrm{SL}_2(\mathbb F_3)\\
 4&C_2^4&D_{10},\ C_5\rtimes C_4\ \text{(faithful action)}\\
 8&C_2^6&D_{14}\\
 9&C_3^4&C_5
\end{array}
\]
Wang's generalized octahedral theorem \cite{Wang} removes the
first case. Under real nonvanishing his quartic result alone
suffices by Goel's argument in Section~\ref{goelsec}. We retain
the first case to make this dependence explicit. We do not
claim that every case in the list is necessary.
\end{theorem}

\paragraph{Structure and degree bounds.}
A minimal counterexample is primitive and faithful by the
induction in Theorem~\ref{nilpotent}. We have
$C_G(N)\cap N=Z\le Z(G)$ by primitivity.
If $C_G(N)/Z\ne1$, choose a minimal nontrivial normal subgroup
$B/Z$ of $G/Z$ inside $C_G(N)/Z$. Solvability gives
$[B,B]\le Z\le Z(B)$, so $B$ is nilpotent. Hence
$B\le N\cap C_G(N)=Z$, a contradiction. Thus
$C_G(N)=Z=Z(G)$, and $N$ is nonabelian unless $G$ is abelian.
By Lemma~\ref{secondcenter} and the commutator argument in
Lemma~\ref{primegroup}, $D$ acts faithfully on $A$ preserving
its nondegenerate alternating pairing. As in
Theorem~\ref{lowquotient}, $A$ is an orthogonal sum of simple
symplectic modules over prime fields. Each prime dividing $|A|$
divides $|Z|$ by the pairing. Also $|D|\ge3$ since a cyclic
group of order at most two has only one-dimensional simple modules
over prime fields. Consequently
\[
 \operatorname{rad}(t)t^2 |D|\le |G|,\qquad
 \begin{array}{c|rrrrrrrr}
 t&2&3&4&5&6&7&8&9\\\hline
 \lfloor2000/(\operatorname{rad}(t)t^2)\rfloor&
 250&74&62&16&9&5&15&8
 \end{array}
\]
where $\operatorname{rad}(t)=\prod_{p\mid t}p$.
Since $6t^2\le |G|\le2000$, we have $t\le18$.
For $10\le t\le18$, the bound
$3t^2\operatorname{rad}(t)\le2000$ leaves only $t=16$.
Then $|D|=3$, excluded by the graph of an isomorphism between
two binary planes as in Theorem~\ref{lowquotient}.
For $t=6$ the two planes give
\[
 3\mid |D|\quad\text{over }\mathbb F_2,\qquad
 4\mid |D|\quad\text{over }\mathbb F_3,\qquad
 12\le |D|\le9,
\]
a contradiction. Indeed an irreducible binary action has image
$C_3$ or $S_3$. In $\mathrm{SL}_2(\mathbb F_3)$ subgroups of
order dividing six fix a line, and any subgroup of order
divisible by four contains $C_4$ since $-I$ is the unique
involution.

\paragraph{Keeping track of the multiplicity.}
Write $\rho|_N=\sigma\otimes1_M$ with $\sigma$ irreducible,
$\dim\sigma=t$ and $\dim M=e$. Schur's lemma gives projective
actions on both factors. An element acting by a scalar on the
first factor centralizes the faithful $N$-action, hence lies
in $C_G(N)=Z$. Conversely $Z$ acts there by scalars. Thus
$\dim\rho=te$, the first projective image is $G/Z$ and the
second is a quotient of $D$.
Both actions are primitive, since a transitive decomposition of
either space would give one on the tensor product.
As before lift by Tate, absorbing the scalar twist.
All projective fields are contained in $K$. In particular any
real nonvanishing needed for an endomorphism comparison is
available, even if the lift requires a larger field.

If $D$ has a cyclic normal subgroup with cyclic quotient, then
$e=1$. Indeed $D$ permutes the eigenspaces of a lift of a
generator of the normal subgroup. Primitivity makes this lift
scalar, leaving a cyclic projective image. Irreducibility now
forces $e=1$.

More generally, assume $|D|\le62$ and $e>1$.
The second factor has degree two or three and admits a
cuspidal weak match. Indeed apply the Fitting argument to its
finite linear lift, writing $t',D'$ for the new parameters.
The projective order satisfies
$3(t')^2\le(t')^2|D'|\le62$.
Thus $t'\le4$, and $t'=4$ would force $D'=C_3$, already
excluded by the binary plane argument.

For $t'=2$ we have $D'\le S_3$. For $t'=3$, $D'$ is an irreducible subgroup of
$\mathrm{SL}_2(\mathbb F_3)$ of order at most six, hence $C_4$.
In either case the new multiplicity is one. Apply Langlands--Tunnell
in degree two and the order-four descent of
Corollary~\ref{tower} in degree three (the restriction to the
nilpotent subgroup is covered by cyclic induction).
Thus whenever the first factor has a cuspidal weak match,
the two-factor argument in Theorem~\ref{lowquotient} gives the
desired entireness.

\paragraph{Proof of Theorem~\ref{smallcases}.}
For $t=2$, $D\le S_3$ gives $e=1$ and Langlands--Tunnell applies.
For $t=3$, the possible irreducible actions are $C_4,Q_8$ and
$\mathrm{SL}_2(\mathbb F_3)$. The first two are covered by
Theorem~\ref{nilpotent}. In the last case the projective group
splits over $A$. For a lift $g\in G/Z$ of the central
involution of $D$ we have
\[
 gag^{-1}=-a,\qquad aga^{-1}=(2a)g\qquad(a\in A)
\]
in additive notation on $A$. As $2A=A$, all lifts are conjugate
under $A$. Thus $C_{G/Z}(g)$ maps onto $D$ with kernel
$A[2]=0$.
This identifies the first projective image with
$C_3^2\rtimes\mathrm{SL}_2(\mathbb F_3)$, exactly the hypothesis
for the optional input \cite{Wang}.

For $t=5$ use the primitive case of Theorem~\ref{degreefive}
on the first lift. For $t=7$ we have $3\le|D|\le5$.
The four-group has only linear simple modules over $\mathbb F_7$,
and $5\nmid|\mathrm{SL}_2(\mathbb F_7)|=336$.
The same descent covers $C_3,C_4$.

\emph{The four-dimensional factor.}
Here $A=\mathbb F_2^4$. We show there is a $D$-invariant quadratic
refinement of the pairing, written additively over $\mathbb F_2$.
For an orthogonal sum of two invariant planes take on each the
form equal to one off zero. Otherwise the action is irreducible.
A minimal normal subgroup $M$ of $D$ is elementary abelian of
odd order, since a normal two-group would have nonzero
$D$-invariant fixed space and hence act trivially.
Given any quadratic refinement $q_0$, put
\[
 q(x)=\sum_{g\in M}q_0(gx).
\]
As $|M|$ is odd, $q$ has the same polarization as $q_0$.
Two $M$-invariant refinements differ by an invariant linear
form, necessarily zero by the pairing and $A^M=0$.
Uniqueness and $M\triangleleft D$ give $D$-invariance.

The refinement $q$ puts the first lift in a similitude
group. Rescale representatives $X_a$ of $a\in A$ so that
$X_a^2=(-1)^{q(a)}I$ and $X_0=I$. With $b$ the pairing,
\[
 (X_aX_{a'})^2=(-1)^{b(a,a')+q(a)+q(a')}I=X_{a+a'}^2.
\]
Since $X_aX_{a'}$ is proportional to $X_{a+a'}$, the two
matrices differ at most by a sign. The group
$\{\pm X_a\}$ is normalized by the lift, since conjugation
preserves squares and leaves only a sign ambiguity.
The irreducible character of this group has indicator
\[
 \frac4{16}\sum_{a\in A}(-1)^{q(a)}=\pm1.
\]
Indeed,
\[
 \left(\sum_a(-1)^{q(a)}\right)^2
 =\sum_c(-1)^{q(c)}\sum_a(-1)^{b(a,c)}=16 .
\]
By uniqueness up to scale of the invariant bilinear form, its
normalizer acts by similitudes. In the symmetric case use
Ramakrishnan \cite{GO}. In the alternating case there are five
nonzero singular vectors, since the number of zeros is
$(16-4)/2=6$. Two distinct such vectors cannot be orthogonal,
since a totally singular plane
would give the split form with ten zeros (extend its basis to
a hyperbolic basis). Four of the five therefore have nonsingular
Gram matrix $I+\mathbf1\mathbf1^t$ and span $A$.

Thus $D$ embeds in $S_5$. An intransitive action would fix a
vector or the sum of a two-element orbit, contrary to $A^D=0$.
A solvable transitive group of prime degree five has a normal
regular $C_5$ (a minimal normal subgroup is abelian and transitive).
Its normalizer gives $D\le C_5\rtimes C_4$. For $D=C_5$ the
projective group splits by coprimality and the order-five element
acts freely off zero, since its minimal nontrivial binary module
has dimension four. Apply Martin \cite{Martin}. The other two
groups are listed in the theorem.

\emph{The eight-dimensional factor.}
The faithful semisimple action on $\mathbb F_2^6$ implies
$O_2(D)=1$, since the largest normal two-subgroup fixes
each simple summand pointwise.
Among groups of order at most fifteen this leaves, besides odd
orders, only $S_3,D_{10},D_{14}$. Indeed orders twice an odd
prime give the cyclic and dihedral possibilities. At order
twelve, if there are three Sylow two-subgroups, conjugation
on them has image of order three or six. Its kernel is then
a normal two-subgroup of order four or two.
For $S_3$ the only possible simple plane cannot be repeated.
For $D_{10}$ a nontrivial simple module must have dimension
divisible by four by restriction to its normal five-group
(the fixed space is invariant, and the quotient has only trivial
binary simples). The case $D_{14}$ is listed.

The odd groups here are cyclic or $C_3^2$. For $C_3^2$ the
argument with at most four planes in Theorem~\ref{lowquotient}
uses only that $A$ has exponent two and the multiplicity is one.
For cyclic $D$ a simple module with image of order $s>1$
has dimension $\operatorname{ord}_s(2)$. For
$s=3,5,7,9,11,13,15$ these dimensions are respectively
$2,4,3,6,10,12,4$.
The dimension-three module is not
symplectic. No module for a faithful image of order fifteen
is self-dual since $-1\notin\langle2\rangle$ modulo fifteen.
Thus only $C_9$ and $C_{15}$ remain. Theorem~\ref{nineentire}
below treats $C_9$. In the $C_{15}$ case the
two components have dimensions two and four with image orders
three and five. Separate them as in Theorem~\ref{lowquotient}.
Their lifts have degrees two and four. The latter has projective
group $C_2^4\rtimes C_5$, covered by the preceding similitude
argument. Apply Rankin--Selberg.

\emph{The nine-dimensional factor.}
Now $|D|\le8$ and $O_3(D)=1$. Order seven is excluded by
$\operatorname{ord}_7(3)=6$. A cyclic group of order eight has
no faithful symplectic simple module over $\mathbb F_3$, since
$-1\notin\langle3\rangle$ modulo eight. Nor can the dihedral
group of order eight act faithfully, since its only nonlinear
simple module is the ordinary plane with reflection determinant $-1$
(as is also seen by diagonalizing the order-four rotation over
$\mathbb F_9$). Thus the only possibility beyond the preceding
nilpotent and abelian quotient theorems is $C_5$, as claimed.
\hfill$\square$

\subsection*{Cubic tensor induction for the order-nine action}

For the order-nine action in the proof of Theorem~\ref{smallcases}
we realize the degree-eight representation, up to a character,
as the tensor induction of a degree-two representation over a
cubic extension of $k$.

\begin{theorem}\label{nineentire}
In the primitive solvable setting above, suppose $A=\mathbb F_2^6$
and $D$ contains a normal cyclic subgroup of order nine.
Then $L(s,\rho)$ is entire without a zero hypothesis.
\end{theorem}
\begin{proof}
The faithful simple binary module for $C_9$ has dimension
$\operatorname{ord}_9(2)=6$. Identify $A$ with $\mathbb F_{64}$,
the generator acting by a primitive ninth root $z$. Denote the trace
to $\mathbb F_2$ by $\mathrm{Tr}$. Write the invariant pairing
as $\mathrm{Tr}(xL(y))$ by trace duality. Invariance gives
$L(zy)=z^{-1}L(y)=z^8L(y)$, whence $L(y)=cy^8$ since $z$
generates the field. Symmetry gives $c^8=c$, and nondegeneracy
gives $c\ne0$. A scalar change of basis makes $c=1$ by surjectivity
of the norm to $\mathbb F_8$. Now
\[
 A=\mathbb F_4\perp z\mathbb F_4\perp z^2\mathbb F_4 .
\]
Indeed $z^3\in\mathbb F_4$, $[\mathbb F_4(z):\mathbb F_4]=3$ and
\[
 \mathrm{Tr}_{64/4}(z^j)=z^j(1+z^{3j}+z^{6j})=0\qquad(3\nmid j).
\]
This proves orthogonality and hence nondegeneracy on each plane.
A normalizer element acts on the field algebra generated by
$z$ by a field automorphism. It therefore has the form
$x\mapsto ax^{2^j}$ with $a^9=1$ by isometry. Thus it permutes
the three planes, and $z$ cycles them. The kernel of the action
on the field algebra consists of the scalars $\langle z\rangle$,
so $D/C_9$ embeds in the cyclic group
$\operatorname{Gal}(\mathbb F_{64}/\mathbb F_2)$.
The multiplicity argument above gives $\dim\rho=8$.

Apply Goel's construction \cite[Section 5.2, pp.~14--15]{Goel}.
The $64$ matrix lines above $A$ span the full matrix algebra
by distinctness of their conjugation characters.
For each plane its four lines span a copy of $M_2(\mathbb C)$,
since two anticommuting generators can be rescaled to square
to one. The three algebras commute and their product spans the
full algebra. This identifies the space with a tensor product of
three binary spaces.

The plane stabilizer has index three and is solvable. Its
projective action on the binary factor is irreducible since
the four matrix lines span $M_2(\mathbb C)$. Goel's cubic
tensor induction \cite[\S5.2, pp.~14--15]{Goel} applies even
for a nonnormal cubic field. A unitary Hecke twist of the
cuspidal match of the binary lift absorbs the scalar character.
Ikeda \cite[\S2, Proposition~2.3]{Ikeda} gives holomorphy in
the open strip. Restoring the omitted factors and applying
the functional equation gives entireness \cite[\S2.3]{Goel}.
\end{proof}

\begin{theorem}\label{nineframes}
Let $D\le\mathrm{Sp}_6(2)$ be solvable and contain an element
$g$ of order nine. Either $D$ permutes three mutually orthogonal
nondegenerate binary planes transitively, or, up to conjugacy,
\[
 D=\mathrm U_3(2)\quad\text{or}\quad
 D=\Gamma\mathrm U_3(2),\qquad |D|=648\quad\text{or}\quad1296,
\]
respectively. Here the groups are the full unitary group over
$\mathbb F_4$ and its extension by field conjugation.
In the first case, for $A=\mathbb F_2^6$ and $\dim\rho=8$
in the primitive solvable setting above, $L(s,\rho)$ is entire
without a zero hypothesis. In particular this holds if $648\nmid |D|$.
\end{theorem}

\begin{proof}
Write $A=\mathbb F_2^6$. The calculation for $\langle g\rangle$
in Theorem~\ref{nineentire} gives irreducibility on $A$ and
$C_{\mathrm{Sp}_6(2)}(g)=\langle g\rangle$.
By solvability, a minimal nontrivial normal subgroup $B$ of $D$
is elementary abelian of prime exponent $r$, where
\[
 r\mid |\mathrm{Sp}_6(2)|=2^9\cdot3^4\cdot5\cdot7
\]
by counting symplectic bases.
Since $A^B$ is $g$-stable and $B$ acts faithfully, $A^B=0$.
This excludes $r=2$ by orbit counting. It also excludes $r=5$,
since then $|B|=5$ and every nontrivial simple binary module
has dimension $\ord_5(2)=4$, which does not divide six.
For $r=7$ the two nontrivial simple modules of $B=C_7$ form a
dual pair of dimension three. Both occur by self-duality and
faithfulness. Their spaces are permuted by $g$, hence individually
fixed, a contradiction.

Thus $r=3$. Diagonalize $B$ over $\mathbb F_4$.
There is no trivial weight since $A^B$ is $g$-stable.
Each inverse pair of weights gives a nondegenerate summand
defined over $\mathbb F_2$ since squaring interchanges the weights.
Distinct pairs are orthogonal. If $|B|>3$, faithfulness requires
at least two pairs. Irreducibility makes $g$ transitive on them,
so there are three planes as claimed.

For $|B|=3$ the element $g$ centralizes $B$, whence
$B=\langle g^3\rangle$. In the coordinates of
Theorem~\ref{nineentire} this is the scalar group
$\mathbb F_4^\times$, and the pairing is the trace to
$\mathbb F_2$ of the Hermitian form
\[
 h(x,y)=\mathrm{Tr}_{64/4}(xy^8).
\]
Thus $D\le\Gamma\mathrm U_3(2)$. Indeed the scalar normalizer
acts semilinearly, and for linear maps preservation of $h$
follows by testing the traced pairing on all scalar multiples
of $x$. Field conjugation in an orthonormal basis preserves the
traced pairing. Such a basis exists by orthogonalization since
a nonzero nondegenerate Hermitian space contains a vector of
nonzero norm, by testing $h(x+ay,x+ay)$ for all $a\in\mathbb F_4$.

Consider an unordered orthogonal decomposition into three anisotropic
$\mathbb F_4$-lines. In orthonormal coordinates the
anisotropic lines have odd support, giving three coordinate lines
and nine of full support. Each belongs to exactly one decomposition since
its orthogonal complement has just two anisotropic lines, mutually
perpendicular. Thus there are four decompositions. The group
$U=\mathrm U_3(2)$ acts transitively with monomial stabilizer,
so $|U|=4\cdot3^3\cdot6=648$.
The three decompositions other than the coordinate decomposition are
indexed by the product $xyz$ of the coordinates of a vector of
full support.

Indeed rescaling does not change this product,
and for two perpendicular such vectors the coordinate ratios
are the three distinct cube roots of unity. Each product value occurs on three
lines. A monomial matrix multiplies this product by the product of
its nonzero entries. The stabilizer of the coordinate
decomposition therefore induces $C_3$ on the other three.
Transitivity gives an image of order twelve, hence $A_4$.
Field conjugation inverts the products, so
$\Gamma\mathrm U_3(2)$ induces $S_4$.
The two actions have the same kernel $K_0$, the monomial
matrices with product one. Those with even permutation form
a subgroup $T$ of order $27$, the unique Sylow three-subgroup
of $K_0$. Hence $T\triangleleft\Gamma\mathrm U_3(2)$.

Since $[\Gamma\mathrm U_3(2):U]=2$, $g\in U$. Its orbits
on four decompositions have size one or three. Choose coordinates
adapted to a fixed decomposition. Its permutation of coordinates
is a three-cycle by irreducibility, and
$g^3$ is the nonidentity scalar given by the product of its
nonzero entries. Thus $g$ cycles the other three decompositions.
If $D$ fixes a decomposition we have the required planes. Otherwise
$D$ is transitive on the decompositions, so its image contains $A_4$
and $D_0=D\cap U$ induces $A_4$.

Write $Z_0=\langle g^3\rangle$ and take $\omega$ of order three
in $\mathbb F_4^\times$. Then
\[
 T=\langle Z_0,\operatorname{diag}(1,\omega,\omega^2),(123)\rangle,
 \qquad U/T\simeq\mathrm{SL}_2(3).
\]
Indeed the last two generators have commutator generating $Z_0$,
so $T/Z_0$ is a symplectic plane over $\mathbb F_3$.
An element of $U$ acting trivially on that plane changes the lifts
by a character into $Z_0$, realized by conjugation in $T$ by
nondegeneracy. Only scalars centralize both generators.
Thus the action embeds $U/T$ in $\mathrm{SL}_2(3)$ and both
have order $24$.

The image of $D_0$ in $U/T$ maps onto $U/K_0\simeq A_4$,
so it is all of $\mathrm{SL}_2(3)$ since that group has just
one involution. Consequently $(D_0\cap T)/Z_0$ is either the
whole plane or zero. In the first case $D_0=U$.
In the second case $D_0/Z_0\simeq\mathrm{SL}_2(3)$.
A lift in $D_0$ of $-I$ lies in $K_0\setminus T$ and commutes
with $g$ modulo scalars. This is impossible since a transposition
does not commute with a three-cycle on the coordinates.
Thus $D$ contains $U$. Neither exceptional group preserves
a system of three orthogonal binary planes, since $g^3$ would
fix each plane, making it an $\mathbb F_4$-line, and scalar
testing would give a fixed decomposition.

For a transitive plane system the proof of
Theorem~\ref{nineentire} from the three matrix algebras onward
applies unchanged, using $\dim\rho=8$.
\end{proof}

For either exceptional group assume again that $\dim\rho=8$.
Let $J$ be the preimage of the stabilizer of a decomposition
fixed by $g$. Then $[G:J]=4$ and $N\le J$, so $\rho|_J$
is irreducible. Since $g$ cycles the planes, cubic tensor
induction over $K^J$ gives entireness for $\rho|_J$.
With $W$ the augmentation representation on the four
decompositions,
\[
 \Ind_J^G(\rho|_J)=\rho\otimes\Ind_J^G1=\rho\oplus(\rho\otimes W).
\]
Artin formalism therefore gives entireness of
\[
 L(s,\rho)L(s,\rho\otimes W).
\]
This leaves possible cancellation between the two factors.

\section{Three cyclic actions}\label{twocyclic}
For $(t,D)=(8,C_9),(9,C_5)$ in the proof of
Theorem~\ref{smallcases} and $(7,C_8)$ in
Corollary~\ref{realorder}, we isolate the primes at which
the local trace comparison can fail. Under real nonvanishing
we test their contribution up to every sufficiently large
bound. Under the line hypothesis one sequence of translated
intervals suffices.

\begin{lemma}\label{translate}
Let $R$ be nonzero and meromorphic of finite order. Use
the factorization and reflection law of Theorem~\ref{rigid}
with bounded real coefficients. Suppose $F$ has no divisor in
$\Re s>1/2$ and all its divisors in some open strip
$|\Re s-1/2|<\delta$ lie on the line.
Suppose that on a sequence $T,U\to\infty$ one has
\[
 \sum_{\substack{p\notin S\\ T\le\log p\le T+U}}
 c(p,1)^-\frac{\log p}{\sqrt p}=O(U).
\]
Then $c(p,j)=0$ for all $p\notin S$ and $j\ge1$.
\end{lemma}
\begin{proof}
Take $w\in C_c^\infty(0,1)$ nonnegative of integral one,
$W(z)=\int_0^1w(v)e^{zv}\,dv$. For each real $y$, set
$s_y=1/2+iy$. Mellin inversion of $-F'/F$ yields
\[\begin{aligned}
 &\frac1U\sum_{p\notin S,\ j\ge1}
 \frac{c(p,j)\log p}{p^{js_y}}w\left(\frac{j\log p-T}U\right)
\\ &\quad=-\sum_\gamma (\ord_{s_\gamma}F)
 e^{i(\gamma-y)T}W(iU(\gamma-y))+O_y(e^{-\delta' T})
 \longrightarrow -\ord_{s_y}F
\end{aligned}\]
for fixed $0<\delta'<\delta$. Indeed move from $\Re s=2$ to
$\Re s=1/2-\delta'$ with multiplier $e^{(s-s_y)T}W(U(s-s_y))$.
On the new line integration by parts gives
$|W(U(s-s_y))|\ll_{w,N}(1+U|s-s_y|)^{-N}$
for every $N\ge1$. Since $F$ has finite order, the number of
zeros and poles in a disc about the origin of radius $r\ge2$,
counted with multiplicity, grows at most polynomially in $r$.
The logarithmic derivative
is polynomially bounded on fixed strips at distance at least
$(2+|\Im s|)^{-B}$ from the divisor for fixed $B$. Indeed in
the Hadamard products for numerator and denominator use genus larger
than the counting exponent, bound terms for $|\rho|\le2|s|+2$
separately and sum the absolutely convergent tail. The same
argument uses the signed divisor after cancellation. Choose $B$
large to find horizontal sides avoiding the divisor in successive
unit intervals. This justifies the shift and dominated convergence
for the residue sum.

With $y=0$ the signed masses on the left have bounded sum.
The negative parts have bounded sum by the hypothesis for
first powers and the bounds
\[
 \sum_{x<p\le ex}\frac{\log p}{p}\ll1,\qquad
 \sum_p\sum_{j\ge3}\frac{\log p}{p^{j/2}}<\infty .
\]
The first estimate covers squares on each unit logarithmic
interval by Chebyshev's bound.
Place the signed masses from the sum at $y=0$ at $j\log p$
on the Bohr compactification. They have bounded total variation,
and their Fourier transforms converge at each $y$ to
$-\ord_{s_y}F$. The proof of Theorem~\ref{rigid} now applies
from the analysis of the level sets onward.
\end{proof}

Consider any of these three cyclic actions, with the notation of
Theorem~\ref{smallcases}. The module $A$ is irreducible and
$D$ acts freely off zero. Indeed a faithful constituent for the
cyclic prime power has dimension
$\operatorname{ord}_9(2)=6$, $\operatorname{ord}_5(3)=4$ or
$\operatorname{ord}_8(7)=2$, respectively.
The multiplicity is one. Put $m=|D|$ and let $H$ be the
inverse image of the subgroup of $D$ of prime index $\ell$,
where $(t,m,\ell)=(8,9,3),(9,5,5)$ or $(7,8,2)$.
Assume real nonvanishing as in Theorem~\ref{smallcases}.
For a unitary cuspidal weak match of $\rho|_H$, start with
cyclic induction for $N$. If $m=5$ then $H=N$.
For $m=9$ use Theorem~\ref{cubicdescent} for the order-three
action. For $m=8$ apply Corollary~\ref{tower} twice for the
order-four action as in Section~\ref{small}.
Over $k$ choose the descent $\pi$ from $K^H$ with central
character $\det\rho$ as in the proof of Theorem~\ref{cubicdescent}.
For $\ell=5$ we use only prime cyclic descent
\cite[Ch.~III, Theorem~4.2(d)]{AC} and the determinant adjustment
there, valid since $\gcd(t,\ell)=1$.
Only the last local comparison remains.

For a good inert place $v$ of $k$ put $g=\mathrm{Frob}_v$
and let $A_v,B_v$ be the Artin and Satake matrices.
The image of $g$ generates $D$, since it lies outside the
unique maximal subgroup of this cyclic prime-power group.
By the Parseval calculation of Proposition~\ref{barrier}
we can divide both matrices by a common scalar so that $A_v$
has $q=(t+1)/m$ copies of each $m$-th root of unity except
for $1$, which has $q-1$ copies.
Indeed conjugation by $g^j$ on the matrix lines
indexed by $A$ fixes just the scalar line for $m\nmid j$.
Also $g^m\in N$ commutes with $g$, hence has trivial image
in $A$. Thus
\[
 |\mathrm{tr}\,\rho(g)^j|^2=1\quad(m\nmid j),
 \qquad \rho(g)^m\text{ is scalar},\qquad t=qm-1 .
\]
The normalization is unique since the deficient eigenvalue
is unique. Put
\[
 \mathcal E=\{v\text{ good inert}:|\mathrm{tr}\, B_v|<1\},
 \qquad
 M(T,U)=\sum_{\substack{v\in\mathcal E\\T\le\log\mathrm Nv\le T+U}}
 \frac{\log\mathrm Nv}{\sqrt{\mathrm Nv}} .
\]
Here $\mathrm Nv$ denotes the absolute residue norm. Take the
good places to be those above rational primes outside $S$.

\begin{theorem}\label{defects}
Under real nonvanishing, $M(0,U)=O(U)$ as $U\to\infty$ suffices
for $\mathcal E=\varnothing$ and the weak match of $\pi$ with
$\rho$. Under the critical-line hypothesis for $\zeta_K$, it
suffices that $M(T,U)=O(U)$ on any one sequence $T,U\to\infty$.
In particular, under the latter hypothesis failure of a weak match
forces $M(T,U)/U\to+\infty$ jointly as $T,U\to\infty$.
\end{theorem}
\begin{proof}
At split places the matrices already match. In the first case
apply Theorem~\ref{rigid} to the same Rankin--Selberg quotient
as in Theorem~\ref{cubicdescent}. Indeed
\[
 c(p,1)^-\le\sum_{\substack{v\in\mathcal E\\\mathrm Nv=p}}
 (1-|\mathrm{tr}\,B_v|^2),\qquad
 \sum_{\substack{p\le e^U\\p\notin S}} c(p,1)^-\frac{\log p}{\sqrt p}
 \le M(0,U).
\]

For the second case verify the divisor hypotheses of
Lemma~\ref{translate}. Let $\eta$ run through the characters
of $G/H$. Outside $S$ the Euler identities give
\[
 \prod_\eta L^S(s,(\pi\otimes\eta)\times\widetilde\pi)
 =L^S(s,(\rho\otimes\rho^\vee)|_H,K/K^H).
\]
The right side has only a simple pole at one in the open
half-plane $\Re s>1/2$, with no zeros there, by the line
hypothesis, irreducibility and cyclic restriction. Among the
factors on the left only the trivial twist can have a pole there,
and only at one. Indeed a pole would give a self-twist up to
a norm power. Comparing central characters gives
$\eta^t=|\cdot|^{itu}$ for some real $u$.
Finite order forces $u=0$, and $(t,\ell)=1$ then forces
$\eta=1$. Deleting bad factors introduces no poles.

Hence every factor is nonvanishing there, and the trivial twist
has the full simple pole. Dividing by the incomplete Artin
endomorphism function gives the required $F$ without divisor
in $\Re s>1/2$. Reflection for the completed ratio confines any
off-line divisor of $F$ near the line to gamma and bad Euler
divisors and their reflections. Their real parts in a bounded
strip form a finite set, so a sufficiently small $\delta$ works.
The hypothesis on $M$ now gives Lemma~\ref{translate}.

In both cases we have $c(p,j)=0$ at every good prime power.
Separate the places in increasing residue degree $f$. In
$c(p,f)=0$ the smaller degrees have already matched at all
powers, and split places give zero. Hence
\[
 0=c(p,f)
 =f\sum_{\substack{v\mid p,\ f_v=f\\v\ {\rm inert}}}
       (|\mathrm{tr}\,B_v|^2-1).
\]
For each summand let $b_i$ be the multiplicity of $\zeta_m^i$
in the normalized $B_v$. These account for all eigenvalues
since $B_v^\ell$ is conjugate to $A_v^\ell$ and $B_v^m=1$.
Take the field trace from $\Q(\zeta_m)$ to $\Q$ of the local
difference. Since $m$ is a power of $\ell$, the omitted powers
in the trace are precisely multiples of $\ell$, which already
match. Hence
\[
 \begin{aligned}
 \mathrm{Tr}_{\Q(\zeta_m)/\Q}(|\mathrm{tr}\, B_v|^2-1)
 &=\sum_{j=0}^{m-1}
 \big(|\mathrm{tr}\, B_v^j|^2-|\mathrm{tr}\, A_v^j|^2\big)\\
 &=m\left(\sum_i b_i^2-(m-1)q^2-(q-1)^2\right)\ge0.
 \end{aligned}
\]
For $b_i$ of sum $qm-1$,
\[
 \sum_i b_i^2-(m-1)q^2-(q-1)^2
 =\sum_i (b_i-q)(b_i-q+1)\ge0.
\]
Equality requires $b_i\in\{q-1,q\}$ with just one deletion. Since the sum of
the field traces is zero, every place attains this minimum.
Equality of determinants fixes the deleted root. This proves
the induction step and the theorem.
\end{proof}

\paragraph{The two patterns in degree seven.}
Write $b_j$ for the multiplicity of $\exp(2\pi i j/8)$.
The square and determinant conditions read
\[
 (b_j+b_{j+4})_{0\le j<4}=(1,2,2,2),\qquad
 \sum_{j=0}^7 jb_j\equiv4\pmod8 .
\]
Put $u=b_0-b_4=\pm1$ and $a_j=(b_j-b_{j+4})/2\in\{-1,0,1\}$
for $1\le j\le3$. Then
\[
 \mathrm{tr}\, B_v=u+\sqrt2(a_1-a_3)
 +i(2a_2+\sqrt2(a_1+a_3)).
\]
Magnitude below one requires $a_1-a_3=-u$, so exactly one
of $a_1,a_3$ is nonzero and $a_2=-(a_1+a_3)$. Two pairs have
therefore changed from balanced to extreme, leaving their
combined determinant unchanged. This forces $u=-1$.
The two possibilities are
\[
 (0,1,2,0,1,1,0,2),\qquad (0,2,0,1,1,0,2,1),
\]
both of squared trace magnitude $9-6\sqrt2$.

\paragraph{The five patterns in degree nine.}
Let $\zeta_5=e^{2\pi i/5}$ and order the multiplicities by
$1,\zeta_5,\ldots,\zeta_5^4$. With this choice $v\in\mathcal E$
exactly for
\[
 (1,2,3,0,3),\ (1,3,0,3,2),\ (2,0,4,0,3),\ (2,3,0,4,0),\ (3,1,2,2,1).
\]
To verify the list, take $b_0,b_1,b_2,b_3=0,\ldots,9$
and put $b_4=9-\sum_{i<4}b_i$. Keep only tuples satisfying
$b_4\ge0$ and $\sum i b_i\equiv0\pmod5$. For each of the
$143$ remaining tuples set $s_j=\sum_{i\bmod5}b_i b_{i+j}$.
Then
\[
 2(|\mathrm{tr}\, B_v|^2-1)=a+b\sqrt5,\qquad
 a=2s_0-s_1-s_2-2,\qquad b=s_1-s_2.
\]
To test $a+b\sqrt5<0$ use integer arithmetic. For $b>0$
require $a<0$ and $a^2>5b^2$. For $b<0$ require
$a\le0$ or $a^2<5b^2$. For $b=0$ require $a<0$.
This gives the displayed list.
The size of the prime sum on those five patterns is open.

\begin{corollary}\label{symreal}
For the three cyclic actions retain real nonvanishing on $(1/2,1)$.
For $\Re s>1$ define the quotient $J$ by its unramified
Euler product
\[
 J(s)=\exp\!\left(\sum_{v\ {\rm good}}\sum_{j\ge1}
 \frac{|\mathrm{tr}\,\mathrm{Sym}^2(B_v^j)|^2
       -|\mathrm{tr}\,\mathrm{Sym}^2(A_v^j)|^2}
 {j(\mathrm Nv)^{js}}\right).
\]
A weak match of $\pi$ with $\rho$ is equivalent to holomorphic
continuation along the real interval $(1/2,\infty)$ with a
meromorphic germ at $1/2$. No functional equation for $J$ is
needed.
\end{corollary}
\begin{proof}
A weak match leaves at most finitely many Euler factors, all
regular and nonzero for $\Re s>0$. Conversely, the coefficients
of $-J'/J$ are nonnegative. Indeed split places and powers
divisible by $\ell$ give zero. At other powers of good inert
places neither $j$ nor $2j$ is divisible by $m$, so
\[
 2\,\mathrm{tr}\,\mathrm{Sym}^2(A_v^j)
 =(\mathrm{tr}\,A_v^j)^2+\mathrm{tr}\, A_v^{2j}=1-1=0 .
\]
Landau's argument in Theorem~\ref{rigid} gives convergence
for $\Re s>1/2$ and $-J'/J(1/2+u)=O(1/u)$.

At $v\in\mathcal E$, $\mathrm{tr}\,\mathrm{Sym}^2 B_v\ne0$.
For $m=8$ this follows from $\mathrm{tr}\,B_v^2=-1$, since
vanishing would give $(\mathrm{tr}\,B_v)^2=1$.
For odd $m$ put $x=\mathrm{tr}\,B_v\in\Q(\zeta_m)$ and
$\tau(\zeta_m)=\zeta_m^2$. If the symmetric-square trace
vanished, we would have
\[
 \tau(x)=-x^2,\qquad
 |x|=|\tau^r(x)|=|x|^{2^r},\qquad r=\operatorname{ord}_m(2).
\]
Thus $|x|\in\{0,1\}$. If $x=0$, then
$\Phi_m(X)\mid\sum_i b_iX^i$, implying $\Phi_m(1)=\ell\mid t$,
a contradiction. The value $|x|=1$ contradicts $v\in\mathcal E$.
There are only finitely many normalized spectra, so
the squared magnitude on $\mathcal E$ has a positive lower bound.
Since $(\mathrm Nv)^{-1/U}\ge e^{-1}$ for $\mathrm Nv\le e^U$,
\[
 M(0,U)\ll-\frac{J'}{J}(1/2+1/U)\ll U .
\]
Apply Theorem~\ref{defects}.
\end{proof}

The outstanding step in this formulation is the stated real
continuation of $J$. Its Euler coefficients involve a squared
absolute trace, which ordinary symmetric-square continuation
alone does not treat.

\part{Coefficient bounds and matrix tests}\label{coeffpart}

The coefficient criterion of Theorem~\ref{main} uses the mean
square \eqref{altenergydef} on an interval much shorter than
$[X,X^2]$. For a Brauer denominator of degree $b$, one may take
$[X,CX(\log X)^b]$. If all strip zeros of $\zeta_K$ lie on the
critical line, one may replace $\log X$ by
$(\log\log X)\log\log\log X$. For the three-dimensional characters
of $A_5$, rational induction and a selection of denominator zeros
reduce the exponent from ten to six. Corollary~\ref{altenergy}
supplies an upper bound from holomorphy. A direct estimate from the
coefficients would prove holomorphy by the converse.

Under the line hypothesis, finite matrices of prime sums test all
ordinates at once. Theorem~\ref{tracecriterion} expresses the limiting
trace norm as a conductor and gamma term plus twice the weighted
sum of the pole orders.

\section{An arithmetic target}\label{coeffstart}

We determine how long an interval in the mean square of
Section~\ref{converseapp} suffices to detect a pole of a single
Artin function.

Let $K/\Q$ be finite Galois with group $G$ and let $\chi\ne1$ be
irreducible. Use arithmetic Frobenius and put
\[
 \sum_{j\ge0}a(p^j)u^j
 =\det(1-u\,\mathrm{Frob}_p\mid V_\chi^{I_p})^{-1},
 \qquad A(x)=\sum_{n\ge1}a(n)e^{-n/x},
\]
and extend $a$ multiplicatively. Since the local eigenvalues have
modulus one, $|a(p^j)|\le\binom{\chi(1)+j-1}{j}$. Thus
$|a(n)|\le d_{\chi(1)}(n)$, where $d_k$ is the $k$-fold divisor
function. By Brauer induction and Artin formalism \cite[Ch.~VII]{N}
we may write
\[
 L(s)=L(s,\chi)=P(s)/B(s),\qquad
 B(s)=(s-1)^q\prod_j L_{F_j}(s,\lambda_j),\qquad
 b=\sum_j[F_j:\Q].
\]
The $F_j$ are intermediate fields and the $\lambda_j$ finite-order
Hecke characters. The numerator has the analogous form with the same
$q$, chosen to make both products entire. Each product has order
at most one and polynomial growth on fixed vertical strips. We may
assume $b>0$, since for an empty denominator only $s=1$ needs checking,
and $\ord_1 L=-\langle\chi,1\rangle=0$.

\begin{theorem}\label{main}
There is a constant $C_0>0$ depending only on the chosen
representation and Brauer expression with the following property.
For large $X$, put $T=\log X$ and choose
\[
 S=T\quad\text{unconditionally},\qquad
 S=(\log T)\log\log T\quad
 \text{if all strip zeros of $\zeta_K$ lie on the line}.
\]
Let $1\le V=V(X)\le T$ and set
\[
 H(X)=e^{C_0+V} S^b,\qquad Y=XH(X),\qquad
 N=\lceil Y(\log Y)^2\rceil.
\]
Then $L$ is entire if and only if along some unbounded sequence
of integers $X$,
\begin{equation}\label{target}
 \boxed{\displaystyle
 E(X)=\sum_{m,n\le N}a(m)\overline{a(n)}
 \frac{e^{-(m+n)/Y}-e^{-(m+n)/X}}{m+n}
 =o(V).}
\end{equation}
If $\rho=\beta+i\gamma$ is a pole of order $r$ with $\beta\ge1/2$,
then for every sufficiently large $X$,
\[
 E(X)\gg_{\rho,\chi} X^{2\beta-1}(\log X)^{2r-2} V .
\]
In particular $V=1$ gives $Y/X=e^{C_0+1}S^b$.
For each fixed $\varepsilon>0$ one may also take
\[
 H=(\log X)^{b+\varepsilon}
 \quad\text{or}\quad H=(\log\log X)^{b+\varepsilon},
\]
respectively, and use the threshold $o(\log H)$. Indeed
$V=\log H-b\log S-C_0\asymp\log H$ in each case.
\end{theorem}

Absolute convergence and Hecke nonvanishing on $\Re s=1$
exclude poles for $\Re s\ge1$, using $\ord_1 L=0$ at one.
The archimedean factors $\Gamma_{\R}(s)$ and $\Gamma_{\R}(s+1)$
have entire reciprocals, so the functional equation excludes
poles for $\Re s\le0$. In the open strip, reflection and
conjugation give $\ord_\rho L=\ord_{1-\bar\rho}L$.
Thus every failure of entireness gives a pole covered by the
lower bound.

\section{Two estimates for the proof}

We work in the logarithmic variable $v=\log x$. To prove
Theorem~\ref{main} of Section~\ref{coeffstart} we need a growth
bound under the line hypothesis and a convolution that isolates
one pole. Put $Z(v)=e^{-v/2}A(e^v)$. Mellin inversion gives
\begin{equation}\label{mellin}
 Z(v)=\frac1{2\pi i}\int_{(2)}\Gamma(s)L(s)e^{(s-1/2)v}\,ds
 \ll e^{3v/2}.
\end{equation}

\begin{lemma}\label{growth}
Under the critical-line hypothesis of Theorem~\ref{main},
\[
 |Z(v)|\le \exp\{C\log(3+v)\log\log(10+v)\}\qquad(v\ge0).
\]
\end{lemma}
\begin{proof}
At a strip point $\alpha$ put
$\Theta_\alpha=\sum_{\psi\in\operatorname{Irr}(G)}
(\ord_\alpha L(s,\psi))\psi$. For every subgroup $J\le G$ and
linear character $\lambda$ of $J$, reciprocity gives
\[
 \langle\Theta_\alpha|_J,\lambda\rangle_J
 =\ord_\alpha L(s,\lambda,K/K^J)\ge0 .
\]
If $\zeta_K(\alpha)\ne0$, then $\Theta_\alpha(1)=0$.
Each cyclic restriction is an actual character of degree zero,
so $\Theta_\alpha=0$. The displayed identity now puts all strip
zeros of the Hecke factors on the critical line.

For any one factor $D$, put $D_0(s)=(s-1)^{\delta}D(s)$ with
$\delta$ its pole order at one. Uniformly for
$1/2+u\le\sigma\le2$, $0<u\le1/4$, we have
\[
 |\log |D_0(\sigma+it)||\ll \log(3+|t|)\log(2/u).
\]
Set $s_0=2+it$. On $|s-s_0|\le4$ the maximum of $|D_0|$ is
polynomially bounded in $3+|t|$, and the Euler product gives
$|D_0(s_0)|\gg1$. Jensen's formula counts $O(\log(3+|t|))$
zeros in $|s-s_0|\le3$. Remove them with multiplicity by setting
\[
 U(s)=D_0(s)\prod_{|\alpha-s_0|\le3}\frac6{s-\alpha}.
\]
On $|s-s_0|=4$ each new factor has modulus at most six, so
$U$ still has a polynomial bound. Also $|U(s_0)|\gg1$.
Apply Harnack's inequality to the positive harmonic function
$C\log(3+|t|)-\log|U(s)|$ on $|s-s_0|<3$. This gives
$|\log|U(s)||\ll\log(3+|t|)$ on $|s-s_0|\le2$.
At $s=\sigma+it$ each removed factor satisfies
$u\le |s-\alpha|\le5$, which gives the asserted estimate.

Move \eqref{mellin} to $1/2+u$, $u=(4+v)^{-1}$.
The extra powers of $s-1$ cancel by $\ord_1 L=0$.
Stirling's formula bounds the integral by a constant times
\[
 \int_0^\infty e^{-t}(3+t)^{C\log(8+2v)}\,dt
 \le e^3\Gamma(1+C\log(8+2v)).
\]
A second application of Stirling proves the claim.
\end{proof}

\begin{lemma}\label{kernel}
For a pole $\rho$ as in Theorem~\ref{main} and each sufficiently
large integer $D$ there is a kernel $K_D$ satisfying
\[
 \|K_D\|_1\ll_\rho1,\qquad
 |K_D(u)|\le
 \begin{cases}
 \exp(bD\log D+cD-Du),&u\ge0,\\
 \exp(cD+Du),&u<0,
 \end{cases}
\]
where $c$ can be chosen independently of $\rho$. Moreover
\[
 (K_D*Z)(t)=e^{(\rho-1/2)t}Q_D(t)+O_\rho(e^{-t/4})
 \qquad(t\ge0),
\]
where the coefficients of $Q_D$ converge to those of a polynomial
of exact degree $r-1$ and $\deg Q_D\le r-1$.
\end{lemma}
\begin{proof}
Let $f(z)=\sinh(z)/z$, $f(0)=1$, and define
\[
 W(s)=\prod_{j\ge1} f((s-2)/j^2),\qquad
 W_D(s)=W(s)f((s-2)/D)^{\lceil(b+2)D\rceil}.
\]
The identity $f(z)=\tfrac12\int_{-1}^1e^{zv}\,dv$ makes these
products Laplace transforms of convolutions of uniform probability
measures evaluated at $s-2$. Since $f(z)=1+O(z^2)$ near zero,
the infinite product converges normally and $W_D\to W$ locally
uniformly. All zeros lie on $\Re s=2$, so $W(\rho)\ne0$.

The integral and the bound $|\sinh(x+iy)|\le e^{|x|}$ give
$|f(x+iy)|\le e^{|x|}\min(1,1/|y|)$. For $s=\sigma+i\tau$,
each $j\le\sqrt{|\tau|/2}$ contributes a factor at most
$\tfrac12 e^{|\sigma-2|/j^2}$. Hence
\begin{equation}\label{window}
 |W_D(s)|\ll
 e^{C_b|\sigma-2|-c_1\sqrt{|\tau|}}
 \min(1,D/|\tau|)^{\lceil(b+2)D\rceil}
 \qquad(c_1>0).
\end{equation}
Put $a=\ord_\rho B$ and
\[
 M_D(s)=W_D(s)\frac{B(s)}{(s-\rho)^a},\qquad
 K_D(u)=\frac1{2\pi i}\int_{(2)}M_D(s)e^{(s-1/2)u}\,ds .
\]
On $\sigma=1/2\pm D$, with $D\ge2$, one has
\[
 |B(s)|\le e^{O(D)}(D+|\tau|)^{q+\delta bD},
 \qquad
 \delta=\begin{cases}0&\text{on the right},\\1&\text{on the left}.\end{cases}
\]
The right line uses absolute convergence. On the left line
apply the Hecke functional equations. For $e=0,1$, reflection
and Stirling's formula in the right half-plane give
\[
 \left|\frac{\Gamma_{\R}(1-s+e)}{\Gamma_{\R}(s+e)}\right|
 \le e^{O(D)}(D+|\tau|)^D .
\]
Indeed the ordinary gamma arguments after reflection are
$(1-s+e)/2$ and $1-(s+e)/2$. Their real parts sum to $D+1$,
and the sine factor cancels their exponential decay up to
$e^{O(D)}$. Each complex place contributes two real factors.

For large $D$ we have $q+\delta bD\le (b+2)D$.
Using $D+|\tau|\le2D\max(1,|\tau|/D)$ in \eqref{window}
and $|s-\rho|\ge1$ on both lines gives
\[
 \int_{\R}|M_D(\sigma+i\tau)|\,d\tau
 \ll e^{O(D)}(2D)^{q+\delta bD}
 \le \exp(\delta bD\log D+cD).
\]
Shift left for $u\ge0$ and right for $u<0$ to obtain the two
tail bounds. Shifting instead to $1/2\pm2$ gives
$|K_D(u)|\ll e^{-2|u|}$ uniformly in $D$ by \eqref{window}, hence the $L^1$ bound.
All shifts here are justified first for fixed $D$ by polynomial
growth on fixed strips and the square-root exponential decay.

On $\Re s=2$ Fourier inversion gives
$\int_\R K_D(u)e^{-(s-1/2)u}\,du=M_D(s)$. Thus
\[
 (K_D*Z)(t)=\frac1{2\pi i}\int_{(2)}
 \frac{W_D(s)P(s)\Gamma(s)}{(s-\rho)^a}e^{(s-1/2)t}\,ds .
\]
The interchange is absolute by \eqref{mellin} and the fixed-line
bound. Moving to $1/4$ crosses only $\rho$ since
$\ord_\rho P=a-r$. The error is uniform in $D$ by \eqref{window}.
The residue gives the polynomial, with coefficient convergence
by local uniform convergence and Cauchy's formula. The limiting
leading coefficient is
\[
 \frac{W(\rho)\Gamma(\rho)}{(r-1)!}
 \lim_{s\to\rho}\frac{P(s)}{(s-\rho)^{a-r}}\ne0 .
\]
\end{proof}

\section{Localization and the finite sum}\label{shortlocalization}

We apply the kernel of Lemma~\ref{kernel} on a subinterval
whose left margin is $b\log D$ longer than its right margin.
This difference compensates for the factor $D^{bD}$ in the
positive tail. Lemma~\ref{growth} allows a smaller $D$ under
the line hypothesis.

\begin{proof}[Proof of Theorem~\ref{main}]
If $L$ is entire it has finite order by the quotient inequality
for the Nevanlinna characteristic. The functional equation and
Phragm\'en--Lindel\"of give polynomial growth on fixed strips.
Shifting \eqref{mellin} to $1/4$ gives $Z(v)\ll e^{-v/4}$ for
$v\ge0$. In particular $\int_T^\infty |Z(v)|^2\,dv\ll X^{-1/2}$,
which implies \eqref{target} by the truncation estimate below.

Suppose now that $L$ has a pole as above. Write $T=\log X$,
$D=\lceil S\rceil$, $U=\log H(X)$ and take
\[
 I=[T,T+U],\qquad
 J=[T+b\log D+A,T+U-A].
\]
For any fixed $A>0$ set $C_0=2A+b+1$. Since $D\le S+1$,
\[
 |J|=V+b+1-b\log(D/S)\ge V
\]
for large $X$. For $t\in J$ we have
\[
 t-u\notin I\quad\Longrightarrow\quad
 u>b\log D+A\quad\text{or}\quad u<-A .
\]
The integral of $|K_D|$ over these two tails is at most
$2e^{(c-A)D}/D$ by Lemma~\ref{kernel}. For $|u|\le3T$ we have
$|Z(t-u)|\le e^{C_2D}$ by \eqref{mellin} or Lemma~\ref{growth},
using $t\le3T$ for large $X$ and \eqref{mellin} at negative
arguments. The constant $C_2$ is independent of $A$. Fix
$A>c+C_2+2$, so the omitted contribution here is $o(1)$
uniformly on $J$. For $|u|>3T$, \eqref{mellin} gives
\[
 \int_{|u|>3T}|K_D(u)Z(t-u)|\,du
 \ll\frac{\exp(bD\log D+cD+9T-3DT)}{D-3/2}=o(1).
\]
Coefficient convergence gives $|Q_D(t)|\gg_\rho t^{r-1}$
uniformly on $J$ for large $X$. Integrating translates in
$L^2$ and using the triangle inequality gives Young's bound
\[
 \|K_D\|_1^2\int_I |Z(v)|^2\,dv
 \ge \int_J |K_D*(Z\mathbf{1}_I)|^2\,dt
 \gg X^{2\beta-1}T^{2r-2}V .
\]
Finally $\int_I|Z|^2=\int_X^Y |A(x)|^2\,dx/x^2$.
For $0<x\le Y$, absolute convergence at two gives
\[
 \sum_{n>N}|a(n)|e^{-n/x}
 \le e^{-N/(2Y)}\sum_{n\ge1}|a(n)|e^{-n/(2Y)}
 \ll Y^2e^{-N/(2Y)}.
\]
The full sum is $O(Y^2)$. Since
\[
 \int_X^Y e^{-(m+n)/x}\frac{dx}{x^2}
 =\frac{e^{-(m+n)/Y}-e^{-(m+n)/X}}{m+n},
\]
termwise integration yields
\[
 \int_I |Z(v)|^2\,dv
 = E(X)+O_\chi\big(Y^4e^{-N/(2Y)}/X\big).
\]
The error is $O_{\chi,A}(X^{-A})$ for every fixed $A>0$.
\end{proof}

\paragraph{The interval $[X,X^2]$.}
Take $S=T=\log X$ and $V=T-b\log T-C_0$. For large $X$,
\[
 1\le V\le T,\qquad V\sim T,\qquad
 H(X)=e^{C_0+V}T^b=X,\qquad Y=X^2 .
\]
For integer $X$ the cutoff $X^3$ gives truncation error
$O_\chi(X^7e^{-X/2})$. Thus Theorem~\ref{main} gives
\[
 L(s,\chi)\ \text{entire}
 \quad\Longleftrightarrow\quad E_\chi(X,X^2;X^3)=o(\log X)
\]
where the estimate need hold only along one unbounded sequence
of positive integers.
Indeed, a pole $\rho=\beta+i\gamma$ of order $r$ with
$\beta\ge1/2$ forces
\[
 E_\chi(X,X^2;X^3)\gg_{\rho,\chi}
 X^{2\beta-1}(\log X)^{2r-1}
\]
for every sufficiently large integer $X$.

For an arbitrary finite Galois extension $E/k$ let $K$ be its
normal closure over $\Q$ and put $G=\mathrm{Gal}(K/\Q)$,
$J=\mathrm{Gal}(K/k)$. Inflate a nontrivial irreducible
$\tau$ of $\mathrm{Gal}(E/k)$ to $J$. Then
\[
 L(s,\tau,E/k)=L(s,\Ind_J^G\tau,K/\Q),\qquad
 \langle\Ind_J^G\tau,1\rangle_G=\langle\tau,1\rangle_J=0.
\]
Thus \eqref{target} for all pairs over $\Q$ would prove full
Artin holomorphy.

\section{Reducing the exponent by rational induction}\label{rational}

The exponent $b$ in Theorem~\ref{main} is the degree of the
denominator in a Brauer expression. We minimize this degree
after allowing rational coefficients. Let $\mathcal M$ be the
rational cone generated by the characters $\Ind_H^G\lambda$
with $\lambda$ linear. Put
\[
 b_*(\chi)=\min\{D(1):D,\ D+\chi\in\mathcal M\}.
\]
Brauer induction gives feasibility, and a finite rational linear
program attains the minimum. If $b_*(\chi)=0$, then $D=0$ at
the minimum and some $k\chi$ is a sum of induced linear
characters. By reciprocity none of the inducing characters is
trivial. Thus $L(s,\chi)^k$ is entire by Hecke theory, and
meromorphy gives entireness of $L(s,\chi)$.

\begin{theorem}\label{fractional}
If $b_*(\chi)>0$, Theorem~\ref{main} holds with $b=b_*(\chi)$
and the original coefficients $a(n)$ of $L(s,\chi)$.
\end{theorem}

Clear denominators at a minimizing $D$. For some integer $k\ge1$,
\[
 P_0=k(D+\chi),\qquad B_0=kD,\qquad
 P_0-B_0=k\chi,\qquad B_0(1)=kb_*(\chi).
\]
Both $P_0$ and $B_0$ are sums of induced linear characters.
Thus $L^k=P/B$ as before, and $\ord_\rho B\ge kr$ at any pole
$\rho$ of $L$ of order $r$. We select enough zeros of $B$ to
cancel the poles of $L$ itself.

\begin{lemma}\label{thinning}
There is an entire function $C$ of order at most one such that
\[
 \ord_\alpha C\ge\lfloor(\ord_\alpha B)/k\rfloor
 \quad(\alpha\in\mathbb C).
\]
For every integer $D\ge2$, uniformly on $\Re s=1/2\pm D$,
\[
 \log|C(s)|=k^{-1}\log|B(s)|+O(\log^2(3+|s|)).
\]
\end{lemma}
\begin{proof}
List the zeros of $B$ with multiplicity, keeping equal zeros
consecutive. Order the strip zeros with $\Im\alpha\ge0$ and
those with $\Im\alpha<0$ separately by increasing $|\Im\alpha|$.
The other zeros lie at nonpositive integers or at $1$ by Hecke
theory. Order this third list by decreasing real part. Each unit
interval of the ordering parameter contains $O(\log(3+|\alpha|))$
zeros, by the disc count of Lemma~\ref{growth} and bounded
multiplicity of the trivial zeros. The count uses no line hypothesis.

Select every $k$-th entry on each list. A run of $l$ equal
zeros after $n$ entries contributes
$\lfloor(n+l)/k\rfloor-\lfloor n/k\rfloor\ge\lfloor l/k\rfloor$
selected zeros.

Let $\Delta$ denote the selected counting measure minus $1/k$
times the original one. Its partial sums on each list are bounded
by one. Set $z=s-2$ and $a=\alpha-2$. By Hadamard factorization
\[
 B(s)=B(2)e^{Az}\prod_{\alpha}(1-z/a)e^{z/a}.
\]
The ordered sum $J=\int a^{-1}\,d\Delta(\alpha)$ converges.
On either strip list,
\[
 \frac1{\alpha-2}-\frac1{i\Im\alpha-2}
 =O\big((1+|\alpha|)^{-2}\big).
\]
The error is absolutely summable by the count above.
Partial summation applies to the remaining terms on each ray
and to the real list. Define
\[
 C(s)=|B(2)|^{1/k}e^{(A/k-J)z}
 \prod_{\alpha\ {\rm selected}}(1-z/a)e^{z/a}.
\]
The counting bound gives order at most one for this product
of genus at most one. The exponential cancels the linear
contribution $\Re(zJ)$, leaving
\[
 \log|C(s)|-\frac1k\log|B(s)|
 =\int f_s(\alpha)\,d\Delta(\alpha),\qquad
 f_s(w)=\log\frac{|s-w|}{|2-w|}.
\]
Here and below the sums follow the indicated ordering.

For details put $R=4+|s|$. On the strip lists first replace $w$
by $i\Im w$. Along the joining horizontal segments,
\[
 |\nabla f_s(w)|\le
 \frac{|s-2|}{|s-w|\,|2-w|}
 \le \frac1{|s-w|}+\frac1{|2-w|}.
\]
For $|\Im w|>2R$ the first bound gives total error
$O(\sum_{j>2R}R\log(3+j)/j^2)=O(\log R)$.
For $|\Im w|\le2R$ the second bound contributes at most
\[
 O\left(\log R\sum_{|j|\le2R+1}
 \left(\frac1{1+|j-\Im s|}+\frac1{1+|j|}\right)\right)
 =O(\log^2 R),
\]
since the lines stay at distance at least one from the strip.
On either imaginary ray the same derivative estimates integrated
with respect to length give total variation $O(\log R)$.
On the real list use the variation on the integer lattice.
For $-2R\le j\le0$, consecutive differences of $\log|s-j|$
are $O((1+|j-\Re s|)^{-1})$ by the half-integer real part,
and those of $\log|2-j|$ are $O((1+|j|)^{-1})$.
Beyond $2R$ in absolute value integrate the first derivative bound.
The possible point at one contributes $O(\log R)$. Partial summation
against the bounded partial sums of $\Delta$ proves the lemma.
\end{proof}

\begin{proof}[Proof of Theorem~\ref{fractional}]
At a pole of $L$ of order $r$,
\[
 \ord_\rho(CL)=\ord_\rho C-r
 \ge\lfloor(\ord_\rho B)/k\rfloor-r\ge0.
\]
Hence $CL$ is entire, of finite order by Brauer induction and
the quotient inequality. On the lines of Lemma~\ref{thinning},
\[
 |C(s)|\le |B(s)|^{1/k}e^{O(\log^2(3+|s|))},\qquad
 |C(s)L(s)|\le |P(s)|^{1/k}e^{O(\log^2(3+|s|))}.
\]
On any fixed strip both functions are bounded by
$\exp(O(\log^2(3+|\Im s|)))$. Indeed on a larger strip bounded
by fixed lines of the lemma multiply by
$\exp(-A\log^2(R+s))$, taking $R$ large enough for
$\Re(R+s)>1$ and $A$ large enough for bounded boundary values.
Apply the strip principle for finite-order functions.

In Lemma~\ref{kernel} replace $(B,P,a)$ by
$(C,CL,\ord_\rho C)$. Then $\ord_\rho(CL)=a-r$ with the
new $a$. The bound on the right line acquires only a factor
$\exp(O(\log^2(3+D+|\tau|)))$ beyond the fixed polynomial.
On the left the gamma factors give the power
$B_0(1)D/k=b_*(\chi)D$ of $D+|\tau|$. On either line, for each
fixed $A>0$ there is an $A'$ with
\[
 A\log^2(3+D+|\tau|)
 \le A'\log^2(3+D)+\tfrac12c_1\sqrt{|\tau|}.
\]
Thus \eqref{window} absorbs the dependence on $\tau$, and
the remaining factor is $e^{O(D)}$. Both the moving and the
fixed line estimates hold with $b=B_0(1)/k$. The localization
in Section~\ref{shortlocalization} now applies to $L$ itself.
\end{proof}

\subsection*{The interval constant and a shorter interval on the line}

We first extend the unconditional estimate of
Section~\ref{rational} to any fixed positive multiple of its
interval ratio. We then shorten the interval by controlling the
rightmost poles or the local density of zeros.

\begin{proposition}\label{meanconstants}
In Theorems~\ref{main} and~\ref{fractional}, retain $T=\log X$,
$1\le V\le T$, $Y=XH$ and $N=\lceil Y(\log Y)^2\rceil$.
The equivalence with \eqref{target} and the pole lower bound hold
with the following choices of $H$.
\begin{enumerate}
\item Unconditionally one may take $H=c e^V T^b$ for
\emph{every} fixed $c>0$, with implied constants allowed to depend
on $c$. For a pole $\rho$ of order $r$ with $\beta=\Re\rho>1/2$,
one has in fact
\[
 E(X)\gg_{\rho,\chi,c} Y^{2\beta-1}T^{2r-2}.
\]
\item If $L$ is entire or the real parts of its poles have a
maximum, one may take $H=e^{C_0+V}((\log T)\log\log T)^b$
with $C_0$ sufficiently large.
\item If all strip zeros of $\zeta_K$ lie on the line, one may take
\[
 H=e^{C_0+V}\left(\frac{(\log T)\log\log T}{\log\log\log T}\right)^b
\]
with $C_0$ sufficiently large.
\end{enumerate}
\end{proposition}

\begin{proof}
The entire case and the estimate for truncating the coefficient
sum are unchanged since $\log Y\le3T$ for large $T$.
Suppose $L$ has poles and set
\[
 \eta=\sup\{\Re\rho:L\text{ has a pole at }\rho\},
 \qquad 1/2\le\eta\le1.
\]
We first claim, without any condition on denominator zeros, that
\begin{equation}\label{meanrelative}
 |Z(v)|\le
 \exp\big((\eta-1/2)v+C\log(3+v)\log\log(10+v)\big)
 \qquad(v\ge0).
\end{equation}
For this growth estimate use the original Brauer expression
$L=P/B$, even when the localization kernel is formed from $C$
as in Theorem~\ref{fractional}. Factor $P$ and $B$ as in
Lemma~\ref{growth} with the same centre $2+it$ and the same radii.
Cancel common factors before restoring the others. For
$\eta+u\le\sigma\le2$, $0<u\le1/4$, the remaining factors at
$s=\sigma+it$ satisfy
\[
 \left|\frac{s-\alpha}{6}\right|\le1
 \quad\text{in the numerator},\qquad
 \left|\frac6{s-\alpha}\right|\le\frac6u
 \quad\text{in the denominator},
\]
since every surviving denominator zero has $\Re\alpha\le\eta$.
Thus
\[
 \log^+|L(\sigma+it)|\ll\log(3+|t|)\log(2/u).
\]
Move \eqref{mellin} to $\eta+u$, $u=(4+v)^{-1}$, and apply
Stirling as in Lemma~\ref{growth}. This proves \eqref{meanrelative}.

\emph{Arbitrary positive multiples.}
Write $c_1$ for the constant in the two tail bounds of
Lemma~\ref{kernel}. Choose $A>c_1+10$ and then
$0<\varepsilon<1/2$ so small that
\[
 b\log(2\varepsilon)+2A\le\log c .
\]
Put $D=\lceil\varepsilon T\rceil$, $U=\log H$ and
\[
 I=[T,T+U],\qquad
 J=[T+b\log D+A,T+U-A].
\]
For large $T$ we have $D\le2\varepsilon T$, whence
\[
 |J|=V+\log c-b\log(D/T)-2A\ge V .
\]
Given a target pole $\rho$, take $\rho'=\rho$ if $\beta=\eta$.
Otherwise the definition of $\eta$ gives a fixed pole $\rho'$
with $\Re\rho'>\max(\beta,\eta-\varepsilon)$. Write
$\beta'=\Re\rho'$, $r'=-\ord_{\rho'}L$ and use the kernel for
$\rho'$.

For $t\in J$, bound the discarded convolution relative to
$e^{(\beta'-1/2)t}$. On $|u|\le3T$, \eqref{meanrelative} gives
\[
 e^{-(\beta'-1/2)t}|Z(t-u)|
 \le \exp\big((\eta-\beta')t-(\eta-1/2)u+
 O(\log T\log\log T)\big).
\]
For $t-u<0$ the same bound follows from \eqref{mellin}.
Now $(\eta-\beta')t\le3\varepsilon T$. In the two omitted tails,
\[
 e^{-(\eta-1/2)u}\le
 \begin{cases}
  1,&u>b\log D+A,\\
  e^{|u|/2},&u<-A .
 \end{cases}
\]
Integration against the kernel bounds gives at most
\[
 \frac{2}{D-1/2}
 \exp\big(c_1D+3\varepsilon T-(D-1/2)A+
 O(\log T\log\log T)\big)=o(1).
\]
The part $|u|>3T$ is $o(1)$ even absolutely, by
\eqref{mellin} and $D\asymp T$.
Consequently on $J$,
\[
 |K_D*(Z\mathbf{1}_I)(t)|\gg_{\rho'}e^{(\beta'-1/2)t}t^{r'-1}
 \gg_{\rho,\chi,c}e^{(\beta-1/2)t}t^{r-1}.
\]
Indeed either $\rho'=\rho$ or
$e^{(\beta'-\beta)t}t^{r'-r}\to\infty$.
Young's inequality on $J$ gives the lower bound of
Theorem~\ref{main}. For $\beta>1/2$ restrict the integral to
the last unit interval of $J$, where $e^t\asymp Y$ and
$t\asymp T$. This gives $E(X)\gg_{\rho,\chi,c}Y^{2\beta-1}T^{2r-2}$.

\emph{An attained maximum.}
Take $\rho'=\rho$ if $\beta=\eta$ and otherwise choose a
pole attaining $\beta'=\eta$. The term $(\eta-\beta')t$
vanishes. With $D=\lceil(\log T)\log\log T\rceil$ the
exponent in the relative estimate is
$-(\eta-1/2)u+O(D)$. Choose $A$ large enough to
absorb this $O(D)$ and $c_1D$, then take $C_0=2A+b+1$.
The preceding integration applies with $|J|\ge V$.
For $|u|>3T$ the factor $e^{-D|u|}$ still dominates
$e^{bD\log D+c_1D+3(t+|u|)/2}$ after integration.

\emph{A local count under the line hypothesis.}
Write $L_t=\log\log(100+|t|)$. Counting zeros of $\zeta_K$ with
multiplicity, we claim
\begin{equation}\label{meancount}
 \#\{\gamma:|\gamma-t|\le1/L_t\}
 \ll_K \frac{\log(3+|t|)}{L_t}.
\end{equation}
Take a nonnegative even $f\in C_c^\infty(-1/4,1/4)$ of
integral one and set
\[
 h(y)=\left(\int_\R f(x)e^{ixy}\,dx\right)^2
     =\int_\R(f*f)(x)e^{ixy}\,dx .
\]
For real $y$ we have $h(y)\ge0$, and for $|y|\le1$ we have
$h(y)\ge\cos^2(1/4)$. Integrate the logarithmic derivative
of the completed Dedekind zeta function against
$h(-iL_t(s-1/2-it))$ on the lines $\Re s=2,-1$.
For fixed $t$ the multiplier decreases faster than every power on
this strip. The disc count permits heights in successive unit
intervals at distance $\gg1/\log(3+|y|)$ from all zero ordinates.
At those heights $y$ the completed logarithmic derivative is
$O(\log^2(3+|y|))$ by local partial fractions on
$1/2\le\Re s\le2$ and reflection on $-1\le\Re s\le1/2$.
Hence the horizontal integrals tend to zero.
By the residue theorem and the line hypothesis the zeros
contribute $\sum_\gamma h(L_t(\gamma-t))$. The poles at $0,1$
contribute $O(e^{L_t/4})$ since
$\operatorname{supp}(f*f)\subseteq[-1/2,1/2]$.

Reflect the left line by the functional equation.
For the conductor and gamma integrals move to $\Re s=1/2$,
where Stirling and rapid decay bound their sum by
\[
 \ll_K\int_\R
 |h(L_t(v-t))|\log(3+|v|)\,dv
 \ll_K\frac{\log(3+|t|)}{L_t}
\]
with the same bound for $-t$. On $\Re s=2$ expand the
finite-place logarithmic derivative absolutely. Its coefficient
at $n$ has modulus at most $[K:\Q]\Lambda(n)$. Fourier inversion
gives
\[
 \frac{1}{2\pi i}\int_{(2)} n^{-s}h(-iL_t(s-1/2-it))\,ds
 =\frac{n^{-1/2-it}}{L_t}(f*f)\left(\frac{\log n}{L_t}\right).
\]
The two prime sums together are therefore
\[
 \ll_K\frac1{L_t}\sum_{n\le e^{L_t/2}}\frac{\log n}{\sqrt n}
 \ll_K e^{L_t/4}.
\]
Since $e^{L_t/4}=(\log(100+|t|))^{1/4}$, the gamma bound
dominates the pole and prime bounds. Positivity of $h$ now
gives \eqref{meancount}.

At a strip zero of multiplicity $m$ of $\zeta_K$, the order
character has absolute value at most $m$ on $G$, by restriction
to each cyclic subgroup. Pairing on a subgroup with a linear
character shows that the order of each Hecke factor is at most
$m$. Thus in the disc proof for $\sigma\ge1/2+u$,
$\sigma\le2$, the denominator zeros with ordinate within $1/L_t$
of $t$ contribute $O(\log(3+|t|)\log(6/u)/L_t)$ in the logarithm.
For the other strip zeros use distance at least $1/L_t$, and for
trivial zeros use distance at least $1/2$. After cancellation at one,
\[
 \log^+|L(\sigma+it)|\ll
 \log(3+|t|)\left(\frac{\log(6/u)}{L_t}+\log(6L_t)\right).
\]
Set $R=\log(8+2v)$ and $u=(4+v)^{-1}$.
For $|t|\le R^2$ this is $O(R\log R/\log\log R)$ since
$\log(3+|t|)/L_t$ is eventually increasing in $|t|$.
For $|t|>R^2$ the earlier bound $O(R\log(3+|t|))$ for the
logarithm is absorbed by gamma decay for large $R$.
Moving \eqref{mellin} to $1/2+u$ gives
\[
 \log^+|Z(v)|\ll R\log R/\log\log R\qquad(v\to\infty).
\]
In the localization proof the resulting bound on
$|Z(t-u)|$ for $|u|\le3T$ is $e^{O(D)}$ with
$D=\lceil(\log T)\log\log T/\log\log\log T\rceil$.
Taking $A$ sufficiently large and $C_0=2A+b+1$ again gives
$|J|\ge V$ and the required conclusion.
\end{proof}

\subsection*{Rational and integral bounds in the small group catalogue}
\label{cataloguecone}

For the use of induced linear characters and dual cones see
Booker \cite[\S2, Definition~2.1]{Booker}. Here the two objectives
are the order bound and the degree of the denominator.

The following finite calculation uses the rational cone $\mathcal M$
of Section~\ref{rational}. Among all irreducible characters of groups
of order at most $383$ the largest recorded $b_*$ is $122/3$,
attained in degree eight for $\mathrm{SmallGroup}(360,118)$.
Through order $2000$ the corresponding maximum is $566/5$, attained
in degree twelve for $\mathrm{SmallGroup}(1092,25)$, with the
following twenty orders excluded from the calculation.
\[
\begin{gathered}
384,576,640,768,864,896,960,1152,1280,1296,\\
1344,1408,1440,1536,1600,1664,1728,1792,1920,1944.
\end{gathered}
\]
The calculation includes nonsolvable groups. These maxima concern
only rational induction denominators.

\emph{Reduction.}
The retained orders are closed under taking divisors.
For a normal subgroup $N$ and a linear character $\lambda$ of
$H\le G$, taking $N$-invariants gives
\[
 (\Ind_H^G\lambda)^N=
 \begin{cases}
  \Ind_{HN/N}^{G/N}\lambda_0,&\lambda|_{H\cap N}=1,\\
  0,&\text{otherwise},
 \end{cases}
\]
where $\lambda_0(hN)=\lambda(h)$ in the first case.
Taking $N=\ker\chi$ and using inflation in the other direction
shows that $b_*$ is unchanged on passing to the faithful image.

A faithful irreducible has cyclic center $Z$ by Schur's lemma.
For its central character $\omega$, reciprocity gives
\[
 \operatorname{pr}_{\omega}(\Ind_H^G\lambda)
 =\begin{cases}
 \Ind_{HZ}^G(\lambda\omega),&\lambda|_{H\cap Z}=\omega|_{H\cap Z},\\
 0,&\text{otherwise},
 \end{cases}
\]
where $(\lambda\omega)(hz)=\lambda(h)\omega(z)$ in the compatible
case. Projection preserves the cone and does
not increase degree, so we may optimize in this block alone.

Form the full multiplicity vectors in irreducible coordinates.
Use all linear characters and induce recursively from
representatives of the maximal subgroups up to conjugacy.
Induction in stages proves completeness. Supersolvable groups,
including groups of prime power order, give the whole orthant
by monomiality \cite[Corollary~6.14 and Theorem~6.22]{Isaacs}.
Divide the full nonzero vectors by their gcd and discard duplicates.
Project to the chosen central block, removing zeros and exact
duplicates. Denote this matrix by $M$ and the column of degrees
by $d$. Positive proportionality among projected vectors does not
affect either optimization.
If a vector generates the ray of the target $e_i$, then
$b_*=0$. Otherwise compute
\[
 s_i=\min_{Mx\ge0,\ x_i=-1}d^t x,\qquad
 b_*(\chi_i)=\min_{a,b\ge0,\ M^t(a-b)=e_i}(Md)^t b .
\]
To certify the two minima, find feasible vectors $x,a,b$ and
dual vectors $y,z$ satisfying
\[
 y\ge0,\qquad M^t y=d+s_i e_i,\qquad
 -Md\le Mz\le0,\qquad z_i=b_*(\chi_i).
\]
Then
\[
 d^t x-s_i=y^tMx\ge0,\qquad
 (Md)^t b-z_i=b^t(Md+Mz)-a^tMz\ge0 .
\]
In each case require primal feasibility and equality of values.

\emph{Integral orders.}
At a strip point let $x$ be the vector of Artin orders in the block.
Then $Mx\ge0$ by Hecke holomorphy and
$d^t x=\ord L(s,\Ind_Z^G\omega)$. For $x_i=-r<0$ this order
is at least $rs_i$. All recorded targets with $s_i<2$ have
$d=n\mathbf{1}$ in $m$ coordinates and precisely the vectors
$\mathbf{1}^t$ and $R_j^t$, where $R_j=q\mathbf{1}-e_j$ and
$mq=n+1$. Their parameters are
\[
\begin{array}{c|c|c|r|c|c}
 n&m&q&\text{targets}&s_i&b_*(\chi_i)\\\hline
 4&5&1&145&4/3&12\\
 5&3&2&156&5/3&15\\
 9&5&2&10&9/7&63
\end{array}
\]
Put $h=\sum_j x_j$. Since $x_i=-r$ and $mq=n+1$,
\[
 Mx\ge0\ \Longrightarrow\
 h\ge0,\quad x_j\le qh,\quad
 h+r=\sum_{j\ne i}x_j\le(m-1)qh,
\]
so $r\le(n-q)h$. Conversely, for such $h$ take $x_j=qh$
for $j\ne i$ and subtract $(n-q)h-r$ from one of these
coordinates. This gives the required sum and proves the minima
under the stated constraints,
\[
 \min_{\substack{x\in\Q^m\\Mx\ge0,\ x_i=-r}} d^t x=\frac{nr}{n-q},\qquad
 \min_{\substack{x\in\mathbb Z^m\\Mx\ge0,\ x_i=-r}} d^t x
 =n\left\lceil\frac{r}{n-q}\right\rceil .
\]
The $R_j$ form a basis since
$\sum_j R_j=n\mathbf{1}$ and
$e_i=(q/n)\sum_j R_j-R_i$. The inequality for $\mathbf{1}^t$ is therefore
redundant. Each $R_j$ has degree $n^2$, and the sole negative
coefficient in the expansion of $e_i$ gives
$b_*=n^2(1-q/n)=n(n-q)$. These optima concern feasibility of
the inequalities alone.

\emph{Verification.}
We use GAP to enumerate the groups of each non-prime-power
order through $2000$, omitting orders above $128$ with more
than $3000$ groups in the catalogue. For each retained group,
compute the induction matrices recursively over the maximal
subgroups and separate the irreducibles by central character.
For each required character we check the rational inequalities
for $s_i$. For $b_*$ we use SciPy to find candidate solutions
of the linear programs and then verify the two rational identities
exactly. The recorded data comprise $818$ contributing groups,
$5871$ blocks, $349$ distinct stored ordered pairs $(M,d)$ and
$22639$ target characters.
Dividing the projected vectors again by their gcd, removing
duplicates and sorting the vectors reduces the count of distinct
pairs to $327$.

\section{When a fixed ratio suffices}\label{fixedartin}

In the criterion of Section~\ref{coeffstart} fix $Y/X=H>1$.
To isolate one pole we seek a test supported in an interval
of length $\log H$ whose transform cancels every competing pole
in a right half-plane, with multiplicity. A summability condition
on the poles allows us to construct such a test and shift the
contour without estimating the individual residues.

\begin{theorem}\label{fixedpole}
Fix $H>1$ and use $Y=HX$, $N=\lceil Y(\log Y)^2\rceil$ in
\eqref{target}. Suppose $L$ has a pole $\rho=\beta+i\gamma$
of order $r$, $\beta\ge1/2$. If for some $0<\alpha<\beta$
\begin{equation}\label{sparse}
 \sum_{\substack{w\text{ pole of } L\\ \Re w>\alpha}}
 \frac{-\ord_w L}{1+|\Im w|}<\infty ,
\end{equation}
then for all sufficiently large $X$,
\[
 E(X)\gg_{H,\rho,L} X^{2\beta-1}(\log X)^{2r-2}.
\]
In particular this conclusion holds unconditionally if a Brauer
expression for a positive power of $L$ has denominator factors
of individual degrees at most $d$ and
$\beta>\max(1/2,1-1/d)$. Here the factors are finite-order Hecke
functions and a degree is the degree of the corresponding field
over $\Q$.
\end{theorem}
\begin{proof}[Proof under \eqref{sparse}]
Let $l=\log H$. We construct $q\in C_c^\infty(0,l)$ with
\[
 Q(s)=\int q(u)e^{(s-1/2)u}\,du,\qquad Q(\rho)\ne0,
\]
such that $Q$ cancels all other poles in $\Re s>\alpha$.
Choose a height cutoff greater than $|\gamma|$. For each
competing pole $w$ above this cutoff in absolute height take
$-\ord_w L$ copies of the probability measure
\[
 \frac{\delta_0+e^{-(\Re w-1/2)h_w}\delta_{h_w}}
 {1+e^{-(\Re w-1/2)h_w}},\qquad h_w=\pi/|\Im w|.
\]
At $w$ the numerator of its transform is
$1+e^{i h_w\Im w}=0$. At $\rho$ the transform is
$1+O_\rho(h_w)$ and cannot vanish since $|\gamma|h_w<\pi$.
By \eqref{sparse} we may raise the cutoff until
$\sum_w(-\ord_w L)h_w<l/3$ over these poles.
The convolution is the law of an absolutely convergent sum
of independent variables, supported in $[0,l/3]$. Its transform
at $\rho$ is a convergent product with nonzero value.

Convolve with a nonnegative smooth bump of integral one supported
in $(0,l/3)$, sufficiently close to zero that its transform at
$\rho$ is nonzero. For each remaining unwanted pole $w$ apply
$-d/du+1/2-w$ exactly $-\ord_w L$ times. Integration by parts
shows that each application multiplies the transform by $s-w$
and preserves the support bound.

Fix $\alpha<\sigma_1<\beta$. Mellin inversion and a shift give
\[
 \int q(u)Z(T+u)\,du
 =\operatorname*{Res}_{s=\rho}
 \big(\Gamma(s)L(s)Q(s)e^{(s-1/2)T}\big)
 +O_q(e^{(\sigma_1-1/2)T}).
\]
For the shift, $LQ$ has only the selected pole to the right of
$\alpha$. In any closed substrip there with real parts at most
two and at large height $|t|$, it is
$\exp(O(\log^2(3+|t|)))$ in modulus or smaller.
Indeed take a small circle about the point, its radius in
$[a,2a]$ for fixed small $a>0$ keeping the disc to the right
of $\alpha$. By the disc count of Lemma~\ref{growth}, choose
the radius so the circumference stays at distance
$\gg_a1/\log(3+|t|)$ from all denominator zeros.

The same disc factorization (with a slightly larger inspection
radius if needed) bounds each reciprocal there by
$\exp(O(\log(3+|t|)\log\log(10+|t|)))$.
No line hypothesis is needed for this estimate away from zeros.
Use polynomial growth for the numerator and the maximum
principle for $LQ$. Stirling now justifies the shift.
Since $\Gamma(\rho)Q(\rho)\ne0$, the residue equals
$e^{(\rho-1/2)T}$ times a polynomial of degree $r-1$ in $T$.
At $T=\log X$ Cauchy--Schwarz gives
\[
 \|q\|_2^2\int_T^{T+l}|Z(v)|^2\,dv
 \ge\left|\int q(u)Z(T+u)\,du\right|^2
 \gg X^{2\beta-1}T^{2r-2}.
\]
The truncation estimate in the proof of Theorem~\ref{main}
gives the same lower bound for $E(X)$.
\end{proof}

\begin{lemma}\label{density}
For a finite-order Hecke function $D$ of field degree $d$ and
$\alpha>\max(1/2,1-1/d)$, the analogue of \eqref{sparse} for
zeros is
\[
 \sum_{\substack{D(w)=0\\\Re w\ge\alpha}}
 \frac{\ord_w D}{1+|\Im w|}<\infty .
\]
\end{lemma}
\begin{proof}
It suffices to treat primitive functions, since deleted Euler
factors have zeros only on the imaginary axis. Suppose $\alpha<1$
and choose $\max(1/2,1-1/d)<\sigma_*<\alpha$. First we show
\begin{equation}\label{fixedsecond}
 \int_R^{2R}|D(\sigma_*+it)|^2\,dt\ll_\varepsilon R^{1+\varepsilon}.
\end{equation}
The same proof works at negative heights. Write
$\Lambda_D(s)=G(s)D(s)$ including the conductor.
For $s=\sigma_*+it$ and $a$ sufficiently large put
\[
 I_D(s)=\frac1{2\pi i}\int_{(a)}
 \Lambda_D(s+w)e^{w^2}\frac{dw}{w}.
\]
Write $\widetilde D$ for the dual and $\epsilon_D$ for the root
number. Moving to $-a$, reflecting and changing $w$ to $-w$ give
\[
 D(s)=\frac{I_D(s)+\epsilon_D I_{\widetilde D}(1-s)}{G(s)}
      +O(e^{-R^2/2}).
\]
The error comes from possible poles at $s+w=0,1$ by Stirling.
Truncate both Dirichlet series at $R^{d/2+\eta}$ for arbitrarily
small $\eta>0$. Indeed for fixed $a>0$, $w=a+iy$, Stirling gives
\[
 |e^{w^2}G(s+w)/G(s)|\ll_a R^{da/2}e^{-y^2/2},
\quad
 |e^{w^2}G(1-s+w)/G(s)|\ll_a
 R^{d(1/2-\sigma_*+a/2)} e^{-y^2/2}.
\]
The dual has the same gamma factors. The bounds follow first
for $|y|\le R/2$, and elsewhere the Gaussian absorbs exponential
and polynomial losses. Since both coefficient lists are
$O_\epsilon(n^\epsilon)$, taking $a$ large enough in terms of
$\eta$ makes both tails $O(R^{-2})$.

For the two finite sums move to $a=\eta$. On a dyadic block
$m,n\asymp M$ with $m\ne n$,
\[
 \left|\int_R^{2R}(m/n)^{it}\,dt\right|
 \le\frac{2}{|\log(m/n)|}\ll\frac M{|m-n|}.
\]
Thus $2|u_m u_n|\le |u_m|^2+|u_n|^2$ bounds the squared
$L^2[R,2R]$ norm of $\sum_{n\asymp M}u_n n^{-it}$ by
$(R+O(M\log(2M)))\sum_{n\asymp M}|u_n|^2$.
By the integral triangle inequality the contributions to the
squared norms of the two integrals, respectively, are at most
\[
 R^{O_d(\eta)}(R+M)M^{1-2\sigma_*},\qquad
 R^{O_d(\eta)+d(1-2\sigma_*)}(R+M)M^{2\sigma_*-1}.
\]
For $M\le R^{d/2+\eta}$ both are
$\ll R^{O_d(\eta)}(R+R^{d(1-\sigma_*)})$.
Since $d(1-\sigma_*)<1$, summing the dyadic norms and taking
$\eta$ sufficiently small proves \eqref{fixedsecond}.

Choose $0<\delta<1/4$ with $\sigma_*+2\delta<\alpha$.
Write $a_n,b_n$ for the coefficients of $D,1/D$, both
$O_\varepsilon(n^\varepsilon)$. Put $Y=R^{1/2}$,
$M(s)=\sum_{n\le R^\nu}b_n n^{-s}$ with $0<\nu<\delta/2$.
Uniformly for $\sigma_*+\delta\le\sigma\le1+\delta/2$,
Mellin inversion of the exponential and a shift to
$\Re w=\sigma_*-\sigma$ give
\[
 \int_R^{2R}\left|D(s)-\sum_{n\le R^{2/3}}
 a_n n^{-s}e^{-n/Y}\right|^2dt
 \ll_\varepsilon R^{1+\varepsilon}Y^{-2\delta},
 \qquad s=\sigma+it .
\]
Use \eqref{fixedsecond} under the gamma integral for
$|\Im w|\le R/2$ and polynomial growth beyond. The possible
pole at $s+w=1$ contributes exponentially little.
The shift crosses no negative integer. Throughout this strip,
\[
 |M(s)|\ll\sum_{n\le R^\nu}n^{-\sigma_*-\delta/2}
 \ll R^{\nu/2},
\]
so multiplication by $M$ contributes $O(R^\nu)$ in the
squared error.
Subtract one from the product of the two polynomials and
write the result as $\sum_{n\le R^{2/3+\nu}}c_n n^{-s}$.
We have $c_n\ll_\varepsilon n^\varepsilon$, and Dirichlet
inversion gives the sharper bound
\[
 c_n=\sum_{jk=n}a_j b_k(e^{-j/Y}-1)
 \ll_\varepsilon n^\varepsilon R^\nu/Y
 \qquad(n\le R^\nu).
\]
Applying the polynomial mean estimate separately below and
above $R^\nu$ gives
\[
 \int_R^{2R}|D(s)M(s)-1|^2dt
 \ll_\varepsilon R^{1+\varepsilon}
 (R^{\nu-\delta}+R^{2\nu-1}+R^{-2\delta\nu})
 \ll R^{1-c}
\]
for some $c>0$. At every zero $\rho$ with $\Re\rho\ge\alpha$
and $R\le\Im\rho\le2R$, the mean value inequality gives
\[
 \int_{|s-\rho|<\delta/4}|D(s)M(s)-1|^2\,d\sigma\,dt
 \ge \pi\delta^2/16 .
\]
The discs overlap at most $O(\log R)$ times, counting
multiplicities, by the local disc count. Integrating in $\sigma$
and enlarging the height range by fixed factors gives
$O(R^{1-c}\log R)$ such zeros, and likewise at negative heights.
The resulting dyadic contributions $O(R^{-c}\log R)$ are summable.
\end{proof}

For the final assertion of Theorem~\ref{fixedpole}, write
$L^k=P/B$ with $k\ge1$ as in the hypothesis and choose
$\max(1/2,1-1/d)<\alpha<\beta$. At each strip pole $w$,
\[
 k(-\ord_w L)=\ord_w B-\ord_w P\le\ord_w B.
\]
Lemma~\ref{density} applied to each denominator factor gives
\eqref{sparse}. For example, the four-dimensional $A_5$ character
below has denominator $\zeta_{\Q}$, so every pole to the right of
the line is detected for every fixed $H>1$. This argument gives
no summability at the critical line itself.

\section{A finite version of the radial sign test}

Whereas Section~\ref{fixedartin} tests the coefficients of $L$,
we now use a finite sum over prime powers to recover the residue
of $-L'/L$ at a prescribed point.

Assume the line hypothesis for $\zeta_K$. Write
\[
 \rho_\gamma=\tfrac12+i\gamma,\qquad
 n_\gamma=\ord_{\rho_\gamma}L,\qquad
 c(p,j)=\mathrm{tr}(\mathrm{Frob}_p^j\mid V_\chi^{I_p}).
\]
Factoring $L(s)=(s-\rho_\gamma)^{n_\gamma}u(s)$ with $u$
a holomorphic unit gives the radial limit
\[
 -\epsilon\frac{L'}{L}(\rho_\gamma+\epsilon)
 =-n_\gamma-\epsilon\frac{u'}u(\rho_\gamma+\epsilon)
 \longrightarrow -n_\gamma\qquad(\epsilon\downarrow0).
\]
We make the averaging suggested after \cite[eq.~(25), p.~15]{forty}
precise, with an error uniform in the translation.

Choose $w\in C_c^\infty(0,1)$ nonnegative of integral one.
\begin{proposition}\label{prime}
For fixed $\gamma\in\R$, $T\ge1$, $R\ge1$ and any $A>0$,
\[
 S_\gamma(T,R):=\frac1R\sum_{p,j\ge1}
 \frac{c(p,j)\log p}{p^{j\rho_\gamma}}
 w\left(\frac{j\log p-T}{R}\right)
 =-n_\gamma+O_{A,\chi,\gamma,w}(R^{-A}+e^{-T/4}).
\]
Consequently, to prove entireness of $L$ it suffices, for each
multiple zero $\rho_\gamma$ of $\zeta_K$, to find a sequence
$T,R\to\infty$ with $\liminf\Re S_\gamma(T,R)<1$.
One may prescribe $R=\log\log T$ for large $T$.
\end{proposition}
\begin{proof}
Put $F(z)=\int_0^1w(v)e^{zv}\,dv$. Mellin inversion gives
\[
 S_\gamma(T,R)=\frac1{2\pi i}\int_{(2)}
 -\frac{L'}L(s)e^{(s-\rho_\gamma)T}F(R(s-\rho_\gamma))\,ds .
\]
We shift to $\Re s=1/4$. For each $D_0$ in Lemma~\ref{growth}
apply the interior gradient estimate to the harmonic remainder
after removing the zeros in the disc. This gives
\[
 \frac{D_0'}{D_0}(s)=
 \sum_{|\alpha-(2+it)|\le3}\frac1{s-\alpha}
 +O(\log(3+|t|)),\qquad s=\sigma+it,\quad 1/4\le\sigma\le2.
\]
Choose heights in successive unit intervals at distance
$\gg1/\log(3+|t|)$ from all nearby factor ordinates by the same
zero count. Horizontal integrals vanish by integration by parts in
$F$ for fixed $T,R$. On the new line the logarithmic derivative is
$O(\log(3+|t|))$ and $F(R(s-\rho_\gamma))\ll_w
(1+|t-\gamma|)^{-2}$ uniformly by two integrations by parts.
The residues give
\[
 -\sum_{\lambda}n_\lambda e^{i(\lambda-\gamma)T}
 F(iR(\lambda-\gamma)).
\]
The term at $\gamma$ equals $-n_\gamma$ since $F(0)=1$.
For $B>\max(A,2)$ the remaining terms have absolute sum
\[
 \ll_{B,w} R^{-B}\sum_{\lambda\ne\gamma}
 |n_\lambda|\,|\lambda-\gamma|^{-B}
 \ll_{B,w,\chi,\gamma} R^{-B}
\]
by discreteness near $\gamma$ and the local count at infinity.
In particular $\liminf\Re S_\gamma(T,R)<1$ is equivalent to
$n_\gamma\ge0$, since $n_\gamma$ is integral.

To see why only multiple zeros require testing, let $h$ be the
order of $\zeta_K$ at a strip point. Cyclic restriction gives
$|\Theta(g)|\le h$ for the Heilbronn character
$\Theta=\sum_\psi(\ord L(s,\psi))\psi$. Thus
\[
 \sum_\psi(\ord L(s,\psi))^2
 =|G|^{-1}\sum_g|\Theta(g)|^2\le h^2,\qquad \Theta(1)=h .
\]
For $h=0$ all orders vanish. For $h=1$ exactly one order
is nonzero and the degree forces it to be $+1$.
\end{proof}

\paragraph{The contribution of prime squares.}
Write $S^{(1)}_\gamma$ for the terms with $j=1$ and put
$\nu_\chi=|G|^{-1}\sum_{g\in G}\chi(g^2)$. We claim that
\[
 \lim_{T,R\to\infty}S^{(1)}_\gamma(T,R)
 =-n_\gamma-\tfrac12\mathbf1_{\gamma=0}\nu_\chi .
\]
The terms with $j\ge3$ contribute
$O_{\chi,w}(R^{-1}\sum_p(\log p)p^{-3/2})$.
By Chebotarev \cite[Theorem~1.3]{LO},
\[
 \sum_{p\le x}c(p,2)\log p=\nu_\chi x+r(x),\qquad r(x)=o(x).
\]
For $\varphi(x)=R^{-1}x^{-1-2i\gamma}w((2\log x-T)/R)$,
partial summation gives
\[
 \left|\int_0^\infty\varphi(x)\,dr(x)\right|
 \le \sup_{x\ge e^{T/2}}\frac{|r(x)|}{x}
 \left(\tfrac12|1+2i\gamma|\,\|w\|_1+R^{-1}\|w'\|_1\right)
 =o(1).
\]
The parenthesis bounds $\int_0^\infty x|\varphi'(x)|\,dx$.
Substitution of $v=(2\log x-T)/R$ now yields
\[
 \nu_\chi\int_0^\infty\varphi(x)\,dx
 =\tfrac12\nu_\chi e^{-i\gamma T} F(-i\gamma R)
 \longrightarrow \tfrac12\mathbf1_{\gamma=0}\nu_\chi ,
\]
since $F(0)=1$ and integration by parts gives $F(iu)=O_w(|u|^{-1})$
for $u\ne0$. Subtract this contribution in Proposition~\ref{prime}.

\section{One matrix test for all ordinates}\label{matrixsec}

Matrices of translates of the prime sum in Proposition~\ref{prime}
detect negative orders without selecting an ordinate or a recurrence
time. We give two least-eigenvalue tests. The first uses a single
interval and the regular representation, the second two intervals
and only the given character. Assume for both tests that all strip
zeros of $\zeta_K$ lie on the critical line.
Let $R_G$ be the regular representation, so $L(s,R_G)=\zeta_K(s)$.
For $\psi=\chi,R_G$ put
\[
 n_\psi(\lambda)=\ord_{1/2+i\lambda}L(s,\psi),\qquad
 h_\lambda=n_{R_G}(\lambda),\qquad
 d_\psi=\langle\psi,1\rangle .
\]
In particular $|n_\chi(\lambda)|\le h_\lambda$ by cyclic
restriction. To retain every frequency take
\[
 f(x)=e^{-x}\mathbf{1}_{[0,1/2]}(x),\quad
 w(x)=\int_\R f(y)f(y+x)\,dy,\quad
 W(z)=\int_{-1}^1 w(x)e^{zx}\,dx .
\]
The autocorrelation gives
\[
 \phi(\lambda)=W(i\lambda)
 =\left|\int_0^{1/2}e^{(-1+i\lambda)x}\,dx\right|^2
 =\frac{1+e^{-1}-2e^{-1/2}\cos(\lambda/2)}{1+\lambda^2}>0.
\]
Use the same Euler coefficients $c_\psi(p,j)$ as in
Proposition~\ref{prime}, including the inertia invariants. Define
the finite sum
\begin{equation}\label{arithmatrix}
 F_\psi(t)=d_\psi e^{t/2} W(1/2)-
 \sum_{p,j\ge1} c_\psi(p,j)\frac{\log p}{p^{j/2}}
 w(j\log p-t).
\end{equation}
For $m\to\infty$, take a mesh $u=u_m>0$ with
$u\to0$, $mu\to\infty$, and any centers $T=T_m$ with
$T-mu\to\infty$. Set
\[
 A_\psi(t)=\frac1m\big[F_\psi(t+(j-k)u)\big]_{0\le j,k<m},
 \qquad \mathcal H(B)=\frac{B+B^*}{2}.
\]

\begin{theorem}\label{signmatrix}
With $n_\lambda=n_\chi(\lambda)$,
\begin{align*}
 \lim_{m\to\infty}\lambda_{\min}
 \mathcal H\big(A_\chi(T)A_{R_G}(T)^*\big)
 &=\inf_{\lambda\in\R}n_\lambda h_\lambda\phi(\lambda)^2,\\
 \lim_{m\to\infty}\lambda_{\min}
 \mathcal H\big(A_\chi(T)^2 A_\chi(2T)^*\big)
 &=\inf_{\lambda\in\R}n_\lambda^3\phi(\lambda)^3.
\end{align*}
Each limit is zero if $L(s,\chi)$ is entire and strictly negative
otherwise. In the first test all prime powers lie in
$[e^{T-mu-1},e^{T+mu+1}]$. Its logarithmic width may tend to
infinity arbitrarily slowly. The second test dispenses with
the coefficients of the regular representation and the main term in
\eqref{arithmatrix}.
\end{theorem}
\begin{proof}
The explicit formula, uniformly for $t\ge2$, is
\begin{equation}\label{uniformF}
 F_\psi(t)=\sum_{\lambda}a_{\psi,\lambda}e^{i\lambda t}
 +O_\psi(e^{-t/4}),\qquad
 a_{\psi,\lambda}=n_\psi(\lambda)\phi(\lambda).
\end{equation}
Indeed the integrand for the prime sum is
$-(L'/L)(s,\psi)e^{(s-1/2)t} W(s-1/2)$.
The product of the transforms of $f$ at $z$ and $-z$ gives
$W(z)\ll(1+|\Im z|)^{-2}$ in the fixed strip, so Fourier
inversion applies to the continuous $w$. Shift from $2$ to $1/4$
along the horizontal lines of Proposition~\ref{prime}, where the
logarithmic derivative is $O(\log^2(3+|\Im s|))$. The integral
on $1/4$ is $O_\psi(e^{-t/4})$. The residues at $1$ and
$1/2+i\lambda$ contribute respectively
$d_\psi e^{t/2}W(1/2)$ and $-a_{\psi,\lambda}e^{i\lambda t}$
to the prime sum, giving the signs in \eqref{arithmatrix}.
Absolute summability follows from
$\sum_{j\le\lambda<j+1}h_\lambda\ll\log(3+|j|)$.

Let $v_\lambda=m^{-1/2}(e^{ij u\lambda})_{0\le j<m}$ and
$P_\lambda=v_\lambda v_\lambda^*$. Uniformly at $t=T,2T$,
\[
 A_\psi(t)=\sum_\lambda a_{\psi,\lambda}e^{i\lambda t}P_\lambda
 +o_{\mathrm{op}}(1).
\]
Indeed the operator norm of the error is bounded by $m$ times
its largest absolute entry, hence $O(e^{-(T-mu)/4})$.
For any two distinct fixed frequencies, eventually
\[
 |v_\lambda^*v_\mu|\le
 \frac{2}{m|1-e^{iu(\mu-\lambda)}|}
 \ll\frac1{mu|\mu-\lambda|}\longrightarrow0.
\]
Truncate first to a fixed finite set of frequencies. All mixed
terms in either product tend to zero in operator norm since
$\|P_\lambda P_\mu\|=|v_\lambda^*v_\mu|$.
The diagonal phases cancel by $T-T=0$ and $T+T-2T=0$.
The surviving sum is $\sum b_\lambda P_\lambda$ with the
respective real coefficients displayed in the theorem.

On a fixed finite set $E$ of frequencies let
$V=[v_\lambda]_{\lambda\in E}$ and $U=V(V^*V)^{-1/2}$.
Since $V^*V\to I$, we have $U^*U=I$ and
$\|U-V\|_{\mathrm{op}}=o(1)$. For $m>|E|$ this gives
\[
 \lambda_{\min}\Big(\sum_{\lambda\in E}b_\lambda P_\lambda\Big)
 =\min\big(\{0\}\cup\{b_\lambda:\lambda\in E\}\big)+o(1).
\]
The omitted spectral terms in each matrix have operator norm
at most $\sum_{\lambda\notin E}|a_{\psi,\lambda}|$, uniformly
in $m,T$. All factors have bounded norm. Hermitian projection
and the least eigenvalue are Lipschitz in operator norm, so
exhausting the frequencies gives both limits without any
uniform spacing assumption.
Finally $\phi>0$ and $n_\lambda\ne0$ implies $h_\lambda>0$.
This proves the sign assertions.
\end{proof}

For example take $u=1/q$, $m=q^2$, and any integer
$q=q(T)\to\infty$ with $q\le T/2$. Only $2m-1$ distinct
arguments per matrix are needed. A pole of order $r$ at
$1/2+i\gamma$ makes the least eigenvalue in the second test eventually
at most $-r^3\phi(\gamma)^3/2$. Proving a lower bound $-o(1)$
from the arithmetic sums alone, even along one such sequence,
would suffice. The explicit formula leaves this lower bound to prove.

\subsection*{A single interval using only the given character}

The trace norm gives a single-interval test using only $\chi$,
combining the two features of Theorem~\ref{signmatrix}.
Write $Q_\chi$ for the Artin conductor and $d_0,d_1$ for the
multiplicities of $1,-1$ at complex conjugation. Define
\[
 C_\chi=w(0)\log Q_\chi+
 \frac1\pi\sum_{e=0}^1d_e\int_{\R}\phi(y)
 \Re\frac{\Gamma_{\R}'}{\Gamma_{\R}}(1/2+e+iy)\,dy .
\]
Here the support of $w$ was chosen to have radius less than
$\log2$, so there are no finite prime terms in this constant.
Let $\|B\|_{\rm tr}=\operatorname{tr}\sqrt{B^*B}$ denote the sum
of the singular values.

\begin{theorem}\label{tracecriterion}
Under the assumptions of Theorem~\ref{signmatrix},
\begin{equation}\label{traceidentity}
 \boxed{\displaystyle
 \lim_{m\to\infty}\|A_\chi(T)\|_{\rm tr}
 = C_\chi+2\sum_{n_\lambda<0}|n_\lambda|\phi(\lambda).}
\end{equation}
Consequently the upper bound $\|A_\chi(T)\|_{\rm tr}\le
C_\chi+o(1)$ along one admissible sequence is equivalent to
entireness. A single pole of order $r$ at $1/2+i\gamma$
forces an excess of at least $2r\phi(\gamma)$ in the limit.
\end{theorem}
\begin{proof}
We first justify the stronger norm in the limit. In
\eqref{uniformF} the error for $\chi$ has the form
\[
 \int_\R e^{(-1/4+iy)t}g(y)\,dy,\qquad
 g(y)=\frac1{2\pi}\frac{L'}L(1/4+iy,\chi) W(-1/4+iy)
 \in L^1(\R).
\]
For $z=-1/4+iy$ the exponential matrix has rank one, so
\[
 \left\|m^{-1}[e^{zu(j-k)}]_{j,k}\right\|_{\rm tr}
 =\frac1m\left(\sum_{j=0}^{m-1}e^{-ju/2}
               \sum_{k=0}^{m-1}e^{ku/2}\right)^{1/2}
 \le e^{mu/4}.
\]
The integrated error therefore has trace norm at most
$e^{-(T-mu)/4}\|g\|_1=o(1)$ for every admissible growth
rate of $m$. Since $\|P_\lambda\|_{\rm tr}=1$, the same
absolute tail estimate applies in trace norm. For a fixed finite
set of frequencies, replacing the columns by orthonormal ones
changes the sum by $o(1)$ also in trace norm, since the difference
has bounded rank. The singular values after replacement are
$|n_\lambda|\phi(\lambda)$ and zeros. Hence
\[
 \lim\|A_\chi(T)\|_{\rm tr}=\sum_\lambda |n_\lambda|\phi(\lambda).
\]

For the signed sum, form
$\Lambda(s)=Q_\chi^{s/2}\prod_{e=0}^1
\Gamma_{\R}(s+e)^{d_e}L(s,\chi)$.
The completed function has no divisor outside the open strip,
including at zero and one by nontriviality, Hecke nonvanishing
at the edge and reflection. Move the integral of
$(\Lambda'/\Lambda)(s)W(s-1/2)$ from $2$ to $-1$, using
the heights of Proposition~\ref{prime} on the right half
of the path of integration and reflection on the left. The functional equation
with conjugation and evenness of $W$ give
\[
 \sum_\lambda n_\lambda\phi(\lambda)
 =2\Re\frac1{2\pi i}\int_{(2)}
 \frac{\Lambda'}{\Lambda}(s)W(s-1/2)\,ds=C_\chi .
\]
Indeed Fourier inversion gives zero for every term of $L'/L$
on this line since $w(j\log p)=0$. The conductor contributes
$w(0)\log Q_\chi$, and the gamma derivatives may be moved to
$1/2$ without crossing a pole. Now
$|n_\lambda|-n_\lambda=2\max\{-n_\lambda,0\}$ gives
\eqref{traceidentity}.
\end{proof}

Equivalently, one may seek a factorization $A_\chi(T)=BC^*$ with
$\|B\|_{\rm HS}^2+\|C\|_{\rm HS}^2\le2C_\chi+o(1)$, where
$\|B\|_{\rm HS}^2=\sum_{j,k}|B_{jk}|^2$. Indeed if
$A_\chi(T)=U\Sigma V^*$ is a singular value decomposition, then
\[
 2\|A_\chi(T)\|_{\rm tr}
 =2|\operatorname{tr}(U^*BC^*V)|
 \le 2\|B\|_{\rm HS}\|C\|_{\rm HS}
 \le\|B\|_{\rm HS}^2+\|C\|_{\rm HS}^2.
\]
Equality holds for $B=U\Sigma^{1/2}$ and $C=V\Sigma^{1/2}$.

Theorem~\ref{alternative} gives the sign and hence the bound
by \eqref{traceidentity}. A direct derivation from Frobenius
data would give another proof of the sign under the line
hypothesis.

\subsection*{A discriminant bound with no prior zero hypothesis}

We combine the tests of Theorem~\ref{tracecriterion} in the
augmentation representation $R^0$ on
$V=\mathbb C[G]\ominus\mathbb C\mathbf{1}$. The
conductor-discriminant formula then expresses the bound in
terms of field invariants. Let $U_g$ denote left translation by
$g$ on $V$. For each $p$ choose a Frobenius lift $g_p$ in the
decomposition group and set
\[
 B_{p,j}=\frac1{|G|}\sum_{a\in G}U_a
 \left(U_{g_p}^j\frac1{|I_p|}\sum_{b\in I_p}U_b\right)U_a^{-1}
 \quad\text{on }V.
\]
These operators are independent of the choices by inertia
averaging and conjugacy. On the $\chi$-isotypic space their
scalar is $c_\chi(p,j)/\chi(1)$ by Schur's lemma.
Define
\[
 \mathcal F(t)=-\sum_{p,j\ge1} B_{p,j}
 \frac{\log p}{p^{j/2}}w(j\log p-t),\qquad
 \mathcal A(T)=\frac1m[\mathcal F(T+(a-b)u)]_{0\le a,b<m}.
\]
All sums are finite for each $T$. For complex conjugation $c$
put $d_e^0=\dim\ker(R^0(c)-(-1)^e I)$. Since
$L(s,R^0)=\zeta_K(s)/\zeta_{\Q}(s)$, comparison of the completed
functions gives
\[
 \log|\operatorname{disc}K|=\sum_{\chi\ne1}\chi(1)\log Q_\chi,
 \qquad d_e^0=\sum_{\chi\ne1}\chi(1)d_e(\chi),
\]
where $d_e(\chi)$ denotes the corresponding multiplicity for
$\chi$. Replacing $Q_\chi,d_e$ in $C_\chi$ by
$|\operatorname{disc}K|,d_e^0$ therefore gives
$C^0=\sum_{\chi\ne1}\chi(1)C_\chi$.

A related Laplace transform argument occurs in the proof of
\cite[Theorem~1.4, p.~4, proof on p.~23]{Cutoff}, which assumes entireness in
the Artin case. The transform below involves the logarithmic
derivative and detects both zeros and poles.

\begin{theorem}\label{groupnorm}
Let $T$ range over all sufficiently large real numbers, with
$m=m(T)$ and $u=u(T)$ as in Theorem~\ref{signmatrix}. Without
assuming a zero hypothesis, the single estimate
\begin{equation}\label{disctarget}
 \limsup_{T\to\infty}\|\mathcal A(T)\|_{\rm tr}\le C^0
\end{equation}
is equivalent to entireness of all nontrivial irreducible Artin
functions for $K/\Q$ together with location of all their strip
zeros on the line. Under the line hypothesis for $\zeta_K$,
one can replace $\limsup$ by $\liminf$ and the conclusion
reduces to entireness.
\end{theorem}
\begin{proof}
Each $\chi$-isotypic space has dimension $\chi(1)^2$.
Its contribution consists of $\chi(1)^2$ copies of
$A_\chi(T)/\chi(1)$. Thus the regular decomposition gives
\[
 \|\mathcal A(T)\|_{\rm tr}
 =\sum_{\chi\ne1}\chi(1)\|A_\chi(T)\|_{\rm tr}.
\]
Boundedness for all large $T$ thus gives
$|F_\chi(T)|=|\operatorname{tr}A_\chi(T)|\le\|A_\chi(T)\|_{\rm tr}=O(1)$.
Since $j\log p\ge\log2>1/2$, substitution gives
\[
 \int_0^\infty w(j\log p-t)e^{-zt}\,dt=p^{-jz}W(z).
\]
For $\Re z>1/2$ absolute convergence now gives
\[
 \int_0^\infty F_\chi(t)e^{-zt}\,dt
 =W(z)\frac{L'}{L}(1/2+z,\chi).
\]
The integral is holomorphic on $\Re z>0$ by boundedness.
From the transform of $f$,
\[
 W(z)=\frac{1-e^{(z-1)/2}}{1-z}
       \frac{1-e^{(-z-1)/2}}{1+z}
\]
has no zero for $|\Re z|<1$. Consequently no strip divisor
of $L(s,\chi)$ lies to the right of the line, and reflection
excludes those to the left.

The proofs of \eqref{uniformF} and \eqref{traceidentity} now
apply to $\chi$. Choose the horizontal edges away from the zeros
of all Brauer factors as before. On $\Re s=1/4$ use the same
disc for every factor in the local partial fractions of
Proposition~\ref{prime}. For each strip point $w$ in the disc
the coefficient of $(s-w)^{-1}$ is $\ord_w L(s,\chi)$, hence
zero off the line. The remaining points, including any outside
the strip, have distance at least $1/4$ from $s$. The sum of
absolute multiplicities per unit interval is
$O_\chi(\log(3+|t|))$ by the factor counts. Hence
\[
 \lim_{T\to\infty}\|\mathcal A(T)\|_{\rm tr}-C^0
 =2\sum_{\chi\ne1}\chi(1)\sum_{n_\chi(\lambda)<0}
 |n_\chi(\lambda)|\phi(\lambda) .
\]
This proves both implications. Under the line hypothesis
for $\zeta_K$ the last identity holds from the start by cyclic
restriction.
\end{proof}

Theorem~\ref{alternative} gives \eqref{disctarget} by
Theorem~\ref{groupnorm}. A direct arithmetic proof of this
estimate would give a converse route to holomorphy.
It uses no trivial summand and thus makes no separate assertion
about the zeros of the Riemann zeta function.

\subsection*{One sequence of intervals without a zero hypothesis}

In the unconditional setting of Section~\ref{coeffstart}, the
degrees of induced characters control the interval length needed
to test along a single sequence. Assume $G\ne1$. Let $d_G$ be
the least integer $d$ for which the characters
\[
 \Ind_J^G\lambda,\qquad \lambda\ne1\text{ linear},\quad [G:J]\le d,
\]
span the complex vector space generated by the nontrivial
irreducible characters.
For a class function $f$, reciprocity gives
\[
 \langle f,\Ind_J^G\lambda\rangle_G
 =\langle f|_J,\lambda\rangle_J .
\]
If these pairings vanish for every nontrivial cyclic $J$ and
every nontrivial $\lambda$ on $J$, then $f|_J$ is constant.
Thus $f(g)=f(1)$ for all $g$, proving existence and
$d_G\le |G|/2$.

\begin{theorem}\label{subsequence}
Let $T\to\infty$ and set
\[
 L_T=\tfrac12 d_G\log T+C,\qquad
 u=e^{-T},\qquad m=\lceil L_T/u\rceil
\]
with a sufficiently large fixed $C$ depending only on $K$.
Without any zero hypothesis, the conjunction of entireness and
the critical-line property for all nontrivial irreducible factors
is equivalent to
\[
 \liminf_{T\to\infty}\|\mathcal A(T)\|_{\rm tr}\le C^0 .
\]
It suffices to take integer $T$. In terms of prime powers the
ratio of the upper to lower endpoints is $O_K(T^{d_G})$.
\end{theorem}
\begin{proof}
Suppose first the norms remain bounded along an unbounded
sequence. For $|l|<m$ pair $A_\chi(T)$ with the partial shift
by $l$ positions, of operator norm one. Trace duality gives
\begin{equation}\label{shiftbound}
 (1-|l|/m)|F_\chi(T+lu)|\le\|A_\chi(T)\|_{\rm tr}.
\end{equation}
For $t\in I=[T-L_T+2,T+L_T-2]$, choose the nearest mesh
point $T+lu$. Then $mu-|l|u\ge1$, so \eqref{shiftbound}
gives $|F_\chi(T+lu)|\ll mu\ll L_T$. Since $w$ is Lipschitz,
direct summation in \eqref{arithmatrix} for $|h|\le1$, $t\ge2$
gives
\[
 |F_\chi(t+h)-F_\chi(t)|\ll_\chi
 |h|(1+t)e^{t/2}.
\]
The interpolation error on $I$ is thus
$O_\chi(e^{-T}(1+T)e^{(T+L_T)/2})=o(1)$.
By linearity $F_\psi(t)=O(L_T)$ throughout $I$ for each
monomial character $\psi$ in a fixed spanning family of
degree $d\le d_G$.

Put $D(s)=L(s,\psi)$, an entire Hecke function. Suppose it has
a zero $\rho$ of order $a$ with $\beta=\Re\rho>1/2$.
Use the kernel construction of Lemma~\ref{kernel} with integer
parameter $P=\lceil T\rceil$, denominator $D(s)$, exponent $d$
and multiplier $W_P(s)D(s)/(s-\rho)^a$. In this paragraph
$W_P$ is the smoothing product of \eqref{window}, whereas
$W$ denotes the transform of the autocorrelation in
\eqref{arithmatrix}. The estimates of Lemma~\ref{kernel}
use only the denominator. In particular
\[
 \|K_P\|_1\ll1,\qquad
 |K_P(v)|\le
 \exp\{cP+dP\log P\cdot\mathbf{1}_{v\ge0}-P|v|\}.
\]
The bilateral Laplace transform of $F_\psi$ with argument
$s-1/2$ on $\Re s=2$ is $W(s-1/2)D'(s)/D(s)$.
Consequently
\[
 (K_P*F_\psi)(t)=\frac1{2\pi i}\int_{(2)}
 \frac{W_P(s)W(s-1/2)D'(s)}{(s-\rho)^a}
 e^{(s-1/2)t}\,ds .
\]
Here $F_\psi$ vanishes for negative arguments and grows at most
as $(1+t)e^{t/2}$ for positive ones. Move to $1/4$ using the
fixed-strip bounds for $D'$ by Cauchy's formula. Only a simple
pole remains, with coefficient
\[
 aW_P(\rho)W(\rho-1/2)
 \lim_{s\to\rho}\frac{D(s)}{(s-\rho)^a}.
\]
Its limit is nonzero by the zero locations of the two smoothing
factors. The remainder is $O(e^{-t/4})$ uniformly in $P$.

Fix $B>c+4$ and take $t=T+L_T-2-B$. Then
\[
 \max I-t=B,\qquad
 t-\min I=2L_T-4-B\ge d\log P+B
\]
for sufficiently large $C$, since $d\le d_G$ and
$\log P=\log T+o(1)$. Integrating the kernel bound against
$O((1+t+|v|)e^{(t+|v|)/2})$ gives
\[
 \int_{t-v\notin I}|K_P(v)F_\psi(t-v)|\,dv
 \ll(1+t+\log P)P^{d/2}e^{cP+t/2-(P-1/2)B}=o(1).
\]
The part inside $I$ is $O(L_T)$.
This contradicts the lower bound $\gg_\rho e^{(\beta-1/2)t}$.
All constants in the tail estimate can be chosen for the finite
spanning family before choosing a zero.

Every selected Hecke function therefore has no strip zeros off
the line by reflection. Applying the order functional to the
spanning relations shows that all nontrivial irreducible
functions have divisor supported on the line in the strip.
The trace identity in Theorem~\ref{groupnorm} now holds along
every sequence. The assumed upper bound for the lower limit
excludes every pole. The converse follows from the same identity.
\end{proof}

For comparison, Nilsson \cite[Theorem~5.1]{Nilsson} tests
a completed function at $O(R\log R)$ frequencies for every
integer $R$. His subsequence criterion uses a mesh refined
by a factor tending to infinity. In our trace norm criterion
$O_K(T\log T)$ samples suffice along one unbounded sequence.

\begin{corollary}\label{coarse}
Theorem~\ref{subsequence} holds with matrix size
$O_K(T\log T)$ after the following explicit change. With
$P=\lceil T\rceil$ and $h=1/(16P)$ let $\mu_h$ be uniform
probability on $[-h,h]$. Replace $w$ in the prime sums by
\[
 w_T=w*\mu_h^{*2P},\qquad
 u=\frac1{512P},\qquad m=\lceil L_T/u\rceil .
\]
The constant $C^0$ is unchanged. There are $2m-1$ different
arguments of the matrix-valued prime sum.
\end{corollary}
\begin{proof}
The support radius is $1/2+2Ph=5/8<\log2$. The new transform
is $W(z)f_0(hz)^{2P}$ with $f_0(z)=\sinh(z)/z$. We have
\[
 f_0(hz)^{2P}=1+O_A(Ph^2)\quad(|z|\le A),
 \qquad |f_0(hz)|^{2P}\le e^{|\Re z|/8}
\]
by Taylor expansion and the integral for the uniform measure.
Thus the residue and the uniform error in Theorem~\ref{subsequence}
have the same limiting properties. Once the line property holds,
$|f_0(ih\lambda)|\le1$ gives dominated convergence in the absolutely
summable spectral series. The rank-one error bound still applies,
so the trace norm limit is unchanged.

It remains to control $F_{\chi,T}$ between samples on $I$,
where the extra subscript denotes the new weight. In the
distributional sense,
$\mu_h'=(\delta_{-h}-\delta_h)/(2h)$ has total variation $1/h$.
Differentiating each of the $2P$ factors once and using the
continuity of $w$ gives
\[
 \|w_T^{(2P)}\|_\infty\le(16P)^{2P}\|w\|_\infty,\qquad
 \sup_{|t-T|\le L_T}|F_{\chi,T}^{(2P)}(t)|
 \ll(16P)^{2P}(1+T)e^{(T+L_T)/2}.
\]
For $t$ between consecutive mesh points use the $2P$ points
indexed by $-P+1,\ldots,P$ relative to the left point.
They stay at least unit distance from the endpoints, so
\eqref{shiftbound} bounds the samples by $O(L_T)$.
In units of $u$ the evaluation point belongs to $[0,1]$.
The absolute value of the Lagrange basis polynomial at index
$j$ is bounded by
\[
 \frac{(P!)^2}{(P-1+j)!(P-j)!}\le P ,
\]
by bounding the factors on each side by $1,\ldots,P$.
The interpolation error, applied separately to real and
imaginary parts, is at most a constant times
\[
 \frac{(P!)^2}{(2P)!}(16Pu)^{2P}(1+T)e^{(T+L_T)/2}=o(1).
\]
This gives $O(P^2L_T)$ throughout $I$, still smaller than
$e^{(\beta-1/2)t}$ for every fixed $\beta>1/2$.
The remainder of the proof is unchanged.
\end{proof}

\subsection*{A scalar Fourier test}

The matrix criterion of Theorem~\ref{tracecriterion} has a scalar
version. Sampling a trigonometric polynomial replaces the trace norm by
a finite sum of absolute values.

For an integer $M\ge2m-1$ put
\[
 z_l=\frac1M\sum_{|j|<m}(1-|j|/m)F_\chi(T+ju)e^{-2\pi ilj/M},
 \qquad B_\chi=\sum_{l=0}^{M-1}|z_l|.
\]
\begin{corollary}\label{fft}
In Theorem~\ref{tracecriterion} replace $\|A_\chi\|_{\rm tr}$
by $B_\chi$. In Theorems~\ref{groupnorm}, \ref{subsequence} and
Corollary~\ref{coarse} one may likewise use
$\sum_{\chi\ne1}\chi(1)B_\chi$ with the corresponding weights.
Choosing $M$ to be the least power of two at least $2m-1$, one fast Fourier transform of length $O(m)$ per character suffices.
\end{corollary}
\begin{proof}
Fourier inversion and trace duality give
\[
 \max_{|j|<m}(1-|j|/m)|F_\chi(T+ju)|
 \le B_\chi\le\|A_\chi\|_{\rm tr}.
\]
Indeed $M\ge2m-1$ ensures that the frequencies $|j|<m$ are
distinct modulo $M$, proving the lower bound by inversion.
For the upper bound put $v_l=M^{-1/2}(e^{2\pi ial/M})_{0\le a<m}$.
Then $\sum_l v_lv_l^*=I$ and $z_l=v_l^*A_\chi v_l$. Hence
\[
 B_\chi=\max_{|c_l|=1}
 \left|\operatorname{tr}\left(A_\chi\sum_l c_l v_lv_l^*\right)\right|
 \le\|A_\chi\|_{\rm tr},
\]
since $\sum_l c_l v_lv_l^*$ is a compression of a unitary.
The lower bound gives all the sample estimates used to exclude
off-line divisors.

On the line the contribution of $e^{i\lambda t}$ to $z_l$ is
$e^{i\lambda T}$ times the probability distribution
\[
 \frac1{Mm}\left|\sum_{a=0}^{m-1}
 e^{ia(u\lambda-2\pi l/M)}\right|^2 .
\]
For circular distance at least $\eta$ from $u\lambda$ the total
mass is $O(1/(m\eta))$ if $M\eta\ge1$, by summing the inverse
squared distances in the geometric sum bound.
For a fixed finite set of at least two distinct ordinates take
$\eta$ equal to $u$ times one third of their minimum gap.
As $u\to0$ and $mu\to\infty$, the corresponding arcs are
eventually disjoint. Restricting each array to its arc introduces an error of
$o(1)$ in $\ell^1$, so the norm of their linear combination
tends to the sum of the absolute coefficients uniformly in the
phases. For a single ordinate this equality is exact.
The absolutely convergent spectral tail of \eqref{uniformF}
can now be restored. The vertical integral error tends to zero
by the trace norm bound, also for the smoothed weights as in
Corollary~\ref{coarse}. This gives \eqref{traceidentity} for
$B_\chi$ and proves the assertions.
\end{proof}

\begin{proposition}\label{conedetect}
For Theorem~\ref{subsequence} and Corollary~\ref{coarse}, one
may replace $d_G$ by the following integer $d$. For each linear
character $\mu$ of $J\le G$ put
\[
 R=\Ind_J^G\mu,\qquad R^0=R-\delta_R 1,\qquad
 \delta_R=\langle R,1\rangle,\qquad c_R=[G:J] .
\]
Suppose every real linear functional $x$ on
$\operatorname{span}_{\R}\operatorname{Irr}(G)$ with
\[
 x(R)\ge0\quad\text{for every }R,\qquad
 x(R^0)=0\quad\text{whenever }c_R\le d
\]
vanishes on all nontrivial irreducibles. Then $d$ suffices.
\end{proposition}
\begin{proof}
Fix a monomial $R$ with $c_R\le d$. Along a sequence of
bounded matrix norms, linearity gives $F_{R^0}=O(L_T)$ on $I$
in Theorem~\ref{subsequence} and $F_{R^0,T}=O(T^2L_T)$ in
Corollary~\ref{coarse}. For $\delta_R=0$ the moving kernel
argument therefore excludes every off-line strip divisor of
$L(s,R)$. For $\delta_R=1$ write
\[
 P(s)=(s-1)\zeta_{K^J}(s),\qquad B(s)=(s-1)\zeta_{\Q}(s),
 \qquad L(s,R^0)=P(s)/B(s).
\]
If the quotient has a divisor at $\rho$ to the right of the
line, fix $1/2<\alpha<\sigma_1<\Re\rho$. By Lemma~\ref{density}
in degree one and the construction in Theorem~\ref{fixedpole}
there is a test supported in $(0,1)$ whose transform $Q(s)$
does not vanish at $\rho$ and kills all other zeros of $B$ in
$\Re s>\alpha$. Put $a=\ord_\rho P$, possibly zero.
Use the kernel multiplier
\[
 W_{\lceil T\rceil}(s)P(s)Q(s)/(s-\rho)^a .
\]
If $q$ is the chosen test, then
$|Q(s)|\le\|q\|_1 e^{|\Re s-1/2|}$. Thus the degree in the
kernel bound remains $[G:J]$. The extra exponential comes from
the fixed support width one. For all sufficiently large $T$
depending on $\rho$, $\|q\|_1\le e^{\lceil T\rceil}$, so the
interval constant can still be chosen before $\rho$.
The logarithmic derivative contributes
\[
 \frac{Q(s)}{(s-\rho)^a}\left(P'(s)-P(s)\frac{B'(s)}{B(s)}\right),
\]
whose sole pole to the right of $\alpha$ is simple at $\rho$
with residue
$Q(\rho)(a-\ord_\rho B)\lim_{s\to\rho}P(s)/(s-\rho)^a\ne0$.
For large heights this expression has polynomial growth on
$\sigma_1\le\Re s\le2$. Indeed take circles in a slightly wider
strip away from the zeros of $B$ as in Theorem~\ref{fixedpole}.
On them $B'/B=O(\log^2(3+|\Im s|))$ by the local partial
fractions and the unit zero count. Use the maximum principle
across the removable singularities. Thus the shift to $\sigma_1$
has error $O_\rho(e^{(\sigma_1-1/2)t})$, still smaller than the
residue. This gives the same contradiction. Reflection deals
with the other side.

At any off-line strip point $w$, extend
$x(\chi)=\ord_w L(s,\chi)$ by real linearity. Hecke holomorphy
gives $x(R)\ge0$ for every $R$, and the argument above gives
$x(R^0)=0$ for $c_R\le d$. The hypothesis forces $x(\chi)=0$
for every nontrivial irreducible $\chi$. The trace identity
now completes the proof.
\end{proof}

\part{Artin zeros for a totally real quintic field}\label{quintpart}

For $A_5$ we compute explicit denominators and the least orders of
$\zeta_K$ compatible with a pole under all inequalities from linear
induction. For the totally real splitting field of
$x^5-19x^3-x^2+25x-9$, signed explicit formulas and zero counts
give unconditional holomorphy in $0<\Re s<1$, $|\Im s|\le13.629854$
(Theorem~\ref{compact105fourteen}).

\section{What field quotients detect for \texorpdfstring{$A_5$}{A5}}\label{quintstart}

The two degree-three characters of $A_5$ are Galois conjugate.
Every rational-valued character therefore contains them with equal
multiplicity. We determine which inductions in Section~\ref{rational}
separate them and apply the resulting tests to a quintic field.

Booker \cite[proof of Proposition~2.3, p.~390]{Booker} identifies the seven
monomial generators for $A_5$ that we recover below from the
maximal subgroups. His explicit-formula tests
\cite[Section 3]{Booker} motivate the finite-height analysis.
In the totally real example here, we bound possible contributions
off the critical line using three functions of degrees five, five
and six. Booker sets aside the totally real case on p.~391.
Holomorphy was already known in his numerical $A_5$ examples
\cite[\S6, p.~403]{Booker}. For an asymptotic result on simple
zeros of a nontrivial irreducible Artin function over $\Q$
under Artin holomorphy,
a zero-density hypothesis and pair correlation, see Nguyen
\cite[Theorem~1]{Nguyen}. Here we identify the vanishing factor
at each of a finite list of ordinates.

For comparison, $X^3-X-1$ is irreducible modulo two and
has nonsquare discriminant $-23$. Its splitting field has Galois
group $S_3$. For a nontrivial character $\lambda$ of $A_3$,
\[
 (\Ind_{A_3}^{S_3}\lambda)(1)=2,\qquad
 (\Ind_{A_3}^{S_3}\lambda)((12))=0,\qquad
 (\Ind_{A_3}^{S_3}\lambda)((123))=-1 .
\]
Thus the standard character is induced from $\lambda$. Its
Artin function is an entire Hecke function over $\Q(\sqrt{-23})$
by induction and reciprocity as in Section~\ref{prelim}.

Let $K/\Q$ have Galois group $G=A_5$. Write $1,U,U',V,W$
for the irreducibles of degrees $1,3,3,4,5$. At a fixed point
$s_0$ of the open critical strip put $\ord R=\ord_{s=s_0}L(s,R)$ and
\[
 (a,x,y,z,t)=(\ord 1,\ord U,\ord U',\ord V,\ord W),\qquad
 h=\ord_{s_0}\zeta_K=a+3(x+y)+4z+5t .
\]

\begin{proposition}
A pole of order $r$ for $U$ or $U'$ forces $h\ge4r$.
A pole of order $r$ for $V$ forces $h\ge\lceil5r/2\rceil$. Both bounds are
sharp for the inequalities obtained by inducing linear characters.
Even after imposing both families of Dedekind quotient inequalities
in \cite{forty}, the resulting system admits a formal pole for $U$.
\end{proposition}
\begin{proof}
For the classes of orders $1,2,3,5,5$ the character values for $U,V,W$ are
\[
 (3,-1,0,\phi,1-\phi),\quad(4,0,1,-1,-1),\quad(5,1,-1,0,0),
 \qquad \phi=(1+\sqrt5)/2.
\]
Interchanging the two five-cycle classes gives the values of $U'$.
For $\Theta=a\,1+xU+yU'+zV+tW$, the inner products
$\langle\Theta|_J,\psi\rangle_J$ with $\psi\in\operatorname{Irr}(J)$
are as follows for maximal $J$. Here $D_{10}$ has order ten.
\[
\begin{array}{c|l|l}
 &\text{linear (trivial first)}&\text{higher degree}\\ \hline
 A_4&a+z,\ t,\ t&x+y+z+t\\
 D_{10}&a+t,\ x+y&x+z+t,\ y+z+t\\
 S_3&a+z+t,\ x+y+z&x+y+z+2t
\end{array}
\]
The two dihedral planes are induced from nontrivial characters of
$C_5$, the tetrahedral three-space from a nontrivial character of the
Klein four group, and the $S_3$ plane from $A_3$. Hence by reciprocity each entry
is the order of a Hecke function in the strip and is nonnegative.
An intransitive subgroup on five letters stabilizes a point
or a pair. A proper transitive subgroup has a unique Sylow
five-subgroup, since otherwise it contains all six and they
generate $A_5$ by simplicity. It lies in the dihedral normalizer.
Thus every linear test from a proper subgroup follows from the
table by induction in stages. The remaining test is $a\ge0$.

If $x=-r$, the dihedral inequalities give $x+y\ge0$ and $z+t\ge r$.
Since $a,t\ge0$,
\[
 h=a+3(x+y)+4(z+t)+t\ge4r.
\]
Interchanging $x,y$ gives the same bound for $y=-r$.
If $z=-r$, the linear characters of $A_4$ and $S_3$ give
$a\ge r$ and $x+y\ge r$.
The two dihedral planes give
\[
 x+y\ge\max(r,2r-2t),\qquad
 h\ge -3r+3\max(r,2r-2t)+5t\ge 5r/2 .
\]
Indeed the lower bound is $3r-t$ for $t\le r/2$ and $5t$
otherwise. With $k=\lfloor r/2\rfloor$ the two vectors
\[
 (0,-r,r,r,0),\qquad (r,r-k,r-k,-r,k)
\]
pass the table and give $h=4r$ and $h=3r-k=\lceil5r/2\rceil$,
respectively.

For the first vector the virtual character is $r(V+U'-U)$.
For every $J\le G$, Galois conjugation fixes the integral
multiplicity $\dim U^J=\dim (U')^J$. Hence
\[
 \langle r(V+U'-U),\Ind_J^G1\rangle_G=r\dim V^J .
\]
If $J\le H$ then $V^H\subseteq V^J$. For arbitrary $J,H$ one has
\[
 \dim V^{J\cap H}+\dim V^{\langle J,H\rangle}
 -\dim V^J-\dim V^H
 =\dim V^{J\cap H}-\dim(V^J+V^H)\ge0.
\]
These are precisely the two quotient tests inside $K$.
The vectors are formal order data only.
\end{proof}

\begin{corollary}
If all strip zeros of $\zeta_K$ have multiplicity at most two,
all nontrivial irreducible Artin functions for this $A_5$ extension are entire.
If they have multiplicity at most three, the same conclusion follows
provided $\zeta_{K^{A_4}}/\zeta_{\Q}$ is entire.
\end{corollary}
\begin{proof}
The quotient is $L(s,V)$ by the five-letter action, and $W$ is
induced from a nontrivial linear character of $A_4$. Apply the
proposition and the exclusion of poles outside the strip.
\end{proof}

\begin{corollary}
For $A_5$ one has $d_G=12$, whereas the least sufficient $d$
in Proposition~\ref{conedetect} is six.
\end{corollary}
\begin{proof}
In the notation of the table the inductions of nontrivial linear
characters from $A_4,D_{10},S_3$ give $t,x+y,x+y+z$,
respectively. A nontrivial character of $C_5$ gives $x+z+t$
or $y+z+t$. The first three forms recover $t,x+y,z$ and either
additional form then recovers $x,y$. Thus index twelve suffices.
At smaller index a subgroup has order greater than five.
Only the three maximal subgroup types occur at that size
among proper subgroups. The group $A_4$ has no index-two
subgroup, and the other maximal groups have order six or ten.
The first three forms cannot separate $x$ and $y$.

For the inequality criterion take $d=6$. The vanishing
conditions for $A_4$ and $D_{10}$ give
\[
 t=0,\qquad (a+z)-a=0,\qquad x+y=0 .
\]
Now $x+z+t,y+z+t\ge0$ force $x=y=0$. For $d\le5$ the vector
$(0,1,0,0,0)$ of the genuine character $U$ satisfies every inequality
and all the required equalities. This proves minimality.
\end{proof}

\paragraph{A smaller list of coefficient tests.}
Let $\lambda$ be a nontrivial linear character of $A_4$ and
$\mu$ a character of $C_5$ chosen to give the first dihedral plane.
The table and transitivity give
\[
 W=\Ind_{A_4}^G\lambda,\quad
 1+V=\Ind_{A_4}^G1,\quad
 U+V+W=\Ind_{C_5}^G\mu .
\]
Consequently
\[
 L(s,U)=
 \frac{\zeta_{\Q}(s)L(s,\mu,K/K^{C_5})}
 {\zeta_{K^{A_4}}(s)L(s,\lambda,K/K^{A_4})}.
\]
The denominator degree in Theorem~\ref{main} is $10$ for $U,U'$
and $1$ for $V$. A pole of $L(s,U)$ must occur at a zero
of at least one of the two degree-five factors. To separate $U$ from $U'$ in
Proposition~\ref{prime}, order the five-cycle classes $C_+,C_-$ as
in the character table for $U$. Then
\[
 U-U'=\sqrt5(\mathbf1_{C_+}-\mathbf1_{C_-}),\qquad
 U+U'=\Ind_{D_{10}}^G\delta ,
\]
where $\delta$ is the nontrivial linear character of $D_{10}$.
The virtual character $U-U'$ is orthogonal to every permutation character.
Under the line hypothesis put
\[
 D_\gamma(T,R)=\frac{\sqrt5}{R}
 \sum_{\substack{p\ {\rm unramified}\\j\ge1}}
 (\mathbf{1}_{C_+}-\mathbf{1}_{C_-})(\mathrm{Frob}_p^j)
 \frac{\log p}{p^{j\rho_\gamma}}w\left(\frac{j\log p-T}{R}\right).
\]
At $\rho_\gamma$ put $m_\gamma=\ord_{\rho_\gamma}
L(s,\delta,K/K^{D_{10}})=x+y\ge0$. Then
\[
 \boxed{\quad x,y\ge0\quad\Longleftrightarrow\quad
 \lim_{T,R\to\infty}|\Re D_\gamma(T,R)|<m_\gamma+2 .\quad}
\]
The omitted ramified terms tend to zero by geometric summation.
By Proposition~\ref{prime},
\[
 \lim_{T,R\to\infty}|\Re D_\gamma(T,R)|
 =|x-y|=m_\gamma-2\min(x,y).
\]
Thus the strict inequality is equivalent to $\min(x,y)>-1$,
which gives the assertion by integrality.
The pole bound $h\ge4r$ makes this test necessary only for $h\ge4$.
Theorem~\ref{alternative} and Proposition~\ref{prime} give
$\lim_{T,R\to\infty}\Re S_\gamma(T,R)=-n_\gamma\le0$
even at multiple zeros. It remains of independent interest to
obtain the strict upper bound $1$ directly from the prime sums.

\begin{proposition}
For $G=A_5$,
\[
 b_*(U)=b_*(U')=6,\qquad b_*(V)=1,\qquad b_*(W)=0.
\]
\end{proposition}
\begin{proof}
Set $M=U+V+W$, $M'=U'+V+W$, $N=U+U'$.
The first two are induced from $C_5$ and the third from the
sign of $D_{10}$. Thus
\[
 2U=M+N-M',\qquad M'(1)/2=6.
\]
For optimality let $Y$ be the functional on the ordered irreducibles
with values $(0,6,-6,-5,-1)$. For each monomial character $R$,
\[
 -R(1)\le Y(R)\le0.
\]
Indeed for the three maximal subgroups the values on the inductions
of their irreducibles, in the order of the restriction table, are
\[
 ( -5,-1,-1,-6),\qquad(-1,0,0,-12),\qquad(-6,-5,-7).
\]
The degrees are respectively $(5,5,5,15)$, $(6,6,12,12)$ and
$(10,10,20)$. Induction in stages covers all proper subgroups,
and $Y(1)=0$. Hence $D,D+U\in\mathcal M$ imply
$6=Y(D+U)-Y(D)\le D(1)$. Interchange $U,U'$ for the other case.
For $V$ the upper bound follows from $1+V$. With
$Y=(-1,-1/2,-1/2,1,-1/2)$ the same three evaluations give
\[
 (0,-1/2,-1/2,-1/2),\qquad
 (-3/2,-1,0,0),\qquad
 (-1/2,0,-1).
\]
Hence $Y$ satisfies the same inequalities and $Y(V)=1$.
Finally $W$ is monomial.
\end{proof}

In particular, under the line hypothesis the coefficient test
for $U$ allows the choice
\[
 Y=CX((\log\log X)\log\log\log X)^6,\qquad E(X)=o(1).
\]
If $\ord U=-r<0$, then
\[
 \ord M'=\ord M+\ord N+2r\ge2r .
\]
Thus simplicity of the strip zeros of the single degree-twelve
Hecke function $L(s,M')$ would suffice for entireness of $L(s,U)$.
We impose no such simplicity hypothesis.

\subsection*{A finite calculation for a totally real quintic}\label{altorient}

For the $A_5$ tests of Section~\ref{quintstart} we fix the quintic example and the choice of notation for the two five-cycle
classes used here and in Section~\ref{signedreal}. Let $K$ be the
splitting field of
\[
 f(x)=x^5-19x^3-x^2+25x-9,\qquad
 \operatorname{disc}f=69457^2.
\]
The discriminant is $\operatorname{Res}(f,f')$, and trial
division through $263$ proves that $P=69457$ is prime.
The five intervals cut out by
$-5,-4,-1,1/2,1,5$ each contain a root by sign change.
Modulo two the reduction has no linear or irreducible quadratic
factor, hence is irreducible. Modulo three it factors as
$x(x-1)(x^3+x^2+2)$. Thus $G\le A_5$ is transitive and
contains a three-cycle, forcing $G=A_5$ by the subgroup list.
The polynomial discriminant is the field discriminant of the
quintic subfield, since otherwise that field would have
discriminant one, contrary to Minkowski \cite[Ch.~I]{N}. Modulo $P$ the
factorization is
\[
 (x+35227)(x+39796)^3(x+53756).
\]
The index is one, so the ramification indices are $1,3,1$.
Tameness gives cyclic inertia of order three. The decomposition
group fixes both simple roots and lies in $A_5$, hence equals inertia.
For $R=U,U',V,W$ in order,
\[
 (\dim R^{I_P})_R=(1,1,2,1),\qquad
 (\dim R-\dim R^{I_P})_R=(2,2,2,4).
\]
The latter are the conductor exponents at $P$. Every Frobenius
power acts trivially on the invariant spaces.

For $p\ne P$ compute the order of Frobenius by iterating
$x\mapsto x^p$ in $\mathbb F_p[x]/(f)$. For order five and odd $p$ put
\[
 r_i=x^{p^i}\quad(0\le i<5),\qquad
 \prod_{i<j}(r_i-r_j)=\pm P .
\]
The sign distinguishes the classes. Changing the initial root
is an even permutation,
whereas replacing the cycle by its square permutes the five
indices by a four-cycle. This identification is consistent
across primes because a fixed ordered list of algebraic roots
has Vandermonde $P$ or $-P$ in characteristic zero. Give $U$
the value $(1+\sqrt5)/2$ for the plus sign. At two work modulo
$(4,f)$, lifting $x^2$ to the root
$2x+3x^2+2x^3$ by Hensel's lemma \cite[Ch.~II]{N}. Iteration of this substitution
gives Vandermonde $1\bmod4$, the plus sign.

The table gives floating-point values of
$\|A_\chi(T)\|_{\rm tr}$ in Theorem~\ref{tracecriterion},
with $u=1/128$ and $m=128L$. We used the original $w$,
without extra convolution.
\[
\begin{array}{rr|rrrr}
 T&L& U& U'& V& W\\\hline
 8&4 &1.108826&1.427109&1.636279&2.370257\\
 10&6&1.918520&2.055821&1.962871&2.798259\\
 12&8&2.666316&2.842692&2.484928&3.035350\\
 14&10&3.154287&3.381406&3.074882&3.362225\\
 16&9&3.259295&3.304134&3.103757&3.212010\\
 20&5&2.314208&2.099066&2.436314&2.676613\\\hline
 \multicolumn{2}{r|}{C_\chi}&6.280914&6.280914&6.025494&12.817248
\end{array}
\]
To reproduce the last line, put $a=w(0)$ and use the integral
for the digamma function to write the contribution per real
gamma factor of parity zero as
\[
 -(\log\pi+\gamma_{\rm E})a+
 \int_0^\infty\frac{a e^{-v}-e^{-v/4}w(v/2)}{1-e^{-v}}\,dv ,
\]
where $\gamma_{\rm E}$ is Euler's constant. This follows by
Fourier inversion, first truncating the integral away from zero
and then using the integrability of $\phi(y)\log(2+|y|)$.

The sieve through $2^{38}$ counted $10\,866\,266\,172$ primes.
For each class $C$ of the Frobenius power and each bin accumulate
\[
 \sum_{\substack{k/256\le j\log p<(k+1)/256\\
             p^j\le2^{38},\ p\ne P,\ \mathrm{Frob}_p^j\in C}}
 \frac{\log p}{p^{j/2}}\exp\!\big(\pm(j\log p-k/256)\big).
\]
Treat $P$ separately. These two sums suffice because
$w(v)=(e^{-|v|}-e^{|v|-1})/2$ on $[-1/2,1/2]$, and its
breakpoints after translation are mesh points.
An independent implementation of the quotient-ring arithmetic
agreed through $10^6$, with the special primes handled as above.
Direct summation at $t=0,1/16,\ldots,13-1/16$ agreed with the
grouped sums to within $6\cdot10^{-14}$ in the run.
These finite checks carry no error estimate for the limit.
In particular a value below $C_\chi$ at finite $T,m$ does
not exclude a pole.

\subsection*{Two zero estimates for the same quintic}

For the quintic field of Section~\ref{quintstart} we bound possible
zeros near the real axis. These bounds enter the signed explicit
formulas of Section~\ref{signedreal}.

Let $F$ be the quintic field and $K$ its splitting field.
Write $s=\sigma+i\gamma$ with $0<\sigma<1$.

\begin{theorem}\label{quinticstrip}
For $|\gamma|\le 11/100$ the following assertions hold unconditionally.
\begin{enumerate}
\item $L(s,V)$ has no zero or pole.
If $\gamma\ne0$ and $\sigma\ne1/2$, the same holds for
$L(s,U)$ and $L(s,U')$.
\item Away from $s=1/2$, every pole of $L(s,U)$ or $L(s,U')$
is simple. Neither function has a pole at real $s$ with
$|s-1/2|\ge21/50$. At $1/2$ a pole has order two if it occurs.
Every such pole requires a zero of $L(s,W)$ of at least the same order.
\end{enumerate}
If all strip zeros of $\zeta_K$ lie on the critical line,
all nontrivial irreducible Artin functions of $K/\Q$ are holomorphic
for $|\gamma|\le1/4$ and nonzero there for $|\gamma|\le1/5$.
\end{theorem}

\begin{proof}
Use the five characters
\[
 M=U+V+W,\quad M'=U'+V+W,\quad N=U+U',\quad
 T=N+V,\quad W.
\]
They are induced from nontrivial linear characters of
$C_5,C_5,D_{10},S_3,A_4$, respectively, by the restriction table.
Their completed Hecke functions are entire.
Include also $1+V$ and $1$, giving $\zeta_F$ and $\zeta_\Q$.
For $R$ in this order the degree $d$ and conductor exponent $k$ at $P$
are
\[
\begin{array}{c|rrrrrrr}
 R&M&M'&N&T&W&1+V&1\\ \hline
 d&12&12&6&10&5&5&1\\
 k&8&8&4&6&4&2&0
\end{array}
\]
Let $c_R(p,j)$ be the trace of the $j$-th Frobenius power on
inertia invariants, and $e_R=\mathbf{1}_{\{1+V,1\}}(R)$.
For the real even compactly supported tests $w$ below, $w(0)=1$, put
\[
 D_w(z)=\int_\R w(t)e^{zt}\,dt,\qquad
 A_w=-\log\pi-\gamma_{\rm E}
 +\int_0^\infty\frac{e^{-v}-e^{-v/4}w(v/2)}{1-e^{-v}}\,dv.
\]
The explicit formula with the preceding gamma integral gives
\begin{align}
 S_R(w)&:=\sum_\rho\Re D_w(\rho-1/2)\notag\\
 &=k\log P+dA_w+2e_RD_w(1/2)
 -2\sum_{p}\sum_{j\ge1}\frac{c_R(p,j)\log p}{p^{j/2}}w(j\log p).
 \label{quinticweil}
\end{align}
The sum counts zeros of the completion with multiplicity.
Piecewise integration by parts gives $D_w(z)=O((1+|\Im z|)^{-2})$
in each fixed vertical strip. Shift the contour as in
Theorem~\ref{tracecriterion}. Reality makes the two prime sums
equal, and the poles of the two completed zeta functions contribute
$e_R(D_w(1/2)+D_w(-1/2))$. No line hypothesis is needed.

\emph{Positivity on the strip.}
Take $B=20$, $u=|t|/B$, and
\[
 q(t)=2(1-u)_+^3-(1-2u)_+^3,\qquad
 w(t)=q(t)/\cosh(t/2).
\]
Direct integration with $g(t)=(1-2|t|/B)_+$ gives
\[
 q=\frac{g*g}{(g*g)(0)},\qquad
 \Re D_w(\pm1/2+iy)=\widehat q(y)
 =\frac{|\widehat g(y)|^2}{(g*g)(0)}\ge0
\]
for the Fourier kernel $e^{iyt}$. Quadratic decay and the harmonic
minimum principle on expanding rectangles give $\Re D_w(z)\ge0$
throughout $|\Re z|\le1/2$. Also $D_w(1/2)=3B/4$.
In $A_w$ one has $e^{-v/4}w(v/2)=2q(v/2)/(1+e^{v/2})$.
For $q=1$ the substitution $r=e^{-v/2}$ gives
\[
 2\int_0^1\frac{r-2/(1+r)}{1-r^2}\,dr
 =-2\int_0^1\frac{r+2}{(1+r)^2}\,dr=-2\log2-1.
\]
For the correction use $0\le1-q(t)\le6(t/B)^2$ and
$2/(1+e^{v/2})\le2e^{-v/2}$. Expanding $(1-e^{-v})^{-1}$
and integrating gives
\[
 A_w\le-\log\pi-\gamma_{\rm E}-2\log2-1+
 \frac6{B^2}\sum_{j\ge0}(j+1/2)^{-3}< -3.98186.
\]
The sum is below $8.42$ by keeping twenty terms and integrating
the decreasing summand from $19$.

The prime term subtracted in \eqref{quinticweil} is
$4\sum_{p,j}c_R(p,j)q(j\log p)\log p/(p^j+1)$.
Compute it through $p^j\le e^{14}$ and denote the partial sum by $J_R$.
For $x\ge e^{14}$ and $m=\lfloor x\rfloor$,
\[
 H(x):=\sum_{n\le x}\frac{\Lambda(n)}n
 \le\frac{\log(m!)+\psi(m)}m\le\log x+0.39,\qquad
 \psi(m)=\sum_{n\le m}\Lambda(n).
\]
Indeed use $\log(m!)=\sum_{n\le m}\Lambda(n)\lfloor m/n\rfloor
\le m\log m-m+1+\log m$ and iterate
\[
 \psi(m)-\psi(\lceil m/2\rceil)
 \le\log\binom m{\lfloor m/2\rfloor}\le m\log2
\]
to get $\psi(m)\le(2m+\lceil\log_2 m\rceil)\log2$.
The finite sum gives $H(e^{14})>13.41$.
Since $H(e^t)-H(e^{14})\le t-14+1$ for $t\ge14$,
partial summation with $c_R(p,j)\ge-C_R$ gives
\[
 S_R(w)\le k\log P+dA_w+\tfrac32 e_RB-J_R+
 4C_R\left(q(14)+\frac{(B-14)^4}{2B^3}\right).
\]
The last fraction is $\int_{14}^B q(t)\,dt$. Here are outward
roundings, using the unrounded intervals in the final line.
\[
\begin{array}{c|rrrrrrr}
 R&M&M'&N&T&W&1+V&1\\ \hline
 C_R&1.62&1.62&2&2&1&0&0\\
 J_R>&0.6005&-0.5936&4.9422&3.9253&-1.4507&24.6461&25.6630\\
 S_R(w)<&41.680&42.874&16.841&24.227&26.676&7.742&0.356
\end{array}
\]

For $|\gamma|\le11/100$, set $\delta=\sigma-1/2$ and
$f(t)=1-(11t/100)^2/2\le\cos(\gamma t)$.
Using $1\le 2(\cosh v-1)/v^2\le\cosh v$ with the continuous
value at zero gives
\begin{align*}
 \Re D_w(\delta+i\gamma)&\ge I_0+\delta^2 I_2,\\
 I_0&=2\int_0^B w(t)f(t)\,dt>5.40028,\\
 I_2&=\int_0^B t^2 f(t)
 \begin{cases}w(t)&f(t)\ge0,\\ q(t)&f(t)<0\end{cases}
 \,dt>6.659.
\end{align*}
For real $|\delta|\ge21/50$ one has in addition
\[
 D_w(\delta)\ge2\int_0^B w(t)
 \sum_{j=0}^3\frac{(21t/50)^{2j}}{(2j)!}\,dt>10.78.
\]
For these rational checks subdivide $[0,B]$ at multiples of $1/1000$.
Take $f$ at the right endpoint. For a nonnegative value take $w$
at the right endpoint and $t^2$ at the left.
For a negative value use $q(t)/(1+t^2/8)$ at the left for $I_0$,
and $q$ at the left and $t^2$ at the right for $I_2$.
These lower bounds also hold across a sign change.
In the last integral take $w$ at the right and the polynomial at the left.
Upper bounds for $\cosh(t/2)$ follow by the addition formulas
with $h=1/2000$, $\cosh h\le1+h^2/2+h^4$,
$\sinh h\le h+h^3/6+h^5$, rounding upwards at each step.

\emph{Counting orbits.}
All seven functions have real coefficients and are self-dual.
The two completed zetas have sign $+1$, hence even order at
the center. Elsewhere the orbit under conjugation and
reflection contains at least two points. Since
$\max(7.742,0.356)<2\cdot5.4$, both zetas have order zero,
so $a=a+z=0$. If $\gamma\delta\ne0$, each orbit has four points.
The bounds $16.841<4\cdot5.4$ and $42.874<8\cdot5.4$ give
\[
 \ord N=x+y=0,\qquad 0\le\ord M,\ord M'\le1 .
\]
Thus $2x=\ord M-\ord M'$ lies in $[-1,1]$. Integrality gives
$x=y=0$.

At any other point a pole of order $r$ for $U$ forces order
at least $2r$ for $M'$, and similarly for $U'$ and $M$.
With two orbit members this excludes $r\ge2$, and for real
$|\delta|\ge21/50$ it excludes even $r=1$ since $4\cdot10.78>42.874$.
At the center the bound gives $r\le3$. Both $U,U'$ have root number
$+1$. Indeed the archimedean action is trivial, the unramified
places have sign one, and at $P$ the local representation is
$1+\alpha+\bar\alpha$ with $\alpha$ of order three. The product of
the two normalized local Gauss sums is $\alpha(-1)=1$ \cite[Ch.~II, \S5]{Martinet}.
The functional equation thus makes $r$ even.
Finally $x=-r$ implies $t\ge r$ by $x+z+t\ge0$ and $z=0$,
and likewise for $y=-r$.

\emph{Assuming the line hypothesis.}
At a strip point off the line the order character restricts on every
cyclic subgroup to a genuine character of degree $\ord\zeta_K=0$,
so all orders vanish. Now put $b=14$, $w(t)=(1-|t|/b)_+$.
The normalized transform $D_w(iy)/b$ is
$\operatorname{sinc}^2(by/2)$, where $\operatorname{sinc}(v)=\sin(v)/v$
with value one at zero.
For the first five functions,
\[
 \frac{S_R(w)}b=\frac{b(k\log P+dA_w)-2B_R}{b^2},\qquad
 B_R=\sum_{p^j\le e^b}c_R(p,j)\frac{\log p}{p^{j/2}}(b-j\log p).
\]
Writing $\Psi=\Gamma'/\Gamma$ and using
$1-w(v/2)\le v/(2b)$ yields
\[
 A_w\le-\log\pi+\Psi(1/4)+\frac{\Psi'(1/4)}{2b}
 <-4.7577.
\]
Here $\Psi(1/4)=-\gamma_{\rm E}-\pi/2-3\log2$ and
$\Psi'(1/4)\le\sum_{j=0}^{999}(j+1/4)^{-2}+4/3997<17.2$.
The finite bounds are
\[
\begin{array}{c|rrrrr}
 R&M&M'&N&T&W\\ \hline
 B_R>&113.02213&116.96899&99.00723&113.66906&50.83012\\
 S_R(w)/b<&1.140&1.099&0.136&0.220&0.968
\end{array}
\]
A central zero contributes one per unit of multiplicity.
For $0<|\gamma|\le1/4$ the pair contributes
$2\operatorname{sinc}^2(7\gamma)>0.63$ per unit, and for
$0<|\gamma|\le1/5$ it contributes more than $0.99$.
Use monotonicity up to $\pi$ and the lower bound
$1-v^2/6+v^4/120-v^6/5040$ for $\operatorname{sinc}(v)$
at $v=7/4,7/5$.
Through height $1/4$ these estimates imply
\[
 \ord N=x+y=0,\qquad \ord T=x+y+z=0,\qquad
 \ord M,\ord M'\le1 .
\]
Thus $z=0$ and $x=y=0$ by the same parity argument.
Through height $1/5$ the inequality $0.968<0.99$ also gives $t=0$.
\end{proof}

\paragraph{Reproduction of the two bounds.}
Use integer inequalities at scale $S=10^{20}$, beginning with
the triangular calculation. Neither test requires the preceding
sieve through $2^{38}$.
The cutoff $\lfloor e^{14}\rfloor=1\,202\,604$ gives prime counts
\[
\begin{array}{c|rrrrrr}
 &P&1&2&3&5^+&5^-\\ \hline
 \#&1&1458&23481&31027&18483&18667
\end{array}
\]
using the Frobenius calculation above. On raising a five-cycle
to an exponent congruent to $2,3\bmod5$ interchange the classes.
The ramified coefficients are $4,4,2,4,1,3,1$.
For logarithms write $n=2^a u$, $1\le u<2$, and set $r=(u-1)/(u+1)$.
Then
\[
 0\le S\log u-\sum_{j=1,3,\ldots,43}\left\lfloor 2Sr^j/j\right\rfloor
 <22+\frac{2S\cdot9}{8\cdot45\cdot3^{45}}<23 .
\]
The same bound with $r=1/3$ gives $\log2$.
For square roots take the integer square root of $S^2 n$ and
its successor. Round each signed prime summand down using the
appropriate endpoints, since $q$ and the triangular weight decrease
on the positive axis. For the gamma bounds use
$\gamma_{\rm E}\ge\sum_{j=1}^{10000}1/j-\log10001$
and $\pi>3.1415$ by Machin's identity.

\subsection*{Isolating a pair of zeros by two signs}

A sign change for the degree-five factor $L(s,W)$ locates a zero.
The estimates of Theorem~\ref{quinticstrip} will bound the number
of further zeros. Normalize the completion by
\[
 X=P^2\pi^{-5/2},\qquad
 H(z)=\frac{\Lambda(1/2+z,W)}{X^{1/2}\Gamma(1/4)^5},
 \qquad \Lambda(s,W)=X^s\Gamma(s/2)^5 L(s,W).
\]
Since $\Ind_{D_{10}}^G1=1+W$, the completed function $\Lambda(s,W)$
is the ratio of the completed Dedekind zeta functions of $K^{D_{10}}$
and $\Q$. Their functional equations give sign $+1$, and induction
from $A_4$ gives entireness. Hence
\[
 H(-z)=H(z),\qquad H(\bar z)=\overline{H(z)},\qquad
 H(\R\cup i\R)\subseteq\R .
\]
The Euler products give $H(x)>0$ for $x>1/2$, and the ratio of
residues at $s=1$ gives $H(1/2)>0$.

\begin{proposition}\label{quinticWpair}
Suppose
\begin{equation}\label{quinticWsigns}
 H(239i/1000)>0,\qquad H(6i/25)<0 .
\end{equation}
In $0<\Re s<1$, $|\Im s|\le6/25$, the only zeros of $L(s,W)$
are a simple pair $1/2\pm i\tau$ with
$239/1000<\tau<6/25$. All irreducible Artin functions of
$K/\Q$ are holomorphic in this rectangle except possibly at this pair,
where only $U,U'$ can have poles, necessarily simple.
In particular they are all holomorphic through height $239/1000$
in the open strip. No critical-line hypothesis is needed.
\end{proposition}
\begin{proof}
Return to the test $w(t)=q(t)/\cosh(t/2)$ with $B=20$ in
\eqref{quinticweil}. For $d=|\sigma-1/2|\le1/2$, $|\gamma|\le1/4$,
\begin{equation}\label{quinticWkernel}
 \Re D_w(d+i\gamma)
 =2\int_0^{20} q(t)R(d,t)\cos(\gamma t)\,dt>4.58,\qquad
 R(d,t)=\frac{\cosh(dt)}{\cosh(t/2)} .
\end{equation}
Here are details of the rational lower sum.
For $t\in[a,b]$ of mesh $1/100$ use
\[
 f_b=
 \begin{cases}
 \displaystyle\sum_{j=0}^{7}\frac{(-1)^j(b/4)^{2j}}{(2j)!},
      & b/4\le3.14,\\
 -1, & b/4>3.14 .
 \end{cases}
\]
Monotonicity and the alternating remainder give $\cos(\gamma t)\ge f_b$.
Since $d\tanh(dt)\le\tfrac12\tanh(t/2)$, $R$ increases in $d$ and
decreases in $t$. On each $d$-interval $[l,r]$ of length $1/200$ use
\[
 q(t)R(d,t)\cos(\gamma t)\ge
 \begin{cases}
 q(b)R(l,b)f_b,& f_b\ge0,\\
 q(a)R(r,a)f_b,& f_b<0 .
 \end{cases}
\]
In the successive ten intervals for $d$ of length $1/20$,
the minima of the lower sums, including the factor two and
rounded down in millionths, are
\[
\begin{array}{rrrrr}
4581444&4597398&4646420&4726911&4835450\\
4965192&5102935&5223831&5211513&4859481 .
\end{array}
\]
Round $f_b$ down at scale $10^{18}$ before testing its sign.
For the hyperbolic functions use the addition formulas
at step $h=1/20000$, with lower
bounds $1+h^2/2$, $h+h^3/6$ and upper bounds obtained by adding
$h^4$, $h^5$, respectively. Round outwards at the same scale,
using the upper bound for the ratio when the coefficient is negative.
This proves \eqref{quinticWkernel}.

Since $\max(7.742,0.356)<2\cdot4.58$, the orbit count of
Theorem~\ref{quinticstrip} gives $a=z=0$ throughout the rectangle.
For $W$ the total multiplicity is even and at most four, since
$26.676<6\cdot4.58$. Put $2m=\ord_0 H$ and let $r,n(u)$ be the numbers of zeros of
$H$ on $(0,\infty)$ and $i(0,u)$, respectively, counted with
multiplicity. For $u>0$ with $H(iu)\ne0$,
\[
 \operatorname{sgn} H(iu)=(-1)^{r+m+n(u)} .
\]
Indeed each positive real zero changes the sign according to its
multiplicity on moving from $1/2$ towards zero, and the factor
$z^{2m}$ contributes $(-1)^m$ on turning to the imaginary axis.
The signs in \eqref{quinticWsigns} and the multiplicity bound give
\[
 0<n(6/25)-n(239/1000),\qquad
 r+m+n(6/25)\in(2\mathbb Z+1)\cap[1,2]=\{1\}.
\]
Thus $r=m=0$ and $n(6/25)=1$. Any zero off both axes
would add four to the two zeros already counted. This proves
uniqueness and simplicity through height $6/25$.
Finally $x+z+t,y+z+t\ge0$ and $z=0$ give $x,y\ge-t$.
Here $t=0$ except at the pair, where $t=1$.
\end{proof}

\subsection*{A finite sum for the two signs}

To determine the two signs in Proposition~\ref{quinticWpair},
we group the coefficients of $L(s,W)=\sum a_n n^{-s}$ into short
intervals and retain four moments per interval.
Set $N_0=2^{36}$ and $B_0=2^{18}$. For $1\le n<N_0$ put
\[
 j=\max(0,\lfloor\log_2 n\rfloor-12),\qquad
 q=\lfloor n/2^j\rfloor,\qquad b=2^j q,\qquad d=n-b.
\]
Each interval $I_b=[b,b+2^j)$ has either $d=0$ throughout the
integer points or $q\ge4096$, so $0\le d/b<1/4096$. Form
\[
 A_{b,r}=\sum_{n\in I_b}a_n(n-b)^r\quad(0\le r\le3),\qquad
 m_b=\sum_{n\in I_b}|a_n|,\qquad
 \mathcal M_{\rm abs}=\sum_b m_b b^{-3/4}.
\]
Put
\begin{align*}
 G(s)&=X^s\left(\frac{\Gamma(1/4+s/2)}{\Gamma(1/4)}\right)^5,
 &K_y(s)&=\frac1{s-iy}+\frac1{s+iy},\\
 D_3(s)&=\sum_b b^{-1/2-s}\sum_{r=0}^3
 \binom{-1/2-s}{r}\frac{A_{b,r}}{b^r},
 &s_k&=\tfrac14+ikh,\qquad h=1/64.
\end{align*}

\begin{lemma}\label{quinticWerror}
If $\mathcal M_{\rm abs}<1000$, then for every real $y$,
\[
 \left|H(iy)-\frac{h}{2\pi}
 \sum_{|k|\le1024}G(s_k)D_3(s_k)K_y(s_k)\right|<10^{-9}.
\]
\end{lemma}
\begin{proof}
Write $\mu=\mathcal M_{\rm abs}$.
Since $H$ is entire and even, shifting the integral of
$H(s)/(s-iy)$ from $c=35/2$ to $-c$ and reflecting gives
\[
 H(iy)=\frac1{2\pi i}\int_{(c)}G(s)L(1/2+s,W)K_y(s)\,ds.
\]
The horizontal integrals vanish by the polynomial growth of the
Hecke function in fixed vertical strips and gamma decay.
For $s=\sigma+it$ with $\sigma>0$ we have $|K_y(s)|\le2/\sigma$.
In Euler's integral rotate the ray through
$\operatorname{sgn}(t)\theta$. Taking absolute values gives
\[
 |\Gamma(a+it/2)|\le\Gamma(a)(\cos\theta)^{-a}e^{-\theta|t|/2}
 \qquad(a>0,\ 0<\theta<\pi/2).
\]
Also $X<280000000$, $\Gamma(1/4)>\int_0^1(1-v)v^{-3/4}dv=16/5$
and $\Gamma(3/8)\le8/3$ by recurrence and log convexity on $[1,2]$.

\emph{The coefficient tail.}
Since $|a_n|\le d_5(n)$ by the local parameters, where $d_5$ is
the fivefold divisor function,
\[
 \sum_{n\ge N_0}|a_n|n^{-18}\le N_0^{-84/5}\zeta(6/5)^5
 \le N_0^{-84/5}6^5.
\]
Keep this part on the initial line. The gamma argument has real
part $9$. Taking $\theta=1/5$, $\cos\theta\ge49/50$ gives decay
$e^{-|t|/2}$ from the five factors. The error is below
\[
 \left(\frac{280000000}{N_0}\right)^{35/2}N_0^{7/10}6^5
 \left(\frac{40320}{3}\right)^5
 (50/49)^{45}\frac4{35}\frac23<4\cdot10^{-11}.
\]

\emph{The integral and its samples.}
For $D(s)=\sum_{n<N_0}a_n n^{-1/2-s}$ move the contour in
the integral of $G(s)D(s)K_y(s)$ to $\sigma=1/4$. Write
$A(t)=G(s)D(s)K_y(s)$ with $s=1/4+it$. The strip
$|\Im t|\le0.16$ corresponds to $0.09\le\sigma\le0.41$.
There $|D(s)|\le N_0^{0.16}\mu<60\mu$.
Using $\theta=1$, $\cos1>1/2$ and
$\Gamma(a)\le\Gamma(1/4)$ for $1/4\le a\le1$ gives
\[
 |A(t)|\le3000\cdot5\cdot23\cdot60\mu\,
 e^{-5|\Re t|/2}
\]
since $X^{0.41}<3000$ and $2^{5(1/4+0.41/2)}<5$.
Periodize $A$ with period $h$. Shifting the Fourier integral
for mode $\ell\ne0$ to $\Im t=-0.16\operatorname{sgn}\ell$
gives a factor $e^{-2\pi|\ell|\,0.16/h}$ for the kernel
$e^{-2\pi i\ell t/h}$. The Fourier series converges absolutely.
Evaluating at zero and summing the geometric series gives
\[
 \left|\frac1{2\pi}\int_\R A(t)\,dt-
 \frac h{2\pi}\sum_{k\in\mathbb Z}A(kh)\right|
 \le\frac{2\cdot3000\cdot5\cdot23\cdot60\mu}
 {e^{2\pi\,0.16/h}-1}\frac{4/5}{2\pi}<10^{-17}.
\]
For real $t$, the sharper estimate
\[
 |G(1/4+it)|\le130\cdot2^{15/8}(5/6)^5 e^{-5|t|/2}
 <130\cdot1.6\,e^{-5|t|/2}
\]
follows from the preceding gamma bounds. Thus omitting $|kh|>16$
contributes at most
\[
 130\cdot1.6\cdot8\mu\,\frac{(4/5)e^{-40}}{2\pi}<1.2\cdot10^{-12}
\]
by integral comparison.

\emph{The cubic approximation.}
At the retained samples put $\lambda=3/4+it$.
Taylor's integral remainder and $|(1+v)^{-\lambda-4}|\le1$ for
$v\ge0$ give
\[
 \left|n^{-\lambda}-b^{-\lambda}
 \sum_{r=0}^3\binom{-\lambda}{r}(d/b)^r\right|
 \le\frac{b^{-3/4}}{4096^4}\,P_4(t),\qquad
 P_4(t)=\frac1{24}\prod_{r=0}^3|3/4+r+it|.
\]
Here $P_4(0)<0.57$ and for $t\ge0$
\[
 (\log P_4)'(t)=\sum_{r=0}^3\frac{t}{(3/4+r)^2+t^2}
 \le\sum_{r=0}^3\frac1{2(3/4+r)}<1.3 .
\]
Thus $P_4(t)\le0.57 e^{1.3|t|}$. After gamma decay,
$h\sum_{k\in\mathbb Z}e^{-1.2|kh|}\le h+5/3$.
The resulting error from replacing $D$ by $D_3$ is at most
\[
 \frac{130\cdot1.6\cdot8\cdot0.57}{2\pi\,4096^4}
 (h+5/3)\mu <9.5\cdot10^{-13}\mu .
\]
Since $\mu<1000$, the four errors sum to less than
$4\cdot10^{-11}+10^{-17}+1.2\cdot10^{-12}+9.5\cdot10^{-10}<10^{-9}$.
\end{proof}

\paragraph{Exact computation of the moments.}
For $p=P$ and for unramified Frobenius orders $1,2,3,5$,
respectively, the local series $\sum_{e\ge0}a_{p^e}u^e$ are
\[
 (1-u)^{-1},\qquad (1-u)^{-5},\qquad
 (1-u)^{-1}(1-u^2)^{-2},\qquad
 (1-u)(1-u^3)^{-2},\qquad (1-u^5)^{-1}.
\]
Indeed at $P$ the fixed space is a trivial line. Elsewhere
the permutation action on the six cosets of $D_{10}$ has cycles
of lengths $1^6,1^2 2^2,3^2,1\,5$, respectively, by the traces
of $1+W$ and the prime orders. Remove one trivial summand.
In particular the two five-cycle classes require no distinction.

Use the preceding Frobenius calculation to compute the local factors.
For each prime $p<B_0$ list the pairs $(p^e,a_{p^e})$ with
$e\ge1$, $p^e<N_0$ and $a_{p^e}\ne0$.
Discard empty lists and order the lists by their smallest power.
Beginning with $(1,1)$, multiply recursively by a pair from
any later list, retaining only products $n<N_0$. At each visit
add $a_n d^r$ and $|a_n|$ to the appropriate sums and retain a
copy of $(n,a_n)$ if $n<B_0$.

Unique factorization and multiplicativity give exactly one visit
to each nonzero coefficient supported on primes below $B_0$.
For all other coefficients,
\[
 p\mid n,\quad B_0\le p,\quad n<N_0=B_0^2
 \quad\Longrightarrow\quad n=mp,\quad m<B_0,\quad a_n=a_m a_p .
\]
In particular $p$ is unique and has exponent one.
Sieve $B_0\le p<N_0$ in blocks of length $B_0$, striking multiples
of primes below $B_0$ from their squares onwards. For each
surviving prime with $a_p\ne0$ add the contributions of
$(mp,a_m a_p)$ from the saved pairs with $mp<N_0$.

For each occupied bin record the index $i=4096j+q$, the four
moments and $m_b$. Recover
\[
 j=\max(0,\lfloor i/4096\rfloor-1),\qquad b=2^j(i-4096j).
\]
The checks $|a_n|,m_b<2^{48}$ and $d<2^{24}$ give
$\sum_{n\in I_b}|a_n|d^r<2^{120}$ for $0\le r\le3$, so all partial sums fit
in signed 128-bit arithmetic. The recursive coefficient product
fits even before the check since $e\le35$ and
$|a_{p^e}|\le\binom{39}4$.

At odd unramified $p$, store a residue $v$ as $Rv\bmod p$ with
$R=2^{64}$. For $0\le x<Rp$ take $m\equiv-xp^{-1}\pmod R$,
$0\le m<R$. Then
\[
 y=(x+mp)/R\in\mathbb Z,\qquad y\equiv xR^{-1}\pmod p,\qquad
 0\le y<2p .
\]
Thus one subtraction of $p$ suffices. To check the range of $x$,
in a polynomial product
the four coefficients reduced in descending degrees $8,7,6,5$
are bounded in absolute value by $1,2,22,43$ times $p^2$,
using $x^5=19x^3+x^2-25x+9$ in the polynomial variable.
Thus each remaining coefficient is below
$(5+25(1+2+22+43))p^2$ in absolute value.
Adding $2^{16}p^2$ makes it nonnegative and below $Rp$ since
$p<2^{36}$. The substitution matrix products have entries below
$5p^2$. These bounds also keep $x+mp$ within unsigned 128 bits.

\paragraph{Evaluation.}
Check that the cutoff and the final sieve endpoint both
equal $2^{36}$. Evaluate $\mathcal M_{\rm abs}$ and the finite
sum of Lemma~\ref{quinticWerror} with $144$-bit ball arithmetic.
For each $b$ advance $b^{-ikh}$ by multiplication by
$b^{-ih}$, recomputing the phase directly every sixteen steps.
Conjugation combines the terms at $k$ and $-k$, with $k=0$
counted once. The radius of the resulting ball is additional to
the analytic error in the lemma.

\subsection*{An integral test for the two monomial functions}

For the two induced characters $R=W,N$ of Section~\ref{quintstart},
we estimate the integral uniformly on $|\Re z|\le1/2$ under the
moment bounds of Lemma~\ref{quinticboxerror}. Write $d=5,6$,
respectively, and keep $P=69457$. The inducing characters are
a nontrivial cubic character of $A_4$ for $W$ and the sign of
$D_{10}$ for $N$.
The identities
\[
 W=\Ind_{D_{10}}^{A_5}1-1,\qquad
 N=\Ind_{C_5}^{A_5}1-\Ind_{D_{10}}^{A_5}1
\]
give sign $+1$ by the functional equations of the corresponding
Dedekind zeta functions. All real parities are zero and the
conductor is $P^4$ in both cases. Thus the normalized completions
\[
 X=P^2/\pi^{d/2},\qquad
 G(s)=X^s\left(\frac{\Gamma(1/4+s/2)}{\Gamma(1/4)}\right)^d,
 \qquad H_R(z)=G(z)L(1/2+z,R)
\]
are even and entire. The rectangle to be tested, in the original
and shifted coordinates, is
\[
 0.520<\Re s<1,\quad 0.180<\Im s<1.600,\qquad
 z=s-\tfrac12,\quad
 0.020<\Re z<0.500,\quad 0.180<\Im z<1.600 .
\]
The normalizing factors are regular and nonzero on its closure.

\paragraph{Coefficient data.}
For $L(s,R)=\sum a_n n^{-s}$ use $N_0=2^{36}$ and the intervals
$I_b=[b,b+w_b)$, moments $A_{b,r}$ and absolute sums $m_b$
of the calculation of Lemma~\ref{quinticWerror}, now for either
$R$. The local series for $N$, at $P$ and at unramified orders
$1,2,3,5$ in that order, are
\[
 (1-u)^{-2},\quad (1-u)^{-6},\quad
 \frac{(1-u)^2}{(1-u^2)^4},\quad
 (1-u^3)^{-2},\quad
 \frac1{(1-u)(1-u^5)} .
\]
At $P$ the invariants of $N=U+U'$ are two trivial lines.
At unramified primes of orders two, three and five the eigenvalue
multisets are respectively
\[
 \{1,1,-1,-1,-1,-1\},\qquad
 \{\xi:\xi^3=1\}\sqcup\{\xi:\xi^3=1\},\qquad
 \{\xi:\xi^5=1\}\sqcup\{1\}.
\]
For $N$ use these series with the same enumeration and
modular arithmetic as for $W$. The local coefficient bound for
$e\le35$ is now $\binom{40}{5}$, so the same signed 128-bit
bounds apply. Require the full cutoff and completed sieve
endpoint $N_0$ for both $W$ and $N$. Put
\[
 \mu=\sum_b m_b b^{-5/4},\qquad
 \mu_w=\sum_{w_b>1}m_b b^{-5/4}.
\]

\paragraph{The finite sum.}
For each $b$ put
\[
 l=2^{\max(0,\lfloor\log_2 b\rfloor-3)},\qquad
 m=l\lfloor b/l\rfloor+\lfloor l/2\rfloor .
\]
Check $16(|b-m|+w_b-1)\le m$ on each occupied interval.
For $0\le j\le34$ form the integers
\[
 C_{m,j}=\sum_{b\mapsto m}
 \sum_{r=0}^{\min(3,j)}\binom jr(b-m)^{j-r}A_{b,r}.
\]
Use $h=1/64$, $s_k=3/4+ikh$ and the functions
\begin{align*}
 \widetilde D(s)&=\sum_m m^{-1/2-s}
       \sum_{j=0}^{34}\binom{-1/2-s}{j}\frac{C_{m,j}}{m^j},
 &K_z(s)&=\frac1{s-z}+\frac1{s+z},\\
 B_k&=\frac{h}{2\pi}G(s_k)\widetilde D(s_k),
 &Q(z)&=\sum_{|k|\le1280}B_k K_z(s_k).
\end{align*}

\begin{lemma}\label{quinticboxerror}
If $\mu<50$ and $\mu_w<5$, then uniformly for $|\Re z|\le1/2$,
\[
 |H_R(z)-Q(z)|<3\cdot10^{-10}+8\cdot10^{-9}\mu_w .
\]
\end{lemma}
\begin{proof}
At $\sigma=\Re s>1/2$ we have $|K_z(s)|\le2/(\sigma-1/2)$.
Shift the integral of $H_R(s)/(s-z)$ from $c_0=35/2$ to $-c_0$
and reflect as in Lemma~\ref{quinticWerror}. This gives
\[
 H_R(z)=\frac1{2\pi i}\int_{(c_0)}
 G(s)L(1/2+s,R)K_z(s)\,ds .
\]
We use the same gamma estimate
\[
 |\Gamma(a+it/2)|\le
 \Gamma(a)(\cos\theta)^{-a}e^{-\theta |t|/2}
 \quad(a>0,\ 0<\theta<\pi/2),\qquad \Gamma(1/4)>16/5 .
\]

\emph{Tail.}
Write $X_5=280000000$, $X_6=156000000$, so $X<X_d$.
On the initial line use $|a_n|\le d_d(n)$, the $d$-fold divisor
function, and
$\sum_{n\ge N_0}|a_n|n^{-18}\le N_0^{-84/5}6^d$
by comparison with $\zeta(6/5)^d$. The gamma argument has
real part nine. Taking $\theta=1/5$, $\cos\theta\ge49/50$,
bounds the tail contribution by
\[
 \left(\frac{X_d}{N_0}\right)^{35/2} N_0^{7/10}6^d
 \left(\frac{40320}{3}\right)^d
 (50/49)^{9d}\frac2{17}\frac{10}{\pi d}
 <2\cdot10^{-10}.
\]

\emph{Quadrature.}
Shift the finite polynomial $D(s)=\sum_{n<N_0}a_n n^{-1/2-s}$
with the weights to $s=3/4+it$. In $|\Im t|\le0.18$ we have
$0.57\le\Re s\le0.93$, $|K_z(s)|<29$ and
$|D(s)|\le N_0^{0.18}\mu<90\cdot50$. Taking $\theta=1$,
$\cos1>1/2$, and using log convexity of gamma on $[1/4,1]$,
we get $|G(s)|\le280000000\cdot64e^{-5|\Re t|/2}$.
Moving the nonconstant Fourier integrals of the periodization
with period $h$ to the two edges as in
Lemma~\ref{quinticWerror} bounds the infinite trapezoid error by
\[
 \frac{2\cdot280000000\cdot64\cdot29\cdot90\cdot50}
 {e^{2\pi\,0.18/h}-1}\frac{0.8}{2\pi}<10^{-15}.
\]
For real $t$, $2^{5/8}\Gamma(5/8)/\Gamma(1/4)<0.8$ by
$\Gamma(5/8)\le8/5$. Thus
$|G(3/4+it)|\le(2200000/3)e^{-2.5|t|}$.
Omitting $|kh|>20$ contributes at most
\[
 \frac{2200000\cdot8\cdot50}{3}\frac{0.8 e^{-50}}{2\pi}
 <10^{-14}
\]
by integral comparison.

\emph{Local and grouped Taylor expansions.}
At the retained samples put $\lambda=5/4+it$.
The cubic at $b$ for $n^{-\lambda}$ has error at most
\[
 \frac{b^{-5/4}}{4096^4}
 \frac{\prod_{r=0}^3|\lambda+r|}{24}
 \le\frac{b^{-5/4}}{4096^4}\,1.63e^{0.9|t|}.
\]
Indeed $(n-b)/b<1/4096$, the integral remainder uses
$|(1+v)^{-\lambda-4}|\le1$ for $v\ge0$, and the logarithmic
derivative of the product for $t\ge0$ is bounded by
$\sum_{r=0}^3(2(5/4+r))^{-1}<0.9$. Only $w_b>1$ contributes.
The resulting error is at most
\[
 \frac{2200000\cdot8\cdot1.63}{3\cdot4096^4\cdot2\pi}
 (h+2/1.6)\mu_w<8\cdot10^{-9}\mu_w
\]
when $\mu_w>0$, and zero otherwise.

In the binomial series at $m$ expand
$((b-m)+(n-b))^j$ through degree three in $n-b$.
For each $0\le r\le3$ the coefficient summed over $j$ is
\[
 \sum_{j\ge r}m^{-\lambda-j}\binom{-\lambda}{j}
                  \binom jr(b-m)^{j-r}
 =\binom{-\lambda}{r}b^{-\lambda-r}
\]
by local absolute convergence. Thus the full series gives the
cubic at $b$. The radius check permits bounding
the absolute sum at each order by restoring all powers in the
binomial expansion with absolute values. For $|t|\le20$,
\[
 \left|\binom{-\lambda}j\right|
 \le(j+1)\prod_{r=1}^j(1+400/r^2)^{1/2}
 \le(j+1)e^{10\pi}<(j+1)5\cdot10^{13}.
\]
The first inequality uses $(r+1/4)/r\le(r+1)/r$.
For the second, monotonicity and integration by parts give
\[
 \frac12\sum_{r=1}^j\log(1+400/r^2)
 \le\frac12\int_0^\infty\log(1+400/x^2)\,dx
 =\int_0^\infty\frac{400}{x^2+400}\,dx=10\pi .
\]
Since $(b/m)^{5/4}<2$ and
$\sum_{j\ge35}(j+1)16^{-j}<40/16^{35}$, the additional
quadrature error is bounded by
\[
 \frac{2200000\cdot8}{3}\frac{h+0.8}{2\pi}
 \,2\mu\cdot5\cdot10^{13}\frac{40}{16^{35}}<2\cdot10^{-19}.
\]
Adding the bounds proves the lemma.
\end{proof}

\paragraph{Implementation and winding.}
For each of $W,N$ use the complete moment sums at cutoff
$2^{36}$. To compute $\widetilde D(s_k)$ combine the integer
polynomials
\[
 \sum_{j=0}^{34}(-1)^j C_{m,j}(4m)^{34-j}\frac{34!}{j!}
                 \prod_{r=0}^{j-1}(5+4r+4x).
\]
Evaluate at $x=ikh$ by two real Horner evaluations at $-(kh)^2$
for the even and odd parts, multiplying the latter by $ikh$.
Multiply the result by $m^{-5/4-ikh}/((4m)^{34}34!)$.
Recompute the phase directly every sixteen steps.
For $k>0$ conjugate the pair $(s_k,B_k)$ to obtain
$(s_{-k},B_{-k})$, keeping $z$ fixed. The term at zero occurs
once. All nonintegral evaluations use 144-bit ball arithmetic.

Traverse the shifted rectangle counterclockwise from the
lower left corner $0.020+0.180i$. Take eight equal segments
on each horizontal side and $26$ on each vertical side.
Their half-lengths are less than $1/32$.
Require $2\sum_{k=0}^{1280}|B_k|<10^9$.
On a segment of midpoint $z_0$ use the polynomial
\[
 T(u)=\sum_{j=0}^{23} c_j u^j,\qquad
 c_j=\sum_{|k|\le1280} B_k
 \left((s_k-z_0)^{-j-1}+(-1)^j(s_k+z_0)^{-j-1}\right).
\]
Since $|s_k\pm z_0|\ge1/4$ and $|u|<1/32$, both geometric
series have ratio in modulus below $1/8$. Therefore
\[
 |Q(z_0+u)-T(u)|\le
 8\cdot10^9\frac{8^{-24}}{1-1/8}<2\cdot10^{-12}.
\]
By Lemma~\ref{quinticboxerror} the allowance
$\varepsilon=(1+3\mu_w)10^{-8}$ covers the total analytic
error relative to $H_R(z_0+u)$. Ball enclosures of the
quantities evaluated are retained in addition.

For a subsegment in the $u$ coordinate with midpoint $v$
and half-length $r$ require
\[
 |T(v)|>\varepsilon+
 \sum_{j=1}^{23}|c_j|\big((|v|+r)^j-|v|^j\big).
\]
If the strict inequality is not certified, bisect and test
both halves, requiring success by depth fifteen.
For $|u-v|\le r$ the binomial theorem gives
\[
 |T(u)-T(v)|\le\sum_{j=1}^{23}|c_j|
                         \big((|v|+r)^j-|v|^j\big).
\]
Thus the disk centered at $T(v)$ with radius the right side of
the acceptance test contains the true image and avoids zero.
Use $Q$ at the original segment endpoints and $T$ at the interior
subdivision points. The geometric remainder places both endpoints
of each chord in the same disk as the corresponding image arc.
Adjacent chords agree at the common endpoint, including at the
original joins and at closure. Straight-line interpolation on
each subsegment therefore gives a homotopy of closed curves in
$\mathbb C\setminus\{0\}$.

For consecutive vertices $a,b$ the argument change on the
chord is $\Im\log(b/a)$ on the principal branch, since the
chord lies in a disk avoiding zero. Sum these increments with
their ball enclosures. If the total lies strictly in
$(-\pi,\pi)$, the winding is zero. By the argument principle
this certifies absence of zeros of $L(s,R)$ in the rectangle
and on its boundary.

\subsection*{The quintic Dedekind zeta function in a disc}

Since $L(s,V)=\zeta_F(s)/\zeta_{\Q}(s)$, the contribution of $V$ in
Section~\ref{signedreal} requires a zero count for $\zeta_F$. We approximate the completion after removing its
poles and compare the resulting entire function with an integer
polynomial on the boundary.

\begin{proposition}\label{quinticFdisc}
For the quintic field $F$ of discriminant $69457^2$, the completed
Dedekind zeta function has exactly eight zeros in $|s-1/2|\le9/5$.
All eight are simple and on the critical line. In particular
$\zeta_F(s)\ne0$ for $0<\Re s<1$, $\Re s\ne1/2$ and
$|\Im s|\le1.72$.
\end{proposition}
\begin{proof}
Set $X_F=69457/\pi^{5/2}<4000$, $r=81/25$ and $u=z^2/r$.
Write
\[
 G_F(s)=X_F^s
 \left(\frac{\Gamma(1/4+s/2)}{\Gamma(1/4)}\right)^5,\qquad
 J(u)=(z^2-1/4)G_F(z)\zeta_F(1/2+z).
\]
The factor $z^2-1/4$ cancels the two simple poles, leaving
nonzero values at $z=\pm1/2$. The functional equation gives
evenness in $z$, so $J$ is entire in $u$ and real on the real axis.
We construct an integer polynomial $P_F$ such that
\begin{equation}\label{quinticFapprox}
 \sup_{|u|\le1}|J(u)-10^{-11}P_F(u)|<10^{-8}.
\end{equation}

\emph{The integral.}
For $|u|\le1$ put $K_z(s)=(s-z)^{-1}+(s+z)^{-1}$.
Shifting the integral with kernel $(s-z)^{-1}$ from $c=35/2$
to $-c$ and reflecting gives
\[
 J(u)=\frac1{2\pi i}\int_{(c)}
 (s^2-1/4)G_F(s)\zeta_F(1/2+s)K_z(s)\,ds.
\]
The gamma factors give exponential decay against polynomial growth
in fixed strips. Write $\zeta_F(s)=\sum a_n n^{-s}$ for $\Re s>1$
and $N_F=10^6$. Since $0\le a_n\le d_5(n)$,
\[
 \sum_{n\ge N_F}a_n n^{-18}
 \le N_F^{-84/5}\zeta(6/5)^5\le N_F^{-84/5}6^5.
\]
For $a>0$ and $0<\theta<\pi/2$ rotation of Euler's integral gives
\[
 |\Gamma(a+it/2)|\le\Gamma(a)(\cos\theta)^{-a}e^{-\theta|t|/2}.
\]
Take $\theta=1/5$, so $\cos\theta\ge49/50$.
On $\Re s=c$ the gamma argument has real part $9$,
$|K_z(s)|\le1/7$ and $|s^2-1/4|\le307+t^2$ with $t=\Im s$.
Since $\Gamma(1/4)>\int_0^1(1-v)v^{-3/4}\,dv=16/5$ and
$\int_0^\infty(307+t^2)e^{-t/2}\,dt=630$,
the coefficient tail contributes less than
\[
 (4000/N_F)^{35/2}N_F^{7/10}6^5
 (40320/3)^5(50/49)^{45}\frac{630}{21}<5\cdot10^{-12}.
\]

\emph{Quadrature.}
Move the integral with $D(s)=\sum_{n<N_F}a_n n^{-1/2-s}$
in place of $\zeta_F(1/2+s)$ to $\Re s=5/2$.
In $2\le\Re s\le3$ one has
\[
 |D(s)|\le\zeta(2)^5\le32,\quad |K_z(s)|\le10,\quad
 |s^2-1/4|\le10+t^2,\quad |G_F(s)|\le2\cdot4000^3 e^{-5|t|/2}.
\]
Indeed take $\theta=1$ and use $\cos1>1/2$, $\Gamma(a)\le1$
for $1\le a\le2$ and $(2^{7/4}/(16/5))^5<2$.
As $(10+t^2)e^{-|t|/2}\le10$, the absolute integrand is below
$5\cdot10^{14}e^{-2|t|}$ on the strip.

Set $h=1/20$, $s_k=5/2+ikh$. Periodize the integrand on the middle
line with period $h$ in $t$. Moving the integral for Fourier mode
$\ell\ne0$ to the appropriate edge of the strip gives the decay
factor $e^{-\pi|\ell|/h}$. Hence the Fourier series converges
absolutely and evaluation at zero bounds the trapezoid error by
\[
 \frac{10^{15}}{\exp(20\pi)-1}<2\cdot10^{-12}.
\]
Omitting $|k|>560$ contributes at most $5\cdot10^{14}e^{-56}/6<10^{-10}$
by integral comparison. Expand
$K_z(s)=(2/s)/(1-ru/s^2)$ through degree $90$ in $u$.
The remainder $K_z(s)(ru/s^2)^{91}$ contributes at most
\[
 5\cdot10^{14}\frac{1+h}{6}(4r/25)^{91}<10^{-10},
 \qquad h\sum_{k\in\mathbb Z}e^{-2|kh|}\le h+1.
\]

\emph{Coefficients.}
At unramified primes of orders $1,2,3,5$ the residue degrees in $F$
are $(1,1,1,1,1)$, $(1,2,2)$, $(1,1,3)$ and $(5)$ respectively.
At $69457$ there are three primes of degree one.
Starting with $a_1=1$ and zeros elsewhere, for each occurrence
of a residue degree $e$ above $p$ perform
\[
 a_{p^e m}\ \longleftarrow\ a_{p^e m}+a_m
 \qquad(1\le m<N_F/p^e)
\]
in increasing order of $m$. This multiplies the current series by
$(1-p^{-es})^{-1}$ up to the cutoff.
The resulting $158367$ nonzero coefficients have sum $593384$.

For $1\le n<N_F$ put
\[
 j=\max(0,\lfloor\log_2 n\rfloor-5),\quad
 b=2^j\lfloor n/2^j\rfloor,\quad
 0\le(n-b)/b<1/32 .
\]
For each of the $432$ contributing groups compute the integer moments
\[
 A_{b,l}=\sum_{b\le n<\min(b+2^j,N_F)}a_n(n-b)^l,\qquad 0\le l\le27 .
\]
Put
\[
 \widetilde D(s)=\sum_b b^{-1/2-s}
 \sum_{l=0}^{27}\binom{-1/2-s}{l}\frac{A_{b,l}}{b^l}.
\]
At the retained samples $|1/2+s_k+l|<42$ for $0\le l\le27$.
Taylor's integral remainder gives
\[
 |D(s_k)-\widetilde D(s_k)|\le
 \frac{(42/32)^{28}}{28!}(33/32)^3\zeta(3)^5
 \le32\frac{(42/32)^{28}}{28!}.
\]
The truncated kernel is bounded by $(4/5)/(1-4r/25)<2$.
On the middle line $|G_F(s)|\le4000^3e^{-5|t|/2}$ by the same
rotation with $a=3/2$. Thus this replacement contributes at most
\[
 4000^3\cdot10\cdot32\cdot2\frac{(42/32)^{28}}{28!}<10^{-10}.
\]

\emph{Rounding the coefficients.}
Compute the polynomial
\[
 \frac h{2\pi}\sum_{|k|\le560}
 (s_k^2-1/4)G_F(s_k)\widetilde D(s_k)
 \frac2{s_k}\sum_{l=0}^{90}\left(\frac{ru}{s_k^2}\right)^l .
\]
Pair opposite samples by conjugation. For each degree $0\le i\le90$
choose $p_i\in\mathbb Z$ within one unit of the real coefficient
multiplied by $10^{11}$. On $|u|\le1$ the rounding error is at most
$91\cdot10^{-11}$, which together with the analytic bounds proves
\eqref{quinticFapprox}. We obtain $P_F(u)=\sum_{i=0}^{31}p_i u^i$
with $p_i=0$ for $32\le i\le90$ and the following lower coefficients.
\[
\begin{array}{r|rrrr}
 i&p_i&p_{i+1}&p_{i+2}&p_{i+3}\\ \hline
 0&22026734409&545950576853&4691505527481&21390569053491\\
 4&61769711507465&124774177715013&187969973836485&220840918794366\\
 8&209113858843944&163655273771496&107980856890925&61039278928866\\
 12&29955472883128&12905702069095&4927691201429&1681172479560\\
 16&516157247604&143507247938&36332899582&8418109190\\
 20&1792885139&352421333&64169896&10859456\\
 24&1713243&252687&34932&4537\\
 28&555&64&7&1
\end{array}
\]

\emph{Boundary modulus and count.}
For $x=1+\cos\theta$ and $n=31$, form
\[
 C(x)=|P_F(e^{i\theta})|^2
 =\sum_{i=0}^n p_i^2+
 2\sum_{j=1}^n T_j(x-1)\sum_{i=0}^{n-j}p_i p_{i+j}
 =\sum_{j=0}^n c_j x^j ,
\]
where $T_j$ are the Chebyshev polynomials of the first kind.
Integer multiplication gives
\[
 c_0=13017047899229284,\qquad
 \sum_{j=0}^k2^j c_j\binom{n-j}{k-j}\ge c_0\binom nk
 \qquad(0\le k\le n).
\]
Hence by coefficientwise comparison, for $t\ge0$,
\[
 (1+t)^n C\!\left(\frac{2t}{1+t}\right)\ge c_0(1+t)^n .
\]
This gives $C(x)\ge c_0$ on $[0,2)$ and at $2$ by continuity.
Thus $|10^{-11}P_F|\ge10^{-11}\sqrt{c_0}>10^{-3}$ on the unit circle.

For a real integer polynomial $P$ of degree $d>0$ put
$P^*(u)=u^dP(1/u)$. Choose $S=P$ or $P^*$ so that
$a=S(0)$ has larger modulus than the leading coefficient $b$.
For the displayed data all comparisons in the recursion are strict.
Divide $aS-bS^*$ by the positive gcd of its coefficients to obtain
a polynomial $Q$ of smaller degree. On $|u|=1$,
$|bS^*|=|b||S|<|aS|$. Hence $Q$ is nonzero on the circle
and Rouch\'e's theorem gives the same interior count for $S,Q$.
Writing $\nu$ for this count with multiplicity, we have
\[
 \nu(P)=\begin{cases}
 \nu(Q),&S=P,\\
 d-\nu(Q),&S=P^* .
 \end{cases}
\]
Recursion to a constant gives $\nu(P_F)=4$, hence $\nu(J)=4$
by \eqref{quinticFapprox} and Rouch\'e's theorem.
Finally
\[
\begin{array}{c|rrrrr}
 u&0&-1/5&-2/5&-3/5&-1\\ \hline
 \lfloor 10^{-5}P_F(u)\rfloor&220267&-20592&3408&-1969&1140
\end{array}
\]
so the uniform approximation gives alternating signs for $J$.
The four intervening intervals thus contain one simple negative
root each. Each root $u$ gives $z=\pm i\sqrt{-ru}$, both simple.
The last assertion follows from $1/4+1.72^2<81/25$.
\end{proof}

\paragraph{Reproducing the integer enclosures.}
Compute the Frobenius classes of all $78\,498$ primes below $10^6$.
The codes are $0$ for $69457$, the orders for cycles of orders
$1,2,3$, and $5,7$ for the two five-cycle classes, which are
interchangeable in this calculation. Determine the orders by
the quintic Frobenius substitution above.

Represent a complex disc by integers $(a,b,R)$ with
centre $(a+ib)/S$ and radius $R/S$, $S=10^{75}$.
For a product of discs with centres $v,w$ and radii $r,t$ use
$|v|t+|w|r+rt$, bounding moduli by sums of coordinate moduli.
For reciprocals use $r/(m(m-r))$ with
$m=\max(|\Re v|,|\Im v|)>r$. When flooring both coordinates and
the radius in scaled units add three units to the radius since
$1+\sqrt2<3$. Positive fourth roots use two successive integer
square roots at both endpoints, rounding the upper endpoint up.

Machin's identity uses sixty terms for each arctangent, with one
unit per floor and one for the alternating remainder.
For logarithms use binary reduction and
$2\operatorname{arctanh}((x-1)/(x+1))$ through odd degree $175$,
with remaining error below $4(0.34)^{177}<S^{-1}$.
The phases $e^{i\theta}$ for $|\theta|<2$ use degree $74$ with
remainder bounded by $9\cdot2^{75}/75!<S^{-1}$, then integer
powers for successive samples.

At $w=1/4$ and $w=3/2+ik/40$ compute
\[
 g(w)=128^{-w}\Gamma(w)=\int_0^\infty v^{w-1}e^{-128v}\,dv
 =\sum_{j=0}^{600}\frac{(-128)^j}{j!(w+j)}+E,\qquad
 |E|<3\cdot10^{-54}.
\]
Indeed the integrated remainder on $[0,1]$ is bounded by
$128^{601}/601!$ and the tail by
$\int_1^\infty v e^{-128v}\,dv<2e^{-128}$.
Round each coordinate of each rational summand with error less than $1/S$, adding
$1202/S$ to the radius. With $g$ replacing $\Gamma$ in the
ratio use $X_0=69457(128/\pi)^{5/2}$ in place of $X_F$,
so $X_0^{5/2}=(69457^{10}(128/\pi)^{25})^{1/4}$.

\subsection*{A common pair of zeros and a larger interval}

Under the line hypothesis we use the tests of
Theorem~\ref{quinticstrip} to force a common simple pair for
$W,M,M'$.

\begin{theorem}\label{quinticshifted}
For the same quintic suppose that all strip zeros of $\zeta_K$
lie on the critical line. In $0<\Re s<1$ the three functions for
$U,U',V$ have neither zeros nor poles for $|\Im s|\le3/8$.
The entire function for $W$ has no zero for $|\Im s|\le21/100$
in the strip, and has a simple zero at $1/2+i\tau$ for some
\[
 21/100<\tau<57/200.
\]
\end{theorem}

\begin{proof}
As in Theorem~\ref{quinticstrip}, off the line all orders vanish.
For $R=M,M',N,T,W$ write $\nu_R$ for the positive symmetric counting
measure of the ordinates of zeros of the completion, with multiplicity.
For a real vector $q$ of length $n$ put
\[
 h(u)=\operatorname{sinc}(u/2),\qquad
 Q_q(u)=\sum_{j=0}^{n-1}q_j e^{i(j-(n-1)/2)u},\qquad
 I_R(q)=\int h^2|Q_q|^2\,d\nu_R .
\]
Use the following vectors, where the entries given are the first
$\lceil n/2\rceil$ and $q_{n-1-j}=\epsilon q_j$.
\[
 \begin{array}{c|rc|r}
 q&n&\epsilon&\text{initial entries}\\ \hline
 A&17&+1&16,36,57,77,90,97,100,100,99\\
 B&17&+1&13,32,53,71,84,93,98,100,100\\
 C&17&-1&-67,-98,-100,-90,-80,-65,-41,-13,0\\
 D&16&+1&14,33,52,68,81,92,98,100
 \end{array}
\]
The finite calculation below gives $I_R(q)<H_R(q)$ for
the following entries, together with three bounds for $W$.
\[
\begin{array}{c|rrrr}
 H_R(q)& N&T&M&M'\\ \hline
 A&26076&34811& &\\
 B& & &1400184&1420763\\
 C& & &3704377&4012501
\end{array}
\]
\begin{align}
 \int\operatorname{sinc}^2(17u/2)\,d\nu_W(u)&<0.599,\notag\\
 \int h^4|Q_D|^2\,d\nu_W&>1327817,\qquad
 \int u^2h^4|Q_D|^2\,d\nu_W<106231. \label{quinticmoments}
\end{align}
The alternating series through degree ten gives
$2\operatorname{sinc}^2(1.785)>0.599$. By monotonicity up to $\pi$,
the first bound excludes every pair through height $0.210$, and
a central zero alone would contribute at least one.
The other two bounds force a pair at $\pm\tau$ since
\[
 \inf_{u\in\operatorname{supp}\nu_W}u^2
 \le\frac{\int u^2h^4|Q_D|^2\,d\nu_W}{\int h^4|Q_D|^2\,d\nu_W}
 <\frac{106231}{1327817}<0.285^2 .
\]
Hence $0.210<\tau<0.285$.

For the first three vectors a pair of zeros at $\pm u$, $u>0$,
contributes per unit of multiplicity the following fraction of
the upper bound, with half the stated fraction at the center.
\[
 \begin{array}{c|c|c|c}
 q&R&u&2h(u)^2|Q_q(u)|^2/H_R(q)\\ \hline
 A&N,T &[0,0.375]&>5\\
 B&M,M' &[0,0.285]&>0.523\\
 C&M,M' &[0.210,0.285]&>0.410\\
 C&M,M' &[0.285,0.375]&>0.303
 \end{array}
\]
For $A,B$, the cosine sums decrease since $8u<\pi$ throughout,
and each is positive at its right endpoint. For $C$, $|Q_C(u)|$
is a positive linear combination of $\sin(ju)$, $1\le j\le8$.
It is concave there, as is $h(u)=\int_0^1\cos(uv/2)\,dv$.
Their product is log-concave and hence bounded below by its
smaller endpoint value. At each endpoint use
$h(u)\ge1-u^2/24$ and ten Taylor terms per sine or cosine.
The total error for $Q_q$ is at most $1700\cdot3^{20}/20!<0.0001$.

Thus $N,T$ have order zero through height $3/8$, whence
\[
 x+y=z=0,\qquad \ord M=t+x,\qquad \ord M'=t-x,
 \qquad t=\ord W.
\]
At the center $t=0$ and $t\pm x\ge0$ give $x=0$.
For $0<|u|\le0.285$ the $B$ bound gives
\[
 t+x,t-x\in\{0,1\}\quad\Longrightarrow\quad x=0 .
\]
In particular the pair at $\pm\tau$ is simple for $W,M,M'$.
For $0.285<|u|\le0.375$, if $x\ne0$ then $t\ge|x|$ and
$\max(t+x,t-x)\ge2$. The pair at $\pm\tau$ and the pair at
$\pm u$ would together contribute to the corresponding $C$ integral
more than
\[
 (0.410+2\cdot0.303)H_R(C)>H_R(C).
\]
This proves the assertions subject to the finite bounds.

\emph{Evaluation of the integrals.}
For $1\le j\le17$ take $f_{j,r}(v)=(j-|v|)_+^r/r!$, $r=1,3$.
Write $Y_R(j),Z_R(j)$ for the sums of their respective transforms
over $\nu_R$, extend evenly in $j$, and set both values to zero
at $j=0$. Direct integration gives
\[
 D_{f_{j,1}}(iu)=\frac{2(1-\cos ju)}{u^2},\qquad
 D_{f_{j,3}}(iu)=\frac{j^2}{u^2}+\frac{2(\cos ju-1)}{u^4}
\]
with continuous values at zero. Put $\Delta g(j)=g(j-1)-2g(j)+g(j+1)$
and $[g]_q=\sum_{a,b=0}^{n-1}q_aq_b g(a-b)$.
Since $\Delta\cos(ju)=-4\sin^2(u/2)\cos(ju)$ and
$|Q_q(u)|^2=[j\mapsto\cos(ju)]_q$, taking differences gives
\begin{align*}
 I_R(q)&=\tfrac12[\Delta Y_R]_q,&
 \int\operatorname{sinc}^2(17u/2)\,d\nu_W&=Y_W(17)/17^2,\\
 \int h^4|Q_D|^2\,d\nu_W&=\tfrac12[\Delta^2 Z_W]_D,&
 \int u^2h^4|Q_D|^2\,d\nu_W&=-\tfrac12[\Delta^2 Y_W]_D .
\end{align*}
Apply \eqref{quinticweil} to $f/f(0)$ and multiply by $f(0)$.
For $f=f_{j,r}$ the result is
\[
 k f(0)\log P+d\mathcal A(f)
 -2\sum_{p^m\le e^j}c_R(p,m)\frac{\log p}{p^{m/2}}f(m\log p),
\]
where, with $a_n=n+1/4$,
\begin{align*}
 \mathcal A(f)
 &=f(0)(-\log\pi+\Psi(1/4))
 +\sum_{\ell=1}^r\frac{(-1)^{\ell+1}j^{r-\ell}}
 {2^\ell(r-\ell)!}\sum_{n\ge0}a_n^{-\ell-1}
 -\frac1{2^r}\sum_{n\ge0}\frac{e^{-2ja_n}}{a_n^{r+1}} .
\end{align*}
Indeed expand $(1-e^{-v})^{-1}$ in the integral of
$e^{-v/4}(f(0)-f(v/2))/(1-e^{-v})$ and integrate the polynomial
on $[0,2j]$ and the constant on $[2j,\infty)$ separately.

\emph{Finite sums and rounding.}
For $n=p^m\le\lfloor e^{17}\rfloor=24\,154\,952$ put
$l=\lceil\log n\rceil$. Group by $l$ and the class of the
$m$-th Frobenius power, keeping $P$ separate. Sum within each group
\[
 \frac{\log p}{\sqrt n}(l-\log n)^i,\qquad 0\le i\le3.
\]
For $l\le j$ use
\[
 f_{j,r}(\log n)=\frac1{r!}
   \sum_{i=0}^r\binom ri(j-l)^{r-i}(l-\log n)^i .
\]
Multiply the resulting sum for each group by its common factor
$-2c_R(p,m)$.

Here are error bounds for reproducing the inequalities.
At scale $S=10^{18}$ use the preceding logarithm series,
rounding down the argument $v\le1/3$, its square, and the
successive odd powers after each multiplication.
The scaled square error is below two and each scaled odd-power
error below four by $1+2+4/9<4$. Thus the scaled error per
logarithm of a mantissa is below $22\cdot9+1<200$.
As $m(1+\lfloor\log_2 p\rfloor)\le48$, the scaled error for
$\log n$ is below $10^4$. Check the cutoff and
the next integer above each computed logarithm with a margin
of $10^6$ scaled units. Use integer squaring to determine
$\lfloor10^{15}\sqrt n\rfloor$. Since $\log p/\sqrt n\le1$,
the scaled error after division is below $12000$.
Each further multiplication by $l-\log n$ adds at most $10001$.
Hence $10^{-13}$ bounds the absolute error of each moment summand.
There are fewer than $e^l$ summands for fixed $l$.

For $\sum a_n^{-s}$, $s=2,3,4$, take $n<1000$ and use
Euler--Maclaurin through $B_4$ at $a=1000.25$ for the tail,
\[
 \frac{a^{1-s}}{s-1}+\frac{a^{-s}}2+
 \frac{s a^{-s-1}}{12}-\frac{s(s+1)(s+2)a^{-s-3}}{720}.
\]
The $B_6$ term and its periodic Bernoulli remainder together
are bounded by $2s(s+1)\cdots(s+4)a^{-s-5}/30240<6\cdot10^{-23}$.
Truncate the exponential sum at $n=39$ with error below $10^{-34}$.
Use Machin's formula through forty terms and Euler--Maclaurin
through $B_8$ for the harmonic number at $1000$ to obtain
$\pi,\gamma_{\rm E}$ within $10^{-28}$.
At $55$ decimal digits the rounding errors contribute less
than $10^6\cdot10^{-42}\cdot10^{12}=10^{-24}$ per entry.
Here there are fewer than $10^6$ operations on normalized
quantities of modulus below $10^{12}$, and each rounding
error is amplified by less than $10^{12}$.
Using $2|c_R|\le24$, allow the following error for each entry,
including $10^{-13}$ for constants and arithmetic,
\[
 10^{-13}\left(1+\frac{24}{r!}
       \sum_{l=1}^j e^l(j-l+1)^r\right).
\]
Propagating this bound by absolute values through the displayed
differences and quadratic forms gives the table of $H_R(q)$
and \eqref{quinticmoments}.
\end{proof}

\subsection*{A finite region for a second zero}

We use a linear combination of the cubic tests of
Theorem~\ref{quinticshifted} without a line hypothesis.
On $|\Re z|\le1/2$ the transform has nonnegative real part except
possibly in four bounded rectangles away from the line. A pole of
$L(s,U)$ or $L(s,U')$ in the open strip with $|\Im s|\le6/25$
forces a zero in one of them. Symmetry reduces the search to one rectangle.

\begin{proposition}\label{quinticbox}
For the same quintic, suppose $L(s,U)$ or $L(s,U')$ has a pole in
the open strip with $|\Im s|\le6/25$. Then at least one of
\[
 L(s,N),\qquad \zeta_F(s),\qquad L(s,W)
\]
has a zero in the rectangle
\[
 \mathcal B=\{s:0.535<\Re s<1,\quad 0.180<\Im s<1.180\}.
\]
\end{proposition}
\begin{proof}
Write $u=\gamma+i\delta$ with $\delta=1/2-\sigma$, so
$iu=s-1/2$. Set
\[
 f(v)=\frac16\sum_{j=1}^{17} b_j(j-|v|)_+^3,\qquad
 c=\sum_{j=1}^{17}b_j j^2,\qquad
 A(u)=2\sum_{j=1}^{17}b_j(\cos(ju)-1).
\]
The entries of $10^{13}b$, listed from left to right and then downwards, are
\[
\begin{array}{rrr}
 758566343000&-202527834000&109954835000\\
 -4971799620&-14156821700&-19514815700\\
 7936859630&8623062980&-535896857\\
 -10298086200&-8711324300&-2706100000\\
 2747776530&3961375350&2943388350\\
 1263422830&395102973&
\end{array}
\]
The transform formulas in Theorem~\ref{quinticshifted} give
\[
 G(u)=D_f(iu)=\frac{c}{u^2}+\frac{A(u)}{u^4},\qquad
 G(0)=\frac1{12}\sum_j b_j j^4 .
\]
For $R=M,M'$ the arithmetic side of the cubic formula remains
valid. Indeed
\eqref{quinticweil} applies separately to each normalized cubic
test, before taking the linear combination. Summing over the
zeros of the completion with multiplicity gives
\begin{equation}\label{quinticboxmass}
 \sum_{\rho\ {\rm of}\ M}\Re G(u_\rho)<3.681,\qquad
 \sum_{\rho\ {\rm of}\ M'}\Re G(u_\rho)<3.815 .
\end{equation}
In particular these are signed sums. We verify below, for
$|\delta|\le1/2$, that
\begin{align}
 \Re G(u)&\ge0
 &&\text{if }|\delta|\le0.035\ \text{or }|\gamma|\notin(0.180,1.180),
 \label{quinticboxpositive}\\
 G(\gamma)&>0.996 && (|\gamma|\le0.240),\notag\\
 G(i\delta)&>1.8,\notag\\
 \Re G(u)&>0.69 && (|\gamma|\le0.180),\notag\\
 \Re G(u)&>0.89 && (|\gamma|\le0.240,\ |\delta|\le0.035).\notag
\end{align}

Suppose the three functions have no zeros in $\mathcal B$.
The identities $M+M'=N+2V+2W$ and $1+V=\Ind_{A_4}^{A_5}1$ give
\[
 L(s,M)L(s,M')\zeta_{\Q}(s)^2
   =L(s,N)\zeta_F(s)^2 L(s,W)^2 .
\]
All factors are holomorphic in the open strip. Since the right
side never vanishes in $\mathcal B$, neither $M$ nor $M'$ has
a zero there. Conjugation and reflection in the critical line
exclude zeros in the other three rectangles. Thus
\eqref{quinticboxpositive} makes every term in
\eqref{quinticboxmass} nonnegative.

A pole of order $r$ for $U$ forces order at least $2r$ for $M'$
by $2U=M+N-M'$, and similarly for $U'$ and $M$. On the critical
line away from the center, the conjugate pair therefore contributes
more than $4\cdot0.996$. On the real axis away from the center
the reflected pair contributes more than $4\cdot1.8$.
At the center $r$ is even by the root number computation in
Theorem~\ref{quinticstrip}, giving the same lower bound.
In the remaining case the orbit has four members, all outside
the four rectangles. If $|\gamma|>0.180$ then $|\delta|\le0.035$,
so the lower bound $0.89$ applies. In both cases the orbit
contributes more than $8\cdot0.69$.
Each conclusion contradicts \eqref{quinticboxmass}.
In particular, even without zero exclusions, a pole on the line at
$0<|\gamma|\le0.240$ requires negative terms of total absolute
value exceeding $4\cdot0.996-3.815>0.16$ in one of the two sums.

\emph{Verification of the bounds.}
Use the preceding sums over prime powers through $e^{17}$.
For \eqref{quinticboxmass}
multiply the cubic arithmetic values at $j$ by $b_j$, adding
their error bounds with coefficients $|b_j|$. This gives upper
bounds $3.68013$ and $3.81457$, respectively.
The real part of $G$ is even in both coordinates. The following
are lower bounds on meshes of step $0.001$, including both
endpoints, before interpolation.
\[
\begin{array}{ccc}
 \gamma&\delta&\Re G(u)>\\ \hline
 {}[0,1.180]&0&0.0022\\
 {}[0,0.240]&0&0.997\\
 {}[0,1.180]&0.035&0.00053\\
 1.180&[0,0.5]&0.00185\\
 {}[1.180,9]&0.5&0.00015\\
 0.180&[0,0.5]&0.76\\
 {}[0,0.180]&0.5&0.76\\
 0&[0,0.5]&1.922\\
 {}[0,0.240]&0.035&0.994\\
 0.240&[0,0.035]&0.994
\end{array}
\]

At scale $10^{60}$ the mesh points and $u^2,u^4$ are exact.
For $|u|\le9.02$ use the cosine polynomial of degree $100$,
with error at most $e^{9.02}9.02^{102}/102!<10^{-58}$.
In Horner evaluation round both coordinates down after
multiplication and division. Each step introduces error at most
$4\cdot10^{-60}$, so the sum propagated to the cosine is at most
$4\cdot10^{-60}\sum_{k\ge0}|u|^{2k}/(2k)!$.
Use $\cos((j+1)u)=2\cos(u)\cos(ju)-\cos((j-1)u)$.
Since $|\cos u|\le\cosh(1/2)$ and $|\cos(ju)|<5000$, each step
multiplies the larger of the previous two errors by at most four
and adds at most $10^4$ times the initial cosine error plus
$4\cdot10^{-60}$ for rounding.
As $|u|\ge0.001$ away from zero and $\sum|b_j|<1$,
the final error is below $10^{-25}$. Evaluate the center separately.

The linear interpolation error on each segment is bounded by
$10^{-6}\sup |G''|/8$. Differentiating the integral twice gives
\[
 |G''(u)|\le\frac1{180}\sum_j |b_j|j^6 e^{j|\delta|},
\]
below $500000$ throughout and below $150$ for $|\delta|\le0.035$.
Summing absolute values with $|\sin(ju)|,|\cos(ju)|\le\cosh(j/2)$
gives $|A|<3$, $|A'|<33$, $|A''|<454$, and $0.055<c<0.057$.
Thus for $|u|\ge1.180$ we have
\[
 |G''(u)|\le\frac{6c+454}{|u|^4}
          +\frac{264}{|u|^5}+\frac{60}{|u|^6}<400.
\]
For $\gamma\ge9$ we have
\[
 \Re G(u)\ge\frac{c(\gamma^2-\delta^2)-|A(u)|}{|u|^4}>0
\]
since $c(\gamma^2-\delta^2)>3$. Apply the harmonic minimum principle
to the interpolated boundary
bounds, first on $[1.180,9]\times[-0.5,0.5]$, then on
\[
 {}[-0.180,0.180]\times[-0.5,0.5],\qquad
 {}[-1.180,1.180]\times[-0.035,0.035].
\]
Finally use $[-0.240,0.240]\times[-0.035,0.035]$ for the
last lower bound. This proves \eqref{quinticboxpositive}
and the remaining estimates.
\end{proof}

\begin{corollary}\label{quinticboxextended}
Suppose $L(s,W)$ has a zero at $1/2+i\tau$ with $0<\tau\le6/25$.
If any of the functions of the quintic example for $U,U',V$
has a zero or a pole in the open strip through height $3/8$, then at least
one of $L(s,N),\zeta_F(s),L(s,W)$ has a zero in
\[
 0.520<\Re s<1,\qquad 0.180<\Im s<1.600 .
\]
\end{corollary}
\begin{proof}
Assume that this rectangle contains no such zero.
With $u$ as in Proposition~\ref{quinticbox}, take
\begin{align*}
 f(v)&=\sum_{j=1}^{17}\bigl(b_j f_{j,3}(v)+l_j f_{j,1}(v)\bigr),
 &G(u)&=D_f(iu)=A(u)/u^2+B(u)/u^4,\\
 A(u)&=\sum_j\{b_j j^2+2l_j(1-\cos ju)\},
 &B(u)&=2\sum_j b_j(\cos ju-1).
\end{align*}
For each half of the table concatenate the triples from top to
bottom, ending with the last pair, to obtain $17$ entries.
{\small\setlength{\arraycolsep}{3pt}
\[
\begin{array}{rrr|rrr}
 \multicolumn{3}{c|}{10^{14}b}&\multicolumn{3}{c}{10^{14}l}\\ \hline
 -465277806845&475867663292&155517250971&-367707626694&-30343752812&49816446355\\
 -117488413119&-43502735144&35005707907&17582048307&3245133492&2453548428\\
 -2205048494&-27780865284&-11606639352&809579395&-424586554&-51989889\\
 -15039933635&-33969178489&-26984095082&-95464768&-652472905&-611299016\\
 2883507318&22513270414&20438495627&-5478217&375116782&326438686\\
 9377915559&2205500075&&132705797&25635306&
\end{array}
\]
}

For $R=M,M',N,T,W$ respectively, the arithmetic upper bounds for
$\sum_{\rho\ {\rm of}\ R}\Re G(u_\rho)$ are
\[
 1.846,\quad 1.930,\quad 0.236,\quad 0.324,\quad 1.682.
\]
Use both arrays as before, weighting the errors by the absolute
coefficients. The product identity of Proposition~\ref{quinticbox}
excludes zeros of $M,M'$ in the rectangle. Since
$2T=N+M+M'-2W$, we also have
\[
 2\ord T=\ord N+\ord M+\ord M'-2\ord W=0 .
\]
Symmetry gives the same exclusions on all four rectangles.

The estimates below give $\Re G\ge0$ outside the four rectangles,
$G(0)>1.15$ and $G(\gamma)>0.597$ for $|\gamma|\le0.240$.
Moreover $\Re G>0.197$ there through height $3/8$.
Indeed for $|\delta|\le0.020$ use the rectangle of half-width
$0.375$ in $\gamma$. Otherwise it suffices to use
$|\gamma|\le0.180$, where the last two mesh bounds give
$0.279-78000\cdot10^{-6}/8>0.269$.

Thus $N,T$ have no zeros through this height, since a noncentral
orbit contributes at least $2\cdot0.197>0.324$. It follows that
\[
 x+y=z=0,\qquad \ord M=t+x,\qquad \ord M'=t-x,\qquad t=\ord W.
\]
Both orders are nonnegative. At the given pair $t\ge1$ and
$4\cdot0.597>1.930$ excludes multiplicity two for either function.
Hence $t=1$ and $x=0$ there. At any other point $x\ne0$ would give
$\max(t+x,t-x)\ge2$. Including the given pair, the contribution to
one of the two sums would exceed
\[
 2\cdot0.597+4\cdot0.197>1.930
\]
away from the center and $2\cdot0.597+2\cdot1.15$ at the center.
Thus $x=y=z=0$.

\emph{Verification.}
For $|u|\le10.02$ the cosine remainder is below $10^{-54}$,
so the error after the recurrence and division is still below
$10^{-25}$. Here are mesh lower bounds before interpolation.
\[
 \begin{array}{ccc}
 \gamma&\delta&\Re G(u)>\\ \hline
 {}[0,1.600]&0.020&0.00018\\
 1.600&[0,0.5]&0.00016\\
 {}[1.600,10]&0.5&0.000008\\
 {}[0,0.240]&0&0.5977\\
 {}[0,0.375]&0.020&0.1984\\
 0.375&[0,0.020]&0.1984\\
 0.180&[0,0.5]&0.279\\
 {}[0,0.180]&0.5&0.279
 \end{array}
\]
The integral bound for $|G''|$ is now
$\sum_j (|b_j|j^6/180+|l_j|j^4/6)e^{j|\delta|}$,
below $78000$ throughout and below $60$ for $|\delta|\le0.020$.
Absolute summation gives
\[
 (|A|,|A'|,|A''|)<(0.057,0.312,4.2),\qquad
 (|B|,|B'|,|B''|)<(1.35,18.4,269)
\]
componentwise, using $\cosh(j/2)$ as before.
For $|u|\ge1.600$ this gives
\[
 |G''|\le \frac{4.2}{|u|^2}+\frac{4\cdot0.312}{|u|^3}
 +\frac{6\cdot0.057+269}{|u|^4}+\frac{8\cdot18.4}{|u|^5}
 +\frac{20\cdot1.35}{|u|^6}<60.
\]
In particular the interpolation error on the third line
is below $0.0000075$.

For $\gamma\ge10$ and $\delta=1/2$ put $v=10/\gamma$,
$w=v/10$ and $z=\theta+i/2$ where $\theta=\gamma\bmod 2\pi$.
Then $|u|^8\Re G(u)/\gamma^6$ is the polynomial in $v$
\[
 \Re\left\{A(z)(1-iw/2)^2(1+w^2/4)^2+
                 B(z)w^2(1-iw/2)^4\right\}=\sum_{j=0}^6 a_j v^j.
\]
For $\theta=0,0.001,\ldots,6.284$ direct evaluation gives
\[
 d_k=\sum_{j=0}^k a_j\binom{k}{j}\big/\binom{6}{j}>0.00059
 \qquad(0\le k\le6).
\]
The bounds on $A'',B''$ give
$|d_k''|\le4.2(1.05)^2(1.0025)^2+269(0.01)(1.05)^4<9$,
so $d_k>0$ throughout the period.
The polynomial equals $\sum_{k=0}^6 d_k\binom6k v^k(1-v)^{6-k}$
and is positive on $[0,1]$.
The bound $G(u)=O(|\gamma|^{-2})$ is uniform for
$|\delta|\le1/2$. Apply the harmonic minimum principle
on $[1.600,L]\times[-0.5,0.5]$ and let $L\to\infty$,
then apply it to the remaining rectangles. This proves
the stated inequalities.
\end{proof}

\subsection*{The first zero of the quintic quotient}

Corollary~\ref{quinticboxextended} and additional sign checks for
$W,N$ give control up to height $0.496811$, just below the first zero
of $L(s,V)$.

\begin{corollary}\label{quinticsign497}
Suppose $L(s,W)$ and $L(s,N)$ have no zeros in
\[
 0.520<\Re s<1,\qquad 0.180<\Im s<1.600 .
\]
For the normalized completions of Lemma~\ref{quinticboxerror},
suppose also that
\begin{equation}\label{quinticWfour}
 \begin{array}{c|rrrr}
 v&0.239&0.240&0.375&0.497\\ \hline
 \operatorname{sgn} H_W(iv)&+&-&+&+
 \end{array}
\end{equation}
Then every nontrivial irreducible Artin function of the quintic
example is holomorphic in the open strip through height $0.496811$.
The only zeros of $L(s,W)$ in the open strip through height $0.497$ are two simple
pairs on the line, with positive ordinates in $(0.239,0.240)$
and $(0.240,0.375)$, respectively.

If in addition
\begin{equation}\label{quinticNthree}
 \begin{array}{c|rrr}
 v&0.460&0.462&0.497\\ \hline
 \operatorname{sgn} H_N(iv)&+&-&-
 \end{array}
\end{equation}
then through height $0.496811$ exactly one of $L(s,U),L(s,U')$
has a simple pair of line zeros with positive ordinate in
$(0.460,0.462)$. Neither has any other zero there.
\end{corollary}

\begin{proof}
By Proposition~\ref{quinticFdisc} the rectangle is also free
of zeros of $\zeta_F$. Since $H_W$ is real on the imaginary axis,
the first two signs in \eqref{quinticWfour} give the pair required
in Corollary~\ref{quinticboxextended}. Thus $x=y=z=0$ through
height $0.375$.

Use the transform $G$ in the proof of that corollary and write
$u=\gamma+i\delta$, $\delta=1/2-\sigma$. All terms in the two
sums below are nonnegative by the rectangle exclusions and symmetry,
and the arithmetic bounds are
\[
 \sum_{\rho\ {\rm of}\ W}\Re G(u_\rho)<1.682,\qquad
 \sum_{\rho\ {\rm of}\ N}\Re G(u_\rho)<0.236.
\]
On the same mesh of step $0.001$ the following lower bounds hold
on the union of the two edges
$[0,b]\times\{0.020\}$ and $\{b\}\times[0,0.020]$.
\[
 \begin{array}{c|rrr}
 b&0.460&0.462&0.497\\ \hline
 \Re G(u)>&0.06223&0.06014&0.03055
 \end{array}
\]
The interpolation loss is at most $60\cdot10^{-6}/8$.
By symmetry and the harmonic minimum principle the lower bounds
$0.062,0.060,0.030$, respectively, hold on
$|\gamma|\le b$, $|\delta|\le0.020$. They also hold at the
remaining possible zeros through these heights, since for
$|\gamma|\le0.180$ the earlier lower bound is $0.269$.
On $\delta=0$ the mesh minima through $0.375$ and $0.462$
exceed $0.20111$ and $0.06243$, giving the respective lower
bounds $0.201$ and $0.062$ after interpolation.

The first three signs in \eqref{quinticWfour} give two pairs
contributing more than
\[
 2(0.597+0.201)=1.596 .
\]
This leaves less than $1.682-1.596=0.086$, whereas any further
zero through $0.375$ contributes more than $0.197$.
For $0.375<|\gamma|\le0.497$ an off-line orbit has four members.
On the line, the equal endpoint signs give even total multiplicity
at positive ordinates in this interval. In either case any extra
zeros, including conjugates, would contribute more than
$4\cdot0.030=0.120$. The two pairs are therefore simple and exhaust
the zeros of $W$ through $0.497$.

For $V$ evaluate the polynomial of \eqref{quinticFapprox} at
$v=-25\gamma^2/81$. Exact rational arithmetic gives
\[
 \begin{array}{c|rr}
 \gamma&0.496811&0.496812\\ \hline
 \lfloor 10^{-2}P_F(v)\rfloor &222&-123
 \end{array}
\]
so $J(v)$ changes sign, since the error in $10^9J(v)$ is below
$10$. This is the unique root in $(-1/5,0)$ by the four isolating
intervals of Proposition~\ref{quinticFdisc}. Thus the first positive
ordinate of a strip zero of $\zeta_F$ lies strictly between these
two heights. For $1/2\le\sigma<1$ and $|\gamma|\le0.497$,
Euler summation gives
\[
 \left|\zeta_{\Q}(s)-\frac{s+1}{2(s-1)}\right|
 \le\frac{|s|}{2\sigma}<0.71
 <\frac{1.5}{2\sqrt{0.25+0.497^2}}
 \le\left|\frac{s+1}{2(s-1)}\right|.
\]
Reflect across the line for the other half of the strip.
Hence $L(s,V)=\zeta_F(s)/\zeta_{\Q}(s)$ has order zero through
height $0.496811$. On $0.375<|\gamma|\le0.496811$ we now have
$z=t=0$, so
\[
 x=\ord M\ge0,\qquad y=\ord M'\ge0 .
\]
This proves holomorphy independently of \eqref{quinticNthree}.

Finally \eqref{quinticNthree} forces a pair of zeros of $N$
contributing more than $2\cdot0.062=0.124$.
The remaining sum is below $0.112$. The center is excluded by
$G(0)>1.15$. Any further pair through $0.462$ contributes more
than $2\cdot0.060=0.120$. In $(0.462,0.497]$ the equal endpoint
signs again require at least four zeros including conjugates
if any occur, contributing more than $4\cdot0.030=0.120$.
Thus the pair is simple and isolated through $0.497$.
At either point
\[
 x,y\in\mathbb Z_{\ge0},\qquad x+y=\ord N=1
 \quad\Longrightarrow\quad (x,y)\in\{(1,0),(0,1)\}.
\]
Reality of the characters gives the same allocation at conjugate
points. Elsewhere through $0.496811$ the two orders vanish.

The additional mesh and polynomial evaluations use the sums
over prime powers through $e^{17}$ and the integer polynomial
$P_F$ above. The rectangle and sign hypotheses are
separate inputs.
\end{proof}

\section{Signed explicit formulas for the totally real quintic example}\label{signedreal}

Keep the field and characters of Section~\ref{quintstart}.
The identity $M-M'=U-U'$ allows us to recover the difference
of the orders of $U,U'$ by subtracting two Hecke explicit formulas.
We use Gaussian weights to bound the contribution of the zeros
outside the computed range.

\subsection*{Prime powers on a finer mesh}

The prime sums for several Gaussian functions can be evaluated from the
same four moments on each short logarithmic interval. This refines the
subdivision used in Section~\ref{quintstart}.

\begin{lemma}\label{longmoments}
Put $h=1/16$. For an integer $17\le L\le26$ consider $n=p^m\le e^L$,
and put
\[
 i=\lceil16\log n\rceil,\qquad
 l=ih,\qquad g=l-\log n,\qquad w=(\log p)/\sqrt n.
\]
Let $\mathcal C_{i,c}$ be the cell with index $i$ and class $c$.
For each cell we compute its cardinality and four integers $m_{i,c,j}$
such that
\[
 \left|2^{-74}m_{i,c,j}-\sum_{n\in\mathcal C_{i,c}}wg^j\right|
 \le 2\cdot10^{-13}\sum_{n\in\mathcal C_{i,c}}w
 \qquad(0\le j\le3).
\]
Here $c=0$ denotes $p=P$, and $1,2,3,5,7$ denote the identity,
the classes of orders two and three and the two oriented classes
of order five of the $m$-th Frobenius power.
For $r=1,3$ and $0\le b\le L$, $16b\in\mathbb Z$, these
moments determine the explicit formula sums for $f_{b,r}$
in the order $M,M',N,T,W$ within a common absolute error bound.
\end{lemma}

\begin{proof}
Use $128$-bit integers and the class calculation above for
$L=17,\ldots,26$. The segmented sieve uses the primes up to the square
root of $195\,729\,609\,428=\lfloor e^{26}\rfloor<2^{38}$.
For each prime record all powers through this last bound,
writing only cells $i\le16L$ after processing the primes through
$\lfloor e^L\rfloor$. Larger primes cannot contribute to these cells.
For $c=5,7$ the power map interchanges the two classes when
$m\equiv\pm2\pmod5$ and gives the identity when $5\mid m$.
For $P$ use the fixed inertia traces.

The Frobenius computations for odd $p\ne P$ use residues multiplied
by $D=2^{64}$ modulo $p$. In reducing a product modulo the quintic,
start with absolute coefficient bounds
$(1,2,3,4,5,4,3,2,1)p^2$ in ascending order.
For $k=8,7,6,5$ distribute the bound at $k$ with multipliers
$9,25,1,19$ to $k-5,k-4,k-3,k-2$. All bounds are at most
$1275p^2$. Adding $2^{16}p^2$ gives $0\le x<Dp$.
With $a\equiv-xp^{-1}\pmod D$, $0\le a<D$,
$(x+ap)/D<2p$ represents $xD^{-1}$ modulo $p$, and
$x+ap<2^{103}$. Starting with $z=1$, six iterations $z\gets z(2-pz)\bmod D$
give the inverse modulo $D$, since
$1-pz(2-pz)=(1-pz)^2$.
The matrix products use $x\le5p^2$.
For $p=2$ the code is $5$ as in the orientation calculation.

Write $Q=2^{62}$, $B=2^{44}$, $S=2^{74}$ and $\eta=3000/Q$.
For $k=\lfloor\log_2p\rfloor$ and $v=(p-2^k)/(p+2^k)$ use
\[
 \log p=2\operatorname{arctanh}v+2k\operatorname{arctanh}(1/3),
 \qquad 2\operatorname{arctanh}x=2\sum_{j=1,3,\ldots}\frac{x^j}{j}.
\]
Truncate both series after degree $43$.
Round down at scale $Q$. The scaled errors of $v,v^2$ are
below one and two. The scaled odd-power errors stay below two
by $1+2/3+2/9<2$. Each series has scaled error below
\[
 \sum_{j=1,3,\ldots,43}(1+4/j)
       +\frac{18Q}{8\cdot45\cdot3^{45}}<34.
\]
Since $m(1+k)\le74$, the computed $\lambda/Q$ and $m\lambda/Q$
underestimate $\log p$ and $\log n$ by less than $\eta$.
The cutoff checks on consecutive integers and the assertion
$Ql-m\lambda>10000$ at the computed upper endpoint thus certify
the cutoffs and all cell indices.

Correct the initial floating-point estimate of $d$ until
$d^2\le B^2 n<(d+1)^2$, so $d=\lfloor B\sqrt n\rfloor$. Form
\[
 a_0=\lfloor2^{56}\lambda/d\rfloor,\qquad
 a_j=\lfloor a_{j-1}(Ql-m\lambda)/Q\rfloor\quad(1\le j\le3).
\]
The initial numerator is below $2^{123}$ and $B^2n<2^{126}$.
For $a=Qu+v$, $0\le v<Q$, use
$\lfloor ax/Q\rfloor=ux+\lfloor vx/Q\rfloor$ with $0\le x\le Qh$.
The stored $a_0<S$ and all sums are below $2^{38}S$.
Since $w>10^{-6}$, $\log p\ge\log2$ and the relative error of
$d/B$ is at most $1/B$, we have
\[
 |a_0/S-w|/w\le \eta/\log2+1/(B-1)+10^6/S<10^{-13}.
\]
Both gaps lie in $[0,h]$ and differ by at most $\eta$.
Thus for $1\le j\le3$,
\[
 |a_j/S-wg^j|\le h|a_{j-1}/S-wg^{j-1}|+\eta wh^{j-1}+1/S
 <2\cdot10^{-13}w
\]
by induction. Summation gives the stated moment bound.

For tighter absolute bounds per summand set
$\alpha=e^{-(i-1)/32}+10^{-50}$, $t=\alpha/B$. As
$1/\sqrt n\le\alpha$ and $w\le l\alpha$, the same argument gives
\[
 E_0=\eta\alpha+l\alpha t/(1-t)+1/S,\qquad
 E_j=hE_{j-1}+l\alpha\eta h^{j-1}+1/S.
\]
Use $(\lfloor10^{36}E_j\rfloor+2)10^{-36}$, which covers the
rounding at $60$ decimal digits. Multiply each error by the count
and twice the corresponding trace bound $4,12,2,1,2,2$ in the
class order above.

Scale moments and errors of order $j$ by $16^j$. On advancing
one cell, $16g$ increases by one. Hence before adding the new cell
update the accumulated entries simultaneously by
\[
 m_j\longleftarrow\sum_{k=0}^j\binom jk m_k \qquad(0\le j\le3).
\]
All translation coefficients are nonnegative integers. At $i=16b$
divide the order $r$ entry by $16^r r!$ and its scale, applying
$-2c_R(p,m)$ to the moment sums only. At $b=0$ use zero.

Use the archimedean calculation of Theorem~\ref{quinticshifted}
with the exponential sum over $n<\lceil60/b\rceil$ for $b>0$.
Its omitted tail is at most $e^{-120}/(1-e^{-1/8})<7\cdot10^{-52}$
before multiplication by the degree. The Hurwitz sum error
$6\cdot10^{-23}$ is multiplied by at most
$12(26^2/4+26/4+1/8)<2110$.
The errors in $\pi,\gamma_{\rm E}$ contribute less than $10^{-22}$.
At $60$ decimal digits the remaining arithmetic contributes
less than $10^6\cdot10^{-41}\cdot10^{18}\le10^{-17}$, using
fewer than $10^6$ operations on normalized quantities below
$10^{18}$ with amplification below $10^{18}$. The checker
adds $10^{-16}$ per entry for these errors.
\end{proof}

\subsection*{Two Gaussian tests at the first zero of the quintic quotient}

At a simple zero of $V$ where $N,W$ are nonvanishing,
\[
 \ord M+\ord M'=\ord N+2\ord V+2\ord W=2 .
\]
The two orders are nonnegative. To distinguish $(1,1)$ from
$(0,2)$ and $(2,0)$, at each of $t=23/4,53/8$ we subtract the
explicit formula for $M'$ from that for $M$. Only the two classes of order five
contribute on the prime side, which we evaluate using
Lemma~\ref{longmoments}.

For positive integers $a,r$ put
$I(a,r)=10^{-9}(a-r,a+r)$. The following table lists positive
ordinates. Lines marked $V$ will be verified from the quintic
Dedekind polynomial.
\begin{equation}\label{gauss497windows}
\begin{array}{r|c|r|r@{\qquad}r|c|r|r}
 i&R_i&a_i&r_i&i&R_i&a_i&r_i\\ \hline
 1&N&461445662&5000& 9&V&1010008370&50000\\
 2&V&496811861&5000&10&W&1211724730&1000000\\
 3&N&508778826&5000&11&N&1261663090&1000000\\
 4&W&557936563&5000&12&V&1303697810&1000000\\
 5&W&872044615&50000&13&W&1309771610&1000000\\
 6&N&904745971&50000&14&N&1376188970&1000000\\
 7&N&987613031&50000&15&W&1446559900&1000000\\
 8&W&1006432330&50000&&&&
\end{array}
\end{equation}

\begin{theorem}\label{gauss497}
For the quintic example suppose the completions of $L(s,W)$
and $L(s,N)$ have respectively $16$ and $12$ zeros, with
multiplicity, in $|\Im s|\le1.600$. Suppose $H_{R_i}(iv)$
has opposite signs at the endpoints of $I(a_i,r_i)$ for
every $W,N$ line of \eqref{gauss497windows}, and $H_W(iv)$
has opposite signs at the endpoints of each of
$(0.239,0.240)$ and $(0.240,0.375)$.
Then all nontrivial irreducible Artin functions of this example
are holomorphic in the open strip through height $1.00638$.
In that range $L(s,U')$ has exactly two simple pairs of zeros,
in lines $1,6$, and $L(s,U)$ exactly two, in lines $3,7$.
All these zeros have real part $1/2$.
\end{theorem}

\begin{proof}
The signs exhaust the counts, so each indicated pair is simple
and there are no other $N,W$ zeros through height $1.600$.
For $V$ use Proposition~\ref{quinticFdisc}. With
$v_\pm=10^{-9}(a\pm r)$ the two floors of
$10^{-2}P_F(-25v_\pm^2/81)$ are
\[
\begin{array}{c|rr}
 (a,r)&-&+\\ \hline
 (a_2,r_2)&1653&-1804\\
 (a_9,r_9)&-3048&2948\\
 (a_{12},r_{12})&26499&-26449\\
 (1709531218,1000000)&-15065&15027
\end{array}
\]
by integer evaluation. By \eqref{quinticFapprox} these four
sign changes account for all four pairs in the disc of radius
$9/5$, which contains the strip through height $1.600$.
The last pair lies above that height. For $1/2\le\sigma\le1$,
$|\Im s|\le1.600$, $s\ne1$, Euler summation with the second
Bernoulli polynomial gives
\[
 \left|\zeta_{\Q}(s)-\frac{s+1}{2(s-1)}\right|
 \le\frac{|s|}{12}\left(1+\frac{|s+1|}{\sigma+1}\right)
 <0.43,\qquad
 \left|\frac{s+1}{2(s-1)}\right|
 \ge\frac{1.5}{2\sqrt{0.25+1.6^2}}>0.44.
\]
Reflect for the other half. Thus $V$ has precisely its three
listed pairs and no pole there.

\emph{Orders.}
At a strip point $\rho$ write
\[
 e_\rho=\ord_\rho L(s,M)+\ord_\rho L(s,M'),\qquad
 d_\rho=\ord_\rho L(s,M)-\ord_\rho L(s,M').
\]
Both orders are nonnegative, so $|d_\rho|\le e_\rho$.
The identity
\[
 L(s,M)L(s,M')=L(s,N)L(s,V)^2L(s,W)^2
\]
determines the support of $e_\rho$ through height $1.600$.
Corollary~\ref{quinticboxextended} applies, giving $x=y=0$
through height $0.375$. Thus $d_\rho=0$ at both
initial $W$ pairs. In line $i$ let $\gamma_i\in I(a_i,r_i)$
be the positive ordinate and put
\[
 e_i=\begin{cases}1&R_i=N,\\2&R_i=V,W,\end{cases}
 \qquad d_i=d_{1/2+\mathrm{i}\gamma_i}\in\{-e_i,-e_i+2,\ldots,e_i\}.
\]

\emph{Gaussian identity.}
For $t>0$ use
\[
 f_t(x)=\frac{e^{-x^2/(4t)}}{\sqrt{4\pi t}},\qquad
 \int_{\R} f_t(x)e^{zx}\,dx=e^{tz^2}.
\]
The degrees, conductors and gamma factors of $M,M'$ coincide.
Their trace difference is that of $U,U'$, namely
$\sqrt5\,\epsilon_{p,j}$ at $p^j$, where $\epsilon_{p,j}$
equals $1,-1$ on $C_+,C_-$ respectively and zero otherwise,
including at $P=69457$. In particular the orientation giving
$U$ the larger value at two has $\epsilon_{2,1}=1$.
Subtracting the explicit formulas gives
\begin{equation}\label{gauss497identity}
 \sum_{\Im\rho>0}d_\rho\Re e^{t(\rho-1/2)^2}
 =-\sqrt{\frac5{4\pi t}}\sum_{p,j\ge1}
 \epsilon_{p,j}\frac{\log p}{p^{j/2}}
 e^{-(j\log p)^2/(4t)} .
\end{equation}
Integrate the difference of the completed logarithmic derivatives
against $e^{t(s-1/2)^2}$ on $\Re s=2$ and shift to $\Re s=-1$.
The horizontal integrals vanish along good heights by the Hecke
logarithmic derivative bounds and Gaussian decay. Reflection doubles
the Euler contribution on the right line, with the minus sign of
$L'/L$. The support calculation excludes real zeros, so conjugate
residues also contribute twice the sum of the real parts over
positive ordinates. Cancelling the common factor two gives
\eqref{gauss497identity}.

\emph{The remote zeros.}
Put $C(z)=\Lambda(1/2+z,M)\Lambda(1/2+z,M')$ and $a=3/2$.
This is an even entire function of order one, nonzero at zero.
Pair opposite zeros in its Hadamard product. Evenness removes
the remaining linear exponential and gives
\[
 \sum_{\Im\rho>0}e_\rho\Re\frac1{a^2-(\rho-1/2)^2}
 =\frac{C'(a)}{2aC(a)}<\frac{76-6+2}{3}=24 .
\]
In fact the conductor and $\pi$ terms give
$2\log(P^4/\pi^6)<76$, and the digamma term is
$12\psi(1)<-6$. The traces of $M+M'$ at orders $1,2,3,5$
are $24,0,0,-1$, and at $P$ the fixed-space trace is eight.
Thus the Euler contribution at $s=2$ is at most
$\sum_{n\ge2}(\log n)/n^2<2$ by integral comparison.

For $\rho-1/2=\delta+i\gamma$,
\[
 \left(\Re\frac1{a^2-(\rho-1/2)^2}\right)^{-1}
 =a^2+\gamma^2-\delta^2+
 \frac{4\delta^2\gamma^2}{a^2+\gamma^2-\delta^2}
 \le a^2+\gamma^2+3/4 .
\]
Write $v_i^\pm=10^{-9}(a_i\pm r_i)$. The known contribution
is bounded below by
\[
 B=\frac2{a^2+0.240^2}+\frac2{a^2+0.375^2}
       +\sum_{i=1}^{15}\frac{e_i}{a^2+(v_i^+)^2}>9.12 .
\]
For $y\ge1.6$ and $t\ge5$,
\[
 \frac{d}{dy}\log\!\left((3+y^2)e^{-t(y^2-1/4)}\right)
 =2y\left(\frac1{3+y^2}-t\right)<0 .
\]
Using $|d_\rho|\le e_\rho$, the contribution above $1.600$ in
\eqref{gauss497identity} has absolute value at most
$5.56(24-B)e^{-2.31t}$, hence less than
\begin{equation}\label{gauss497remote}
 90e^{-2.31t}.
\end{equation}

\emph{The prime side.}
Set $L=22$ and truncate at $p^j\le e^L$. For $t=23/4,53/8$
the omitted sum including normalization has absolute value at most
\begin{equation}\label{gauss497prime}
 1.4\sqrt{\frac5{4\pi t}}\left(1+\frac1{L/(2t)-1/2}\right)
 e^{L/2-L^2/(4t)} .
\end{equation}
Indeed $\sum_{n\le x}\Lambda(n)\le1.4x$ for $x\ge e^L$ by
the elementary binomial bound used in Theorem~\ref{quinticstrip}.
With $g(x)=x^{-1/2}e^{-(\log x)^2/(4t)}$, partial summation
and the tangent to $u/2-u^2/(4t)$ at $u=L$ give
\[
 \begin{aligned}
 \sum_{n>e^L}\Lambda(n)g(n)
 &\le 1.4\left(e^Lg(e^L)+\int_{e^L}^\infty g(x)\,dx\right)\\
 &\le 1.4e^{L/2-L^2/(4t)}
       \left(1+\int_0^\infty e^{-(L/(2t)-1/2)v}\,dv\right).
 \end{aligned}
\]

Use the moments of Lemma~\ref{longmoments} at $L=22$,
with the two classes coded $5,7$ contributing with signs $-,+$
respectively on the right of \eqref{gauss497identity}.
On each cell $[l,u]$ of length $1/16$ write
\[
 x=(l+u)/2,\qquad k=x/(2t),\qquad y=x-j\log p=g-1/32 ,
\]
where $g=u-j\log p$ is the stored gap. Replace the Gaussian by
\[
 e^{-x^2/(4t)}
 \left[1+ky+\left(\frac{k^2}2-\frac1{4t}\right)y^2+
 \left(\frac{k^3}6-\frac{k}{4t}\right)y^3\right].
\]
Taylor's theorem bounds the error per unit of prime weight by
\[
 \frac{e^{-l^2/(4t)}}{24\cdot32^4}
 \left[\left(\frac u{2t}\right)^4+
 \frac3t\left(\frac u{2t}\right)^2+\frac3{4t^2}\right].
\]
Lemma~\ref{longmoments} bounds the error per contribution to
each of the four stored moments by $2\cdot10^{-13}w$, where
$w=(\log p)/\sqrt{p^j}>10^{-6}$. This includes both logarithm
errors below $3000\cdot2^{-62}$, the relative square root error
below $2^{-44}$, the weight error below $10^{-13}w$ and the floors
at scale $2^{74}$. The sum of absolute coefficients in the
original gap is below
$12$, and the total stored weight in both classes is below
$1200000$. Thus the aggregate rounding error before normalization
is bounded by
\[
 12\cdot2\cdot10^{-13}\frac{1200000}{1-2\cdot10^{-13}}
 <3\cdot10^{-6}.
\]
The allowance $10^{-5}$ also covers rounding the weight in
the remainder bound.

\emph{Integer test.}
Let $S=10^{12}$. Keep only the first nine unknown orders.
Use the two columns $q_{i,t}$ below to approximate
$S e^{-t\gamma_i^2}$.
\[
\begin{array}{r|r|r}
 i &23/4&53/8\\\hline
 1&293945892079&243978504048\\
 2&241901019923&194914180527\\
 3&225728712195&179978065053\\
 4&166970864157&127158936659\\
 5&12617690892&6486322856\\
 6&9034087878&4413907500\\
 7&3666813980&1561842318\\
 8&2955138674&1218051922\\
 9&2835116588&1161231136
\end{array}
\]
The next table is in units of $S^{-1}$. The first line is the
signed center $Z_t$ for the truncated prime side. All subsequent
error entries are rounded up. The ordinate and last-six lines
bound respectively
\[
 \sum_{i=1}^9 e_i\max_{\pm}
  \left|Se^{-t(v_i^\pm)^2}-q_{i,t}\right|,
 \qquad S\sum_{i=10}^{15}e_i e^{-t(v_i^-)^2}.
\]
\[
\begin{array}{l|r|r}
 &23/4&53/8\\\hline
 Z_t&-73682759121&-66885155279\\
 \text{finite prime error including center rounding}&2694795&2519523\\
 \text{prime tail \eqref{gauss497prime}}&27337363&447264950\\
 \text{remote zeros \eqref{gauss497remote}}&153364928&20319281\\
 \text{ordinate error}&65092521&50101193\\
 \text{last six pairs}&796805289&203300805\\\hline
 \text{allowance }D_t&1045500000&724000000
\end{array}
\]
For reproduction, enclose each $e^{-w}$, $0\le w\le32$, by
the alternating Taylor polynomials of degrees $23,24$ at $w/32$
followed by five outward-rounded squarings at scale $10^{18}$.
Use integer square roots at the same scale and
$3.141592653589793238<\pi<3.141592653589793239$, for instance
by Machin's formula with sixteen terms at $1/5$ and $1/239$.

For each $1\le n\le9$ enumerate the Cartesian product of the
first $n$ sets $\{-e_i,-e_i+2,\ldots,e_i\}$. Retain a vector if
for both columns
\[
 \left|\sum_{i=1}^n d_iq_{i,t}-Z_t\right|
 \le D_t+\sum_{i=n+1}^9 e_iq_{i,t}.
\]
This condition is necessary by \eqref{gauss497identity} and the
preceding bounds. Direct integer addition gives the successive
counts $2,4,5,2,4,4,6,11,3$. At $n=9$ the survivors are
\[
 (-1,0,1,0,0,-1,1,b,-b),\qquad b\in\{-2,0,2\}.
\]
At a point $\rho$ of pair $i$ put $x=\ord_\rho L(s,U)$ and
$y=\ord_\rho L(s,U')$. Solving $x-y=d_i$, $x+y=\ord_\rho L(s,N)$ gives
\[
  (x,y)=
  \begin{cases}
    ((1+d_i)/2,(1-d_i)/2)&R_i=N,\\
    (d_i/2,-d_i/2)&R_i=V,W.
  \end{cases}
\]
Thus the first seven entries force $x=y=0$ at the $V,W$ pairs,
$(x,y)=(0,1)$ at $1,6$ and $(x,y)=(1,0)$ at $3,7$.
At the two initial $W$ pairs we already have $x=y=0$.
Away from these and the listed pairs the orders of $M,M',V,W$
all vanish, so $x=y=0$ there as well. The first undetermined
interval starts at $1.006382330>1.00638$.
\end{proof}

\subsection*{Five pairs of zeros of the quintic quotient}

The Gaussian sums require the ordinates contributed by $V$. We extend
the zero count of Proposition~\ref{quinticFdisc} and isolate the first
five conjugate pairs.

\begin{proposition}\label{quinticFbig}
For the same quintic field $F$, its completed Dedekind zeta function
has exactly ten zeros in $|s-1/2|\le13/5$, all simple and on the line.
In $0<\Re s<1$, $|\Im s|\le2.55$, the divisor of
$L(s,V)=\zeta_F(s)/\zeta_{\Q}(s)$ consists of five simple pairs
$1/2\pm i\gamma$. The five positive ordinates satisfy
\[
 |10^9\gamma-a|<1,\qquad
 a=496811644,\ 1010009192,\ 1303697682,\ 1709531218,\ 2465692341,
\]
one in each interval.
\end{proposition}
\begin{proof}
Use $G_F,X_F,N_F,K_z$ and the coefficient groups of
Proposition~\ref{quinticFdisc}. Now put
\[
 r=169/25,\qquad u=z^2/r,\qquad
 J_r(u)=(z^2-1/4)G_F(z)\zeta_F(1/2+z).
\]
The initial integral on $c=35/2$ is unchanged, with
$|K_z(c+it)|\le 2/(c-13/5)<1/7$ on $|u|\le1$.

\emph{Tail and quadrature.}
For a rational prime $p$ let $\mathcal D_p$ be the multiset of
residue degrees in $F$. Put $x_p=p^{-6/5}$.
The first $25$ primes suffice for the bound
\[
 \zeta_F(6/5)
 \le 6^5\prod_{p\le97}
 \left((1-x_p)^5\prod_{f\in\mathcal D_p}(1-x_p^f)^{-1}\right)
 <14 .
\]
Start with the majorant $\zeta(6/5)^5$ and restore the exact local
factors for $p\le97$. For each such prime,
\[
 l^5p^6\le10^{40}<(l+1)^5p^6
 \quad\Longrightarrow\quad \frac{l}{10^8}\le x_p<\frac{l+1}{10^8}.
\]
Use the lower endpoint in the numerator and the upper one in the
denominator. Thus $\sum_{n\ge N_F} a_n n^{-18}\le14 N_F^{-84/5}$.
With $\theta=1/5$ in the gamma rotation bound and
$\Gamma(1/4)>16/5$, the contribution of this tail is below
\[
 (4000/N_F)^{35/2}N_F^{7/10}\cdot14
 (40320\cdot5/16)^5(50/49)^{45}\frac{630}{21}<6\cdot10^{-15}.
\]

Move the integral with $D(s)=\sum_{n<N_F}a_n n^{-1/2-s}$
to $\Re s=7/2$. On $|\Re s-7/2|\le3/4$ we have
\[
 |D(s)|\le32,\qquad |K_z(s)|\le14,\qquad |s^2-1/4|\le20+t^2
 \qquad(t=\Im s).
\]
The gamma argument has real part $a$ between $1$ and $19/8$,
so $\Gamma(a)\le2$ by log convexity. Taking $\theta=1$ gives
\[
 |G_F(s)|\le4000^{17/4}\cdot1024 e^{-5|t|/2},
 \qquad (2\cdot 2^{19/8}/(16/5))^5<1024 .
\]
Since $(20+t^2)e^{-|t|/2}\le20$, the absolute integrand is
bounded by $2\cdot10^{22}e^{-2|t|}$ throughout this strip.
At step $h=1/20$ the periodization argument of
Proposition~\ref{quinticFdisc} now bounds the trapezoid error by
\[
 \frac{4\cdot10^{22}}{\exp(30\pi)-1}<2\cdot10^{-18}.
\]
On the middle line $a=2$ gives $|G_F(s)|\le
4\cdot4000^{7/2}e^{-5|t|/2}$, and $|K_z(s)|\le3$,
$|s^2-1/4|\le14+t^2$. Thus the integrand is at most
$3\cdot10^{16}e^{-2|t|}$ in absolute value.
Take $s_k=7/2+ikh$, $|k|\le800$ and expand $K_z(s_k)$ through
degree $130$ in $u$. The discarded samples and the geometric
remainder $K_z(s_k)(ru/s_k^2)^{131}$ contribute respectively
\[
 3\cdot10^{16}e^{-80}/6<10^{-18},\qquad
 3\cdot10^{16}\frac{1+h}{6}(4r/49)^{131}<10^{-18}.
\]

\emph{Polynomial approximation.}
Use the same $432$ groups with moments $A_{b,l}$ through degree
$39$ in the definition of $\widetilde D$. All factors
$|1/2+s_k+l|$, $0\le l\le39$, are below $62$.
We have $\sum_{n<N_F}a_n b(n)^{-4}\le(33/32)^4\zeta(4)^5<32$
and the truncated geometric kernel has modulus at most
$(4/7)/(1-4r/49)<3$. Therefore Taylor's integral remainder
contributes at most
\[
 3\cdot10^{16}\frac{(62/32)^{40}}{40!}<10^{-18}.
\]
Compute
\[
 \frac h{2\pi}\sum_{|k|\le800}
 (s_k^2-1/4)G_F(s_k)\widetilde D(s_k)
 \frac2{s_k}\sum_{l=0}^{130}\left(\frac{ru}{s_k^2}\right)^l .
\]
Use the integer disc arithmetic of Proposition~\ref{quinticFdisc}
at scale $10^{75}$. The new gamma arguments are $2+ik/40$ and
$1/4$, for which the bound on the integral over $[1,\infty)$
still uses $v^{\Re w-1}\le v$. With $g(w)=128^{-w}\Gamma(w)$
in place of $\Gamma(w)$ use
\[
 X_0^{7/2}=\big(69457^{14}(128/\pi)^{35}\big)^{1/4}.
\]
Use the same Frobenius classes for primes below $10^6$.
For each coefficient disc, multiply its real centre by $10^{23}$
and round to the nearest integer, breaking ties upwards.
These integers give a degree-$55$ polynomial $P$. Check as in
\eqref{quinticFapprox} that all $131$ discs lie within $10^{-23}$
of the respective coefficients of $10^{-23}P$. Then
\begin{equation}\label{quinticFbigapprox}
 \sup_{|u|\le1}|J_r(u)-10^{-23}P(u)|<10^{-14}.
\end{equation}

\emph{Count and ordinates.}
Write $C(1+\cos\theta)=|P(e^{i\theta})|^2$ and
$C(x)=\sum c_j x^j$. Integer arithmetic gives
\[
 \begin{aligned}
 c_0&=238295577765011486983519611244134400,\\
 \sum_{j=0}^k2^jc_j\binom{55-j}{k-j}&\ge c_0\binom{55}k
 \qquad(0\le k\le55).
 \end{aligned}
\]
As in Proposition~\ref{quinticFdisc} these imply
$|10^{-23}P(u)|>10^{-6}$ on $|u|=1$. The same integer recursion
with the reversed polynomial gives five interior roots, with all
comparisons strict. By Rouch\'e's theorem and
\eqref{quinticFbigapprox} this is also the count for $J_r$.

For the endpoints $v_-,v_+$ below write
$B(v)=\lfloor10^{-5}P(-25v^2/169)\rfloor$.
Exact substitution gives
\[
\begin{array}{rr|rr}
 10^{10}v_-&10^{10}v_+&B(v_-)&B(v_+)\\ \hline
 4968116443&4968116446&57543791&-46170484\\
 10100091914&10100091917&-7523150&10465023\\
 13036976821&13036976824&3091567&-4850684\\
 17095312181&17095312184&-2537497&1976381\\
 24656923413&24656923416&51526&-44928
\end{array}
\]
By \eqref{quinticFbigapprox},
\[
 \left|10^{18}J_r(-v^2/r)-10^{-5}P(-v^2/r)\right|<10^4 .
\]
All endpoint floors have absolute value above $10001$, so the
signs transfer to $J_r(-v^2/r)$. The five resulting negative real
roots exhaust the count with multiplicity. Each gives two simple
imaginary $z$-roots. The intervals lie within those in the statement.

Finally let $1/2\le\sigma=\Re s\le1$, $|\Im s|\le13/5$ and
$s\ne1$. Euler summation through the fourth Bernoulli polynomial,
using $\|\widetilde B_4\|_\infty=1/30$, gives
\[
 \left|\zeta_{\Q}(s)-\frac{s+1}{2(s-1)}\right|
 \le\frac{|s|}{12}+
 \frac{|s(s+1)(s+2)|}{720}
 \left(1+\frac{|s+3|}{\sigma+3}\right)<\frac12 .
\]
Indeed $|s|<2.8$, $|s+1|<3.3$, $|s+2|<4$ and
$|s+3|/(\sigma+3)<1.25$. The comparison term has modulus
greater than $1/2$. Reflecting excludes zeros of $\zeta_\Q$
throughout the corresponding open strip. Now use
$1/4+2.55^2<169/25$ and $L(s,V)=\zeta_F(s)/\zeta_\Q(s)$.
\end{proof}

\subsection*{Two Gaussian tests with thirty conjugate pairs}

We extend the argument of Theorem~\ref{gauss497} to thirty pairs.
The table lists disjoint intervals $I(a_i,r_i)=(v_i^-,v_i^+)$ in
increasing order of positive ordinate, with
$v_i^\pm=10^{-9}(a_i\pm r_i)$.
\begin{equation}\label{gauss25windows}
\begin{array}{r|c|r|r@{\qquad}r|c|r|r}
i&R_i&a_i&r_i&i&R_i&a_i&r_i\\ \hline
1&W&239506191&10&16&N&1376258711&5000\\
2&W&373387861&12&17&W&1446560830&500\\
3&N&461442507&25&18&N&1644444219&80000\\
4&V&496811644&1&19&V&1709531218&1\\
5&N&508782538&25&20&N&1729780828&200000\\
6&W&557936828&12&21&W&1871244145&25000\\
7&W&872044797&50&22&N&1882468620&1200000\\
8&N&904737732&200&23&N&1906882898&1200000\\
9&N&987624934&400&24&W&1918404157&50000\\
10&W&1006431979&100&25&W&2006196697&50000\\
11&V&1010009192&1&26&W&2153989810&50000\\
12&W&1211725273&500&27&N&2256121984&1200000\\
13&N&1261626058&2000&28&W&2259742903&50000\\
14&V&1303697682&1&29&N&2348302084&2500000\\
15&W&1309770755&600&30&V&2465692341&1
\end{array}
\end{equation}

\begin{theorem}\label{gauss25}
In the quintic example suppose the divisors in the open strip
through height $5/2$ of $L(s,W),L(s,N),L(s,V)$ consist precisely
of the simple pairs $1/2\pm\mathrm{i}\gamma_i$ of the respective
types in \eqref{gauss25windows}, with $\gamma_i\in I(a_i,r_i)$.
Then all the nontrivial irreducible Artin functions are holomorphic
in the open strip through height $1.871219$. In that range the
simple pairs of $U$ have indices $5,9,16,18$, those of $U'$ have
indices $3,8,13,20$, and neither has any other zero.
\end{theorem}

\begin{proof}
Use $e_i,d_i$ as in the proof of Theorem~\ref{gauss497}.
Allow $d_i\in\{-e_i,-e_i+2,\ldots,e_i\}$ at all thirty pairs,
including the first two. In the argument for \eqref{gauss497remote}
the known pairs now give the lower bound
\[
 B=\sum_{i=1}^{30}\frac{e_i}{9/4+(v_i^+)^2},\qquad
 \frac{37}4(24-B)<150.
\]
For $t=7/2,9/2$ the function $(3+y^2)e^{-t(y^2-1/4)}$ decreases
for $y\ge5/2$. Thus the omitted zeros contribute at most
$150e^{-6t}$. Use \eqref{gauss497prime} with $L=24$ and the
same cubic expansion with Lemma~\ref{longmoments}.
For a bin $[l,u]$ put $x=(l+u)/2$, $k=x/(2t)$,
$\eta=1/32$, $H=u/(2t)$ and let $A$ be its stored zeroth
moment after rescaling. The sum of absolute coefficients in the
gap $g$ of the cubic in $g-\eta$, after taking out
$e^{-x^2/(4t)}$, is bounded by
$\exp(k(1+\eta)+(1+\eta)^2/(4t))<70$.
The true mass is at most $1.001 A$. Before the common
normalization the remainder from the fourth derivative and the
moment errors in each bin and class are together bounded by
\[
 1.001 A\frac{\eta^4}{24} e^{-l^2/(4t)}
 \left(H^4+3H^2/t+3/(4t^2)\right)
 +2\cdot10^{-11} A e^{-x^2/(4t)}.
\]

In units of $10^{-9}$, \eqref{gauss497identity} gives
\[
 \left|10^9\sum_{i=1}^{30}d_i e^{-t\gamma_i^2}-b_t\right|\le D_t,
 \qquad
 \begin{array}{c|rr}
 t&7/2&9/2\\\hline
 b_t&-96993421&-84924891\\
 \text{finite prime error with rounding}&66.2&62.6\\
 \text{prime tail}&0.001&1.255\\
 \text{remote zeros}&113.74&0.282\\
 D_t&181&65
 \end{array}
\]
Take $L=24$ in Lemma~\ref{longmoments}.
At scale $S=10^{21}$ enclose $e^{-w}$
for $0\le w\le64$ by the degree $25,26$ alternating sums at
$w/64$ rounded outwards, followed by six outward squarings.
Use integer square roots and the same bounds for $\pi$ as before.

Let $L_t(v),H_t(v)$ be the lower and upper scaled endpoints
for $e^{-tv^2}$. With $y_i=10^{-9}a_i$ put
\[
 m_{i,t}=L_t(y_i),\qquad
 r_{i,t}^*=\max\bigl\{|m_{i,t}-L_t(v_i^+)|,\,
                       |H_t(v_i^-)-m_{i,t}|\bigr\}.
\]
Start with the empty vector and append every allowed next entry.
Keep the resulting vector only if both columns satisfy
\[
 \left|10^{12}b_t-\sum_{i\le n}d_i m_{i,t}\right|
 \le 10^{12}D_t+\sum_{i\le n}|d_i|r_{i,t}^*
 +\sum_{i>n}e_i(m_{i,t}+r_{i,t}^*).
\]
The triangle inequality proves necessity at every step. The
successive counts through $n=20$ are
\[
 3,7,12,22,30,18,21,22,30,29,14,19,27,38,22,13,1,1,1,1.
\]
The unique vector is
\[
 (0,0,-1,0,1,0,0,-1,1,0,0,0,-1,0,0,1,0,1,0,-1).
\]
At line $i$ we have
\[
 2\ord L(s,U)=\ord L(s,N)+d_i,\qquad
 2\ord L(s,U')=\ord L(s,N)-d_i.
\]
The vector gives $(\ord U,\ord U')=(0,0)$ on the $V,W$ pairs
through line $20$. At the $N$ pairs the sign $d_i=1$ selects $U$
and $d_i=-1$ selects $U'$. Away from the listed pairs the orders
of $M,M',V,W$ vanish. The next interval begins at
$v_{21}^-=1.871219145>1.871219$, proving the claim.
\end{proof}

\subsection*{Modulated Gaussians and the next five pairs}

Modulating the Gaussian gives further linear inequalities for the order
differences in Theorem~\ref{gauss25}. We apply them to the next five
pairs.

\begin{theorem}\label{hermitehigh}
Under the hypotheses of Theorem~\ref{gauss25}, all nontrivial
irreducible Artin functions of the quintic example are holomorphic
in the open strip through height $2.15393981$. The simple pairs
of $U$ have indices $5,9,16,18,23$ in \eqref{gauss25windows},
those of $U'$ have indices $3,8,13,20,22$, and neither has any
other zero there.
\end{theorem}

\begin{proof}
For $3\le t\le9/2$ and $0\le w\le9/2$ put
\[
 G(y)=e^{-ty^2}\cos(wy),\qquad c_t=\sqrt{5/(4\pi t)}.
\]
In \eqref{gauss497identity} replace $e^{tz^2}$, $z=\rho-1/2$,
by $e^{tz^2}\cosh(wz)$. The extra factor is bounded on the
strip of integration. By the bilateral Laplace transform the
corresponding change on the prime side is
\[
 e^{-x^2/(4t)}\longmapsto
 \tfrac12\bigl(e^{-(x-w)^2/(4t)}+e^{-(x+w)^2/(4t)}\bigr).
\]
The known part on the zero side is $\sum_{i=1}^{30}d_iG(\gamma_i)$.

\emph{A bound centered at the cutoff.}
Use $C$ from the proof of Theorem~\ref{gauss497} and set
$a=13/20$, $b=5/2$. Pairing opposite zeros in the Hadamard
product gives, for $\rho-1/2=\delta+\mathrm{i}\gamma$,
\[
 \Re \frac{C'}{C}(a+\mathrm{i}b)
 =\sum_{\rho} e_\rho
 \frac{a-\delta}{(a-\delta)^2+(b-\gamma)^2}.
\]
All terms are positive. The conductor and $\pi$ terms give
less than $76$. The digamma term is less than $12$, since
\[
 \Re\psi(0.575+1.25\mathrm{i})
 \le -0.57+\sum_{j=0}^3
 \left(\frac1{j+1}-\frac{j+0.575}{(j+0.575)^2+1.25^2}\right)
 <0.26
\]
and $0.425(j+0.575)>1.25^2$ for $j\ge4$.

Let $A_{ic}$ be the rescaled zeroth moment in bin $i$, class
$c$ of Lemma~\ref{longmoments} at cutoff $24$. The absolute
traces of $M+M'$ are $T_c=8,24,0,0,1,1$ in class order
$0,1,2,3,5,7$. The finite Euler contribution and the tail are
bounded in absolute value respectively by
\[
 1.001\sum_{i,c} T_c A_{ic}e^{-a(i-1)/16}<5.31,\qquad
 24\cdot1.4(1+20/3)e^{-18/5}<7.1 .
\]
For the second bound apply partial summation with
$\sum_{n\le X}\Lambda(n)\le1.4X$ and exponent $1+3/20$.
Write $y_i=10^{-9}a_i$, $h_i=10^{-9}r_i$. The thirty known
pairs contribute at least
\[
 \sum_{i=1}^{30}e_i\sum_{\pm}
 \frac{a}{a^2+(b\pm y_i+h_i)^2}>29.3 .
\]
The sum restricted to $\gamma>b$ is therefore less than
$76+12+5.31+7.1-29.3<73$.

For $\gamma=b+x$, $x>0$, symmetry gives the same multiplicity
at $\delta$ and $-\delta$. Since $a\pm\delta\ge0.15$, the mean
of the two kernels satisfies
\[
 \frac12\sum_{\pm}\frac{a\pm\delta}{(a\pm\delta)^2+x^2}
 \ge\frac1{1+x^2/0.15^2}\,\frac12\sum_{\pm}\frac1{a\pm\delta}
 =\frac{a}{a^2-\delta^2}\frac1{1+x^2/0.15^2}.
\]
Also
\[
 |e^{tz^2}\cosh(wz)|\le
 e^{-6t}\cosh(w/2)e^{-3(1/4-\delta^2)}e^{-15x}.
\]
Since $2x/(0.15^2+x^2)\le1/0.15<15$ we have
$(1+x^2/0.15^2)e^{-15x}\le1$. Also $ve^{-v}\le e^{-1}$ at
$v=3(a^2-\delta^2)>0$ gives
\[
 \frac{a^2-\delta^2}{a}e^{-3(1/4-\delta^2)}
 \le\frac{e^{3(a^2-1/4)-1}}{3a}<0.32.
\]
Since $|d_\rho|\le e_\rho$ and $73\cdot0.32<26$, the omitted
positive ordinates contribute at most $26e^{-6t}\cosh(w/2)$.

\emph{The translated prime kernels.}
For $x\ge24$ use the larger translate $e^{-(x-w)^2/(4t)}$.
As in \eqref{gauss497prime} the tail is at most
\[
 1.4c_t\left(1+\frac1{(24-w)/(2t)-1/2}\right)
 \exp\left(12-\frac{(24-w)^2}{4t}\right).
\]
Put $\eta=1/32$, $u=1/(4t)$, $\xi=i/16-\eta\pm w$,
$k=\xi/(2t)$. In the gap $g$ of Lemma~\ref{longmoments}
use $e^{-u\xi^2}$ times the cubic in $g-\eta$ with coefficients
\[
 p=(1,k,k^2/2-u,k^3/6-uk).
\]
For $\ell=\max(0,|\xi|-\eta)/(2t)$, $H=(|\xi|+\eta)/(2t)$,
the fourth derivative gives an absolute remainder at most
\[
 R=\frac{\eta^4 e^{-t\ell^2}}{24}
 \max\bigl\{|\ell^4-12uH^2+12u^2|,\,
             |H^4-12u\ell^2+12u^2|\bigr\}.
\]
Here $|k|<4.75$ and $(1+\eta)^3\sum_j|p_j|<50$.
The true mass is at most $1.001A_{ic}$, so the total error
per translate and class before normalization is at most
\[
 A_{ic}\bigl(1.001R+2\cdot10^{-11}e^{-u\xi^2}\bigr).
\]
Average the two translates and multiply by $c_t$, using
positive sign for class $7$ and negative for class $5$ in the
main sum.

The resulting bounds are
\[
 \left|10^{12}\sum_{i=1}^{30}d_iG(\gamma_i)-Z\right|\le E,
 \qquad
 \begin{array}{cc|r|r}
 t&w&Z&E\\\hline
 4&0&-90440702316&14943\\
 9/2&0&-84924890530&15432\\
 3&9/2&-13421016861&1975229\\
 3&0&-105026714102&410542\\
 13/4&9/4&-66881684175&175886
 \end{array}
\]
Take $L=24$ in Lemma~\ref{longmoments}.
Use the same rational bounds for $e^{-v}$ and $c_t$ as in
Theorem~\ref{gauss25}, squaring the bounds at $v/2$ if $v>64$.
In the main sum use the lower endpoint of each exponential
interval. Bound the error by the interval width times the absolute
value of the corresponding cubic sum. For the unnormalized
signed sum $A$ and its approximation $A_0$ use
\[
 |A-A_0|\le E_0,\quad c_t^-\le c_t\le c_t^+
 \quad\Longrightarrow\quad
 |c_t A-c_t^-A_0|\le c_t^+E_0+(c_t^+-c_t^-)|A_0|.
\]
Round the scaled centre down and add one to the ceiling of the
combined scaled errors.

\emph{Allocation.}
Let $S=10^{21}$, $y=y_i$, $h=h_i$, and
$L\le e^{-ty^2}\le H$ be the rational bounds just described.
Let $s_*,c_*$ be the Taylor polynomials for sine and cosine
at $wy$ through degrees $101,100$. Both errors are bounded by
$11.25^{102}/102!<\epsilon=10^{-50}$ since $|wy|\le11.25$
and the degree-$101$ cosine coefficient is zero. Put
\[
 \begin{aligned}
 q_i&=\lfloor SLc_*\rfloor,\\
 D_1&=H\bigl(|ws_*+2tyc_*|+\epsilon(w+2ty)\bigr),\\
 D_2&=e^{-t(y-h)^2}\bigl((w+2t(y+h))^2+2t\bigr),\\
 B_i&=1+\left\lceil S\bigl(H-L+\epsilon+hD_1+h^2D_2/2\bigr)
            \right\rceil .
 \end{aligned}
\]
Use the upper exponential endpoint in $D_2$. Then
\[
 |G'(y)|\le D_1,\qquad \sup_{|v-y|\le h}|G''(v)|\le D_2,
 \qquad |SG(\gamma_i)-q_i|\le B_i
\]
by Taylor's theorem. Starting from the empty vector, append every
allowed $d_n$ and retain a prefix only if all five columns satisfy
\[
 \left|\sum_{i\le n}d_iq_i-10^9Z\right|
 \le 10^9 E+\sum_{i\le n}|d_i|B_i+
            \sum_{i>n}e_i(|q_i|+B_i).
\]
Necessity follows by the triangle inequality. The successive
counts through $n=25$ are
\[
 3,5,9,11,12,5,6,8,13,21,10,11,14,16,8,5,1,1,1,1,3,4,5,2,1.
\]
The unique vector extends the one in Theorem~\ref{gauss25}
by $(0,-1,1,0,0)$. Thus indices $22,23$ contribute one simple
pair each to $U',U$, respectively, and $21,24,25$ contribute
neither zeros nor poles to either. The next interval is open
with $v_{26}^-=2.15393981$.
\end{proof}

\subsection*{Closing the zero counts}

We now verify the zero counts and endpoint signs assumed in the
three Gaussian tests. For $W,N$ we use Lemma~\ref{quinticboxerror}.

\begin{proposition}\label{count30}
For the splitting field of $x^5-19x^3-x^2+25x-9$ all the
hypotheses of Theorems~\ref{gauss497}, \ref{gauss25} and~\ref{hermitehigh} hold.
\end{proposition}
\begin{proof}
Use the completed functions of Lemma~\ref{quinticboxerror}.
The moment sums over $n<2^{36}$ for $W$ and $N$
give the following counts of nonzero coefficients and strict
upper bounds, respectively.
\[
\begin{array}{c|r|rrrr}
R&\#\{n<2^{36}:a_n\ne0\}&\mu&\mu_w&
 2\sum_{k=0}^{1280}|B_k|&10^8\varepsilon\\\hline
W&7781295716&1.776&0.072&3540&1.216\\
N&18816849085&3.435&0.280&1966&1.840
\end{array}
\]
For $T=8/5,5/2$ use the counterclockwise arc
\[
 \tfrac12\longrightarrow\tfrac12+iT\longrightarrow iT.
\]
Divide the vertical side into $28,42$ equal parts respectively,
the horizontal into nine. Apply the segment test following
Lemma~\ref{quinticboxerror}, including its bisection rule.
Let $\Delta$ be the change of argument on the polygonal arc.
Its endpoints are real because $Q(-z)=Q(z)$ and
$Q(\bar z)=\overline{Q(z)}$. Reflection of the domain in either
coordinate axis reverses traversal and conjugates the image, so
the four increments agree. The straight-line homotopy to the
true image respects the joins. The argument principle gives
\[
 \#\{\text{zeros with }|\Re z|\le1/2,\ |\Im z|\le T\}
 =\frac{4\Delta}{2\pi}=\frac{2\Delta}{\pi}
\]
with multiplicity.
The boundary is zero-free by the segment test. Outside the
vertical sides the Euler product and reflection exclude any
further zeros of the completions.

For each of $W,N$ use $144$-bit balls. The following
entries give the accepted segment counts and the integer $m$
with $|2\Delta/\pi-m|<10^{-28}$.
\[
\begin{array}{c|c|rr|r}
R&T&\text{vertical}&\text{horizontal}&m\\\hline
W&8/5&28&9&16\\
N&8/5&28&10&12\\
W&5/2&42&9&26\\
N&5/2&42&9&24
\end{array}
\]
For each $R$ take the lines of \eqref{gauss25windows} of that
type in increasing order, numbered locally by $j$ starting at one.
The same run gives, with $c_W=2$, $c_N=4$,
\[
 (-1)^{j-1}10^8 Q(iv_i^-)>c_R,\qquad
 (-1)^j10^8 Q(iv_i^+)>c_R.
\]
Since $2>1.216$ and $4>1.840$, both signs transfer to $H_R$.
The disjoint intervals and their negatives thus supply at least
$2\cdot13=26$ zeros of $W$ and $2\cdot12=24$ zeros of $N$.
These equal the counts at $T=5/2$, so each interval contains
exactly one simple zero.

At the coarser endpoints of \eqref{gauss497windows} the same
calculation gives opposite signs and $|Q|>\varepsilon$ for
every $W,N$ pair. At $0.239,0.240,0.375$ the signs for $W$ are
$+,-,+$, with $|Q|>0.002$. Proposition~\ref{quinticFbig} gives
the five remaining pairs of type $V$.
\end{proof}

\begin{corollary}\label{uncond30}
For this totally real $A_5$ extension every nontrivial irreducible
Artin function is holomorphic in $0<\Re s<1$, $|\Im s|\le2.15393981$.
All zeros there are simple and on $\Re s=1/2$.
\end{corollary}
\begin{proof}
Proposition~\ref{count30} gives the simple line zeros of $W,V$.
Theorem~\ref{hermitehigh} gives the assertion for $U,U'$.
\end{proof}

\subsection*{The quintic quotient through height 4.22}

For the tests in Section~\ref{compactsection} we extend the
polynomial calculation of Proposition~\ref{quinticFbig} from
radius $13/5$ to radius $17/4$.

\begin{proposition}\label{quinticF36big}
The completed Dedekind zeta function of the same quintic field $F$
has exactly $24$ zeros in $|s-1/2|\le17/4$, all simple and on
the critical line. The divisor of $L(s,V)=\zeta_F(s)/\zeta_\Q(s)$
in the open strip through height $4.22$ consists of the first
eleven simple pairs $1/2\pm i\gamma$ of \eqref{quinticF36windows}.
Through heights $3.6$ and $4$ the corresponding counts are
nine and ten pairs, respectively.
\end{proposition}
\begin{proof}
Use the construction of Propositions~\ref{quinticFdisc}
and~\ref{quinticFbig} with
\[
 r=\frac{289}{16},\qquad u=z^2/r,\qquad
 J_r(u)=(z^2-1/4)G_F(z)\zeta_F(1/2+z).
\]
We give the error bounds for the larger disc and the integer
checks for the twelve positive ordinates.

\emph{Bounds for the integrals.}
Use the initial line $c=47/2$ and the cutoff $N_F=2\cdot10^6$.
The bound $\zeta_F(6/5)<14$ of Proposition~\ref{quinticFbig} gives
\[
 \sum_{n\ge N_F}a_n n^{-24}\le14 N_F^{6/5-24}.
\]
On $\Re s=c$, the gamma argument has real part $12$,
$|K_z(s)|\le2/(c-17/4)<1/9$ for $|u|\le1$ and
$|s^2-1/4|\le554+t^2$ with $t=\Im s$.
Use the gamma rotation at angle $1/5$ and
$\int_0^\infty(554+t^2)e^{-t/2}\,dt=1124$.
The error from this tail is below
\[
 (4000/N_F)^{47/2}N_F^{7/10}\cdot14
 (11!\cdot5/16)^5(50/49)^{60}\frac{1124}{27}<6\cdot10^{-21}.
\]

Move the integral with $D(s)=\sum_{n<N_F}a_n n^{-1/2-s}$
to $\Re s=11/2$. For $|\sigma-11/2|\le23/20$, $\sigma=\Re s$,
\[
 |D(s)|\le32,\quad |K_z(s)|\le20,\quad
 |s^2-1/4|\le46+t^2,\qquad 1\le a=1/4+\sigma/2<4.
\]
At angle one, use $\Gamma(a)\le6$ by log convexity and
$(\cos1)^{-a}<16$. With $\Gamma(1/4)>16/5$ the integrand has
absolute value at most
\[
 4000^{133/20}\cdot30^5\cdot32\cdot20\cdot46\,e^{-2|t|}
 <10^{36}e^{-2|t|}.
\]
Here $(46+t^2)e^{-|t|/2}\le46$. Taking $h=1/20$ gives
trapezoid error at most
$2\cdot10^{36}/(\exp(46\pi)-1)<10^{-25}$ by periodization.
On the middle line $a=3$, so use $\Gamma(a)=2$,
$|K_z(s)|\le2$ and $|s^2-1/4|\le32+t^2$.
The absolute integrand is then bounded by
\[
 4000^{11/2}\cdot5^5\cdot32\cdot2\cdot32\,e^{-2|t|}
 <5\cdot10^{26}e^{-2|t|}.
\]
Keep $s_k=11/2+ikh$ for $|k|\le1120$ and expand $K_z(s_k)$
through degree $224$ in $u$. Since $|ru/s_k^2|\le289/484$,
the discarded samples and geometric remainder contribute respectively
\[
 5\cdot10^{26}e^{-112}/6<2\cdot10^{-23},\qquad
 5\cdot10^{26}\frac{1+h}{6}(289/484)^{225}<10^{-24}.
\]

\emph{Finite coefficients.}
Below the new cutoff,
\[
 \#\{n<N_F:a_n\ne0\}=310576,\qquad \sum_{n<N_F}a_n=1187310 .
\]
The dyadic grouping of Proposition~\ref{quinticFdisc} gives $464$
nonempty groups. Use moments through degree $53$ for $\widetilde D$.
For $0\le l\le53$ and $|kh|\le56$,
$|1/2+s_k+l|\le\sqrt{59^2+56^2}<83$.
Also $\sum_{n<N_F}a_n b(n)^{-6}\le(33/32)^6\zeta(6)^5<32$
and the partial geometric kernel is bounded by
$(4/11)/(1-289/484)<2$. Thus Taylor replacement contributes at most
\[
 5\cdot10^{26}(83/32)^{54}/54!<5\cdot10^{-23}.
\]

Compute the real coefficients of
\[
 \frac h{2\pi}\sum_{|k|\le1120}(s_k^2-1/4)G_F(s_k)
 \widetilde D(s_k)\frac2{s_k}
 \sum_{l=0}^{224}\left(\frac{ru}{s_k^2}\right)^l.
\]
For the integer discs of Proposition~\ref{quinticFdisc} take
$S=10^{100}$. Use $80$ terms for each arctangent, odd degree
$225$ for the logarithm after reduction, and degree $89$ for
the exponential phases. The respective remainders are bounded
by $5^{-161}$, $4(0.34)^{227}$ and $9\cdot2^{90}/90!$,
all below $1/S$. At $w=1/4,3+ik/40$ use
\[
 192^{-w}\Gamma(w)=\sum_{j=0}^{900}
 \frac{(-192)^j}{j!(w+j)}+E,\qquad |E|<3\cdot10^{-82}.
\]
Indeed $192^{901}/901!<10^{-82}$ bounds the integrated remainder
on $[0,1]$, and the tail contributes at most
$\int_1^\infty v^2e^{-192v}\,dv<2e^{-192}<10^{-82}$.
Add $1802/S$ for rounding the coordinates of $901$ terms.
Use $X_0=69457(192/\pi)^{5/2}$ with this gamma normalization,
so $X_0^{11/2}=(69457^{22}(192/\pi)^{55})^{1/4}$.

The $225$ coefficient discs each lie within $10^{-23}$ of the
corresponding coefficient of $10^{-23}P$, where $P$ is the
degree-$83$ integer polynomial obtained by rounding the
scaled centres as above.
Adding $225\cdot10^{-23}$ to the preceding analytic errors gives
\begin{equation}\label{quinticF36approx}
 \sup_{|u|\le1}|J_r(u)-10^{-23}P(u)|<10^{-20}.
\end{equation}

\emph{Root count.}
As in Proposition~\ref{quinticFdisc} put
$C(1+\cos\theta)=|P(e^{i\theta})|^2$, $C(x)=\sum c_jx^j$.
The exact checks give
\[
 \begin{aligned}
 c_0&=1557859769696358617442667022500,\\
 \sum_{j=0}^k2^jc_j\binom{83-j}{k-j}&\ge c_0\binom{83}k
 \qquad(0\le k\le83).
 \end{aligned}
\]
Thus $|10^{-23}P|>10^{-15}$ on the unit circle.
The reversed polynomial recursion gives twelve interior roots
with all comparisons strict. By \eqref{quinticF36approx}
and Rouch\'e's theorem the same count holds for $J_r$.

Write $v_-=10^{-11}a$, $v_+=10^{-11}b$ and
$B(v)=\lfloor 10P(-16v^2/289)\rfloor$. The first column $m$
gives the coarser interval $10^{-9}(m-1,m+1)$ containing
$(v_-,v_+)$. Integer substitution gives
\begin{equation}\label{quinticF36windows}
\begin{array}{r|rr|rr}
 m&a&b&B(v_-)&B(v_+)\\\hline
 496811644&49681164445&49681164448&5686653985001&-4684773517827\\
 1010009192&101000919151&101000919154&-927485797510&871331445053\\
 1303697682&130369768220&130369768223&444150759233&-350074341158\\
 1709531218&170953121825&170953121828&-280557480169&170830290436\\
 2465692341&246569234145&246569234148&3299919711&-6345488833\\
 2658154257&265815425673&265815425676&-1302386746&743649368\\
 2857217144&285721714356&285721714359&509801551&-457932280\\
 3116313075&311631307493&311631307496&-217758954&371615319\\
 3394943302&339494330231&339494330234&192103899&-209258407\\
 3784157787&378415778728&378415778731&-57824653&98925336\\
 4124534299&412453429911&412453429914&15491223&-10091107\\
 4234224301&423422430094&423422430097&-13561487&8089825
\end{array}
\end{equation}
The endpoint floors have absolute value above $10001$,
whereas $|10^{24}J_r(u)-10P(u)|<10^4$ by
\eqref{quinticF36approx}. Thus the signs transfer to $J_r(-v^2/r)$.
The twelve intervals give distinct negative real $u$-roots,
exhausting the count. Each yields a pair of simple imaginary
$z$-roots.

\emph{The denominator.}
Proposition~\ref{quinticFbig} and its proof already exclude zeros
of $\zeta_\Q$ through height $2.6$. For
$2.6\le|t|\le4.25$, $1/2\le\sigma\le1$, Euler summation gives
\[
 \zeta_\Q(s)=\frac{s+1}{2(s-1)}+\frac{s}{12}
 -\frac{s(s+1)(s+2)}{720}+R,\qquad
 |R|\le\frac{|s(s+1)(s+2)|}{720}
 \frac{|s+3|}{\sigma+3}<\frac14 .
\]
Here $|s|<4.37$, $|s+1|<4.7$, $|s+2|<5.21$ and
$|s+3|/(\sigma+3)<1.58$. Moreover
\[
 \Re\frac{s+1}{2(s-1)}\ge\frac12-\frac1{2t^2}>0.42,\qquad
 \Re(s(s+1)(s+2))=(\sigma+1)(\sigma(\sigma+2)-3t^2)<0 .
\]
Hence $\Re\zeta_\Q(s)>0.42-1/4>0$. Reflection excludes zeros in
the other half of the open strip. Finally $1/4+4.22^2<289/16$,
and only the last interval of \eqref{quinticF36windows} lies above
height $4.22$.
\end{proof}

\paragraph{Reproduction.}
For each of the $148\,933$ primes below $2\cdot10^6$,
record zero at $69457$ and the Frobenius order
elsewhere. In the quotient by $(p,f)$ compute $y=x^p$ by binary
powering. The substitution matrix with columns $1,y,y^2,y^3,y^4$
gives successive Frobenius images. If $x$ has not returned after
three steps the order must be five by the element orders of $A_5$.
Reconstruct the Dirichlet coefficients from these orders
and check the analytic bounds, coefficient enclosures,
boundary estimate and endpoint signs. The resulting polynomial
has degree $83$ and the root count is $12$.

\subsection*{Estimates at greater heights from the same moments}

To extend Proposition~\ref{count30}, we sharpen the approximation
of Lemma~\ref{quinticboxerror} on $|\Re z|\le1/2$.
Recentring the moments of Proposition~\ref{count30} lets us
approximate the fourth power by a quadratic. We retain more
quadrature points without extending the sieve.

\paragraph{The initial path of integration.}
Write $F_{p,R}(u)=\sum_{j\ge0}|a_{p^j}|u^j$ and
$q=11/10$. For $d=5,6$, respectively, put $A_5^*=11$,
$A_6^*=35$. We have
\[
 \sum_{n\ge1}|a_n|n^{-q}
 \le 11^d\prod_{p<8192}F_{p,R}(p^{-q})(1-p^{-q})^d<A_d^* .
\]
Indeed $|a_{p^j}|\le\binom{d+j-1}{j}$ gives
$F_{p,R}(u)\le(1-u)^{-d}$ for $0\le u<1$.
Use this bound at $p\ge8192$ and $\zeta(q)\le11$.
For $p<8192$ the moment bins have width one, so the
coefficient $a_p$ is known, with missing entries giving zero.
In order of classes $1,2,3,5$ these coefficients are
$(5,1,-1,0)$ and $(6,-2,0,1)$ for $W,N$, respectively.
For the absolute coefficients the only changes to the earlier
local series are
\[
 F_{p,W}(u)=\frac{1+u}{(1-u^3)^2}\quad(\text{order three}),\qquad
 F_{p,N}(u)=\frac{(1+u)^2}{(1-u^2)^4}\quad(\text{order two}).
\]
All other series already have nonnegative coefficients.
Check that both tables give the same orders, then evaluate the
product by integer arithmetic.
With $S=10^{15}$ and $l^{10}p^{11}\le S^{10}<(l+1)^{10}p^{11}$,
use $F_{p,R}((l+1)/S)(1-l/S)^d$ and round the partial products
upwards to multiples of $1/S$.

Integrating the degree-25 Taylor polynomial of $e^{-x}$ on
$[0,4]$ against $x^{-3/4}$ gives
\[
 \Gamma(1/4)>\sqrt2\sum_{j=0}^{25}
      \frac{4(-4)^j}{(4j+1)j!}>18/5.
\]
Thus the coefficient tail on $\Re s=35/2$ is bounded by
\[
 \left(\frac{X_d}{N_0}\right)^{35/2}N_0^{3/5}A_d^*
 \left(\frac{40320}{18/5}\right)^d
 (50/49)^{9d}\frac2{17}\frac{10}{\pi d}
 <2.5\cdot10^{-15}.
\]
The last inequality follows by taking tenth powers and using $\pi>3$.

\paragraph{The approximation in each bin.}
Use $h=1/64$, $s_k=3/4+ikh$ and $|k|\le1536$.
The complete trapezoid error in Lemma~\ref{quinticboxerror}
is below $10^{-16}$ on putting $\mu<4$ there. The discarded
samples now have $|kh|>24$ and contribute less than $10^{-18}$
by the same bound with $e^{-60}$ in place of $e^{-50}$.

Put $a=\lfloor w_b/2\rfloor$, $v=b+a$ and $y=n-v$.
Then $|y|\le a$ and $a/b\le1/8192$. For $0\le r\le3$ the centred
moments are
\[
 \sum_{n\in I_b}a_n y^r
 =\sum_{j=0}^r\binom rj(-a)^{r-j}A_{b,j}.
\]
In the fourth-order Taylor polynomial for $(v+y)^{-\lambda}$,
$\lambda=1/2+s_k$, replace $y^4$ by $a^2y^2-a^4/8$.
Indeed for $a>0$
\[
 |y^4-a^2y^2+a^4/8|
 =\frac{a^4}{8}|\cos(4\arccos(y/a))|\le a^4/8 .
\]
Together with the fifth-order integral remainder on
$[v-a,v+a]$, using the lower endpoint $b$ in the derivative,
the error per integer is at most
\[
 \frac{b^{-5/4}}{8192^4}
 \frac{|\lambda(\lambda+1)(\lambda+2)(\lambda+3)|}{24}
 \left(\frac18+\frac{|\lambda+4|}{5\cdot8192}\right).
\]
For $a=0$ the replacement is exact. Denote the product following
$b^{-5/4}/8192^4$ by $E_k$. Since $|K_z(s_k)|\le8$, the total
allowance for this step is
\[
 E=\frac{8\mu_w}{8192^4}\frac{2h}{2\pi}
          \sum_{k=0}^{1536}|G(s_k)|E_k ,
\]
where the term at zero may be counted twice for the bound.

In the regrouping of Lemma~\ref{quinticboxerror} keep the same
$m$, replace $b-m$ by $v-m$ and sum through $r=\min(j,4)$.
For the fourth centred moment use
\[
 \sum_{n\in I_b}a_n(a^2y^2-a^4/8)
 =a^2\sum_{n\in I_b}a_n y^2-\tfrac18a^4 A_{b,0}.
\]
Multiply all moments by eight for integrality and divide by eight
in the common denominator calculation. Since
$|a^2y^2-a^4/8|\le a^4$, the same absolute majorant applies.
Check $16(|v-m|+a)\le m$ and truncate at $j=38$.
For $|kh|\le24$ the earlier binomial estimate becomes
$|\binom{-\lambda}j|\le(j+1)e^{12\pi}<(j+1)3\cdot10^{16}$.
Thus regrouping contributes less than
\[
 \frac{2200000\cdot8}{3}\frac{h+0.8}{2\pi}
 \,2\mu\cdot3\cdot10^{16}\frac{45}{16^{39}}<10^{-20}.
\]
Use the resulting coefficients $B_k$ and rational function $Q$.
With $2\sum_{k=0}^{1536}|B_k|<10^5$ and segment half-length
below $1/32$, a segment model through degree $27$ contributes at most
$8\cdot10^5\,8^{-28}/(1-1/8)<5\cdot10^{-20}$.
Consequently $E+4\cdot10^{-15}$ suffices for the complete
analytic allowance, including this last model error.

\paragraph{Counts.}
Using the moment sums at cutoff $2^{36}$ for $W,N$,
the $176$-bit ball calculation gives
\[
 \begin{array}{c|cc}
 R&E&2\sum_{k=0}^{1536}|B_k|\\\hline
 W&<1.336\cdot10^{-13}&<3540\\
 N&<1.169\cdot10^{-13}&<1966
 \end{array}
\]
with total analytic allowance below $1.4\cdot10^{-13}$.
Use the reflected arc and bisection rule of Proposition~\ref{count30}.
Start at $T_0=0$. For each successive height $T$ divide the arc
\[
 \tfrac12+iT_0\longrightarrow\tfrac12+iT\longrightarrow iT
\]
into $\lfloor100(T-T_0)/6\rfloor+1$ equal vertical segments and
nine equal horizontal segments. The vertical half-lengths are
below $0.03$ and the horizontal half-lengths equal $1/36$, both
below $1/32$. Carry only the vertical argument increments forward
and update $T_0$ to $T$.

The table gives the integer within $10^{-25}$ of $2\Delta/\pi$
at each height, hence the number of zeros with $|\Im z|\le T$
counted with multiplicity. The horizontal edges contain no zeros.
\[
 \begin{array}{c|rrrrrrr}
 T&3.60&3.65&4.00&4.50&5.00&5.40&5.55\\\hline
 W&40&42&44&54&60&66&68\\
 N&40&40&42&50&58&64&66
 \end{array}
\]
These counts by themselves do not locate the individual zeros.

\section{Compactly supported tests for the quintic example}\label{compactsection}

We retain the character identities of Section~\ref{signedreal}.
To make the prime sum finite, we choose a test function supported
on $[-24,24]$ in the logarithm of the norm.

\subsection*{Four compactly supported tests}

At each height $T=3.65,4.22$ we use four frequencies $w$.
Each gives an inequality for the same unknown orders by the
argument of Theorem~\ref{gauss25}. We first determine which signs
these inequalities force, then certify the required zero locations.

For $V$ take the centers of Proposition~\ref{quinticF36big} with
radii $10^{-9}$. For $W,N$ take the intervals
$10^{-12}(a_j-r_j,a_j+r_j)$ from the following table.
\begin{equation}\label{compact36windows}
\begin{array}{r|rr|rr}
 &\multicolumn{2}{c|}{W}&\multicolumn{2}{c}{N}\\
 j&a_j&r_j&a_j&r_j\\\hline
1&239506191114&2&461442507029&2\\
2&373387860872&2&508782538395&2\\
3&557936828262&2&904737732193&2\\
4&872044796489&2&987624932955&3\\
5&1006431978488&2&1261626060737&10\\
6&1211725273104&3&1376258705689&20\\
7&1309770755025&4&1644444255122&217\\
8&1446560830146&3&1729780752919&556\\
9&1871244141382&59&1882468947015&3334\\
10&1918404165370&124&1906882597113&3216\\
11&2006196686660&114&2256122137266&2668\\
12&2153989821028&111&2348301818156&5107\\
13&2259742895249&88&2556905524526&13558\\
14&2567611883803&170&2727685618315&92402\\
15&2732557258466&1225&2787040993982&120695\\
16&2790855568502&1598&3026183318223&12311\\
17&2957424146837&1073&3080006360530&16316\\
18&3158595009194&90&3278002966176&25192\\
19&3343543383146&294&3342180918671&25994\\
20&3469487672196&617&3578310692611&16927\\
21&3623843941170&1130&3771460059748&2965\\
22&3763867084604&127&4055269174869&47584\\
23&4026586305149&1234&4134394959168&127534\\
24&4094858849798&2873&&\\
25&4176149303654&2517&&\\
\end{array}
\end{equation}

\begin{theorem}\label{compact36}
For $T=3.65$ or $4.22$, suppose the divisors of $L(s,W),L(s,N)$
in the open strip through height $T$ consist precisely of the
simple pairs $1/2\pm i\gamma$ in the corresponding intervals of
\eqref{compact36windows} below $T$. Then all the nontrivial
irreducible Artin functions of the example are holomorphic through
height $3.34354338$ or $3.76386708$, respectively, in that strip.
For $T=4.22$ the signs $d=\ord L(s,U)-\ord L(s,U')$ at the first
twenty $N$ pairs, in order, are
\[
 (-,+,-,+,-,+,+,-,-,+,\ -,+,-,-,+,-,+,+,-,+).
\]
For $T=3.65$ the first seventeen signs are the same.
\end{theorem}

\begin{proof}
Let $B_m$ be the $m$-fold convolution of $\frac12\mathbf1_{[-1,1]}$.
Use the test and its Fourier transform
\[
 f_w(x)=2B_{24}(x)\cos(wx),\qquad
 F_w(v)=\sum_{b=\pm1}\operatorname{sinc}(v+bw)^{24},
 \qquad \operatorname{sinc}(x)=\frac{\sin x}x,
\]
where $\operatorname{sinc}(0)=1$ and the sum has two terms even
when $w=0$. With $d_\rho$ as in Theorem~\ref{gauss497},
subtracting the two explicit formulas as in \eqref{gauss497identity} gives
\[
 \sum_{\Im\rho>0}d_\rho\Re F_w((\rho-1/2)/i)
 =-\sqrt5\sum_{p^j\le e^{24}}
   \epsilon_{p,j}\frac{\log p}{p^{j/2}}f_w(j\log p).
\]
Here $\operatorname{supp}f_w\subset[-24,24]$ and
$F_w(v)=O((1+|\Re v|)^{-24})$ on each fixed horizontal
strip. Thus the prime sum is finite and the zero sum converges
absolutely by the zero count for the two Hecke functions.

Order the combined lists for $W,N,V$ below $T$ by increasing
positive ordinate. Let $x_i,r_i$ be the centers and radii in actual
units and set $e_i=1$ for $N$, $e_i=2$ for $W,V$. As in
\eqref{gauss497remote}, the zeros above $T$ contribute at most
\[
 G\sup_{y\ge T,\ |\delta|\le1/2}(3+y^2)|F_w(y+i\delta)|,
 \quad
 G=24-\sum_i\frac{e_i}{9/4+(x_i+r_i)^2}.
\]
Put $u=T-w>\pi/2$, $b=\max(u,3.14)$. Since
$|\sin(v+i\delta)|\le\cosh(1/2)<1.128$, we have for $y\ge T$
\[
 (3+y^2)|\operatorname{sinc}(v+i\delta)|^{24}
 \le\begin{cases}
 (3+T^2)(1.128/(T+w))^{24},&v=y+w,\\
 (3+(b+w)^2)(1.128/b)^{24},&v=y-w\ge b.
 \end{cases}
\]
Indeed $(3+y^2)/(y\pm w)^{24}$ decreases in the indicated ranges.
For $u\le3.14$ take the larger of the second bound and
\[
 (3+T^2)\left(\frac{\sin^2u+0.522^2}{u^2+1/4}\right)^{12}.
\]
Indeed for $u\le v=y-w\le3.14$ the ratio
$(\sin^2v+\sinh^2\delta)/(v^2+\delta^2)$ increases with
$|\delta|$, by $\sin^2v\le v^2$ and the positive series for
$\sinh^2\delta$. Then $\sin v$ decreases,
$\sinh(1/2)<0.522$ and $(3+y^2)/(v^2+1/4)^{12}$ decreases.

Use the moments in Lemma~\ref{longmoments} at cutoff $24$.
For a bin with midpoint $x$ and half-width $h=1/32$ write
$g=x+h-\log(p^m)$ and $y=g-h$. Thus $|y|\le h$ and
$f_w(\log(p^m))=f_w(x-y)$. Compute the Taylor coefficients
$A_j=(-1)^j f_w^{(j)}(x)/j!$ through $j=4$ using the formula
obtained by successive integration of the box function,
\[
 B_m(x)=\frac{\sum_{k=0}^{m}(-1)^k\binom mk(m-x-2k)_+^{m-1}}
 {2^m(m-1)!}.
\]
With the replacement $y^4\mapsto h^2 y^2-h^4/8$ the new
coefficients are
\[
 (C_0,C_1,C_2,C_3)=(A_0-h^4A_4/8,A_1,A_2+h^2A_4,A_3).
\]
Since $|8z^4-8z^2+1|\le1$ on $[-1,1]$, the error per
unit of exact weight is bounded by
\[
 \frac{|A_4|h^4}8+\frac{2h^5}{120}
 \sum_{j=0}^5\binom5j w^{5-j}B_{24-j}((x-h-j)_+)
 +2\cdot10^{-13}\sum_{j=0}^3 |C_j|(1+h)^j+10^{-25}.
\]
Indeed each $B_m$ is even and nonincreasing on $[0,\infty)$.
Induction and iteration of
$2B_m'(v)=B_{m-1}(v+1)-B_{m-1}(v-1)$ give
\[
 \sup_{|v-x|\le h}|B_{24}^{(j)}(v)|
 \le B_{24-j}((x-h-j)_+)\qquad(0\le j\le5).
\]
The last two errors come from translating the moments and rounding.
By Lemma~\ref{longmoments} it suffices to note that the sum of the absolute coefficients of $(g-h)^j$ in $g$
is $(1+h)^j$, and $1.001$ times the stored mass bounds the true mass.

For phases $e^{it}$,
$|t|\le64$, use the degree $30$ Taylor sum at $t/128$ and seven
squarings, rounding down at scale $10^{36}$ in the argument,
Taylor recurrence and each coordinate after squaring. Coordinate
errors are below $10^{-30}$, since the initial Taylor remainder
is at most $2^{-31}/31!$, the recurrence adds less than $100$
rounding units and each squaring amplifies errors in modulus by
at most three before rounding. Use integer square roots for
$\sqrt5$ at that scale. The $10^{-25}$ allowance suffices
since $|B_{24}^{(j)}|\le1/2$ for $j\le5$, $w\le5/2$.
For the remote bound increase $|\sin u|$ by $10^{-29}$.

Set $S=10^{21}$. For a signed prime sum with center $P_0$ and
combined error $E$, use $\lfloor SP_0\rfloor$ with error
$1+\lceil SE\rceil$. For $F_w(x_i)$ round the scaled center down
and allow one plus the ceiling of
\[
 S\sum_{t=x_i\pm w}
 \left(12r_i\min(1,|\operatorname{sinc}t|+r_i/2+10^{-24})^{23}
      +10^{-22}\right).
\]
Here $|t|>10^{-5}$ in every test, and
$\operatorname{sinc}t=\int_0^1\cos(tz)\,dz$ gives
$|\operatorname{sinc}'t|\le\int_0^1 z\,dz=1/2$.

Starting with the empty vector, append each possible
$d_i\in\{-e_i,-e_i+2,\ldots,e_i\}$. Retain an extension only if
it satisfies the partial sum inequality of Theorem~\ref{gauss25}
at all four frequencies, with the new integer center and error
in place of $10^{12}b_t,10^{12}D_t$. This gives
\[
\begin{array}{c|c|r|r|r|r}
 T&8w&\#\text{ pairs}&\text{last index tested}
 &\text{maximum retained}&\text{final count}\\\hline
 3.65&0,3,10,11&50&43&58&1\\
 4.22&0,3,14,17&59&50&137&1
\end{array}
\]
The unique vectors have the stated signs at the $N$ pairs and
zero elsewhere. For $T=3.65$ the next two pairs are simple
$N$ pairs, hence each has nonnegative orders for both $U,U'$
regardless of sign. The next possible obstruction starts at the
$W$ interval with lower endpoint $3.343543382852$. For $T=4.22$
the next interval begins at $3.763867084477$. The order identities
in Theorem~\ref{gauss25} now give the result.
\end{proof}

\subsection*{Locating the zeros on the critical line}

We now verify the hypotheses of Theorem~\ref{compact36}.
For $W,N$ the sign changes on the line account for the entire
zero counts of Section~\ref{signedreal}, including multiplicities.

\begin{proposition}\label{sharpaxis}
Through height $5.55$ the divisors in the open strip of $L(s,W)$
and $L(s,N)$ consist of $34$ and $33$ simple pairs
$1/2\pm i\gamma$, respectively. For each function in increasing
order, $\gamma\in10^{-12}(a_j-r_j,a_j+r_j)$ with the entries of
\eqref{compact36windows} followed by
\begin{equation}\label{sharpaxiswindows}
\begin{array}{r|rr@{\qquad}r|rr}
 \multicolumn{3}{c}{W}&\multicolumn{3}{c}{N}\\
 j&a_j&r_j&j&a_j&r_j\\ \hline
26&4369271516711&2743&24&4238033080185&160388\\
27&4487518231642&4182&25&4414314984709&248364\\
28&4637266947559&5482&26&4640489313011&3167785\\
29&4796375805129&10387&27&4723561934386&11459140\\
30&4900863288882&12201&28&4830959908449&950000000\\
31&5097530483631&15668&29&4833643090551&950000000\\
32&5286332904105&73365&30&5029453855341&8322606\\
33&5367069806410&122748&31&5221017117481&77752289\\
34&5494543450204&111970&32&5235518102394&77527617\\
 &&&33&5441783973767&7295070
\end{array}
\end{equation}
In particular the intervals through $3.65$ have indices $1$--$21$
for $W$ and $1$--$20$ for $N$. Through $4.22$ they are exactly
all $25$ and $23$ entries of \eqref{compact36windows}.
\end{proposition}

\begin{proof}
We certify opposite signs at the endpoints. Use the notation
of Lemma~\ref{quinticboxerror}, with $z=iy$, $y\in\R$.
Set $a=10,8$ for $W,N$, respectively, $c_0=2a-1/2$ and
$\delta=\pi/(4a-1)$. In the initial integral replace $H_R(s)$ by
$F(s)H_R(s)$, where
\[
 F(s)=1\quad\text{or}\quad F(s)=\cos^{10}(\delta s).
\]
Since $F$ is even and $F(iy)>0$, the sign of $F(iy)H_R(iy)$
is that of $H_R(iy)$. Stirling's formula justifies the contour
shift since $10\delta<\pi d/4$. Take $F=1$ through height $3.65$
and the second choice on the remaining intervals.

\paragraph{Coefficient tail.}
Take $q=27/25$. Bounding the absolute local series
$F_{p,R}(p^{-q})$ by $(1-p^{-q})^{-d}$ for $p\ge10^6$ and
using the Frobenius classes and the ramified factor below $10^6$ gives
\[
 \sum_{n\ge1}|a_n|n^{-q}\le
 A=\left(1+\frac1{q-1}\right)^d
 \prod_{p<10^6}F_{p,R}(p^{-q})(1-p^{-q})^d
 <\begin{cases}9&R=W,\\28&R=N.\end{cases}
\]
Use $|K_z(s)|\le2/c_0$ on the initial line. For $F=1$ the
angle $1/5$ gives the tail bound
\[
 B=\left(\frac X{N_0}\right)^{c_0}N_0^{q-1/2}A
 \left(\frac{\Gamma(a)}{\Gamma(1/4)}\right)^d
 (50/49)^{ad}\frac2{c_0}\frac{10}{\pi d}<8\cdot10^{-16}.
\]
For the second choice $|F(c_0+it)|=\sinh^{10}(\delta t)$.
Use angle $1/2$ instead and put $v=d/4$. The tail is bounded by
\[
 B\left(\frac{49/50}{\cos(1/2)}\right)^{ad}\frac d{10}
 \frac{10!\,\delta^{10}}{\prod_{j=0}^{10}(v+(2j-10)\delta)}
 <0.002 B.
\]
Indeed with $u=e^{-2\delta t}$ and $\mathrm B(x,y)$ the beta integral,
\[
 \int_0^\infty e^{-vt}\sinh^{10}(\delta t)\,dt
 =\frac{\mathrm B(v/(2\delta)-5,11)}{2^{11}\delta}
 =\frac{10!\,\delta^{10}}{\prod_{j=0}^{10}(v+(2j-10)\delta)}.
\]
Here $v>10\delta$ in both cases.

\paragraph{Quadrature.}
Shift the finite polynomial integral to $s=1/4+it$.
Use $h=1/64$, $s_k=1/4+ikh$, $|k|\le1280$.
For each bin $[b,b+w_b)$ write $w=w_b-1$ and put
\[
 \mu_j=\sum_b m_b b^{-3/4}(w/b)^j,\qquad
 \mu_0<1400,\quad \mu_4<1.565\cdot10^{-12},\quad
 \mu_5<3.132\cdot10^{-16}.
\]
For $|\Im t|\le0.18$, the gamma argument has real part
$\alpha\in[0.285,0.465]$. Thus
\[
 |D(s)|\le N_0^{0.18}\mu_0<90\cdot1400,\qquad
 |K_z(s)|\le2/0.07<29.
\]
Using angle one, log convexity gives
$\Gamma(\alpha)\le\Gamma(1/4)$, while
$(\cos 1)^{-d\alpha}\le2^{6\cdot0.465}<8$. Hence
$|G(s)|\le5000\cdot8 e^{-5|\Re t|/2}$, since $X^{0.43}<5000$.
With $|F(s)|\le e^{10\delta|\Re t|}$ the periodization error
is at most
\[
 \frac{2\cdot90\cdot1400\cdot29\cdot5000\cdot8}
      {e^{2\pi\,0.18/h}-1}\frac{2}{1.4\cdot2\pi}<3\cdot10^{-21}.
\]
On real $t$ use angle $1.4$, $\cos(1.4)>0.16$,
$\Gamma(3/8)\le8/3$ and $\Gamma(1/4)>3.6$. Thus
$|G(s)|\le130\cdot12 e^{-0.7d|t|}$.
For $|t|\ge20$ we have
$|F(s)|\le\cosh^{10}(\delta t)\le(0.55e^{\delta|t|})^{10}$.
With $v'=0.7d-10\delta>2.69$ the discarded samples contribute at most
\[
 130\cdot12\cdot8\cdot1400\cdot0.55^{10}
 \frac{e^{-20v'}}{\pi v'}<3\cdot10^{-20}.
\]

\paragraph{Moment correction.}
For $\lambda=1/2+s_k$ expand $n^{-\lambda}$ at $b$ through
degree four. To use only the first four stored moments, replace
$A_{b,4}$ by
\[
 \widehat A_{b,4}=2w A_{b,3}-\tfrac54 w^2 A_{b,2}
            +\tfrac14 w^3 A_{b,1}-\tfrac1{128}w^4 A_{b,0}.
\]
For $w>0$, $u=n-b$, the residual in $u^4$ is
$w^4\cos(4\arccos(2u/w-1))/128$, and for $w=0$ it is zero.
Together with the integral remainder this contributes at most
\[
 \sum_{|k|\le1280}|F(s_k)K_z(s_k)|E_k,\qquad
 E_k=\frac h{2\pi}|G(s_k)|\left|\binom{-\lambda}4\right|
 \left(\frac{\mu_4}{128}+\frac{\mu_5|\lambda+4|}{5}\right).
\]
Indeed for $0\le u\le w$ the integral remainder after
degree four in $(1+u/b)^{-\lambda}$ is bounded by
$|\binom{-\lambda}4|\,|\lambda+4|(u/b)^5/5$.
Combine the two kernel fractions before bounding their modulus.

In the grouping of Lemma~\ref{quinticboxerror} retain $j\le40$,
$r\le\min(j,4)$, with the substituted fourth moment.
Scale the moments by $128$ for integrality and divide the result
by $128$. Use factors $3+4r+4x$ in the integer polynomials.
Since $|\widehat A_{b,4}|\le2m_b w^4$,
$|\binom{-\lambda}j|\le e^{10\pi}$ by the earlier product
estimate with $\Re\lambda=3/4$, and the radius check is unchanged,
the grouping error is at most
\[
 \frac{130\cdot12\cdot8}{2\pi}(h+2/2.69)
 4\mu_0\cdot5\cdot10^{13}\frac{50}{16^{41}}<10^{-24}.
\]
Thus apart from the $E_k$ sum, allow $8.2\cdot10^{-16}$ for
$F=1$ and $2\cdot10^{-18}$ for the other choice.

\paragraph{Endpoint checks.}
For both $W$ and $N$, use the full moment sums at cutoff
$2^{36}$. At $144$ bits check the bound for $\mu_0$ and compare
the enclosures of $\mu_4,\mu_5$ with the preceding bounds.
Use units of $10^{-30}$. For the first table, let $p+iu$ be
the rounded center, with error less than one unit in each
coordinate, and let $e$ bound the local correction.
For the tapered table, round $F(s_k)(p+iu)$ with error less
than one unit in each coordinate. Since the first rounding
has modulus less than $\sqrt2$, an upper integer bound for
$(e+2)|F(s_k)|$ covers the propagated correction and first
rounding together. For the tapered table, henceforth denote the
new rounded center by $p+iu$ and this integer upper bound by $e$.

For $D=10^{12}$ and $Y=a_j\pm r_j$ use the exact value
\[
 K=K_{iY/D}(s_k)=
 \frac{128D^2(16+ik)}{(256-k^2)D^2+4096Y^2+32ikD^2}.
\]
Use $\lfloor\Re((p+iu)K)\rfloor$ with error
$\lfloor e|K|\rfloor+19$, evaluating the latter floor by an integer
square root. Indeed the coordinate errors and two integer roundings
contribute at most $\sqrt2|K|+2\le8\sqrt2+2<19$. By conjugacy the weights
are $1$ for $k=0$ and $2$ for $k>0$. Add the analytic allowance once.
All $67$ intervals are disjoint and all pairs of endpoint values
have strictly opposite signs. Evenness gives the reflected
zeros. These account for the preceding zero counts of $68$
and $66$ with multiplicity, proving simplicity and completeness.
\end{proof}

\subsection*{The quintic quotient through height $7.5$}

To extend Proposition~\ref{quinticF36big} to larger ordinates,
we count the zeros of the completed $\zeta_F$ in a disc and
locate them by sign changes on its vertical diameter. We then
exclude zeros of the denominator in $L(s,V)=\zeta_F(s)/\zeta_\Q(s)$.

\begin{proposition}\label{quinticF75}
The completed Dedekind zeta function of the same field $F$ has
exactly $44$ zeros in $|s-1/2|\le38/5$, all simple and on
the critical line. In $0<\Re s<1$, $|\Im s|\le7.5$, the divisor
of $L(s,V)$ consists of $22$ simple pairs $1/2\pm i\gamma$.
The same assertion holds through height $7.583$.
\end{proposition}
\begin{proof}
Repeat the construction in Proposition~\ref{quinticF36big} with
\[
 r=1444/25,\quad u=z^2/r,\quad N_F=12\cdot10^6,\quad
 c=95/2,\quad s_k=19/2+ik/24.
\]
On the initial line the gamma argument has real part $24$,
$|K_z(c+it)|<1/19$ and $|(c+it)^2-1/4|\le2257+t^2$.
The rotation angle $1/5$ gives an error from $n\ge N_F$ of at most
\[
 (4000/N_F)^{95/2}N_F^{7/10}\cdot14
 (23!\cdot5/16)^5(50/49)^{120}\,\frac{4532}{57}<10^{-46},
\]
since $\int_0^\infty(2257+t^2)e^{-t/2}\,dt=4530<4532$.

Move the finite sum to $\Re s=19/2$. On $|\Re s-19/2|\le9/5$
one has $|D|\le32$, $|K_z|\le20$, $|s^2-1/4|\le130+t^2$,
and the gamma argument has real part $a\in[1,6]$. The rotation
angle one and $\Gamma(a)\le120$ give the integrand bound
\[
 4000^{113/10}\cdot2400^5\cdot32\cdot20\cdot130\, e^{-2|t|}
 <10^{63}e^{-2|t|}.
\]
On the middle line $a=5$, $|K_z|\le2$ and
$|s^2-1/4|\le91+t^2$, giving instead
\[
 4000^{19/2}\cdot240^5\cdot32\cdot2\cdot91\, e^{-2|t|}
 <10^{50}e^{-2|t|}.
\]
Take step $1/24$ and retain $|k|\le2640$. In the expansion in
$u$ the geometric ratio has modulus at most
$r/(19/2)^2=16/25$. Truncating after degree $519$ gives the
following bounds for quadrature, omitted samples and the geometric
tail, respectively.
\[
 \frac{2\cdot10^{63}}{e^{271}-1}<10^{-54},\qquad
 10^{50}e^{-220}/6<10^{-46},\qquad
 10^{50}\frac{25}{144}(16/25)^{520}<10^{-51}.
\]

The $1776647$ nonzero coefficients $a_n$ have sum $7126955$
and occupy $544$ groups. Use moments through order $113$.
For $0\le l\le113$, $|k|\le2640$ we have $|1/2+s_k+l|<166$.
The truncated kernel has modulus at most $(4/19)/(1-16/25)<2$.
Since $n/b(n)\le33/32$,
$\sum_{n<N_F}a_n b(n)^{-10}\le(33/32)^{10}\zeta(10)^5<32$.
The Taylor remainder therefore contributes at most
\[
 10^{50}(166/32)^{114}/114!<10^{-54}.
\]
For the integer evaluation write $w=ik/2640$ and let $d$ be the
largest retained index with $A_{b,d}\ne0$. Form the polynomials
\[
 Q_d=A_{b,d},\qquad
 Q_l=A_{b,l}-\frac{10+l+110w}{b(l+1)}Q_{l+1}
 \quad (0\le l<d).
\]
The contribution of this group is $b^{-ik/24}b^{-10}Q_0(w)$.
The recurrence gives $b^{d-l}(d!/l!)Q_l\in\mathbb Z[w]$, so we
can form the coefficients exactly. At scale $S=3\cdot2^{575}$ round down
the scaled coefficients
of $b^{-10}Q_0$ and evaluate by Horner's rule. Since $|w|\le1$,
each step adds less than $3/S$ to the error, allowing $1/S$
for the coefficient and $\sqrt2/S$ for multiplication.

Use the earlier integer discs at this same scale. Take $130$ terms
for each arctangent, degree $391$ for the logarithm after reduction,
and degree $139$ for exponential phases. The remainders are at most
$5^{-261}$, $4(0.34)^{393}$ and $9\cdot2^{140}/140!$, respectively,
all below $1/S$. For $w=1/4,5+ik/48$ use
\[
 336^{-w}\Gamma(w)=\sum_{j=0}^{1500}
 \frac{(-336)^j}{j!(w+j)}+E,\qquad |E|<3\cdot10^{-145}.
\]
Indeed $336^{1501}/1501!<10^{-145}$ and
$\int_1^\infty v^4e^{-336v}dv<2e^{-336}<10^{-145}$.
In each summand round down $48S(-336)^j/j!$ before division by
$48(w+j)$, whose modulus is at least $12$, then round each
coordinate to within one unit. An additional $6005/S$ suffices
for these operations. The conductor factor uses
$X_0^{19/2}=(69457^{38}(336/\pi)^{95})^{1/4}$.

Round the $520$ coefficient centers at scale $10^{50}$ to obtain
an integer polynomial $P$ of degree $174$. Each disc lies within
$10^{-50}$ of the corresponding coefficient of $10^{-50}P$,
taking the coefficients above degree $174$ to be zero. Summing
these errors and the preceding analytic bounds gives
\[
 \sup_{|u|\le1}|J_r(u)-10^{-50}P(u)|<10^{-45}.
\]
The modulus polynomial $C(1+\cos\theta)=|P(e^{i\theta})|^2$
with coefficients $c_j$ satisfies
\[
 c_0=12403129403260611838214086908883357950^2,
\]
\[
 \sum_{j=0}^k2^jc_j\binom{174-j}{k-j}\ge c_0\binom{174}k
 \quad(0\le k\le 174).
\]
Indeed set $x=(1+\cos\theta)/2$. The coefficient of
$x^k(1-x)^{174-k}$ in $C(2x)$ is the sum on the left, by
multiplying each $x^j$ by $(x+1-x)^{174-j}$. Thus
$C(2x)\ge c_0$ and $|10^{-50}P|>10^{-30}$ on the circle.
The reversed polynomial recursion gives $22$ interior zeros,
all comparisons strict. Rouch\'e transfers this count to $J_r$.

For $j=1,\ldots,22$ put $v_j=10^{-18}a_j$,
$v'_j=10^{-18}(a_j+3)$. The lower endpoints are given by
\begin{equation}\label{quinticF75windows}
\begin{array}{r|r@{\qquad}r|r}
j&a_j&j&a_j\\\hline
1&496811644466448999&12&4234224300958790756\\
2&1010009191525468259&13&4823624529832467497\\
3&1303697682216776757&14&4994988002455460930\\
4&1709531218268646326&15&5259297798567824989\\
5&2465692341460263700&16&5568002709180140237\\
6&2658154256749096241&17&6100877640135668605\\
7&2857217143575803979&18&6246823045209417354\\
8&3116313074941084243&19&6578700131112773780\\
9&3394943302324358888&20&6967491155558985748\\
10&3784157787291066918&21&7167461409637446176\\
11&4124534299128166321&22&7443146584931218083\\
\end{array}
\end{equation}
With $B(v)=\lfloor P(-25v^2/1444)\rfloor$, exact integer
substitution gives in every line
\[
 (-1)^{j-1}B(v_j)>10^{20},\qquad (-1)^j B(v'_j)>10^{20}.
\]
Since $10^{-50}(10^{20}-1)>10^{-45}$, the signs transfer to
$J_r(-v^2/r)$. The $22$ disjoint intervals $(v_j,v'_j)$ therefore
give $22$ distinct negative real zeros in $u$, exhausting the count
with multiplicity. Under $u=(s-1/2)^2/r$ each yields a simple pair
$1/2\pm i\gamma_j$ with $v_j<\gamma_j<v'_j<7.5$.

To exclude denominator zeros it suffices by
the denominator estimate in the proof of
Proposition~\ref{quinticF36big} and reflection to treat
$1/2\le\sigma\le1$, $4.25\le|t|\le7.6$. Euler summation from
$n=2$ gives
\[
 2^s(\zeta_\Q(s)-1)=
 \frac2{s-1}+\frac12+\frac{s}{24}
 -\frac{s(s+1)(s+2)}{5760}+R,\qquad
 |R|\le\frac{|s(s+1)(s+2)|}{5760}\frac{|s+3|}{\sigma+3}.
\]
The first three terms together have real part in $(0,0.55)$
and imaginary part of modulus below $0.48$ since the two
imaginary contributions have opposite signs. The last two terms
together have modulus below $0.35$, using
$|s|<7.7$, $|s+1|<7.9$, $|s+2|<8.2$, and
$|s+3|/(\sigma+3)<2.4$. Hence
$|2^s(\zeta_\Q(s)-1)|<\sqrt2\le|2^s|$. Finally
$1/4+7.583^2=57.751889<1444/25$.
\end{proof}

\paragraph{Reproduction.}
For the $788\,060$ primes below $12\cdot10^6$ use the Frobenius
orders at unramified primes and the local factor at $P=69457$
as in Proposition~\ref{quinticF36big}.

\subsection*{A shifted Poisson bound for powers of the sinc function}

For the tests in Section~\ref{compactsection}, bound the contribution
of zeros above $T$ by comparing the two translates of
$\operatorname{sinc}^{24}$ with the Poisson kernel
centered at $T$. Keep $e_\rho,d_\rho,C$ as in
Theorem~\ref{gauss497} and write $\rho-1/2=\delta+\mathrm{i}\gamma$.

\begin{lemma}\label{highmodremote}
Suppose $3.65\le T\le5.6$, $w\ge0$ and $u=T-w\ge1.6$.
Assume the zeros of $C$ through height $T$ consist precisely of
pairs $\pm\mathrm{i}\gamma_i$ of multiplicity $e_i$, where
$0<y_i-h_i<\gamma_i<y_i+h_i\le T$.
Put $a=0.65$ and
\[
 \begin{aligned}
 D&=-0.57+\sum_{j=0}^{18}
 \left(\frac1{j+1}-\frac{j+0.575}{(j+0.575)^2+T^2/4}\right),\\
 M&=76+5.31+7.1+12D-
       \sum_i e_i\sum_{\pm}\frac{a}{a^2+(T\pm y_i+h_i)^2},\\
 H_b(x)&=\frac{(a+0.5)^2+x^2}{a}
             \left(\frac{1.128}{x+b}\right)^{24}.
 \end{aligned}
\]
If $u\le3.14$, put
\[
 s=\sum_{j=0}^{10}\frac{(-1)^j u^{2j+1}}{(2j+1)!},\qquad
 L=\frac{a^2-1/4}{a}\left(\frac{s^2+0.5211^2}{u^2+1/4}\right)^{12}.
\]
Otherwise put $L=0$. For $\ell=3.14,3.16,\ldots,4.48$ with
$r=\ell+0.02\ge u$ put
\[
 v=r-3.14,\quad p=\min(1,v-v^3/6+v^5/120),\qquad
 B_\ell=\frac{(a+0.5)^2+(r-u)^2}{a}
   \left(\frac{p^2+0.5211^2}{\ell^2+1/4}\right)^{12}.
\]
Then, taking an empty maximum of the $B_\ell$ to be zero,
\[
 \begin{aligned}
 &\left|\sum_{\gamma>T}d_\rho\Re\sum_{\pm}
   \operatorname{sinc}(\gamma-\mathrm{i}\delta\pm w)^{24}\right|\\
 &\qquad\le M\bigl(\max\{L,\max_\ell B_\ell,H_u(\max(0,4.5-u))\}
                     +H_{T+w}(0)\bigr).
 \end{aligned}
\]
\end{lemma}

\begin{proof}
Take the real part of the logarithmic derivative of $C$ at
$a+\mathrm{i}T$ as in Theorem~\ref{hermitehigh}. The conductor
and the two Euler bounds are unchanged. The digamma series has
nonpositive terms for $j\ge19$ since
$0.425(j+0.575)\ge0.425(19+0.575)>5.6^2/4\ge T^2/4$,
giving the upper bound $D$. Subtracting the known pairs and
discarding the remaining negative ordinates leaves
\[
 \sum_{\gamma>T}e_\rho J(\gamma-T,\delta)\le M,\qquad
 J(x,\delta)=\frac12\sum_{\pm}
     \frac{a\pm\delta}{(a\pm\delta)^2+x^2},
\]
where we used reflection in the critical line.

For $x=\gamma-T$, $d=\delta^2$ put
\[
 F(t,d)=|\operatorname{sinc}(t-\mathrm{i}\delta)|^{24}
       =\left(\frac{\sin^2 t+\sinh^2\sqrt d}{t^2+d}\right)^{12}.
\]
For $1.6\le t=u+x\le3.14$ the ratio $F(t,d)/J(x,\delta)$
decreases with $x$. Indeed the logarithmic derivative of $F$
is at most $-24t/(t^2+1/4)<-20/3$ and each term of $J$ has
logarithmic derivative at least $-1/(a-1/2)=-20/3$.
At $x=0$ the ratio is $(a^2-d)F(u,d)/a$. Its logarithmic
derivative in $d$ is at least
\[
 12\left(\frac{\tanh\sqrt d}{\sqrt d}-\frac1{u^2}\right)
 -\frac1{a^2-d}
 \ge12\left(\frac{11}{12}-\frac1{1.6^2}\right)
       -\frac1{a^2-1/4}>0 ,
\]
by $\tanh z\ge z-z^3/3$ for $z\ge0$, with the quotient
interpreted by continuity. Thus the ratio is at most $L$,
using $\sin u\le s$ and $\sinh(1/2)<0.5211$ by Taylor expansion.

For $t\ge3.14$ the same derivative estimate without
$-1/(a^2-d)$ shows that $F(t,d)$ increases with $d$ wherever
it is positive, and continuity covers the zeros. On $[\ell,r]$,
\[
 |t-\pi|\le v\le1.36,\qquad
 |\sin t|\le\sin v\le p,\qquad
 J(x,\delta)\ge\frac{a}{(a+0.5)^2+x^2}.
\]
Thus for $t=u+x$ in this interval, $0\le x\le r-u$ gives
$F(t,d)/J(x,\delta)\le B_\ell$. Finally
$|\sin(t-\mathrm{i}\delta)|\le\cosh(1/2)<1.128$ gives
$F(b+x,d)/J(x,\delta)\le H_b(x)$.
For $b=u,T+w$ the upper bounds decrease with $x\ge0$ since
$b\le9.6$ and
\[
 24((a+0.5)^2+x^2)-2x(x+b)
 =22(x-b/22)^2+24(a+0.5)^2-b^2/22>0 .
\]
Use the first for $u+x\ge4.5$ and the second for all $x\ge0$.
The result follows from $|d_\rho|\le e_\rho$.
\end{proof}

\subsection*{Allocation of the first seventy-five pairs}

Combining the ordinate bounds of Section~\ref{compactsection} with
the order identities of Theorem~\ref{gauss25}, we determine the signed orders at the first $75$ pairs in the combined
list for $W,N,V$. These include the first $30$ pairs of $N$.

\begin{theorem}\label{compact36high}
In the quintic example all nontrivial irreducible Artin functions
are holomorphic in $0<\Re s<1$, $|\Im s|\le5.259297798566$.
There the two degree-three factors have between them precisely
the first $32$ simple pairs of $N$ in Proposition~\ref{sharpaxis},
with each pair belonging to just one factor. For the first $30$
pairs the signed orders are those of Theorem~\ref{compact36}
followed by
\[
 (-,+,-,+,+,-,+,+,-,-).
\]
\end{theorem}

\begin{proof}
Put $T=5.55$. Take the $34$ pairs of $W$ and $33$ pairs of $N$
from Proposition~\ref{sharpaxis}. By Proposition~\ref{quinticF75}
there are $15$ pairs of $V$ in this range. Round the corresponding
lower endpoints in \eqref{quinticF75windows} to the nearest multiple
of $10^{-12}$ and allow radius $10^{-12}$. The $82$ intervals are
disjoint. In the notation of Theorem~\ref{compact36} take
\[
 8w\in\{0,3,8,17,25,27,31\}.
\]
Use Lemma~\ref{highmodremote} for the zeros above $T$.
For $\log n\le14$, extend the moment recurrence of
Lemma~\ref{longmoments} through degree $8$. If $E_j$ denotes
the error in the contribution of $n=p^m$ to moment $j$, then
\[
 E_{j+1}\le E_j/16+\eta w_n+1/S_0,\qquad
 w_n=(\log p)/\sqrt n,\qquad S_0=2^{74},
\]
where $\eta$ is the logarithm error in that lemma. Thus the same
error bound holds. At cutoff $1202604$ the first four entries agree
exactly with the earlier ones. Only the two classes of order five
contribute, and a power of order five must come from a Frobenius
element of order five.

In these bins use the Taylor coefficients $A_j$ through degree
$8$ without reduction. The error per unit weight is at most
\[
 \frac{2h^9}{9!}\sum_{j=0}^9\binom9j w^{9-j}
 B_{24-j}((x-h-j)_+)
 +2\cdot10^{-13}\sum_{j=0}^8|A_j|(1+h)^j+10^{-25}.
\]
This follows from the same iterated difference bound as before.
Keep the earlier cubic calculation in the remaining bins.
For all phases use $t/256$ and eight squarings since $|t|\le128$.
The coordinate error remains below $10^{-30}$, and the rounding
allowance suffices since $\exp((1+w)(1+h))<200$.

For the ordinate errors, in the summand indexed by $t=x_i\pm w$
replace $12r_i$ by
\[
 24r_i\left(
 \left|\frac{\cos t-\operatorname{sinc}t}{t}\right|
 +r_i/3+10^{-18}\right).
\]
Indeed $\operatorname{sinc}'t=(\cos t-\operatorname{sinc}t)/t$
and $|\operatorname{sinc}''t|\le\int_0^1 z^2\,dz=1/3$.
Since $|t|>10^{-5}$, the added $10^{-18}$ covers rounding in the
first derivative.

Use Lemma~\ref{longmoments} at $L=24$ together with the
additional moments through degree eight computed above.
Starting with the empty vector, at most $72$ initial segments survive
at any stage. At steps $64$ through $75$ the successive counts
are
\[
 1,2,2,2,5,9,11,9,6,5,2,1.
\]
The unique remaining vector has signed order zero at each
$W,V$ pair and the stated signs at the $N$ pairs. Pairs $76,77$
are simple $N$ pairs, so $d_i=\pm1$ and each belongs to exactly
one of $U,U'$. The lower endpoint for pair $78$ is
$5.259297798567$. Now apply the order identities of
Theorem~\ref{gauss25}.
\end{proof}

\section{A higher precision certificate for the quintic example}
\label{longquintic}

We raise the coefficient cutoff for $W,N$ in Section~\ref{compactsection}
from $2^{36}$ to $2^{38}$ and narrow the intervals for their zeros. Together with
the refined intervals for $V$, these yield the signed orders at
the first $92$ pairs of $N$.

\subsection*{A higher precision integral estimate}

For $(R,d)=(W,5),(N,6)$ we refine the estimate of
Lemma~\ref{quinticboxerror}. Retain its notation with the following
parameters.
\[
 N_0=2^{38},\qquad B_0=2^{19},\qquad
 s_k=\tfrac34+ikh,\quad h=1/128,\qquad J=5120 .
\]
Use the same intervals $I_b$ of scale $4096$, their widths $w_b$,
the centers $m$ and the check $16(|b-m|+w_b-1)\le m$.
From the exact moments $A_{b,r}$ through $r=8$ form
\begin{align*}
 C_{m,j}&=\sum_{b\mapsto m}\sum_{r=0}^{\min(8,j)}
       \binom jr(b-m)^{j-r}A_{b,r},\qquad 0\le j\le60,\\
 D_*(s)&=\sum_m m^{-1/2-s}\sum_{j=0}^{60}
      \binom{-1/2-s}{j}\frac{C_{m,j}}{m^j},&
 Q_R(z)&=\frac h{2\pi}\sum_{|k|\le J}
 G(s_k)D_*(s_k)K_z(s_k).
\end{align*}
As before put $\mu=\sum_b m_b b^{-5/4}$ and
$\mu_w=\sum_{w_b>1}m_b b^{-5/4}$.

\begin{lemma}\label{quintichigh38}
If $\mu\le50$ and $\mu_w\le5$, uniformly for $|\Re z|\le1/2$,
\[
 |H_R(z)-Q_R(z)|<
 \begin{cases}
 5.2\cdot10^{-26}&R=W,\\
 4\cdot10^{-23}&R=N .
 \end{cases}
\]
\end{lemma}
\begin{proof}
Take
\[
 (X_d,B_d,a)=
 \begin{cases}
 (280000000,2200000,16)&d=5,\\
 (156000000,1400000,13)&d=6.
 \end{cases}
\]
Then $X<X_d$ and $X_d^{3/4}<B_d$. Convexity on the unit
intervals centered at $n\ge2$ gives
$\zeta(6/5)\le1+\int_{3/2}^\infty u^{-6/5}\,du
=1+5(2/3)^{1/5}<45/8$.
In Euler's integral substitute $u=x^4$. Restrict to
$0\le x\le3/2$ and use the lower Taylor bound of degree $25$
in $x^4$ for $e^{-x^4}$ to obtain
\[
 \Gamma(1/4)>4\sum_{j=0}^{25}
 \frac{(-1)^j(3/2)^{4j+1}}{(4j+1)j!}>18/5 .
\]

Use the integral of Lemma~\ref{quinticboxerror} with
$c_0=2a-1/2$. Keep the coefficient tail on this initial line.
Since $|a_n|\le d_d(n)$,
\[
 \sum_{n\ge N_0}|a_n|n^{-2a}\le
 N_0^{6/5-2a}\zeta(6/5)^d.
\]
The gamma estimate there with $\theta=1/10$ and
$\cos\theta\ge199/200$ yields decay $e^{-d|t|/20}$.
Thus the tail contributes at most
\[
 \left(\frac{X_d}{N_0}\right)^{c_0}N_0^{7/10}
 \left(\frac{45}8\frac{5(a-1)!}{18}\right)^d
 \left(\frac{200}{199}\right)^{ad}
 \frac{2}{c_0-1/2}\frac{20}{\pi d}
 <\begin{cases}
 2.6\cdot10^{-26}&d=5,\\
 3.9\cdot10^{-23}&d=6 .
 \end{cases}
\]

Move the integral of the finite Dirichlet polynomial to
$s=3/4+it$. In $|\Im t|\le0.18$ the polynomial has modulus
at most $N_0^{0.18}\mu\le120\mu$. The periodization estimate of
Lemma~\ref{quinticboxerror} then bounds the error by
\[
 \frac{2\cdot280000000\cdot64\cdot29\cdot120\mu}
      {e^{2\pi\cdot0.18/h}-1}\frac{0.8}{2\pi}
 \le 3\cdot10^{-50}\mu .
\]
For real $t$, put $A_d=B_d(7/10)^d<370000$.
Since $2^{5/8}\Gamma(5/8)/\Gamma(1/4)\le2^{5/8}(4/9)<7/10$,
\[
 |G(3/4+it)|\le A_d e^{-d|t|/2}.
\]
Omitting $|kh|>40$ contributes at most
$8A_d\mu(4/d)e^{-20d}/(2\pi)\le2\cdot10^{-38}\mu$.

At $\lambda=5/4+it$ put $P_9(t)=|\binom{-\lambda}{9}|$.
Then $P_9(0)<2$ and for $t\ge0$,
\[
 (\log P_9)'(t)\le\sum_{r=0}^8\frac1{2(5/4+r)}<1.3.
\]
For $w_b=1$ the Taylor polynomial of degree eight at $b$ gives
$n^{-\lambda}$ exactly. Otherwise $(n-b)/b<1/4096$, so the
remainder has modulus at most $b^{-5/4}P_9(t)/4096^9$. Using
$P_9(t)<2e^{1.3|t|}$ and $h\sum_k e^{-v|kh|}\le h+2/v$ for
$v>0$, we bound the total error by
\[
 \frac{16A_d\mu_w}{2\pi\cdot4096^9}
 \left(h+\frac2{d/2-1.3}\right)
 \le\begin{cases}
 5\cdot10^{-27}\mu_w&d=5,\\
 1.6\cdot10^{-27}\mu_w&d=6.
 \end{cases}
\]
To compare with $D_*$, expand about $m$ and collect the powers
of $n-b$. For $0\le r\le8$ the coefficient of $(n-b)^r$ is
\[
 m^{-\lambda}\sum_{j\ge r}\binom{-\lambda}j
 \binom jr\frac{(b-m)^{j-r}}{m^j}
 =\binom{-\lambda}r b^{-\lambda-r}.
\]
Local absolute convergence justifies the identity. Thus the full
series in $j$ recovers the Taylor polynomial just estimated.
To bound the tail $j>60$ we include all $0\le r\le j$ with
absolute values, as in Lemma~\ref{quinticboxerror}, and use
\[
 \left|\binom{-\lambda}j\right|\le (j+1)e^{\pi|t|/2},
 \qquad \sum_{j\ge61}(j+1)16^{-j}<67/16^{61}.
\]
Since $(b/m)^{5/4}<2$ and $(d-\pi)/2>0.9$, grouping contributes at most
\[
 \frac{8\cdot370000}{2\pi}\frac{2\mu\cdot67}{16^{61}}
 \left(h+\frac2{0.9}\right)\le6\cdot10^{-66}\mu .
\]
Summing these rational bounds proves the assertion.
\end{proof}

\paragraph{Exact arithmetic for the larger cutoff.}
For $W$ and $N$ use $32$-bit ordinary integers,
$64$-bit unsigned arithmetic and $128$-bit integer products
at cutoff $N_0=2^{38}$.
Use the earlier local series, recursing on prime powers
$p^e<N_0$ with $p<B_0$ and sieving the remaining primes in
segments. Indeed $B_0^2=N_0$, so
\[
 n<N_0,\quad p\mid n,\quad p\ge B_0
 \quad\Longrightarrow\quad n/p<B_0\le p .
\]
Thus the sieve encounters each such $n$ exactly once.

The products of a saved cofactor and
a sieved prime are below $2^{57}$, as are the trial prime powers
after the last multiplication. For $e\le37$ the local coefficient
is bounded by $\binom{42}5$ and the largest numerator in the
binomial formulas is at most $42\cdot41\cdot40\cdot39\cdot38<2^{31}$.
The previous coefficient is checked below $2^{46}$ in absolute
value before recursion, so the product fits in signed 128 bits.
The earlier modular reduction proof still applies since
$(2^{16}+5+25\cdot68)p^2<2^{64}p$
for $p<2^{38}$.

We can bound the coefficients before the computation. For
$p\ge37$ and either series,
\[
 |a_{p^j}|\le\binom{j+5}{5}\le6^j\le p^{j/2}.
\]
The middle inequality follows by counting multisets and ordered
lists of length $j$ on six symbols. For $p<37$ the root counts
$\deg\gcd(f,X^p-X)$ are
\[
 \begin{array}{c|rrrrrrrrrrr}
 p&2&3&5&7&11&13&17&19&23&29&31\\ \hline
 \#&0&2&0&0&0&1&2&2&2&2&0 .
 \end{array}
\]
Root counts $2,0$ correspond to Frobenius orders $d=3,5$,
respectively. In these cases the local series give
$|a_{p^j}|\le1+\lfloor j/d\rfloor\le 2^{\lfloor j/d\rfloor}\le p^{j/2}$.
At $13$ the order is two. Put $k=\lfloor j/2\rfloor$.
For $W$ the coefficient is $\binom{k+2}2\le3^k$, and for $N$
its modulus is at most $2\binom{k+3}3\le2\cdot4^k$.
For $k\ge1$ both bounds are at most $13^k$, and $j=1$ gives
$1,-2$. Thus by multiplicativity and $w_b\le2^{25}$,
\[
 |a_n|\le\sqrt n<2^{19},\qquad
 m_b<2^{25+19},\qquad |A_{b,r}|<2^{44+25r}\quad(0\le r\le8),
\]
where $A_{b,r}$ denotes the signed moment of order $r$ at $b$.

As a further check, verify $|a_n|<2^{46}$
and $m_b<2^{46}$ after each addition. The mass addition fits
in $64$ bits before the check. For $v=n-b<2^{25}$ each partial
moment therefore has absolute value below $2^{46+8\cdot25}=2^{246}$.
Represent residues modulo $2^{256}$ by four unsigned $64$-bit
integers, extending the sign of negative inputs. Propagate carries
in unsigned $128$-bit arithmetic for addition and multiplication
by $v$. Since $2^{246}<2^{255}$, the signed representatives give
the exact moments.
Verify that the cutoff and final sieve endpoint both equal
$2^{38}$. For each nonzero mass record its index $i$ and
the nine moments. Subtract $2^{256}$ from each residue
at least $2^{255}$ and recover
$j=\max(0,\lfloor i/4096\rfloor-1)$, $b=2^j(i-4096j)$.
Lemma~\ref{quintichigh38} bounds the analytic truncation error.
We next bound rounding in the finite sums.

\paragraph{Integral and axis tests in integer arithmetic.}
For $W$ and $N$ at cutoff $2^{38}$ use the same grouping
with $60$ in place of $34$ and $224$-bit ball arithmetic.
Put $S=10^{45}$ and
\[
 B_k=\frac h{2\pi}G(s_k)D_*(s_k),\qquad
 Q_R(z)=\sum_{|k|\le5120}B_k K_z(s_k).
\]
For each $0\le k\le5120$ approximate the two coordinates
of $SB_k$ by integers, each with error below one. Require also
$2\sum_{k\ge0}|B_k|<5000$. For negative $k$ use conjugation.

Record segment endpoints and midpoints in units of $1/6400$.
Parametrize each segment by $z=z_0+u\Delta$, $-1\le u\le1$.
To approximate $SQ_R(z)$ by a polynomial in $u$ of degree at most
$59$, expand each fraction $SB_k/(s_k-\epsilon z)$ for
$\epsilon=\pm1$ by the recurrence
\[
 A_0=\frac{SB_k}{s_k-\epsilon z_0},\qquad
 A_{j+1}=\frac{\epsilon\Delta}{s_k-\epsilon z_0}A_j .
\]
Use the stored approximation for $SB_k$ and round down each
coordinate after each division. Stop before adding a term
whose two integer coordinates have absolute value at most $10^8$.
Sum the retained polynomials to obtain $P$. On the imaginary
axis use twice the real part of the sum for $\epsilon=1$.

Require $|\Re z_0|+|\Re\Delta|\le1/2$ and
$|\Delta|\le(3/4-|\Re z_0|)/4$. Then
$|s_k-\epsilon z_0|\ge1/4$ and
$|\Delta/(s_k-\epsilon z_0)|\le1/4$.
The coefficient errors satisfy
$e_0\le5\sqrt2$, $e_{j+1}\le e_j/4+\sqrt2$, hence $e_j<16$.
If we stop early, the omitted geometric tail has modulus at most
$(\sqrt2\,10^8+16)4/3<2\cdot10^8$.
Consequently
\[
 |SQ_R(z)-P(u)|
 \le 8\cdot8000 S\,\frac{4^{-60}}{1-1/4}
      +20500(2\cdot10^8+60\cdot16)<10^{15}.
\]
By Lemma~\ref{quintichigh38} we can take
\[
 |SH_R(z)-P(u)|\le E_R,\qquad
 E_W=52\cdot10^{18}+10^{15},\quad E_N=4\cdot10^{22}+10^{15}.
\]
For real rational $u$ in the segment, integer Horner evaluation,
rounding down after each multiplication, adds at most $60$
per coordinate.

Start at $1/2$, move vertically to $1/2+iT$ in segments of
length $1/8$ with the last shortened if necessary, then
horizontally to $iT$ in four equal segments. Write
$P(u)=\sum_j(a_j+ib_j)u^j$ and
$M(v)=\sum_j(|a_j|+|b_j|)v^j$.
Bisect as necessary. On each subinterval $[t-r,t+r]$ require
\[
 \max(|\Re\widehat P(t)|,|\Im\widehat P(t)|)>
 \widehat M(|t|+r)-\widehat M(|t|)+60+4E_R ,
\]
where hats denote the integer Horner values.
For $|u-t|\le r$ the binomial theorem and downward rounding
on nonnegative arguments give
\[
 |P(u)-P(t)|\le M(|t|+r)-M(|t|)
 \le\widehat M(|t|+r)-\widehat M(|t|)+60 .
\]
The scaled image of the subinterval under $H_R$ thus lies
within this variation plus $E_R+120$ of $\widehat P(t)$.
A vertex computed from either adjacent polynomial differs from
the true scaled endpoint by at most $E_R+120$.
Since $2E_R+240<4E_R$, the disc about $\widehat P(t)$ with
radius equal to the right side of the test contains the whole
image and both vertices, and excludes zero.
At the two ends of the arc project the values onto the real
axis, since the true endpoint values are real. As before,
linear interpolation gives a homotopy avoiding zero.

For the upper left arc use the conjugate of the reversed
polygon by reality and evenness. This closes the upper
polygon, which repeats on the lower half by evenness.
For a chord from $(x,y)$ to $(u,v)$ its signed crossing number
with the positive real ray is
\[
 \begin{cases}
  +1& y\le0<v,\quad xv-yu>0,\\
  -1& v\le0<y,\quad xv-yu<0,\\
  0&\text{otherwise}.
 \end{cases}
\]
The half-open convention counts a crossing at a vertex once.
Twice the sum for the upper polygon gives the winding number of
the full image and hence the zero count.

On $[0,iT]$ use segments of length $3/8$, shortening the last
as necessary. Search for opposite signs first with step $1/1600$
in the ordinate and if needed with step $1/3200$.
Require both endpoint magnitudes to exceed $E_R+60$ in
integer Horner evaluation. Refine by bisection and recheck
these sign conditions at the final endpoints, recorded in
units of $10^{-24}$. Only the final signs and disjointness
of the open intervals are needed. If the number of intervals
is half the winding, their reflected pairs exhaust the count
with multiplicity. All zeros in the rectangle are then simple
and on the critical line.

\begin{proposition}\label{fast38done}
For the quintic example each of $L(s,W)$ and $L(s,N)$ has
exactly $48$ simple conjugate pairs of zeros $1/2\pm i\gamma$ and
no other divisor in $0<\Re s<1$, $|\Im s|\le7.58$.
The $96$ positive ordinates are distinct. For each function
in increasing order, the entries $(m,r)$ in the following
table give the open intervals
\begin{equation}\label{fast38windows}
                 10^{-18}(m-r,m+r)\ni\gamma .
\end{equation}
\end{proposition}
\begin{proof}
Ball arithmetic gives
\[
 (\mu,\mu_w,2\textstyle\sum_{k=0}^{5120}|B_k|)
 <
 \begin{cases}
 (1.776,0.073,3521)&R=W,\\
 (3.436,0.282,1952)&R=N
 \end{cases}
\]
componentwise. These verify the mass and norm hypotheses.
At $T=7.58$ the subdivision test gives
\[
\begin{array}{c|r|r|r|r}
R&\text{quarter chords}&\text{minimum surplus}&
   \text{full winding}&\text{sign changes}\\\hline
W&432&>7\cdot10^{29}&96&48\\
N&418&>1.6\cdot10^{28}&96&48
\end{array}
\]
where the surplus is the difference in the subdivision test,
in units of $10^{-45}$. For each of $W,N$ denote by
$10^{-24}(l_j,u_j)$ the successive open intervals on which the
endpoint signs differ, ordered by increasing ordinate. The
intervals in \eqref{fast38windows} are obtained by a separate
search on the critical line.

Here is a direct check avoiding the Taylor models on the axis.
Put $D=10^{24}$, $y=Y/D$ and use the unrounded kernel
\[
 K_k(Y)=K_{iy}(s_k)=
 \frac{256(96+ik)D^2}{(96+ik)^2D^2+128^2Y^2}.
\]
If $p_k,q_k$ are the two stored integers for $SB_k$, sum
\[
 Z(Y)=\sum_{k=0}^{5120}
 \left\lfloor (2-\mathbf1_{k=0})\Re\big((p_k+iq_k)K_k(Y)\big)
 \right\rfloor .
\]
Indeed $K_{iy}(s_{-k})=\overline{K_{iy}(s_k)}$ since $K_{-z}=K_z$.
The coordinate errors and downward rounding contribute at most
$\sqrt2|K_k(Y)|+1\le8\sqrt2/3+1<7$ per signed index. Thus
\[
 |SH_R(iy)-Z(Y)|\le b_R,\qquad
 b_R=7\cdot10241+
 \begin{cases}
 52\cdot10^{18}&R=W,\\
 4\cdot10^{22}&R=N .
 \end{cases}
\]
Perform these integer divisions at all $384$ endpoints.
For both $(a,b)=(l_j,u_j)$ and
$(a,b)=10^6(m_j-r_j,m_j+r_j)$ we obtain
\[
 \min\{(-1)^{j-1}Z(a),(-1)^j Z(b)\}-b_R>9\cdot10^{14}
 \qquad(1\le j\le48).
\]
In all $96$ cases
$0<10^6(m_j-r_j)\le l_j<u_j\le10^6(m_j+r_j)<7.58D$.
The minimum gap between consecutive larger intervals in the
merged list is $90953115024601\cdot10^{-18}$.
Thus the two sets of brackets locate the same zeros.
The argument principle and the sign changes give the claim,
including exclusion of any other zeros on the axes.
\end{proof}

{\small
\begin{longtable}{@{}r rr rr@{}}
\toprule
 &\multicolumn{2}{c}{$W$}&\multicolumn{2}{c}{$N$}\\
\cmidrule(lr){2-3}\cmidrule(l){4-5}
 $j$&$m_j$&$r_j$&$m_j$&$r_j$\\
\midrule
\endhead
\bottomrule
\endfoot
1&239506191114244112&1&461442507029073538&1\\
2&373387860871753219&1&508782538394845976&1\\
3&557936828261793397&1&904737732193062277&1\\
4&872044796489265525&1&987624932955389396&1\\
5&1006431978487634952&1&1261626060737095789&1\\
6&1211725273103941022&1&1376258705688689394&1\\
7&1309770755024833139&1&1644444255122214820&1\\
8&1446560830146124408&1&1729780752919381584&1\\
9&1871244141382446018&1&1882468947015696494&2\\
10&1918404165370441108&1&1906882597112615850&1\\
11&2006196686660327742&1&2256122137266344632&1\\
12&2153989821027850826&1&2348301818156028275&4\\
13&2259742895249307766&1&2556905524526161638&7\\
14&2567611883802930157&1&2727685618311546872&57\\
15&2732557258466422132&1&2787040993985427231&57\\
16&2790855568501810313&1&3026183318211501269&228\\
17&2957424146837286624&1&3080006360544134163&228\\
18&3158595009194393738&1&3278002966156910358&228\\
19&3343543383145675383&1&3342180918690275118&455\\
20&3469487672195674884&1&3578310692599628733&228\\
21&3623843941170759131&1&3771460059747471856&455\\
22&3763867084603220420&1&4055269174869681588&14552\\
23&4026586305148068282&1&4134394959165481849&29104\\
24&4094858849797240135&1&4238033080187509764&58208\\
25&4176149303653063387&1&4414314984703785736&58208\\
26&4369271516710433886&2&4640489313073456286&1862646\\
27&4487518231641653293&4&4723561934161931274&3725291\\
28&4637266947558702944&4&4830959917068481444&238418580\\
29&4796375805128186495&15&4833643081903457641&119209290\\
30&4900863288882008927&15&5029453855503350495&3725291\\
31&5097530483630474090&29&5221017115950584410&59604645\\
32&5286332904104770474&114&5235518103897571562&59604645\\
33&5367069806407973256&114&5441783973626792430&7450581\\
34&5494543450204530127&114&5776493236541748046&476837159\\
35&5694500985275196850&228&5788887569427490234&953674317\\
36&5842086209764725933&1819&5943722878456115722&953674316\\
37&5970461594587002762&3638&5975227165222167968&953674317\\
38&6023134692573839853&7276&6272998870849609375&953674317\\
39&6215863705932701120&3638&6392927352905273437&7629394532\\
40&6393094931312341939&29104&6423354068756103515&3814697266\\
41&6494159422053664455&58208&6751599975585937500&122070312500\\
42&6537732917971559798&58208&6758933837890625000&244140625000\\
43&6729815790770342571&29104&6943419921875000000&976562500000\\
44&6875904225822770965&116416&6952163574218750000&488281250000\\
45&6952255015615141017&116416&7168385375976562500&122070312500\\
46&7108581043214740927&29104&7240831542968750000&122070312500\\
47&7272609370477730406&58208&7437759521484375000&244140625000\\
48&7521031187101034446&232831&7484550048828125000&244140625000\\
\end{longtable}
}

\subsection*{Reducing the contribution at the corners of the strip}

The estimate of Section~\ref{compactsection} for zeros above $T$ is sensitive to those near the corners
$T\pm i/2$ in the transform variable. We choose a ninth test
whose larger translated term vanishes at both corners and bound
the other term separately.

\begin{theorem}\label{compact38}
In the quintic example every nontrivial irreducible Artin
function is holomorphic in the open critical strip through
height $7.443146584931218083$. In that region the zeros of
the two degree-three functions together consist of the first
$47$ simple pairs of $N$, each pair belonging to one factor.
At the first $46$ pairs the signs
$d=\ord L(s,U)-\ord L(s,U')$, in increasing order of
positive ordinate, are
\[
\begin{array}{r|rrrrrrrrrr}
 1\text{--}10&-&+&-&+&-&+&+&-&-&+\\
11\text{--}20&-&+&-&-&+&-&+&+&-&+\\
21\text{--}30&-&+&-&+&+&-&+&+&-&-\\
31\text{--}40&+&-&+&-&+&-&+&-&-&+\\
41\text{--}46&+&-&+&-&+&-&&&&
\end{array}
\]
\end{theorem}

\begin{proof}
Take $T=7.58$. For each of $W,N$ use the $48$ intervals
$10^{-24}(l_j,u_j)$ in the proof of Proposition~\ref{fast38done}.
For $V$ use the $22$ intervals $10^{-18}(a_j,a_j+3)$ of
\eqref{quinticF75windows} in Proposition~\ref{quinticF75}.
The $118$ intervals are disjoint. Order them by increasing
ordinate and denote their midpoints and radii by $y_i,r_i$.

For the first eight tests take the functions of Theorem~\ref{compact36} with
\[
  8w\in\{0,3,8,17,25,31,41,43\}.
\]
For the ninth set
\[
 w=\frac{137}{25},\quad u=T-w=\frac{21}{10},\qquad
 R(z)=\frac{z^2}{32}
       ((z-u)^2+1/4)((z+u)^2+1/4)
      =\sum_{\ell=0}^3 p_\ell z^{2\ell}.
\]
The Fourier transform pair for this test is
\[
 f(x)=2\cos(wx)\sum_{\ell=0}^3(-1)^\ell p_\ell
            B_{26}^{(2\ell)}(x),\qquad
 F(v)=\sum_{\pm} R(v\pm w)\operatorname{sinc}(v\pm w)^{26}.
\]
Integration by parts gives the transform pair. Since $\deg R=6$,
$F(v)=O((1+|\Re v|)^{-20})$ in every fixed horizontal strip, so
the same explicit formula applies. At $v=T\pm i/2$ one has
$R(v-w)=R(u\pm i/2)=0$, eliminating the term with
argument $v-w$ at both corners.

\emph{Remote error.}
Use Lemma~\ref{highmodremote} with $36$ digamma summands
instead of $19$, since $0.425(36+0.575)>T^2/4$. Its argument
for the first eight tests still applies since the decreasing
bound $H_b$ requires only
$b^2<24\cdot22(0.65+0.5)^2$, valid for $b\le T+43/8$.
Keep the lemma's notation $M,J$, with $a=0.65$.

For the ninth test we prove that the omitted zeros contribute at
most $6\cdot10^{-9}$. Put $x=\gamma-T\ge0$, $d=|\delta|\le1/2$
and $t=T\pm w+x$. For $t\ge4.5$ the product of the moduli of
the two quadratic factors in $R(t+id)$ is at most
\[
 ((t-u)^2+1)((t+u)^2+1)\le t^4
\]
by $(1+u^2)^2\le2(u^2-1)t^2$. Since
$J(x,\delta)\ge a/((a+1/2)^2+x^2)$ and $x\le t$, a decreasing
upper bound for $M|R(t+id)\operatorname{sinc}(t+id)^{26}|/J$
is
\[
 D(t)=M\frac{(a+1/2)^2+t^2}{a}
       \left(\frac{1.128}t\right)^{26}
       \frac{(t^2+1/4)t^4}{32}.
\]
Use $D(T+w)$ for the plus sign and use $D(4.5)$ for the
minus sign when $t\ge4.5$.

It remains to treat $[u,4.5]\times[0,1/2]$ in the variables
$(t,d)$ for the minus sign. On $[l,r]\times[b,c]$ use
\[
\begin{aligned}
 P_2&=\left(\frac{r^2+c^2}{32}\right)^2
 \prod_{\pm}\big((r\pm u)^2+(c+1/2)^2\big)
             \big((r\pm u)^2+(1/2-b)^2\big),\\
 V_*&=\frac{\max(\operatorname{sn}(l),\operatorname{sn}(r))^2+
                 \operatorname{sh}(c)^2}{l^2+c^2},\\
 J_*&=\frac12\left(\frac{a+b}{(a+c)^2+(r-u)^2}
                 +\frac{a-c}{(a-b)^2+(r-u)^2}\right).
\end{aligned}
\]
Here $\operatorname{sn}$ is the absolute computed sine below plus
$10^{-30}$, and $\operatorname{sh}(c)=10^{-15}+
\sum_{j=0}^7c^{2j+1}/(2j+1)!$ bounds $\sinh c$ by its series.
Factoring $R$ gives $|R(t+id)|^2\le P_2$. The sine decreases
on $[u,4.5]$, so its absolute value on $[l,r]$ is largest at
an endpoint. By monotonicity in $d$ from Lemma~\ref{highmodremote},
$|\operatorname{sinc}(t+id)|^2\le V_*$. Also $J(t-u,d)\ge J_*$.
Thus the following inequality suffices on this rectangle.
\[
 M^2 V_*^{26}P_2\le (6\cdot10^{-9}-D(T+w))^2 J_*^2.
\]
If it fails, bisect the longer side, splitting in $t$ in case of
a tie. The resulting tree has $111$ nodes and the inequality
holds on every final rectangle. At $S=10^{24}$ the ceilings of
$SD(4.5),SD(T+w)$ are $129795571039802,569239$, respectively.
In particular $D(4.5)+D(T+w)<6\cdot10^{-9}$. The Poisson
inequality of Lemma~\ref{highmodremote} gives the claimed bound.

\emph{Finite prime sums.}
Use the bins of Theorem~\ref{compact36} with $y=g-h$, $h=1/32$,
and retain moments through order $n-1$. For the first eight tests
use cutoff $24$ and for the ninth use cutoff $26$ in
Lemma~\ref{longmoments}. For a prime power $p^m$ put
\[
 n=\begin{cases}
 9 & \log(p^m)\le14\text{ in the first eight tests},\\
 9 & \log(p^m)\le17\text{ in the ninth test},\\
 4 & \text{otherwise}.
 \end{cases}
\]
For the ninth test extend the calculation of
Theorem~\ref{compact36high} to $\lfloor e^{17}\rfloor=24154952$.
In both extended tables the counts and the first four moments
agree with the original entries.
Let $E_k$ denote the absolute error in moment $k$ per unit
true weight. Since $(\log p)/p^{m/2}\ge(\log2)e^{-13}>10^{-6}$,
Lemma~\ref{longmoments} gives
\[
 E_0\le10^{-13},\qquad
 E_{k+1}\le E_k/16+3000/2^{62}+10^6/2^{74}
 < E_k/16+(15/16)10^{-15}.
\]
Hence $E_k\le10^{-13}16^{-k}+10^{-15}$.

Compute $A_j=(-1)^jf^{(j)}(x)/j!$ at the midpoint through
$j=n$. For $n=4$ replace $y^4$ by $h^2y^2-h^4/8$.
For $n=9$ drop $y^9$. In either case call the remaining
coefficients $C_j$ and bound the error by $|A_n|h^n/8$ or $|A_n|h^n$,
respectively. For the ordinary tests the additional error per unit
weight is bounded as in Theorem~\ref{compact36high} by
\[
 \frac{2h^{n+1}}{(n+1)!}\sum_{j=0}^{n+1}\binom{n+1}j w^{n+1-j}
 B_{24-j}((x-h-j)_+)
 +2\cdot10^{-13}\sum_{j<n}|C_j|(1+h)^j+10^{-29}.
\]

For the ninth test each bin lies in one polynomial piece of
the spline. Put
\[
 b_j=\sum_{\substack{0\le\ell\le3\\j+2\ell<26}}
 \frac{(-1)^{j+\ell}p_\ell}{j!}B_{26}^{(j+2\ell)}(x),\qquad
 A_k=2\sum_{j=0}^k b_j
 \frac{w^{k-j}\cos(wx-(k-j)\pi/2)}{(k-j)!}.
\]
Here $0\le j\le25$ and a truncated power of order zero means
the indicator of a positive argument. Set $k_j=\max(0,n+1-j)$.
The additional error per unit weight is
\[
 2\sum_{j=0}^{25}|b_j|h^j
 \frac{(wh)^{k_j}}{k_j!(1-wh/(k_j+1))}
 +\sum_{j<n}|C_j|\big(10^{-13}(3h)^j+10^{-15}(1+h)^j\big)
 +10^{-28}.
\]
The first term sums the omitted cosine terms by geometric
majorization. For the second use the binomial identity
\[
 \sum_{k=0}^j\binom jk h^{j-k}
       (10^{-13}16^{-k}+10^{-15})
 =10^{-13}(3h)^j+10^{-15}(1+h)^j
\]
when translating from $g$ to $g-h$. In both calculations use
$1.001$ times the stored unsigned mass as an upper bound.
For the center subtract the contribution of class $5$ from that
of class $7$ and multiply by $\sqrt5$, in accordance with the
minus sign in the explicit formula.

Evaluate phases $e^{it}$, $|t|\le256$, by the degree $36$
Taylor sum at $t/512$ and nine squarings, rounding down as
in Theorem~\ref{compact36} at scale $10^{44}$. Coordinate
errors are below $10^{-37}$ by the remainder $2^{-37}/37!$,
$100$ rounding units in the initial sum and amplification at
most three per squaring before rounding. Enclose $\sqrt5$ by
integer square root at the same scale and the next unit.
The final rounding allowances above suffice by
$|B_m^{(j)}|\le1/2$ for $j<m$ inside each piece,
$\sum |p_\ell|<2$, $\exp(6(1+h))<500$ and
$\sum_j |b_j|(1+h)^j\le \tfrac12(\sum_\ell|p_\ell|)\exp(1+h)$.

\emph{Ordinate errors.}
For $t=y_i\pm w$ we have $10^{-8}<|t|<14$. Set
\[
 v=\min(1,|\operatorname{sinc}t|+r_i/2+\epsilon_0),\quad
 v'=\min(1/2,|(\cos t-\operatorname{sinc}t)/t|+r_i/3+\epsilon_1).
\]
These bound the sinc function and its derivative in modulus
on the interval by the argument in Theorem~\ref{compact36high}.
Use the computed phases, with
$(\epsilon_0,\epsilon_1)=(10^{-23},10^{-12})$ for the first
eight tests and $(10^{-25},10^{-18})$ for the ninth.
For each ordinary term use the bound $24r_i v'v^{23}+10^{-21}$.
For each term in the ninth test put
\[
 H=|R'(t)|+r_i\sum_{\ell=1}^3
  2\ell(2\ell-1)|p_\ell|(|t|+r_i)^{2\ell-2}
\]
and use the bound
\[
 r_i\left(Hv^{26}+26(|R(t)|+r_iH)v'v^{25}\right)+10^{-18}.
\]
Indeed for $|\xi-t|\le r_i$ the definition of $H$ gives
$|R'(\xi)|\le H$ and $|R(\xi)|\le |R(t)|+r_iH$.
Differentiating $R(\xi)\operatorname{sinc}(\xi)^{26}$ yields the
bound, with the last term covering phase errors since $|R(t)|<10^8$.

\emph{Integer calculation.}
Combine the preceding moments with the enclosures of
Proposition~\ref{quinticF75}. For each $w$ the signed prime
center $z$, finite error $E$ and remote bound $G$ give
{\scriptsize
\[
\begin{array}{r|r|r|r}
 w&\lfloor Sz\rfloor&\lceil SE\rceil&\lceil SG\rceil\\\hline
0&-179765513901899901398359&105744254120144&3541420\\
3/8&-183326605310851114821986&133991108037252&6539720\\
1&-27358371795314430176871&284496076017289&52909068\\
17/8&-703452994575333671105348&741202056884375&4754825782\\
25/8&257936908330587749379511&1618437656202763&482805764234\\
31/8&658649076241894526033184&2653826428481618&712448565019\\
41/8&-24008641115784796765785&5425979128979091&38571919016484\\
43/8&339058523036040282412572&6248703926084174&19277363946735292\\
137/25&-58354842550675746271367&769624591704391&6000000000000000
\end{array}
\]}
For each test and each ordinate use $m_i=\lfloor SF(y_i)\rfloor$
with the computed phases. Take $q_i$ equal to one plus the ceiling
of $S$ times the sum of the two ordinate errors. Thus
$|SF(\gamma_i)-m_i|\le q_i$. Since $F$ is nonnegative on the real
axis and $|d_i|\le e_i$, every initial segment through $j$ satisfies
\[
 \left|\lfloor Sz\rfloor-\sum_{i\le j}d_i m_i\right|
 \le 1+\lceil S(E+G)\rceil+
 \sum_{i\le j}|d_i|q_i+\sum_{i>j}e_i(m_i+q_i).
\]
Starting with the empty vector, append $-e_j,-e_j+2,\ldots,e_j$
and keep only initial segments satisfying all nine inequalities.
At most $58$ initial segments survive at any stage. For steps $101$
through $118$ the successive counts are
\[
 2,2,3,3,2,4,7,5,2,2,4,4,4,1,2,6,12,36.
\]
The unique initial segment through pair $114$ has the displayed
signs at the $N$ pairs and zero at every $V,W$ pair. The last
four pairs have types $N,V,N,W$ and all $2\cdot3\cdot2\cdot3=36$
continuations satisfy the inequalities. As in the proof of
Theorem~\ref{gauss25},
\[
 \big(\ord L(s,U),\ord L(s,U')\big)
 =\tfrac12\big(\ord L(s,N)+d_i,\ord L(s,N)-d_i\big).
\]
At a simple $N$ pair, including pair $115$, the orders are $0,1$
in some order. At a $V,W$ pair with $d_i=0$ both vanish.
Pair $116$ is the last $V$ pair. Its open interval starts at
$7.443146584931218083$, so holomorphy holds through that height
even though the signed order at this pair remains undetermined.
\end{proof}

\subsection*{The quintic quotient in the disc of radius $12$}

We extend the count in Proposition~\ref{quinticF75} from radius $38/5$
to radius $12$. This determines the contribution of the degree-four
character to the next set of tests.

\begin{proposition}\label{quinticF105}
In $|s-1/2|\le12$, the completed Dedekind zeta function of $F$
has exactly $78$ zeros, all simple and on the critical line.
The divisor of $L(s,V)$ in $0<\Re s<1$ through height $11.989$
consists of $39$ simple pairs $1/2\pm i\gamma_j$ as specified
in \eqref{quinticF75windows} and \eqref{quinticF105windows}. Through height $10.5$ the count
is $34$ pairs.
\end{proposition}
\begin{proof}
Repeat the argument of Proposition~\ref{quinticF75} with
\[
 r=144,\quad u=z^2/r,\quad N_F=19\cdot10^6,\quad
 c=103/2,\quad s_k=31/2+ik/20.
\]
The initial line of integration has gamma real part $26$,
$|K_z(c+it)|<1/19$ and $|(c+it)^2-1/4|\le2653+t^2$.
The gamma rotation at $1/5$ bounds the Dirichlet tail by
\[
 (4000/N_F)^{103/2}N_F^{7/10}\cdot14
 (25!\cdot5/16)^5(50/49)^{130}\,\frac{5322}{57}<10^{-56},
\]
using $\int_0^\infty(2653+t^2)e^{-t/2}\,dt=5322$.

For the finite Dirichlet sum use the strip $|\Re s-31/2|\le17/5$.
Here $|D|\le32$, $|K_z|\le20$, $|s^2-1/4|\le360+t^2$
and the gamma argument has real part $a\in[1,10]$.
At angle one the integrand is bounded by
\[
 4000^{189/10}\left(\frac{9!\,2^{10}}{16/5}\right)^5
 \cdot32\cdot20\cdot360\,e^{-2|t|}
 <10^{114}e^{-2|t|}.
\]
On the middle line $a=8$, $|K_z|\le2$,
$|s^2-1/4|\le241+t^2$, giving
\[
 4000^{31/2}\left(\frac{7!\,2^8}{16/5}\right)^5
 \cdot32\cdot2\cdot241\,e^{-2|t|}
 <10^{89}e^{-2|t|}.
\]
Take step $1/20$, retain $|k|\le3400$, and expand in $u$ through
degree $699$. Since $r/(31/2)^2=576/961$, the quadrature, discarded
sample and geometric errors are bounded respectively by
\[
 \frac{2\cdot10^{114}}{e^{427}-1}<10^{-70},\qquad
 10^{89}e^{-340}/6<10^{-59},\qquad
 10^{89}\frac{21}{120}(576/961)^{700}<10^{-67}.
\]

The $2781340$ nonzero coefficients $a_n$ have sum $11282154$.
Use the $567$ nonempty groups and moments through order $167$.
For $0\le l\le167$ and $|k|\le3400$,
$|1/2+s_k+l|\le\sqrt{183^2+170^2}<250$.
Also the partial geometric kernel is bounded by
$(4/31)/(1-576/961)<2$, and
$\sum_{n<N_F}a_n b(n)^{-16}\le(33/32)^{16}\zeta(16)^5<32$.
The Taylor replacement contributes at most
\[
 10^{89}(250/32)^{168}/168!<10^{-63}.
\]
In the descending recurrence of Proposition~\ref{quinticF75},
take $w=ik/3400$, replace $10+l+110w$ by $16+l+170w$
and use the group contribution $b^{-16-ik/20}Q_0(w)$.

Take $S=5\cdot2^{800}$, using $180$ terms for each arctangent,
degree $521$ for the reduced logarithm and degree $183$ for the
exponential phases. The remainders $5^{-361}$, $4(0.34)^{523}$
and $9\cdot2^{184}/184!$ are each below $1/S$.
For $w=1/4,8+ik/40$ use
\[
 550^{-w}\Gamma(w)=\sum_{j=0}^{2250}
 \frac{(-550)^j}{j!(w+j)}+E,\qquad |E|<3\cdot10^{-230}.
\]
Indeed $550^{2251}/2251!<10^{-230}$ and
$\int_1^\infty v^7e^{-550v}dv\le e^{-550}/543<10^{-230}$
by $v^7\le e^{7(v-1)}$. In the summands round down
$40S(-550)^j/j!$ before division by $40(w+j)$ of modulus at
least $10$, rounding each resulting coordinate to within one
unit. The additional allowance is $9005/S$.
Use $X_0^{31/2}=(69457^{62}(550/\pi)^{155})^{1/4}$.

Rounding the $700$ coefficient centers at scale $10^{60}$ gives
an integer polynomial $P$ of degree $275$. Each disc lies within
$10^{-60}$ of the corresponding coefficient of $10^{-60}P$.
Adding these errors to the analytic bounds gives
\[
 \sup_{|u|\le1}|J_r(u)-10^{-60}P(u)|<10^{-55}.
\]
For $C(1+\cos\theta)=|P(e^{i\theta})|^2$ the same checks give
\[
 c_0=89974582568527798944975602194455458633019^2,
\]
\[
 \sum_{j=0}^k 2^jc_j\binom{275-j}{k-j}
 \ge c_0\binom{275}k\qquad(0\le k\le 275).
\]
Hence $|10^{-60}P|>10^{-40}$ on the circle, and the reversed
polynomial recursion gives $39$ interior zeros with all
comparisons strict. Rouch\'e transfers the count to $J_r$.

Write $v_j=10^{-18}a_j$, $v'_j=10^{-18}(a_j+3)$.
For $1\le j\le22$ take $a_j$ from \eqref{quinticF75windows},
and for $23\le j\le39$ take
\begin{equation}\label{quinticF105windows}
\begin{array}{r|r@{\qquad}r|r}
 j&a_j&j&a_j\\\hline
23&7673218556732674568&32&9845831776641133104\\
24&7957883828449908595&33&10138058036045242258\\
25&8132332281208402073&34&10420660408695440938\\
26&8324520541979306554&35&10513916739172344306\\
27&8752016761181907934&36&11022214585140229575\\
28&8944120097026899560&37&11153114156133088848\\
29&9119661648709168084&38&11497678159484272251\\
30&9432151754746714103&39&11737158542183358399\\
31&9694436679555122350&&\\
\end{array}
\end{equation}
For $B(v)=\lfloor P(-v^2/144)\rfloor$ exact substitution gives
\[
 (-1)^{j-1}B(v_j)>10^{24},\qquad
 (-1)^j B(v'_j)>10^{24}\qquad(1\le j\le39).
\]
Since $10^{-60}(10^{24}-1)>10^{-55}$, all signs transfer to
$J_r(-v^2/144)$. The $39$ disjoint intervals therefore yield
$39$ distinct negative real zeros in $u$, exhausting the count.
Each gives a simple pair $1/2\pm i\gamma_j$ with
$v_j<\gamma_j<v'_j$, and $v'_{34}<10.5<v_{35}$.

By reflection and the proof of Proposition~\ref{quinticF75},
it remains to exclude zeros of $\zeta_\Q$ for
$1/2\le\sigma\le1$, $7.6\le|t|\le12$. Euler summation
starting at $3$ gives
\[
 3^s(\zeta_\Q(s)-1-2^{-s})=
 \frac3{s-1}+\frac12+\frac{s}{36}
 -\frac{s(s+1)(s+2)}{19440}+R,
\]
\[
 |R|\le\frac{|s(s+1)(s+2)|}{19440}\frac{|s+3|}{\sigma+3}.
\]
The first three terms together have real part in $(0,0.53)$ and
imaginary part of modulus below $0.40$, since the imaginary
contributions have opposite signs. Also
$|s|<12.1$, $|s+1|<12.2$, $|s+2|<12.4$ and
$|s+3|/(\sigma+3)<3.6$. Thus
\[
 |3^s(\zeta_\Q(s)-1-2^{-s})|
 <\sqrt{0.53^2+0.40^2}+4.6\frac{12.1\cdot12.2\cdot12.4}{19440}
 <1.2.
\]
Since $4\pi/3<|t|\log2<8\pi/3$, we have
\[
 |1+2^{-s}|^2\ge 1-2^{-\sigma}+2^{-2\sigma}\ge3/4,
 \qquad |3^s(1+2^{-s})|\ge3/2.
\]
This proves nonvanishing. Finally $1/4+11.989^2<144$.
\end{proof}

\paragraph{Reproduction.}
For the $1\,211\,050$ primes below $19\cdot10^6$ use the
unramified Frobenius orders and the local factor at $P=69457$
as in Proposition~\ref{quinticF36big}.

\subsection*{Tapered integrals at cutoff $2^{38}$}

To reduce the coefficient tail in Lemma~\ref{quintichigh38},
we multiply the integrand by $\cos^{20}(\delta s)$ with
$\delta c_0=\pi/2$. The new factor vanishes to order twenty
at the real point of the initial contour. The gamma factors
still give exponential decay as $|\Im s|\to\infty$.

Keep the data, grid and grouping of Lemma~\ref{quintichigh38}.
For $d=5,6$ respectively put
\[
\begin{array}{c|rrrrrrr}
d&a&\theta&X_d&A_d&B_d&U_d&\eta_d\\ \hline
5&18&0.52&276000000&9&190000&9000000&7\cdot10^{-34}\\
6&14&0.54&155600000&28&75000&8000000&4.1\cdot10^{-32}
\end{array}
\]
and set $c_0=2a-1/2$, $\delta=\pi/(4a-1)$, $F(s)=\cos^{20}(\delta s)$.

For $w=w_b-1>0$ define the monic polynomial
\[
 P(u)=2^{-17}w^9 T_9(2u/w-1),\qquad T_9(\cos t)=\cos(9t).
\]
For $j=9,10$ approximate moment $j$ from the stored moments
$A_{b,0},\ldots,A_{b,8}$ by
\[
 \widehat A_{b,j}=\sum_{r=0}^8 A_{b,r}[u^r]R_j(u),\qquad
 R_9(u)=u^9-P(u),\quad
 R_{10}(u)=u^{10}-(u+9w/2)P(u).
\]
Since $[u^8]P=-9w/2$, both $R_9$ and $R_{10}$ have degree at
most eight, with common denominator $2^{18}$. For $w=0$ the
two new moments vanish. Form $\widehat D_*$ as in
Lemma~\ref{quintichigh38}, using $\widehat A_{b,9},\widehat A_{b,10}$
and retaining $r\le\min(j,10)$ in $C_{m,j}$.

\begin{lemma}\label{quintictaper105}
Uniformly for $|\Re z|\le1/2$,
\[
 \left|F(z)H_R(z)-\frac h{2\pi}\sum_{|k|\le J}
 F(s_k)G(s_k)\widehat D_*(s_k)K_z(s_k)\right|<\eta_d .
\]
The taper is positive on the imaginary axis and has no zeros
in the strip.
\end{lemma}
\begin{proof}
With $\mu_j=\sum_b m_b b^{-5/4}((w_b-1)/b)^j$, the moment sums
at cutoff $2^{38}$ give for $W$ and $N$, respectively,
\[
 (\mu_0,\mu_9)<(2,2.03\cdot10^{-35}),\qquad
 (\mu_0,\mu_9)<(4,8.21\cdot10^{-35})
\]
coordinatewise. For $S=2^{192}$ use $\lfloor S b^{5/4}\rfloor/S$
in the denominator and round each summand up to a multiple of $1/S$.
With $q=11/10$, convexity gives
$\zeta(q)\le1+10(2/3)^{1/10}<10.61$. As for the earlier
prime product, the singleton coefficients through $8191$ give
\[
 \sum_{n\ge1}|a_n|n^{-q}\le
 10.61^d\prod_{p<8192} (1-p^{-q})^d F_{p,R}(p^{-q})<A_d .
\]

The inequality $20\delta<\pi d/4$ allows the same contour shift
for $FH_R$ by Stirling's formula. On the initial line
$|F(c_0+it)|=\sinh^{20}(\delta t)$. Put $v=d\theta/2>20\delta$.
As in Proposition~\ref{sharpaxis}, substituting $x=e^{-2\delta t}$
gives
\[
 \int_0^\infty e^{-vt}\sinh^{20}(\delta t)\,dt
 =\frac{20!\,\delta^{20}}{\prod_{j=0}^{20}(v+(2j-20)\delta)}=:I.
\]
Use $X<X_d$ and $\Gamma(1/4)>3.62$ from the same degree-$25$
lower sum. The rotation through $\theta$ bounds the coefficient
tail by
\[
 \left(\frac{X_d}{N_0}\right)^{c_0}N_0^{3/5}A_d
 \left(\frac{(a-1)!}{3.62(\cos\theta)^a}\right)^d
 \frac{2I}{\pi(c_0-1/2)}
 <\begin{cases}2\cdot10^{-35}&d=5,\\4\cdot10^{-32}&d=6.\end{cases}
\]
In rounding $I$ upwards one may increase $\delta$ in the entire
expression by monotonicity of the integral.

Move the finite polynomial integral to $\Re s=3/4$.
Write $g=d/2-20\delta$, $g_1=0.7d-20\delta$.
On $0.57\le\Re s\le0.93$ rotation by one gives
$|F(s)G(s)|\le64X_d e^{-g|t|}$. Thus periodization contributes
\[
 \frac{2\cdot120\mu_0\cdot29\cdot64 X_d}
 {\pi g(e^{2\pi\cdot0.18/h}-1)}<10^{-48}.
\]
Apply logarithmic convexity at $13/8=\tfrac34\cdot\tfrac32+
\tfrac14\cdot2$ to obtain
$\Gamma(5/8)=\tfrac85\Gamma(13/8)\le(8/5)\Gamma(3/2)^{3/4}<3/2$.
On the sampling line rotations by $1$ and $1.4$ therefore give
\[
 |G(s)|\le\min(B_d e^{-d|t|/2}, U_d e^{-0.7d|t|})
\]
using $\cos 1>0.54$, $\cos(1.4)>0.16$.
For $|t|\ge40$, $|F(s)|\le(0.52e^{\delta|t|})^{20}$.
The omitted samples thus contribute at most
$8U_d\mu_0(0.52)^{20} e^{-40g_1}/(\pi g_1)<10^{-43}$.

Put $\lambda=5/4+it$. For $j=9,10,11$,
$|\binom{-\lambda}j|\le2.05e^{1.35|t|}$ by the value at
zero and the logarithmic derivative bound
$\sum_{r=0}^{10}1/(2(5/4+r))<1.35$.
Since $|T_9|\le1$ on $[-1,1]$, for $0\le u\le w$ we have
\[
 |u^9-R_9(u)|\le2^{-17}w^9,\qquad
 |u^{10}-R_{10}(u)|\le10\cdot2^{-17}w^{10}.
\]
Use $w/b\le1/4096$ to bound $\mu_{10}$ and $\mu_{11}$ by
$\mu_9/4096$ and $\mu_9/4096^2$. Thus the two moment errors
and the integral remainder after degree ten at $b$ together
contribute at most
\[
 \frac{8 B_d\cdot2.05\mu_9}{\pi}
 \left(\frac{1+10/4096}{2^{17}}+\frac{1}{4096^2}\right)
 \left(h+\frac1{g-1.35}\right)<6\cdot10^{-34}.
\]
Here $h\sum_{k\in\mathbb Z}e^{-u|kh|}\le 2(h+1/u)$ for $u>0$.
As $|\widehat A_{b,j}|\le2m_b w^j$ and $g>\pi/2$, the same
grouping argument as before gives the bound
\[
 \frac{8 B_d\cdot4\mu_0\cdot67}{\pi\,16^{61}}
 \left(h+\frac1{g-\pi/2}\right)<10^{-62}.
\]
Adding the error bounds gives the estimate. Finally, for
$|\Re z|\le1/2$,
\[
 |F(z)|=(\cosh^2(\delta\Im z)-\sin^2(\delta\Re z))^{10}
 \ge\cos^{20}(\delta/2)>0.
\]
On the imaginary axis $F(iy)=\cosh^{20}(\delta y)>0$.
\end{proof}

\paragraph{Integer computation with the taper.}
Apply the integral and axis tests in integer arithmetic above to $F H_R$.
Use the same moments at cutoff $2^{38}$ for $W,N$.
With $S=10^{60}$ compute integers
$(p_k,q_k)$ approximating the coordinates of
\[
 S B_k=S\frac h{2\pi}F(s_k)G(s_k)\widehat D_*(s_k)
 \qquad(0\le k\le5120).
\]
Using $288$-bit ball arithmetic, check that both coordinate errors
are below one and that $2\sum_{k=0}^{5120}|B_k|<10000$.
For $k>0$ use $B_{-k}=\overline{B_k}$.

Use degree at most $75$ and stop before a term with both
integer coordinates of absolute value at most $10^{14}$.
The ratio bound $1/4$ and coefficient error bound $16$ are
unchanged. Hence the total error of the polynomial with
respect to the scaled finite sum is less than
\[
 8\cdot15000 S\frac{4^{-76}}{1-1/4}
  +20500(2\cdot10^{14}+76\cdot16)<10^{21}.
\]
By Lemma~\ref{quintictaper105} use
$E_R=S\eta_d+10^{21}$ in the disk and sign tests, replacing
the Horner allowance $60$ by $76$. Thus $E_R+120$ becomes
$E_R+152$ and $2E_R+240$ becomes $2E_R+304$. On the axis use steps
$1/1600,1/3200,1/6400$ successively as needed and record
the final endpoints in units of $10^{-30}$.
Since $F$ is even and real on the real axis, the symmetry
argument applies without change. Its nonvanishing in the
rectangle identifies the counts with those of $H_R$.

\begin{proposition}\label{fast105done}
For the quintic example, in $0<\Re s<1$, $|\Im s|\le14$,
each of $L(s,W)$ and $L(s,N)$ has exactly $96$ simple
conjugate pairs of zeros $1/2\pm i\gamma$ and no other
divisor. The $192$ positive ordinates are distinct.
The counts of positive ordinates through $11.98$ and $13$
are respectively $(81,80)$ and $(90,88)$ in the order $(W,N)$.
\end{proposition}
\begin{proof}
The upper bounds for $2\sum_{k=0}^{5120}|B_k|$ are $3508$ for
$W$ and $1929$ for $N$. In the integer tests let $C$ be the number
of chords on the quarter arc, $M$ the minimum surplus in the
subdivision test in units of $10^{-60}$, $w$ the full winding
number and $n$ the number of disjoint intervals of positive
ordinates with opposite signs at their endpoints.
\[
\begin{array}{c|c|r|r|r|r}
T&R&C&M&w&n\\\hline
11.98&W&695&>1.9\cdot10^{38}&162&81\\
     &N&737&>1.3\cdot10^{31}&160&80\\
13&W&841&>3.8\cdot10^{34}&180&90\\
  &N&788&>6.1\cdot10^{31}&176&88\\
14&W&862&>1.3\cdot10^{33}&192&96\\
  &N&853&>1.7\cdot10^{30}&192&96
\end{array}
\]
For each $T\in\{11.98,13,14\}$ and $R\in\{W,N\}$ the
open intervals enclosing the positive ordinates are
\begin{equation}\label{fast105windows}
 D^{-1}(l_j,u_j),\qquad D=10^{30},\quad 1\le j\le n,
\end{equation}
where $l_j,u_j$ are the integer endpoints from the sign
test, in order of increasing ordinate.

To recheck the signs without the polynomial expansion on the
axis, use the direct integer sum $Z$ of Proposition~\ref{fast38done}
with the new $D,S,B_k$. The same kernel bound gives
\[
 |SF(iy)H_R(iy)-Z(Y)|\le b_R:=S\eta_d+7\cdot10241,
 \qquad y=Y/D.
\]
For all $1062$ endpoints, paired as in \eqref{fast105windows},
the integer divisions give
\[
 \min\{(-1)^{j-1}Z(l_j),(-1)^j Z(u_j)\}-b_R>9\cdot10^{20}.
\]
At each height the intervals in the combined ordered list are
separated by more than $7.27\cdot10^{-5}$. Each sign change and
its reflection account for two distinct zeros. Since $2n=w$ in
each case, all zeros counted are simple and there are no others.
\end{proof}

\subsection*{The quintic quotient through height $14$}

We repeat the argument of Proposition~\ref{quinticF105} with a larger
radius. The additional zeros of $V$ complete the list needed for the
last signed tests.

\begin{proposition}\label{quinticF14}
In $|s-1/2|\le14.1$ the completed Dedekind zeta function of $F$
has exactly $94$ zeros, all simple and on the critical line.
The divisor of $L(s,V)$ in the open strip through height $14.09$
consists of $47$ simple pairs $1/2\pm i\gamma_j$
listed below, all with $0<\gamma_j<14$.
\end{proposition}
\begin{proof}
Retain the coefficients, groups, cutoff $N_F$ and initial line
$c$ from Proposition~\ref{quinticF105}. Set
\[
 r=19881/100,\quad u=z^2/r,\quad s_k=35/2+ik/22.
\]
The initial kernel bound becomes $1/18$, so the error from
$n\ge N_F$ is below
\[
 (4000/N_F)^{103/2}N_F^{7/10}\cdot14
 (25!\cdot5/16)^5(50/49)^{130}\,\frac{5322}{54}<10^{-56}.
\]
Move the finite sum to $\Re s=35/2$. For
$|\Re s-35/2|\le33/10$, we have $|D|\le32$, $|K_z|\le20$,
$|s^2-1/4|\le434+t^2$ and $1\le a=1/4+\Re s/2\le11$.
On the middle line $a=9$, $|K_z|\le2$ and
$|s^2-1/4|\le307+t^2$. The rotation angle one thus gives
integrand bounds on the strip and middle line respectively of
\[
 \begin{aligned}
 4000^{208/10}(640\cdot10!)^5\cdot32\cdot20\cdot434\,
 e^{-2|t|}&<10^{128}e^{-2|t|},\\
 4000^{35/2}(160\cdot8!)^5\cdot32\cdot2\cdot307\,
 e^{-2|t|}&<10^{102}e^{-2|t|}.
 \end{aligned}
\]
With step $1/22$ retain $|k|\le4180$. The geometric ratio has
modulus at most $r/(35/2)^2=4r/1225$. Truncating after degree
$909$ gives the following bounds for quadrature, omitted samples
and the geometric tail, respectively.
\[
 \frac{2\cdot10^{128}}{e^{456}-1}<10^{-69},\qquad
 10^{102}e^{-380}/6<10^{-63},\qquad
 10^{102}\frac{23}{132}(4r/1225)^{910}<10^{-69}.
\]

Take moments through order $184$. For $0\le l\le184$ one has
$|1/2+s_k+l|\le\sqrt{202^2+190^2}<278$ in the retained range.
Also $(4/35)/(1-4r/1225)<2$ and
$\sum_{n<N_F} a_n b(n)^{-18}\le (33/32)^{18}\zeta(18)^5<32$.
The Taylor error contributes at most
$10^{102}(278/32)^{185}/185!<10^{-64}$.
Use the descending recurrence of Proposition~\ref{quinticF75}
with $w=ik/4180$, numerator factor $18+l+190w$ and group
contribution $b^{-18-ik/22}Q_0(w)$.

For $S=11\cdot2^{900}$ use $200$ arctangent terms, degree $591$
for the reduced logarithm and degree $199$ for phases.
The bounds $5^{-401}$, $4(0.34)^{593}$ and $9\cdot2^{200}/200!$
are all below $1/S$. For $w=1/4,9+ik/44$ use
\[
 620^{-w}\Gamma(w)=\sum_{j=0}^{2600}
 \frac{(-620)^j}{j!(w+j)}+E,\qquad |E|<3\cdot10^{-260},
\]
since $620^{2601}/2601!<10^{-260}$ and
$\int_1^\infty v^8 e^{-620v}\,dv\le e^{-620}/612<10^{-260}$.
Round down $44S(-620)^j/j!$ before division by $44(w+j)$,
whose modulus is at least $11$, rounding each resulting
coordinate to within one unit. Add $10405/S$ for rounding.
Use $X_0^{35/2}=(69457^{70}(620/\pi)^{175})^{1/4}$.

Each of the $910$ coefficient discs lies within $10^{-60}$ of
the corresponding coefficient of $10^{-60}P$, where $P$ is
obtained by rounding the centres at scale $10^{60}$. Thus
\[
 \sup_{|u|\le1}|J_r(u)-10^{-60}P(u)|<10^{-55}.
\]
The integer polynomial $P$ has degree $n=320$. For
$C(1+\cos\theta)=|P(e^{i\theta})|^2$ one checks
\[
 c_0=55810055424439311638522027578866385^2,
\]
\[
 \sum_{j=0}^k2^jc_j\binom{n-j}{k-j}\ge c_0\binom nk
 \quad(0\le k\le n),
\]
so $|10^{-60}P|>10^{-40}$ on the circle.

\emph{Winding number.}
To compute the winding by integer arithmetic, parametrize the
upper semicircle by $u=(1+it)/(1-it)$, $t\ge0$. Write
$P(u)=\sum_{j=0}^n P_j u^j$, set $y=t^2/(1+t^2)$ and define
\[
 \sum q_j X^j=\sum_{j=0}^n P_j(1+X)^{n+j}(1-X)^{n-j}.
\]
Indeed division at $X=it$ by $(1+t^2)^n$ gives
$\sum_j P_j((1+it)/(1-it))^j=P(u)$.
Since $(1+t^2)^{-1}=1-y$, separating even and odd powers
gives $P(u)=A(y)+i\sqrt{y(1-y)}B(y)$, where
\[
 A(y)=\sum_{j=0}^{n}(-1)^jq_{2j}y^j(1-y)^{n-j},\qquad
 B(y)=\sum_{j=0}^{n-1}(-1)^jq_{2j+1}y^j(1-y)^{n-1-j}.
\]
For $A,B$ set $h=n,n-1$ respectively. To pass from the displayed
basis to the Bernstein basis, use
\[
 h!\,y^j(1-y)^{h-j}
 =j!(h-j)!\binom hj y^j(1-y)^{h-j}.
\]
Thus multiplying coefficient $j$ by $j!(h-j)!$ gives the Bernstein
coefficients scaled by $h!$. At each bisection form successive lists
of adjacent averages. The two edges of the triangle, read in
increasing parameter order, give the coefficients on the two halves
by the binomial theorem. Clear powers of two at each step.

Stop on an interval when one list has entries strictly of one
sign. The corresponding polynomial has that sign throughout the
interval since the Bernstein basis is nonnegative and sums to one.
The test gives $B\ne0$ at all subdivision endpoints and $P(1)>0$.
Count crossings of the negative real axis from above as positive.
There are no interior crossings if $A>0$ or $B$ has constant
strict sign. If $A<0$, the changes of sign of $B$ alternate, so
twice the signed interior count is
\[
 \operatorname{sgn}B(y_{\rm left})-\operatorname{sgn}B(y_{\rm right}).
\]
Conjugation supplies the same count on the lower semicircle,
accounting for the factor two. If $P(-1)<0$, add
$\operatorname{sgn}B(1)$ for the crossing at $u=-1$.
The integer test gives $47$ in total. By the argument
principle and Rouch\'e this counts the interior zeros of $J_r$.

Write $v_j=10^{-18}a_j$, $v'_j=10^{-18}(a_j+3)$.
Use \eqref{quinticF75windows} and \eqref{quinticF105windows}
through $j=39$ and the following integers thereafter.
\begin{equation}\label{quinticF14windows}
\begin{array}{r|r@{\qquad}r|r}
 j&a_j&j&a_j\\\hline
40&12173154220214385091&44&13051620467146062950\\
41&12356528586808735249&45&13307649879738994687\\
42&12464217666088785701&46&13509428586502685149\\
43&12707611453976020267&47&13719273492359185680\\
\end{array}
\end{equation}
For $u=-v^2/r$ set $h_n=P_n$ and
$h_j=P_j+\lfloor u h_{j+1}\rfloor$ for $j=n-1,\ldots,0$.
Then $|h_0(v)-P(u)|\le n$ since $|u|\le1$. The integer tests give
\[
 (-1)^{j-1}h_0(v_j)>10^{20},\qquad
 (-1)^j h_0(v'_j)>10^{20}\qquad(1\le j\le47).
\]
Since $10^{-60}(10^{20}-n)>10^{-55}$, the signs transfer to
$J_r(-v^2/r)$. The disjoint intervals $(v_j,v'_j)$ exhaust the
count in $u$, each giving a simple pair $1/2\pm i\gamma_j$
with $v_j<\gamma_j<v'_j<14$.
For finer enclosures, bisect each interval in units of
$10^{-28}$ and widen the last unit cell by one unit at either
end. The resulting intervals of width $3\cdot10^{-28}$ lie
inside the displayed intervals and satisfy the same tests with
$10^{20}$ replaced by $10^9$. This still suffices since
$10^{-60}(10^9-n)>10^{-55}$.

\emph{Denominator.}
By Proposition~\ref{quinticF105} and its proof, reflection and
conjugation, it remains to consider
$1/2\le\Re s\le1$, $12\le\Im s\le14.1$. Euler summation gives
\[
 \begin{aligned}
 Z(s)&=\sum_{n=1}^7n^{-s}+8^{-s}H(s),\\
 H(s)&=\frac8{s-1}+\frac12+
 \sum_{j=1}^4\frac{(s)_{2j-1}}{b_j8^{2j-1}},\qquad
 (b_1,b_2,b_3,b_4)=(12,-720,30240,-1209600),\\
 |\zeta_\Q(s)-Z(s)|&\le
 \frac{17^8}{1209600\cdot7\cdot8^7}<10^{-3},
 \end{aligned}
\]
using rising factorials, $|s+j|<17$ for $0\le j\le7$,
and $\|\widetilde B_8\|_\infty=1/30$. Put
$c_j=(17/8)^{2j-1}/|b_j|$. Bounding the derivative of a
product of $d$ factors by $d\,17^{d-1}$ gives
\[
 |H|\le 8/12+1/2+\sum_{j=1}^4 c_j<1.359,\qquad
 |H'|\le 8/12^2+\sum_{j=1}^4(2j-1)c_j/17<0.069 .
\]
Thus $|Z'|\le(6+|H|)\log8+|H'|<16$.

On each of the four edges take points spaced $1/1000$ apart,
including both corners. Integer arithmetic with discs of scale
$10^{30}$ gives $\Re((1+i)Z)>1/50$ at every such point.
Compute $\log n$ by the first $160$ terms of the odd series at
$(n-1)/(n+1)$, with tail below $6(7/9)^{321}<10^{-30}$.
At the starting point of each edge and at its complex step,
compute $n^{-s}$ by evaluating the degree-$30$ Taylor polynomial
of the exponential at $-s\log n/32$ and squaring five times,
then propagate along the edge by multiplication. The reduced
argument has modulus below one and $3/31!<10^{-30}$.
In propagating radii one may bound the modulus of an integer
centre $(a,b)$ by $1+\lfloor\sqrt{a^2+b^2}\rfloor$.
Every boundary point lies within $1/2000$ of a tested point on
its edge. The derivative bound and Euler remainder therefore give
\[
 \Re((1+i)\zeta_\Q)>1/50-\sqrt2\,(16/2000+10^{-3})>0 .
\]
The harmonic minimum principle gives nonvanishing throughout.
Finally $1/4+14.09^2<19881/100$.
\end{proof}

This calculation uses the local factors for primes below
$19\cdot10^6$ from the degree-$275$ approximation. The refinement
also uses that approximation and the local factors below $12\cdot10^6$.

\subsection*{Allocation with the tapered ordinate bounds}

We combine the preceding bounds for $W$ and $N$ with
Proposition~\ref{quinticF14}. We use the same order identities as in
Theorem~\ref{compact38}, retaining every integral choice consistent with
the inequalities.

\begin{theorem}\label{compact105fourteen}
In the quintic example the nontrivial irreducible Artin
functions are holomorphic in
\[
 0<\Re s<1,\qquad |\Im s|\le13.629854111166420617525445474642 .
\]
Here $U,U'$ have between them exactly the first $92$ simple
pairs of $N$, each belonging to one factor. The signs of
Theorem~\ref{compact38} continue as follows.
\[
\begin{array}{r|rrrrrrrrrr}
 47\text{--}56&+&-&+&-&-&+&+&-&+&-\\
 57\text{--}66&+&-&+&-&+&+&-&-&-&+\\
 67\text{--}76&-&+&-&+&-&-&+&+&-&+\\
 77\text{--}86&-&+&-&+&+&-&-&+&+&-\\
 87\text{--}92&+&-&+&-&-&+&&&&
\end{array}
\]
\end{theorem}
\begin{proof}
At $T=14$ take the $96+96$ intervals for $W,N$ from
\eqref{fast105windows} in Proposition~\ref{fast105done} and
the $47$ intervals for $V$ in units of $10^{-18}$ from
Proposition~\ref{quinticF14}. These $239$ intervals are pairwise
disjoint. Order them by increasing positive ordinate.

Apply the ordinary tests of Theorem~\ref{compact38} with
\[
 8w\in\{0,3,17,25,31,41,49,55,67,73,84,95,97\}.
\]
For Lemma~\ref{highmodremote} use $125$ digamma summands.
The two estimates needed for this extension are
$0.425(125+0.575)>T^2/4$ and
$(T+97/8)^2<24\cdot22\cdot1.15^2$.
In all thirteen tests take $n=9$ through logarithm $17$ and
$n=4$ thereafter, retaining moments through degree $n-1$.
Use the sharper bound
$\sum_{j<n}|C_j|(10^{-13}(3h)^j+10^{-15}(1+h)^j)$
of Theorem~\ref{compact38} for the error in translating moments.
For $n=9$ replace $y^9$ by
\[
 y^9-\frac{h^9}{256}T_9(y/h)
 =\frac{576h^2y^7-432h^4y^5+120h^6y^3-9h^8y}{256},
\]
where $T_9(\cos t)=\cos(9t)$, so its error bound is
$|A_9|h^9/256$. The derivative remainder is unchanged.
When $wx>256$ evaluate the phase at $wx/2$ and square once
more in rational arithmetic, giving error below $10^{-36}$.
The $10^{-29}$ rounding allowance still suffices by
$\exp((1+w)(1+h))<10^6$. All ordinate differences
$|y_i-w|$ exceed $10^{-4}$.

For the thirteen tests above the maximum number of retained
initial segments is $483$. At steps
$220$ through $239$ the counts are
\[
 225,266,319,176,125,98,73,24,10,7,3,3,5,6,6,7,16,31,59,171.
\]
All $171$ complete vectors agree through pair $231$. They give
the stated $92$ signs at the $N$ pairs and zero at each $W,V$
pair in this initial segment. Pair $232$ is a $W$ pair whose
open interval starts at the asserted height. The inequalities
still permit $d_{232}\in\{-2,0,2\}$. For $i\le231$ the calculation
in the proof of Theorem~\ref{gauss25} gives
\[
 2\ord L(s,U)=\ord L(s,N)+d_i,\qquad
 2\ord L(s,U')=\ord L(s,N)-d_i .
\]
Thus the two orders are $0,1$ in some order at an $N$ pair and
$0,0$ at a $W,V$ pair. Elsewhere in the stated region the orders
for $N,V,W$ vanish by Propositions~\ref{fast105done}
and~\ref{quinticF14}. Hence
\[
 L(s,M)L(s,M')=L(s,N)L(s,V)^2L(s,W)^2
 \quad\Longrightarrow\quad
 \ord L(s,M)+\ord L(s,M')=0.
\]
Both summands are nonnegative by Hecke theory \cite[Ch.~VII]{N},
so both vanish. The identities $M=U+V+W$ and $M'=U'+V+W$
then give zero orders for $U,U'$.
\end{proof}

\part{Local orders and automorphic descent}\label{orderpart}

Let $K/k$ be a finite Galois extension with solvable group $G$.
Assume $\zeta_K(\sigma)\ne0$ for $1/2<\sigma<1$. At a point
$s_0$ in the open strip, Theorem~\ref{sixlocaltheorem} gives
\[
 \ord_{s_0}\frac{\zeta_K}{\zeta_{K^{G''}}}\le6
 \quad\Longrightarrow\quad
 \ord_{s_0}L(s,\chi,K/k)\ge0\qquad(\chi\in\operatorname{Irr}G).
\]
There is no bound on $|G|$. Under the same nonvanishing hypothesis
we reduce relative orders through eleven to five cases, give
a divisibility criterion through thirty-nine, and construct
cuspidal matches for a family of quintic inductions.
For the degree-$160$ example in Proposition~\ref{signed1367}
a bound on the root discriminant suffices to remove the hypothesis.

\section{The Hecke denominators in the cyclic cases}\label{blocks}
Return to the three cases of Section~\ref{twocyclic} and put
$n=t$, so that $(n,m)=(9,5),(8,9)$ or $(7,8)$ and $n=qm-1$.
Let $\sigma$ be the irreducible $N$-representation with faithful
central character $\lambda$. Fix an extension $X_0$ to $G$ and
a generator $\eta$ of the character group of $D$. In the
character ring write
\[
 X_i=X_0\otimes\eta^i\quad(i\in\mathbb Z/m\mathbb Z),\qquad
 S=\Ind_N^G\sigma=\sum_i X_i .
\]

\begin{proposition}\label{blockidentity}
There are explicit monomial characters $M_i$ of degree $n^2$
such that
\[
 M_i=qS-X_i,\qquad
 L(s,X_i)=\frac{L(s,S)^q}{L(s,M_i)}.
\]
Each $L(s,M_i)$ is a single Hecke function. At a strip pole of
$L(s,X_i)$ of order $r$ one has
\[
 h:=\ord S\ge1,\qquad
 \ord M_i=qh+r,\qquad
 r\le(n-q)h,\qquad
 \ord\zeta_K\ge nh.
\]
Here $\ord R$ abbreviates $\ord_{s_0}L(s,R)$ at the point in
question. Thus a pole forces at least a triple zero of $L(s,M_i)$
in degree nine and at least a double zero in degrees seven and eight.
\end{proposition}
\begin{proof}
Choose $g$ over a generator of $D$ and put $B=\langle Z,g\rangle$.
As $g^m Z\in A$ is fixed by the generator of $D$, the free
action on $A\setminus\{0\}$ gives $g^m\in Z$. Thus $B$ is
abelian of index $n^2$. For $m\nmid j$, conjugation by $g^j$
permutes the lines spanned by the matrices $\sigma(x)$,
$xZ\in A$. These matrices, taken unitary with one representative
per coset, are orthogonal since $\operatorname{tr}\sigma(x)=0$
off $Z$. They span $\operatorname{End}(\sigma)$ since
$|A|=n^2$. Of these lines only the identity line is fixed.
Thus for a representation $\rho_i$ of character $X_i$,
\[
 |X_i(g^j)|^2
 =\operatorname{tr}\big(T\mapsto\rho_i(g^j)T\rho_i(g^j)^{-1}\big)=1 .
\]
After scalar normalization let $b_i$ be the multiplicities of
the $m$th roots in $\rho_0(g)$. As in Proposition~\ref{barrier},
Parseval gives
\[
 m\sum_i b_i^2=n^2+m-1,\qquad
 \sum_i(b_i-q)^2=1,\qquad \sum_i(b_i-q)=-1.
\]
Thus one multiplicity is $q-1$ and the others are $q$. Call
the corresponding deficient character of $B$ above $\lambda$
$\mu_0$. With $\mu_i=\mu_0\otimes\eta^i|_B$ we obtain
\[
 \langle X_j|_B,\mu_i\rangle=q-\mathbf1_{i=j}.
\]
The $X_i$ exhaust the irreducibles above $\lambda$ since
$mn^2=[G:Z]$. Reciprocity gives $M_i=\Ind_B^G\mu_i=qS-X_i$.
Also $S$ is monomial by induction in stages from a maximal isotropic
subgroup modulo $Z$. With $x_i=\ord X_i$, Hecke holomorphy gives
$h=\sum_j x_j\ge0$ and $x_j\le qh$. Thus
\[
 x_i=-r<0\quad\Longrightarrow\quad
 h+r=\sum_{j\ne i}x_j\le(m-1)qh,\qquad r\le(n-q)h .
\]
In particular $h\ge1$. As $\Ind_Z^G\lambda=nS$, Hecke
holomorphy for the other central characters gives
\[
 \ord\zeta_K=\sum_{\nu\in\widehat Z}\ord\Ind_Z^G\nu
 \ge\ord\Ind_Z^G\lambda=nh .
\]
\end{proof}

\begin{proposition}\label{costnine}
In degree nine the ratio $\ord\zeta_K/r\ge9/7$ is sharp for
the rational inequalities from all linear inductions, and
$b_*(X_i)=63$.
\end{proposition}
\begin{proof}
The projection of the monomial cone onto the $\lambda$-block
is generated by $S$ and the $M_j$. Indeed, for $\xi$ linear
on $J$, reciprocity gives
\[
 \operatorname{pr}_\lambda\Ind_J^G\xi=
 \begin{cases}
 \Ind_{JZ}^G(\xi\lambda),&\xi|_{J\cap Z}=\lambda|_{J\cap Z},\\
 0,&\text{otherwise},
 \end{cases}
\]
where $(\xi\lambda)(jz)=\xi(j)\lambda(z)$ in the first case.
We may assume $Z\le J$. If $J\le N$, all restrictions
$X_i|_J$ coincide. Otherwise $J$ surjects onto $C_5$. The subgroup
$(J\cap N)/Z$ is invariant and isotropic by faithfulness of
$\lambda$ and linearity. It is zero by irreducibility on $A$.
Thus $J/Z$ is a complement in $G/Z$ and is conjugate to $B/Z$
by coprimality. This proves the generation claim.
The vector $x_i=-7$, $x_j=2$ for $j\ne i$, and zero outside
the block, gives
\[
 h=1,\qquad x(M_i)=9,\qquad x(M_j)=0\ (j\ne i),\qquad
 x(\mathrm{reg}_G)=9.
\]
It therefore satisfies all monomial tests and attains $9/7$.
For the denominator use
\[
 X_i=\frac29\sum_{j\ne i}M_j-\frac79 M_i .
\]
The functional $Y$ with values $63$ at $X_i$, $-18$ at
the other four extensions and zero elsewhere has
$Y(S)=-9$, $Y(M_i)=-81$, $Y(M_j)=0$ for $j\ne i$.
Projection cannot increase the degree, so $-R(1)\le Y(R)\le0$
for every monomial $R$ and hence for every $R$ in the cone.
If $R_0,R_0+X_i$ lie in that cone, then
\[
 63=Y(X_i)=Y(R_0+X_i)-Y(R_0)\le R_0(1).
\]
The displayed expression for $X_i$ attains this bound.
\end{proof}

\begin{proposition}\label{augmented}
For $(n,m,\ell)=(7,8,2),(8,9,3)$ let $d=m/\ell$.
As in Section~\ref{twocyclic}, $H$ is the inverse image of
the subgroup of $D$ of order $d$. Put
\[
 P_i=\sum_{j=0}^{\ell-1} X_{i+jd}
 =\Ind_H^G(X_i|_H).
\]
Under real nonvanishing $L(s,P_i)$ is entire and every pole of
$L(s,X_i)$ of order $r$ in the strip satisfies
\[
 r\le(\ell-1)h,\qquad
 \ord\zeta_K\ge\frac{nr}{\ell-1}.
\]
In the character ring,
\[
 \ell X_i=P_i+\sum_{j=1}^{\ell-1}M_{i+jd}-(\ell-1)M_i.
\]
The bound on $r/h$ is sharp for all monomial inequalities
supplemented by $\ord P_a\ge0$. For the rational cone generated
by the monomial characters and the $P_a$, the minimum denominator
degree in Section~\ref{rational} is
\[
 b=\frac{(\ell-1)n^2}{\ell}
 =\begin{cases}49/2& n=7,\\128/3& n=8.\end{cases}
\]
\end{proposition}
\begin{proof}
The cuspidal weak match for $X_i|_H$ in
Section~\ref{twocyclic} gives entireness by induction.
Thus $\ord P_i\ge0$. Among its $\ell$ summands one has order
$-r$ and the others have order at most $qh=h$ by the
monomial bounds in Proposition~\ref{blockidentity}. Thus
\[
 0\le \ord P_i\le-r+(\ell-1)h,\qquad
 M_{i+jd}-M_i=X_i-X_{i+jd}.
\]
Summing the differences gives the identity.

The projection of the enlarged cone onto the central block is
generated by the $P_a$ and $M_j$. As in Proposition~\ref{costnine}
we may assume the inducing subgroup $J$ contains $Z$.
If $J\le H$, each orbit of twists by characters of $G/H$
has constant coefficient by reciprocity, giving a sum of $P_a$.
Otherwise $J$ surjects onto $D$ since $D$ is cyclic of prime
power order. The same isotropic argument as above gives a
conjugate of $B$ modulo $Z$.

Define a functional $x$ by setting it equal to zero on the
other blocks and taking
\[
 x_a=x(X_a)=
 \begin{cases}
  -(\ell-1),&a=i,\\
  1,&a\ne i,\ a\equiv i\pmod d,\\
  1/(\ell(d-1)),&a\not\equiv i\pmod d.
 \end{cases}
\]
Then $h=1$, $x(M_a)=1-x_a\ge0$ and $x(P_a)\ge0$,
giving sharpness. One may also concentrate the unit mass outside
the class of $i$ at a single index to obtain an integral example.
For the degree bound use the original evenly spread values and set
$Y=-n^2x/\ell$. Then
\[
 -n^2\le Y(M_a)\le0,\qquad
 -\ell n\le-\frac{n^2}{\ell(d-1)}\le Y(P_a)\le0,
\]
since $n\le\ell^2(d-1)$. Projection decreases degree weakly,
so $Y(X_i)=(\ell-1)n^2/\ell$ proves the lower bound.
The displayed identity attains it.
\end{proof}

For $k=\Q$, under the same real nonvanishing hypothesis, the identity
for $\ell X_i$ gives
\[
 L(s,X_i)^\ell=
 \frac{L(s,P_i)\prod_{j=1}^{\ell-1}L(s,M_{i+jd})}
      {L(s,M_i)^{\ell-1}} .
\]
Here $L(s,P_i)$ is entire of finite order by the preceding
argument and Brauer induction. Its functional equation gives
polynomial growth on fixed strips and the conductor and gamma
bounds of Lemma~\ref{kernel} on the moving lines. Only the
denominator enters the decay exponent. Thus Lemma~\ref{thinning}
allows $b=(\ell-1)n^2/\ell$ in Theorem~\ref{main}.
This gives a criterion for holomorphy. Corollary~\ref{altenergy}
supplies the estimate \eqref{target} itself.

\section{The three noncyclic cases after the degree-three input}
\label{noncycles}

After the cyclic actions of Section~\ref{blocks} and the
separate treatment of the degree-three constituents, the
remaining noncyclic quotients of Section~\ref{small} are
$D_{10}$, $C_5\rtimes C_4$ and $D_{14}$.
Let $\rho$ be the primitive faithful representation and write
\[
 D=C_l\rtimes C_d,\qquad (t,l,d)=(4,5,2),(4,5,4),(8,7,2).
\]
The action is faithful. The multiplicity is one, as shown in
Section~\ref{small}. In particular $\rho|_N=\sigma$ is irreducible.
Let $J$ and $B$ be the preimages of $C_l$ and $C_d$ in $G$.

\begin{proposition}\label{noncyclebound}
Let $X_i=\rho\otimes\eta^i$ for a generator $\eta$ of the
characters of $D/C_l$, and let $\mu_a$ run over representatives
of the nontrivial $C_d$-orbits on the character group of $C_l$.
Inflate the characters as necessary. Put
\[
 R_a=\Ind_J^G(\rho|_J\otimes\mu_a),\quad
 T=\sum_a R_a,\quad S=\sum_{i=0}^{d-1}X_i,\quad
 M_i=\Ind_B^G(X_i|_B).
\]
Then $L(s,R_a)$, $L(s,S)$ and $L(s,M_i)$ are entire, $M_i$ is
monomial, and
\[
 M_i=X_i+T,\qquad
 L(s,X_i)=\frac{L(s,M_i)}{\prod_a L(s,R_a)}.
\]
A pole of order $r$ forces $\ord\zeta_K\ge td r$.
\end{proposition}
\begin{proof}
We first prove entireness for $\rho|_J$ and all twists by
characters of $C_l$. For $l=5$ the projective image over $K^J$ is
$C_2^4\rtimes C_5$. The invariant refinement argument in
Section~\ref{small} gives an orthogonal or symplectic similitude
representation, and the results of Ramakrishnan and Martin apply.

For $l=7$, the faithful action of $C_7$ on $A=\mathbb F_2^6$
is the sum of the two nontrivial simple modules of dimension
three. Indeed they are dual, neither is self-dual, and the
pairing is nondegenerate. Either summand is a stable maximal
isotropic subspace. Write $U$ for its preimage in $N$.
The commutator pairing identifies $N/U$ with
$\widehat{U/Z}$. Hence the eight weights of $\sigma|_U$ form
a single $N$-orbit, each with multiplicity one. The group $J$
permutes their lines transitively. Each twisted restriction to
$J$ is therefore induced from a character of a line stabilizer.
This gives Hecke entireness. By induction of functions the
assertions for $R_a$ and $S=\Ind_J^G(\rho|_J)$ follow.

Since $B/Z$ is a two-group and $Z$ is central, $B$ is nilpotent.
The restriction $X_i|_B$ is irreducible by restriction to $N$,
and is monomial. Hence $M_i$ is monomial and has no trivial
constituent. The characters $\Ind_{C_l}^D\mu_a$ are irreducible
and distinct, since their restrictions to $C_l$ are sums over
distinct free $C_d$-orbits. Each restricts to the regular
character of $C_d$. Together with the $d$ linear characters
they account for $d+((l-1)/d)d^2=ld$ in the sum of degree
squares. By reciprocity
\[
 \Ind_{C_d}^D(\eta^i|_{C_d})=\eta^i+\sum_a\Ind_{C_l}^D\mu_a .
\]
Inflating and tensoring by $\rho$ gives $M_i=X_i+T$.

The irreducibles above the faithful central character $\lambda$
of $\rho$ are $X_i$ and $R_a$ by the multiplicity-space argument,
of degrees $t$ and $td$, respectively. If $\ord X_i=-r$, then
$\ord T\ge r$. Thus
\[
 \ord\zeta_K\ge \ord\Ind_Z^G\lambda
 =t\ord S+td\ord T\ge td r .
\]
\end{proof}

\begin{corollary}\label{seven}
Assume the degree-three input of Wang as specified in
Theorem~\ref{smallcases}. Suppose $K/k$ has solvable Galois
group of order at most $2000$, and $\zeta_K$ has no real zero
in $(1/2,1)$. At every strip point with $\ord\zeta_K\le7$ all
Artin functions for $K/k$ are holomorphic. In particular,
if every strip zero has multiplicity at most seven, all
nontrivial irreducible Artin functions for this extension are entire.
\end{corollary}
\begin{proof}
For a fixed pole pass to a minimal counterexample at that point
through the subgroup and quotient reductions of
Theorem~\ref{smallcases}.

Subgroup reduction keeps the top field. For a quotient with
top field $L$, the extension $K/L$ is Galois. Aramata--Brauer
\cite{Brauer73} gives $\ord\zeta_L\le\ord\zeta_K$ in the strip
and preserves real nonvanishing. In the three noncyclic cases
Proposition~\ref{noncyclebound} would give
\[
 \ord\zeta_K\ge tdr\ge8
 \qquad(td=8,16,16,\quad r\ge1).
\]
In the remaining cyclic case Proposition~\ref{blockidentity}
gives $\ord\zeta_K\ge9h\ge9$. Both conclusions contradict
$\ord\zeta_K\le7$. Poles outside the strip are excluded as
in Theorem~\ref{main}.
\end{proof}

\section{A bound independent of the order of the solvable group}
\label{sixlocal}

We replace the bound on $|G|$ in Section~\ref{small} by a bound
on the order of a relative zeta function. The reduction uses
real nonvanishing and a condition on a quotient of $G$.

At a fixed $s_0$ with $0<\Re s_0<1$, set
\[
 b(K,U)=\ord_{s_0}\frac{\zeta_K}{\zeta_{K^U}}
 \qquad(U\triangleleft G).
\]
Wong \cite[Theorems~1.3--1.4]{Wong} treats small values of
$b(K,G)$. For $U=G''$, Gun, Hazra and Sahu
\cite[Theorem~3]{GHS} already obtain holomorphy for
$b(K,G'')\le p_2-2$ without real nonvanishing, where $p_2$
is the second smallest prime divisor of $|G|$ when it exists.
For $p_2\ge11$ this includes the bound $6$ below.
We allow more general $U$ under real nonvanishing.

\begin{theorem}\label{sixlocaltheorem}
Suppose $G=\operatorname{Gal}(K/k)$ is solvable and $\zeta_K$
has no real zero in $(1/2,1)$. Let $U\triangleleft G$ be such
that $G/U$ has an abelian normal subgroup with supersolvable
quotient. Then
\[
 b(K,U)\le6\quad\Longrightarrow\quad
 L(s,\chi,K/k)\text{ is holomorphic at }s_0
 \quad(\chi\in\operatorname{Irr}G).
\]
One may take $U=G''=[G',G']$, thus removing the entire contribution
of the maximal metabelian subextension. No result on generalized
octahedral automorphy is required.
\end{theorem}

\begin{lemma}\label{passdifference}
For $H\le G$ and $V\triangleleft G$ one has
\[
 b(K,H\cap U)\le b(K,U),\qquad
 b(K^V,UV/V)\le b(K,U).
\]
In the first term the base is $K^H$.
\end{lemma}
\begin{proof}
For every solvable group $P$ and subgroup $J$, the character
$\Ind_J^P1-1$ is a sum of monomial characters. It suffices to
treat maximal $J$, since for $J\le J'\le P$ induction in
stages gives
\[
 \Ind_J^P1-1=(\Ind_{J'}^P1-1)+\Ind_{J'}^P(\Ind_J^{J'}1-1).
\]
Factor out the core of a maximal $J$. In the faithful primitive action on cosets
a minimal normal subgroup is abelian and transitive (its orbits
form a block system), hence regular. The nonconstant part of the
permutation space is the sum of its nontrivial character lines.
Each orbit of lines gives induction from a line stabilizer.
This proves the claim, including the special case of the
augmentation character $a_P=\mathrm{reg}_P-1$.
With $P=U$ and $J=H\cap U$, Hecke holomorphy gives
\[
 b(K,U)-b(K,H\cap U)
 =\ord_{s_0}\frac{\zeta_{K^{H\cap U}}}{\zeta_{K^U}}\ge0.
\]

Put $L=K^V$, $T=K^U$, $F=L\cap T$, $M=LT$. Since $L/F$ and
$T/F$ are Galois with intersection $F$, restriction gives
\[
 \operatorname{Gal}(M/F)\simeq P\times Q,\qquad
 P=\operatorname{Gal}(L/F),\quad Q=\operatorname{Gal}(T/F).
\]
The external tensor product $a_P\boxtimes a_Q$ is again
a sum of monomial characters by taking products of inducing
subgroups and characters. Therefore
\[
 b(K,U)-b(L,UV/V)=
 \ord_{s_0}\frac{\zeta_K}{\zeta_M}
 +\ord_{s_0}\frac{\zeta_M\zeta_F}{\zeta_L\zeta_T}\ge0,
\]
using the augmentation character for $K/M$ in the first term
and $a_P\boxtimes a_Q$ in the second.
\end{proof}

\begin{proof}[Proof of Theorem~\ref{sixlocaltheorem}]
Choose a counterexample of least group order, allowing all base
fields. The quotient condition passes to subgroups and quotients.
Lemma~\ref{passdifference} and the preservation of real
nonvanishing give a faithful primitive character with a pole.
By induction of Artin functions, the virtual character
\[
 \Theta=\sum_{\chi\in\operatorname{Irr}G}
 (\ord_{s_0}L(s,\chi))\chi
\]
restricts to a genuine character (possibly zero) on every proper
subgroup. Use $N,Z,A,D,t$ from Section~\ref{small} and the
faithful central character $\lambda$ of the offending representation.

We have $U\ne1$. Otherwise the abelian normal subgroup in the
hypothesis acts by scalars, so $G$ is supersolvable. A nonabelian
supersolvable group cannot act faithfully and primitively here.
Indeed a nontrivial cyclic normal subgroup of $G/Z$ lifts to an abelian
normal subgroup larger than $Z$. Also $U\cap Z\ne1$. Otherwise
\[
 [U\cap N,N]\le U\cap Z=1
 \ \Longrightarrow\ U\cap N\le U\cap C_G(N)=1
 \ \Longrightarrow\ [U,N]\le U\cap N=1 .
\]
Then $U\le C_G(N)=Z$, a contradiction.

Let $\Theta_\lambda$ denote the sum of terms with central
character $\lambda$. Its restriction to each proper subgroup
containing $Z$ is genuine by central projection. On $N$ it is
$h\sigma$, where $\sigma$ is the unique irreducible above
$\lambda$, of degree $t$. Indeed trace vanishing off $Z$ gives
degree $t$ and the degree squares above $\lambda$ sum to $t^2$.
If $h=0$, restriction to every abelian $\langle Z,g\rangle$
gives zero, a contradiction. Thus
\begin{equation}\label{ht}
 1\le h,\qquad th=\Theta_\lambda(1)
 \le b(K,U\cap Z)\le b(K,U)\le6 .
\end{equation}
Indeed put $J=U\cap Z$. By reciprocity
$\Theta_\nu(1)=\ord\Ind_Z^G\nu\ge0$ for every central
character $\nu$, and $\lambda|_J\ne1$ by faithfulness. Thus
\[
 \begin{aligned}
 b(K,J)&=\sum_{\nu|_J\ne1}\Theta_\nu(1)\ge\Theta_\lambda(1),\\
 b(K,U)-b(K,J)&=\ord_{s_0}\frac{\zeta_{K^J}}{\zeta_{K^U}}\ge0
 \end{aligned}
\]
by the augmentation argument for $U/J$.

\emph{The case $h=1$.}
If $D$ is noncyclic, for every $d\in D$ the preimage of
$\langle d\rangle$ is proper. On it $\Theta_\lambda$ is an
irreducible extension of $\sigma$. For a lift $g$ of $d$,
let $A_g$ be its unitary matrix on the $\sigma$-space.
Matrix coefficient orthogonality on $N$ gives
\[
 \frac1{|N|}\sum_{x\in N}|\Theta_\lambda(gx)|^2
 =\frac1{|N|}\sum_{x\in N}|\operatorname{tr}(A_g\sigma(x))|^2
 =\frac1t\operatorname{tr}(A_g A_g^*)=1.
\]
Averaging over the cosets of $N$ gives
\[
 1=\langle\Theta_\lambda,\Theta_\lambda\rangle
 =\sum_{\chi\text{ above }\lambda}(\ord_{s_0}L(s,\chi))^2.
\]
The orders are integral and $\Theta_\lambda(1)>0$, so the only
nonzero order is $+1$. This contradicts the pole.

For cyclic $D$ the multiplicity space of the offending
representation is one-dimensional. Degrees two, three and five
follow from Langlands--Tunnell, Theorem~\ref{nilpotent}
(the ternary plane requires $C_4$), and
Theorem~\ref{degreefive}. For $t=4$ a cyclic action on two
simple binary planes would have image $C_3$ on both, giving an
isotropic graph. On a simple four-space the image lies in
$\mathbb F_{16}^\times$ and self-duality excludes order fifteen,
leaving $C_5$, treated in Section~\ref{small}.
For $t=6$ the two primary planes and their images are
$(\mathbb F_2^2,C_3)$ and $(\mathbb F_3^2,C_4)$.
Separate the planes as in Theorem~\ref{lowquotient}.
On each factor the projective
image modulo the plane is its indicated cyclic image. An element
acting trivially on the plane acts by an inner automorphism up to
scalars by the commutator pairing. The degree-two lift has a
cuspidal weak match by Langlands--Tunnell. For the ternary plane
apply cyclic induction on the preimage of the plane and
Corollary~\ref{tower} for the free order-four action.
Its projective field lies in $K$. The final Rankin--Selberg
argument of Theorem~\ref{lowquotient} applies.

\emph{The case $h\ge2$.}
Now $t\le3$. For $t=2$ the quotient embeds in $S_3$, giving
multiplicity one and Langlands--Tunnell. For $t=3$ the only
remaining possibility is $h=2$, $D=\mathrm{SL}_2(\mathbb F_3)$,
since $C_4,Q_8$ are covered by Theorem~\ref{nilpotent}.
Extend $\sigma$ to $X$ on $G$ by Lemma~\ref{multiplier} and
the cocycle argument following it. Write
\[
 \Theta_\lambda=X\otimes Y,\qquad Y\in R(D),\quad Y(1)=2 ,
\]
where $R(D)$ is the integral character ring. Restriction of $Y$
to every proper subgroup is genuine by taking the multiplicity
space of $\sigma$ on the preimage.

Write $z=-I\in D$. The irreducibles of $D=Q_8\rtimes C_3$
are three linear characters $\eta^i$, three planes $V\eta^i$
and a degree-three character $W$. Indeed the three nontrivial
linear characters of $Q_8$ are permuted transitively and induce
$W$, while the unique plane extends across the cyclic quotient
to $V$. Only the planes have $z$ acting by $-1$.
Write $Y=\sum a_i\eta^i+\sum b_i V\eta^i+cW$.
Restriction to $Q_8$ gives
\[
 \sum a_i\ge0,\qquad\sum b_i\ge0,\qquad c\ge0,\qquad
 \sum a_i+2\sum b_i+3c=2 .
\]
Thus $c=0$. On the $+1$ eigenspace of $z$, restriction to
$\langle z\rangle\times C_3$ gives $a_i\ge0$.
If $\sum b_i=0$, then on each proper subgroup $\langle z,d\rangle$
the $-1$ eigenspace has dimension $2\sum b_i=0$. Every $d\in D$
lies in such a subgroup, so the plane part vanishes identically.

Otherwise all $a_i=0$. Take $B/Z$ a complement to $A$ in $G/Z$
as constructed in Section~\ref{small}. By Lemma~\ref{multiplier},
$X|_B$ is a linear twist of an ordinary representation $P$ of
$D$. The element $z$ acts nonscalarly on $P$, since it inverts
$A$. Thus $P$ is a line plus one plane $V\eta^j$.
Removing the linear twist from $\Theta_\lambda|_B$ shows that
$P\otimes Y$ is genuine. Its linear constituents can only
come from the products of two planes. For $k\bmod 3$,
\[
 \left\langle V\eta^j\otimes V\eta^i,\eta^k\right\rangle
 =\left\langle V\eta^i,V^\vee\eta^{k-j}\right\rangle
 =\mathbf1_{\eta^k=\det(V)\eta^{i+j}},
\]
since $V^\vee\simeq V\otimes\det(V)^{-1}$ and its three
twists are distinct. Thus each $b_i$ is a multiplicity in
$P\otimes Y$ and is nonnegative. This contradicts the pole
in every case.
\end{proof}

\begin{corollary}\label{realorder}
Use the group and quotient assumptions of
Theorem~\ref{sixlocaltheorem}.
\begin{enumerate}
\item At real $0<s_0<1$, without any nonvanishing assumption,
$b(K,U)\le5$ suffices for holomorphy of all the Artin functions
at $s_0$. For $b(K,U)\le7$ the only remaining minimal case
has $t=3$ and $D=C_4$.
\item Under the real nonvanishing hypothesis of
Theorem~\ref{sixlocaltheorem}, at any strip point with
$b(K,U)\le7$ the only remaining minimal case has $t=7$ and $D=C_8$.
In particular the bound seven suffices if $7\nmid |G|$ or
$8\nmid |G|$ or $|G|<2744$.
\end{enumerate}
\end{corollary}
\begin{proof}
Repeat the minimality argument with the indicated assumptions.
The structural argument through \eqref{ht} and the exclusion
of noncyclic $D$ for $h=1$ are independent of nonvanishing.
At a real point the orders for conjugate characters agree.
If $|Z|>2$ then $\bar\lambda\ne\lambda$, so summing the two
central contributions gives
\[
 2th\le b(K,U).
\]
If $|Z|\le2$ then $t$ is a power of two by the perfect pairing.
Thus in (1) only $t=2,3,4$ occur. Degree two is covered as
before. For $t=4$ we have $h=1$ and $D=C_5$, so the similitude
argument and \cite{Martin,GO} suffice unconditionally. For $t=3$
the doubled bound forces $b(K,U)\ge6$ and $h=1$, leaving $C_4$.

In (2) the only new possibility in \eqref{ht} is $th=7$.
Hence $t=7$, $h=1$, and $D$ is cyclic. An irreducible generator
on the two-dimensional space over $\mathbb F_7$ has conjugate
eigenvalues $u,u^7$ with $u^8=1$. Order four is covered by
Theorem~\ref{nilpotent}, leaving order eight. This requires
$7\cdot49\cdot8=2744$ to divide the order of the minimal
group, hence that of the original group.
\end{proof}

For comparison, the adjoint lift of Gan
\cite[Theorem 1.2]{Gan} requires a discrete series component
at a finite place. Gan discusses removing this assumption
before his Theorem 1.3. Our descent for the ternary plane uses
real nonvanishing and requires no such local condition.

\section{Comparison with Goel and a local consequence}\label{goelsec}

The December 14 preprint of Goel \cite{Goel} treats several
descent problems from Parts~\ref{autpart} and~\ref{orderpart}.
We compare his criteria with those of Sections~\ref{five}
and~\ref{sixlocal}, then ask how much local information suffices
on short intervals of norms. We specify the inputs from Goel
in each application. Following his notation, write
\[
 \mathrm{RZ}(P)\quad\Longleftrightarrow\quad
 \zeta_P(\sigma)\ne0\quad(1/2<\sigma<1,\ \sigma\in\R).
\]
In particular a central zero is allowed. We give page numbers for
version 1.

\paragraph{Descent and degrees.}
Goel's Lemma 7.1 and (7.3), pp.~20--22, use the same real-axis
comparison of the adjoint norms as Section~\ref{desc}.
For nonnegative logarithmic coefficients Goel approximates the
boundary phase in mean square by finite Euler products.
Theorem~\ref{rigid} uses reflection, integral Fourier coefficients
and the idempotent theorem. It allows the negative part in
\eqref{minuspart}. The two results have different hypotheses.
For the earlier order-three case see Hernandez Juan
\cite[Theorem 1.1]{Juan}, which uses the complement fixed field
and the full real interval $(0,1)$.

Goel's Proposition 7.2 treats the free complement with element
orders $2,3,4,6$, and Proposition 7.3 treats class-two kernels
with nilpotent quotient under the stated coprimality and
effective-order conditions. These include the primitive
free-action comparison here. His Section 7.5, pp.~24--25,
gives holomorphy for solvable degrees dividing $30$ under
$\mathrm{RZ}$ for the full Galois field, including our degree-five case.
In primitive degree five his Proposition~7.2 gives the
cuspidal match under $\mathrm{RZ}(P)$ for the projective field $P$.
In fact the paragraph following that proposition allows
$\mathrm{RZ}(P^{C_1})$ for the first nontrivial subgroup in the
chosen series of the complement. In degree seven both
arguments single out order eight. Our Proposition~\ref{barrier}
gives the converse for the local comparison with prescribed
power and determinant. The matrix tests in
Section~\ref{matrixsec} and the order bounds in
Section~\ref{sixlocal} address different questions.

\subsection*{A signed version of the boundary phase argument}

We adapt the logarithmic derivative argument of Section~\ref{rigidsec}
to coefficients of both signs. Following the phase argument in
\cite[Lemma 7.1]{Goel}, we group the negative logarithmic coefficients
in short blocks. The estimate for the positive part below and a
count of the boundary divisor allow us to impose a square sum only
on selected intervals of block indices.

\begin{theorem}\label{signedphase}
Let $U$ be meromorphic and $V=U^S$ the function obtained by
deleting finitely many Euler factors. Thus $U/V$ is a product
over $p\in S$ of rational functions of $p^{-s}$ with value one at
zero. Assume $V$ is holomorphic at real $s>1/2$ and, away from
the divisor,
\[
 U(1/2+it)/\overline{U(1/2+it)}
 =c e^{i\alpha t}t^{i\beta}+o(1)\quad(t\to+\infty),
 \qquad |c|=1,\quad\alpha,\beta\in\R .
\]
On $\Re s>1$ assume an absolutely convergent expansion
\[
 \log V(s)=\sum_{p\notin S,\ k\ge1}a_{p,k}p^{-ks},
 \qquad a_{p,k}\in\R,\qquad
 \sum_{k\ge1}|a_{p,k}|p^{-k/2}<\infty\quad(p\notin S).
\]
For $\lambda=k\log p$ put $a_\lambda=a_{p,k}$ and
\[
 b_j^\pm=\sum_{j\le\lambda<j+1} a_\lambda^\pm e^{-\lambda/2},
 \quad b_j=b_j^++b_j^-,\qquad j=0,1,\ldots .
\]
Then every $a_{p,k}$ vanishes if
\begin{equation}\label{blocknegative}
 \sum_{j\ge0}(b_j^-)^2<\infty .
\end{equation}
If in addition $a_\lambda=O(1)$ and
\begin{equation}\label{phasecount}
 \sum_{|t|\le T}\big|\ord_{1/2+it} V\big|\ll T\log(2T)
 \qquad(T\ge2),
\end{equation}
it suffices instead that $b_j^-\ll(1+j)^A$ for some $A\ge0$
and, along a sequence of pairs $J,L$,
\begin{equation}\label{phaseannuli}
 J\to\infty,\qquad L/J\to\infty,\qquad
 \sum_{J\le j\le L}(b_j^-)^2\to0 .
\end{equation}
In particular \eqref{phaseannuli} follows from
\begin{equation}\label{phaselog}
 \liminf_{R\to\infty}\frac1{\log R}\sum_{j\le R}(b_j^-)^2=0 .
\end{equation}
\end{theorem}
\begin{proof}
To prove the last implication, take $R\to\infty$ with
$S_R=\sum_{j\le R}(b_j^-)^2=o(\log R)$. Partition $[\sqrt R,R]$
into $k=\lfloor\sqrt{(1+S_R)\log R}\rfloor$ intervals of equal
logarithmic length. Even counting endpoints twice, an interval
$[J,L]$ of least square sum satisfies
\[
 \log(L/J)=\frac{\log R}{2k}\longrightarrow\infty,\qquad
 \sum_{J\le j\le L}(b_j^-)^2\le\frac{2S_R}{k}=o(1).
\]

\emph{Positive coefficients.}
Put $m_\lambda=\lambda a_\lambda e^{-\lambda/2}$.
In either case $b_j^-$ grows at most polynomially, so the
Laplace transform of $m_\lambda^-$ converges for $\Re z>0$.
Where both series converge,
\[
 \sum_\lambda m_\lambda^+ e^{-z\lambda}
 =-\frac{V'}{V}(1/2+z)+\sum_\lambda m_\lambda^-e^{-z\lambda}.
\]
A positive abscissa of convergence on the left would be a real
singularity by Landau's argument in Theorem~\ref{rigid}. Since $V$
has no pole there, the only possible singularity on the right is
a simple pole of negative residue at a zero of $V$, contrary to
positivity. Hence for $\Re z>0$
\[
 F(z)=-\frac{V'}{V}(1/2+z)=\sum_\lambda m_\lambda e^{-z\lambda}
\]
and the Euler logarithm converges absolutely. Put
$r=\operatorname{Res}_{z=0}F(z)$ and choose a nonnegative
Schwartz function $g\ge1$ on $[-1,1]$ whose Fourier support
is so small that $F(z)-r/z$ is regular around the corresponding
imaginary segment. One can square the modulus of the inverse
Fourier transform of a smooth bump of nonzero integral and
dilate. With $\widehat g(u)=\int_\R g(v)e^{-iuv}\,dv$,
Fourier inversion for small $\sigma>0$ gives
\[
 \sum_\lambda m_\lambda e^{-\sigma\lambda}g(\lambda-j)
 =r\int_0^\infty e^{-\sigma v}g(v-j)\,dv+O(1)=O(1)
\]
uniformly in $j$, since the regular part is bounded on the
support. Add back the negative terms and use monotone convergence
as $\sigma\downarrow0$. For every sufficiently large $B$,
\[
 b_j^+\ll_B\frac1j+
 \sum_{l\ge0}\frac{1+l}{j}(1+|j-l|)^{-B-1}b_l^-
 \ll_B\frac1j+\sum_{l\ge0}(1+|j-l|)^{-B}b_l^-
 \qquad(j\ge1).
\]
Thus \eqref{blocknegative} gives $b\in\ell^2$ by Young's
inequality. In the second case $b_j\ll (1+j)^A$ and
\begin{equation}\label{phaseinner}
 \sum_{2J\le j\le L/2} b_j^2=o(1),\qquad
 \sum_\lambda |a_\lambda|^2e^{-\lambda}
 \ll\sum_{j\ge0} e^{-j/2} b_j<\infty .
\end{equation}
Apply Young's inequality to $b_l^-\mathbf1_{J\le l\le L}$
with kernel $k_n=(1+|n|)^{-B}$. For $2J\le j\le L/2$ and
$l\notin[J,L]$ we have $|j-l|\ge j/2$, so
\[
 \sum_{l\notin[J,L]} k_{j-l}b_l^-\ll_B\sum_{n\ge j/2}(1+n)^{A-B}
 \ll_B (1+j)^{A+1-B}.
\]
The second estimate in \eqref{phaseinner} uses $|a_\lambda|\ll1$.

\emph{Approximation of the argument.}
Write $h(t)=\Im\log V(1/2+it)$, using limits from the right
of the Euler logarithm, and
\[
 h_P(t)=\Im\sum_{p\le P,\ p\notin S}\sum_{k\ge1}
 a_{p,k}p^{-k/2-ikt}.
\]
The boundary limits exist off the divisor by local continuation.
We prove, along heights $T\to\infty$ independent of $P$, that
\begin{equation}\label{phaseapprox}
 \lim_{P\to\infty}\limsup_T
 \frac1T\int_T^{2T}|h(t)-h_P(t)|\,dt=0 .
\end{equation}
For finite sums and $T\ge1$, a dilated Gaussian majorant gives
\begin{align*}
 \frac1T\int_T^{2T}\Big|\sum d_\lambda e^{-it\lambda}\Big|^2dt
 &\ll\sum_{\lambda,\mu}|d_\lambda d_\mu|
             e^{-T^2(\lambda-\mu)^2/4}\\
 &\ll\sum_j\Big(\sum_{j\le\lambda<j+1}|d_\lambda|\Big)^2 .
\end{align*}
The kernel between blocks decays as $O((1+|j-l|)^{-2})$.
Under \eqref{blocknegative} apply the estimate at $1/2+\sigma$
to the tail on $p>P$, passing from finite sums by absolute
convergence. Fatou's lemma as $\sigma\downarrow0$ bounds the
boundary mean square by $O(\sum_{j\ge\lfloor\log P\rfloor} b_j^2)$
for every $T$. This proves \eqref{phaseapprox}.

Under \eqref{phasecount} we first show that $h=H+o(1)$ as
$|t|\to\infty$ off the divisor, with
\[
 \operatorname{Var}_{[-T,T]}H\ll T\log(2T).
\]
The phase of each deleted factor, its quotient by its conjugate,
extends smoothly on its circle by cancellation at zeros and
poles of equal order. Thus on $t\ge1$ the phase of $U/V$ has
a smooth real argument $\theta(t)$ with bounded derivative.
Put $\phi(t)=\arg c+\alpha t+\beta\log t-\theta(t)$.
For large $t$, $e^{2ih(t)-i\phi(t)}=1+o(1)$. Its principal
argument $\delta(t)=o(1)$ extends continuously over the divisor
by the same local cancellation. Between consecutive divisor
points we thus have
\[
 H(t)=h(t)-\delta(t)/2=\phi(t)/2+k\pi,\qquad k\in\mathbb Z
 \quad\text{constant on the interval}.
\]
At a point $1/2+it_0$ of order $r_0$ the singular factor
contributes $r_0\arctan((t-t_0)/\sigma)$ to the argument at
$1/2+\sigma+it$ for $\sigma>0$. Thus
$H(t_0+)-H(t_0-)=\pi r_0$. Apply \eqref{phasecount},
extend by oddness to negative $t$ since the coefficients are
real, and take $H=h$ on the remaining compact interval.
One-sided values may be used at jumps. This proves the variation
bound and local boundedness.

Take a real even Schwartz kernel $K$ of integral one with
$\widehat K$ supported in $[-1,1]$, and $K_X(y)=XK(Xy)$.
We have
\[
 (K_X*h)(t)=\Im\sum_{\lambda\le X}a_\lambda e^{-\lambda/2}
       \widehat K(\lambda/X)e^{-it\lambda}.
\]
Indeed polynomial growth of $b_j$ gives convergence of the Euler
series at $1/2+\sigma+it$ as $\sigma\downarrow0$ in tempered
distributions by testing against Schwartz functions. Its imaginary
part tends locally in $L^1$ to $h$ by local factorization at the
finitely many divisor points in each compact interval. These
identify the same distribution, since $h$ has polynomial growth.
For $T,X\ge2$,
\[
 \frac1T\int_T^{2T}|h-K_X*h|\,dt
 \ll\frac{\log(2T)}X+o(1)\qquad(T\to\infty).
\]
Indeed with $I_y=[-2T-|y|,2T+|y|]$,
\[
 \int_T^{2T}|H(t-y)-H(t)|\,dt\le |y|\operatorname{Var}_{I_y}H.
\]
Integrate against $|K_X(y)|/T$. For $h-H$, use boundedness,
decay at infinity and the kernel tail on $|y|>T/2$.

Take $T=e^{3J}$ and $X=L/3$. Then $\log(2T)/X\to0$.
Since $[3J,L/3]\subset[2J,L/2]$ for large $J$, the Gaussian
estimate and \eqref{phaseinner} bound the mean square of the
terms with $\log T<\lambda\le X$ by $o(1)$.
For $\lambda\le\log T$ the distinct integers $e^\lambda\le T$
give spacing at least $1/T$. For each fixed $\lambda$,
$\sum_\mu e^{-T^2(\lambda-\mu)^2/4}\le1+2\sum_{n\ge1}e^{-n^2/4}$
on these frequencies. Hence the mean square for $p>P$ is
\[
 \ll\sum_{p>P,\ p\notin S}\sum_{k\ge1}|a_{p,k}|^2p^{-k}.
\]
For fixed $P$ the remaining sum converges uniformly to $h_P$
after taking imaginary parts, by absolute convergence for each
prime and $\widehat K(0)=1$. This proves \eqref{phaseapprox}.

\emph{The circle phases.}
For each retained good prime form
\[
 B_p(z)=\exp\left(2i\Im\sum_{k\ge1}a_{p,k}p^{-k/2}z^k\right)
 \qquad(|z|=1).
\]
Include the phases of the deleted rational factors for $p\in S$.
The product at $z_p=e^{-it\log p}$ approximates the phase of
$U$ in the sense of \eqref{phaseapprox}, by
$|e^{2ix}-e^{2iy}|\le2|x-y|$. If $a_{p,k}\ne0$ for some
good prime $p$ and some $k$, then
\[
 q=\sup_{n\in\mathbb Z}|\widehat B_p(n)|<1 .
\]
Indeed equality at an index $n$ would force $B_p(z)=c_pz^n$
with $|c_p|=1$. Its continuous argument gives $n=0$. The
analytic series defining the phase would then have constant
imaginary part on the circle, forcing all its positive-degree
coefficients to vanish. Finally $\widehat B_p(n)\to0$ as
$|n|\to\infty$, so the gap is uniform in $n$.

Fix $P$ containing this prime and take Fej\'er polynomials \cite[Ch.~2, Theorem~5.2, p.~53]{Fourier} on
all circles. In the product multiplied by
$e^{-i\alpha t}t^{-i\beta}$ at most one frequency tuple has
zero linear phase by unique factorization. Its coefficient has
modulus at most $q$ and the other averages tend to zero by
integration by parts. Uniform approximation then bounds the
limiting upper modulus of the mean by $q$, independently of
$P$. Letting $P$ increase contradicts $|c|=1$.
\end{proof}

\begin{corollary}\label{blockdefect}
For each of the three actions of Section~\ref{twocyclic} assume
the weak match over $K^H$ and take the determinant-normalized
descent $\pi$. Suppose $M(j,1)\ll (1+j)^A$ for some $A\ge0$ and
\begin{equation}\label{phaseM}
 \sum_{J\le j\le L}\frac{M(j,1)^2}{j^2}\to0
 \quad\text{along some } J\to\infty,\quad L/J\to\infty .
\end{equation}
It suffices for \eqref{phaseM} that
\[
 \liminf_{R\to\infty}\frac1{\log R}
       \sum_{1\le j\le R}\frac{M(j,1)^2}{j^2}=0 ,
 \qquad\text{in particular that }\ M(j,1)=o(\sqrt j).
\]
Under real nonvanishing as in Section~\ref{twocyclic}, $\pi$
weakly matches $\rho$. Without real nonvanishing, failure of
this match forces a real zero $\sigma_0\in(1/2,1)$ of the Artin
endomorphism function, of multiplicity at least two for odd
$\ell$, and some fixed $D>0$ such that
\[
 N_+(x,D):=\#\{v\text{ good inert}:
       |\mathrm{tr}\, B_v|>1,\ |\log\mathrm Nv-x|\le D\}
 \asymp e^{\sigma_0 x}/x
 \qquad(x\to\infty).
\]
Thus one may replace real nonvanishing at this step by
$N_+(x_n,D_n)\le e^{x_n/2+o(x_n)}$ for one sequence
$x_n,D_n\to\infty$.
\end{corollary}
\begin{proof}
As in Section~\ref{desc}, take the finite $L$-functions
\[
 U(s)=\frac{L(s,\pi\times\widetilde\pi)}
             {L(s,\operatorname{End}\rho)},\qquad V=U^S .
\]
The functional equation and Stirling give the phase of
Theorem~\ref{signedphase}, since the equal degrees of the gamma
products cancel the leading logarithmic terms. At good primes
$a_{p,k}=c(p,k)/k$ in the notation of Theorem~\ref{rigid},
with $|c(p,k)|\le t^2[k_0:\Q]$ if $k_0$ denotes the base field
and $t$ the dimension. For $j\ge1$ the negative contribution
from first powers in $[j,j+1)$ is $O(M(j,1)/j)$. The squares
contribute
$\ll e^{-j/2}\#\{v:\mathrm Nv\le e^{(j+1)/2}\}\ll1/j$
by Chebyshev's bound \cite[\S2.2]{MontgomeryVaughan}, and powers
at least three give an absolutely summable sequence. Aggregation
at a rational prime power can only reduce the total negative
part. Thus \eqref{phaseM} gives \eqref{phaseannuli}, and the
logarithmic sufficient condition follows by the same partition
as in Theorem~\ref{signedphase}.

For \eqref{phasecount} use the product over all twists in
Theorem~\ref{defects}. Every incomplete Rankin--Selberg factor
is holomorphic on the line, so the numerator's zero count there
is bounded by that of the product. This product and the denominator
are incomplete Artin functions. Their absolute divisor counts
are $O(T\log(2T))$ by Brauer induction and the fixed Hecke
zero counts. The omitted local polynomials contribute at most
$O(T)$ zeros. This uses no zero hypothesis.

If $V$ has no real pole to the right of $1/2$, including under
the stated real nonvanishing by Section~\ref{desc}, the theorem
gives $a_{p,k}=0$ for all good powers. The field trace argument
in Theorem~\ref{defects} gives the match. Otherwise write
\[
 -\frac{V'}V(s)=D_+(s)-D_-(s),\qquad
 D_\pm(s)=\sum_{v\ {\rm good}}\sum_{a\ge1}
 d(v,a)^\pm(\log\mathrm Nv)(\mathrm Nv)^{-as},
\]
with $d(v,a)=|\mathrm{tr}\,B_v^a|^2-|\mathrm{tr}\,A_v^a|^2$.
The negative series converges absolutely for $\Re s>1/2$ by
polynomial growth of $M$ and absolute convergence of the higher
powers. Since $V$ has a real pole to the right of $1/2$, the
abscissa $\sigma_0$ of $D_+$ satisfies $1/2<\sigma_0\le1$.
Landau's theorem \cite[Theorem~1.7]{MontgomeryVaughan} makes
$\sigma_0$ a singularity of $D_+$. It must be a simple pole with
\[
 r=\operatorname{Res}_{s=\sigma_0}D_+(s)=-\ord_{\sigma_0}V>0.
\]

At one the numerator has at most a simple pole and
the denominator a simple pole. Elsewhere on this real interval
the numerator is holomorphic and the deleted Artin factors are
regular and nonzero. Hence $\sigma_0<1$ and the denominator has
a real zero at $\sigma_0$. For odd $\ell$ the pole order $r$
is even. Indeed, form $V_\eta$ by twisting both the Rankin
product and the Artin endomorphism function by a character
$\eta$ of $G/H$. The two twist products agree by the weak
match over $K^H$, so
\[
 \prod_\eta V_\eta=1,\qquad
 V_{\bar\eta}(s)=\overline{V_\eta(\bar s)} .
\]
For odd $\ell$ the nontrivial characters form conjugate pairs,
and conjugate factors have equal orders at $\sigma_0$. Since $V_1=V$,
\[
 r=-\ord_{\sigma_0}V_1=\sum_{\eta\ne1}\ord_{\sigma_0}V_\eta
 \in2\mathbb Z .
\]
The denominator thus vanishes to order at least two.

Set $\lambda_{v,a}=a\log\mathrm Nv$ and
\[
 \mu=\sum_{v\ {\rm good},\,a\ge1}
 d(v,a)^+(\log\mathrm Nv)e^{-\sigma_0\lambda_{v,a}}
 \delta_{\lambda_{v,a}}.
\]
Positivity gives $\mu([0,y])\le eD_+(\sigma_0+1/y)=O(y)$ for
large $y$. Choose $g$ as in the theorem for the regular part
$D_+(\sigma_0+z)-r/z$. Inverting first with a factor
$e^{-u\lambda}$ and then taking $u\downarrow0$ gives
\[
 \int g(\lambda-x)\,d\mu(\lambda)
 =r\int_0^\infty g(y-x)\,dy+o(1)
 \longrightarrow r\int_\R g>0 \qquad(x\to\infty).
\]
Indeed the regular part gives the Fourier transform of a smooth
compactly supported function. Thus unit intervals have uniformly
bounded mass. By rapid decay the contribution from
$|\lambda-x|>D$ is uniformly small for large fixed $D$.
Consequently $\mu([x-D,x+D])\asymp1$ for all large $x$.
The higher powers have finite total mass. The positive first
terms occur precisely at the places counted by $N_+$. Their
discrepancies are bounded above and away from zero by finiteness
of the normalized spectra. Thus
\[
  1\asymp \sum_{|\log\mathrm Nv-x|\le D}
    d(v,1)^+ (\log\mathrm Nv)(\mathrm Nv)^{-\sigma_0}
   \asymp x e^{-\sigma_0 x}N_+(x,D),
\]
where the sum runs over good places.
\end{proof}

For $(t,m)=(9,5)$ the weak match over $K^H$ is already
unconditional. For $m=8,9$ the preceding descent steps still
need justification if real nonvanishing is dropped.
The two estimates in Theorem~\ref{defects} and
Corollary~\ref{blockdefect} under real nonvanishing are
complementary at the level of sequences. For $M(j,1)=j^{1/3}$
the new condition holds while the cumulative bound fails.
Mass $2^k$ at $j=2^k$ and zero elsewhere obeys the cumulative
bound but fails \eqref{phaseM}. Neither example asserts that such
a sequence arises from primes.

\subsection*{A fixed ratio of block indices under the line hypothesis}

The line hypothesis permits a compactly supported test in log
norm. We replace the condition $L/J\to\infty$ in \eqref{phaseM}
of Corollary~\ref{blockdefect} by blocks $J\le j\le RJ$ with
fixed $R\ge12d$.

\begin{theorem}\label{fixedwindow}
Keep the three cyclic actions, the weak match over $K^H$ and
the descent of Corollary~\ref{blockdefect}. In the projective
field $P$ write the group as $A\rtimes D$ by coprimality.
Let $D'$ be the subgroup of index $\ell$ in the chosen complement
and put
\[
 L=P^{D'},\qquad d=[L:\Q]=\ell t^2[k:\Q].
\]
Assume all strip zeros of $\zeta_L$ lie on the critical line,
as follows in particular from the line hypothesis for $\zeta_K$
by the cyclic restriction argument of Lemma~\ref{growth}.
For any fixed $R\ge12d$, the condition
\begin{equation}\label{fixedwindowtest}
 \liminf_{J\to\infty}\sum_{J\le j\le RJ}
       \frac{M(j,1)^2}{j^2}=0
\end{equation}
implies that $\pi$ weakly matches $\rho$.
\end{theorem}

\begin{proof}
\emph{A common bound for the orders.}
Write $V$ for the incomplete quotient of
Corollary~\ref{blockdefect}. For $g=(a,d_0)\in A\rtimes D$
the endomorphism character is the permutation character on $A$,
since
\[
 |\operatorname{tr}\rho(\widetilde g)|^2
 =\#\{x\in A:x=a+d_0x\}
 =\begin{cases}
 t^2,&d_0=1,\ a=0,\\
 0,&d_0=1,\ a\ne0,\\
 1,&d_0\ne1 .
 \end{cases}
\]
Here $\widetilde g$ is any lift, and the last case uses freeness
off zero. The same formula holds on $A\rtimes D'$. Hence the
product of the incomplete
Rankin--Selberg twists in Theorem~\ref{defects} is $\zeta_L^S$,
and the untwisted denominator is $\zeta_{P^D}^S$. The extension
$L/P^D$ is cyclic of degree $\ell$. By Hecke factorization and
the pole argument of that theorem, $V$ is regular and nonzero
in $\Re s>1/2$. On the line every incomplete Rankin--Selberg
twist is holomorphic. The numerator and denominator orders
are both between zero and $n_\gamma$, where
\begin{equation}\label{windoworders}
 n_\gamma=\ord_{1/2+i\gamma}\zeta_L,\qquad
 m_\gamma=\ord_{1/2+i\gamma}V,\qquad |m_\gamma|\le n_\gamma .
\end{equation}

\emph{Localization.}
Use $a_\lambda,b_j^\pm,b_j$ as in Theorem~\ref{signedphase},
and write $y$ for the height. Take $h(y)=\Im\log V(1/2+iy)$
by continuation of the Euler logarithm from the right.
Reflection and Stirling give
\begin{align}
 e^{2ih(y)}=\Phi(y)
 &=c e^{i\alpha y}y^{i\beta}B((p^{-iy})_{p\in S})+o(1)
       \qquad(y\to+\infty),\label{windowphase}\\
 h'&=b+\pi\sum_\gamma m_\gamma\delta_\gamma,\qquad b=O(1).
 \label{windowderiv}
\end{align}
Here $|c|=1$, $\alpha,\beta$ are real and $B$ is continuous
and unimodular. The omitted phases extend smoothly on their
circles by cancellation. Equal gamma degrees cancel the leading
logarithms in the derivative. Hence $\Phi$ extends smoothly with
bounded derivative. In \eqref{windowderiv},
$b=\Phi'/(2i\Phi)$ off divisor ordinates, and the atoms arise
from the jumps $\pi m_\gamma$ of the argument.

For any real even Schwartz function $F$ with compact Fourier
support we have
\begin{equation}\label{windowconv}
 (F*h)(y)=\Im\sum_\lambda a_\lambda e^{-\lambda/2}
                     \widehat F(\lambda)e^{-iy\lambda}.
\end{equation}
Here no growth bound for $b_j$ is available. Integrate
$\log V(s)F(y+i(s-1/2))\,ds/i$ upwards on $\Re s=2$,
using Fourier inversion, and shift to the line before taking
imaginary parts. To justify this, the finite-order meromorphic
function $V$ has a quotient of canonical products times an
exponential of a polynomial. On a horizontal segment
$1/2<\Re s\le2$ of height $u$, separate the zeros and poles
within distance $4$ of $2+iu$. The remaining logarithmic
derivative is polynomially bounded in $2+|u|$. For divisors of
modulus $\le 2(3+|u|)$ use the polynomial count and distance from
the segment, and for larger moduli use the convergent genus tail.
The polynomial corrections from the separated factors also have
polynomial growth. Each separated linear factor contributes
bounded argument change from $2+iu$ and at worst a logarithmic
singularity, uniformly integrable in $u$ on unit intervals
per factor. Thus the logarithm has polynomially bounded local
$L^1$ norms down to the line, with local $L^1$ convergence by
factorization. Horizontal edges can be chosen at heights of
inverse polynomial distance from every nearby divisor ordinate
by the polynomial count. Their integrals vanish by rapid decay
of $F$ in bounded horizontal strips. This proves
\eqref{windowconv}.

Take $g\in C_c^\infty((-1,2))$, $g\ge0$, $g\ge1$ on $[0,1]$.
Apply \eqref{windowconv} differentiated at zero with
$\widehat F(u)=g(u-j)+g(-u-j)$, $j\ge3$. The inverse transforms
are bounded by a fixed Schwartz envelope, being sums of two
modulations. By \eqref{windoworders}, \eqref{windowderiv} and
the $O(\log(3+|u|))$ unit-interval zero count of $\zeta_L$,
\[
 \left|\sum_\lambda \lambda a_\lambda e^{-\lambda/2}
                    g(\lambda-j)\right|\ll1,\qquad
 b_j\ll j^{-1}+\sum_{l=j-1}^{j+1} b_l^- .
\]
Indeed the coefficients are real, and adding back the negative
part bounds the positive mass in the middle block. Take a
sequence realizing \eqref{fixedwindowtest}. The negative block
bounds in Corollary~\ref{blockdefect} give
\begin{equation}\label{windowinner}
 \sum_{J+2\le j\le RJ-2} b_j^2=o(1).
\end{equation}

\emph{A weighted smoothing estimate.}
Choose a real even nonnegative Schwartz function $F$ with
integral one, $\operatorname{supp}\widehat F\subset[-1,1]$ and
$C_F=\int_\R |v|F(v)\,dv<2.66$. Indeed
\[
 F_0(v)=\frac3{8\pi}\left(\frac{\sin(v/4)}{v/4}\right)^4,
 \qquad \int_\R F_0=1,\qquad C_{F_0}=\frac{12\log 2}{\pi}.
\]
The support and integral follow by convolution of interval
indicators and Parseval. Twice integrating by parts gives
$\int_0^\infty (\sin u)^4u^{-3}\,du
=\int_0^\infty(\cos(2u)-\cos(4u))\,du/u=\log2$,
the last identity by exponential damping. Multiply $F_0(v)$ by
$G(\delta v)$ for a nonnegative even Schwartz function $G$ with
$G(0)=1$ and Fourier support in $[-1,1]$. Replace $v$ by
$v/(1+\delta)$ in the product and normalize. Dominated convergence
gives the claim for small $\delta>0$.

Put $\kappa=2.01$, $\log T=\kappa J$, $X=RJ-4$,
$F_X(v)=XF(Xv)$ and
\[
 Q(y)=\Im\sum_{\lambda\le J+4}a_\lambda e^{-\lambda/2}
                  \widehat F(\lambda/X)e^{-iy\lambda}.
\]
Let $\mathbb E_T$ denote averaging against $w(y/T)\,dy/T$ for
a nonnegative smooth $w$ supported in $(1,2)$ of integral one.
Write $z(y)=((p^{-iy})_p,e^{i\alpha y})$ and take Haar probability
on the compact group given by the closure of this flow.
Denote its product with $w(x)\,dx$ by $\mu$. For fixed continuous
$W(x,z)\ge0$ on this product with $1\le x\le2$, depending on only
finitely many circle coordinates, put $W_T(y)=W(y/T,z(y))$.
Extend $w(y/T)W_T(y)$ by zero off $[T,2T]$. We claim
\begin{equation}\label{windowweighted}
 \limsup \mathbb E_T\big[W_T|h-Q|\big]
 \le \frac{d C_F\kappa}{2R}\int W\,d\mu .
\end{equation}

We first compute the weighted mean over zeros,
\begin{equation}\label{windowhaar}
 \frac1{T\log T}\sum_\gamma n_\gamma w(\gamma/T)W_T(\gamma)
 \longrightarrow \frac d{2\pi}\int W\,d\mu .
\end{equation}
For the constant character this follows from the Dedekind
zero count. For any fixed $\omega\ne0$ we use
\[
 \sup_{T\le u\le2T}\left|
 \sum_{T<\gamma\le u}n_\gamma e^{i\omega\gamma}\right|
 \ll_\omega T+\log^2 T .
\]
As in the rectangle argument of \cite[\S8.5]{Goel}, take
$N=e^{|\omega|}$ in the
integrand $-(\Lambda_L'/\Lambda_L)(s)N^s$ for the completed
zeta function on the rectangle with vertical sides $2$ and $-1$.
The line hypothesis gives the desired frequencies
at the residues, up to conjugation and $N^{1/2}$. The poles
at zero and one are outside the rectangle.

On the right edge at most one Euler term resonates, also for real
$N>1$, since the other $\log(N/n)$ stay a positive distance from
zero. On the reflected edge the frequencies are $\log(Nn)$, $n\ge2$.
The gamma terms contribute $O_\omega(\log T)$ by parts.
The horizontal sides contribute
$O_\omega(\log^2 T)$ by subtracting the Hadamard logarithmic
derivative at $2+iy$ at heights separated by $\gg1/\log T$
from the zeros, using the unit count and the squared-distance
tail. Moving the endpoints by at most one contributes $O_\omega(\log T)$
in the sum. Partial summation and uniform approximation by
products of smooth functions of $x$ and characters give
\eqref{windowhaar}.

For fixed $v$, in $h(y-v/X)-h(y)$ the smooth part contributes
$O(|v|/X)$. Each jump contributes over an interval of length
$|v|/X$ at $\gamma$. There replace $w(y/T)W_T(y)$ by
$w(\gamma/T)W_T(\gamma)$ with uniform error $o(1)$, hence
total normalized error $o(1)$ by the unit count.
Write $E_v=\mathbb E_T[W_T|h(y-v/X)-h(y)|]$. We obtain
\[
 E_v\le \frac{\pi|v|}{TX}\sum_\gamma n_\gamma
    w(\gamma/T) W_T(\gamma)+o(1),\qquad
 \limsup E_v\le\frac{d|v|\kappa}{2R}\int W\,d\mu
\]
by \eqref{windoworders} and \eqref{windowhaar}.
For all $v$, integration over the translation interval first
and the unit count give $E_v\ll_W(1+|v|)^2$.
Integrating against $F(v)$ proves
\eqref{windowweighted} for $F_X*h$ in place of $Q$. By
\eqref{windowconv} and \eqref{windowinner} the discarded
frequencies $J+4<\lambda\le X$ have mean square $o(1)$ by
the Gaussian block estimate of Theorem~\ref{signedphase}.
This proves the claim.

\emph{Divergent square sum.}
Suppose $\sum_\lambda |a_\lambda|^2e^{-\lambda}=\infty$.
For $Z(y,u)=2(Q(y+u)-Q(y))$ choose $u\to0$ so that its variance
over independent uniform prime circles equals $v_0=\tau^2/2$,
where $\tau=5/2$. Indeed this variance is
\[
 2\sum_{\lambda\le J+4}|a_\lambda|^2e^{-\lambda}
       |\widehat F(\lambda/X)|^2 |e^{-iu\lambda}-1|^2 .
\]
It starts at zero and its average over every fixed
$[0,\delta]$, $\delta>0$, tends to infinity by restriction to
finite subsets, since the last factor averages to
$2+O(1/(\delta\lambda))$. Take the first crossing.
Each centered prime summand is $O(p^{-1/2})$ and tends to
zero uniformly for fixed $p$. Thus the maximum summand norm
tends to zero, and by independence the fourth moment is
at most $3v_0^2+o(1)$, the extra term being bounded by the
squared maximum norm times $v_0$.

These second and fourth moments agree with $\mathbb E_T$ up
to $o(1)$. Put $N=e^{J+4}$. Each nonconstant frequency
is $\log(a/b)$ with $a,b$ distinct positive integers,
$a\le N^r$, $b\le N^{4-r}$ for some integer $0\le r\le4$.
Either $a/b$ is outside $[1/2,2]$ or both are at most $2N^2$.
Thus $|\log(a/b)|\gg N^{-2}$. The sum of absolute coefficients
is $O(N^2)$ by $\sum_{n\le N}n^{-1/2}\ll\sqrt N$. Rapid decay
of $\widehat w$ bounds the error, for $B>200$, by
\[
 O_B\big(N^2(N^2/T)^B\big)
 =O_B\big(\exp((2-0.01B)J)\big)=o(1).
\]
The constant terms agree by unique factorization.

Write $\Delta(z)=\operatorname{dist}(z,2\pi\mathbb Z)$.
Since $\Phi$ has bounded derivative,
$\Delta(2h(y+u)-2h(y))=o(1)$ off divisor ordinates.
Thus
\[
 \Delta(Z)\le 2|(h-Q)(y+u)|+2|(h-Q)(y)|+o(1).
\]
Applying \eqref{windowweighted} with $W=1$ gives
\[
 \limsup\mathbb E_T\Delta(Z)\le\frac{2d C_F\kappa}R\le\frac{2(2.66)(2.01)}{12}<\frac{15}{16}.
\]
The estimate also applies to the translate since replacing
$w(x)$ by $w(x-u/T)$ changes it uniformly by $o(1)$ on a
fixed compact subinterval of $(1,2)$, where the unweighted
mean error is bounded by the same proof with a smooth majorant.
But
\[
 \Delta(z)\ge p(z):=\frac{3z^2}{2\tau}-\frac{z^4}{2\tau^3}.
\]
By evenness take $z\ge0$. On $0<z\le\pi$, $p(z)/z$ has maximum
one at $\tau$. On $[\pi,2\pi]$,
\[
 \max_z(p(z)+z)=\frac{5(9+6\sqrt3)}{16}<2\pi
 \quad\text{at } z=\tau(1+\sqrt3)/2 .
\]
For $z\ge2\pi$ the polynomial is negative. Thus the lower mean is at least
$3v_0/(2\tau)-3v_0^2/(2\tau^3)=3\tau/8=15/16$, a contradiction.

\emph{Convergent square sum.}
Suppose instead $\sum_\lambda |a_\lambda|^2e^{-\lambda}<\infty$
and some coefficient is nonzero. The prime coordinates under
Haar measure are independent uniform circles by unique
factorization. Define the $L^2$ sum
\[
 h_\infty(z)=\sum_{p\notin S} f_p(z_p),\qquad
 f_p(z_p)=\Im\sum_{a\ge1}a_{p,a}p^{-a/2}z_p^a.
\]
The sums over finitely many primes approximate $Q$ in
$\mathbb E_T$ mean square, taking $T\to\infty$ first and then
the prime cutoff to infinity. This follows by the same frequency
estimate for the second moment of the tail, and absolute local
convergence for the retained primes. Pass to a subsequence with
$T^{i\beta}\to z_0$. The limiting phase in \eqref{windowphase}
is $\Phi_\infty(x,z)=c z_0 x^{i\beta} z_\alpha B((z_p)_{p\in S})$,
where $z_\alpha$ denotes the last coordinate. For fixed continuous
functions of $x$ and finitely many coordinates, the time means
tend to the $\mu$ integrals by averaging each character.
Thus \eqref{windowweighted}, finite-prime approximation and
$|e^{2ia}-e^{2ib}|\le2|a-b|$ give
\[
 \int W|e^{2ih_\infty}-\Phi_\infty|\,d\mu
 \le\frac{d C_F\kappa}R\int W\,d\mu .
\]
By density and positivity the absolute difference is at most
$d C_F\kappa/R<2$ almost everywhere.

However $\sum_\lambda |a_\lambda|e^{-\lambda/2}=\infty$,
since otherwise \eqref{blocknegative} would already imply
vanishing. Terms of exponent at least three are absolutely
summable. Since the coefficients are real, the range of $f_p$
is a centered interval $[-r_p,r_p]$. Its Fourier coefficients give
\[
 r_p\ge\tfrac12\max_{a=1,2}|a_{p,a}|p^{-a/2},
 \qquad \sum_{p\notin S}r_p=\infty .
\]
After removing any finite set of primes, the remaining sum
has full support on $\R$. Indeed finite partial sums have
ranges expanding to $\R$, every open subinterval of a range
has positive probability, and the independent tail has variance
tending to zero.

If $\alpha$ is a rational linear combination of log primes,
remove those finitely many primes together with $S$.
Otherwise remove just $S$. The remaining coordinates are
independent of the removed ones and $z_\alpha$ by the character
criterion. Conditional on these latter coordinates and $x$,
the absolute difference above therefore has essential supremum
two. This contradiction proves vanishing of every coefficient.
The field trace argument of Theorem~\ref{defects} finishes
the proof.
\end{proof}

\subsection*{Separated multiple zeros in the cubic icosahedral comparison}

We apply the signed phase argument of Section~\ref{goelsec} to
the two cubic icosahedral comparisons of
\cite[\S\S8.5--8.6, pp.~28--29]{Goel}. Goel's (8.4) gives a
lower bound of order $T$ for a sum of $\lfloor\ord/2\rfloor$
over zeros. We obtain $T\log T$ with a weight off the line.
On the line we also separate the ordinates.

Let $K/E$ be Galois with group $A_5$ and $M/E$ cyclic cubic
with character $\epsilon$. Assume the two binary matches over
$M$ of \cite[\S8.6]{Goel}. Normalize the finite lifts $r_1,r_2$
to have common scalars as there, and choose descents $\Pi_1,\Pi_2$
over $E$ with central character $\delta=\det r_1=\det r_2$.
Choose $(W,C)$ from the table.
\[
\begin{array}{c|c|c}
 W&C&\text{additional hypothesis}\\ \hline
 \text{ordinary five}&\mathrm{Sym}^4\Pi_1\otimes\delta^{-2}
       &\mathrm{RZ}(KM)\\
 r_1\otimes\operatorname{Ad}r_2&
 \Pi_1\boxtimes\operatorname{Ad}\Pi_2&\text{none}
\end{array}
\]
We use the following inputs from that section. The representation
$W$ is induced from a line over a quintic or sextic extension of
$E$, respectively, and $C$ is unitary cuspidal. Their good lists
agree after restriction to $M$. At every good power,
\begin{equation}\label{massinput}
 \mathrm{tr}\, C_v^a-\mathrm{tr}\, W_v^a
   =2(\mathrm{tr}\, A_v^a-\mathrm{tr}\, V_v^a),
\end{equation}
where $(V,A)$ is the first ordinary three and the adjoint
candidate in the first case, and $(r_1,\Pi_1)$ in the second.
A binary mismatch gives a nonzero left side for $a=1$,
and agreement gives zero at every power. These are precisely
the local inputs of (8.3) there.

For a quadratic or trivial character $\chi$ of $E$ put
$\theta_j=\chi\epsilon^j$ and
\[
 F_j=\Lambda_E(s,W\otimes\theta_j),\qquad
 U_j=\Lambda_E(s,C\otimes\theta_j)/F_j,\qquad 0\le j<3.
\]
Each $F_j$ is the completion of a nontrivial finite-order
Hecke function, since the induction is irreducible of degree
greater than one.

\begin{theorem}\label{multiplemass}
Suppose that at infinitely many places at least one binary
descent fails to match. In either applicable case there is a fixed
$\chi$ with the following property. Fix $0<c<1/8$ and $A>0$.
Uniformly for $I=[Y,Y+H]$, $0\le Y\le H^A$, as $H\to\infty$,
\begin{equation}\label{massweighted}
 \sum_{j=0}^2
 \sum_{\substack{\rho=\sigma+i\gamma,\ \gamma\in I\\1/2\le\sigma<1}}
 H^{c(\sigma-1/2)}
 \left\lfloor\frac{\ord_\rho F_j}{2}\right\rfloor
 \gg H\log H .
\end{equation}
The sum is over distinct zeros of each $F_j$. If all nontrivial
zeros of these three Hecke functions lie on the line, there are
$\gg H\log H$ distinct ordinates in $I$ at mutual distances
at least $1/\log H$ such that
\[
 \ord_{1/2+i\gamma} U_0\ne0,\qquad
 \max_{0\le j<3}\ord_{1/2+i\gamma}F_j\ge2 .
\]
The total multiplicity of the three $F_j$ at each selected
ordinate can be bounded by a constant independent of $Y,H$.
\end{theorem}

\begin{proof}
\emph{Selecting a twist.}
Omit all places over a finite set $S$ of rational primes
containing the bad ones. Write $D_j$ for the quotient of the
two finite functions in $U_j$ with these omissions. Choose
$p\notin S$ with a mismatch and take the least residue degree
$f$ of a mismatching place above $p$. At frequency $f\log p$
in $\log D_0$, terms of smaller residue degree vanish at every
power by minimality of $f$. The coefficient is therefore
\[
 \sum_{\substack{v\mid p\\ f_v=f}}
  (\mathrm{tr}\, C_v-\mathrm{tr}\, W_v)\chi(v).
\]
Set $d_v=\mathrm{tr}\,C_v-\mathrm{tr}\,W_v$. For independent
uniform signs $\xi_v$ we have
\[
 \mathbb E\left|\sum_{\substack{v\mid p\\ f_v=f}}d_v\xi_v\right|^2
 =\sum_{\substack{v\mid p\\ f_v=f}}|d_v|^2>0 .
\]
Choose signs making the sum nonzero. Weak approximation for
square classes realizes them by split or unramified quadratic local
algebras above $p$. Enlarge $S$ for the conductor of $\chi$,
retaining $p\notin S$. Fix this choice. On $\Re s>1$,
\[
 \log D_0(s)=\sum_{q\notin S,\ k\ge1}a_{q,k}q^{-ks},
 \qquad a_{q,k}\in\mathbb C,\qquad |a_{q,k}|\ll1 .
\]
Indeed the eigenvalues are unitary by the match over $M$,
and grouping the terms over $q$ contributes at most the fixed field
degree times a bound for the local traces.

By \eqref{massinput} each $D_j$ is the square of the meromorphic
incomplete quotient for $A,V$ twisted by $\theta_j$.
The product of the three $D_j$ is one by restriction to $M$.
The omitted standard factors and gamma factors are regular and
nonzero on $\Re s\ge1/2$ by the local bounds used in
\cite[\S8.6]{Goel}. Thus at $\Re\rho\ge1/2$ the orders
$n_j=\ord_\rho U_j=\ord_\rho D_j$ satisfy
\begin{equation}\label{masspoint}
 n_j\in2\mathbb Z,\qquad
 \sum_j n_j=0,\qquad
 |n_0|\le\sum_j\max(0,-n_j)
 \le 2\sum_j\left\lfloor\frac{\ord_\rho F_j}{2}\right\rfloor .
\end{equation}
The last step uses entireness of the completed numerators.

\emph{A smoothed argument.}
Write $D=D_0$, $m_\rho=\ord_\rho U_0$,
$b_\rho=\Re\rho-1/2$ and $\gamma=\Im\rho$.
In sums weighted by $m_\rho$ use the strip divisor of $U_0$.
Each completed factor is entire of order one with zeros in the
open strip and $O(\log(3+|t|))$ zeros with $|\gamma-t|\le1$,
counted with multiplicity. Indeed take the real part of the
Hadamard logarithmic derivative at $2+it$. Up to a constant
the zero sum has positive terms
$(2-\Re\rho)/|2+it-\rho|^2$, while the Euler product and
Stirling give $O(\log(3+|t|))$, as in \cite[\S8.5]{Goel}.

Define $h(t)=\Im\log D(1/2+it)$ by horizontal continuation from
$2+it$ off divisor ordinates. Reflection of the completed
quotient gives $e^{2ih(t)}=\Phi(t)$, a product of conductor,
gamma and omitted local phases. Its smooth continuation has
bounded derivative, since the equal degrees cancel the
$\log|t|$ terms of the gamma phase derivative by Stirling.
The local phases are smooth on their circles. Moreover
\begin{equation}\label{massphase}
 \Phi(t)=c_0 e^{i\alpha t}t^{i\beta}
 B((q^{-it})_{q\in S})+o(1)\quad(t\to+\infty)
\end{equation}
for $|c_0|=1$, real $\alpha,\beta$ and continuous unimodular
$B$, again by Stirling. Between divisor ordinates the derivative
of $h$ is therefore bounded. Each factor $s-\rho$ contributes
a jump of $\pi$ for $b_\rho=0$ and $2\pi$ for $b_\rho>0$ to
the argument continued horizontally. With one-sided endpoint
values, on any interval $J$ this gives
\begin{equation}\label{massvariation}
 \operatorname{Var}_J h
 \ll |J|+\sum_{\gamma\in J,\ b_\rho\ge0}|m_\rho|.
\end{equation}

Take a real even Schwartz function $P$ of integral one with
$\widehat P(u)=\int_\R P(v)e^{-iuv}\,dv$ supported on $[-1,1]$.
Put $P_X(t)=XP(Xt)$ and
\[
 L_X(t)=\Im\sum_{k\log q\le X}
 a_{q,k} q^{-k/2-ikt}\widehat P(k\log q/X)
\]
with $q\notin S$ understood. For $X\ge1$ and any integer $N>2$,
\begin{equation}\label{massshift}
 |L_X(t)-(P_X*h)(t)|
 \ll_N\sum_{b_\rho>0}
 |m_\rho|e^{Xb_\rho}(1+X|t-\gamma|)^{-N}.
\end{equation}
Indeed integrate
$\log D(s)P_X(t+i(s-1/2))\,ds/i$ upwards on $\Re s=2$.
Fourier inversion gives the sum before taking imaginary parts
since translation of the kernel by $3i/2$ contributes
$e^{3k\log q/2}$. Move to the boundary with horizontal cuts
from the divisors to the line, using the branch from the right.
With the factor $ds/i$ the jump $2\pi i\,m_\rho$ contributes, up to sign,
\[
 2\pi\,m_\rho\int_0^{b_\rho}P_X(t-\gamma+iu)\,du .
\]
For overlapping cuts the jumps add. Fourier inversion and
integration by parts against the full complex argument give
$|P_X(v+iu)|\ll_N Xe^{Xu}(1+X|v|)^{-N}$ for $u\ge0$.
Integration proves \eqref{massshift}.

To justify this shift, for $1/2\le\Re s\le2$ at height $y$
subtract each completed logarithmic derivative at $2+iy$
from its Hadamard expansion at $s$. Terms with $|\gamma-y|>1$
give $O(\log(3+|y|))$ by the squared-distance tail and the
unit count. Restoring the gamma and local terms gives
\[
 \frac{D'}D(s)=\sum_{|\gamma-y|\le1}\frac{m_\rho}{s-\rho}
              +O(\log(3+|y|)).
\]
Integrate horizontally from the bounded Euler logarithm at $2+iy$.

Each nearby logarithm has bounded
argument change and an integrable logarithmic singularity in
$y$, uniformly as the real part approaches $1/2$. Hence the
boundary integrals converge locally in $L^1$ with at most
polynomial growth of the unit-interval norms. Small circles
around the cut endpoints contribute zero in the limit. At
heights tending to either infinity chosen at distance
$\gg1/\log(3+|y|)$ from all divisor ordinates, the horizontal
integrals vanish by rapid decay of the test for fixed $X,t$.
The unit count also gives absolute convergence in
\eqref{massshift}.

\emph{The lower bound.}
Set $X=c\log H$. Suppose along some sequence that
\begin{equation}\label{masssmall}
 \sum_{\gamma\in I,\ b_\rho\ge0}
 e^{Xb_\rho}|m_\rho|=o(HX).
\end{equation}
Use the middle third $J$ of $I$, and write $\langle\cdot\rangle_J$
for the normalized integral. In \eqref{massshift} each kernel
for $\gamma\in I$ has integral $O(1/X)$ before weighting.
The remaining terms give $o(1)$ uniformly on $J$ by the unit
count, $e^{X/2}=H^{c/2}$ and arbitrary $N$. For $|v|\le H/4$,
\[
 \int_J |h(t-v)-h(t)|\,dt
 \le |v|\operatorname{Var}_I h .
\]
Integrating against $|P_X(v)|$ and using \eqref{massvariation}
bounds this contribution by
\[
 O\left(\frac1X\left(H+
 \sum_{\gamma\in I,\ b_\rho\ge0}|m_\rho|\right)\right)=o(H)
\]
by \eqref{masssmall}. For larger translations the pointwise
difference is $O((1+|v|)\log(3+Y+H+|v|))$ by the same variation and unit
bounds, so the tail is negligible. Consequently
\begin{equation}\label{massapprox}
 \big\langle |e^{2iL_X(t)}-\Phi(t)|\big\rangle_J=o(1).
\end{equation}

For the next two arguments compare time means with independent
uniform circle variables $z_q$ replacing $q^{-it}$. In a moment
of degree $d=2,4$ in the smoothed polynomials, also allowing
translations and subsums, each nonconstant frequency is the
logarithm of a ratio of distinct integers at most $e^{dX}$,
hence has magnitude $\gg e^{-dX}$. The sum of absolute
coefficients is $O(e^{dX})$ and the constant terms coincide
by unique factorization. Uniformly in the translations, the
error in each moment is
\[
 O(e^{2dX}/H)=O(H^{2dc-1})=o(1)
 \qquad(d=2,4,\quad 0<c<1/8).
\]
The same estimate holds after trimming one unit at both ends of $J$.

First suppose $\sum_{q,k}|a_{q,k}|^2 q^{-k}<\infty$.
Keeping only $q\le Q$ gives a mean square error at most a
constant times the corresponding square tail plus $o(1)$.
For fixed $Q$ remove the cutoff in the retained series by
absolute convergence at each prime. As in
Theorem~\ref{signedphase}, the circle function
\[
 z\longmapsto\exp\left(2i\Im\sum_{k\ge1}a_{q,k}q^{-k/2}z^k\right)
\]
at a good prime with a nonzero coefficient has all Fourier
coefficients bounded in modulus by some $r<1$. This holds also
for complex coefficients. A monomial representing this phase has winding zero,
and constant imaginary part forces the analytic logarithm to
be constant. For fixed $Q$ containing this prime, approximate
the retained phases and $\overline B$ by Fej\'er polynomials.
Against the conjugate of \eqref{massphase} at most one frequency
tuple is resonant, with coefficient of modulus at most $r$.
All others average to zero by integration by parts since
$t\ge H/3$ on $J$. Taking the uniform approximation limit
and then $Q\to\infty$ contradicts \eqref{massapprox}.

Now let the square sum diverge. For $Z(t,u)=2(L_X(t+u)-L_X(t))$
the variance on the independent circles is
\[
 V_X(u)=2\sum_{q,k}|a_{q,k}|^2 q^{-k}
 |\widehat P(k\log q/X)|^2|e^{-iuk\log q}-1|^2 .
\]
For any fixed $\delta_0>0$ its average on $[0,\delta_0]$
tends to infinity. Indeed the last factor averages to
$2+O((\delta_0 k\log q)^{-1})$ and the cutoff tends to one
on every fixed finite set. By continuity and $V_X(0)=0$
the first positive solution of $V_X(u)=1$ exists for large
$X$ and tends to zero. Each centered prime summand $Z_q$
is bounded by $O(q^{-1/2})$ and tends uniformly to zero for
fixed $q$. Thus $\max_q\|Z_q\|_\infty=o(1)$. Independence gives
\[
 \mathbb E Z^2=1,\qquad
 \mathbb E Z^4\le3(\mathbb E Z^2)^2+
        \max_q\|Z_q\|_\infty^2\,\mathbb E Z^2\le3+o(1).
\]
On the trimmed interval the time means obey the same bounds
up to $o(1)$. Hence $1-\cos Z\ge Z^2/2-Z^4/24$ has mean
at least $3/8-o(1)$. But \eqref{massapprox} at $t,t+u$ and
the bounded derivative of $\Phi$ give mean $o(1)$, again
a contradiction. This excludes \eqref{masssmall}.
Inequality \eqref{masspoint} proves \eqref{massweighted}.

\emph{Separation on the line.}
Assume now the three line hypotheses. Set
$n_j(\gamma)=\ord_{1/2+i\gamma}F_j$. Partition $I$ into cells
$B$ of length $1/\log H$, the last possibly shorter, assigning
endpoints just once. We claim
\begin{equation}\label{masscells}
 \sum_B N_B^2\ll H\log H,\qquad
 N_B=\sum_{\gamma\in B}\sum_j n_j(\gamma).
\end{equation}
Choose a nonnegative even Schwartz function $g\ge1$ on
$[-1,1]$ with Fourier support in $[-1,1]$, obtained as in
Theorem~\ref{signedphase}, and set $x=(\log H)/10$. For each
$j$, with coefficients $c_j(q,a)\log q$ of the negative
logarithmic derivative of its finite Hecke function,
\begin{align*}
 Z_j(t)&=\sum_\gamma n_j(\gamma)g(x(t-\gamma))\\
 &=O\left(\frac{\log(3+|t|)}x\right)
 -\frac1{\pi x}\Re\sum_{q^a\le e^x}
 c_j(q,a)(\log q)q^{-a/2-iat}\widehat g(a\log q/x).
\end{align*}
Here all primes are included and $|c_j(q,a)|$ is bounded by
the absolute degree by grouping the Hecke local factors.
Indeed integrate the completed $F_j'/F_j$ times
$g(x(t+i(s-1/2)))$ around the strip between $2$ and $-1$,
dividing by $2\pi i$. The same Hadamard subtraction as above
allows the horizontal edges to tend to infinity. Reflection
makes the left edge the conjugate of the right contribution.
The line hypothesis gives the displayed real arguments at the
residues. On the right edge Fourier inversion evaluates the
Euler series, and moving the conductor and gamma terms alone
to the line gives the stated bound by Stirling and rapid decay.

On $[Y-1,Y+H+1]$ the error term is $O_A(1)$. The polynomial
has bounded mean square there, since
\[
 \frac1{x^2}\sum_{q^a\le e^x}\frac{(\log q)^2}{q^a}\ll1
\]
by Chebyshev, and the distinct frequencies are separated by
at least $e^{-x}$. For the Gaussian majorant of
Theorem~\ref{signedphase} the kernel sum at any one frequency is
$\ll 1+\sum_{n\ge1}\exp(-n^2H^2e^{-2x}/4)\ll1$.
On each cell $\sum_j Z_j(t)\ge N_B$ by positivity, even after
extending the last cell to full length. Thus
\[
 \frac1{\log H}\sum_B N_B^2
 \le\int_{Y-1}^{Y+H+1}\left(\sum_j Z_j(t)\right)^2dt\ll H,
\]
which proves \eqref{masscells}.

The line hypotheses and \eqref{masspoint} exclude divisors to
the right of the line, so the failure of \eqref{masssmall} gives
$\sum_{\gamma\in I}|m_{1/2+i\gamma}|\gg H\log H$.
By \eqref{masspoint} and \eqref{masscells},
\[
 \sum_{B:\,N_B>L}\sum_{\gamma\in B}|m_{1/2+i\gamma}|
 \le\sum_{B:\,N_B>L}N_B
 \le L^{-1}\sum_B N_B^2\ll H\log H/L .
\]
Fixing $L$ sufficiently large leaves $\gg H\log H$ cells with
$N_B\le L$ carrying a nonzero order.
Keep one parity of the cell indices and choose one such
ordinate in each retained cell. The distance bound follows,
and \eqref{masspoint} forces a repeated zero there.
\end{proof}

In particular, under the three line hypotheses for every
eligible $\chi$, it suffices that for each $\chi$ the union of
the distinct repeated ordinates of the three $F_j$ has size
$o(T\log T)$ on one sequence $[T,2T]$, possibly depending on
$\chi$. This implies simultaneous weak matching by the theorem.
The required upper estimate has not been proved here.

\paragraph{Which ternary input is needed.}
For the first case of Theorem~\ref{smallcases}, Wang's quartic
base change \cite[Proposition~3.7 and Corollary~3.8]{Wang}
suffices under real nonvanishing. Indeed the projective
field $P\subseteq K$ has group
$V\rtimes\mathrm{SL}_2(\mathbb F_3)$, $V=C_3^2$, and
$\mathrm{RZ}(K)$ implies $\mathrm{RZ}(P)$ by Aramata--Brauer
\cite[p.~325]{Brauer73}. Put
\[
 R=P^{V\rtimes\{\pm I\}},\qquad
 \operatorname{Gal}(R/k)=A_4 .
\]
Over the cyclic cubic subfield of $R$ the complement is
quaternionic. Apply Corollary~\ref{tower} along a composition
series as in the proof of Theorem~\ref{maincentral}, using
$\mathrm{RZ}(P)$ as in Theorem~\ref{degreefive}. This gives a
cuspidal weak match. Its base change to $R$ remains cuspidal by irreducibility
on the inverse image of $V$ and the pole test in
Section~\ref{tens}. This excludes the isotypic exception.
The quartic comparison now gives the match over $k$ by
\cite[\S6.1, p.~16, paragraph following Lemma~6.1]{Goel}.

\paragraph{Icosahedral fields and cyclic obstructions.}
Theorem B on p.~4 of \cite{Goel} starts with two matched
two-dimensional lifts of the icosahedral projective representations
for its holomorphy assertions. The totally odd sufficient condition
fails for the totally real splitting field computed here, where
complex conjugation is trivial. The hypotheses of that theorem
have therefore not been verified for our example. Density-one
agreement in its third part alone is insufficient for the conclusion
of entireness. Theorem 11.1 on pp.~38--39 includes the affine
group $C_2^6\rtimes C_9$ appearing projectively in
Section~\ref{twocyclic}, but tests base change of a cusp of rank
two or three. Our question there concerns the degree-eight
Artin representation. The respective multiple-zero conditions
concern different functions.

\paragraph{Sections retaining the cyclic action.}
For odd $p$ let $H_p$ denote the nonabelian group of order $p^3$
and exponent $p$. Write $S(p,m)$ for a group
$H_p\rtimes C_m$ with trivial action on the center and faithful
irreducible action on the plane modulo the center.
We use $(p,m)=(3,4),(5,3),(7,4),(7,8)$.

Suppose a finite linear image contains projectively a subgroup
$A\rtimes C_m$ with this plane action and with perfect scalar
commutator pairing on $A$. Write $N$ for the preimage of $A$
and $Z$ for the scalar kernel. As $[N,N]$ has exponent $p$,
the identity $(xy)^p=x^py^p[y,x]^{\binom p2}=x^py^p$ makes
\[
 A\longrightarrow Z/Z^p,\qquad xZ\longmapsto x^pZ^p
\]
linear and $C_m$-invariant, hence zero. Each coset therefore
has a representative of order dividing $p$. The power identity
gives a characteristic subgroup $N[p]=\{x\in N:x^p=1\}$ with
\[
 1\longrightarrow Z[p]\longrightarrow N[p]\longrightarrow A
 \longrightarrow 1,\qquad |Z[p]|=p
\]
by cyclicity of $Z$ and nontriviality of the pairing.
Thus $N[p]\simeq H_p$. Each indicated $m$ is a power of
a prime $q\ne p$. A Sylow $q$-subgroup of the preimage of
$C_m$ surjects onto $C_m$. Lift a generator to $g$ in it.
Then $g^m$ is scalar and $\langle g\rangle\cap H_p=1$, so
\[
 H_p\langle g\rangle/\langle g^m\rangle\simeq S(p,m).
\]
This section maps onto the original projective subgroup,
with $H_p$ mapping onto $A$. This retains the complement in
the argument of \cite[Section 6.2]{Goel}.

\begin{corollary}[Relative order with a local hypothesis]
\label{goellocal}
Keep the group and quotient hypotheses of
Theorem~\ref{sixlocaltheorem}, omitting real nonvanishing.
For every $J\le G$ and surjection $f:J\to S(3,4)$ suppose
some finite decomposition group $G_w$ satisfies
\[
 f(J\cap G_w)\supseteq H_3 .
\]
Use \cite[Lemma 6.1]{Goel} only for the cyclic order-four
complement, dispensable if no such section exists.
All Artin functions are holomorphic at $s_0$ in the following cases.
\begin{enumerate}
\item $s_0$ is real in the strip and $b(K,U)\le7$.
\item $s_0$ is arbitrary in the strip and $b(K,U)\le4$.
\item $s_0$ is arbitrary in the strip and $b(K,U)\le6$ with
no $S(5,3)$ section, or $b(K,U)\le7$ with neither an
$S(5,3)$ nor an $S(7,4)$ section.
\end{enumerate}
In particular $375\nmid |G|$ and $1372\nmid |G|$ respectively
ensure the last two section exclusions.
\end{corollary}
\begin{proof}
The test passes to subgroups by intersection and to quotients
by composing on inverse images. Goel's hypothesis in Theorem C
implies it. Indeed lift two generators of $H_3$ inside a Sylow
three-subgroup of its preimage. The subgroup they generate
lies in some $G_w$ by that hypothesis.

Apply minimality and \eqref{ht}. Whenever the linear ternary
factor has projective image $A\rtimes C_4$, use the preceding
construction on its finite image and take inverse images in
the group under consideration. The test gives a finite
decomposition group whose projective image contains $A$.
This is precisely the input to \cite[Lemma 6.1]{Goel}, giving
a cuspidal match. Indeed an imprimitive ternary representation
would induce a permutation action $\pi$ on three lines with
$|\pi(A)|\mid\gcd(9,6)=3$. Its kernel on $A$ is nontrivial and
$C_4$-invariant, hence all of $A$. The lifts of $A$ would then be
diagonal, contradicting the perfect commutator pairing.

At real points this settles the remaining case in
Corollary~\ref{realorder}. At arbitrary points $h=1$ forces
cyclic $D$ and degree $t$. Use Langlands--Tunnell for two,
the preceding argument for three, and the unconditional
similitude argument for four. At $t=6$ the two projective
factors of Theorem~\ref{sixlocaltheorem} lift on the finite
group itself. Their scalar cocycle classes satisfy
\[
 \alpha_2+\alpha_3=0,\qquad i\alpha_i=0\quad(i=2,3)
\]
by the tensor product and determinants. Thus both vanish.
Absorb a scalar twist into one lift. Apply the ternary argument,
Langlands--Tunnell and Rankin--Selberg as before.
For $t=5,7$ an irreducible cyclic subgroup of
$\mathrm{SL}_2(\mathbb F_t)$ has order dividing $t+1$ and
greater than two, hence contains an irreducible subgroup of
order three or four respectively. The section construction
excludes these cases whenever needed.

For $h\ge2$ we have $t\le3$. At $t=2$ the multiplicity is
one. At $t=3$ we have $h=2$. The cyclic case was treated
above and $\mathrm{SL}_2(\mathbb F_3)$ was excluded in
Theorem~\ref{sixlocaltheorem} independently of zeros.
For $D=Q_8$ use the same extension $X$ and write
\[
 \Theta_\lambda=X\otimes Y,\qquad
 Y=\sum_{\eta\ {\rm linear}}a_\eta\eta+cV,\qquad Y(1)=2
\]
with $V$ the unique plane. For $z=-I$ the dimensions of the
$(-1)$- and $1$-parts of $Y$ are $2c$ and $2-2c$.
Both are nonnegative by restriction to $\langle z\rangle$,
so $c\in\{0,1\}$. If $c=1$, the $z$-fixed part
has degree zero on each proper subgroup $\langle z,d\rangle$,
so vanishes identically by genuineness there. If $c=0$,
use the complement preimage $B$ as before. Up to a linear
twist $X|_B$ is $\eta_0+V$ since $z$ acts nonscalarly.
The linear part of the genuine $(\eta_0+V)\otimes Y$
is $\eta_0Y$. In both cases $Y$ is genuine, a contradiction.
\end{proof}

\subsection*{Relative orders through eleven}

For relative order at most eleven, the reduction in
Theorem~\ref{sixlocaltheorem} leaves a short list of possible groups. We
record the divisibility constraints and the upper bound for the order of
a pole in each case.

\begin{theorem}\label{relativeeleven}
Keep the hypotheses of Theorem~\ref{sixlocaltheorem}, including
real nonvanishing, and write $b=b(K,U)\le11$. If some Artin
function has a pole at $s_0$, a minimal counterexample obtained
by subgroup and quotient reductions occurs in the table.
The fourth column is a lower bound for $b$, the fifth divides
the original group order, and the last bounds the order $r$
of the pole in the minimal case.
\[
\begin{array}{c|c|c|r|r|r}
 t&D&h&th&\operatorname{rad}(t)t^2|D|&r\le\\\hline
 7&C_8&1&7&2744&1\\
 4&D_{10}&2&8&320&1\\
 9&C_5&1&9&1215&7\\
 9&C_{10}&1&9&2430&1\\
 11&C_{12}&1&11&15972&1
\end{array}
\]
In particular all Artin functions are holomorphic at $s_0$
if none of the divisors in cases with $th\le b$ divides $|G|$.
No degree-three input of Wang is needed.
\end{theorem}

\begin{proof}
Apply Lemma~\ref{passdifference} as in
Theorem~\ref{sixlocaltheorem}. In the reduced group we have
$1\le h$, $th\le b$, and $h=1$ forces cyclic $D$.
The order assertion follows from $|G_{\rm red}|=|Z|t^2|D|$
and $\operatorname{rad}(t)\mid |Z|$ by the commutator pairing.

\paragraph{Cyclic action with $h=1$.}
On a simple symplectic summand of dimension $2a$ over
$\mathbb F_p$ let the cyclic image have order $m$. Then
\[
 m>2,\qquad \operatorname{ord}_m(p)=2a,\qquad m\mid p^a+1 .
\]
Indeed the inverse of a generating eigenvalue is a Frobenius
conjugate, necessarily by the involution on its orbit.
Two isomorphic summands are impossible. In the field model
$E=\mathbb F_{p^{2a}}$, trace duality and the commutant $E$
give every invariant alternating form as
$\mathrm{Tr}_{E/\mathbb F_p}(cxy^{p^a})$ with $c^{p^a}=-c$.
For two such coefficients $c_1,c_2$ choose $u\in E^\times$ with
\[
 u^{1+p^a}=-c_1/c_2\in\mathbb F_{p^a}^{\times}
\]
by surjectivity of the norm. Multiplication by $u$ is an
equivariant anti-isometry. Its graph is an invariant isotropic
subspace, contradicting primitivity.

For $t\le6$ use the $h=1$ argument of
Theorem~\ref{sixlocaltheorem}. For $t=7,11$ the possible image
orders are respectively $4,8$ and $3,4,6,12$. Orders $3,4,6$
are covered by the prime-degree argument following
Theorem~\ref{degreefive}. At $t=8$ the simple six-space has
image $C_9$, covered by Theorem~\ref{nineentire}. The other
possibility is a plane and a four-space with images $C_3,C_5$,
covered by the tensor argument of Section~\ref{small}.
At $t=9$ two ternary planes would give equivalent modules,
since both images have order four and the two primitive fourth
roots are conjugate over $\mathbb F_3$. The simple four-space
has image $C_5$ or $C_{10}$. At $t=10$ separate the binary
and quintic planes by Theorem~\ref{lowquotient}. The two lifts
have cuspidal weak matches by Langlands--Tunnell and the proof
of Theorem~\ref{degreefive}, since their projective fields lie
in $K$. Apply the Rankin--Selberg argument of
Theorem~\ref{lowquotient}.

In each surviving cyclic case put $m=|D|$ and $q=(t+1)/m$.
Every nonidentity element acts freely off zero, so the proof of
Proposition~\ref{blockidentity} gives
\[
 x_i=\ord X_i\le qh,\qquad
 r=-x_i=\sum_{j\ne i} x_j-h\le((m-1)q-1)h=(t-q)h
\]
for the index $i$ giving a pole. This gives the stated bound for $m=5$.
For even $m$, restriction of $\Theta_\lambda$ to the preimage
of the index-two subgroup gives $x_i+x_{i+m/2}\ge0$,
since the extensions coincide there exactly in these pairs.
Thus $q=h=1$ implies $r\le1$.

\paragraph{Higher multiplicity.}
Now $h\ge2$ gives $t\le5$. Degree two is covered as before.
At $t=5$ the unipotent argument of Lemma~\ref{primegroup}
gives $5\nmid |D|$, hence $|D|\mid24$.
The first lift has a cuspidal weak match by the proof of
Theorem~\ref{degreefive}. The multiplicity argument of
Section~\ref{small} applies, since a nontrivial second factor
has projective order $(t')^2|D'|\mid24$ with $|D'|\ge3$,
hence $t'=2$ and $D'\le S_3$.

\paragraph{The ternary plane.}
Here $h\le3$. Theorem~\ref{nilpotent} covers $C_4,Q_8$.
For $D=\mathrm{SL}_2(\mathbb F_3)$ retain the notation
$X,Y,z,V,W,\eta,P$ of Theorem~\ref{sixlocaltheorem}.
Twist $V$ to have trivial determinant, possible since the
linear characters have order dividing three. Remove the linear
twist from $P$ so $P=1+V\eta^j$ and $P\otimes Y$ is genuine.
The restriction to $Q_8$ and the determinant give
$V\otimes V=1+W$.

In fact $j\ne0$ modulo three. An element $u$ of order three
fixes three vectors of $A$. On the corresponding three matrix
lines in $\operatorname{End}(P)$ conjugation by $P(u)$
acts trivially. Indeed the two nonidentity lines are exchanged
by $P(z)$ commuting with $P(u)$, so their eigenvalues agree.
Their product is one since the two line generators multiply to
a scalar, and both eigenvalues have cube one.
All other lines are permuted without fixed points.
Since $u$ acts nontrivially on $Q_8$ and $V$ is faithful there,
$V(u)\ne I$. Its determinant is one and its order is three,
so $\mathrm{tr}\,V(u)=-1$. Thus
\[
 3=|\mathrm{tr}\,P(u)|^2=|1-\eta^j(u)|^2,
 \qquad j\not\equiv0\pmod3 .
\]

Write $Y=\sum_i a_i\eta^i+\sum_i b_i V\eta^i+cW$ and put
$a=\sum_i a_i$, $b'=\sum_i b_i$. Restriction to $Q_8$ gives
\[
 a,b',c\ge0,\qquad a+2b'+3c=h\le3 .
\]
If $b'=0$ the plane part vanishes by restriction to
$\langle z,d\rangle$ for each $d\in D$ as before.
If $c>0$ then $a=b'=0$, and the linear multiplicities in
$P\otimes Y$ give $a_i\ge0$. Otherwise $c=0$ and restriction
to $\langle z,u\rangle$ gives $a_i\ge0$.
Any $b_i<0$ forces $b'\ge1$, hence $a\le1$.
But the coefficients of $\eta^{i+j}$ and $V\eta^i$ in
$P\otimes Y$ give
\[
 a_{i+j}+b_i\ge0,\qquad a_{i-j}+b_i\ge0 .
\]
The indices are distinct modulo three, so
$a\ge a_{i+j}+a_{i-j}\ge-2b_i\ge2$, contradicting $a\le1$.
Thus $Y$ is genuine, a contradiction.

\paragraph{The binary four-space.}
Here $h=2$. Use the invariant quadratic refinement of
Section~\ref{small}. In minus type the possibilities are
$C_5,D_{10},C_5\rtimes C_4$, all with representation
multiplicity $e=1$. Martin covers $C_5$. For the others,
the proof of Proposition~\ref{noncyclebound} gives
\[
 h=\ord S+d\ord T\ge d r,\qquad d=2,4
\]
respectively, leaving only the indicated dihedral case.

In plus type the first lift has a cuspidal weak match by
\cite{GO}. The orthogonal group has order $72$ by counting
ordered hyperbolic bases. There are nine choices of a nonzero
singular vector, four singular mates pairing to one
(translation by the first vector interchanges the two values
of the form), and two choices of the complementary hyperbolic
pair. For $e>1$ apply the multiplicity argument of
Section~\ref{small} to the second factor. We obtain
$(t')^2|D'|\mid72$ and $|D'|\ge3$, so $t'=2$ or $3$.
For $t'=2$ one has $D'\le S_3$, giving $e=2$.
Use Langlands--Tunnell and Theorem~\ref{lowquotient}.

For $t'=3$ the projective image of the multiplicity factor
has a normal ternary plane with quotient $C_4$ or $Q_8$,
since $|D'|\le8$. A Sylow three-subgroup of $D$ maps
isomorphically onto the plane since $|D|\mid72$. Lift two
generators to $g_1,g_2$ in the reduced group. On the multiplicity
space the implementing matrices have commutator $\xi I$ for
a primitive cube root $\xi$ by the perfect pairing.
Fix the same implementing matrices $A_i$ on the $\sigma$-space
for every constituent above $\lambda$. Writing the matrices of
$g_i$ as $A_i\otimes B_i$, we have
\[
 [A_1,A_2]\otimes[B_1,B_2]=\sigma([g_1,g_2])\otimes I
\]
since $[g_1,g_2]\in N$. The fixed $A_i$ therefore force
$[B_1,B_2]=\xi I$ for every constituent. For each multiplicity
dimension $e'$ this gives
\[
 1=\det[B_1,B_2]=\xi^{e'},\qquad 3\mid e'.
\]
Hence $3\mid h$ by additivity of multiplicities, contradicting $h=2$.
\end{proof}

\subsection*{A divisibility criterion through relative order thirty-nine}

We continue the enumeration in Theorem~\ref{relativeeleven}.
For each possible $t$ we give divisors forced by the symplectic
action or reduce to the cuspidal matches of Section~\ref{small}.

\begin{theorem}\label{relativethirtynine}
Assume the group, quotient and real nonvanishing hypotheses of
Theorem~\ref{sixlocaltheorem}. Put $b=b(K,U)\le39$.
For each entry $(j,\mathcal D_j)$ below with $j\le b$ suppose
that no member of $\mathcal D_j$ divides $|G|$.
\[
\begin{array}{c|l@{\qquad}c|l}
 j&\mathcal D_j&j&\mathcal D_j\\\hline
 7&2744&23&97336,\ 146004\\
 8&320&25&40625\\
 9&1215&26&26364\\
 11&15972&27&15309\\
 12&648&29&121945\\
 13&15379&31&238328\\
 16&1792,\ 4608,\ 8704&32&22528\\
 17&44217&34&39304\\
 19&34295&37&962407\\
 22&26620&38&61731
\end{array}
\]
Then $L(s,\chi,K/k)$ is holomorphic at $s_0$ for every
$\chi\in\operatorname{Irr}G$. This criterion uses neither
the quartic base change in \cite{Wang} nor a local hypothesis
on decomposition groups.
\end{theorem}

\begin{proof}
Assume a pole and minimize as in Theorem~\ref{sixlocaltheorem}.
The tests persist since the reduced order divides the original
one and Lemma~\ref{passdifference} can only decrease the relative
order. Below $b$ denotes the original bound.
For the reduced group $G_0$ we have
\[
 2\le t,\qquad 1\le h,\qquad th\le b,\qquad
 R(t)|D|\mid |G_0|,\qquad R(t)=t^2\operatorname{rad}(t).
\]
For the offending irreducible character $\chi$, define the
multiplicity $e$ by restriction to $N$. Thus
\[
 \Theta_\lambda|_N=h\sigma,\qquad \chi|_N=e\sigma .
\]

We specify the analytic inputs for the case checks.
Use the matrix algebras and Tate lifts of Section~\ref{tens}
for invariant orthogonal summands. Their projective fields
lie in the reduced Galois field, so real nonvanishing passes to
the fields needed in the endomorphism comparisons.
A binary plane gives a cuspidal weak match by Langlands--Tunnell.
For a ternary plane with image $C_4$ or $Q_8$ use cyclic
induction on the preimage of the plane and
Corollary~\ref{tower}.

For a plane of prime characteristic
$p\ge5$ with all element orders dividing four or six use the
argument following Theorem~\ref{degreefive}. A simple binary
four-space with cyclic image $C_5$ is covered by the similitude
argument of Section~\ref{small} and \cite{Martin,GO}.
For two matches use the Rankin--Selberg argument of
Theorem~\ref{lowquotient}. If two binary factors and one
further factor occur, first pair the binary factors by
\cite[Theorem M]{Ram}. The cuspidality argument of
Theorem~\ref{lowquotient} applies since every partial tensor
of the lifted factors is irreducible.

\paragraph{The case $h=1$.}
Then $D$ is cyclic and $e=1$. Recall from the proof of
Theorem~\ref{relativeeleven} that on a simple symplectic
summand of dimension $2a$ over $\mathbb F_p$ the image order
$m$ satisfies
\[
 m>2,\qquad \ord_m(p)=2a,\qquad m\mid p^a+1,
\]
and isomorphic summands cannot repeat. For $t\le11$ use the cyclic
argument in that proof, which requires only $h=1$ and the
bound on $t$. The tests at $7,9,11$ remove the remaining
possibilities since $1215\mid2430$.

For primes $13\le t\le37$ the following table lists a divisor
$d$ of every remaining $m\mid t+1$ after removing the orders
dividing four or six. In the column for $23$ at least one of
the two choices divides $m$.
\[
\begin{array}{c|rrrrrrr}
 t&13&17&19&23&29&31&37\\\hline
 d&7&9&5&8\text{ or }12&5&8&19
\end{array}
\]
Each $t^3d$ is excluded at $j=t$.

For the composite values, a simple binary plane, four-space
or six-space has respective image order $3,5,9$, with just
one isomorphism type in each size for cyclic $D$ since Frobenius
is transitive on the primitive roots. A ternary plane likewise
has a unique type, of image order four. In particular the
ternary four-space must be simple, of image order five or ten.
We give the remaining checks explicitly.
\begin{itemize}
\item For $t=12,15,20,21,22,35,38$ separate the two primary
factors, of respective degrees
\[
 (4,3),\quad(3,5),\quad(4,5),\quad(3,7),\quad
 (2,11),\quad(5,7),\quad(2,19).
\]
The only uncovered image orders are eight on the septenary
plane, twelve on the plane over $\mathbb F_{11}$ and multiples
of five on the plane over $\mathbb F_{19}$. They force
$2744,15972,34295$, respectively, dividing $R(t)|D|$.
For $t=14,18,28,34,36$ the corresponding divisors
$2744,648,2744,39304,648$ already divide $R(t)$.
\item For $t=16$ the partitions of the half-dimension without
repeated types are $4$ and $3+1$. They force respectively
$17$ and $9$ dividing $|D|$, giving $512\cdot17$ or
$512\cdot9$. For $t=32$ the partitions are $5$, $4+1$,
$3+2$. They force $11$, $17$, $5$ respectively in $|D|$,
giving the tests $22528$, $8704$, $320$ since $R(32)=2048$.
\item For $t=24$ the binary six-space has image order nine or
fifteen and the ternary plane has image order four. With
$R(24)=3456$ we obtain respectively
\[
 4608\mid36R(24)\mid R(24)|D|
 \quad\text{or}\quad 320\mid15R(24)\mid R(24)|D|.
\]
\item For $t=25$ a simple four-space requires $13\mid |D|$,
giving $5^5\cdot13$. Otherwise separate the two quintic planes
and apply the two-match argument. At $t=26,39$ the plane over
$\mathbb F_{13}$ forces $15379$. At $t=27$ a simple six-space
has image order dividing $28$ and divisible by seven, giving
$3^7\cdot7$. A four-space and a plane force $1215$, and three
ternary planes would repeat a type.
\item At $t=30$ the binary and ternary planes give
$12\mid |D|$, hence $648\mid R(30)|D|$.
At $t=33$ the ternary plane gives $4\mid|D|$,
hence $15972\mid4R(33)\mid R(33)|D|$.
\end{itemize}

\paragraph{The case $h\ge2$.}
Now $t\le19$. If $e>1$, the repeated Fitting argument of
Section~\ref{small} on the multiplicity lift gives
\[
 (t')^2|D'|\mid |D|,\qquad t'\ge2,\qquad |D'|\ge3.
\]
In particular for $|D|\le62$ the same section gives $e=2$
or $3$, with a cuspidal weak match. In the latter case
$9\mid |D|$ and $4\mid |D|$ since $D'$ then contains $C_4$.

For $t=2,5$ the proofs in Theorem~\ref{relativeeleven} are
independent of $h$. At $t=3$ the only difficult image is
$\mathrm{SL}_2(\mathbb F_3)$, excluded there through $h=3$.
For $h\ge4$ it forces $27\cdot24=648$ and $b\ge12$.
For $t=4$ the minus type gives $C_5$ or forces $320$.
In plus type the first lift has a cuspidal match by \cite{GO},
and $|D|\mid72$. Thus if $e>1$ we have $t'=2$ or $3$.
In the first case $D'\le S_3$, and in the second $|D'|\le8$
gives $C_4$ or $Q_8$. All are metacyclic, so $e=t'$ by
Section~\ref{small}. Apply the binary or ternary match
and the two-factor argument.

At $t=6$ the binary projection is $C_3$ or $S_3$, so
$648=3R(6)\mid R(6)|D|$ and $b\ge12$.

For $t=7,11,13,17,19$ the transvection argument of
Lemma~\ref{primegroup} gives $|D|\mid t^2-1$. The element orders divide $t-1$ or $t+1$.
At seven the test $2744$ excludes order eight.
At thirteen the tests $15379,26364$ exclude divisibility of
$|D|$ by seven or twelve, leaving $|D|\mid24$.
At eleven the tests $15972,26620$ exclude divisibility by
twelve or twenty. If five divides $|D|$, then $|D|\mid30$.
In that case the odd possibilities $5,15$ give cyclic
groups by Sylow theory. In the even cases $10,30$ we have
$-I\in Z(D)$ and $D/\langle-I\rangle$ is cyclic of order
five or fifteen. A lift of a generator together with $-I$
generates $D$, so $D$ is again cyclic by coprimality.
But an irreducible cyclic action forces $|D|\mid12$.
Thus $5\nmid |D|$ and $|D|\mid24$ at eleven too.
At seventeen the tests $39304,44217$ exclude divisibility by
eight and nine, so $|D|\mid12$ since $17^2-1=288$.
At nineteen the tests $34295,61731$ exclude divisibility by
five and nine, so $|D|\mid24$ since $19^2-1=360$.
The two tori at nineteen have orders $18,20$, so no element
has order eight or twelve. At seventeen the tori have orders
$16,18$, also excluding order twelve.
In all five cases the element orders divide four or six, so
the prime-degree match and the multiplicity argument apply.

\paragraph{The Fitting subgroup of the complement.}
Write $F=F(D)$. It is nontrivial since $D$ is nontrivial
solvable, and $C_D(F)\le F$. Indeed if $C_D(F)/Z(F)\ne1$,
take a minimal nontrivial normal subgroup of $D/Z(F)$ inside
it. Its preimage is central-by-abelian, hence nilpotent and
contained in $F$, contradicting $C_D(F)\cap F=Z(F)$.
If $A$ is elementary abelian of characteristic $p$, each simple
summand $U$ satisfies
\[
 0\ne U^{O_p(D)}\subseteq U,\qquad U^{O_p(D)}=U
\]
by the fixed-vector property of $p$-groups and normality.
Semisimplicity and faithfulness then give $O_p(D)=1$.
We use the order formula
\[
 |\mathrm{Sp}_{2a}(p)|=p^{a^2}\prod_{i=1}^a(p^{2i}-1),
\]
obtained by choosing the first nonzero vector and a mate pairing
to one, then a symplectic basis of their orthogonal complement.

At $t=9$ we have $R(9)=243$. The tests $1215,648$ exclude five
and eight as divisors of $|D|$. Since $D\le\mathrm{Sp}_4(3)$,
$|D|\mid4\cdot3^4$, and $F$ is a two-group of order at most
four. Thus $D/F\le\operatorname{Aut}(F)$.
If $F$ is cyclic then $D=F$ by the two-part bound and the
automorphism orders, contrary to the cyclic calculation.
If $F=C_2^2$ then $|D/F|=1$ or $3$. In the latter case the
three nontrivial weights of $F$ form a single orbit. A simple
module with one such weight has dimension three. A weight vector
and its translates by a Sylow three-group of order three span
a stable subspace with distinct weights. The simples trivial
on $F$ have dimension one, as do all simples for $D=F$.
These odd dimensions are impossible.

\paragraph{The binary six-space.}
At $t=8$, $R(8)=128$ and $|D|\mid2^9\cdot3^4\cdot5\cdot7$.
The tests $320,648,1792$ exclude divisibility of $|D|$ by
$5,3^4,14$, respectively. If seven occurs, $|D|\mid7\cdot27$,
so the Sylow seven-group is normal since no divisor of $27$
except one is $1$ modulo seven. The two nontrivial simple
binary modules for $C_7$ correspond to the Frobenius orbits
$\{1,2,4\}$ and $\{-1,-2,-4\}$ on exponents modulo seven.
They are dual three-spaces and both occur by faithfulness
and self-duality. The odd group $D$ cannot interchange the
two spaces. Each is isotropic since it is not self-dual,
contradicting primitivity.

Thus $|D|\mid2^9\cdot3^3$. If $9\nmid |D|$ then $F=C_3$,
so $D\le S_3$. This is impossible. Both $C_3$ and $S_3$ have
only one nontrivial simple binary module, a plane, and two
isomorphic planes yield an invariant isotropic graph.
Indeed for $S_3$ an involution fixes a nonzero vector, whose
$C_3$-orbit spans a stable subspace of dimension at most two
when $C_3$ has no invariants.
Otherwise $4608=128\cdot36$ forces the two-part of $|D|$ to be
at most two. The Sylow three-group $P$ is normal of order nine
or $27$, and $|D|\le54$. Hence $e=1$ since either possible
nontrivial multiplicity would require $4\mid |D|$.

If $A$ is reducible, split off a binary plane.
On the complementary four-space the sum of two anisotropic
plane refinements has plus type in the reducible case.
In the simple case minus type would require five dividing
$|D|$, by the transitive action on five points of
Section~\ref{small}. Hence the four-dimensional lift is
covered by \cite{GO}. Pair it with the binary lift.

If $A$ is simple and $P$ contains an element of order nine,
Theorem~\ref{nineframes} applies since $648\nmid |D|$.
Otherwise $P$ has exponent three. If abelian, take $M=P$.
If nonabelian, $|P|=27$ and $P/Z(P)$ is a plane.
The action on it factors through $D/P$ of order at most two
and has an invariant line over $\mathbb F_3$. Its preimage
$M$ is elementary abelian of order nine. In either case $M$
is normal in $D$ of rank at least two.

Diagonalize $M$ over
$\mathbb F_4$. There is no trivial weight by simplicity.
Inverse weight pairs give orthogonal nondegenerate summands
over $\mathbb F_2$, since Frobenius interchanges the weights.
Faithfulness requires at least two pairs, and simplicity makes
$D$ transitive on them. If there are $r$ pairs with common weight
multiplicity $f$, then $2rf=6$ and $r\ge2$. Hence $r=3$ and
$f=1$, giving three planes. Apply the tensor induction
argument at the end of the proof of Theorem~\ref{nineframes}.

\paragraph{The remaining values.}
At $t=10$ the binary and quintic projections give
$|D|\mid6\cdot24$, by Lemma~\ref{primegroup}.
Since $R(10)=1000$ and $320=2^6\cdot5$ is excluded,
$2^3\nmid |D|$, whence $|D|\mid36$.
If $e=3$, the projective multiplicity group has order
$36=9\cdot4$ and equals $D$. Its normal irreducible ternary
plane $U_3$ maps into the product of the binary and quintic
projections. Each image has order at most three, so injectivity
of the joint map forces both to have order three. Hence the
kernel of the first map on $U_3$ is a $D$-invariant line,
contrary to irreducibility. Thus $e=1$ or
$2$, and the binary and quintic matches with the optional
extra binary factor suffice.

At $t=12$ the ternary projection forces four dividing $|D|$.
The binary four-space requires three or five dividing $|D|$
since a two-group has only trivial simple binary modules.
With $R(12)=864$ this forces $648$ or $320$. At $t=14$
already $2744\mid R(14)$, and at $t=18$ we have
$648\mid R(18)$.

At $t=15$ the ternary and quintic projections each have order
dividing $24$. Since $R(15)=3375$, the tests $1215,648$
exclude $9,24$ respectively as divisors of $|D|$.
The ternary projection is therefore $C_4$ or $Q_8$.
If $D$ is a two-group then $e>1$ would force $t'$ a power
of two with a two-group acting faithfully on binary simples,
impossible. Otherwise $|D|\mid24^2$, $9\nmid|D|$,
$24\nmid|D|$ and $3\mid|D|$, so $|D|\mid12$.
A nontrivial multiplicity would force
$12\le(t')^2|D'|\le |D|\le12$, hence $t'=2$
and $D'=C_3$. The projective quotient is $A_4$ by coprimality and
the irreducible
action, forcing $D=A_4$, which cannot surject onto $C_4$ or
$Q_8$. Thus $e=1$ and the two matches suffice.

Finally at $t=16$ the only prime divisors of
$|\mathrm{Sp}_8(2)|$ are $2,3,5,7,17$. As $R(16)=512$,
the tests $320,1792,8704,4608$ exclude $5,7,17,9$
respectively as divisors of $|D|$. Hence $F=C_3$ and
$D\le S_3$, impossible as in the binary six-space case.
\end{proof}

\begin{corollary}\label{relativerealnine}
Under the hypotheses of Corollary~\ref{goellocal}, without
real nonvanishing, let $s_0$ be real in the strip and
$b(K,U)\le9$. The only possible minimal case has
$|Z|=2$, $t=4$, $D=D_{10}$, $h=2$ and a simple pole.
In particular $320\nmid |G|$ suffices for holomorphy.
\end{corollary}
\begin{proof}
The local hypothesis passes through the reductions as in
Corollary~\ref{goellocal}. For $|Z|>2$ the conjugate sectors
give $2th\le9$, hence $th\le4$. The case analysis of that
corollary through four applies. For $|Z|=2$ the possibilities
are $t=2,4,8$. The $h=1$ arguments for these three values in
Theorem~\ref{relativeeleven} require no zero assumption, in
particular by Theorem~\ref{nineentire}. For $h\ge2$ degree
two is already covered, leaving $t=4$, $h=2$.

The binary four-space argument above uses no real nonvanishing
and leaves exactly the indicated minus-type case.
\end{proof}

\subsection*{The dihedral case at the central point}

At the central point, the functional equation gives an additional parity
condition in the dihedral case of Corollary~\ref{relativerealnine}.

\begin{corollary}\label{dihedralparity}
Assume the hypotheses of Corollary~\ref{relativerealnine}
with $s_0=1/2$. Suppose that at each place $v\mid5$ of $k$
of odd absolute residue degree the inertia group in $K/k$
has no section isomorphic to
\[
 C_5\rtimes C_4,\qquad yxy^{-1}=x^{-1}
 \quad (C_5=\langle x\rangle,\ C_4=\langle y\rangle).
\]
Here a section is a quotient of a subgroup.
Then all Artin functions are holomorphic at $1/2$.
In particular tameness above $5$ suffices, with no condition
on ramification above $2$.
\end{corollary}

\begin{proof}
Suppose there is a pole. Write $G$ temporarily for the reduced
group of Corollary~\ref{relativerealnine}, and $k_0$ for its
base field. Thus $|G|=320$, $|Z|=2$, $A=\mathbb F_2^4$,
$D=D_{10}$ and $h=2$. Write $\delta$ for the nontrivial
linear character of $D$ and $V_1,V_2$ for the two planes
induced from the two inversion orbits of nontrivial characters
of $C_5$. With the notation of Proposition~\ref{noncyclebound}
put $X=X_0$ for the character with a pole, so $X_1=\delta X$
and $R_i=XV_i$. Write $S=X+\delta X$, $T=R_1+R_2$.
Since $M_i=X_i+T$, the nonnegative orders of $M_0,R_1,R_2,S$
give
\[
 1\le-\ord X\le\ord T=\frac{h-\ord S}{2}\le\frac h2=1.
\]
Thus $\ord T=1$ and $\ord S=0$. Hence
\[
 \ord X=-1,\qquad \ord(\delta X)=1,\qquad
 \{\ord R_1,\ord R_2\}=\{0,1\}.
\]
The dual of $X$ is $X$ or $\delta X$ by the list above the
nontrivial character of $Z$. Dual orders agree at a real
point, so $X$ is self-dual. The squares in $N$ give an invariant
quadratic refinement on $A$ of minus type, since the plus-type
orthogonal group has order $72$. The indicator calculation in
Section~\ref{small} gives $-1$ for $X|_N$. Thus $X$ is
symplectic, as are $\delta X$ and $R_i$ since $V_i$ is
orthogonal. All four determinants are trivial. Write $W$ for
the global root number and $W_v$ for its local factors.
The sign of the functional equation is $(-1)^{\ord}$ by the
leading Laurent term at $1/2$. Hence
\begin{equation}\label{dihedralsigns}
 W(X)=W(\delta X)=W(R_1)W(R_2)=-1 .
\end{equation}

\paragraph{Character fields.}
The action of $C_5$ on $A$ is simple since
$\operatorname{ord}_5(2)=4$. Identify $A$ with $\mathbb F_{16}$
so $x$ acts by a primitive fifth root. Each reflection acts
by $a\mapsto ca^4$ for some $c\in\mathbb F_{16}^\times$,
since it induces inversion on the generator of the field
algebra. Its square gives $c^5=1$, so it fixes four vectors.
For $g\in G$ the matrices indexed by $A$ form a basis of
$\operatorname{End}(X)$ as in Section~\ref{small}.
For each $a\in A^g$ let $\alpha_g(a)$ denote the scalar
of conjugation on the corresponding line. Multiplication
of representatives makes $\alpha_g$ a character of $A^g$. Thus
\[
 |X(g)|^2=\sum_{a\in A^g}\alpha_g(a)\in\{0,1,4,16\}.
\]
Self-duality gives $X(g)\in\mathbb Z$. The characters $R_1,R_2$ therefore
have values in $\Q(\sqrt5)$ and are exchanged by its involution,
by the values $\zeta_5^i+\zeta_5^{-i}$ of the planes.

\paragraph{Local signs.}
For a symplectic character $Y$ at a finite place $v$ let
$q_v$ be the residue cardinality and $a_v(Y)$ the Artin
conductor exponent. For a coefficient automorphism $\omega$
the local Gauss sum formula gives
\[
 W_v(Y)\in\{1,-1\},\qquad
 W_v(Y^\omega) q_v^{a_v(Y)/2}
 =\omega\bigl(W_v(Y) q_v^{a_v(Y)/2}\bigr).
\]
Indeed the determinant correction is trivial, $Y$ is self-dual
and the conductor is unchanged by $\omega$. See
\cite[Ch.~II, Theorem~5.1, Remark~2 after Corollary~5.2
and \S6, pp.~42--45]{Martinet}. In particular the local
conductor norms of $X$ and $\delta X$ are squares.
For $Y=R_1$, automorphisms fixing $\sqrt5$ show that
$q_v^{a_v(Y)/2}\in\Q(\sqrt5)$. Applying the involution gives
\[
 W_v(R_1) W_v(R_2)=
 \begin{cases}
  (-1)^{f_v a_v(R_1)} & v\mid5,\\
  1 & v\nmid5,
 \end{cases}
 \qquad f_v=[\kappa(v):\mathbb F_p]\quad(v\mid p).
\]
Indeed $\sqrt p\notin\Q(\sqrt5)$ for primes $p\ne5$.
At infinity the restrictions of the two characters agree
by their values on involutions, so their signs also cancel.

\paragraph{Wild inertia at five.}
Let $P$ be a Sylow five-subgroup and $H=N_G(P)$.
The Frattini argument \cite[Proposition~6.22]{MilneGT} in the normal preimage of $C_5$ gives
$G=NH$. Since $[N\cap H,P]\le N\cap P=1$ and $A^P=0$,
\[
 N\cap H=C_N(P)=Z,\qquad |H|=[G:N]|Z|=20 .
\]
For $m_\lambda=\langle X|_P,\lambda\rangle$, the matrix-line
calculation gives
\[
 \sum_{\lambda\in\widehat P} m_\lambda=4,\qquad
 \sum_{\lambda\in\widehat P} m_\lambda^2=(16+4)/5=4 .
\]
The four weights are distinct. Inversion symmetry makes the
missing weight trivial. Each pair of opposite
weights spans a nondegenerate alternating plane. A lift in $H$
of a reflection interchanges the two lines of each such plane
and has determinant one there, hence squares to $-I$.
By faithfulness $H$ is the group in the statement.

For a tame place $v\mid5$, $a_v(R_1)$ is even, since the
invariant subspace of a finite subgroup acting symplectically
is nondegenerate by averaging. At a wild place we may take
wild inertia to be $P$, so the decomposition group lies in
$H$. Write $I_v$ for inertia, $e=|I_v|/5\in\{1,2,4\}$ and
$j$ for the last positive lower ramification index.
The positive groups through $j$ are all $P$.
The weight description gives $\dim R_1^P=2$, so the conductor
formula \cite[Ch.~VI, \S2]{SerreLF} gives
\[
 a_v(R_1)=\operatorname{codim}R_1^{I_v}+6j/e .
\]
The first term is even by symplecticity. On the last lower
quotient the tame generator acts by the $j$-th power of the
faithful tame character \cite[Ch.~IV, \S2, Proposition~9]{SerreLF}.
Consequently
\[
 \begin{array}{c|ccc}
 e&1&2&4\\\hline
 \text{action on }P&1&1&-1\\
 j\bmod e&0&0&2\\
 (6j/e)\bmod 2&0&0&1
 \end{array}
\]
and the exponent is odd precisely for $I_v=H$.
By \eqref{dihedralsigns} we obtain the necessary condition
\begin{equation}\label{dihedralramification}
 \sum_{\substack{v\mid5\text{ in } k_0\\ |I_v|=20}} f_v
 \equiv1\pmod2 .
\end{equation}
For a place $v$ contributing an odd term above a place $u$
of the original base, $f_v=f(v/u)f_u$ forces $f_u$ odd.
Inertia passes to intersections under subgroup reduction and
to images under quotient reduction.
Hence an original inertia group at such a place has a section
isomorphic to $H$, a contradiction.
\end{proof}

\paragraph{The two degree-four signs.}
In the putative minimal case, at every wild $v\mid5$ the
two opposite-weight planes of $X|_H$ are symplectic characters
exchanged over $\Q(\sqrt5)$. Indeed the traces vanish on
$H\setminus PZ$, and on $PZ$ they are the sums of opposite
weights times the central sign. Twisting by $\delta$ preserves
each character. Both planes have conductor exponent $2+2j/e$
since they have no $P$-fixed vector. The same local formula gives
\[
 W_v(X)=W_v(\delta X)=
 \begin{cases}
 (-1)^{f_v}& |I_v|=20,\\
 1& |I_v|<20 .
 \end{cases}
\]
Thus \eqref{dihedralramification} already accounts for the two
negative signs in \eqref{dihedralsigns} at the wild places over
five. The product over all remaining places must be $+1$ for
each character. Rational character values alone do not force
positive global signs.

\subsection*{A rank-five match for the two signed permutation groups}
\label{rankfivesection}

The dihedral case of Theorem~\ref{relativeeleven} suggests comparing
the normalized exterior squares of the four-dimensional representations.
Under $\mathrm{RZ}(P)$ this gives a cuspidal weak match in degree five. We specify the ambiguity
that remains in degree four.

Let $D=D_{10}$ or $F_{20}=C_5\rtimes C_4$ in its faithful transitive
action on five points, with $|D_{10}|=10$. Write
\[
 A=\{(a_1,\ldots,a_5)\in\mathbb F_2^5:\ \textstyle\sum_i a_i=0\},
 \qquad H=A\rtimes D,\qquad C=C_5\lhd D.
\]
Identify $A$ with the even diagonal signs. Lifting a permutation
$d$ to $\operatorname{sgn}(d)$ times its permutation matrix
identifies $H$ with the full group of determinant-one signed
permutations above $D$. A cycle sign is the product of its entries
along the cycle. Write $G_F$ for the absolute Galois group of $F$.

\begin{theorem}\label{rankfive}
Let $P/k$ be Galois with group $H$ and assume $\mathrm{RZ}(P)$.
Let $\rho:G_k\to\mathrm{GSp}_4(\mathbb C)$ be a finite-image
representation with projective field $P$ and multiplier $\mu$.
Then
\[
 \mu^{-1}\otimes\bigwedge\nolimits^2\rho=1\oplus W
\]
with $W$ a faithful irreducible representation of $H$ admitting
a cuspidal weak match. In the signed coordinates of $W$ there
is a cuspidal representation $\pi$ of $\mathrm{GL}_4$ over $k$
whose good spectra equal those of $\rho$ up to a common sign.
The sign can change the spectrum only for a reflection with both
two-cycle signs negative or a four-cycle of negative sign.
\end{theorem}

\begin{proof}
\emph{Weights.}
We give the signed permutation argument of
\cite[Section 6.3, p.~17]{Goel} in the present setting.
The commutator pairing on $A$ has $C$-invariant radical.
Since $\operatorname{ord}_5(2)=4$, $A$ is simple under $C$.
If the radical were all of $A$, commuting lifts could be
simultaneously diagonalized. The projective diagonal torus in
degree four has two-torsion of rank three, a contradiction.
Thus the pairing is nondegenerate. Lifts of the sixteen elements
of $A$ belong to distinct weight lines under conjugation and
span the full matrix algebra. In particular the preimage of $A$
acts irreducibly.

Via the alternating form,
$\mu^{-1}\otimes\rho^{\otimes2}\simeq\operatorname{End}\rho$.
The normalized exterior square contains the invariant alternating
line. Its wedge pairing is symmetric and invariant since
$\det\rho=\mu^2$, and the line is nonisotropic by nondegeneracy
of the alternating form. The five remaining distinct nontrivial
weights form one $C$-orbit and span $A^\vee$. They are mutually
orthogonal for the wedge pairing, so unit vectors give signed
permutation matrices. Their determinant is one, since
\[
 \det W=\mu^{-6}\det(\textstyle\bigwedge^2\rho)
       =\mu^{-6}(\det\rho)^3=1.
\]
The diagonal image of $A$ therefore consists of all $2^4$
even signs. The permutation action of $D$ is faithful
since the weights span and $D$ acts faithfully on $A$.
Thus $W$ realizes the full signed group above its permutation
image. It stays irreducible on $A\rtimes C$ by transitivity on
the weights.

\paragraph{Starting field.}
Put $E=P^{A\rtimes C}$. Then $E/k$ is cyclic of degree two or
four. Over $E$ the restricted four is irreducible with projective
image $C_2^4\rtimes C_5$, so Martin \cite[Theorem 1]{Martin}
gives a cuspidal weak match $\pi_E$. For the five we have
\[
 W|_{G_E}=\Ind_{G_{P^A}}^{G_E}\lambda,\qquad
 \lambda\in\operatorname{Irr}(\operatorname{Gal}(P/P^A))=A^\vee .
\]
Here $\lambda$ is one of the weights, inflated to $G_{P^A}$.
Its five conjugates under $\operatorname{Gal}(P^A/E)=C_5$ are
distinct. Cyclic automorphic induction therefore gives a cuspidal
match $\Omega_E$ \cite[Ch.~III, Theorems~4.2(e) and~6.2]{AC}.
By strong multiplicity one $\pi_E$ is
invariant under $\operatorname{Gal}(E/k)$.
For $D=F_{20}$ let $M$ be the quadratic subfield of $E/k$.
Our first quadratic step is $E/k$ for $D_{10}$ and $E/M$
for $F_{20}$.

\paragraph{The exterior square in a quadratic step.}
Write $F'/F$ for the step. Suppose a cuspidal descent $\pi_F$
of $\pi_{F'}$ has been obtained by cyclic base change
\cite[Chapter III]{AC}. In the first step this follows from
the invariance just proved. We require upstairs
\[
 \bigwedge\nolimits^2\pi_{F'}
   =\mu_{F'}\otimes(1\boxplus\Omega_{F'}),
\]
where $\mu_{F'}$ denotes restriction of $\mu$ and $\Omega_{F'}$
is a cuspidal weak match of $W|_{G_{F'}}$. This holds initially
by the two matches over $E$. We use Kim's exterior square transfer
\cite[Theorem~A]{Kim} only at good places, in the isobaric
formulation of \cite[pp.~33--34]{AR}, together with isobaric
strong multiplicity one \cite[Theorem~2.1, p.~36]{AR}.

The good parameters of $\pi_F$ have modulus one since their
powers upstairs do. Each cuspidal summand of the transfer has
unitary central character, as its real norm exponent vanishes
by the same good-place test. Base change commutes with exterior
square at good places, hence on the isobaric sums. A cuspidal
summand splitting in quadratic base change gives two equal
degrees, impossible for the partition $1+5$. Consequently
\[
 \bigwedge\nolimits^2\pi_F=\nu\otimes(1\boxplus\Omega_F),
 \qquad \nu_{F'}=\mu_{F'},\qquad
 \mathrm{BC}_{F'/F}(\Omega_F)=\Omega_{F'}
\]
with $\Omega_F$ cuspidal. Put $\Sigma=1\boxplus\Omega_F$.
The exterior pairing at good places gives
\[
 \Sigma\simeq\widetilde\Sigma\otimes(\omega_{\pi_F}/\nu^2).
\]
Comparing the unique degree-one constituents gives
$\omega_{\pi_F}=\nu^2$.

\paragraph{Local calculation.}
At a good place $v$ divide the four spectra of $\rho$ and
$\pi_F$ by square roots of $\mu_v$ and $\nu_v$ respectively,
writing $X,Y$ for the resulting multisets. Each has the form
$S=(x,x^{-1},y,y^{-1})$. Indeed one pair in $Y$ has product one
by the exterior line, hence so does the complementary pair.
Put
\[
 w(S)=(1,xy,(xy)^{-1},x/y,y/x),\qquad
 \operatorname{tr}w(S)=1+(x+x^{-1})(y+y^{-1}).
\]
The spectrum $w(S)$ determines $S$ up to common sign.
After removing one $1$, take representatives $r,s$ of the two
inverse pairs. Reconstruct the entries by
\[
 x^2=rs,\qquad y=r/x .
\]
The two square roots give opposite signs for the whole list.
Exchanging $r,s$ inverts $y$ and inverting $s$ interchanges
$x,y$, up to common sign.
This also works for repeated roots, with self-inverse entries
paired in equal pairs.

At split places $w(Y)=w(X)$. At inert places
$w(Y^2)=w(X^2)$, hence $Y^2=\pm X^2$ as multisets, with powers
taken entrywise. In the first step the inert permutation is a
reflection. In the second step $M/k$ it is a four-cycle.
Write $\zeta=e^{\pi i/4}$. The sign at the fixed point is determined
by the determinant. Write $4_+$ and $4_-$ for four-cycles of positive and negative sign.
The possibilities are
\[
\begin{array}{c|c|c|c}
 \text{cycle signs}&w(X)&X\text{ up to sign}
      &\operatorname{tr}w(Y)\\ \hline
 ++ &(1,1,1,-1,-1)&(i,i,-i,-i)&1,5,-3\\
 +-\text{ or }4_+
 &(1,-1,-1,i,-i)&(\zeta^{\pm1},\zeta^{\pm3})&-1,3\\
 -- &(1,i,-i,i,-i)&(1,1,i,-i)&1\\
 4_-
 &(1,\zeta^{\pm1},\zeta^{\pm3})&(i,-i,\zeta^{\pm1})&1,1\pm2\sqrt2
\end{array}
\]
Indeed a signed cycle of length $l$ and sign $e$ contributes
the roots of $z^l=e$. In the first case $Y^2$ is scalar, giving
either two pairs of $\pm i$ or two constant pairs of signs.
In the second case the inverse-pair sums are each $\pm\sqrt2$.
In the third one pair is $(i,-i)$ and the other is a constant
pair of signs. In the last case $Y^2=X^2$ gives $Y=\pm X$,
whereas $Y^2=-X^2$ gives pair sums $\pm2,\pm\sqrt2$.
In each case equality of absolute five-traces forces $Y=\pm X$.
Odd powers stay in the same cases and even powers match on the
five by base change. Thus for every $j\ge1$
\[
 d(v,j)=|\operatorname{tr}w(Y^j)|^2-
         |\operatorname{tr}w(X^j)|^2\ge0 .
\]

\paragraph{Comparison.}
Apply Theorem~\ref{rigid} to
\[
 \frac{\Lambda_F(s,\Omega_F\times\widetilde\Omega_F)}
      {\Lambda_F(s,\operatorname{End}(W|_{G_F}))}.
\]
Both have simple poles at one by cuspidality and irreducibility.
For clarity, the groups over $F$ are monomial. A nonzero
translation weight extends trivially across its permutation
stabilizer, cyclic since it is a point or unordered-pair
stabilizer in the action on five points. Indeed $A^\vee$ consists
of subsets modulo complementation. The nonzero orbits have
sizes five or ten, with stabilizers of orders two or four.
The representations trivial on translations come from a cyclic
group extended by a cyclic complement acting freely on its
nontrivial characters.

Thus all nontrivial irreducible Artin
factors are entire by Hecke induction. The regular factorization
of $\zeta_P$ and $\mathrm{RZ}(P)$ give their nonvanishing
on $(1/2,1)$ and the simple pole of $\zeta_P$ gives it at one.
The completed Rankin--Selberg properties \cite{RS} give the
remaining continuation, finite order and reflection as in
Section~\ref{desc}. The reciprocal of the gamma and bad-factor
quotient is holomorphic at real $s>1/2$ since the Artin factors
are regular there and the automorphic reciprocals are entire.
Excluding whole rational primes below the bad places gives
\[
 0\le c(p,j)=\sum_{v\mid p,\ f_v\mid j}f_v d(v,j/f_v)
       \le25[F:\Q],\qquad f_v=[\kappa(v):\mathbb F_p].
\]
Vanishing of these coefficients gives $d(v,1)=0$ termwise.
The table proves that $\Omega_F$ matches $W|_{G_F}$.

\paragraph{The two multipliers and invariance.}
In the first step $\nu/\mu_F$ factors through the quadratic
extension $E/F$. At a good inert $++$ place, obtained by
Chebotarev in $P/F$, one has $Y^2=X^2=-I$. Exact four matching
over $E$ gives $\nu_vY^2=\mu_vX^2$, hence $\nu=\mu_F$.
This proves the required upstairs normalization for a second
step. For $D_{10}$ the assertion follows since $-X=X$ in
the first two cases.

For $F_{20}$ let $\sigma$ generate $\operatorname{Gal}(M/k)$
and $\chi$ correspond to $E/M$. By the quadratic fibre theorem
\cite{AC}, $\pi_M^\sigma$ is $\pi_M$ or $\pi_M\otimes\chi$,
since their base changes agree over $E$. Choose by Chebotarev
a good $k$-place with a negative four-cycle in $P/k$.
Its unique $M$-place $v$ is fixed by $\sigma$ and $\chi_v=-1$.
Squaring the cycle gives two negative two-cycles, so the third
case gives $\operatorname{tr}\pi_{M,v}\ne0$. The twisted
alternative would imply
\[
 \operatorname{tr}\pi_{M,v}=\operatorname{tr}(\pi_M^\sigma)_v
 =-\operatorname{tr}\pi_{M,v}.
\]
Hence $\pi_M$ is invariant.

Descend to $k$ and apply the second quadratic step above.
Now $\nu/\mu$ factors through $M/k$. Twist the final four
by a character of the cyclic quartic group of $E/k$ whose
square is $\mu/\nu$. This makes the exterior line $\mu$ and
preserves the normalized five. At places split in $M$ the
twist restricts to a character of $E/M$, hence is trivial
on places split further in $E$. The first-step sign description
and the four-cycle cases give exactly the asserted possibilities.
\end{proof}

\begin{corollary}\label{signedfive}
For $P/k$ as in Theorem~\ref{rankfive}, under $\mathrm{RZ}(P)$
every irreducible representation of $H$ has a cuspidal weak match.
\end{corollary}
\begin{proof}
First take the defining signed five. The exterior action
$\mathrm{Sp}_4(\mathbb C)\to\mathrm{SO}_5(\mathbb C)$ on the
complement of the alternating line has kernel $\{\pm I\}$.
Indeed a matrix acting trivially on the exterior square preserves
every two-plane, hence every line. Surjectivity follows by
equal dimensions and connectedness. Thus the signed five gives
a projective four. Tate's theorem \cite[Theorem 5.4]{Tate}
supplies a finite-image linear lift, necessarily by symplectic
similitudes. Its normalized exterior square recovers the signed
five together with the trivial line. Its projective field is $P$,
so Theorem~\ref{rankfive} applies without a zero hypothesis on
the auxiliary linear field.

For $D_{10}$ the singletons and the two cyclic distances of
pairs give three orbits of length five on $A^\vee-\{0\}$.
Each orbit spans by simplicity and has only the all-ones
relation since its sum is $C$-invariant. It therefore gives
another identification with even signs in five coordinates.
The two extensions of a weight across its reflection stabilizer
differ by restriction of the quadratic character of $D_{10}$.
This gives both matches for each orbit by twisting.

For $F_{20}$ the singleton orbit yields the four twists of the
signed five by characters of $D/C$. The pairs form one orbit
of length ten, splitting into the two distance orbits over
the normal dihedral subgroup. Each associated irreducible is
induced from a five there by transitivity of induction, since
the stabilizer of a pair lies in that subgroup. The conjugate
five has different weights and therefore a different match
by Chebotarev. Quadratic automorphic induction \cite{AC} now
gives a cuspidal match. Finally the irreducibles inflated from
$D$ are lines or inductions of nontrivial rotation characters.
Apply cyclic induction, in two quadratic steps for the quartic
quotient, using the distinct conjugates in each step.
\end{proof}

\begin{corollary}\label{quinticinduction}
Let $T/k$ be quintic with normal closure $L/k$ of group
$D_{10}$ or $F_{20}$. Let $\xi$ be a finite-order character
of $G_T$ with $\rho_5=\Ind_{G_T}^{G_k}\xi$ irreducible.
Suppose the five conjugates of $\xi$ restricted to $G_L$
have pairwise ratios of order dividing two, as holds for
quadratic $\xi$. If $P$ is the projective field of $\rho_5$,
then $\mathrm{RZ}(P)$ implies a cuspidal weak match for $\rho_5$.
\end{corollary}
\begin{proof}
Work in a finite quotient through which all these data factor.
The common square on $G_L$ is invariant and extends across the
rotation quotient $C$ by choosing a fifth root for a lift of a
generator. The complement of order two or four acts on the five
extensions, so fixes one by parity. This invariant extension
extends again across the cyclic complement quotient. On $G_T$
it differs from $\xi^2$ by a character of the point stabilizer,
which maps isomorphically onto $D/C$. Correcting by its inverse
gives a character $\lambda$ of $G_k$ restricting to $\xi^2$.
The monomial determinant formula gives
\[
 (\det\rho_5)^2=\lambda^5,\qquad
 \delta=(\det\rho_5)\lambda^{-2},\qquad
 \delta^2=\lambda,\quad \delta^5=\det\rho_5 .
\]
Indeed the permutation sign disappears on squaring and the
five squared entries multiply to $\lambda^5$.
Put $\xi_0=\xi\,(\delta|_{G_T})^{-1}$. Then
\[
 \xi_0^2=1,\qquad
 \rho_5\otimes\delta^{-1}=\Ind_{G_T}^{G_k}\xi_0,\qquad
 \det(\rho_5\otimes\delta^{-1})=1 .
\]
The diagonal kernel of this signed representation over $D$
is a $C$-stable subgroup of $A$, hence zero or $A$.
Zero would give an irreducible of degree five for a group
of order at most twenty. The image is therefore the full
signed group $H$, with trivial scalar subgroup. Its linear
field equals $P$. Apply Corollary~\ref{signedfive} and twist
back by $\delta$.
\end{proof}

\subsection*{Real multiplicities in the signed permutation comparison}

We return to the comparison in Theorem~\ref{rankfive} at a real point of
the open strip. Orders of relative zeta functions measure the possible
discrepancies between the factors.

Let $T=P^{A\rtimes D_1}$, where $D_1$ fixes a point. For real
$1/2<\beta<1$ put
\[
 a_\beta=\ord_\beta\zeta_P,\qquad
 b_\beta=\ord_\beta(\zeta_P/\zeta_{P^A}).
\]
In Corollary~\ref{quinticinduction} use the signed realization
constructed in its proof.

\begin{theorem}\label{rankfiveweak}
In Theorem~\ref{rankfive} and Corollaries~\ref{signedfive}
and~\ref{quinticinduction}, one may replace $\mathrm{RZ}(P)$
by requiring at least one of the following at each such $\beta$.
\begin{enumerate}
\item $a_\beta\le10$ or $b_\beta\le9$.
\item $\zeta_k(\beta)\ne0$ and $a_\beta\le 9+|D|/5$.
\item $\zeta_T(\beta)\ne0$ and $b_\beta\le14$.
\end{enumerate}
\end{theorem}

\begin{proof}
Use the quadratic steps of Theorem~\ref{rankfive} in order.
Write $W_F=W|_{G_F}$ and $\Omega=\Omega_F$.
Until the comparison, no real nonvanishing has been used in
the current step. The incomplete quotient
\[
 R_S=\frac{L^S(s,\Omega\times\widetilde\Omega)}
              {L^S(s,\operatorname{End}W_F)}
\]
is bounded as $s\downarrow1$, by the simple pole of the
denominator and at most a simple pole of the numerator.
In the first step, if $\nu/\mu_F$ were the nontrivial quadratic
character, exact four-dimensional matching over $F'$ would give
$Y^2=-X^2=I$ at every inert $++$ place.
Then $\mathrm{tr}\,w(Y)\in\{5,-3\}$ and $d(v,1)\ge8$.
For the positive-density set $\mathcal P_{++}$ of such places,
Chebotarev and $d(v,j)\ge0$ would give
\[
 \log R_S(s)\ge8\sum_{v\in\mathcal P_{++}}(\mathrm Nv)^{-s}
 \longrightarrow+\infty\qquad(s\downarrow1).
\]
Hence $\nu=\mu_F$ and $Y^2=X^2=-I$ in this case.

For $r=\mathrm{Std},\bigwedge^2,\mathrm{Sym}^2$ put
\[
 V_r=\frac{L^S(s,\Omega,r)}{L^S(s,rW_F)} .
\]
At every good power the two five-dimensional lists have real
traces and identical multisets of squared entries by base change.
Thus
$2\mathrm{tr}\,r(Z)=(\mathrm{tr}\,Z)^2\pm\mathrm{tr}(Z^2)$
gives discrepancy $d(v,j)/2$ for either square functor. Hence
\[
 V_{\wedge^2}=V_{\mathrm{Sym}^2}=V,\qquad R_S=V^2.
\]
In the first step also $V_{\mathrm{Std}}=V$, since the only
remaining trace change is $-1\mapsto3$ and $(9-1)/2=4$.
Both untwisted square numerators are holomorphic in the open
strip by \cite[\S3.2, properties (3) and (5b), and \S3.3,
Theorem~A]{Grbac} applied to the unitary cusp $\Omega$.

If $R_S$ has no real pole in $(1/2,1)$, Landau's argument in
Theorem~\ref{rigid} gives absolute convergence of its logarithm
for $\Re s>1/2$ and $-(R_S'/R_S)(1/2+u)=O(1/u)$.
The proof from the integer Fourier coefficients onward applies
with the completed Rankin--Selberg quotient for reflection.
Thus every $d(v,1)$ vanishes and the lists match in degree five.
Consequently failure forces a pole of $V$ of integral order
$h\ge1$ at some $\beta$ in the interval. For a character $U$
write $n(U)=\ord_\beta L_F(s,U)$. All constituents have
nonnegative orders by monomiality, and
\[
 n(\textstyle\bigwedge^2 W_F),\ n(\mathrm{Sym}^2W_F)\ge h,
 \qquad n(W_F)\ge h\quad\text{in the first step}.
\]

Let $\Pi_5$ be the permutation character. The off-diagonal
pair spaces $B^\pm$ give
\[
 \mathrm{Sym}^2 W_F=\Pi_5+B^+,\qquad
 \textstyle\bigwedge^2 W_F=B^- .
\]
Each pair orbit gives one irreducible in each space by
distinctness of the translation weights. The two extensions
differ since the nonidentity element of the pair stabilizer
exchanges the two points. In the regular character, $b_\beta$
counts exactly the constituents nontrivial on $A$, each with
its degree as multiplicity.

In the dihedral step let $W_i$ be the signed five under test
and $W_j,W_l$ the two pair-distance representations in $B^+$.
These are the three determinant-one signed fives, since the
reflections permute each orbit by two transpositions and the
coordinate signs of a translation multiply to one on each orbit.
For the reflection character $\chi$,
$B^-=\chi W_j+\chi W_l$. Put
\[
 x_i=n(W_i),\quad y_i=n(\chi W_i),\quad
 X_0=\sum_i x_i,\quad Y_0=\sum_i y_i,\quad p=n(\Pi_5).
\]
The same description holds for each choice of orbit, so
\[
 h\le\min\{x_i,Y_0-y_i,p+X_0-x_i\},\qquad
 b_\beta=5(X_0+Y_0)\ge10h.
\]
For $D_{10}$, $\Pi_5=1+V_1+V_2$ with two distinct planes.
If $p=0$, then $X_0-x_i\ge h$ and $b_\beta\ge15h$.
If $p>0$, then $a_\beta-b_\beta\ge1$, or at least two when
$\zeta_k(\beta)\ne0$. Thus $a_\beta\ge11$ and
$a_\beta\ge12$ if $\zeta_k(\beta)\ne0$.
In particular $\zeta_T(\beta)\ne0$ gives $p=0$ and $b_\beta\ge15$.
For $F_{20}$ this step is over $M$. Conjugation over $k$
interchanges the two distance orbits for the original five
points, preserving the determinant-one normalization and the
reflection twist. Their $x$ values agree, as do their $y$ values.
A failure for the singleton therefore forces $Y_0\ge2$,
and one for a distance orbit forces $X_0\ge2$.
Either gives $b_\beta\ge15$.

In the last $F_{20}$ step the pairs form one orbit.
Thus $B^-,B^+$ are distinct irreducibles of degree ten,
and $\Pi_5=1+Q_4$ with $Q_4$ irreducible by double transitivity.
A zero of $B^-$ contributes at least ten to $b_\beta$.
The symmetric square requires an additional zero of $B^+$,
$Q_4$ or $\zeta_k$, contributing respectively at least
$10,4$ or $1$ to $a_\beta$. If $\zeta_T(\beta)\ne0$ only
$B^+$ is possible, giving $b_\beta\ge20$.
These exclusions give all the required comparisons.
The remaining descent, twisting and induction arguments of
Theorem~\ref{rankfive} and its corollaries are unchanged.
\end{proof}

\begin{corollary}\label{rankfivemass}
For $D_{10}$, if $\sum_{1/2<\beta<1}b_\beta<15$,
at least two of the three signed fives and their reflection
twists have cuspidal weak matches. If the sum is below $25$,
at least one and its twist do.
\end{corollary}
\begin{proof}
Choose one pole per failed comparison. If the set $I$ of active
indices at $\beta$ has cardinality $r$, then
\[
 X_0\ge\sum_{i\in I}x_i\ge r,\qquad
 2Y_0=\sum_{i=1}^3(Y_0-y_i)\ge\sum_{i\in I}(Y_0-y_i)\ge r .
\]
Thus $b_\beta\ge5(r+\lceil r/2\rceil)$.
Summing over $\beta$, two failures contribute at least $15$ and
three at least $25$.
\end{proof}

\subsection*{Signed quintics of bounded root discriminant}

For the groups in Theorem~\ref{rankfive}, failure of a weak match
forces certain multiplicities at real zeros. We show how an upper
bound for the root discriminant excludes these multiplicities.

\begin{corollary}\label{signedsmallrd}
Let $P/\Q$ be Galois with group $H=A\rtimes D$ as in
Theorem~\ref{rankfive}. Put $n=[P:\Q]$ and
$\delta=|\operatorname{disc}P|^{1/n}$. Suppose $\delta$ is at most
the entry in the appropriate column.
\[
\begin{array}{c|r|rr}
D&n&\text{totally imaginary}&\text{totally real}\\ \hline
D_{10}&160&52&136\\
F_{20}&320&38&96
\end{array}
\]
Then every irreducible representation of $H$ has a cuspidal weak
match. The conclusions of Theorem~\ref{rankfive} and
Corollary~\ref{quinticinduction} with projective field $P$ hold
without a zero hypothesis.
\end{corollary}

\begin{proof}
\emph{Choosing the character.}
Suppose a comparison fails in the proof of
Theorem~\ref{rankfiveweak}. At the resulting real $\beta$,
$\zeta_\Q(\beta)\ne0$ by the alternating series.
We construct a nonnegative real class function $U$ with
nonnegative irreducible coefficients, trivial coefficient one,
degree $d$ and
\[
 n_\beta(U):=\sum_\psi\langle U,\psi\rangle
 \ord_\beta L(s,\psi)\ge m.
\]
Here $\psi$ runs over the irreducibles of $H$.
The regular character has $d=n$ and $n_\beta(U)=a_\beta$.
For the second choice define $U$ on $H$ by
\[
 d=3n/8,\qquad
 U/d=\mathbf1_{\{1\}}+\tfrac13\mathbf1_{\mathcal C},
 \qquad
 \mathcal C=\{\text{translations with four negative signs}\}.
\]
The signed coordinates will be specified below.
The five vectors in $\mathcal C$ span $A$ with sum zero.
For an irreducible $\psi$ of degree $r$ and $c\in\mathcal C$,
\[
 \langle U,\psi\rangle=(3r+5\psi(c))/8.
\]
For a singleton orbit the signs at $c$ consist of one plus
and four minuses. For any pair orbit two fifths of the pairs
contain the unique positive coordinate, so two fifths of the
signs are negative. Thus
\[
 (\psi(c),\langle U,\psi\rangle)=
 \begin{cases}
 (r,r)&\text{for inflations from }D,\\
 (-3r/5,0)&\text{for singletons},\\
 (r/5,r/2)&\text{for pairs}.
 \end{cases}
\]

For $D_{10}$ take the regular character with $m=15$ if
$a_\beta\ge15$. Otherwise use the second choice.
We have $x_i,y_j\ge1$ for distinct indices in
the proof of Theorem~\ref{rankfiveweak}. Since $a_\beta<15$,
$X_0+Y_0=2$, and the symmetric square requires a zero of
one of the planes. Choose the remaining signed five as the
singleton orbit. This is a change of signed coordinates since
its five weights span the dual of $A$ with sole relation their
sum, and the action on them is again dihedral. The two selected
fives now have pair weights, giving $m=5/2+5/2+2=7$.

For $F_{20}$ take the regular character with $m=20$ if
$a_\beta\ge20$. Assume henceforth that $a_\beta<20$.
Let $\eta$ have order four through $F_{20}/C_5$.
Write $W$ for the signed five in the original coordinates and
$u(R)=\ord_\beta L_\Q(s,R)$. Over $M$ index the singleton
and two distance orbits by $a,b,c$ respectively.
Quadratic induction and Artin formalism give
\begin{align*}
 x_a&=u(W)+u(W\eta^2),&
 y_a&=u(W\eta)+u(W\eta^3),\\
 x_b=x_c&=u(B^+),&
 y_b=y_c&=u(B^-),\\
 p&=u(\eta^2)+2u(Q_4).
\end{align*}
Indeed $\eta$ restricts to the reflection character.
Each $B^\pm$ is induced from either of its distance summands
over $M$, and $Q_4$ is induced from a rotation character,
so $Q_4\eta^2=Q_4$. Also $u(1)=0$ and $y_a$ is even since
the conjugate characters have equal orders at a real point.

A failure at $b$ or $c$ in the dihedral step gives
$X_0\ge2$ and $Y_0\ge1$. As $Y_0$ is even this forces
$a_\beta\ge5(X_0+Y_0)\ge20$. A failure at $a$ gives
$x_a\ge1$, $u(B^-)\ge1$ and $p+x_b+x_c\ge1$.
In the last step failure requires $u(B^-)\ge1$ and
$u(B^+)+u(Q_4)\ge1$. In either step $u(B^+)\ge1$ would
give $a_\beta\ge20$. If $u(Q_4)\ge1$ use the second choice
above with $d=120$, $m=10/2+4=9$ from $B^-$ and $Q_4$.

The remaining possibility is a failure at $a$ with
$u(\eta^2)\ge1$. Take
\[
 U=1+\eta^2+W+W\eta^2+2B^-,\qquad
 d=32,\quad n_\beta(U)=u(\eta^2)+x_a+2y_b\ge4=m .
\]
At a four-cycle $\eta^2=-1$ and no unordered pair is fixed,
so $U=0$. Elsewhere $\eta^2=1$, and $B^-=\bigwedge^2 W$
gives the following traces. The translation columns are indexed
by the number of negative signs, and the reflection columns by
the two transposition signs.
\[
 \begin{array}{c|rrr|r|rrr}
 &0&2&4&\text{nontrivial rotation}&++&+-&--\\\hline
 W&5&1&-3&0&1&-1&1\\
 B^-&10&-2&2&0&-2&0&2\\
 U&32&0&0&2&0&0&8
 \end{array}
\]
Thus this character too is pointwise nonnegative.

\emph{The zero sum.}
For $B>0$, $v=|t|/B$, use
\[
 q(t)=
 \begin{cases}
 (1-v)\cos(\pi v)+\sin(\pi v)/\pi& v\le1,\\
 0&v>1,
 \end{cases}
 \qquad
 w(t)=q(t)/\cosh(t/2),\qquad K(z)=\int_\R w(t)e^{zt}\,dt .
\]
For $0<t<B$ we have
$q'(t)=-(\pi/B)(1-t/B)\sin(\pi t/B)\le0$.
Moreover $q$ is the autocorrelation of
$\mathbf1_{[-B/2,B/2]}(t)\cos(\pi t/B)$ divided by its value
at zero. Thus $\Re K(z)\ge0$ for $|\Re z|\le1/2$ by the
boundary argument following \eqref{quinticweil}.
Set $\epsilon=1$ for totally real $P$ and $0$ otherwise, and put
\[
 \Delta=\int_0^\infty\frac{1-q(t)}{\sinh t}\,dt,\qquad
 R=\int_0^\infty\frac{q(t)}{2\cosh^2(t/2)}\,dt .
\]
For a prime $p$ let $I=I_0$ be inertia of order $e$, $I_i$
the lower ramification groups, and $s$ a Frobenius lift. Define
\[
 E_p=\frac{\log p}{ed}\left(
 \sum_{i\ge0}\sum_{g\in I_i\setminus\{1\}} U(g)
 +4\sum_{j\ge1}\frac{q(j\log p)}{p^j+1}\sum_{g\in s^j I} U(g)
 \right)\ge0 .
\]
Applying \eqref{quinticweil} by linearity gives
\begin{equation}\label{signedoptbound}
 \log\delta\ \ge\ \gamma_{\rm E}+\log(4\pi)-\Delta+\epsilon R+
 \frac{2m K(0)-2K(1/2)}d+\sum_p E_p .
\end{equation}
Indeed monomiality ensures nonnegative strip orders. By duality and
$U=\overline U$ the pair $\beta,1-\beta$ contributes at least
$2mK(\beta-1/2)\ge2mK(0)$, since $w\ge0$ is even. The only
pole contribution is $2K(1/2)$.
Write $a_p$ for the Artin conductor exponent extended by linearity.
Subtracting the normalized conductor formulas
\cite[Ch.~VI, \S2, Corollary~$1'$ to Proposition~2]{SerreLF}
gives
\[
 \frac{a_p(\mathrm{Reg}_H)}n-\frac{a_p(U)}d
 =\frac1{ed}\sum_{i\ge0}\sum_{g\in I_i\setminus\{1\}}U(g).
\]
Multiplication by $\log p$ gives the first term of $E_p$.
The second uses the inertia projector $e^{-1}\sum_{g\in I}g$.
For the gamma term an odd factor adds
$4\int_0^\infty q(t)e^{-t}/(1+e^{-t})^2\,dt=2R$
to the even term. The odd proportion is at most
$(1-\epsilon)/2$ since $U$ is nonnegative at complex conjugation.
Substitution in the integral of \eqref{quinticweil} gives
$-\gamma_{\rm E}-\log(4\pi)+\Delta$ for the half-even,
half-odd average, and subtracting $R$ gives the even term.

\emph{Two compulsory prime contributions for $D_{10}$.}
Write $J=\langle I,s\rangle$, $f=[J:I]$ and
$J_p=4(\log p)q(5\log p)/(p^5+1)$. We claim
\[
 E_3\ge J_3,\qquad
 E_2\ge
 \begin{cases}
 J_2&d=60,\\
 J_2/16&d=160 .
 \end{cases}
\]
The element orders in $H$ belong to $\{1,2,4,5\}$ by the
signed cycles. At $3$ inertia is tame cyclic. If nontrivial
it cannot have order five, since cubing is neither identity
nor inversion on the projected rotations. For $e=4$ the
projection of $I$ is a reflection subgroup, so the projection
of $J$ is the same subgroup. Then $J/I$ is a cyclic quotient of
$J\cap A$, so $f\le2$. For $e=2$ one has $f\le4$, since no
element of order five centralizes an involution (the rotation
fixes no nonzero translation). Thus
\[
 e(3^f+1)\le\max\{3^5+1,2(3^4+1),4(3^2+1)\}=3^5+1
\]
and the identity at $j=f$ suffices by monotonicity of $q$.

At $2$ inertia has $2$-power order. Otherwise its tame quotient
has order five, and the projection of inertia contains the
rotations. Its normal wild subgroup projects trivially, so
Frobenius would act by squaring on the projected rotations,
again impossible. If $f=5$, $I$ is contained in $A$ since a
reflection subgroup cannot be normalized by a rotation. Hence
$I=1$ or $A$ by irreducibility. Otherwise $f=1,2,4$ and
$ef\le32$. Thus $e(2^f+1)\le16(2^5+1)$ in all cases,
proving the regular bound by the identity at $j=f$.

For $d=60$ write $c=|I\cap\mathcal C|$,
$c_j=|s^j I\cap\mathcal C|$. In units of
$(\log2)q(5\log2)$ a lower bound for $E_2$ is
\[
 \frac{1}{3e}\left(c+\sum_{j=1}^5
 \frac{4(3\mathbf1_{f\mid j}+c_j)}{2^j+1}\right).
\]
We need $4/33$. The identity suffices for $I=1$.
For $I=A$ use $c=c_f=5$ and $f\le5$. If $ef=32$,
$J$ contains $A$. For $f=1$ use $c=c_1=5$, and for $f=2$
use $c_1+c_2=5$. If $ef\le16$ and $f=1$, then either
$e\le8$ or $I\cap A$ contains a hyperplane of $A$. Every
hyperplane $\ker\ell$ meets $\mathcal C$, since otherwise
\[
 0=\ell\Big(\sum_{a\in\mathcal C}a\Big)
   =\sum_{a\in\mathcal C}\ell(a)=5=1\quad\text{in }\mathbb F_2 .
\]
Thus $c\ge1$ in the latter case.
For $ef\le16$, $f=2$, keep $j=2,4$. The respective
lower bounds in these cases other than $I=1$ are
\[
 \frac{5+32/33}{48},\quad
 \frac{5+32/3}{96},\quad
 \frac{32/5}{48},\quad
 \min\left\{\frac4{24},\frac{1+16/3}{48}\right\},
 \quad\frac{4/5+4/17}{8},
\]
all greater than $4/33$.
Finally if $f=4$, $I\subset A$ since otherwise the projection
of $J$ equals that of $I$ and $J/I$ has exponent at most two.

Here $J\cap A=I\cup s^2I$. For $e=8$ we have $c+c_2=5$,
and for $e=4$ we have $c+c_2\ge1$ by the hyperplane argument.
For $e=2$ the two independent translations generating
$I$ and $\langle s^2\rangle$ span the fixed plane of the
reflection, which contains the vector with negative signs
off the fixed point. Thus again $c+c_2\ge1$. In these three
cases the lower bound
$(4(c+c_2)/5+12/17)/(3e)$ suffices.

\emph{Numerical inequalities.}
The entries below are lower bounds for $K(0), R,J_2,J_3$ and
upper bounds for $K(1/2),\Delta$.
\[
\begin{array}{r|rrrrrr}
 B&K(0)&K(1/2)&\Delta&R&J_2&J_3\\ \hline
 12&5.07044&9.72684&.11501&.91306&\text{--}&\text{--}\\
 17&5.55136&13.77969&.06195&.95268&.06961&.01130\\
 22&5.80005&17.83253&.03847&.97042&.07499&.01361\\
 24&5.86597&19.45367&.03267&.97483&.07633&.01422
\end{array}
\]
For verification, $K(1/2)=8B/\pi^2$. Write $b=\pi/B$ and
\[
 C(a)=\int_0^\infty (1-q(t))e^{-at}\,dt
 =\frac{b^2}{a(a^2+b^2)}
 -\frac{2b^2(1+e^{-aB})}{B(a^2+b^2)^2}.
\]
Expanding the hyperbolic functions yields
\begin{align*}
 K(0)&\ge2\pi-4\sum_{j=0}^{80}(-1)^j C(j+1/2),\\
 \Delta&\le2\sum_{j=0}^{79} C(2j+1)+b^2/(2\cdot159^2),\\
 R&\ge1-2\sum_{j=1}^{81}(-1)^{j-1}j C(j).
\end{align*}
Here $aC(a)=\int_0^\infty(1-q(t/a))e^{-t}\,dt$ decreases,
so the alternating sums have the indicated bounds. For the
positive tail use $C(a)\le b^2/a^3$ to obtain
\[
 2\sum_{j=80}^\infty C(2j+1)
 \le 2b^2\int_{79}^\infty(2x+1)^{-3}\,dx
 =\frac{b^2}{2\cdot159^2}.
\]
Use $3.14159265<\pi<3.14159266$, omitting $e^{-aB}$
for an upper bound on $C(a)$. For a lower bound when $a\ge1$
subtract $10^{-7}$ from the same expression if $B=12$ and
$10^{-9}$ otherwise, since the omitted term is bounded by
$2\pi^2 e^{-B}/B^3$. These lower bounds are used only for
the negative summands inside the alternating sums.
For $J_p$ use the first eight Taylor terms each for cosine
and sine and enclose $\log p$ to $10^{-10}$ by the series
for $2\operatorname{arctanh}((p-1)/(p+1))$.

Using $\gamma_{\rm E}+\log(4\pi)>3.10823$ in
\eqref{signedoptbound} now gives
\[
\begin{array}{c|rrr|cc}
 &&&&\multicolumn{2}{c}{\text{lower bounds on }\log\delta}\\
 D&d&m&B&\epsilon=0&\epsilon=1\\\hline
 D_{10}&60&7&17&3.96318&4.91586\\
 D_{10}&160&15&22&3.95265&4.92307\\
 F_{20}&32&4&12&3.65290&4.56596\\
 F_{20}&120&9&17&3.64932&4.60200\\
 F_{20}&320&20&24&3.68722&4.66205
\end{array}
\]
All exceed the logarithms of the stated thresholds. This excludes
every failed comparison in Theorem~\ref{rankfiveweak}, so its
descent and the two corollaries apply.
\end{proof}

\begin{proposition}\label{signed1367}
Let $L$ be the splitting field of $f$ over $\Q$, where we set
\[
 f(X)=X^5-2X^4+7X^3-11X^2+5X+1,\qquad
 g(X)=1+4X^2-8X^3+8X^4.
\]
For the roots $x_i$ of $f$ put $u_i=g(x_i)$ and
$P=L(\sqrt{u_1},\ldots,\sqrt{u_5})$. Then
\[
 \operatorname{Gal}(P/\Q)\simeq A\rtimes D_{10},\qquad
 |\operatorname{disc}P|^{1/160}=\sqrt{1367}<37.
\]
In particular the quadratic character of
$\Q(x_1,\sqrt{u_1})/\Q(x_1)$ induces an irreducible five
with a cuspidal weak match.
\end{proposition}

\begin{proof}
The quintic is the case $a=1,b=5$ of the Kondo family in
\cite[\S4.3, pp.~9--10, Table~1]{Lemmermeyer}.
We check the extension directly. Modulo $2$, $f$ has no linear
factor and has remainder $X$ modulo $X^2+X+1$, proving
irreducibility. Write $x=x_1$, $T=\Q(x)$ and $u=g(x)$.
In the power basis let $C$ denote multiplication by $x$,
with columns $e_2,e_3,e_4,e_5,(-1,-5,11,-7,2)^t$. Then
\[
 \operatorname{disc} f=\det f'(C)=1367^2,\qquad
 N_{T/\Q}u=\det g(C)=1489^2.
\]
Both $1367$ and $1489$ are prime by trial division through $37$.
Since
\[
 1367^2=[\mathcal O_T:\mathbb Z[x]]^2\operatorname{disc}T ,
\]
an index greater than one would give $\operatorname{disc}T=1$,
contradicting Minkowski's bound.
The factorization
\[
 f(X)\equiv(X+153)^2(X+235)(X+412)^2\pmod{1367}
\]
therefore gives tame inertia generated by a double transposition
in $L$, with no other finite ramification. Reduction by $f(x)=0$
gives
\begin{align*}
 f(Y)/(Y-x)
 &=\bigl(Y^2+(x^4-x^3+6x^2-5x-1)Y+5-6x+x^2-x^3\bigr)\\
 &\quad{}\cdot\bigl(Y^2+(-x^4+x^3-6x^2+6x-1)Y+1-x\bigr).
\end{align*}
The point stabilizer preserves both pairs of roots and is even
by the square discriminant, so has order at most two. It contains
a conjugate of inertia since inertia fixes a point. Thus $L/T$
is quadratic and ramified, and the transitive group of order ten
is dihedral.

Modulo $1489$ the five roots of $f$ and the values of $g$ are
\[
\begin{array}{c|rrrrr}
 X&114&297&390&969&1210\\ \hline
 g(X)&349&435&321&0&917
\end{array}
\]
so $(u)=(1489,x-969)^2$ by the norm. Even valuations give
unramified quadratic algebras at odd primes. At primes above $2$
the polynomial $Y^2-Y+(1-u)/4$ is integral with unit discriminant.
At $(7,x-4)$ the residue of $u$ is the nonsquare $5$.
Hence $T(\sqrt u)/T$ is quadratic and unramified at finite places.
Since $L/T$ is quadratic and ramified at a finite place,
$T(\sqrt u)\ne L$, so $u$ remains nonsquare in $L$.

The map $e_i\mapsto[u_i]$ to $L^\times/L^{\times2}$ factors
through $\mathbb F_2^5/\langle(1,1,1,1,1)\rangle$ since
$\prod_i u_i=1489^2$. This module is irreducible under the
rotation subgroup by $\ord_5(2)=4$. The map is nonzero, hence
injective on the quotient, giving $[P:L]=16$ by Kummer theory.
Indeed a proper subgroup of the sign group on four independent
square roots would fix a nonempty product of them, contradicting
independence modulo squares.
The action on the square roots has even signs since their product
is rational.

An element fixing all five square roots fixes their distinct
square classes, hence every root of $f$, and therefore fixes
$L$ and $P$. The resulting embedding
$\operatorname{Gal}(P/\Q)\hookrightarrow A\rtimes D_{10}$
is an isomorphism since both groups have order $16\cdot10$.
Base change and compositum preserve finite unramifiedness,
so $P/L$ is unramified at all finite places. The sole tame
ramification index two in $L/\Q$ gives
\[
 |\operatorname{disc}P|^{1/160}
 =|\operatorname{disc}L|^{1/10}=1367^{1-1/2}.
\]
The induced character corresponds
to this signed permutation action on five coordinate lines,
irreducible by the five distinct translation weights and
transitivity. Apply Corollary~\ref{signedsmallrd}.
\end{proof}

The comparison here concerns cuspidal matching. Monomiality
already gives entireness for the nontrivial ordinary irreducibles
of $H$. For the projective four the sign ambiguity of
Theorem~\ref{rankfive} remains.

\section{Common zeros forced by cubic icosahedral descent}
\label{jointcubic}

We return to the two cubic comparisons of Section~\ref{goelsec}.
One twist suffices to force common zeros within each of the
ordinary and binary lists. The two lists need not have the same
zero ordinates.

In \cite[\S\S8.5--8.6, (8.2)--(8.4), pp.~28--29]{Goel}
a discrepancy in the binary
descents forces repeated zeros of a quintic Hecke function under
real nonvanishing, or of a sextic Hecke function without that
assumption. We compare several representations at once.
The ordinary test below uses a sextic field and requires no real
nonvanishing. It forces a zero of multiplicity at least two there
and one of multiplicity at least three over a degree-ten field
at the same point and with the same base twist. We also obtain
simultaneous conditions for the binary representations.

Let $K/E$ be an $A_5$-extension of number fields and let $M/E$
be cyclic cubic with character $\epsilon$. Take finite binary lifts
$r_1,r_2$ of the two inequivalent projective icosahedral
representations of $\operatorname{Gal}(K/E)$. Use the common
scalar normalization of \cite[\S8.6]{Goel}. On the binary cover
$\mathrm{SL}_2(\mathbb F_5)$ take the two determinant-one models
and multiply both by the same scalar at each element. This is
well defined up to simultaneous negation of the scalar and the
chosen lift. Write $\delta$ for their common determinant.
Assume that each $r_i|_{G_M}$ has a cuspidal weak match over $M$,
where $G_M$ is the absolute Galois group of $M$. Let $\Pi_i$ be
the cuspidal descent to $E$ with central character $\delta$.
Indeed the match is invariant by strong multiplicity one.
Cyclic descent \cite[Chapter III]{AC} gives the choices related
by $\epsilon^j$, and squaring permutes these three characters.

Put
\[
\begin{array}{ll}
 V_i=\operatorname{Ad}r_i,& Q=(r_1\otimes r_2)\otimes\delta^{-1},\\
 W=\mathrm{Sym}^4 r_1\otimes\delta^{-2},&
 N=V_1+V_2,\quad T=N+Q,\quad P_i=V_i+Q+W,\\
 S=\mathrm{Sym}^3 r_1\otimes\delta^{-1},&
 B=r_1\otimes\operatorname{Ad}r_2 .
\end{array}
\]
Thus $V_1,V_2,Q,W$ are the two threes, four and five of $A_5$.
For each of the following cases use the indicated list of
representations $R$ and the corresponding integers $d_R$.
The regular representation of $A_5$ is denoted by $\mathrm{Reg}$.
\[
\begin{array}{c|l|l}
 & R & d_R\\ \hline
 \text{ordinary}&N,\ T,\ P_1,\ P_2,\ 1+Q,\ \mathrm{Reg}
               &2,\ 3,\ 2,\ 2,\ 1,\ 10\\
 \text{binary}&B,\ S+B,\ r_1+S+B,\ r_2+S+B,\ 2r_1+2r_2+4S+6B
               &2,\ 3,\ 4,\ 4,\ 20
\end{array}
\]
For a quadratic or trivial character $\chi$ of $E$ put
$\theta_j=\chi\epsilon^j$, $0\le j<3$. In either case write
\[
 o_j(R,\rho)=\ord_\rho\Lambda_E(s,R\otimes\theta_j),\qquad
 l_j(\rho)=\min_R\left\lfloor o_j(R,\rho)/d_R\right\rfloor .
\]
Each entry of the list is induced from a line, as verified below.

\begin{theorem}\label{jointcubicthm}
Suppose there are infinitely many places where at least one of
$\Pi_1,\Pi_2$ fails to match its prescribed finite lift.
There is a single fixed $\chi$ for which both cases satisfy the
following estimate for $0<c<1/8$ and $A>0$, uniformly for
$I=[Y,Y+H]$, $0\le Y\le H^A$, as $H\to\infty$,
\[
 \sum_{j=0}^2
 \sum_{\substack{\rho=\sigma+i\gamma,\ \gamma\in I\\
                 1/2\le\sigma<1}}
 H^{c(\sigma-1/2)}l_j(\rho)\gg H\log H .
\]
The inner sum is over distinct zeros of the first entry twisted
by $\theta_j$. If all strip zeros of that first entry for the
three twists lie on the line, there are $\gg H\log H$ ordinates
in $I$ separated by at least $1/\log H$ with
$\max_j l_j(1/2+i\gamma)\ge1$.

Under $\mathrm{RZ}(KM)$ one may append $W$ with $d_W=2$ to
the ordinary case and increase $d_{P_i}$ to $4$ and
$d_{\mathrm{Reg}}$ to $20$.
\end{theorem}

\begin{proof}
\emph{The automorphic lists.}
Corresponding to $V_i,Q,W,S,B$ use respectively
\[
 A_i=\operatorname{Ad}\Pi_i,\qquad
 D=(\Pi_1\boxtimes\Pi_2)\otimes\delta^{-1},\qquad
 Y_4=\mathrm{Sym}^4\Pi_1\otimes\delta^{-2},
\]
\[
 X=\mathrm{Sym}^3\Pi_1\otimes\delta^{-1},\qquad
 C=\Pi_1\boxtimes\operatorname{Ad}\Pi_2 .
\]
We use the alignment in \cite[\S\S4.1--4.3 and 8.6]{Goel}.
For $A_i$ use \cite[Theorem~9.3]{GelbartJacquet}.
Indeed a self-twist of $\Pi_i$ has square one by determinants.
Over $M$ its pullback gives a self-twist of $r_i|_{G_M}$
by the matching at good places and Chebotarev
\cite[Theorem~1.3]{LO}. This pullback is trivial, since the
only linear constituent of $(1+V_i)|_{G_M}$ is trivial by
$K\cap M=E$. A character of order dividing both two and three
is trivial. For $D$ use \cite[Theorem~M]{Ram}, for $Y_4$ use
\cite[Theorem~B]{Kim}, and for $C,X$ use
\cite[Theorems~A and~B]{KS}.

The base changes to $M$ match irreducible finite representations
since $K\cap M=E$ by simplicity. At every good place the eigenvalues
have modulus one, both over $M$ and below, since powers preserve
this test. Thus every isobaric summand has unitary central character.
The pole count for the Rankin product with the dual gives
cuspidality over $M$ and hence below.
The normalized symmetric cubes from both slots agree over $M$,
as do the normalized fourth powers. Their central characters over
$E$ are, respectively,
\[
 \delta^6\delta^{-4}=\delta^2,\qquad
 \delta^{10}\delta^{-10}=1 .
\]
By the cyclic fibre theorem the two descents in either degree
differ by $\epsilon^j$. Equality of central characters forces
$\epsilon^{4j}=1$ or $\epsilon^{5j}=1$, respectively, so each
pair agrees over $E$.

\emph{Trace differences.}
At any good power let $\Delta R$ denote the trace of the candidate
minus that of $R$. We claim
\begin{equation}\label{jointcubictable}
 \Delta V_1=\Delta V_2=\Delta Q=a,\qquad
 \Delta r_1=\Delta r_2=\Delta S=b,\qquad \Delta B=2b .
\end{equation}
Both $a$ and $b$ are nonzero at a binary mismatch.
For clarity, use the alternatives of \cite[\S8.6, p.~29]{Goel}
before imposing real nonvanishing. For the binary eigenvalue
ratio $z_i$ put $u_i=z_i+z_i^{-1}$. Base change prescribes
$z_i^3+z_i^{-3}=u_i^3-3u_i$, while the normalized fourth-power
trace
\[
 z_i^2+z_i+1+z_i^{-1}+z_i^{-2}=u_i^2+u_i-1
\]
is common to the two representations.
At order five the cubic transforms differ and sum to $-1$. Thus
\[
 u_1+u_2=-1,\qquad
 -1=(u_1+u_2)^3-3(u_1+u_2)(u_1u_2+1),
 \qquad u_1u_2=-1 .
\]
The transforms then fix the ordering, and the nonzero trace of
the cubed list fixes each binary sign.
At orders one and three a mixed choice from $\{2,-1\}$
would give unequal normalized cubic traces $4c_0,c_0$ in
the notation below. At order two a mixed choice from
$\{-2,1\}$ would make just one of the two traces zero.
Indeed each normalized cubic trace is $u_i$ times the binary
trace. Equality of the normalized cubes therefore forces the
same choice in both slots.

Here are the ordinary and binary traces, valid for the finite
and candidate alternatives. In the first two cases $c_0$ is the
scalar of the cubed list divided by the determinant at this
power. In the last case $e^2$ is three times that determinant.
\[
\begin{array}{c|rrrr|rrrr}
 &V_1&V_2&Q&W&r_1&r_2&S&B\\ \hline
 1&3&3&4&5&2c_0&2c_0&4c_0&6c_0\\
 3&0&0&1&-1&-c_0&-c_0&c_0&0\\
 2&-1&-1&0&1&0&0&0&0\\
 \text{alternative at }2&2&2&3&1&e&e&e&2e
\end{array}
\]
In the last case equality of the normalized cubic traces forces
the same binary trace $e$ in both slots. This proves
\eqref{jointcubictable}. In particular the ordinary four has the
same discrepancy as each ordinary three even at the exceptional
order-two error. The ordinary five has zero discrepancy at that
error. Under $\mathrm{RZ}(KM)$ the last case is excluded by
\cite[\S4.3]{Goel}, giving $\Delta W=2a$ in every case.

\emph{Orders at a common pole.}
Write $[R]_j=L_E^{\mathcal S}(s,R\otimes\theta_j)$
for the finite product with all places above a fixed finite set
$\mathcal S$ of bad rational primes omitted. Equality of the
Euler logarithms on $\Re s>1$ gives the following identities
after meromorphic continuation.
\begin{align*}
 R_j^{\rm o}
   &=\frac{[A_1]_j}{[V_1]_j}
    =\frac{[A_2]_j}{[V_2]_j}
    =\frac{[D]_j}{[Q]_j},
 & (R_j^{\rm o})^2&=\frac{[A_1]_j[A_2]_j}{[N]_j},\\
 R_j^{\rm b}
   &=\frac{[\Pi_1]_j}{[r_1]_j}
    =\frac{[\Pi_2]_j}{[r_2]_j}
    =\frac{[X]_j}{[S]_j},
 & (R_j^{\rm b})^2&=\frac{[C]_j}{[B]_j}.
\end{align*}
In each case $\prod_{j=0}^2R_j=1$ by the match over $M$.
Under $\mathrm{RZ}(KM)$ we have also
$(R_j^{\rm o})^2=[Y_4]_j/[W]_j$.
At $1/2\le\Re\rho<1$ the omitted local and gamma factors do
not change the orders, by the same local bounds as in
\eqref{masspoint}. Write $m_j=\ord_\rho R_j$ in the chosen case.

If $m_j=-h<0$ then the ordinary comparisons give
\[
 o_j(V_1,\rho),\ o_j(V_2,\rho),\ o_j(Q,\rho)\ge h,\qquad
 o_j(W,\rho)\ge0
\]
by holomorphy of the numerators and the monomiality of $W$.
The last bound becomes $2h$ under $\mathrm{RZ}(KM)$.
Adding the bounds gives the asserted ordinary orders. In
particular $\mathrm{Reg}=1+3V_1+3V_2+4Q+5W$ gives
\[
 o_j(\mathrm{Reg},\rho)\ge(3+3+4)h+5o_j(W,\rho),
\]
since the twisted trivial constituent is holomorphic in the strip.
In the binary case the corresponding bounds are
\[
 o_j(r_1,\rho),\ o_j(r_2,\rho),\ o_j(S,\rho)\ge h,\qquad
 o_j(B,\rho)\ge2h .
\]
Here $o_j$ is extended by the same formula to the individual
constituents. In particular
\[
 o_j(2r_1+2r_2+4S+6B,\rho)\ge(2+2+4+6\cdot2)h=20h .
\]
The two cases need not have poles at the same point.

\emph{Induction from lines.}
The ordinary characters $N,T,P_i,W$ are induced from lines on
$D_{10},S_3,C_5,A_4$ respectively, by the restriction table
above and \cite[Proposition 2.3]{Booker}. The remaining
two inductions are from the trivial characters of $A_4$ and
the identity subgroup.

For the binary case take the common finite linear image $G$,
with scalar center $Z$ and common scalar character $\lambda$.
Its derived subgroup contains the determinant-one binary cover, since
it surjects onto $A_5$ and a splitting would give a faithful
two-dimensional representation of $A_5$. The irreducibles
$r_1,r_2,S,B$ have central character $\lambda$ and their degree
squares sum to $60=[G:Z]$. Thus the last entry is
$\Ind_Z^G\lambda$. The induction for $B$ is that of
\cite[\S8.6]{Goel} from the preimage of $D_{10}$.
On the order-five lifts of the rotations the two pairs of binary
weights are $\{\pm1\}$ and $\{\pm2\}$ modulo five.
The weights of $S$ are the four nonzero residues, and those
of $B$ are these four together with zero twice.
Consequently a weight line of $r_i$ on the abelian preimage of
$C_5$ induces $r_i+S+B$ by reciprocity.

On the order-three lifts in the preimage of $S_3$ neither
binary plane has fixed vectors, and $S,B$ each have two fixed
lines in their weight bases. An inverter exchanges the two lines,
the extreme cubic weights for $S$ and the tensors of opposite
rotation weights for $B$. Its square is central and acts by the
same scalar in both cases. Thus either eigenvalue gives the same
line character in both fixed spaces, since the
preimage is generated by $Z$, the order-three lifts and the
inverter. The induction of this character contains $S+B$ and
has degree ten, giving equality. Twisting any of these inductions
by $\theta_j$ simply twists the inducing character by restriction.
All entries therefore have nonnegative strip orders.

\emph{Counting.}
For the chosen case let $U_j$ be the completed version of $R_j^2$,
using the displayed numerator and the first entry of the case
as denominator. We have proved
\[
 |\ord_\rho U_0|=2|m_0|
 \le2\sum_{j=0}^2\max(0,-m_j)
 \le2\sum_{j=0}^2 l_j(\rho).
\]
Choose two distinct good odd rational primes below mismatches,
one for each case. By \eqref{jointcubictable} and the least
residue degree argument in Theorem~\ref{multiplemass}, at
each prime we may prescribe unramified local signs above it
making a grouped coefficient of the corresponding $\log R_0^2$
nonzero. Weak approximation for square classes realizes both
sets of signs by one $\chi$. Enlarge $\mathcal S$ by the rational
primes under the conductor of $\chi$, retaining both chosen primes
in the Euler products. The cases may have different zero ordinates.
The proof of that theorem through \eqref{masssmall} and its
contradiction applies to $U_0$. In the ordinary case the numerator
is a product of two cuspidal standard functions of total degree
six.

The unit-height zero count adds, the functional equations
multiply, the good parameters have modulus one by matching
over $M$, and the total degree still equals the denominator
degree. Thus \eqref{masssmall} fails. Summing over
$\rho=\sigma+i\gamma$ with $\gamma\in I$, $1/2\le\sigma<1$, we obtain
\[
 H\log H\ll\sum_\rho H^{c(\sigma-1/2)}|\ord_\rho U_0|
 \le 2\sum_{j=0}^2\sum_\rho H^{c(\sigma-1/2)}l_j(\rho).
\]
Under the three line hypotheses the pointwise order bound excludes
right-hand divisors off the line. Since $l_j$ is at most half
the first entry's order, the cell estimate \eqref{masscells}
for those three Hecke functions and the final selection of
Theorem~\ref{multiplemass} give the separated assertion.
\end{proof}

Thus in the ordinary test, under the three line hypotheses on
the twists of $N$ for each eligible $\chi$, simultaneous matching
would follow if, for each $\chi$, the number of ordinates in
$[H,2H]$ at which some common twist gives a zero of $N$
of multiplicity at least two and a zero of $T$ of multiplicity
at least three were $o(H\log H)$ along a sequence
tending to infinity. This upper bound remains open. The argument
also leaves the initial two binary matches over $M$ as hypotheses.

\part{Limits of the tensor comparison}\label{comparisonpart}

We return to the distinction in Section~\ref{altintro} between
locating a zero of $\zeta_L$ and determining the sign of an
individual Artin order. Theorem~\ref{sameprices} shows why a
direct comparison of translation matrices cannot determine that
sign in general.

\section{Translation matrices and auxiliary tensors}
\label{oaicompare}
We compare the tensor argument of \cite[Theorem~4.2]{OAI},
based on \cite{ACH,ATG}, with the volume comparison
\cite[Theorem~8.4]{AS} used in Section~\ref{altarith}.
The critical-line theorem for Dedekind zeta functions
\cite[Theorem~1.1]{OAI} locates the possible poles of Artin
$L$-functions in the open strip \cite[Corollary~1.2]{OAI}.
It does not determine the signs of the individual orders there.
We record the consequence of the critical-line argument in
Part~\ref{firstpart} for the relative order bound of
Section~\ref{sixlocal}.

\begin{corollary}\label{import}
The real nonvanishing hypotheses of Theorems~\ref{maincentral},
\ref{nilpotent}, \ref{lowquotient} and~\ref{sixlocaltheorem}
hold for every number field $K$.

In particular, let $K/k$ be finite Galois with solvable group
$G$ and $0<\Re s_0<1$. If
\[
 b(K,G'')=\ord_{s_0}\frac{\zeta_K}{\zeta_{K^{G''}}}
 \le 6+\mathbf1_{2744\nmid |G|},
\]
then $L(s,\chi,K/k)$ is holomorphic at $s_0$ for every
$\chi\in\operatorname{Irr}G$.
\end{corollary}
\begin{proof}
Let $L/\Q$ be a Galois closure of $K$. By Aramata--Brauer
\cite[p.~325]{Brauer73} and Corollaries~\ref{altU} and~\ref{altline},
\[
 \zeta_K(\rho)=0,\quad 0<\Re\rho<1
 \quad\Longrightarrow\quad \zeta_L(\rho)=0
 \quad\Longrightarrow\quad \Re\rho=\tfrac12.
\]
Thus $\zeta_K(\sigma)\ne0$ for $1/2<\sigma<1$.

For $U=G''$ the exact sequence
\[
 1\longrightarrow G'/G''\longrightarrow G/G''
 \longrightarrow G/G'\longrightarrow1
\]
has abelian kernel and quotient. Thus
Theorem~\ref{sixlocaltheorem} applies when $b(K,G'')\le6$.
For $b(K,G'')=7$, the remaining case in the proof of
Corollary~\ref{realorder} requires $7\cdot49\cdot8=2744$
to divide $|G|$.
\end{proof}

\paragraph{Size of the input to the tensor argument.}
Let $K/\Q$ be finite Galois with group $G$ of order $d$.
Put
$F_C=\mathbf{1}_C/|C|$ for a conjugacy class $C$, and
$d_p=(p-1)/p^2$. Use the parameters of \cite[Definition 3.2
and Lemma 3.5, pp.~20, 23]{OAI},
\[
 0<\delta<10^{-3},\qquad a=1/2-\delta,\qquad
 m\asymp X^a,\qquad \xi=\delta/1000 .
\]
Let $b>0$ be fixed and $W_0\ge0$ be uniformly Lipschitz,
supported on $[-(\xi/2)\log m,(\xi/2)\log m]$ with
$\sum_{j\in\mathbb Z}W_0(v+jb)=1$.
For every $s\in[m^{-\xi},m^\xi]$, the line hypothesis for
$\zeta_K$ alone implies
\begin{align*}
 &\sum_{p\ {\rm unramified}}d_p\log p\,
 F_C(\mathrm{Frob}_p)W_0(\log(sp/X))-b/d\\
 &\hspace{2em}=O_K\big(X^{-1/2}m^{3\xi/4}\log^2 X\big)
 =o(X^{-1/2+7\delta}),
\end{align*}
with the Lipschitz bound fixed. Indeed the effective Chebotarev
theorem of Lagarias and Odlyzko \cite[Theorem~1.1]{LO} gives
\[
 \sum_{\substack{p\le y\\p\ {\rm unramified}}}
 F_C(\mathrm{Frob}_p)\log p
 =y/d+O_K(\sqrt y\log^2(2y)).
\]
On the support $y\ge Y=Xm^{-3\xi/2}$. Since $0\le W_0\le1$,
replacing $d_p$ by $1/p$ introduces an error of $O((\log Y)/Y)$.
The weight $W_0(\log(sy/X))/y$ is locally absolutely continuous
on $y>0$ with derivative $O(y^{-2})$ almost everywhere.
Partial summation bounds the remaining error $E$ by
\[
 |E|\ll_K\int_Y^\infty y^{-3/2}\log^2(2y)\,dy
 \ll_K Y^{-1/2}\log^2Y
 \ll_K X^{-1/2+3a\xi/4}\log^2X .
\]
Here $3a\xi/4<7\delta$. Periodization gives the main term
\[
 \frac1d\int_{\R}W_0(u)\,du
 =\frac1d\int_0^b\sum_{j\in\mathbb Z}W_0(u+jb)\,du=\frac bd.
\]

Hence the weighted excess required in \cite[Lemma 3.5]{OAI}
cannot be inferred by substituting a negative order on the line
for the off-line zero. In the explicit formula on p.~22 the
factor $e^{(\rho-1)t}$ has modulus $e^{-t/2}$ for either sign.
A method using the sign must retain more information than that
power of $X$. Theorem~\ref{tracecriterion} identifies the
additional quantity in one such formulation.

\paragraph{An obstruction to a separate tensor-power argument.}
Consider a different possible strengthening of cyclic restriction.
Test the external powers of a virtual order character $Y$ by
\begin{equation}\label{allpowers}
 \langle Y^{\boxtimes n}|_J,\nu\rangle\ge0
 \quad(n\ge1,\ J\le G^n,\ \nu\text{ linear on }J).
\end{equation}
This is a formal test. The local orders for a product extension
have not been identified with these external powers.
It is distinct from the adelic tensor comparison of \cite{OAI}.

\begin{proposition}\label{tensorfailure}
For $G=A_5$ the vector $V+U'-U$ passes all tests at $n=1$
but fails one at $n=2$. Nevertheless the virtual character
\[
 Y=1+V+U'-U
\]
passes \eqref{allpowers} for every $n$, despite its negative
coefficient at $U$. It also passes the field quotient tests.
\end{proposition}
\begin{proof}
The restriction table in the $A_5$ calculation gives the tests
at $n=1$ for $V+U'-U$. An odd permutation induces an
automorphism $\alpha$ interchanging $U,U'$ and fixing $V$.
Write $\Gamma_\alpha$ for its graph and $Z_0=V+U'-U$.
All the characters are real, so
\[
 \big\langle Z_0^{\boxtimes2}|_{\Gamma_\alpha},1\big\rangle
 =\langle Z_0,Z_0\circ\alpha\rangle=1-2=-1,\qquad
 \langle Y,Y\circ\alpha\rangle=0 .
\]
The same table gives
genuine restrictions of $Y$ to all proper subgroups, and
Galois conjugacy gives
$\dim U^J=\dim(U')^J$ for every subgroup $J$. Hence the
fixed dimensions agree with those of $1+V$.

For arbitrary $J$ first project to the coordinates for which
$J$ surjects onto $G$. This projection is a product of diagonal
copies of $G$ on disjoint sets of coordinates, with automorphisms
allowed in each coordinate. Indeed, add the coordinates in
turn. The kernel of projection back onto the old coordinates
has image normal in the new $G$, hence is either $G$ or trivial.
In the latter case the new map from the old product onto $G$
uses just one factor because the factor images are commuting
normal subgroups and $G$ is nonabelian simple.

All other coordinates together give a solvable image since
proper subgroups of $A_5$ are solvable. Write $P,Q$ for
the two images in this order and $N_P,N_Q$
for the kernels of the two projections on $J$. Then
\[
 P/\operatorname{im}_P N_Q\simeq J/(N_PN_Q)
 \simeq Q/\operatorname{im}_Q N_P .
\]
This quotient is perfect and solvable, hence trivial. Thus
$N_Q$ maps onto $P$ and $N_P$ onto $Q$, giving $J=P\times Q$.
Every linear character of $J$ is trivial on the perfect factor
$P$. The $Q$-coordinates contribute a genuine character by
restriction and tensor product.

It remains to compute the mean of the product on a diagonal
block of length $k$. The values of $Y$ on the classes of
orders $1,2,3,5,5$ are $5,1,2,\sqrt5,-\sqrt5$ up to the
ordering of the last two. Automorphisms may interchange the
last classes. The mean times $60$ is therefore
\[
 5^k+15+20\cdot2^k+
 \begin{cases}0& k\text{ odd},\\
 \pm24\cdot5^{k/2}& k\text{ even} .
 \end{cases}
\]
For $k=2$ the minimum is zero, and for even $k\ge4$ already
$5^{k/2}>24$. All the required means are nonnegative.
\end{proof}

\subsection*{The adelic comparison on the order matrix itself}

We test the comparison of Section~\ref{oaicompare} on the matrix of
translates of a virtual character. The key issue is whether the local
invariants distinguish a genuine character from a virtual one.

We give a more direct limitation on applying
\cite[Theorem 4.2]{OAI}. That theorem uses a geometric functional
$H$, the finite-place suprema $B_v$ of admissible local functionals,
and the Euclidean coefficient norms at infinity. The rules of
\cite[Section 4]{OAI} give invariance of $H$ under invertible
maps on the separate legs, and invariance of each finite-place
functional under maps integral with integral inverse at that place.
Indeed if $U$ and $U^{-1}$ are allowed restrictions, monotonicity
alone gives $F(T)=F(U^{-1}UT)\le F(UT)\le F(T)$.
Taking the supremum over the functionals in
\cite[(4.3)--(4.4), p.~29]{OAI} gives equality of $B_v$.
For a class function $Y$ on a group $P$ write
\[
 K_Y=[Y(g^{-1}h)]_{g,h\in P}.
\]
As a two-leg tensor $K_Y$ admits independent changes of basis in
the two factors. Positive semidefiniteness uses a fixed pairing
of the factors.

\begin{theorem}\label{sameprices}
There are two virtual characters $Y_-,Y_+$ on
$P=A_5\times C_2^2$ with integer multiplicities and values in
$\mathcal O_{\Q(\sqrt5)}$, of the same degree and with no trivial
constituent, having the following properties.
\begin{enumerate}
\item $Y_+$ is genuine, $Y_-$ has a negative multiplicity, and
both pass \eqref{allpowers} with $G$ replaced by $P$.
\item For any common placement the two matrices give identical
$H$, identical finite-place coefficient norms and $B_v$ for every
parameter, and identical archimedean Euclidean coefficient norms
in the comparison above. This persists under tensor powers.
\end{enumerate}
These are formal characters. The assertion concerns the data of the
comparison on the bare matrices, without extra tensors specifying
their entries or a pairing of the legs.
\end{theorem}
\begin{proof}
Enumerate the four characters of $C_2^2$ by $\eta_i$.
Let $M=128$, $B=U'+V+W$, and put
\[
 Y_x=\sum_{i=1}^4 (x_iU+MB)\boxtimes\eta_i,\qquad
 x^-=(-7,-3,55,91),\qquad x^+=(105,13,7,11).
\]
Take $Y_\pm=Y_{x^\pm}$. The two lists have sum $136$,
sum of squares $11364$, and are congruent termwise modulo $16$.
The nontrivial prime-power parts of the absolute entries in
either list are $3,5,7,7,11,13$. Thus for each odd prime
the valuation multisets agree. The common degree is $408+48M$.
Character orthogonality at either embedding of $F=\Q(\sqrt5)$
gives, for the Euclidean coefficient norm,
\[
 \|K_{Y_x}\|_{\rm HS}^2=|P|^2(11364+12M^2).
\]
The two matrices have the same image over $F$ since the same
central projectors occur with nonzero coefficients.

We verify the linear tests. Expand an external power over the
choices of the $\eta_i$ in its coordinates. Each resulting linear
twist can be absorbed into the testing character. The untwisted
product factors through projection to $A_5^n$. A testing character
nontrivial on the kernel gives zero by averaging, and otherwise
descends to the projected subgroup. Apply the decomposition in
Proposition~\ref{tensorfailure} there. Each $x_iU+MB$ is genuine
on every proper subgroup by the displayed restriction table.

At the identity, $x_iU+MB$ has value $3x_i+12M\ge11M$.
On elements of orders $2,3,5$ its values are respectively
$-x_i,0,(x_i-M)U(g)$, bounded in modulus by
$135(1+\sqrt5)/2<2M$. Thus for a diagonal block of length
$k\ge3$ the unnormalized mean is at least
$(11M)^k-59(2M)^k>0$. For $k=1$ the mean is zero.
For $k=2$ the common $V,W$ terms contribute $2M^2$ and
the three-dimensional terms contribute either
$x_ix_j+M^2$ or $M(x_i+x_j)$, both at least $-210M$.
This proves the first assertion.

We construct integral invertible left and right maps at every
finite place of $F$. Above two, orthogonality gives the central
projector onto $U\boxtimes\eta_i$ as
\[
 E_i=\frac{U(1)}{|P|}K_{U\boxtimes\eta_i}
    =\frac1{80}K_{U\boxtimes\eta_i}.
\]
Left multiplication by
\[
 I+\sum_i(x_i^-/x_i^+-1)E_i
\]
takes $K_{Y_+}$ to $K_{Y_-}$. Its inverse interchanges the
two lists in each ratio. Both maps are integral since the entries
are odd, $x_i^-\equiv x_i^+\pmod{16}$ and $80=16\cdot5$.

At odd residue characteristic the character table of $C_2^2$
has integral inverse locally. Using it on both sides by
similarity yields the four blocks
$4(x_iK_U+MK_B)$. Pair entries of the two lists by equal
valuation. Away from five, $K_U/20$ is an integral projector
on each block. The same ratio argument applies.

At five use the pairs
\[
 (-7,13),\quad(-3,7),\quad(55,105),\quad(91,11).
\]
In each pair the quotient is a unit congruent to one modulo
five, also for $55/105=11/21$. Thus the same projector gives
an integral invertible map at five as well.

The maps and their inverses remain integral over every extension
at places above the specified place. They preserve each admissible
functional and the maximum norm. Over $F$ they also give equality
of the geometric values. Tensoring these maps and multiplying
the Euclidean norms gives the assertions for powers.
\end{proof}

In particular, the difference in the two matrices is visible
to a measurement outside that list. In the regular decomposition
$K_{Y_x}$ acts on the $\psi$-block with eigenvalue
$|P|\langle Y_x,\psi\rangle/\psi(1)$ of multiplicity $\psi(1)^2$.
Thus
\[
 \frac{\|K_{Y_-}\|_{\rm tr}-\operatorname{tr}K_{Y_-}}{|P|}
 =2\cdot3(7+3)=60,\qquad
 \|K_{Y_+}\|_{\rm tr}-\operatorname{tr}K_{Y_+}=0.
\]
Any use of tensor geometry to separate these signs must retain
additional information, for example through a construction that
couples the two legs. This obstruction does not concern the
auxiliary tensors built from prime congruences in \cite{OAI}.

\subsection*{A sum over scales at the square-root boundary}

Section~\ref{oaicompare} considers the tensor comparison at a fixed
scale. Here we vary the scale and ask which quadratic bounds would allow
a sum of the terms detecting a pole.

The following calculation separates the quadratic term
$m^2/X$ discussed after the arithmetic and geometric bounds
in \cite[(5.2)--(5.3), Theorems~5.5--5.6]{OAI} from the
additional losses in those bounds.
It gives an arithmetic inequality to aim for if the same
auxiliary construction can serve several scales.

In this calculation let $K/\Q$ be finite Galois with group $G$.
Fix $\chi\in\operatorname{Irr}(G)\setminus\{1\}$ and write
$n_\lambda=\ord_{1/2+i\lambda}L(s,\chi,K/\Q)$.
The exclusion of the trivial character removes the pole at one.
Use $d_p=(p-1)/p^2$ as above.
Fix a prime $q$ and write $b=\log q$. Choose nonnegative
$w\in C_c^\infty(\R)$ with $\sum_{j\in\mathbb Z}w(t-jb)=1$,
for instance the convolution of $\mathbf{1}_{[0,b]}$ with a smooth
probability density of compact support. Fix $\gamma\in\R$.
For $X_j=q^j$, $u_{pj}=\log(p/X_j)$ define
\[
 D_j(\gamma)=\sum_{p\ {\rm unramified}}
 d_p\log p\ e^{u_{pj}/2}w(u_{pj})
 \Re\big(\chi(\mathrm{Frob}_p)p^{-i\gamma}\big).
\]
All factors except the last are nonnegative. The signed part
can equivalently be implemented as a difference of two
nonnegative weights by adding $\chi(1)$ and subtracting the
same baseline. The baseline must be retained to the same
precision.

\begin{proposition}\label{multiscale}
Assume the line hypothesis for $\zeta_K$.
Let $1/2<\theta<1$, $R=\lceil\theta\log_q J\rceil$ and
for $J\le j<2J$ put
\[
 m_j=q^{\lceil j/2\rceil-R},\qquad
 c_j=q^{j/2-\lceil j/2\rceil}\in\{1,q^{-1/2}\}.
\]
For large $J$ these multiplicities are positive integral powers
of $q$. Write $\nu_\chi=|G|^{-1}\sum_g\chi(g^2)$.
Then
\begin{align}
 \sum_{j=J}^{2J-1}\frac{m_j^2}{X_j}
 &\le qJq^{-2R}=o(1),\label{quadcost}\\
 \sum_{j=J}^{2J-1}c_jm_jD_j(\gamma)
 +\frac{bJ}{2q^R}\mathbf{1}_{\gamma=0}\nu_\chi
 &=\frac{bJ}{q^R}(-n_\gamma+o(1)).
 \label{linearbenefit}
\end{align}
At a pole the corrected expression tends to $+\infty$ at
order $J^{1-\theta}$. At a regular point it is bounded above
by $o(J^{1-\theta})$. A one-sided upper bound
$o(J^{1-\theta})$ on a subsequence for each fixed $\gamma$
therefore suffices.
\end{proposition}
\begin{proof}
Since $m_j^2/X_j=q^{2\lceil j/2\rceil-j-2R}\le q^{1-2R}$,
the first sum is $O_q(J^{1-2\theta})$. Using
$c_jm_j=q^{-R}\sqrt{X_j}$, the uncorrected sum times $q^R$ is
\[
 \Re\sum_p\frac{\chi(\mathrm{Frob}_p)\log p}{p^{1/2+i\gamma}}
 \sum_{j=J}^{2J-1}w(\log p-jb)+o(1),
\]
omitting ramified primes. Indeed $\sqrt{X_j}e^{u_{pj}/2}=\sqrt p$.
For $\operatorname{supp}w\subset[-L,L]$ we have
$0\le\sum_{j=J}^{2J-1}w(\log p-jb)\le1$, so replacing $d_p$
by $1/p$ introduces an error at most
\[
 \chi(1)\sum_{p\ge q^Je^{-L}}(\log p)p^{-3/2}=o(1).
\]
To evaluate the result first include all prime powers with the
usual coefficients and with argument $k\log p-jb$.
For $W(z)=\int w(u)e^{zu}\,du$, apply the integral calculation
in Proposition~\ref{prime} with $T=jb$, $R=1$ and this fixed
compactly supported weight. Its support need not lie in $(0,1)$,
since on the shifted line $\Re z=-1/4$ the factor $e^{-u/4}$
is bounded there. Before taking real parts this gives
\[
 -\sum_\lambda n_\lambda W(i(\lambda-\gamma))
 \sum_{j=J}^{2J-1}e^{ijb(\lambda-\gamma)}+O(q^{-J/4}).
\]
After dividing by $J$ the geometric sum tends to zero unless
$b(\lambda-\gamma)\in2\pi\mathbb Z$. At those frequencies,
periodization gives
\[
 W(2\pi i k/b)=
 \int_0^b e^{2\pi iku/b}\sum_{j\in\mathbb Z}w(u-jb)\,du
 =b\mathbf1_{k=0}.
\]
Absolute summability permits passage to the limit, leaving
$-bn_\gamma$.
Terms with powers at least three are negligible as before.
For the squares, partial summation as in Proposition~\ref{prime}
gives the $j$th summand as
\[
 \nu_\chi\int_0^\infty w(2\log y-jb)y^{-1-2i\gamma}\,dy+o(1)
 =\tfrac12\nu_\chi e^{-i\gamma jb}W(-i\gamma)+o(1).
\]
The same periodization argument leaves only $\gamma=0$ in the
mean. Subtracting the squares gives the correction on the left
of \eqref{linearbenefit}. Ramified prime powers give a vanishing tail.
\end{proof}

\paragraph{The missing estimate.}
The proof also gives $D_j(\gamma)=O(X_j^{-1/2})$ uniformly
in $j$ for fixed data, by absolute summability before averaging
and the elementary square bound. Thus any fixed loss of a power
of $X_j$ in $m_j$ makes the total contribution on $[J,2J)$ tend to
zero. In the present construction $m_j=X_j^{1/2-\delta_j}$
with
\[
 \delta_j=\frac{R+j/2-\lceil j/2\rceil}{j}
 \asymp\frac{\log J}J,\qquad m_jD_j(\gamma)=O(J^{-\theta}).
\]
Thus the individual contribution tends to zero. Moreover
for any fixed $\xi>0$,
\[
 \frac{m_j^{2+50\xi}}{X_j}
 \gg_{q,\xi} X_j^{25\xi}J^{-\theta(2+50\xi)}\longrightarrow\infty .
\]
The factor $m_j^{2+50\xi}$ enters the angular estimate.
After propagation the corresponding bound involves
$nm_j^{2+60\xi}/X_j$ \cite[\S12.2.2, p.~81]{OAI}.
Thus \eqref{quadcost} alone does not give the required estimate.
The choice $A=\lfloor\sqrt{\log m_j}\rfloor$ also uses
additional digits at each scale.
A comparison for the signed difference with a total error
$o(J^{1-\theta})$ would be needed here. No such estimate
is used in the preceding theorems.

\begin{proposition}\label{weights}
Retain $q,b,w,X_j,\gamma,D_j,\nu_\chi$ and the line hypothesis
of Proposition~\ref{multiscale}. Allow $c_j,m_j$ to vary. Write
\[
 a_j=\sqrt{X_j}D_j(\gamma)+
 \tfrac b2\mathbf{1}_{\gamma=0}\nu_\chi .
\]
Let $P_j\ge1$ be nondecreasing. At a pole, unbounded positive
sum $\sum z_j a_j$ with vanishing quadratic form $\sum P_j z_j^2$ on
finite intervals tending to infinity is possible if and only if
\[
 \sum_{j=1}^\infty P_j^{-1}=\infty .
\]
For sufficiency the $z_j$ can be chosen independently of the
prime sums, on the retained indices with $z_j=c_j m_j/\sqrt{X_j}$,
$1/q\le c_j\le1$ and $m_j$ integral powers of $q$.
For these choices the quadratic form also vanishes with $c_j$ replaced
by one. At a regular point the normalized averages
$\sum z_j a_j/\sum z_j$ for these choices have nonpositive limit.
\end{proposition}
\begin{proof}
The $a_j$ are bounded. Cauchy--Schwarz on any interval $I$ gives
\[
 \left|\sum_I z_j a_j\right|^2
 \le \sup_j|a_j|^2\left(\sum_I P_jz_j^2\right)
                     \left(\sum_I P_j^{-1}\right).
\]
For the converse, Proposition~\ref{multiscale} gives
$\sum_{J\le j<2J}a_j=(-bn_\gamma+o(1))J$.
Use dyadic intervals $I_k=[2^k,2^{k+1})$ and let
$W_k=P_{2^{k+1}}$. Monotonicity gives
\[
 \frac{2^k}{W_k}\le\sum_{j\in I_k} P_j^{-1}
 \le \frac{2^k}{W_{k-1}} .
\]
Hence $\sum_k2^k/W_k$ diverges. Discard blocks with
$W_k>2^{2k}$, whose omitted terms sum to at most $\sum_k2^{-k}$.
Starting at $k=K$, retain enough remaining
blocks for $S=\sum 2^k/W_k$ to reach $K$, stopping at the
first such block. Put $z_j=S^{-3/4}/W_k$ on those blocks,
zero on discarded blocks. Then
\[
 \sum P_jz_j^2\le S^{-1/2},\qquad
 \sum z_j=S^{1/4},\qquad
 \sum z_j a_j=(-bn_\gamma+o(1))S^{1/4}.
\]
For rounding we need $z_j\sqrt{X_j}\ge1$. If the last block
alone contributes more than $K$, use only that block and recompute
$S$. Then $K<S\le 2^k$ on that block. Otherwise $K\le S\le2K$.
Uniformly on retained blocks $S\le2^{k+1}$, so
\[
 z_j\sqrt{X_j}=\frac{q^{j/2}}{S^{3/4}W_k}
 \ge \frac{q^{2^{k-1}}}{2^{3(k+1)/4+2k}}
 \longrightarrow\infty\qquad(K\to\infty).
\]
Set
\[
 m_j=q^{\lceil\log_q(z_j\sqrt{X_j})\rceil},\qquad
 c_j=z_j\sqrt{X_j}/m_j\in[1/q,1].
\]
Replacing $c_j$ by one in the quadratic sum increases it by at
most a factor $q^2$.
\end{proof}

In particular $P_j=\max(1,(\log X_j)^\kappa)$ for $\kappa\ge0$ has
threshold $\kappa=1$. For $\kappa<1$ a single interval
$[J,2J)$ suffices. In the proof $S\asymp J^{1-\kappa}$
there, so the contribution at a pole dominates every fixed power of
$\log J$. The last paragraph of the construction on p.~94 of
\cite{OAI} allows any positive integral $A=o(\log m)$ with
a carry error polynomial in $1+\log\log m$.
At the level of these sizes alone, a \emph{single} common
allowance $A=\lfloor J^{(1-\kappa)/8}\rfloor$ would dominate
that carry error and still be negligible compared with the contribution.
This observation does not give a common output or common
multiplicity certificates for the different scales. In
particular the first-stage argument on pp.~80--81 of
\cite{OAI} needs its surplus before propagation, whereas here
each individual surplus can tend to zero.

\paragraph{Keeping the diagonal in a tensor test.}
One elementary way to retain the pairing lost in
Theorem~\ref{sameprices} is to test a family with the identity
matrix added. For a strip point let $h=\Theta(1)$ and $d=|G|$.
Place the two legs one unit apart. For $h\ge1$ local holomorphy
is equivalent to the rank conditions
\[
 H(jI+K_\Theta)=\log d\qquad(1\le j\le dh,\ j\in\mathbb Z),
\]
with the logarithm in the units of the functional.
At unit distance the geometric value is the logarithm of the
rank by the diagonal formula \cite[pp.~2--4]{SAC} and restriction
in both directions. In the regular
decomposition the eigenvalues, up to duality, are
$\lambda_\chi=d n_\chi/\chi(1)$. These rational numbers are
integers since $K_\Theta$ has algebraic integer entries.
Cyclic restriction gives $|\Theta(g)|\le h$ and hence
\[
 |n_\chi|=|\langle\Theta,\chi\rangle|\le h,\qquad
 |\lambda_\chi|\le dh .
\]
Thus $jI+K_\Theta$ loses rank for some $1\le j\le dh$
exactly when some $n_\chi<0$, by taking $j=-\lambda_\chi$.
For $h=0$ cyclic restriction already gives $\Theta=0$.
Theorem~\ref{alternative} thus implies these full ranks.
A direct derivation from prime congruences would give another
approach to local holomorphy.

\appendix
\section{Extensions of the scalar comparison}\label{volcheck}

Section~\ref{altarith} uses the volume inequality of
\cite[Theorem~8.4]{AS} directly. Here we give additional
arguments for frequency restrictions, measurable sets of
frequencies and simultaneous estimates for scalar blocks.

\subsection{Frequency restrictions for general measures and multi-additive maps}

We isolate the assumptions on the measure and the scalar actions
in the construction of frequency restrictions of \cite[Theorem~8.2 and Corollary~9.4]{SAC}.
The ordinary and weighted Witt vector examples appear in
\cite[Proposition~15.11]{SAC} and \cite[Lemma~8.19]{EMW}.
Here the groups need not have Witt coordinates and the maps
need not be given by polynomials.

We use the ordered limit for finite abelian groups of
\cite[Definitions~4.1, 4.3, 4.8, 4.10--4.11 and 5.9--5.10]{SAC}.
The increment of a test at an argument is the change of value
on adjoining the test, less the change at the zero argument.
The test is determined if its increment vanishes in every
extension. Write $F\le G$ if $G$ determines $F$, $F\vee G$
for the joint test, and $F\wedge G$ for the greatest common
lower bound. For the length $\ell$ put
\[
 |F|_a=\ell(F)-\ell(T_a),\qquad
 D(G\mid F)=\ell(F\vee G)-\ell(F),\qquad
 d(F,G)=D(G\mid F)+D(F\mid G),
\]
where $T_a$ is evaluation at $ae$ for a fixed unit vector $e$.
Differences are taken before passing to real values. We identify
tests at distance zero \cite[Propositions~5.11--5.12]{SAC}.
At lower level $a$, the pullback $c^*F$ at $x$ is the joint
test of $T_a(x)$ and $F(cx)$ \cite[Definition~4.24]{SAC}.

Let $I$ be a closed arc of positive length in
$\{n\in\R^2:|n|=1,\ n\cdot e>0\}$. Put
\[
 n'=n/(n\cdot e),\qquad \Gamma_I=\{rn':n\in I,\ r\ge0\},
 \qquad t=1/r\quad(r>0).
\]

Let $\nu$ be a measure equivalent to area on the punctured cone,
finite on $r\ge\delta$ for every $\delta>0$. On subsectors use
its restriction. Identify functions equal $\nu$-almost everywhere. For every real $a$, $B\in\R^2$ and $s>0$ assume
tests $Q_a(B,s)\ge T_a$ with
\[
 |Q_a(B,s)|_a=\int (n'\cdot B-st-a)_+\,d\nu .
\]
They commute with restriction and vertical translation of both
$ae$ and $B$, increase with $n'\cdot B$ in pointwise order and satisfy
\[
 Q_a(B,s)\vee T_h=Q_h(B,s)\quad(h\ge a),\qquad
 Q_a(\alpha B+(1-\alpha)ae,\alpha s)\le Q_a(B,s)
 \quad(0<\alpha<1).
\]
Assume a commuting monoid of endomorphisms $c$ with assigned
values $k(c)\ge0$ additive under composition, at least one positive.
All actions and multi-additive maps below are defined on the
finite groups at common indices. For each finite calculation
assume the identities hold on a common set in the ultrafilter
and commute with restriction to subsectors.
Pullback at the lower level $a$ is required to satisfy
$c^*Q_a(B,s)=Q_a(B,s+k(c))$.

\begin{proposition}
For every bounded measurable $f\ge a$ equal to $a$ near $r=0$
there are tests $W_a[f]\ge T_a$ preserving maxima, minima,
sector restriction and vertical translation, with
\[
\begin{aligned}
 |W_a[f]|_a&=\int(f-a)\,d\nu,&
 D(W_a[g]\mid W_a[f])&=\int(g-f)_+\,d\nu,\\
 W_a[a\vee(n'\cdot B-st)]&=Q_a(B,s),&
 (c^*W_a[f])\vee T_h&=W_h[h\vee(f-k(c)t)]\quad(h\ge a).
\end{aligned}
\]
\end{proposition}
\begin{proof}
We adapt \cite[\S\S8.2--8.5]{SAC}. For a lattice expression $F$
in vertical tests $Q_a(ye,s)$ let $f$ be the same expression in
$a\vee(y-st)$. Write $\{t:f(t)>h\}=(0,x_h)$, allowing $x_h=0$.
Choose $S$ larger than all parameters $s$. Interpolation at lower level $h$
with $\alpha=s/S$ gives
$F\vee T_h\le J_h=Q_h((h+Sx_h)e,S)$.
Indeed this holds for one test, including $y\le h$ by zero increment.
The bounds are nested in $x_h$, and joining with $T_h$ sends
a meet below the meet of the images.

By the length valuation \cite[Proposition~4.22]{SAC}, for $j\ge h$,
\[
 |F\vee T_h|_h-|F\vee T_j|_j
 \le |J_h\wedge T_j|_h
 =\int\min\{S(x_h-t)_+,j-h\}\,d\nu
 \le (j-h)\nu\{f>h\}.
\]
Sum from $a$ to $\sup f$, where the remaining increment vanishes.
The decreasing level masses are bounded by $\nu\{0<t<x_a\}$.
Refinement gives $|F|_a\le\int(f-a)\,d\nu$. Equality for the
generators passes to both join and meet by the valuation identity.
Subtraction gives the defect formula.

For $M(F)=c^*F\vee T_h$, $k=k(c)$, preservation of joins and
monotonicity give $M(F)\le W_h[h\vee(f-kt)]$.
If $f>h+kt$ anywhere, let $t_0$ be the right endpoint of this
initial interval. The single test $Q$ at lower level $a$ with function
$g=a\vee(f(t_0)+S(t_0-t))$ lies above $f$ before $t_0$ and below
it afterwards in function order. Contraction of defects gives
\[
 |M(F)|_h\ge |M(Q)|_h-D(Q\mid F)
 =\int\big((g-kt-h)_+-(g-f)_+\big)\,d\nu
 =\int(f-kt-h)_+\,d\nu .
\]
Comparable tests of equal finite increment agree. The empty case
follows from the upper bound. Nonincreasing radial steps follow by
approximating a step of height $y>a$ on $(0,L)$ by
$Q_a(ye,\epsilon)\wedge Q_a((a+SL)e,S)$ as $\epsilon\downarrow0$,
$S\to\infty$. Finite maxima and rounding now give all nonincreasing
radial functions by metric completeness \cite[Proposition~5.12]{SAC}.

For radial $f$ Lipschitz in $t$ take $H\ge\sup f$, $f=a$ past $L$,
and a power $c$ of a fixed positive action with $k=k(c)$ large
enough that $f-kt$ decreases weakly. Use a lower level $b\le a-kL$.
Write $\langle v\rangle$ for the test at $b$ for $v$ on $(0,L]$
and $b$ elsewhere. Pull by $c$ gives an interval isomorphism
\[
 [\langle a\rangle,\langle H\rangle]\longrightarrow
 [\langle a-kt\rangle,\langle H-kt\rangle]
\]
by \cite[Lemma~4.28]{SAC}, since both endpoint differences equal
$(H-a)\nu\{0<t\le L\}$. Take $U$ mapping to $\langle f-kt\rangle$
and set $W_a[f]=U\vee T_a$. Increasing $b$ within its range joins
$U$ with the new lower level. Increasing $H,L$ and the power to $c'=cd$
after lowering $b$ to satisfy $b\le a-k(c')L'$ replaces $U$ by $U\vee\langle a\rangle'$
since its pull is
$d^*\langle f-kt\rangle\vee\langle a-k(c')t\rangle'
=\langle f-k(c')t\rangle'$, with primes denoting the enlarged range.
The final join absorbs both changes. Uniqueness gives restriction
and translation, and recovers the old tests for nonincreasing $f$.

Joining with $T_a$ preserves the full endpoint difference by the
step formula, hence every intermediate increase by contraction.
This gives $\int(f-a)\,d\nu$. Maxima are preserved with common
choices, hence also minima by the valuation identity. For any action
$d$ take $H\ge h\ge a$. In the analogous interval starting at
$\langle h\rangle$, $d^*U\vee\langle h\rangle$ pulls by $c$ to
$\langle (h\vee(f-k(d)t))-kt\rangle$ by commutation. Joining
with $T_h$ proves the combined rule.

The metric is now $L^1(\nu)$. Approximate radial steps by linear
ramps and splice over angular partitions \cite[Theorem~5.5]{SAC}.
Rectangles generate the completed measurable sets up to null sets
on each finite range $0<t\le L$, so completeness gives all functions.
On each angular piece bound a general test by vertical tests
at the minimum and maximum of $n'\cdot B$. Their functions converge
together uniformly on a common finite-measure range as the mesh
tends to zero, proving the test identity.
\end{proof}

\begin{proposition}
Allow different such groups and measures on input sectors $I_i$
and an output sector containing them, with a common vertical.
Let $M$ be multi-additive on $m\ge1$ inputs. Assume in every
context that input evaluations at a common lower level determine the output evaluation
there and input tests at a common $B$ determine the output test
at $B$ with parameter the sum of their parameters. Assume actions $c_i(j),c(j)$
of common value $jk_0$, $j\ge0$ integral, $k_0>0$, starting at the identity,
with $M((c_i(j_i)x_i)_i)=c(\sum_i j_i)M((x_i)_i)$.
Put $E_f(\xi)=rf(\xi)$ and $E_f(0)=0$. If the $W_a[f_i](x_i)$ are all determined,
then $W_a[g](M((x_i)_i))$ is determined whenever pointwise
representatives satisfy
\[
 E_g\Big(\sum_i\xi_i\Big)\le\sum_i E_{f_i}(\xi_i)
 \qquad(\xi_i\in\Gamma_{I_i}).
\]
\end{proposition}
\begin{proof}
First take lower semicontinuous inputs and fix
$a<h<g(\xi_*)$, $r_*=\xi_*\cdot e>0$. For each input tuple choose
$B,s_i$ with $\xi_i\cdot B-s_i<E_{f_i}(\xi_i)$ and
$\xi_*\cdot B-\sum_i s_i>r_*h$. Indeed take the $s_i$ just above
their lower bounds, using a large positive multiple of
$\xi_*-\sum_i\xi_i$ for $B$ if nonzero, and the hypothesis otherwise.
The strict inequalities persist locally, including at zero.
For $R>m+r_*(h-a+1)$ and any input radius exceeding $R$ take
$B=(a-1)e$, parameter $1-R$ on that input and $1$ elsewhere.
On the remaining compact product use a Lebesgue number to partition
each cone into finitely many small cells, one containing a neighborhood
of zero. Add the tail as a cell. Choose one list per tuple of cells.
All output inequalities persist on a common neighborhood away from zero.

For one input collect all pairs $(B,s)$ required on each cell $C$.
Choose $k_C=j_Ck_0$ making all $s+k_C>0$, with $j_C=0$ on the
cell containing zero. Choose a common $b\le a$ so low that $b+k_C/r\le a$
on each punctured cell. The join of its shifted tests at $b$
has function $F_C$ with $F_C+k_C/r\le f_i$ on that cell.
As in \cite[Lemma~9.7]{SAC}, request a decomposition
$x_i=\sum_C c_i(j_C)y_C$ with these joins on $y_C$.
Its test has function $\min_C(F_C+k_C/r)$. Indeed, starting with
the cell containing zero, each transfer with current upper function $F$ has
function $\min(F,F_C+k_C/r)$ by \cite[Proposition~4.27]{SAC}.
This candidate lies below $F$, pulls to at most $F_C$ and has
exactly the required loss $\int(F-k_C/r-F_C)_+\,d\nu_i$.
Joining with $T_a$ therefore gives a determined test.

Adjoin the joint tests for these decompositions for all inputs.
Their increments vanish. In this extension we may use the
summands $y_C$ with the stated tests as in \cite[Lemma~9.7]{SAC}.
In the multi-additive
expansion each tuple gives a test of parameter $\sum_i s_i+K$ on
the unscaled image, $K=\sum_i k_{C_i}$. On the common neighborhood
it dominates $b\vee(h-K/r)$, the pull of height $h$ there with
lower level $b$ elsewhere. Addition, raising the lower level and cut
\cite[Lemma~4.9 and Proposition~5.11]{SAC} give this local height
on the output at lower level $a$. For each rational $h>a$ take a countable
subcover of $\{g>h\}$, clip the functions by $g$ and take successive
finite joins. Dominated convergence and closedness of the determination relation finish
this case. For measurable inputs round upwards and enlarge the
finitely many upper level sets to open sets on a range $r>\delta$
of finite measure. This gives lower semicontinuous majorants with
total $L^1$ error below any $\epsilon>0$. Adjoining the majorants increases the length
by at most $\epsilon$ in every extension by the defect bound.
Attaching the output first thus bounds its increment by $\epsilon$.
\end{proof}

\subsection{Dilation averages and separated intervals}

We give a direct construction of the invariant mean used in
\cite[\S5.1, p.~38]{AS}. For a finite set $\{s_1,\ldots,s_m\}$
of positive numbers and an integer $n\ge1$ average a bounded
function $f$ on $(0,\infty)$ by
\[
 n^{-m}\sum_{0\le j_1,\ldots,j_m<n}f\Big(\prod_i s_i^{j_i}\Big).
\]
Replacing $f$ by $f(s_i\,\cdot)$ changes only two opposite faces,
so the absolute change is at most $2\|f\|_\infty/n$. Direct the sets by inclusion
and $n$ by size. A cluster point in $\prod_f[-\|f\|_\infty,\|f\|_\infty]$
is positive, linear, normalized and invariant under every dilation.
Take the positive-scale mean before this mean as in \cite[\S5.1]{AS}.

In the setting of \cite[Theorem~5.1]{AS} over a totally imaginary
finite Galois field $E/\Q$, take $d$ integral variables $x$ of common
sector mass $\omega$, each with the same list $J$ of reciprocal
intervals $[q_i,p_i]$ indexed by $\sigma_i\in\operatorname{Gal}(E/\Q)$.
Suppose intervals with the same automorphism have positive gaps.
Put $m_i=p_i-q_i>0$, $R(J)=\sum_i m_i$ and take $Y>0$ with
$\operatorname{avg}_{x,\iota}\mathbb E|\iota x|^2\le Y^2$,
averaging over variables and embeddings and taking expectation over
assignments. With $A(J)$ the embedding average in \cite[(5.2)]{AS},
an upper bound for the archimedean contribution is
\[
 \omega d\big(A(J)+R(J)\log Y+O_J(Y^{-2})\big).
\]
For $\iota c_\iota=\bar\iota$, pair $\sigma$ with $c_\iota\sigma$,
allowing an absent partner. Reflect the intervals of the second
automorphism to $[-p_i,-q_i]$. The resulting intervals are
separated since $q_i>0$ and the original intervals for each
automorphism have positive gaps. For each nonempty pair let
$r$ be its total width and put
\[
 V_\sigma=\mathbb E|\iota\sigma x-\mathbb E\iota\sigma x|^2 .
\]
By \cite[Corollary~5.10, (5.24) and Lemma~5.11]{AS} with $Z=Y$,
the excess over the pair's kernel contribution before multiplication
by $\omega$ is $r(\log Y-1/2)+(rV_\sigma+\operatorname{Tr}G)/(2Y^2)$.
The trace of the pair's unscaled matrix $G$ is uniformly bounded
by \cite[(5.26)]{AS} on compact families of such lists with fixed
automorphisms, positive endpoints and widths, and positive
gaps for each automorphism.
Conjugation preserves variance and $\iota\mapsto\iota\sigma_i$
permutes embeddings. Thus
\[
 \operatorname{avg}_{x,\iota}\sum_{\rm pairs}rV_\sigma
 \le\sum_i m_i\operatorname{avg}_{x,\iota}\mathbb E|\iota\sigma_i x|^2
 \le R(J)Y^2 .
\]
This cancels the total subtraction $R(J)/2$. The error is uniform
on the stated compact families and independent of the upper levels,
the number of variables, their sector mass and the frequency scale.

\subsection{Measurable bands for the Witt vector comparison}\label{ahmeaswitt}

The height functions of \cite[Definitions~8.1--8.2, p.~69]{EMW} and
\cite[\S6.1, p.~72]{AS} are piecewise continuous on finite
partitions. We extend the column calculation and the counting
of arithmetic jets, including at ramified places, to bounded
measurable heights. For the related approximation of unramified
jet orders see \cite[Corollary~15.21, pp.~157--159]{SAC}.

Fix a totally imaginary finite Galois extension $E/\Q$, an
embedding into $\mathbb C_p$ inducing $v\mid p$, and the rescaled
limit system of \cite[\S6.1]{AS} without extra generators.
Write $R$ for its ring, $\kappa>0$ for its scale, $u=r/\kappa$
for relative frequency, and
\[
 dB=du/u,\qquad dR=du/u^2 .
\]
Fix one sector of positive mass $\omega$ and a lower level $a$.
The normalized increment $c(F)$ of a test $F$ above evaluation $T_a$ is its
increment on an independent variable known at $a$, divided by
$\omega$. Write $F\vee G$ for the joint test and $F\wedge G$ for
the greatest common lower bound in the order of determination.
For a homomorphism $M$, $M^*F$ tests the image, retaining the
source evaluation at $a$. Write $K_MF$ for the greatest test
$G\le F$ with $M^*G=T_a$. Here $G\le F$ means that $F$
determines $G$.

Fix $m>N\ge1$ integral. Write $W_N$ for the ordinary $p$-typical
Witt vectors of length $N$ and put
\[
 B_N=W_N(R/pR),\qquad A=W(\mathcal O_{\mathbb C_p^\flat}),
 \qquad S=A\otimes_{\mathbb Z}\mathcal O_E .
\]
Use the coefficient map $A\to B_N$ of \cite[\S6.3, p.~77]{AS}
with root index $m$. For each fixed finite calculation the
coefficient maps and all required identities hold simultaneously
on a set in the defining ultrafilter. Let $F(h)$ denote the weighted test on
$B_N$ with weights $p^{i-m}$, $0\le i<N$, and upper level
$a+h(u)$ as in \cite[(6.6)--(6.7)]{AS}. On a product take the
join over the coordinates. In particular use an integral basis
on $B_N\otimes_{\mathbb Z}\mathcal O_E$.
For $g\in\operatorname{Gal}(E/\Q)$ let $r_g$ generate the kernel
of $S\to\mathcal O_{\mathbb C_p}$, $b\otimes z\mapsto\theta(b)g(z)$,
where $\theta$ is Witt evaluation \cite[\S6.2, (6.2)]{AS}. With
$\iota\colon\mathcal O_E/p^N\hookrightarrow B_N\otimes_{\mathbb Z}\mathcal O_E$
induced by $W_N(\mathbb F_p)\subset B_N$, put
\[
 J_j(g,h)=\iota^* K_{r_g^j} F(h)
\]
as in \cite[Definition~6.7]{AS}, using multiplication by $r_g^j$.

All bands below are measurable subsets of compact subintervals
of $(0,\infty)$, taken modulo null sets. A band is simple for
$q>1$ if almost every orbit $q^{\mathbb Z}u$ meets it at most
once, and full simple if almost every orbit meets it once.
Heights are nonnegative, bounded and measurable, and vanish
off the indicated bands.

\begin{proposition}\label{ahmeasjet}
For $uh(u)\le p^{m-N}\log p$ almost everywhere the tests $F(h)$
extend uniquely by continuity in $L^1(dB)$. On a band simple
for $q=p^f$, $f\ge1$ integral, restriction to $W_N(\mathbb F_q)$
preserves the normalized increment. For $h=t\mathbf1_I$ on a full simple band
the restriction is $T_{a+t}$.

For $0<x\le p^{m-N}\log p$ in $(\log p)\Q$, let $T_x^{\flat}$
be a Teichm\"uller lift of tilt valuation $x$, and put
$D=A/(p^N,T_x^{\flat})$. On $d\ge1$ copies of $B_N$ correct
$F(x\mathbf1_I/u)$ by lifts of generators of a finitely generated
submodule $U\subset D^d$, writing $K_U(I)$ for the result.
For every measurable band $I$,
\[
 c(K_U(I))=\lambda(D^d/U)\int_I dR ,
\]
where $\lambda$ is the sum of valuation lengths of the successive
$p$-power layers as in \cite[Lemma~6.2]{AS}. The sum, intersection
and matrix pull identities of \cite[Lemma~6.4]{AS} persist.

Let $Q_v$ be the size of the residue field and $e_v$ the
ramification index. Take positive integers $J,n$ with
$N\ge J+n-1$. At fixed $g$ take a nonempty finite list of orders
$1\le j_i\le J$ and heights $h_i$ on a common band simple
for $Q_v$, with
\[
 u h_i(u)\le X=\min(n,p^{m-N})\log p\quad\text{almost everywhere}.
\]
Then
\[
 c\Big(\bigvee_i J_{j_i}(g,h_i)\Big)
 =\sum_{l=1}^J\int\max\big(\{h_i(u):j_i\ge l\}\cup\{0\}\big)\,dB .
\]
The same sum gives the joint increment per unit mass on a fixed
lift to $\mathcal O_E/p^N$ of an independent uniform residue
modulo $\pi_w^b$ at $w=g^{-1}v$, where $\pi_w$ is a uniformizer
and $\max_i j_i\le b\le e_vN$. For finitely many independent
such residues the sums add, allowing different $g,b$ and bands.
All variables start at $a$. The lifts may depend on all variables.
Additional independent uniform variables in finite abelian
groups $Y$ on the same sector may enter the lifts, with
evaluation at $t_Y\ge a$ adding
$(t_Y-a)\log|Y|$ per unit mass.
\end{proposition}

\begin{proof}
On one copy the distance per unit mass between two admissible
piecewise continuous tests is
\[
 \delta(F(h),F(k))=c(F(h)\vee F(k))-c(F(h)\wedge F(k))
             =N\int|h-k|\,dB
\]
by \cite[Lemma~8.19 and \S8.4]{EMW}. For $d$ copies the
right side is multiplied by $d$. The metric is complete,
and joins, meets and pulls contract distances in each argument
\cite[Propositions~5.11--5.12]{SAC}. Correction also contracts
by \cite[Definition~6.1 and (6.1)]{AS}. Thus any admissible
approximation defines a unique limit, including after correction
and restriction. For a fixed argument known at $a$, replacing
one test by another changes a joint increment per unit mass by
at most this distance, by \cite[Proposition~4.13]{SAC}.

Here is an approximation preserving simplicity for the whole
list. Cover its common radial range by the periods
$q^s[1,q)$ for finitely many consecutive integers $s$. On $[1,q)$
record the unique shift selecting the band, or record absence.
This gives a finite measurable partition. Subdivide $[1,q)$
into intervals of mesh tending to zero. On each interval retain
the most frequent record in $dB$ measure, breaking ties in a
fixed order. For a full band use only shifts. The error in
measure tends to zero. Indeed interval averages of the record
indicators converge in $L^1(dB)$ by density of continuous
functions and contractivity of averaging. Wherever the selected
record is wrong, the average of the true indicator is at most
$1/2$. Dilating the chosen intervals by their indicated powers
gives simple bands $I_k$ with $\int_{I_k\triangle I}dB\to0$,
since dilation preserves $dB$. They remain full in the full case.

On all translates $q^s$ of the base partition within these
periods take the $dR$ averages $E_{i,k}$ of $E_i(u)=uh_i(u)$.
They stay in $[0,X]$ and converge in $L^1(dR)$ by the same
density argument. Since the periods lie in a fixed compact
positive range,
\[
 \int|\mathbf1_{I_k}E_{i,k}-E_i|\,dR
 \le \int|E_{i,k}-E_i|\,dR+X\int_{I_k\triangle I}dR=o(1).
\]
Division of $\mathbf1_{I_k}E_{i,k}$ by $u$
gives admissible piecewise continuous heights converging in
$L^1(dB)$. This works with any fixed common energy ceiling.
Without simplicity one may average on ordinary interval
partitions of the compact range and use all averages.

Apply \cite[Lemma~8.20]{EMW} to the simple approximations.
For the full constant-height assertion with $t>0$, first
discard the null part above $p^{m-N}\log p/t$. Subdivide the
base also at the points $q^{-s}p^{m-N}\log p/t$ in $[1,q)$.
Every selected shift then respects the cutoff throughout its
interval up to endpoints. Thus $t\mathbf1_{I_k}$ is admissible
and the restricted tests all equal $T_{a+t}$. The case $t=0$
is immediate.

For the column assertion approximate $I$ in measure by finite
unions of intervals in its compact range. Keep $x$, all columns
and all matrices fixed. The identities in \cite[Lemma~6.4]{AS}
pass to the limit by the distance estimates, including
independence of the generating lifts. Finally apply
\cite[Lemma~6.14 and Theorem~6.8(vi)]{AS} to the simultaneous
simple approximations with $q=Q_v$, holding every lift fixed.
The left sides converge by the joint increment bound, and
each layer maximum changes in $L^1(dB)$ by at most the sum
of the height errors. This proves both counting assertions.
\end{proof}

\subsection{Simultaneous estimates for scalar blocks}

For the scalar blocks of Section~\ref{altarith}, we describe
a finite selection argument and a choice of intervals covering
one period in the construction of \cite[\S\S7--8]{AS}.

\paragraph{Selecting one candidate for three tests.}
For scalar blocks one can shorten the selection in
\cite[Proposition~7.21, pp.~136--140]{AS}. We give the argument
for the three tests used in the comparison of volumes.
Use the packet data of \cite[\S8.3, (8.9)]{AS} over a totally
imaginary Galois field $E/\Q$, with integral vectors $L_i$,
scalar blocks and zero finite weights. Write $e=[E:\Q]$,
$X=(x,y)$ with $k$ coordinates of $x$ and $r$ of $y$,
$n=k+r$, and let $Z$ be the $n$ auxiliary coordinates.
The $L_i$ span $E^r$, and those with positive order at a given
$(g,u)$ are independent. Fix a nonempty finite set of rational
primes and let $S_0$ consist of all places above them.
Choose the primes so that $S_0$ contains the supports of the
local volumes, all packet and leaf contacts, and the valuations
of the conjugates of the determinants in \cite[Definition~8.1]{AS}.
On $(X,Z)$ use the matrices
\[
 M_0X=\big((x_i-L_i y)_{i=1}^k,y\big),\qquad
 M_{\rm p}=\begin{pmatrix}M_0&0\\0&I_n\end{pmatrix},\qquad
 M_{\rm m}=\begin{pmatrix}M_0&M_0\\0&I_n\end{pmatrix}.
\]
These are unimodular over $\mathcal O_E$. For the scalar
order $Q_h$ write $\Delta_h=R(Q_h)/e$. Choose fixed depths
$t_1>\cdots>t_r>0$ and $U>t_1+1$ as in \cite[\S8.3]{AS},
with each gap down to zero greater than $2+2\max_h\Delta_h$
among the $t_h$ and zero. At fixed $S_0$ take the gaps and
$U$ sufficiently large for \cite[Theorem~6.21 and \S8.3, p.~150]{AS}. With $\mathbf1_j,\mathbf0_j$
the constant vectors of length $j$, put
\[
 d^0=(U\mathbf1_k,(t_h)_h,\mathbf0_n),\qquad
 d^-=(U\mathbf1_k,(t_h-\Delta_h)_h,\mathbf0_n).
\]
The three pairs $(M_j,d_j)$ are $(M_{\rm p},d^0)$,
$(M_{\rm p},d^-)$ and $(M_{\rm m},d^0)$.
The finite weights vanish, so $T^v=T^0$. The third test
is $Y$ of \cite[\S8.5, p.~159]{AS}.
Each depth vector lies in
$K=\{v\in\R^{2n}:U\ge v_1\ge\cdots\ge v_{2n}\ge0\}$, with the coordinates
here denoting increments over the base. Use $h_*=U$ in
\cite[Theorem~7.4]{AS}.

As in \cite[proof of Proposition~7.21, p.~136]{AS}, include
the $k+1$ unmarked coordinates $Y_0$ and their paired
auxiliary coordinates before applying Lemma~7.19 there.
At the selected position restrict to $(X,Z)$, retaining every
index $\alpha$. For each large integer $G$ take the $G^2$ candidates at the
level of \cite[Lemma~7.19]{AS}. For candidate $c$ write
\[
 D_c(M,d)=G^{-40}\sum_{L=1}^{G^{40}}
 \big(\Pi_L(M,d)-I_{L,c}(M,d)\big).
\]
Here $I_{L,c}$ is the normalized zero-scale increment over
the base for the primed outputs transformed by $M$, and
$\Pi_L$ is the linear prediction of \cite[\S7.6, p.~133]{AS}.
All three tests are fixed independently of $G,c,L$, so the
matrix bounds hold for large $G$. The candidates are common
to the tests since the level is selected before choosing the
test. By \cite[(7.21)]{AS}, $D_c(M,d)\ge-o(1)$ uniformly
on $K$ for these matrices. For any fixed interior $d$,
the estimate immediately following \cite[(7.32), p.~139]{AS}
gives $G^{-2}\sum_c D_c(M,d)\le o(1)$.

To include ties and zero increments, fix one interior vector
$a\in K$. Each $(a+d_j)/2$ is interior. Convexity of the
zero-scale increment in the depths \cite[p.~140]{AS} gives
\[
 D_c(M_j,d_j)\le 2D_c(M_j,(a+d_j)/2)-D_c(M_j,a).
\]
Thus $G^{-2}\sum_c D_c(M_j,d_j)=o(1)$ for each $j$.
Choose $c_0$ minimizing the sum of the three deficits. Then
\[
 \sum_{j=1}^3D_{c_0}(M_j,d_j)
 \le G^{-2}\sum_{c=1}^{G^2}\sum_{j=1}^3D_c(M_j,d_j)=o(1).
\]
Each summand is bounded below by $-o(1)$, hence
$\max_j|D_{c_0}(M_j,d_j)|=o(1)$. This selection works for
any fixed finite list and requires only finitely many interior
estimates. The choice is made after averaging over $L$.

\paragraph{A common period for scalar blocks.}
For the same scalar data the period in
\cite[Proposition~8.8, pp.~151--152]{AS} can be covered by
consecutive bands for every sufficiently large completely split
prime $P$. Use relative frequency $u$ and fix $0<\eta<1/3$.
Choose $\delta>0$ sufficiently small in \cite[Lemma~8.6]{AS}
for all pairs $(h,\sigma)$ of a block and an automorphism of $E$,
with $\rho=\exp(\delta)<2$ and
$(1-\rho^{-1})\max_h\Delta_h\le\eta$.
The scalar calculation in \cite[p.~148, following (8.6)]{AS}
gives on \emph{every} sufficiently high band $[s,\rho s]$,
$s=\rho^m$, a nonzero $\chi\in E$ in the lattice
$\Lambda_{h,\sigma}(s)$ of \cite[\S8.2]{AS} satisfying
\[
 \log\max_{\iota:E\hookrightarrow\mathbb C}|\iota(\chi)|
 \le s(-\Delta_h+\eta).
\]
The scalar may depend on the pair and the band. A common
threshold for $s$ exists by finiteness.

Fix a finite set $S\supseteq S_0$ of finite places.
At fixed $G,L,S,\eta,\delta$ let $P$ tend to infinity through
completely split primes above this threshold and put
$m_0=\lceil\log P/\delta\rceil$. For every pair use the
same $m_0$ bands with $m_0\le m<2m_0$. Their union in
$\log u$ is
\[
 [m_0\delta,2m_0\delta]\supseteq
 [m_0\delta,m_0\delta+\log P).
\]
All lower endpoints in $u$ are at least $P$.
Intersect the bands in log frequency with the half-open
interval on the right and assign each common endpoint to
the band on its right. Projection modulo $\log P$ then
covers the circle exactly once. The full bands remain
available for substitution, and the restrictions give the
single period needed for the residue calculation of
\cite[pp.~152--153]{AS}. The number of bands per pair is
$O_\delta(\log P)$, as required in that proposition.

\section{The classical zero-free estimate at a fixed modulus}\label{ahfixedmodulus}

The truncation argument in \cite[Lemma~9.6, pp.~175--176,
and its proof on p.~181]{AS} uses a classical zero-free region
for a finite family of Dirichlet functions. We give the argument
for that input to explain why the auxiliary prime can be fixed
before taking the truncation limit.

\begin{lemma}
Fix an odd prime $\ell$. For each character $\chi$ modulo $\ell$
let $\chi^*$ be its inducing primitive character of conductor
$Q\in\{1,\ell\}$. Put $\delta=\mathbf1_{Q=1}$, and let
$\epsilon\in\{0,1\}$ satisfy $(-1)^\epsilon=\chi(-1)$. Write
\[
 \Xi_\chi(s)=(s(s-1))^\delta
 (Q/\pi)^{(s+\epsilon)/2}\Gamma((s+\epsilon)/2)L(s,\chi^*).
\]
There is $c_\ell>0$ such that for all these characters and all
$T\ge1$,
\[
 \Xi_\chi(\beta+i\gamma)=0,\qquad T\le 1+|\gamma|<2T
 \quad\Longrightarrow\quad
 \min(\beta,1-\beta)\ge\frac{c_\ell}{1+\log T}.
\]
\end{lemma}
\begin{proof}
The classical continuation and functional equation for primitive
Dirichlet functions, including $\zeta_\Q$ when $Q=1$, give an
entire function $\Xi_\chi$ of order one whose zeros are preserved
by $s\mapsto1-\bar s$
\cite[Ch.~VII]{N}, \cite[(2-3)--(2-8)]{TZzero}.
The Euler product and this reflection put the zeros in the
closed strip $0\le\Re s\le1$.

Write $\omega$ for a zero, counted with multiplicity. Hadamard
factorization \cite[Ch.~5, Theorem~5.1]{SteinShakarchi} gives
\[
 \frac{\Xi_\chi'}{\Xi_\chi}(s)
 =b_\chi+\frac{\ord_0\Xi_\chi}{s}
 +\sum_{\omega\ne0}\left(\frac1{s-\omega}+\frac1\omega\right).
\]
Since $0\le\Re(1/\omega)\le|\omega|^{-2}$ for $\omega\ne0$
and $\sum_{\omega\ne0}|\omega|^{-2}<\infty$, the constant real
parts are absolutely summable. For $s=\sigma+it$,
$1<\sigma\le2$, Stirling's formula \cite[(5.11.2)]{DLMF} gives
\[
 -\Re\frac{L'}L(s,\chi)
 \le\delta\Re\frac1{s-1}
      -\sum_\omega\Re\frac1{s-\omega}
      +O_\ell(\log(3+|t|)).
\]
Here the sum includes any zero at the origin. Replacing
$L(s,\chi^*)$ by the function modulo $\ell$ changes the
logarithmic derivative by at most $(\log\ell)/(\ell-1)$,
from the missing Euler factor in the principal case.

For every real $t$ the expression
\[
 -\Re\left(
 3\frac{\zeta_\Q'}{\zeta_\Q}(\sigma)
 +4\frac{L'}L(\sigma+it,\chi)
 +\frac{L'}L(\sigma+2it,\chi^2)\right)
\]
is nonnegative. At $p^j$ with $p\ne\ell$ the coefficient of
$(\log p)p^{-j\sigma}$ is
$3+4\cos x+\cos(2x)=2(1+\cos x)^2$, where
$e^{ix}=\chi(p)^jp^{-ijt}$. At $\ell$ the coefficient is $3$.
Take $t=\gamma\ne0$ for a zero $\beta+i\gamma$ of $\Xi_\chi$.
Keep that zero in the middle term and discard the remaining
nonpositive zero contributions. Using the same bound for
$\chi^2$ and $-\zeta_\Q'/\zeta_\Q(\sigma)=1/(\sigma-1)+O(1)$,
we obtain
\[
 \frac4{\sigma-\beta}
 \le\frac3{\sigma-1}
       +O_\ell\big(\log(3+|t|)+|t|^{-1}\big).
\]
Letting $\sigma\downarrow1$ excludes $\beta=1$. For $|t|\ge1$
take $\sigma-1=a/\log(3+|t|)$ with $a>0$ so small, depending
only on $\ell$, that $\sigma\le2$ and the error is bounded by
$1/(2(\sigma-1))$. Then
\[
 \frac4{\sigma-\beta}\le\frac7{2(\sigma-1)}
 \quad\Longrightarrow\quad 1-\beta\ge\frac{\sigma-1}{7}.
\]

At $t=0$ the same positivity excludes a zero at $1$ for nonreal
$\chi$, since neither $\chi$ nor $\chi^2$ is principal and a
zero would give $4/(\sigma-1)\le3/(\sigma-1)+O_\ell(1)$.
For real nonprincipal $\chi$, a zero there would make
$\zeta_\Q(s)L(s,\chi^*)$ entire. Its Euler factors at $x=p^{-s}$ are
\[
 \frac1{(1-x)(1-\chi^*(p)x)}
 =\begin{cases}
 (1-x)^{-2}&\chi^*(p)=1,\\
 (1-x^2)^{-1}&\chi^*(p)=-1,\\
 (1-x)^{-1}&\chi^*(p)=0 .
 \end{cases}
\]
The Dirichlet coefficients are nonnegative and at least one
at every square. Thus the abscissa of convergence belongs to
$[1/2,1]$, contradicting Landau's theorem
\cite[Theorem~1.7]{MontgomeryVaughan}. For $Q=1$ the simple
pole of $\zeta_\Q$ gives $\Xi_\chi(1)\ne0$.

Reflection gives the other boundary. Since
$\log(3+|\gamma|)\ll1+\log T$ in the stated range, we need
only decrease $c_\ell$ to include the finitely many zeros
with $|\gamma|<1$ for the finitely many characters. This step
allows an exceptional real zero and gives no uniform separation
from $1$ as $\ell$ varies.
\end{proof}

\section{Additional arguments for tensor comparison}\label{tensorcheck}

We give a criterion for passing from local decompositions to
a comparison over a number field, two geometric arguments and
a norm calculation at the finite places. We use the tensor
comparison theorems of \cite{ACH,ATG,SAC} in the forms
specified below.

\subsection{A trace criterion for blocked comparison}\label{Ctracepart}

We give an abstract form of the trace argument in
\cite[\S\S A5--A6, pp.~16--20]{ACH}. The data in
Lemma~\ref{ahtracecomparison} specify the sums which survive
at each place. Their descriptions can vary with the partition
of the factors. We bound the lengths in the first grouping of
factors and use the same lattice estimate for the initial
rescaling and for the lifts of the maps.

Let $K$ be a totally imaginary number field. At $v\mid v_0$ use
the extension of the usual absolute value on $\Q_{v_0}$ and set
$n_v=[K_v:\Q_{v_0}]/[K:\Q]$. Write $F_v(T)$ for the maximum
of the absolute values of the coefficients at a finite place and
for their Euclidean norm $\|T\|_{\rm F}$ at an infinite place.
All logarithms are natural.

\paragraph{Two orders on tensors.}
Use finite arrays over $K$ on a fixed set $I$ of at least two
sites, one based vector space per site. A restriction acts by
one linear map at each site. Write $X\le Y$ when such maps
take $Y$ to $X$. A product tensors the spaces site by site.
A direct sum places the summands in disjoint blocks at every
site. Thus $rY$ means $r$ direct copies of $Y$.
An ordinary spectral point $\varphi$ is a monotone unital
homomorphism to $\R_{\ge0}$ of this semiring modulo mutual
restriction.

Recall \cite[Definition~A.2 and Lemma~A.3, pp.~8--9]{ACH}.
Choose integral representatives, which for a nonzero array may
be obtained by multiplying by a nonzero integer. Write $X\preceq Y$
if the following test holds for all integers $c,b\ge1$ and all
$\epsilon>0$. For all sufficiently large $n$, prescribe any
partition of the $n$ factors into initial blocks of size at most
$b$. Require an identity
\[
 X^n=P+G+E,\qquad
 G\in 2^{cn}\mathcal O_K,\qquad |\iota E|\le2^{-cn}
\]
entrywise at all embeddings $\iota:K\hookrightarrow\mathbb C$.
The tensor $P$ is a sum of at most $e^{\epsilon n}$ terms.
Each term has its own partition into bounded unions of whole
initial blocks. On each part of size $l$ use an integral restriction
from $Y^l$ to the format of $X^l$. Multiply the product of these
outputs, in the original positions, by a scalar in $2^{-An}\mathcal O_K$
of size at most $e^{An}$ at every embedding for some fixed integer
$A$. The maps belong to a finite list. The list and all bounds
are uniform in $n$ and the prescribed partition. The order is
independent of representatives.

\paragraph{A separation argument.}
A modular point over $K$ is a spectral point monotone for
$\preceq$. We give a polynomial separation proof of the extension
assertion of \cite[Lemma~A.4, p.~10]{ACH}, using its comparison
assertion
\[
 X\preceq Y\quad\Longleftrightarrow\quad
 \varphi(X)\le\varphi(Y)\quad\text{at all modular points over }K.
\]
On rational representatives, $X\preceq Y$ implies the rational
modular comparison of \cite[\S5.1]{ATG}
by \cite[Lemma~A.3]{ACH}. A rational modular point means an
ordinary spectral point over $\Q$ which is monotone for this
last order.

Every rational modular point
extends to a modular point over $K$. Indeed the modular points
over $K$ form a closed subset of the compact ordinary spectrum,
each comparison imposing a closed inequality. The ordinary
compactness follows from \cite[Proposition~3.1, p.~8]{ATG}.
The set of modular points is nonempty, since otherwise comparison
would give $1\preceq0$, excluded by the test with $c=1$.
Indeed $1-G$ would be an algebraic integer of absolute value
less than one at every embedding, hence zero, contrary to divisibility. If no extension
exists, some finite list of the required rational evaluations
already has no simultaneous realization, by compactness.
Denote the prescribed vector by $y$ and the compact image
of the modular points on this list by $Z$. Choose a rational
vector $a$ sufficiently close to $y$, then a rational $r>0$
with $|y-a|^2<r<\min_{z\in Z}|z-a|^2$. Thus
\[
 f(z)=|z-a|^2-r,\qquad f(y)<0<\min_{z\in Z}f(z).
\]
Clear denominators, separate the positive and negative
coefficients and add a unit on both sides. Direct sums and
products realize a positive integer multiple of $f$ as
$\varphi(D)-\varphi(C)$ for nonzero rational tensors $C,D$.
Comparison over $K$ gives $C\preceq D$, hence
rational modular comparison of $C$ with $D$ by descent, contradicting $f(y)<0$.

\begin{lemma}[Grouping by rational weights]\label{Cweightgroup}
Fix a finite list of tensors $T_i$ on the boundary sites $I$
over $K$, with lengths $l_i\in\mathbb Z_{>0}$
and weights $w_i\in\Q$. Fix $J\in\mathbb Z_{\ge1}$ and $Y\ne0$.
For every nonempty product $X=\prod_i T_i^{a_i}$ of length
$L=\sum_i a_i l_i$ assume, as for the closures in \cite[\S A5]{ACH},
\[
 \sum_i a_i w_i\ge0\quad\Longrightarrow\quad
 \varphi(X)<\varphi(Y^{JL})\quad\text{at every spectral point}.
\]
Then for each $\epsilon>0$ every such product of nonnegative
weight is a sum of at most $C_\epsilon e^{\epsilon L}$ terms
from $Y^{JL}$. Each uses integral restrictions from a finite
list on bounded blocks of whole factors and one scalar over $K$
of archimedean sizes at most $e^{O(L)}$ and denominator dividing
$N^L$ for a fixed positive integer $N$. If an integer $B\ge1$
bounds the absolute weights after clearing denominators, the
first grouping into nonnegative blocks requires lengths at most
$(2B+1)\max_i l_i$.
\end{lemma}
\begin{proof}
Zero products are immediate. Clear the weight denominators.
For a product of nonnegative weight, append symbols of weight $-1$
and length zero until the total weight is zero.

A minimal nonempty
zero-sum sublist contains at most $2B+1$ symbols. Indeed, after
the first symbol, choose each weight of sign opposite to the
current partial sum. Such a weight exists since the remaining
weights sum to the negative of that sum. All partial sums lie in
$[-B,B]\cap\mathbb Z$. Those preceding the last step, including zero,
are distinct by minimality. Partition into such sublists and
delete the dummy symbols. No sublist consists solely of those
symbols. The remaining blocks have nonnegative weight and
length at most $(2B+1)\max_i l_i$. Only finitely many types occur.

For a block of type $j$ write $U_j$ for its product and $L_j$
for its length. By \cite[Proposition~3.1, p.~8]{ATG} there are
integers $C_j\ge1$ with
$U_j^a\le C_j Y^{aJL_j}$ for every $a\ge1$, taking $C_j=1$
when $U_j=0$. Given $\epsilon>0$, choose $m$ so that
$\log C_j\le\epsilon m L_j$ for all $j$. Permute the factors
locally to group blocks of type $j$ into $b_j$ batches of $m$
and at most one remainder. Restricting each site map to the
individual summands of the direct sum gives an ordinary sum
of restrictions. Their number is at most
\[
 \prod_j C_j^{b_j+1}\le
 C_\epsilon\exp\Big(\epsilon\sum_j b_jmL_j\Big)
 \le C_\epsilon e^{\epsilon L},\qquad C_\epsilon=\prod_j C_j .
\]

Fix one such restriction for each type and each multiplicity
from $1$ to $m$. Only finitely many block maps occur. A common
positive integer clears their denominators,
since multiplying an algebraic number by the leading coefficient
of an integral polynomial defining it makes it integral.
With common multiplier $D$, clearing one map per site in each
of $s\le L$ batches and remainders extracts the scalar
$D^{-|I|s}$. The cleared maps have bounded entries at each
embedding and at most exponentially growing products. This gives
the denominator and archimedean bounds in \cite[\S A5]{ACH}.
Here one may take $N=D^{|I|}$. This proves the assertion,
with an explicit first grouping in the setting of
\cite[Corollary~A.9, pp.~17--18]{ACH}.
\end{proof}

\begin{lemma}\label{ahbox}
For a totally imaginary field $K$ of degree $d$ and real
$x_v$ at its infinite places, put $\mu=\sum_{v\mid\infty} n_v x_v$.
There is $0\ne u\in\mathcal O_K$ with
$\log|u|_v\le x_v-\mu+O_K(1)$ at each such place.
More generally, for $x_v$ on a fixed finite set $\Sigma$
containing infinity we can find $0\ne u\in K$ integral off
$\Sigma$ with $\log|u|_v\le x_v$ on $\Sigma$ whenever
$\sum_{v\in\Sigma}n_v x_v$ is sufficiently large in terms
of $K,\Sigma$.
\end{lemma}
\begin{proof}
For a finite place $v\mid p$ let $\mathfrak p_v$ and $e_v$
denote its prime ideal and ramification index. Since
$\log|u|_v=-(\log p)\operatorname{ord}_{\mathfrak p_v}(u)/e_v$,
the finite conditions on $u$ amount to membership in
\[
 \mathfrak a=\prod_{\substack{v\in\Sigma\\v\nmid\infty}}
 \mathfrak p_v^{\lceil-e_v x_v/\log p\rceil},
\]
where $p$ is the prime below $v$ in each factor. For this
fractional ideal the norm formula \cite[Ch.~I]{N} gives, in
the Minkowski embedding,
\[
 \log\operatorname{covol}(\mathfrak a)
 =-d\sum_{\substack{v\in\Sigma\\v\nmid\infty}}n_v x_v
    +O_{K,\Sigma}(1).
\]
Take the product of complex discs of radii
$\exp(x_v)/2$ over the infinite places. Its log volume is
$d\sum_{v\mid\infty}n_v x_v+O_K(1)$. When this volume exceeds
the covolume, two different points agree modulo the lattice,
by integrating the translate count on a fundamental domain.
Their difference works. For the first assertion take just the
infinite places with targets $x_v-\mu+C_K$ for sufficiently
large $C_K$.
\end{proof}

For instance, in the rescaling of \cite[\S A3, p.~12]{ACH},
let $\sum_{v\in\Sigma}n_va_v<0$. Choose $\eta>0$ with
$\sum_{v\in\Sigma}n_v(a_v+2\eta)<0$. For large $m$ the targets
$x_v=-m(a_v+2\eta)$ have arbitrarily large weighted sum. Thus
one common multiplier $u$ integral off $\Sigma$ gives
\[
 \log F_v(E_v)\le m a_v
 \quad\Longrightarrow\quad \log F_v(uE_v)\le-2m\eta
 \qquad(v\in\Sigma).
\]
The proof below also uses only an upper bound on the absolute
values of the multiplier.

\paragraph{The criterion.}
Call the original set $I$ the boundary. Additional sites are
allowed in the comparison with $R$. We insert a one-dimensional
factor at each site missing from a tensor. A restriction to the
boundary means that the spaces at the additional sites become
one-dimensional.
\begin{lemma}[Trace criterion]\label{ahtracecomparison}
Fix a totally imaginary number field $K$, a finite set $\Sigma$
containing the infinite and dyadic places, and nonzero integral
tensors $D,Y$ on a fixed boundary of at least two sites.
Suppose that for arbitrarily large integers $J$ the following
hold, allowing additional sites and adjoining trivial legs to
boundary tensors.
\begin{enumerate}
\item $D^J\preceq R$ for a tensor $R=R_J$ over $K$ integral
outside $\Sigma$.
\item For each $v\in\Sigma$ and each length $l\ge1$ there is
a list of at most $(l+1)^a$ tensors over $K$ in the format
of $R^l$, with rational weights, where $a\ge0$ may depend on $J$.
Call these partial sums. For each partition of $n\ge1$
positions, choose one partial sum of the corresponding length
on each part and restore the order of the positions in their
product. Summing all such products of nonnegative total weight
gives a tensor $\mathcal C_v$ independent of the partition, with
\[
 R^n=\mathcal C_v+\mathcal F_v,\qquad
 F_v(\mathcal F_v)\le e^{-10J^2n},
\]
with coefficient maximum norm at finite places and Frobenius
norm at infinity.
\item At each fixed $v$, apply arbitrary restrictions over $K$
to the individual partial sums, leaving only boundary legs in the
format of $D^{Jl}$ for length $l$. Every product of these
outputs of nonnegative total weight and total length $n>0$
is strictly below $Y^{Jn}$ at every ordinary boundary spectral
point.
\end{enumerate}
Then $D\preceq Y$.
\end{lemma}

\begin{proof}
Fix $c,b\in\mathbb Z_{\ge1}$ and $0<\epsilon<1$.
Put $\tau=\epsilon/100$ and let $N_D$ be the number of entries
of $D$. Choose an admissible $J\ge3$ so large that with
$h=(c+4)J$ we have
\[
 \max\{h,J\log N_D\}\le J^2/100 .
\]
For all sufficiently large $n$ and each partition of $n$
units of length $J$ into initial blocks of size at most $b$,
apply (1) at accuracy $2h$ and rate $\tau$ to obtain
\[
 D^{Jn}=P+G+E,\qquad
 G\in2^{2hn}\mathcal O_K,\quad |\iota E|\le2^{-2hn}
\]
entrywise at every embedding $\iota$. Here $P$ uses at most
$e^{\tau n}$ terms on $R^n$ with integral block maps.
Indeed $R$ need not be integral at $\Sigma$. Apply the test
to the integral array $\widetilde R$ defined entrywise by
$\widetilde R_\alpha=a_0R_\alpha$, $a_0$ a positive integer,
then absorb $a_0^n$ into each scalar.

Write $s$ for the number of sites, including the additional ones.
In each term of $P$ group whole blocks into parts of lengths
$d\le l\le3d$, with $d$ larger than the uniform bound on the
blocks of the maps. For $n\ge d$ accumulate at least $d$ positions
at a time and join the last remainder to the preceding part.
There is a constant $C\ge1$ independent of $d,n$ and the initial blocks such that
the original scalars have sizes at most $e^{Cn}$ and
$F_v(R^l)\le e^{Cl}$ at infinity. On one part let $A$ be the
tensor product of the $s$ site maps. If all their entries
change by at most $u\le1$, the new product $\widehat A$ satisfies
\[
 \|A\|,\ \|\widehat A\|\le e^{Cl},\qquad
 \|A-\widehat A\|\le u e^{Cl}
\]
in operator norm, increasing $C$ once. Indeed the finite block
list bounds the dimensions and entries exponentially in $l$.
Bound each site norm by its Frobenius norm and telescope the
product over the $s$ sites.

\emph{Integral lifts.}
Choose $0<\theta<1$ and $\delta>0$, then $B>0$, so that
\[
 C\theta+(s+1)\delta<J^2,\qquad
 B\theta>3C+\tau+\log2+2h\log2+1 .
\]
Take a finite extension $L/K$ of degree $r$ with
$(r-1)\delta>B$. For example
$[K(2^{1/m}):K]\ge m/[K:\Q]$. Indeed a factorization of $X^m-2$
into two nonconstant monic integral factors would reduce modulo
two to powers of $X$, making the constant term divisible by four.
Choose one embedding for each complex place of $K$ and distinguish
one of its $r$ extensions to $L$. The full lists of extensions
represent the complex places of $L$ once each.

For a site entry $z$ on a part of length $l$, or a scalar $z$
with $l=n$, prescribe targets $z_\iota$ and tolerances $t_\iota$
at the chosen embeddings of $L$ by
\[
 (z_\iota,t_\iota)=
 \begin{cases}
 (\iota z,e^{-Bl}),&\iota\text{ distinguished},\\
 (0,e^{\delta l}),&\text{otherwise}.
 \end{cases}
\]
For all sufficiently large $l$ we construct a random
$\widehat z\in\mathcal O_L$ with
$\mathbb E(\iota\widehat z)=z_\iota$ and
$|\iota\widehat z-z_\iota|\le t_\iota$ simultaneously.
Apply Lemma~\ref{ahbox} over $L$ to $\log t_\iota$. Their
weighted mean is $\eta l$ with $\eta=((r-1)\delta-B)/r>0$.

It gives a nonzero algebraic integer of size at most the
corresponding tolerance times $O_L(e^{-\eta l})$ at each
embedding. Multiply a fixed integral basis by this integer.
The resulting vectors still form a real basis in
$L\otimes_\Q\R$. In this basis round each real coordinate $x$
of the target tuple to $\lfloor x\rfloor+\xi$, where
$\xi\in\{0,1\}$ and $\Pr(\xi=1)=x-\lfloor x\rfloor$.
This preserves the means. The error at $\iota$ is at most the
sum of the basis vector sizes there, hence $O_L(e^{-\eta l})t_\iota$.

Make the choices independently for every occurrence of an
entry or scalar across parts, sites and terms, even for repeated
copies of identical maps. Choose $d$ exceeding the block bound
and large enough for the lift at all lengths $l\ge d$ and for
\[
 3,\quad (3d+1)^a,\quad r^s\ \le e^{\tau d}.
\]
Only finitely many lifted site maps occur since lengths are
bounded and the possible entries are lattice points in a
bounded region. All choices of bounds precede $n\to\infty$.

\emph{The archimedean errors.}
Replace the scalar by its lift. Expand over parts using
$A=\widehat A+(A-\widehat A)$, keeping only terms where the
differences occupy total length at most $\theta n$.
Expand the retained differences back into the two products.
Write $\mathcal L$ for the resulting sum of linear maps,
including scalars and signs. There are at most
$e^{\tau n}3^{n/d}\le e^{2\tau n}$ terms. At distinguished
embeddings, entrywise,
\[
 |\mathcal L(R^n)-P|
 \le e^{(\tau+2C)n}e^{-Bn}
    +2e^{(\tau+3C)n}2^{n/d}e^{-B\theta n}
 \le 2^{-2hn}
\]
for large $n$, by the scalar error and the product norm
bounds on the discarded terms.

At a nondistinguished embedding over $v$, fix one expanded
term and one output entry. Contract the original maps against
$\mathcal F_v$ in the parts on which they occur. Their total
length is at most $\theta n$, so the remaining array $f$ satisfies
$\|f\|_{\rm F}\le e^{C\theta n}F_v(\mathcal F_v)$.
For each site and part fix an output index $i_j$ of the
lifted map $M_j$ of part length $l_j$. Put $Z_{j,k}=(M_j)_{i_j,k}$. With lifted scalar $z$ the
second moment satisfies
\[
 \mathbb E\left|z\sum_{\alpha}f_{\alpha}\prod_j Z_{j,\alpha_j}\right|^2
 \le e^{2\delta n}\sum_\alpha |f_\alpha|^2
                       \prod_j e^{2\delta l_j},
 \qquad \sum_j l_j\le sn.
\]
For $\alpha\ne\beta$ choose $j$ with $\alpha_j\ne\beta_j$.
Then $\mathbb E(Z_{j,\alpha_j}\overline{Z_{j,\beta_j}})=0$
by independence and centering, so the cross term vanishes.
Different expanded terms may share lifts. Applying the triangle
inequality in mean square gives
\[
 \big(\mathbb E|(\mathcal L(\mathcal F_v))_i|^2\big)^{1/2}
 \le e^{2\tau n}e^{(-10J^2+C\theta+(s+1)\delta)n}.
\]
The exponent on the right is at most $(2\tau-9J^2)n$.
By the second moment inequality and a union bound, the probability
that any such error exceeds $e^{-3J^2n}$ is at most
\[
 [L:\Q]\exp\big((4\tau-12J^2+J^2/100)n\big)=o(1).
\]
The factor for the entries of $D^{Jn}$ is
$N_D^{Jn}\le e^{J^2n/100}$. Fix a successful choice for
this partition and $n$. Only the bounds need to be uniform
in the partition.

\emph{Returning to $K$.}
Set $U=\operatorname{Tr}_{L/K}\mathcal L(R^n)$ entrywise.
This unnormalized trace is integral outside $\Sigma$. For
finite $v\in\Sigma$ put
$V_v=\operatorname{Tr}_{L/K}\mathcal L(\mathcal C_v)$.
All maps and scalars are integral, so the ultrametric inequality
over the conjugates gives $|U-V_v|_v\le e^{-10J^2n}$.
At each infinite $v$ let $A_v$ be the sum of the evaluations
of $\mathcal L(\mathcal C_v)$ at the nondistinguished extensions.
The trace contains $P$ once up to the preceding errors, giving
\[
 U=P+A_v+O\big(2^{-2hn}+(r-1)e^{-3J^2n}\big)
     =P+A_v+O(2^{-2hn})
\]
there, since $r$ is fixed and $h\le J^2/100$.

Expand $\mathcal C_v$ for each term using its own partition.
The number of choices is at most $(3d+1)^{an/d}\le e^{\tau n}$.
Expand each site map on each part in a fixed $K$-basis of $L$
consisting of algebraic integers, giving at most
$r^{sn/d}\le e^{\tau n}$ choices. Put the basis factors into
the scalar. The coordinate matrices over $K$ range over a
finite list since $d$ is fixed. The contracted partial sums
therefore belong to a fixed finite list of outputs in (3),
with the weights of the original partial sums.

By (3) Lemma~\ref{Cweightgroup} at rate $\tau$ gives
$O(e^{\tau n})$ restrictions of $Y^{Jn}$ per choice, using
integral maps from a finite list on bounded unions of whole
parts. Thus the initial blocks remain intact. The number of
terms for each $V_v$ or $A_v$ is at most
\[
 e^{2\tau n}(3d+1)^{an/d}r^{sn/d}O(e^{\tau n})
 =O(e^{5\tau n}).
\]
All scalars have at most exponential archimedean size. In $V_v$ the trace acts
only on scalars. Before the bounded block expansion the lifted
scalar times the basis factors is integral. After expansion,
the scalar denominators divide $N^n$ for a fixed integer $N\ge1$,
since only bounded blocks from a finite list occur.
The same denominator $N^n$ works after the trace.

To combine the $V_v$, replace a scalar $z$ in $V_v$ by
$z'=w/N^n$. At each finite $u\in\Sigma$ above $p$ require
\[
 w\equiv\mathbf1_{u=v} N^nz
 \pmod{(Np^{2h})^n\mathcal O_{K_u}}.
\]
At primes of $N$ outside $\Sigma$ require $w\equiv0\bmod N^n$.
These are congruences
at distinct prime ideals. Their powers are comaximal by the
binomial theorem, so the Chinese remainder theorem gives
$w\in\mathcal O_K$. Let $S_0$ be the rational primes below the
finite places of $\Sigma$. The product modulus divides
$(N\prod_{p\in S_0}p^{2h})^n$. Reducing the coordinates
in an integral basis modulo this integer keeps the archimedean
sizes exponential. Sum the modified expressions to get $V$,
integral outside $\Sigma$. At each finite $v\mid p$ in $\Sigma$,
integrality of $Y$ and the maps gives
\[
 |V-V_v|_v\le p^{-2hn},\qquad
 |U-V|_v\le\max\{e^{-10J^2n},p^{-2hn}\}\le2^{-2hn}.
\]
Thus $U-V$ is integral everywhere finite and belongs to
$2^{2hn}\mathcal O_K$ entrywise since all dyadic places occur.

Finally at infinity
\[
 P=(U-V)+(V-A_v)+O(2^{-2hn}).
\]
Extend each complex scalar in the expression for $-A_v$ by
zero at the other infinite places. Round the scalar tuples
of $V-A_v$ on $2^{-An}\mathcal O_K$ in an integral
basis with a sufficiently large fixed integer $A$. If the
entries of each product of block outputs have size at most
$e^{C_1 n}$, the total rounding error is
$O(e^{(5\tau+C_1)n}2^{-An})\le 2^{-hn}$
for $A\log 2>5\tau+C_1+h\log 2$ and $n$ sufficiently large.
Indeed, the real coordinate errors in the fixed integral basis
are $O(2^{-An})$ and the embedding matrix is fixed. The new
scalars still have at most exponential size at infinity.
Denote the rounded expression by $P'$. Subtracting over $K$
gives
\[
 D^{Jn}=P'+\big(G+U-V\big)+E',\qquad
 G+U-V\in 2^{2hn}\mathcal O_K,\quad |\iota E'|=O(2^{-hn})
\]
entrywise. Since $5\tau<\epsilon$ and $h=(c+4)J$, this
gives accuracy $(c+2)J$ and rate $\epsilon$ in units of length $J$.

For $N'$ original positions batch the initial blocks of each
size $a\le b$ in groups of $J$. Use such a group as a single
initial block of $a$ units. The $i$th unit consists of the $i$th
positions of the $J$ blocks. With $n$ the total number of units,
\[
 0\le N'-Jn\le (J-1)b(b+1)/2.
\]
Tensor the two errors with the integral target on the remaining
blocks. The divisible error retains exponent $hn$ and the small
error is $O(2^{-hn})$. For the main term expand each remaining
target block in coordinates and extract one fixed nonzero entry
of the same power of $Y$, absorbing its inverse into the scalar.
This multiplies the number of terms by a bounded factor.
All blocks remain whole. Clear the bounded denominators of the extra maps into the
scalar. A final dyadic rounding as above is
allowed since $hn-cN'\to\infty$, and
$O(e^{\epsilon n})\le e^{\epsilon N'}$ for large $N'$.
All constants are uniform in the initial partition. This proves
$D\preceq Y$.
\end{proof}

\subsection{Coupled averages and widths on the plane}\label{Cgeompart}

We give two variants of the geometric arguments used in
\cite[\S\S A2 and A4]{ACH}. The first constructs simultaneous
means for all couplings on a finite set by repeated interpolation.
It gives the centering estimate for the smoothing on a square
using only joint convexity and compactness after geodesic
extension. The second proves the planar case of the width formula
by extracting a diagonal on a polygonal cycle.

\paragraph{Spectral spaces.}
Use \cite[\S3.2 and Lemma~3.2, pp.~8--9]{ATG}, multiplying the
base-two functional by $\log 2$ to use natural logarithms.
At each site group all tensor factors there. A restriction
applies one linear map at each site. A spectral point is a
restriction-monotone unital semiring homomorphism to $\R_{\ge0}$,
using sitewise tensor products and direct sums in disjoint
blocks at every site. Write
\[
 D_I(q)=\sum_{j=1}^q\bigotimes_{i\in I} e_j
\]
for the shared diagonal, and $r(T)$ for tensor rank.
A spectral space assigns to every finite set $I$ of at least
two distinct sites a functional $H_I=w_I\log\varphi_I$ on nonzero tensors
over a fixed field $K$. Here $\varphi_I$ is a spectral point,
$w_I>0$, and a singleton has width and value zero.
We also allow the modular case over a totally imaginary number
field, requiring each $\varphi_I$ to be monotone for the blocked
order of \cite[Definition~A.2]{ACH}. Values agree under adjoining trivial legs.
Group legs at the same site, put $H(0)=-\infty$, and write
$H(T;x)$ for the value at a list of positions $x$.
Since $\varphi_I(D_I(q))=q$, one has $H_I(D_I(q))=w_I\log q$.
The binary diagonals give the widths $\delta(I)=w_I$ and the
distances $d(i,j)=\delta(\{i,j\})$. Before passing to the metric quotient we allow $w_I=0$,
with zero value on all nonzero tensors there. We identify
sites at distance zero. Indeed transferring all
legs to one representative gives the same value by
\[
 |H(T;x)-H(T;y)|\le\sum_i d(x_i,y_i)\log q_i
 \qquad (T\ne0),
\]
where $q_i$ are the leg dimensions, since an index of size $q$ can be moved
by tensoring with a two-site diagonal of size $q$ and contracting
at the old site.

Pairwise bounded distances give simultaneous cluster points
of all evaluations. Indeed on each finite list $I$ and for any
spanning tree $\mathcal T$ we have
\[
 0\le H_I(T)\le w_I\log r(T)
 \le \log r(T)\sum_{ij\in E(\mathcal T)}d(i,j)
 \qquad(T\ne0).
\]
The scale $w_I=H_I(D_I(2))/\log2$ passes to the limit. If
its limit is positive, exponentiate $H_I/w_I$ to pass the
closed spectral conditions to the limit. At zero scale the
rank bound suffices. Product compactness thus gives compactness
under prescribed distance bounds. A common positive rescaling
of all values and distances preserves the rules.

\paragraph{Interpolation.}
Suppose for $0\le t\le1$ and each $i$ there is a point $z_i$
with
\[
 d(x_i,z_i)=t d(x_i,y_i),\qquad
 d(z_i,y_i)=(1-t)d(x_i,y_i).
\]
Joint convexity \cite[Lemma~3.2]{ATG} gives for every nonzero $T$
\[
 H(T;z)\le (1-t)H(T;x)+tH(T;y).
\]
In particular, applying this inequality to a binary diagonal gives
\[
 d([x,y]_t,[x',y']_t)\le(1-t)d(x,x')+t d(y,y').
\]
Here $[x,y]_t$ denotes any point at the specified distances.
With $x=x'$ and $y=y'$ the bound gives uniqueness.
The notation $[x,y]_t$ henceforth refers to this unique
point when it exists.

We can pass to a complete geodesic spectral extension by
\cite[Proposition~3.3]{ATG}, or in the modular case by
\cite[Lemma~A.5, pp.~11--12]{ACH} for each finite list.
To pass from finite lists to an arbitrary list in the latter
case, proceed as follows.
Insert midpoints of all current pairs in successive rounds.
For an infinite list, impose the old evaluations and new
midpoint distances as closed conditions. For any finite number
of these demands, include all their old sites and endpoints
and perform finitely many insertions. For a new point marked
by $(a,b)$ its distance from an old $x$ is at most
$d(x,a)+d(a,b)/2$. Two new points have a similar bound
by joining through their first endpoints. The finite-list
compactness argument thus realizes the whole round at once.

On the union the midpoint inequality for distances extends
midpoints continuously to the metric completion. All tensor
evaluations extend there by the movement bound and the closed
conditions above. For $a,b$ at distance $d$, after $j$ bisections
the successive distances are $2^{-j}d$. Every subchain realizes
its endpoint distance, since a shorter one would contradict
$d(a,b)=d$. This gives an isometric segment on dyadic parameters
in units of $d$, hence the whole segment by completeness.

\begin{lemma}\label{ahnearsegment}
In a sequence of geodesic spectral spaces over the same field
put $L=d(P,Z)$. For $L=O(1)$ and possibly varying $t\in[0,1]$,
\[
 d(P,Q)\le tL+o(1),\quad d(Q,Z)\le(1-t)L+o(1)
 \quad\Longrightarrow\quad d(Q,[P,Z]_t)=o(1).
\]
For $0<s\le L$, without a bound on $L$,
\[
 d(P,Q)\le s+o(s),\qquad d(Q,Z)\le L-s+o(s)
 \quad\Longrightarrow\quad d(Q,[P,Z]_{s/L})=o(s).
\]
\end{lemma}
\begin{proof}
A counterexample to the first assertion gives a limiting
four-point configuration with two distinct interpolants at the
same limiting fraction, contradicting uniqueness.
Indeed pass to a subsequence on which $t$ and $L$ converge.
All six distances are bounded and the triangle inequality
forces equality in both limiting upper bounds. Even if $L$
tends to zero the two intermediate points must then coincide.
Rescale by
$1/s$ for the second assertion. It remains to handle $s=1$,
$L\to\infty$. Fix $k>1$ and put
$h=(k-1)/d(Q,Z)$, $R=[Q,Z]_h$. Then
\[
 k-o(1)\le L-d(R,Z)\le d(P,R)\le k+o(1).
\]
Here $d(Q,Z)=L-1+o(1)$ by the assumptions and triangle
inequality, so $0<h<1$ eventually. Since $d(Q,R)=k-1$ and
$d(P,R)=k+o(1)$, the first assertion gives
$d(Q,[P,R]_{1/k})=o(1)$.
Also $d(R,[P,Z]_h)\le d(P,Q)$ and $hL=k-1+o(1)$, so
$d(R,[P,Z]_{k/L})\le 2+o(1)$. Interpolation from $P$ gives
\[
 d(Q,[P,Z]_{1/L})\le d(Q,[P,R]_{1/k})
       +k^{-1}d(R,[P,Z]_{k/L})\le 2/k+o(1).
\]
Let $k\to\infty$ after taking the limsup.
\end{proof}

\begin{lemma}\label{ahcoupledmeans}
For a nonempty finite subset $F$ of a complete geodesic spectral space,
in a common spectral extension of the same kind one can assign
a point $\operatorname{bar}(\mu)$ to every probability law on $F$.
Point masses give the original points. For every coupling of
$F$-valued variables $X_i$ of laws $\mu_i$ and every nonzero
tensor, writing $p$ for the logarithmic evaluation, one has
\[
 p(T;(\operatorname{bar}(\mu_i))_i)
 \le \mathbb E p(T;(X_i)_i).
\]
In particular the distance between two means is at most the
mean distance in any coupling. Along a sequence with maps
$a:[0,1]^2\to F$ of uniform additive distance error $o(1)$,
the assignments can be chosen so that for every random $U$
in the square with $a(U)$ measurable,
\[
 d(\operatorname{bar}(\operatorname{law}(a(U))),a(\mathbb E U))
 =o(1)
\]
uniformly over the laws.
\end{lemma}
\begin{proof}
Construct a symmetric mean $M_n$ satisfying the tensor inequality
for uniform sampling of the columns of any array $(x_{ij})$.
Use the identity for $n=1$ and the midpoint for $n=2$.
For $n>2$ iterate, simultaneously in all entries,
\[
 x'_{ij}=M_{n-1}\big((x_{ik})_{k\ne j}\big).
\]
For fixed $i$, let $D$ be the diameter of $(x_{ij})_j$. The diameter
of $(x'_{ij})_j$ is at most $D/(n-1)$
by matching the $n-2$ common entries and applying the distance
bound for $M_{n-1}$. Each entry moves at most $D$ by comparison
with a constant tuple. The displacements are summable, so for fixed $i$
all entries converge to the same symmetric mean.
The next average of the column evaluations is at most
\[
 \frac1{n(n-1)}\sum_{j=1}^n\sum_{k\ne j}
       p(T;(x_{ik})_i)
 =\frac1n\sum_{k=1}^n p(T;(x_{ik})_i)
\]
by the induction hypothesis. Passing to the limit proves the
inequality for $M_n$, and constant tuples stay fixed.

For each rational law $\mu$ on $F$, apply $M_{m!}$ to a tuple
of length $m!$ in which $x$ occurs $m!\mu(x)$ times. This is
possible for all sufficiently large $m$ depending on $\mu$.
At earlier stages use any point of $F$. Take a simultaneous
cluster point along the tails in $m$ of these configurations
with all the old sites. Compactness applies since the distance
from each mean to any old point is bounded by the largest
distance from $F$ to that point. Symmetry realizes every fixed
rational coupling by common columns for all sufficiently large $m$.
For rational laws $\mu,\nu$ match the common mass at each
point and distribute the remainder proportionally. This
rational coupling gives
\[
 d(\operatorname{bar}(\mu),\operatorname{bar}(\nu))
 \le\tfrac12\operatorname{diam}(F)\sum_{x\in F}|\mu(x)-\nu(x)|.
\]
Thus the means extend to real weights in the completion.
Approximating any joint law by rational joint weights gives
convergence of all marginals and of the finite expectation.
The movement bound passes the inequality
to arbitrary couplings. This construction works for any finite
support. The extension argument above gives a complete geodesic
extension of the same kind, retaining all old evaluations.

For the centering assertion, take $2^h$ independent copies of
a coupled column $(X_i)_i$ and, for each $i$, average the copies of $X_i$ by a balanced
binary tree of midpoints. Denote the output by $Y_i$. Apply the
preceding construction to the finite set of all possible outputs
together with $F$. Assign to $\mu_i$ the resulting mean for the
law of $Y_i$, which depends only on $\mu_i$. By the tensor
inequality and joint convexity at each level,
\[
 p(T;(\operatorname{bar}(\mu_i))_i)
 \le \mathbb E p(T;(Y_i)_i)\le\mathbb E p(T;(X_i)_i).
\]
By Lemma~\ref{ahnearsegment},
\[
 \eta=\sup_{x,y\in[0,1]^2}
 d([a(x),a(y)]_{1/2},a((x+y)/2))=o(1).
\]
Choose $h\to\infty$ slowly enough that $h\eta\to0$.
For samples $a(U_j)$ the tree output is within $h\eta$ of
$a(2^{-h}\sum_j U_j)$ by induction and midpoint contraction.
Thus for distance error $\varepsilon$ the distance of the tree
output from $a(\mathbb E U)$ is bounded pointwise by
\[
 h\eta+\varepsilon+\left|2^{-h}\sum_j U_j-\mathbb E U\right|.
\]
Both this bound and the distance to the fixed point are measurable,
irrespective of measurability of $a$ at intermediate averages.
The expected last term is $O(2^{-h/2})$ by independence and
boundedness. Comparison of the final mean with the point mass
at $a(\mathbb E U)$ proves the assertion.
\end{proof}

\paragraph{Smoothing on a square.}
Here is the application to \cite[\S A4, pp.~14--16]{ACH}.
Along a sequence let $a$ map $[0,1]^2$ measurably into a
finite subset of a complete geodesic spectral space, with
\[
 \varepsilon_k=\sup_{x,y\in[0,1]^2}
   \big|d(a(x),a(y))-|x-y|\big|=o(1)
\]
at stage $k$. All integrals on the square use area measure.
Let $\psi$ be a smooth radially nonincreasing probability
density supported on a fixed small disc about zero. For a
finite step map $f$ with $\int d(f,a)=o(1)$ and a random
vector $u$ of density $\psi$, define wherever $x+\operatorname{supp}\psi$ lies in the square
\[
 g(x)=\operatorname{bar}(\operatorname{law}(f(x+u))).
\]
Apply Lemma~\ref{ahcoupledmeans} to the union of the finite
ranges of $a$ and $f$. For $f=a$ the
centering assertion applies since $\mathbb E u=0$. Coupling by
the same $u$ therefore gives, uniformly in $x$,
\[
 d(g(x),a(x))\le o(1)+\|\psi\|_\infty\int d(f,a)=o(1).
\]
For a common displacement $u$ on all legs the lemma also gives
\[
 H(T;(g(x_i))_i)\le\mathbb E H(T;(f(x_i+u))_i)
\]
for every nonzero tensor $T$.

Moreover $\operatorname{Lip}(g)\le1+o(1)$. Couple the common
mass at $x,x+h$ identically and the residual densities by reflection
across the perpendicular bisector. Radial monotonicity makes each
displacement a nonnegative multiple of $h$, of mean length $|h|$
including the matched mass. If $\psi$ is the density, either
residual density is at most $\|\nabla\psi\|_\infty |h|$.
On the common mass the image distance vanishes. On the rest
use $d(f(z),f(z'))\le |z-z'|+\varepsilon_k+
d(f(z),a(z))+d(f(z'),a(z'))$. Thus the coupling bound gives
\[
 d(g(x),g(x+h))\le |h|\left(1+\|\nabla\psi\|_\infty
 \left(\varepsilon_k+2\int d(f,a)\right)\right),
\]
since the square has area one.

\paragraph{Interpolation of small increments.}
In the argument on p.~14 of \cite{ACH},
Lemma~\ref{ahnearsegment} also suffices for the passage to
increments of order $1/J$. In detail, let $g=g_J$ be maps
on a fixed open square into geodesic spectral spaces, with
$\operatorname{Lip}(g)\le1+o(1)$. Denote their evaluations
by $p$ and assume that for every fixed configuration the values
converge to those of a translation invariant, positively
homogeneous spectral functional $H$ on the Euclidean plane.
In particular, all fixed pair distances converge to their
Euclidean values. No rate relative to $J\to\infty$ is needed.
For $x$ sampled by area on a compact interior subsquare and fixed rational
vectors $w_i$, the distances among $g(x+w_i/J)$ multiplied by $J$
tend in mean to $|w_i-w_j|$. For every fixed nonzero tensor $L$,
\[
 \left[Jp(L;(g(x+w_i/J))_i)-H(L;(w_i)_i)\right]_+
 \longrightarrow0\quad\text{in mean}.
\]

To prove this fix $\rho>0$ small enough
that translating by any $\rho w_i$ or $\rho(w_j-w_i)$ stays
inside the open square, and partition
the subsquare into boxes of diameter at most $\lambda$ with
centers $b$.
For $w\ne0$ put $y=g(b+\rho w)$, $f_0(x)=d(g(x),y)$ and
$D=J(f_0(x)-f_0(x+w/J))$. Then
\[
 D\le Jd(g(x),g(x+w/J))\le(1+o(1))|w|.
\]
On each fixed box $P$, let $F(x)=|x-b-\rho w|$.
By equicontinuity and convergence at fixed points, $f_0\to F$
uniformly near $P$. Cancelling the overlap gives
\[
 \left|\int_P D-J\int_P\big(F(x)-F(x+w/J)\big)\,dx\right|
 \le J |P\mathbin{\triangle}(P+w/J)|
       \sup_{P\cup(P+w/J)}|f_0-F|=o(1).
\]
For $\lambda<\rho |w|/2$ the second integral with its factor
$J$ tends to $\int_P-\partial_w F$, where
\[
 -\partial_w F(x)=\frac{(b+\rho w-x)\cdot w}{|b+\rho w-x|}
 \longrightarrow |w|
\]
uniformly as $\lambda\downarrow0$. The positive part of
$D-|w|$ is uniformly $o(1)$, so summing over the fixed
partition gives $D\to|w|$ in mean as $J\to\infty$ followed
by $\lambda\downarrow0$. The same bounds give convergence in
mean of the scaled distance. For the pair $i,j$ take
$w=w_j-w_i$ and shift $x$ by $w_i/J$. The boundary error
tends to zero since the scaled distances are bounded.

Put $t=1/(J\rho)$. Then
\[
 Jd(g(x+w/J),[g(x),y]_t)\longrightarrow0
 \quad\text{in mean in the same successive limits}.
\]
Indeed this expression is bounded independently of $J$ and the
box diameter for fixed $\rho,w$. If convergence failed, along
shrinking boxes and sufficiently large $J$ we could choose $x$
where the expression stays bounded below but $D\to |w|$ and
$f_0(x)\to\rho |w|$, by the mean estimates. Apply
Lemma~\ref{ahnearsegment} to $g(x),g(x+w/J),y$ with
$s=|w|/J$ and $L=f_0(x)$. The first step is at most $(1+o(1))s$,
and the decrease toward $y$ is $D/J=(1+o(1))s$.

Hence the middle point is $o(s)$ from the point at fraction
$s/L$ on the segment. Changing the fraction to $t$ moves it
by $|s-tL|=o(s)$, a contradiction.
For $w=0$ interpolate toward $g(b)$ with scaled error at most
$(1+o(1))|x-b|/\rho$. Put $y_i=g(b+\rho w_i)$.
Since all starting points coincide, joint convexity gives
\[
 Jp(L;([g(x),y_i]_t)_i)\le \rho^{-1}p(L;(y_i)_i)
 \longrightarrow H(L;(w_i)_i)
\]
on each fixed box, by translation invariance and homogeneity
of $H$. The movement bound and the mean errors of the
replacements prove the positive-part assertion.

\paragraph{Width of a polygon.}
Now take any spectral plane with $d(x,y)=|x-y|$. We prove
the planar case of \cite[Theorem~4.2]{ATG} by extending the
triangle construction of \cite[\S5.1]{EGeom} to the entire
boundary cycle. Write $H$ for the logarithmic functional.
For a fixed vector $v$, the function
$t\mapsto H(T;(x_i+tv)_i)$ is convex on $\R$. Its upper bound
$\log r(T)\sum_{ij\in E(\mathcal T)}|x_i-x_j|$ for a fixed
spanning tree is independent of $t$. Thus it is constant.

We use \cite[Corollary~4.1, p.~9]{ATG}. If a $q$-valued
index is readable in local basis registers at every site
of $A\ne\varnothing$, copying it to $b$ increases the value by
at most $(\delta(A\cup\{b\})-\delta(A))\log q$.
A copy anywhere in the convex hull of $A$ is free by convexity,
since it is free at each given point and can be erased.
For $P=\operatorname{conv} S$ put $\delta(P)=\delta(S)$.
This is well-defined by free copying in the convex hull.
For finite $A,B$ with $A\cap B\ne\varnothing$ list the points of $B\setminus A$
as $b_1,\ldots,b_m$. Put $B_j=(A\cap B)\cup\{b_1,\ldots,b_j\}$.
In adding $b_j$ to the diagonal on $A\cup B_{j-1}$ the index
is already available on $B_{j-1}$. The increase in width is at
most $\delta(B_j)-\delta(B_{j-1})$ by the copying bound.
Summing over $j$ gives
\[
 \delta(A\cup B)-\delta(A)\le\delta(B)-\delta(A\cap B).
\]
Take the union of $S+jv$ for $0\le j\le m$. At step $j\ge1$
apply this inequality with $A$ the preceding union and
$B=(S+(j-1)v)\cup(S+jv)$. Since the whole union contains
a pair at distance $m|v|$,
\[
 m|v|\le\delta(P+[0,mv])
 \le\delta(P)+m\big(\delta(P+[0,v])-\delta(P)\big).
\]
Divide by $m$ and let $m\to\infty$. We obtain
$\delta(P+[0,v])\ge\delta(P)+|v|$.

Let $P$ be a convex polygon with $k\ge3$ sides and successive
oriented edge vectors $u_1,\ldots,u_k$. We first prove
\[
 \delta(P)\le\tfrac12\sum_i|u_i|.
\]
For arbitrarily large $N$ choose
$B\subseteq[0,N/(2k)]\cap\mathbb Z$ of size $N^{1-o(1)}$
such that $b_1+\cdots+b_{k-1}=(k-1)b_k$ in $B$ forces equality
of every $b_i$. Indeed take $N=2k(km)^m$ and use $m$ digits
in base $km$, each in $\{0,\ldots,m-1\}$. By pigeonholing
the squared Euclidean norms of the digit vectors we retain
at least $m^m/(1+m(m-1)^2)$ vectors on a single sphere.
There are no carries, so their digit vectors $v_i$ satisfy
$v_k=(k-1)^{-1}\sum_{i<k}v_i$. Hence
\[
 \sum_{i<k}|v_i-v_k|^2
 =\sum_{i<k}|v_i|^2-(k-1)|v_k|^2=0 .
\]

Put independent $N$-valued diagonal indices $j_1,\ldots,j_k$
on the successive edges, with $1\le j_i\le N$. At the vertices project onto the pairs
satisfying the respective local conditions
\[
 j_{i+1}-j_i\in B\quad(1\le i<k),\qquad
 j_k-j_1\in(k-1)B ,
\]
where the last set consists of the multiples $(k-1)b$.
Every surviving sequence is an arithmetic progression, determined
by the pair at any vertex, including the last pair, which
recovers the step as $(j_k-j_1)/(k-1)$. Send pairs with no
extension to zero. Indexing the surviving pairs by their
unique progressions gives a shared diagonal of size
at least $\lfloor N/2\rfloor |B|$, by choosing $1\le j_1\le N/2$
and the step freely. Its value is bounded by
$\sum_i|u_i|\log N$. More precisely,
\[
 \delta(P)\log(\lfloor N/2\rfloor |B|)
 \le \sum_i|u_i|\log N,
 \qquad \frac{\log(\lfloor N/2\rfloor |B|)}{\log N}\longrightarrow2 .
\]
This proves the upper bound.

For the reverse bound, a linear functional increases from its
minimum to its maximum along one boundary chain and decreases
along the other. Since $\sum_i u_i=0$,
\[
 h_{P-P}(g)=\max_{x\in P}g\cdot x-\min_{x\in P}g\cdot x
 =\tfrac12\sum_i|g\cdot u_i|=\sum_i(g\cdot u_i)_+ .
\]
Thus $P-P=\sum_i[0,u_i]$ by separation. Starting at $\{0\}$,
apply the segment bound successively to $[0,u_i/2]$.
Then apply joint convexity to a binary diagonal with legs indexed
by all vertex pairs, with the first vertex and the negative
of the second as endpoints. At the first endpoint all factors
for a given first vertex
are copies, freely created and erased there. The second
endpoint has the same property for the negative second
vertices. The midpoint sites have convex hull $(P-P)/2$.
Consequently
\[
 \tfrac12\sum_i|u_i|\le
 \delta\big((P-P)/2\big)
 \le\tfrac12\big(\delta(P)+\delta(-P)\big)
 \le\tfrac12\sum_i|u_i|.
\]
Hence both upper bounds are equalities. For standard Gaussian
$g$ we have $\mathbb E |g\cdot u|=\sqrt{2/\pi}|u|$ by integration.
With $h_P(g)=\max_{x\in P}g\cdot x$ the support formula gives
\[
 2\mathbb E h_P(g)=\mathbb E h_{P-P}(g)
     =\tfrac12\sqrt{2/\pi}\sum_i |u_i|.
\]
Thus
\[
 \delta(S)=\sqrt{2\pi}\,\mathbb E\max_{x\in S}g\cdot x .
\]
A segment or singleton satisfies this directly. This calculation
does not assume homogeneity of the spectral functional.

\subsection{A direct norm calculation for the finite places}\label{ahdetF}

For the finite places alone one can use the Frobenius norm
at infinity throughout the selection in \cite[\S A8]{ACH}.
We give this variant of the proof of \cite[Lemma~A.11,
pp.~23--24]{ACH}. The number of possible assignments on the
boundary in \cite[\S8.2, pp.~28--29]{ATG} gives an exact norm
identity before passage to the limit.

Fix a totally imaginary number field $E$. For $v\mid v_0$ let
$n_v=[E_v:\Q_{v_0}]/[E:\Q]$. Use the usual absolute value at
infinity and $|p|_v=p^{-1}$ for $v\mid p$. Write $F_v$ for
the maximum norm of the coefficients at a finite place and
the Frobenius norm at infinity. Set
\[
 h_\infty(T)=\sum_{v\mid\infty}n_v\log F_v(T).
\]
Place the legs of a tensor over $E$ in the Euclidean plane,
grouping legs at the same point. Products are tensor products
with this grouping. Take the geometric functional $H$ of
\cite[Lemma~A.5 and \S A1]{ACH}, with natural logarithms.
For a finite nonempty point set $S$ and a standard Gaussian
vector $g$ in the plane put
\[
 h_S(g)=\max_{x\in S}g\cdot x,\qquad
 W(S)=\sqrt{2\pi}\,\mathbb E h_S(g),\qquad
 D_S(q)=\sum_{i=1}^q\bigotimes_{x\in S}e_i .
\]
Thus $H(D_S(q))=W(S)\log q$.

At a finite place take the envelope of \cite[\S A7, pp.~20--21]{ACH}
with parameter one. For $T\ne0$ on $S$, $w=1+W(S)$, it is
\[
 p_v(T)=\lim_{m\to\infty}\frac1m
 \inf_{T^m=\sum_i B_i} w\log
 \sum_i\exp\!\left(\frac{H(B_i)+\log F_v(B_i)}w\right),
\]
where the sums are ordinary finite decompositions over $E$
with nonzero summands in the given format. This envelope is
independent of added trivial legs, invariant under translations,
subadditive on products and nonincreasing under local maps
integral at $v$. For nonzero integral $T$ and any finite set
$V$ of finite places, the argument at the start of
\cite[\S A8, p.~22]{ACH} gives
\begin{equation}\label{ahdetbase}
 \sum_{v\in V}n_v\big(H(T)-p_v(T)\big)\le h_\infty(T).
\end{equation}
Indeed in that application of \cite[Lemma~A.6]{ACH} take the
entire power $T^m$ as the error at infinity and the part of
smaller geometric value there to be zero. The places above
two can be added since $p_v(T)\le H(T)$ at every finite place.

\begin{proposition}
If $T=T_0\otimes\bigotimes_{j=1}^k D_{S_j}(2)$ in
\eqref{ahdetbase}, then
\[
 \sum_{v\in V}n_v\big(H(T)-p_v(T)\big)
 \le h_\infty(T)-\tfrac{k}{2}\log 2 .
\]
\end{proposition}
\begin{proof}
Suppose $k\ge1$. Use the lattice of
\cite[\S8.2, p.~28]{ATG} with basis $e_x$ indexed by the
$r$ distinct points of $\bigcup_j S_j$, and projection
$\pi(e_x)=x$. Translate one copy of $T$ by $\pi(o)$ for each
$o\in\{1,\ldots,R\}^r$, giving $M=R^r$ copies.
For each $j$ impose even parity at each lattice site reached
by a leg $o+e_x$, $x\in S_j$, with one bit for every $x\in S_j$.
Missing legs become external legs. Keep different indices
separate at coincident projections. Write $C_j$ for the resulting
tensor of external bits and $U$ for the product of all $C_j$
and the translated copies of $T_0$.

Fix $j$, write $S=S_j$, $C=C_j$ and let $N$ count the parity
equations for this $j$. We use the incoming indices and their
count in \cite[\S8.2, pp.~28--29]{ATG}, with a single box
and unscaled positions. For generic $g$ the output of each
equation is the bit of type $x_g$ maximizing $g\cdot x$ on $S$.
The remaining external bits $I(g)$ determine a unique assignment
for every input, with coefficient one. If $y_i$ are the
external positions, the count and position sum are
\[
 d_j=|I(g)|=(|S|-1)(N-M),\qquad
 \sum_{i\in I(g)}y_i=b_j+M x_g ,
\]
where $b_j$ is independent of $g$. In particular
$d_j=o(M)$ since $M\le N\le(R+1)^r$.

To see the geometric equality directly for this fixed $H$,
use the decoding argument of \cite[\S7.2, pp.~25--26]{ATG}.
For $|S|=1$ the result is the scalar one. Otherwise let $P$
be the vertex set of $\operatorname{conv}S+[-B,B]^2$ with
$B$ so large that $h_P(g)>g\cdot y_i$ for all $i$ and $g\ne0$.
On the open cone exposing a vertex $a$ of this polygon,
$x_g$ is fixed by uniqueness of the two maximizing summands.
Write $I_a$ for the corresponding inputs.

Repeat each bit $i$ at every point of $y_i+tP$, $t>0$.
By joint convexity and homogeneity the resulting tensor has
value at most $H(C)+tW(P)d_j\log2$.
Indeed the placement is the sum of two placements, one
duplicating each bit locally and one giving the full assignment
at each vertex of $tP$. The second tensor is locally equivalent
to $D_{tP}(2^{d_j})$. Now copy each $i\in I_a$ to $(t+1)a$.
By \cite[Lemma~3.2 and Corollary~4.1, p.~9]{ATG} the total
increase is at most
\[
 \sqrt{2\pi}\log2\,
 \mathbb E\sum_{a\in P}\sum_{i\in I_a}
 [t(g\cdot a-h_P(g))+g\cdot(a-y_i)]_+ .
\]
At fixed $R$ this tends to
$d_j W(P)\log2-MW(S)\log2$ as $t\to\infty$.
Only the exposed vertex contributes in the limit, each term
is bounded by $|g|\,|a-y_i|$, and $\mathbb E g=0$ removes $b_j$.
Decoding the assignment at each new vertex and summing out the
old bits gives $D_{(t+1)P}(2^{d_j})$. Comparing its value
with the preceding bound gives $H(C)\ge MW(S)\log2$.
The opposite inequality follows from the local parity maps.

These maps are integral, so $H(U)=MH(T)$ and
$p_v(U)\le Mp_v(T)$. At every infinite place $C_j$ has
exactly $2^{d_j}$ entries equal to one and all others zero.
Thus
\[
 \frac{F_v(U)^2}{F_v(T)^{2M}}
 =\prod_{j=1}^k\frac{2^{d_j}}{2^M},\qquad
 \frac{h_\infty(U)}M
 =h_\infty(T)-\frac{k}2\log2+
   \frac{\log2}{2M}\sum_jd_j .
\]
Apply \eqref{ahdetbase} to $U$, divide by $M$ and let
$R\to\infty$ with $V$ fixed.
\end{proof}

The selection in \cite[\S A8, pp.~24--25]{ACH} now uses
Lemma~A.10 there only at finite places. The right side in
the proposition is additive on products of the test tensors
with their specified diagonal factors. Hence the same separation
argument applies. For a single binary diagonal the right side
is zero, forcing equality with $H$ at each finite place on
the support of the selected law. The argument concerns
the Frobenius norm of the whole tensor at infinity. It gives
no corresponding estimate on each summand of an archimedean
decomposition.

\section{A matrix proof of the obstruction on a line}\label{planecheck}

The existence of modular spectral flats in all dimensions
is \cite[Theorem~5.8]{ATG}. We give a variant of the step
from a line to a plane over $\mathbb Q$. We use the construction
of \cite[\S\S9--15]{ATG} and replace the two estimates on
spectral values by a count of bits across cuts and a determinant
bound. The latter holds over any number field.

\begin{lemma}[Determinant bound]\label{ahdeterminant}
Let $F$ be a number field, $E\ge1$ an integer, $N=2^E$ and
$B\ge0$ an integer. Suppose $C,G,L\in M_N(F)$ satisfy
\[
 \begin{aligned}
 I_N&=C+G+L,& 2^B C&\in M_N(\mathcal O_F),\\
 G&\in 2^{20E} M_N(\mathcal O_F),&
 \max_\iota\|\iota L\|_\infty&\le 2^{-18E},
 \end{aligned}
\]
where the maximum is over all embeddings and the norm is entrywise.
Then $r_0=\operatorname{rank} C$ satisfies
$20E(N-r_0)\le Br_0$.
\end{lemma}
\begin{proof}

At every embedding
$\|\iota L\|_{\rm op}\le N2^{-18E}<1$. Hence $I_N-\iota L$
is invertible, and bounding each singular value from above
gives
\[
 0<|\iota\det(I_N-L)|\le(1+N2^{-18E})^N
 \le\exp(2^{-16E})<2.
\]
Expand $\det(C+G)$ by multilinearity in its columns.
A term with $k$ columns from $C$ vanishes for $k>r_0$.
Otherwise it lies in $2^{20E(N-k)-Bk}\mathcal O_F$. Hence
\[
 \det(I_N-L)=\det(C+G)\in2^{20E(N-r_0)-Br_0}\mathcal O_F .
\]
If the exponent is positive, then
$|N_{F/\mathbb Q}(\det(I_N-L))|\ge2^{[F:\mathbb Q]}$
by integrality and nonvanishing. Multiplying the strict
upper bounds over the embeddings gives the opposite inequality.
Hence $20E(N-r_0)\le Br_0$.
\end{proof}

\paragraph{The matrices to be estimated.}
Assume, for a contradiction, that a modular spectral line
exists but no modular spectral plane exists, in the sense of
\cite[\S\S5.1--5.2]{ATG}. Take the construction for $k=1$ in
\cite[\S9.1 and \S14]{ATG}. Use binary logarithms and let $h$
tend to infinity through powers of two. With $A$ fixed as in
that construction put
\[
 V=2^h,\qquad T=2^{(\log h)^4},\qquad P=V/h^A,\qquad
 e=TP,\qquad E=e/128=2^{h+o(h)}.
\]
There are $T$ copies of a trivalent program of size at most
$V$ with $P$ open binary indices.
Each copy has $P/128$ designated pairs of indices, called rails.
Fixing all other indices gives a $2^E$ by $2^E$ matrix with
one index of each pair on either side. Write $X$ for this
matrix and $\widehat X$ for the matrix of the shortened
computation. The decomposition and precision estimates of
\cite[\S13.2 and \S14]{ATG} give
\[
 X-\widehat X=C+G+L,\qquad
 2^{B_0}C\ \text{integral},\qquad
 G\in 2^{1000E}\mathbb Z,\qquad |L|\le 2^{-1000E}
\]
entrywise, with a common integer $0\le B_0\le eh^{O(1)}$.
Here $C$ sums the terms set aside during compression, called
discarded terms. We show directly for a fixed $\eta>0$ that
\[
                  \operatorname{rank} C\le 2^{(1-\eta)E}
\]
uniformly in the factor and the fixed indices.

\paragraph{Local cuts.}
We recall the data of a discarded term from
\cite[\S13.2 and the proof of Lemma~14.1]{ATG}.
Fix its public description, including the choices at all
previous stages. There are $r\le T$ cells, each with $m$
permutation calls of volume $R$. At this stage
\[
 (\log h)^2\le g\le h,\quad n=2^g,\quad
 R=n\lceil g^{1+\kappa}\rceil,\quad U=rmR,\quad
 E\le U\le V^2
\]
for a fixed $\kappa>0$. Each cell has three layers at
$-1,0,1$, with the previous computation at $0$ and $mN_c$
auxiliary pairs, called catalyst pairs, joining opposite
outer layers. Here $N_c\le C_3R$ with $C_3\ge1$ fixed.
For each cell a history specifies the addresses and
histograms of substitution choices. By \cite[\S13.2]{ATG}
these determine the routes and widths. The logarithm of the
number of histories in one cell is at most
\[
 O\big(mn(g+\log g)\big)=O(mR g^{-\kappa})=o(mR)
\]
uniformly at fixed precision. The words realizing each
histogram are summed within the contraction, and their codes
are included in the lengths. The cell records fix the totals
used in all joint tests, so histories in distinct cells can
be summed independently.

Refine each cell record in this discarded sum by the two
numbers of bits crossing the gaps $(-1,0)$ and $(0,1)$.
This only partitions the sum for the estimate. It leaves the
shortened computation unchanged. A bit between the outer
layers counts twice. The length charged for a link is at least
$M$ times the number of gaps traversed per bit, with $M\ge1$
fixed. Thus by the discard test of \cite[\S13.2]{ATG} the
sum of the counts over all cells and both gaps is at most
\[
                 C_{\rm cross}/M < 2rmN_c-U/M,
\]
where $C_{\rm cross}$ is total interlayer length. Each count
is $O(U)$ and takes $O(h)$ bits. For a fixed history and a gap
with count $b$, the matrix of the cell across this gap is
\[
                \sum_{\alpha\in\{0,1\}^b} A_\alpha B_\alpha^t .
\]
The vectors are the partial contractions on the two sides with the
crossing bits fixed to $\alpha$. Hence the rank is at most
$2^b$, and after summing the compatible histories it is at
most $2^{b+o(mR)}$.

\paragraph{Cuts through the full diagram.}
In the rail arrangement of \cite[\S14]{ATG} take groups of
$q$ cells with centers spaced three apart, where
\[
 q=2^{\lceil\log(1+C_3U/E)\rceil},\qquad
 (q-1)E/r\ge mN_c .
\]
This is an admissible power of two dividing $r$. Indeed
$U/E=h^{O(1)}$ and $r$ is $T$ divided by a power of two
of size $2^{O((\log h)^2)}$ by the merger bounds there.
Of the $E$ rails, $E/r$ have their old pins at each cell.
Attach the $mN_c$ pairs in a cell to distinct rails of
other cells in the same group. Different cells can use
the same rail, with pairs connected in series in increasing
order. Inserting identities at the pairs simply propagates
each exterior bit up to the corresponding old pin.

Make the same cut in all groups,
in one of the two gaps at one of the $q$ positions. Every
rail joins the two exterior terminals in order, with the old
rail pins at their common center and the catalyst pairs in
series. Thus exactly $E-(r/q)mN_c$ connecting bits cross the
cut outside the cells. Indeed each of the $r/q$ cells cut
internally has $mN_c$ catalyst pairs on distinct rails,
and these crossings are already counted inside that cell.
On any other rail, the gap separates two successive connections
by exactly one edge, since both old pins lie at the center
and each remaining pair lies entirely on one side of the gap.
All other operations lie on one side or the other.

The exterior matrix partition is the same for all $2q$
choices of cut. Summing the internal bit counts over those
choices counts each of the two gaps of each cell once, and
a bit traversing both gaps twice. Some cut therefore uses
at most $(2rmN_c-U/M)/(2q)$ internal bits. For its $r/q$
cut cells the history lengths sum to $(r/q)o(mR)=o(U/q)$
uniformly. Expanding each cut cell as a sum of rank-one
matrices and fixing the connecting bits thus gives,
for each nonzero summand indexed by the refined records,
\[
 \begin{aligned}
 \log_2\operatorname{rank}
 &\le E-\frac rq mN_c+\frac{2rmN_c-U/M}{2q}+o(U/q)\\
 &=E-\frac{U}{2Mq}+o(U/q).
 \end{aligned}
\]
Since $q\le 2(1+C_3U/E)$ and $U\ge E$, the saving before
the error term is at least $E/(4M(1+C_3))$. For large $h$
the error is at most $U/(4Mq)$ in absolute value.
Recording the extra counts requires $O(rh)=o(E)$ bits. All original
descriptions taken together require $V^{o(1)}=o(E)$ bits,
including the choice of stage and earlier settings
\cite[\S14]{ATG}. Since scalars and separate permutations
of either index set cannot increase the rank,
subadditivity over $2^{o(E)}$ descriptions gives the asserted
bound for $C$ with some fixed $\eta>0$.

\paragraph{Recovering the identity.}
Take the elementary factor to be the universal signed
random access machine of \cite[\S15.1]{ATG}.
We use the sums $Z(u),\widehat Z(u)$ of \cite[\S15.1]{ATG}
formed from $X,\widehat X$ respectively. For each program
$u$ the controller chooses, by a binary selector of length
at most $s=o(E)$ and a word of length at most $\lambda$,
fixed values of the other indices, a permutation of rails
preserving sides and a multiplier $2^j$, $|j|\le100E$.
Each accepted selector determines the word length.
Take the fixed dyadic ratio $\lambda/e$ sufficiently
small that $\lambda<\min(E/100,\eta E/4)$. There are fewer
than $2^{s+1+\lambda}$ summands. Thus in
\[
 Z(u)-\widehat Z(u)=C'+G'+L'
\]
we have, uniformly in $u$,
\[
 \begin{aligned}
 \log_2\max(1,\operatorname{rank} C')
 &\le (1-\eta)E+s+1+\lambda\le (1-\eta/2)E,\\
 2^{B_0+100E}C'&\ \text{integral},\qquad
 G'\in 2^{900E}\mathbb Z,\qquad
 |L'|\le 2^{-900E+s+1+\lambda}.
 \end{aligned}
\]
Indeed only the largest dyadic denominator is needed.

By the compression and program choice of
\cite[\S\S15.3--15.4]{ATG} there is a program $u$ with
\[
 Z(u)=I_{2^E}+F(u),\qquad
 F(u)-\widehat Z(u)\in
 2^{20E}\mathbb Z+[-2^{-19E},2^{-19E}]
\]
entrywise. Subtracting gives the hypotheses of
Lemma~\ref{ahdeterminant} for $C'$ over $\mathbb Q$,
since $2^{-100E}+2^{-19E}\le2^{-18E}$. With
$B=B_0+100E\le Eh^{O(1)}$ we obtain
\[
 \frac{2^E}{1+B/(20E)}\le\operatorname{rank} C'
 \le 2^{(1-\eta/2)E},\qquad
 \frac{\eta E}{2}\le\log_2\!\left(1+\frac{B}{20E}\right)
 =O(\log h).
\]
This contradicts $E=2^{h+o(h)}$. Hence the modular spectral
line of \cite[Proposition~5.7]{ATG} suffices for the plane.

\subsection{Three calculations for the passage from a line to a plane}
\label{ahDgeom}

The plane exists by \cite[Theorem~5.8, p.~16]{ATG}, with the
extension to the blocked order over a totally imaginary number field in
\cite[Lemmas~A.4--A.5, pp.~10--11]{ACH}. We give three variants
of steps in the dimension-two argument. The first uses characteristic
zero. The second detects a sector of positive angle from a single
derivative. The third supplies explicit constants for the graph
in \cite[\S10.3, pp.~42--43]{ATG} in the tree case.

\paragraph{Inverting the crossing matrix at one energy.}
In the shifted crossing identity of \cite[(4.1), pp.~18--20]{EGeom}
the states are finite subsets $I$ of the nonnegative integers with
energy $h(I)=\sum_{i\in I}(i+1/2)$. Write
$D(B)=\#\{I:h(I)\le B\}$, with $D(B)=0$ for $B<0$.
Restrict both state indices $I,J$ to one nonempty class
\[
 \mathcal I_{m,h}=\{I:|I|=m,\ h(I)=h\},\qquad m\ge1 .
\]
Take the other indices $\alpha,\beta$ of energy at most $E$.
For any integer shift $s$, the coefficient extraction in
\cite[\S4.1, pp.~19--20]{EGeom} expresses
\[
 C_{IJ}\mathbf1_{\alpha=\beta},\qquad
 C_{IJ}=(-1)^{\binom m2+\sum_{i\in I}i}
       \det\left[\binom{i+j}{i}\right]_{i\in I,j\in J},
\]
as a sum of two tensors. The respective matrix ranks on
$(I,\alpha)\mid(J,\beta)$ and $(I,\beta)\mid(J,\alpha)$ are
at most $2hD(E+h+s)$ and $2hD(E+h-s)$.

Over $\mathbb Q$ one can invert this single block directly.
The sign for each first index is constant since $\sum_{i\in I}i=h-m/2$. Moreover
\[
 \binom{i+j}{i}
 =\int_0^\infty\frac{x^i}{i!}\frac{x^j}{j!}e^{-x}\,dx .
\]
Thus, up to the common sign, $C$ is the Gram matrix of
$\bigwedge_{i\in I}(x^i/i!)$ in the $m$th exterior power
of the span of the monomials, taken in increasing order.
The monomials are linearly independent, so the indicated wedge
products are a subset of a basis. Hence $C$ is nonsingular
and $C^{-1}$ has rational entries. Acting on the $I$ index
gives $\mathbf1_{I=J}\mathbf1_{\alpha=\beta}$ and preserves
both rank bounds.

To see that one block suffices, use natural logarithms and put
\[
 A=\int_0^\infty\log(1+e^{-x})\,dx,\qquad
 H=\frac{n^2t^2}{4A},\quad E=\frac{n^2u^2}{4A},\quad
 s=\left\lfloor\frac{n^2\delta}{4A}\right\rfloor ,
 \qquad t,u>0,\quad |\delta|<t^2+u^2 .
\]
By the count in \cite[\S4.1, p.~20]{EGeom},
$\log D(B)\sim2\sqrt{AB}$. Among the $D(H)-1$ nonempty
states there are $O((1+H)^2)$ classes since $2h$ is integral
and $m\le2h$. For a largest class,
\[
 \log|\mathcal I_{m,h}|=nt+o(n),\qquad \log D(E)=nu+o(n).
\]
Using $h\le H$, the two ranks are bounded respectively by
\[
 2H D(E+H\pm s)
 =\exp\big(n\sqrt{t^2+u^2\pm\delta}+o(n)\big).
\]
For integral inversion over the full energy range see
\cite[Theorem~4.1 and its proof, pp.~17--20]{EGeom}.

\paragraph{Detecting a plane by a derivative.}
Consider a complete geodesic modular spectral space with distances
given by the values on binary wires. We use convexity of distances
between geodesics, uniqueness of segments and closure under
rescaling and pointed limits as in \cite[\S5.2, Proposition~5.7]{ATG}.
For the blocked order over a totally imaginary number field
we use \cite[Lemma~A.5]{ACH}. A triangle is a tripod if its three
sides are unions of pairs of segments from one common point
to the vertices.

Suppose some triangle is not a tripod. Parametrize one side by
arclength $\gamma$ and let $z$ be the opposite vertex. Then
$f(s)=d(\gamma(s),z)$ is convex and $1$-Lipschitz. At some
interior point it has a derivative strictly between $-1$ and $1$.
Otherwise the derivative is $-1$ and then $1$ almost everywhere,
allowing either interval to be empty, by monotonicity. Integration
would give $f(s)=c+|s-s_0|$ with $s_0$ on the side. Equality
in the triangle inequality and uniqueness put $\gamma(s_0)$ on
both other sides, a contradiction.

Move the differentiability point to $0$, put $r=f(0)>0$ and let
$\beta$ be the unit speed segment from $\gamma(0)$ to $z$.
Take a pointed ultralimit at $\gamma(0)$ of the metrics
$\lambda^{-1}d$ along a sequence $\lambda\downarrow0$.
The points $\gamma(\lambda u),\beta(\lambda v)$ for $u,v\ge0$
give unit speed rays $a(u),b(v)$ in the limit. Their
equal-parameter distance is linear, since
$d(\gamma(s),\beta(s))/s$ is nondecreasing in $s>0$ by
convexity and bounded by two. By the sector calculation in
\cite[\S4.3, pp.~22--23]{EGeom}, there is a possibly degenerate
Euclidean sector between the rays. Write $\theta\in[0,\pi]$
for its angle.

For $T$ sufficiently large that $r/T$ lies on the base and
$0<\lambda<r/T$, the triangle inequality and convexity at fraction
$\lambda T/r$ give
\[
 f(\lambda)-(r-\lambda T)
 \le d(\gamma(\lambda),\beta(\lambda T))
 \le(\lambda T/r)f(r/T).
\]
Divide by $\lambda$ and pass to the limit. Then
\[
 T+f'(0)\le d(a(1),b(T))=\sqrt{1+T^2-2T\cos\theta}
 \le(T/r)f(r/T)=T+f'(0)+o(1)
\]
as $T\to\infty$. Thus $\cos\theta=-f'(0)$, so $0<\theta<\pi$.
This sector contains translates of every bounded planar set.
In particular every finite list of planar distance requirements
is realizable by translating its entire set of sites at once.
Compactness on finite lists gives compatible modular evaluations
on the plane, as in \cite[\S5.2]{ATG}.

Consequently, under the hypothesis of a missing plane in the
dimension induction, each finite configuration lies in a metric
tree. Indeed join its points to one root. By uniqueness any two
segments from the root meet in an initial interval, and by the
tripod property the path through its last point realizes the
distance between their endpoints.

\paragraph{A graph of degree 64 for tree distances.}
For every sufficiently large integer $D$, there is a connected
loopless $64$-regular multigraph on $D$ vertices such that for
any points $x_u$ of a metric tree,
\[
 \frac1{D^2}\sum_{u,v}d(x_u,x_v)^2
 \le\frac{2048}{64D}\sum_{(u,v)\,\mathrm{arc}}d(x_u,x_v)^2 .
\]
The left sum counts ordered pairs. Each edge gives both arcs
on the right, with multiplicity. Thus for powers of two $D$
one may use $d_H=64$ and $\gamma_H=2048$ in
\cite[\S10.3, pp.~42--43]{ATG}.

Take the edges $\{u,\pi(u)\}$ of $32$ independent uniform
permutations, one edge per image. We require
$|\partial S|\ge4|S|$ for $|S|\le D/2$, where the boundary
counts edges leaving the set. If this fails for a set of size $s$,
at least $28s$ of the $32s$ images of its elements lie inside.
For prescribed hits the conditional probability in one permutation
after $i$ hits is $(s-i)/(D-i)\le s/D$. Hence the failure
probability is at most
\[
 \sum_{1\le s\le D/2}\binom Ds\binom{32s}{4s}(s/D)^{28s}
 \le\sum_{1\le s\le D/2}
 \big[\exp(1)(8\exp(1))^4(s/D)^{27}\big]^s=o(1).
\]
Each summand tends to zero and the majorant is geometric since
$\exp(1)(8\exp(1))^4/2^{27}<1$. By inclusion and exclusion
the probability that all permutations are fixed-point free is
$(\sum_{j=0}^D(-1)^j/j!)^{32}\to\exp(-32)$. Both requirements
therefore hold for some choice. The boundary bound implies
connectedness.

For $a_u\ge0$ supported on at most half the vertices, integrate
the boundary inequality for the level sets of $a^2$. Counting
unoriented edges once gives
\[
 4\sum_u a_u^2\le\sum_{uv}|a_u^2-a_v^2|
 \le\Big(128\sum_u a_u^2\sum_{uv}(a_u-a_v)^2\Big)^{1/2}.
\]
Here $\sum_{uv}(a_u+a_v)^2\le128\sum_u a_u^2$ by regularity.
Apply the result to the positive and negative parts of a real
function minus its median. Their squared differences sum on each
edge to at most the original squared difference. Replacing the
median by the mean on the left minimizes the sum of squares.
Summing over coordinates gives for Euclidean vectors $F_u$
with mean $\bar F$
\[
 \sum_u\|F_u-\bar F\|^2\le8\sum_{uv}\|F_u-F_v\|^2 .
\]

Choose $o$ minimizing $\sum_u d(o,x_u)$ on the finite subtree
spanned by the points. Each branch at $o$ contains at most
$D/2$ points with multiplicities, since a small motion into a
heavier branch would decrease the sum. Send $o$ to zero and
the points on distinct branches to distinct coordinate rays,
with $\|F_u\|=d(o,x_u)$. This map is nonexpanding by the
reverse triangle inequality within a branch and additivity
through $o$ between branches. Cauchy--Schwarz on each branch
$B$ gives
\[
 D\|\bar F\|^2
 =\frac1D\sum_B\Big(\sum_{x_u\in B}\|F_u\|\Big)^2
 \le\tfrac12\sum_u\|F_u\|^2 .
\]
It follows that
\[
 \frac1{D^2}\sum_{u,v}d(x_u,x_v)^2
 \le\frac4D\sum_u\|F_u\|^2
 \le\frac8D\sum_u\|F_u-\bar F\|^2
 \le\frac{64}{D}\sum_{uv}d(x_u,x_v)^2 .
\]
Passing from edges to arcs gives the stated bound.

\bigskip
\noindent\begin{minipage}{\linewidth}
\small
Department of Mathematics, Purdue University, West Lafayette, IN, 47907, USA\\[2pt]
\href{mailto:liu2053@purdue.edu}{\texttt{liu2053@purdue.edu}}
\end{minipage}
\end{document}